\documentclass[a4paper,10pt, reqno]{amsart}

\usepackage[utf8]{inputenc}
\usepackage[T1]{fontenc}
\usepackage{upgreek}
\usepackage{lmodern}
\usepackage[english]{babel}
\usepackage{microtype}
\usepackage{amsmath,amssymb,amsfonts,amsthm,mathtools,mathrsfs}
\usepackage[shortlabels]{enumitem}
\usepackage{booktabs,longtable,needspace}
\usepackage{fullpage}
\usepackage{euscript}

\usepackage{xcolor}
\definecolor{linkgreen}{rgb}{0,0.5,0.5}
\definecolor{linkblue}{rgb}{0,0.2,0.8}
\usepackage[
    colorlinks=true,
    linkcolor=black,
    citecolor=linkblue,
    urlcolor=linkgreen
]{hyperref}

\hypersetup{pdftitle={Existence and uniqueness of asymptotic cones of gravitational instantons}}
\newtheorem{theorem}{Theorem}[section]
\newtheorem{proposition}[theorem]{Proposition}
\newtheorem{lemma}[theorem]{Lemma}
\newtheorem{corollary}[theorem]{Corollary}
\newtheorem{remark}[theorem]{Remark}
\newtheorem*{claim}{Claim}
\theoremstyle{definition}

\numberwithin{equation}{section}
\newcommand{\dd}{\mathrm d}
\newcommand{\R}{\mathbb R}
\newcommand{\C}{\mathbb C}
\newcommand{\dC}{\mathbb C}
\newcommand{\dT}{\mathbb{T}}
\newcommand{\dZ}{\mathbb{Z}}
\newcommand{\dR}{\mathbb{R}}

\newcommand{\Z}{\mathbb Z}
\newcommand{\Q}{\mathbb Q}
\newcommand{\T}{\mathbb T}

\newcommand{\p}{\partial}

\DeclareMathOperator{\Ima}{Im}
\DeclareMathOperator{\aff}{Aff}
\DeclareMathOperator{\rank}{rank}
\DeclareMathOperator{\Ric}{Ric}
\DeclareMathOperator{\Rm}{Rm}
\DeclareMathOperator{\Spin}{Spin}
\DeclareMathOperator{\Hess}{Hess}
\DeclareMathOperator{\tr}{tr}
\DeclareMathOperator{\diver}{div}
\DeclareMathOperator{\Vol}{Vol}

\DeclareMathOperator{\diam}{diam}
\DeclareMathOperator{\dist}{dist}
\DeclareMathOperator{\Id}{Id}

\DeclareMathOperator{\GL}{GL}
\DeclareMathOperator{\Hol}{Hol}

\DeclareMathOperator{\SO}{SO}
\DeclareMathOperator{\SL}{SL}
\DeclareMathOperator{\RCD}{RCD}
\DeclareMathOperator{\AF}{AF}
\DeclareMathOperator{\ALF}{ALF}
\DeclareMathOperator{\ALG}{ALG}
\DeclareMathOperator{\ALE}{ALE}
\DeclareMathOperator{\ALH}{ALH}
\DeclareMathOperator{\Scal}{Scal}
\DeclareMathOperator{\euc}{euc}
\newcommand{\cE}{\mathcal E}
\newcommand{\cV}{\mathcal V}

\newcommand{\cH}{\mathcal H}

\newcommand{\fint}{\mathop{\mathrlap{\mkern3mu-}\int}}

\newcommand{\II}{\operatorname{II}}

\newcommand{\Aff}{\operatorname{Aff}}

\newcommand{\covrad}{\operatorname{covrad}}
\newcommand{\eps}{\varepsilon}

\newcommand{\BE}{\operatorname{BE}}
\newcommand{\cC}{\mathcal C}

\newcommand{\bnabla}{\boldsymbol{\nabla}}
\newcommand{\bPhi}{\boldsymbol{\Phi}}
\newcommand{\bGamma}{\boldsymbol{\Gamma}}

\title{On the structure and asymptotic geometry of gravitational instantons}
\author{Mingyang Li\textsuperscript{*}}
\thanks{\textsuperscript{*} Simons Center for Geometry and Physics, Stony Brook University; \url{mingyang.li@scgp.stonybrook.edu}}
\author{Ruobing Zhang\textsuperscript{\dag}}
\thanks{\dag\  Department of Mathematics, University of California, San Diego; \url{ruz071@ucsd.edu}}
\begin{document}
\begin{abstract}
This paper studies the structure of gravitational instantons, namely complete Ricci-flat four-manifolds with quadratic curvature decay. There are two main results: 

(1) The asymptotic cone of every gravitational instanton is unique and is a flat metric cone. All these cones are classified in this paper. 

(2) Every gravitational instanton is asymptotic to a model geometry at infinity. The full list of asymptotic models are ALE, ALF, ALG, ALG$^*$, AF, Kasner, and Bianchi II. 

As applications of asymptotic geometry, we also obtain results in the global geometry and topology of complete Ricci-flat four-manifolds.

 \end{abstract}
\maketitle
\tableofcontents

\section{Introduction}
\label{part i:sec:introduction}

\subsection{Background}

The notion of gravitational instanton originated in physics and first introduced by S. Hawking \cite{Hawking1977} in the study of Euclidean quantum gravity. 
In literature of differential geometry, gravitational instanton is a widely used terminology and has various specific meanings, by adding different assumptions. 
  Throughout the paper, a \emph{gravitational instanton} means a complete noncompact Ricci-flat four-manifold $(M,g)$ that has quadratic curvature decay,
\begin{equation}\label{part i:eq:intro-quadratic}
|\Rm_g|(x)\le C(1+r(x))^{-2},\qquad r(x)=d_g(p,x),
\end{equation}
where $p\in M$ is fixed.  Due to Cheeger-Tian's $\epsilon$-regularity for Einstein $4$-manifolds \cite{CheegerTianCurvature}, the curvature decay condition \eqref{part i:eq:intro-quadratic} is equivalent to  the energy boundedness 
\begin{align}
\int_{M} |\Rm|^2 < \infty.
\end{align}
Investigating gravitational instantons plays a central role in understanding the degenerations of Einstein manifolds and the structure of moduli spaces of Einstein metrics. Along a dengerating family of Einstein metrics, the curvature usually concentrates near some regions whose blow-up limits become Ricci-flat
graviational instantons or the orbifold generalizations.

To understand this picture, it is worth briefly introducing the Riemannian convergence theory in the context of Einstein manifolds. For 
a family of Einstein manifolds 
$(M_j^n , g_j)$, by Gromov's precompactness theorem, it always has a subsequence that converges in the Gromov-Hausdorff topology to a limit metric space, i.e.,  
\begin{equation}
(M_j^n, g_j, p_j) \xrightarrow{GH} (X_{\infty}, d_{\infty}, p_{\infty}).
\end{equation}
A central topic in this research area is to understand the structure of the limit metric space, regularity of the converging Einstein metrics $g_j$, as well as an accurate description of the singularity formation. These are fundamental ingredients in characterizing the structure of the moduli spaces of Einstein metrics and their compactifications.   

The study usually separates in two substantially different directions depending on whether the {\it local volume at a given scale} is collapsed or not. 
An Einstein manifold $(M^n, g, p)$ is called {\it $v$-noncollapsed} at a point $p$ if
 \begin{equation}
 \Vol_g(B_1(p)) \geq v > 0. \label{e:noncollapsed}
 \end{equation}
 Otherwise, $(M^n , g)$ is said to be {\it $v$-collapsed} at $p$ and the manifold looks more like a lower dimensional space at the given scale. 

 Over the past decades, there have been extensive studies in the $v$-noncollapsed setting. 
It is known that any Gromov-Hausdorff limit space $(X_{\infty}^n, d_{\infty}, p_{\infty})$ of noncollapsed Einstein manifold admits
a small singular set $\mathcal{S}\subset X_{\infty}^n$ such that the regular part
$X_{\infty}^n\setminus \mathcal{S}$ is a smooth manifold such that the rectriction of $d_{\infty}$ on the regular part is smooth Einstein. Important progress in this direction can be found in  \cite{Anderson-harmonic, BKN,  Tian1990, ChC1, ChCT, Cheeger-elliptic, Cheeger-Tian-special, CD, CheegerNaber2013}. By Cheeger and Colding's fundamental work in \cite{CheegerColding1996}, each {\it tangent cone} for every point in the limit space
is a {\it metric cone}.  Later, an optimal Hausdorff dimension estimate  $\dim_{\mathcal{H}}(\mathcal{S})\leq n-4$ was finally established by Cheeger and Naber in \cite{CheegerNaber2015}. 
The most recent breakthrough in this direction includes \cite{Jiang-Naber} and \cite{Cheeger-Jiang-Naber}, where refined and quantitative structure of the singular set were obtained for a more general class of noncollapsed Ricci limit spaces.

Compared with the intensive studies and rapid developments in the noncollapsed setting, collapsing geometry of Einstein manifolds have been rarely explored and still widely open.
A major reason is that general regularity results for collapsed Einstein manifolds are far from being available. In four dimensions, the pioneering work \cite{CheegerTianCurvature} provides uniform curvature estimates away from finitely manifolds by assuming the $L^2$-curvature energy is bounded. For collapsed Einstein manifolds in arbitrary dimensions, Naber and the second-named author  established in \cite{Naber-Zhang} a dichotomy: either curvature is uniformly bounded or the {\it nilpotent rank} of the local Margulis group (or fibered fundamental group) drops. This dichotomy identifies a topological obstruction to $\epsilon$-regularity at the level of the local fibered fundamental group.

\

The main goal of our program is to investigate the large-scale collapsing  behaviors of gravitational instantons. More specifically, this includes classifying all asymptotic cones of gravitational instantons, and 
identifying all possible asymptotic models, as well as establishing refined asymptotic behaviors of the complete Ricci-flat metrics.    Both of the two authors have obtained a series of results in different special settings in their previous works.  In the hyperk\"ahler setting, the full classification of asymptotic cones and asymptotic ends were obtained by Song Sun and the second named author \cite{SunZhang}. Prior to their work, important partial results were obtained in \cite{Minerbe2010, ChenChenI, ChenLiAF} by additionally assuming the curvature has faster-than-quadratic decay, i.e., $|\Rm| = O(r^{- 2 - \delta})$ for some $\delta > 0$. 
When the gravitational instantons are Hermitian non-K\"ahler, corresponding classification results were obtained by the first named author in \cite{LiRicciFlatALE, LiConformallyKahler}.  The current paper handles all gravitational instantons in full generality.

\subsection{Main results}

In this paper, we aim to classify asymptotic geometries of gravitational instantons.  Given a gravitational instanton $(M, g)$, an \emph{asymptotic cone} is a pointed Gromov--Hausdorff limit of $(M,R_i^{-2}g,p)$ for a sequence $R_i\to\infty$. By Gromov's compactness, for any $R_i\to\infty$, up to passing to a subsequence, there always exists a limit metric space. A \emph{metric cone} $C(Y)$ has its vertex as distinguished point; away from the vertex its metric is $\dd r^2+r^2g_Y$ whenever the link is smooth.  We write $S^1_L$ for a circle of circumference $L$ and $C([0,\alpha])$ for the Euclidean sector of opening angle $\alpha$.

The two main results of this paper are as follows.

\begin{theorem}\label{part i:thm:unique-asymptotic-cone} Let $(M, g)$ be a gravitational instanton. Then $(M, g)$ has a unique asymptotic cone that is a flat metric cone $C(Y)$. Furthermore, $C(Y)$ must be isometric to one of the following:
\begin{itemize}
\item $\dim (C(Y)) = 1$: $[0,\infty)$ or $\dR$,

\item 
$\dim (C(Y)) = 2$: $C(S^1_L)$,  $0<L\leq 2\pi$, or  $C([0,\alpha])$, $0<\alpha\le\pi$,
\item 
$\dim (C(Y)) = 3$: $\dR^3/\Gamma_3$ for some finite group  $\Gamma_3\subset O(3)$,
\item 
$\dim (C(Y)) = 4$: $\dR^4/\Gamma_4$ for some finite group  $\Gamma_4\subset O(4)$ that acts freely on $S^3$.
\end{itemize}
In the case $C(Y) \equiv \dR$, $M$ is isometric to $\R\times N$, where $N$ is a compact flat three-manifold.
\end{theorem}

\begin{theorem}\label{part ii:thm:asymptotic-geometry}
Let $(M,g)$ be a non-flat gravitational instanton. Outside a compact set, there is an end $E$ of $M$ and a diffeomorphism $\boldsymbol{\Phi}:E\to E_{\mathrm{model}}$, where $(E_{\mathrm{model}},g_{\mathrm{model}})$ is a finite isometric quotient of a flat cylinder or of a Kasner, Bianchi II, $\ALG$, $\ALG^*$, $\ALF$, $\AF$, or $\ALE$ model. Using $\boldsymbol{\Phi}$ to identify the two ends, for some $\delta>0$ and every integer $k\geq0$ we have
$$
|\nabla_{g_{\mathrm{model}}}^k(g-g_{\mathrm{model}})|_{g_{\mathrm{model}}}=O(r^{-\delta-k}).
$$
\end{theorem}

Section \ref{part ii:sec:asymptotic-models} describes these models on the finite cover, and $\boldsymbol{\Phi}$ lifts to an equivariant diffeomorphism. For non-flat gravitational instantons, we have the following improvements on asymptotic rates under the same $\boldsymbol{\Phi}$ in Table \ref{table:asymptotic cones and decays}. Here $r$ is the radial distance on the model. The last column in Table \ref{table:asymptotic cones and decays} gives the bound for $r^k|\nabla^k(g-g_{\mathrm{model}})|$, with derivatives and norms taken with respect to $g_{\mathrm{model}}$, and the bounds hold for some $c>0$, every $A>0$, and every $0<\gamma<2\pi/L$, where $L$ is the circumference of the circular link on the chosen cover.
For a Kasner model, $p_+$ is its largest exponent. For a $\sinh$ Bianchi II model, $p_+$ is the largest exponent of its Kasner limit on the rescaled covers. See Section \ref{part ii:sec:asymptotic-models} for more details. The deck transformation group of the finite cover of $E$ acts on the link of the asymptotic cone of the covered end. In the middle column, $G$ denotes the image of this action, which may be trivial. In Table \ref{table:asymptotic cones and decays} we write $\mathbb H$ for the Euclidean half-plane. For $\beta=p/q$ with $p,q>0$ coprime, $\Z_q$ acts by rotations about the screw axis. The groups $\Gamma_j\subset O(j)$ are finite, and $\Gamma_4$ acts freely on $S^3$.

\begin{table}[!htbp]
\centering
$
\begin{array}{@{}l@{\quad}l@{\quad}l@{}}
\text{Model on the finite cover} & \text{Asymptotic cone of }(M,g) & \text{Decay}\\
\hline
\text{Flat cylinder} & [0,\infty) & O(\exp(-cr))\\
\text{Non-flat Kasner or $\sinh$ Bianchi II} & [0,\infty) & O(\exp(-cr^{1-p_+}))\\
\text{$\ALH^*$ Bianchi II} & [0,\infty) & O(\exp(-cr^{2/3}))\\
\text{Flat Kasner or log Bianchi II} & [0,\infty) & O(r^{-A})\\
\ALG\text{ or }\ALG^* & C(S^1_L/G) & O(r^{-\gamma})\\
\AF_\beta,\ \beta\notin\Q & \mathbb H/G & O(r^{-1})\\
\AF_\beta,\ \beta=p/q & (\R^3/\Z_q)/G & O(r^{-1})\\
\ALF & \R^3/\Gamma_3 & O(r^{-1})\\
\ALE & \R^4/\Gamma_4 & O(r^{-4})
\end{array}
$
\caption{Asymptotic cones and decays for different models}
\label{table:asymptotic cones and decays}
\end{table}

Theorem \ref{part i:thm:unique-asymptotic-cone} and Theorem \ref{part ii:thm:asymptotic-geometry} have the following two immediate consequences. They are related to questions raised by the authors; see Sun-Zhang \cite[Conjecture 7.7]{SunZhang} and the survey paper Li-Sun \cite[Conjecture 30]{LiSunSurvey}.

\begin{corollary}\label{part i:cor:exotic-R4}
Let $(M, g)$ be a complete noncompact Ricci-flat $4$-manifold.  If $H_1 (M, \dZ) = 0$ and $b_2 (M) = 0$, then $(M, g)$ is isometric to either the flat Euclidean space $\dR^4$ or the Ricci-flat Taub-NUT space. In particular, $M$ is diffeomorphic to $\dR^4$. 
\end{corollary}

\begin{corollary}\label{part i:cor:compactification}
Every gravitational instanton is diffeomorphic to the interior of a compact smooth $4$-manifold with boundary.
\end{corollary}

Another aspect of applications of the main theorems concerns rigidity of complete Ricci flat metrics.
We obtain the classification of ends for gravitational instantons with infinite fundamental groups, and the following converse of the construction of Tian-Yau metrics. The proof of the theorem will be given in Sections \ref{s:infinite-fundamental-groups}-\ref{s:converse-Tian-Yau}.

\begin{theorem}
Let $(M,g)$ be a non-flat graviational instanton with infinite fundamental group. Then $M$ has precisely one end $E$, which is asymptotic to a finite quotient of a non-flat Kasner model.
\end{theorem}

\begin{theorem}
Let $X$ be a compact K\"ahler surface and let $D\subset X$ be a smooth elliptic curve with intersection number $d=D^2$. Then $X\setminus D$ admits a complete non-flat Ricci-flat metric if and only if $X$ is rational, $D\in|-K_X|$ and $d\ge0$. Furthermore, every such metric is hyperk\"ahler: 
\begin{enumerate}
\item For $d>0$ it is an ALH$^*$ gravitational instanton.

\item For $d=0$ it is and ALH gravitational instanton. 
\end{enumerate}
\end{theorem}

\subsection{Outline of the proof}
\label{part i:subsec:outline}

We outline the proofs of Theorems \ref{part i:thm:unique-asymptotic-cone} and \ref{part ii:thm:asymptotic-geometry}, describing the strategy and main constructions in each codimension. Before the summer of 2026, we obtain numerous crucial ideas and managed to handle most cases in the classification without AI assistance, particularly on Theorem \ref{part ii:thm:asymptotic-geometry}. At later stages of the project, AI played a substantial role and contributed some key ideas and drafting details for this paper. We found that these ideas build on the authors' earlier work on gravitational instantons and collapsing geometry,  particularly on the approaches and tools developed in our earlier work. In Section \ref{part i:subsec:history-and-ai}, we will describe how the project developed and explain these connections in detail.

\bigskip

\centerline{\bf Outline of the proof of Theorem \ref{part i:thm:unique-asymptotic-cone}.
}

\medskip

\noindent $\bullet$  {\bf  Codimension-three collapse.} In Section \ref{part i:sec:one-dimensional-asymptotic-cones}, we study codimension-three asymptotic cones. The main result, Theorem \ref{part i:thm:one-dimensional-main}, establishes their uniqueness and classifies the possible limits. A key step in the proof of uniqueness is to obtain a quantitative estimate for the rescaled diameter of metric spheres at all large scales. Let $S_s(p)$ denote the level set $\{x\in M:d_g(p,x)=s\}$. For $R>0$, define
\begin{align}
    W(R)\equiv R^{-1}\cdot\sup_{R/2\leq s\leq 2R}\diam_M S_s(p).
\end{align}
The key theorem is Theorem \ref{part i:thm:one-dimensional-quantitative}, which shows that there is an $\varepsilon_*>0$ such that if $W(R_0)\leq\varepsilon_*$ at some sufficiently large scale $R_0$, then
\begin{align}\label{e:width-estimate}
    \sup_{R\geq R_0}W(R)\leq C W(R_0).
\end{align}
Once Theorem \eqref{e:width-estimate} is established, Theorem \ref{part i:thm:one-dimensional-main} follows fairly easily in the ray asymptotic cone case. For the line asymptotic cone case one can apply similar argument on a unbounded side of a large separating hypersurface to conclude that the gravitational instanton is flat.

To prove \eqref{e:width-estimate}, we first work on a finite interval of large scales on which $W(R)\leq\varepsilon_*$ throughout. The level hypersurfaces of a regularized distance function $\rho$ from $p$ give a codimension-three fibration over a slightly smaller interval $I$. The construction of Cheeger--Fukaya--Gromov \cite{CFG} then gives a \emph{nilpotent Killing structure} (also known as $\mathcal N$-structure) along the fibration, which is just a locally defined action by a three-dimensional nilpotent group acting on the fibers satisfying certain local compatibility conditions. Proposition \ref{part i:prop:one-dimensional-geometry} then shows that a single finite cover of the corresponding annulus admits a fiberwise affine trivialization $I\times(\Gamma\backslash N)$ with a \emph{fixed} lattice $\Gamma$ in $N$.

The next main step toward proving the estimate \eqref{e:width-estimate} is to solve elliptic equations on the interval $I$ to construct a harmonic radial function $u$ whose level sets serve as regularized distance spheres, and canonical one-forms along the collapsing fibers on $I\times (\Gamma\backslash N)$. On the finite cover, the fiber is $P=\Gamma\backslash N$, where $N$ is either $\R^3$ or the three-dimensional Heisenberg group $\mathcal H^3$. In the abelian case, $P$ is a three-torus $T^3$ and our canonical one-forms represent an integral basis of $H^1(P;\Z)$.
In the Heisenberg case, $P$ is a principal circle bundle over $T^2$; two of these forms represent an integral basis of $H^1(P;\Z)$, while the third is a connection form for the circle bundle. Together, these solutions provide global harmonic coordinates on the universal cover $I\times N$, valid across all intermediate scales. These coordinates determine a canonical $\mathcal N$-structure, and one can average $g$ along the canonical $\mathcal N$-structure to get an $\mathcal N$-invariant metric $\bar g$. In these coordinates, the equation $\Ric_g=0$ and a fiberwise Poincar\'e inequality make the Ricci error of the averaged metric $\bar g$ summable over scales (Proposition \ref{part i:prop:one-dimensional-est-ricci-error}). Using this error estimate in the Ricci equations for the averaged metric and transferring the resulting diameter bound back to $g$, we will eventually obtain
\begin{align}\label{e:fiber-comparison}
    \frac{\operatorname{diam}_g P_t}{t}\leq C\frac{\operatorname{diam}_g P_{t_0}}{t_0},
\end{align}
where $P_t$ denotes the copy of $P$ at $u=t$ where $u$ is our radial harmonic function, and $P_{t_0}$ is the inner boundary fiber (Proposition \ref{part i:prop:one-dimensional-diameter}). Comparing the fibers $P_t$ with the metric spheres $S_s(p)$ gives \eqref{e:width-estimate} for all $R\geq R_0$ and proves Theorem \ref{part i:thm:one-dimensional-quantitative}.

Our use of fiberwise averaging and perturbation draws on the second author's earlier work with Song Sun on the asymptotic geometry of hyperk\"ahler gravitational instantons \cite{SunZhang}. In Part \ref{part ii:part:asymptotic-geometry}, these canonical frames also play an important role when the asymptotic cone is one-dimensional.

\

\noindent
 $\bullet$
\textbf{Codimension-two collapse.} In Section \ref{part i:sec:two-dimensional-asymptotic-cones}, we study codimension-two asymptotic cones. This is the most complicated case. The main result, Theorem \ref{part i:thm:two-dimensional-main}, establishes their uniqueness and classifies the possible limits. We first show that if one blow-down is two-dimensional, then every blow-down is two-dimensional (Proposition \ref{part i:prop:two-dimensional-dimension}). Once the dimension is fixed, to get metric cone, a key point in our argument is to \emph{establish flatness before conicality}. This key ingredient draws from the approach of Song Sun and the second author in the hyperk\"ahler case \cite{SunZhang}, and we first prove that each blow-down $(X,o)$ is flat away from $o$ and then show that $X$ is a metric cone with vertex $o$. Finally, we show that the cross section, which is either a circle or a closed interval, is independent of the blow-down sequence (Proposition \ref{part i:prop:two-dimensional-all-two}).

To prove Proposition \ref{part i:prop:two-dimensional-dimension}, we adapt the argument used in the one-dimensional case. When a blow-down is a ray the rescaled diameters of the corresponding metric spheres tend to zero. In a two-dimensional limit, points at the same radius can still remain far apart, so the distance function alone does not identify the collapsing fibers. We therefore begin by measuring how close the geometry at scale $R$ is to a two-dimensional limit. We let $\mathcal C_2(M)$ denote the collection of two-dimensional asymptotic cones of $M$. With $g_R=R^{-2}g$, we define
\begin{align}
    \mathfrak D(R) \equiv \inf_{(X,d_X,o)\in\mathcal C_2(M)} d_{\mathrm{GH}}\bigl(\overline B_{g_R}(p,2),\overline B_X(o,2)\bigr).
\end{align}
For any sequence $R_i\to\infty$, we have $\mathfrak D(R_i)\to0$ if and only if every subsequential limit of $(M,g_{R_i},p)$ is two-dimensional. When $\mathfrak D(R)$ is sufficiently small at a large scale $R$, we obtain local torus fibrations on the frame bundle over the corresponding annulus (the use of frame bundle is to avoid singular fibrations, where this well-known strategy is due to Fukaya). As in the one-dimensional case, if $\mathfrak D(R)$ remains small throughout an interval $[R_-,R_+]$, these local fibrations can be made compatible on overlaps and patched together to give an $\SO(4)$-equivariant affine $T^2$-bundle over the corresponding annular region in the frame bundle (Proposition \ref{part i:prop:two-dimensional-geo-structure}). Downstairs, this gives a possibly singular fibration over a two-dimensional orbifold, possibly with boundary. The compatible local torus actions define an \emph{$\mathcal F$-structure} on the annular region corresponding to $[R_-,R_+]$, which by definition is essentially just a locally defined torus action. We average the metric over these actions to obtain an invariant metric $\bar g$ that is almost Ricci-flat, as in the analogous averaging construction in \cite{SunZhang}.

On an interval $[R_-,R_+]$ of large scales where $\mathfrak D$ is sufficiently small, we use $\delta(R)$ to measure the size of the torus fibers in the frame bundle at scale $R$; {see the definition in Section \ref{part i:subsec:two-dimensional-geometry}.} It is comparable to the supremum of the fiber diameters over the corresponding scale. Proposition \ref{part i:prop:two-dimensional-finite} gives the uniform estimate
\begin{align}\label{e:delta-propogation}
    \sup_{R_-\leq R\leq R_+}\delta(R)\leq C\delta(R_-),
\end{align}
where $C$ is independent of $R_+/R_-$. As in the estimate \eqref{e:width-estimate} for codimension-three collapse, smallness at the scale of $R_-$ therefore controls the collapse throughout the interval $[R_-,R_+]$. Once this is established, as a consequence every asymptotic cone has dimension two follows easily.  The proof of \eqref{e:delta-propogation} treats two cases separately. In the \emph{locally free case}, the local $T^2$-actions on $M$ have finite isotropy throughout the annulus $\{R_-\leq r\leq R_+\}$. In the \emph{rotational-axis case}, the annulus meets an axis along which a circle subgroup fixes each point.

Suppose that, on an interval of scales, the corresponding annuli contain no points with positive-dimensional isotropy, then we are in the locally free case. In this locally free case, we actually prove a decay estimate for $\delta(R)$ along dyadic scales, which is stronger than \eqref{e:delta-propogation}. Let $v$ and $D_f$ be the area and diameter of a regular $T^2$-fiber with respect to the averaged metric $\bar g$. On the quotient surface $B$, Proposition \ref{part i:prop:two-dimensional-reduction} gives
\begin{equation*}
    K_B-\tfrac12\Delta_B\log v=\mathcal E+e, \qquad |\nabla\log D_f|^2\leq 2\mathcal E,
\end{equation*}
where $\mathcal E\geq 0$ controls the variation of the orbit metric. The error $e$ is half the horizontal trace of $\Ric_{\bar g}$ and is controlled by the averaging estimate $R^2|\Ric_{\bar g}|_{\bar g}\leq C\delta(R)$. Applying the Gau{\ss}--Bonnet theorem to the whole quotient region bounds the integral of $\mathcal E$. We use the Poincar\'e inequality to estimate the difference between the averages of $\log D_f$ over two consecutive dyadic annuli in $B$. Summing these estimates and using the uniform bound on the oscillation of $\log D_f$ on each annulus, we obtain the decay of $D_f/R$ along dyadic scales. Since $\delta(R)$ is comparable to the supremum of $D_f/R$ on the corresponding scale, Proposition \ref{part i:prop:two-dimensional-free} gives
\begin{align}\label{e:decay-delta}
    \delta(R_j)\leq C_0\exp\left(-C_1j+C_2\sqrt{j+1}\right)\delta(R_0), \qquad R_j=2^jR_0.
\end{align}

In the rotational-axis case, we cannot in general expect the polynomial decay in \eqref{e:decay-delta}. This distinction is already apparent in earlier work on gravitational instantons \cite{LiSun,Minerbe2010,ChenLiAF,LiSunHarmonicMaps}. In $\ALG$ and $\ALG^*$ cases, which are locally free situations, the diameters of the rescaled torus fibers decay at a polynomial rate. A very different behavior occurs for $\AF_\beta$ gravitational instantons, where many examples are constructed by the first author and Song Sun in \cite{LiSunHarmonicMaps}. For irrational $\beta$, the model at infinity is the product of a line with Gromov's three-dimensional flat skew quotient, and its asymptotic cone is a half-plane whose boundary is the image of the rotational axis \cite{ChenLiAF,LiSun}. The rate at which the rescaled torus fibers collapse depends on how well $\beta$ can be approximated by rational numbers. This arithmetic dependence is also reflected in Minerbe's estimates for the injectivity radius of the skew quotient \cite{Minerbe2010}. For suitable irrational $\beta$, the rescaled torus fibers can collapse more slowly than any power along a sequence of scales. So we can only expect to prove the following uniform bound in the rotational-axis case. If $[a,b]$ is the range of $r$ of a connected rotational boundary, then
\begin{equation}\label{e:rotational boundary case}
    \delta(t)\leq C\delta(s), \qquad a\leq s\leq t\leq b,
\end{equation}
where $C$ is independent of the component and of $b/a$ (Lemma \ref{part i:lem:two-dimensional-long-component}). For its proof, the orbit area $v$ vanishes along the rotational axis. If $V$ is the primitive generator of the stabilizer circle, the quotient $\mathtt{b}=v/|V|_{\bar g}$ extends to a positive function on the axis, where it gives the length of the remaining circle direction. The reduced Ricci equations give an equation for $\log\mathtt{b}$ with zero normal derivative along the axis. As in the locally free case, we use the Gau{\ss}--Bonnet theorem and a Poincar\'e inequality to control the variation of $\log\mathtt{b}$ across scales. Together with an estimate for the off-diagonal term of the orbit metric in a fixed integral basis, this gives the bound for the full torus fiber (Proposition \ref{part i:prop:two-dimensional-rotation}).

Along each $r$ range of a rotational axis, by \eqref{e:rotational boundary case}, $\delta$ can grow by at most a fixed factor $K$. To obtain \eqref{e:delta-propogation}, we must show that these factors do not accumulate. We divide $[R_-,R_+]$ into a uniformly bounded number of intervals. On each interval, either the rotational estimate applies throughout or successive $r$ ranges of rotational axis are separated by a sufficiently long interval of locally free scales (Lemma \ref{part i:lem:two-dimensional-isolation}). In the latter case, if one $r$ range of rotational axis ends at $b$ and the next begins at $a'$, then $a'/b$ is large enough that \eqref{e:decay-delta} gives $\delta(a')\leq (2K)^{-1}\delta(b)$. Thus the decay between the two ranges absorbs the possible growth by $K$ across the next rotational range. This gives the uniform bound \eqref{e:delta-propogation}, independently of how many rotational ranges occur.
Starting from scales along which the blow-downs converge to a two-dimensional limit, we use \eqref{e:delta-propogation} and propagate the collapse of the torus fibers to all larger scales. This shows that every asymptotic cone is two-dimensional (Proposition \ref{part i:prop:two-dimensional-dimension}).

\ 

It remains to prove uniqueness of the asymptotic cone and to classify the possible limits (Proposition \ref{part i:prop:two-dimensional-all-two}). Since every asymptotic cone is two-dimensional, our fibration construction gives compatible local torus actions on the end. Suppose first that these actions are locally free outside a compact set. The decay estimate \eqref{e:decay-delta} makes the Ricci error $e$ integrable on the quotient end, and the Gau{\ss}--Bonnet estimate then gives finite total energy in Proposition \ref{part i:prop:two-dimensional-uniq-free-energy}. Consequently, the energy vanishes away from $o$ in every blow-down $(X,o)$, so the limiting orbit metric is parallel and the limiting connection is flat there. The reduced Ricci equation now implies that $X\setminus\{o\}$ is flat. Using the developing map into $\mathbb C$, we then show that $X$ is a metric cone with vertex $o$ in Proposition \ref{part i:prop:two-dimensional-uniq-conicality}. Finally, the integrability of the energy and the Ricci error shows that a boundary integral involving the geodesic curvature of suitably chosen curves in the quotient end has a limit at infinity. This limit determines the opening angle independently of the blow-down sequence (Proposition \ref{part i:prop:two-dimensional-uniq-flux}).

Suppose instead that circle stabilizers occur arbitrarily far out on the end. The quotient end is then a half-strip whose two boundary rays are rotational axes (Proposition \ref{part i:prop:two-dimensional-uniq-dichotomy}). Moreover, in every blow-down the same limiting Killing field $V$ vanishes over both rays. This argument draws on earlier work of the first author with Song Sun \cite{LiSun}, where the observation that the two isotropy generators converge to the same rotation field was a key step in ruling out a simply-connected asymptotically flat end asymptotic to the half-plane. We then use the Weyl coordinates for torus-invariant Ricci-flat metrics in dimension four, as in \cite{LiSunHarmonicMaps}. In our setting, orbit area function $\rho=v$ is harmonic on $B$. We show that $\rho$ and its harmonic conjugate $z$ give global Weyl coordinates on the interior of the blow-down. Choosing a complementary Killing field $W$, we regard the coefficient $\mathtt{a}=\langle V,W\rangle/|V|^2$ and the logarithm of the remaining orbit length $\mathtt{b}=|W-\mathtt{a}V|$ as axisymmetric functions on $\R^3$. The reduced Ricci equations show that their energy on $B_R(0)$ divided by $R$ is nondecreasing, while finiteness of their energy on the half-plane implies that this ratio tends to zero as $R\to\infty$. Thus both functions are constant. The remaining Ricci equations then give a constant conformal factor in the Weyl coordinates, so every blow-down is the Euclidean half-plane with $o$ on its boundary (Corollary \ref{part i:cor:two-dimensional-uniq-rotational-half-plane}). Together with the locally free case, this completes the proof of Theorem \ref{part i:thm:two-dimensional-main}.

\

\noindent $\bullet$  {\bf  Codimension-one collapse.} In Section \ref{part i:sec:three-dimensional-asymptotic-cones}, we consider the case in which every asymptotic cone of $M$ is three-dimensional. The main theorem is Theorem \ref{part i:thm:three-dimensional-main}, which states that there is a finite subgroup $\Gamma\subset O(3)$ such that $(M,R^{-2}g,p)$ converges to $(\R^3/\Gamma,[0])$ as $R\to\infty$. As in the codimension-two case, we first prove that every blow-down $(X,o)$ is flat away from $o$. We then use three-dimensional volume comparison to show that $X$ is a metric cone with vertex $o$ and that its pointed isometry class is independent of the blow-down sequence.

For simplicity we assume that $M$ is oriented. We fix a blow-down $(X,o)$ and write $S=X\setminus\{o\}$, where $S$ is an orbifold by previous results. Since every asymptotic cone is three-dimensional, our fibration construction gives compatible local circle actions on the end of $M$ in Proposition \ref{part i:prop:three-dimensional-circle-actions}. Given a small ball in $S$, before taking the limit, we take the universal covers of the corresponding balls in the rescaled manifolds. These covers unwrap the collapsing circles and are nocollapsed. After passing to a subsequence, the lifted metrics converge smoothly to a four-dimensional Ricci-flat metric with a free isometric $\R$-action along the fibers over a local orbifold chart of $S$. This gives additional geometric data on $S$. After a common normalization, the local Killing fields $K$ generating translation along the fibers agree up to sign, so their lengths define a single function $\mathsf{f}=|K|$ on $S$. The connection orthogonal to the fibers also gives a curvature two-form $\mathsf{F}$, which changes sign when $K$ is reversed. This use of the noncollapsed covers to recover geometric data on the base follows the approach in \cite{SunZhang}. A key observation, based on ideas we developed before using AI in this project, is that these local Ricci-flat metrics fit together to give a global Ricci-flat metric on a real line bundle over $S$ (passing to the orientation cover if necessary). This is done by proving that $\mathsf{F}$ has a global primitive $\mathsf{A}$ (Corollary \ref{part i:cor:three-dimensional-exact}). After a local change of fiber coordinate, the limiting metrics agree with $g_X+\mathsf{f}^2(\dd t+\mathsf{A})^2$. Taking $t$ modulo any period $P>0$ then gives a Ricci-flat metric on the corresponding circle bundle.

To prove flatness, we use the freedom to choose the period $P$ of the circle fibers. We first show that $\mathsf{f}$ extends continuously to $o$. For each $P>0$, we apply the criterion of Honda and Sun \cite{HondaSun} to show that the completed circle bundle is an $\RCD(0,4)$ space in Proposition \ref{part i:prop:three-dimensional-lift-rcd}. Writing $\mu=\mathsf{f}\dd V_{g_X}$, we apply Bishop--Gromov comparison and vary $P$ to obtain $\mathsf{f}(o)>0$ and $\mu(B_R(o))=o(R^4)$. Comparing $\mathsf{f}$ on each annulus then gives $\mathsf{f}=o(r)$ as $r=d_X(o,\cdot)\to\infty$. Using the circle bundle structure and the classical Chern--Weil transgression formula, we obtain a global primitive $\mathsf{T}$ for the Euler form of $g_P$ (Lemma \ref{part i:lem:three-dimensional-cw}). Since $g_P$ is Ricci-flat, this Euler form is a positive multiple of $|\Rm_{g_P}|^2\dd V_{g_P}$. The positivity of $\mathsf{f}(o)$ gives the local estimates needed to make the inner boundary term in Stokes' theorem vanish, while the volume estimate makes the boundary term at infinity vanish, thus $g_P$ is flat. The Killing field identity now shows that $|\nabla K|$ is constant, and the bound $|\nabla K|\leq C\mathsf{f}/r$ forces this constant to vanish. Hence $K$ is parallel, $\mathsf{f}\equiv1$ by normalization, and the quotient $S$ is flat (Theorem \ref{part i:thm:three-dimensional-flatness}).

It remains to show that $X$ is a metric cone with vertex $o$ and to prove uniqueness. Since $\mathsf{f}\equiv1$, the measure $\mu$ agrees with $\cH^3$, and it is simple to show that $X$ is a noncollapsed $\RCD(0,3)$ space (Proposition \ref{part i:prop:three-dimensional-rcd3}). By Bishop--Gromov comparison, the volume ratio $\cH^3(B_r(o))/r^3$ is nonincreasing in $r$. On any further blow-down of $X$, this ratio is constant, so volume rigidity gives a metric cone. Flatness away from the vertex identifies its link as a spherical two-orbifold $S^2/\Gamma$, and hence the limiting volume ratio is $\omega_3/|\Gamma|$. Compactness gives a uniform bound on $|\Gamma|$, so only finitely many limiting ratios occur (Lemma \ref{part i:lem:three-dimensional-finite-values}). Using this finiteness and the fact that all blow-downs arise from rescalings of the same manifold $M$, we show that the unit-ball volume is constant on $\cC(M)$ (Lemma \ref{part i:lem:three-dimensional-dynamics}).The volume ratio of $X$ is then constant at every radius and volume rigidity shows that $X$ itself is a metric cone with vertex $o$. Hence $(X,o)$ is pointed isometric to $(\R^3/\Gamma_X,[0])$. It is then not hard to get uniqueness and complete the proof of Theorem \ref{part i:thm:unique-asymptotic-cone}.

\bigskip

\centerline{\bf Outline of the proof of Theorem \ref{part ii:thm:asymptotic-geometry}.}

\medskip

We now outline the proof of Theorem \ref{part ii:thm:asymptotic-geometry}. Obtaining quantitative rates of convergence to tangent cones is a classical problem in geometric analysis, studied by Simon \cite{Simon1983} near isolated singularities of minimal submanifolds and by Cheeger--Tian \cite{CheegerTian1994} and Colding--Minicozzi \cite{ColdingMinicozzi2014} at infinity on Ricci-flat manifolds with Euclidean volume growth. A common difficulty in studying the asymptotic behavior of Ricci-flat metrics is the choice of \emph{gauge}. One needs to compare the metric on $M$ with Ricci-flat cone metrics at different scales. Even if at each scale one can find a diffeomorphism identifying an annulus in $M$ with an annulus in a Ricci-flat cone such that the two metrics are close, a priori there is no reason for the diffeomorphisms chosen independently at different scales to be compatible. A similar difficulty arises in our setting when we try to compare the metrics on the collapsing fibers at different scales.

To properly choose a global gauge, we develop the strategy of solving canonical PDEs to provide a harmonic coordinate system on the universal cover of the end. The Ricci-flat equation written down on harmonic coordinates is elliptic. The key technical difficulty would be how to design the PDEs and solve them, and how to determine the model metric under the harmonic coordinates. We now describe how to handle these difficulties to prove Theorem \ref{part ii:thm:asymptotic-geometry} in each collapsing type.

\

\noindent $\bullet$  {\bf  Codimension-three.} For codimension-three collapse, we know from Part \ref{part i:part:asymptotic-cones} that a finite cover $\widehat E$ of the end is diffeomorphic to $[R_0,\infty)\times P$, where $P=\Gamma\backslash N$ with $N$ either $\R^3$ or the Heisenberg group $\mathcal H^3$. To fix a gauge on the entire end, we proceed as follows. In the torus case, $H^1(\widehat E;\Z)\simeq\Z^3$, and we look for three harmonic one-forms $\alpha^1,\alpha^2,\alpha^3$ representing a prescribed integral basis. In the Heisenberg case, $P$ is a principal $S^1$-bundle over $T^2$ with Euler number $m$, and $H^1(\widehat E;\Z)\simeq\Z^2$. We look for two harmonic one-forms $\alpha^1,\alpha^2$ representing a prescribed integral basis and a third one-form $\eta$ satisfying $\dd\eta=m\alpha^1\wedge\alpha^2$ and $\dd^*\eta=0$. We further require that $\eta$ differ from a prescribed reference one-form by an exact form. In both cases, we require the three one-forms to have vanishing normal components on the inner boundary and look for a radial harmonic function $u$ vanishing on the inner boundary with outward flux one. We prove that there exist unique such one-forms and harmonic function with polynomial energy growth in Proposition \ref{part ii:prop:ray-canonical-frame}. For existence, we solve the boundary value problems on $[R_0,R]\times P$ and let $R\to\infty$. For each finite $R$, these are precisely the boundary value problems discussed above in the outline of the proof of Theorem \ref{part i:thm:unique-asymptotic-cone}. Together with $\dd u$, the three one-forms give a canonical coframe on $\widehat E$, which determines global harmonic coordinates on the universal cover of $\widehat E$ (Lemma \ref{part ii:lem:ray-har-global-product}) and a canonical $\mathcal N$-structure on $\widehat E$.  

The next problem is to determine the model metric. With the canonical $\mathcal N$-structure on $\widehat E$, we average $g$  and obtain the $\mathcal N$-invariant  metric $\check g$. This metric $\check g$ is almost Ricci-flat with a decaying error. Using the Ricci-flat equation in harmonic coordinates and the fiberwise Poincar\'e inequality, we prove that $g-\check g$ decays faster than any polynomial rate  in Proposition \ref{part ii:prop:ray-averaging}. On the other hand, for an $\mathcal N$-invariant metric, the Ricci-flat equation together with the harmonic coordinate condition reduces to a first-order evolution system of ODEs in the radial variable $u$, with two constraints on the initial data (Section \ref{part ii:subsubsec:ray-initial-data}). At each sufficiently large scale $R$, by suitably choosing initial data based on $\check g$ on one fiber to satisfy these constraints, we obtain an $\mathcal N$-invariant Ricci-flat metric $g_{R,\mathrm{inv}}$ approximating $g$ at this scale $R$ (Proposition \ref{part ii:prop:ray-annular-model}). The faster than polynomial decay of the approximation error allows us to solve the evolution system backwards from $R$ to sufficiently large $R_0$, while keeping $g_{R,\mathrm{inv}}$ close to $g$ at all intermediate scales. Letting $R\to\infty$, we obtain a unique $\mathcal N$-invariant Ricci-flat metric $g_0$ approximating $g$ on the end with error decaying faster than any polynomial rate (Theorem \ref{part ii:thm:ray-stabilization}). By the classification of invariant Ricci-flat metrics, $g_0$ is either a flat cylinder, a Kasner metric, or a Bianchi II metric.

\

\noindent $\bullet$  {\bf  Codimension-two.} For codimension-two collapse, after passing to a finite cover $\widehat E$ of the end, the asymptotic cone is either $C(S_L^1)$ or the Euclidean half-plane. In the former case, the strategy is similar to that for codimension-three collapse. We first construct global harmonic coordinates and obtain a canonical affine $T^2$-bundle structure on $\widehat E$ over a cylinder parametrized by the radial harmonic function $u$ and the angular harmonic function $\Theta$ (Proposition \ref{part ii:prop:two-dimensional-coordinates}). As one might expect from the two-dimensional asymptotic cone, the radial harmonic function $u$ has logarithmic growth. As before, we average $g$ along the collapsing torus fibers and prove that the difference between $g$ and its average $\check g$ decays faster than any polynomial rate.

As for the asymptotic model, we first determine the base and fiber metrics of it. For this purpose, we further average the base and fiber metrics of $\check g$ over the angular variable $\Theta$. The resulting metrics depend only on $u$. We can again use the equation for Ricci-flat metrics with three-dimensional symmetry  to determine a radial Ricci-flat metric approximating the base and fiber metrics of $\check g$ (Proposition \ref{part ii:prop:two-dimensional-radial-geometric-model}). It then remains to determine the mixed terms between the base and fiber directions, which are given by the torus connection of $\check g$. Since the curvature of this connection decays faster than any polynomial rate, we can approximate it by a flat connection. By a suitable translation on torus fiber corresponding to this flat connection, we then obtain the $\ALG$ or $\ALG^*$ model (Section \ref{part ii:subsec:two-dimensional-sharper-rates}). In the half-plane case, we use parallel transport along a rotational axis to determine the flat screw model $\AF_\beta$ with $\beta$ irrational (Section \ref{part ii:subsec:two-dimensional-half-plane}).

\

\noindent $\bullet$ \textbf{Codimension-one.} In this case, after passing to a finite cover $\widehat E$ of the end, we have a principal circle bundle over $\R^3$ outside a compact set. We use the refined Kato inequality and the maximum principle to improve the curvature decay to $|\Rm_g|=O(r^{-3+\varepsilon})$ for every $\varepsilon>0$. We then average $g$ along the circle fibers and denote the resulting invariant metric by $\check g$. The invariant metric $\check g$ is almost Ricci-flat with a decaying error.  Using the Killing field equation for the generator of the circle action under $\check g$, we prove that the lengths of the circle fibers converge to a positive constant and obtain a decay estimate for the curvature of the connection for the circle bundle. Then we further construct harmonic coordinates for a suitably chosen conformal rescaling of the base metric. The choice of conformal change is natural based on similarity to the Gibbons-Hawking ansatz. In these harmonic coordinates, the Ricci curvature of $\check g$ give an elliptic system for the conformally rescaled base metric, the logarithm of the fiber length and a twist potential determined by the Killing field, up to rapidly decaying errors. Using this system, we improve the decay estimates for the base metric, the fiber length and the curvature of the connection (Proposition \ref{part ii:prop:three-dimensional-endpoint}). Depending on whether the Euler number of the circle bundle is zero or nonzero, we obtain an $\AF_0$ or $\ALF$ model on $\widehat E$, respectively (Theorem \ref{part ii:thm:three-dimensional-main}).

\subsection{Recent developments in gravitational instantons}
\label{part i:subsec:history-and-ai}

We summarize a brief history and recent developments in classifying gravitational instantons.

The study of gravitational instantons has a long history and has particularly rapid developments since 2010.  The classification program of gravitational instantons has several stages.

At the earliest stage, most works focus on the gravitational instantons with special holonomy, namely the spaces admit hyperk\"ahler structure. In this special case,  the initial breakthrough is due to Chen-Chen \cite{ChenChenI}, which builds upon ideas from earlier work of Minerbe \cite{Minerbe2010}. 

Both of these two pieces of work need an additonal assumption $|\Rm| = O(r^{-2 - \delta})$ for some $\delta > 0$. The classification in \cite{ChenChenI} under this additional assumption and hyperka\"ahler condition provides a more restrictive list: ALE, ALF, ALG, and ALH. The proof mainly studies the behavior of short geodesic loops and the holonomy at infinity using ODE comparison. Later Chen-Li \cite{ChenLiAF}  studied general Ricci-flat metris with faster-than-quadratic curvature decay and holonomy control,  and obtained a generalized classification result. 
In 2021, the second named author and his collaborator Song Sun managed to remove the assumption of faster-than-quadratic curvature decay and classify all gravitational instantons in the hyperk\"ahler setting in their joint work \cite{SunZhang}. The full class becomes: ALE, ALF, ALG, ALH, ALG$^*$ and ALH$^*$. A crucial observation in this work is that hyperk\"ahler structure and the curvature decay $|\Rm| = O(r^{-2})$ are essentially used   to provide a {\it refined decaying rate} $O(r^{-\delta})$ of the diameter of the collapsing fiber at large scales, noting that this rate is only $o(1)$ a prior.  
Based on this refinement, the authors established a new strategy for classifying gravitational instantons. Briefly speaking, using the diameter decaying rate $O(r^{-\delta})$, one can produce a metric $g^{\dag}$ that is invariant along the collapsing fibers and stays sufficiently close to the original metric $g$.
Then by carrying out weighted analysis and applying PDE tools on noncompact manifolds, the invariant metric $g^{\dag}$ can be further deformed to a hyperk\"ahler metric $g^{\dag}$ that is also invariant along the collapsing fibers. Finally, the classfication of the end geometry is reduced to classifying invariant hyperk\"ahler metrics, which becomes dramatically simpler. This new approach has become influential in understanding collapsing geometry in various settings, including the authors' current work.

After completing the work \cite{SunZhang}, the authors continued to study complete Ricci-flat $4$-manifolds in full generality, without assuming special holonomy or complex structure. A particular intriguing problem 
is to establish a relation between the $L^2$-curvature energy and global topology of a gravitational instanton. For this, the authors proposed the {\it Energy Finiteness Conjecture} in \cite[Conjecture 7.7]{SunZhang}. The authors' designed an effective strategy to solving this conjecture and have been working in this direction for years. The main program is to establish a complete classification of the asymptotic ends for all gravitational instantons in full generality. Song Sun and the second named author obtained several classification results by posing slightly stronger curvature decay condition and sharpening the aforementioned techniques that were developed by themselves and used previously in the hyperk\"ahler setting. 
However, the authors identified  essentially new issue in the general Ricci flat setting, especially when the collapsed limit has a boundary, for example the half plane $\mathbb{H}$. Completely understanding asymptotic geometry needs systematic studies
in several further stages.

Towards further developments, in the Hermitian non-K\"ahler setting, clean classification results and substantial progress are obtained by the first named author of the current paper. More importantly, in this broader class, the author identified more asymptotic structures outside the six classes obtained by \cite{SunZhang} in the hyperk\"ahler setting. In particular, the new list in \cite{LiConformallyKahler} includes the aforementioned half-plane asympotic cones, which does not occur in the context of hyperk\"ahler gravitational instantons. It was first observed by \cite{AksteinerAndersson} that a particular Ricci-flat metric, known as Chen-Teo metric \cite{ChenTeoAF}, is a Hermitian non-K\"ahler gravitational instanton. This observation prompted further work on Hermitian non-K\"ahler gravitational instantons, including the classification of the toric ALF and AF cases by Biquard and Gauduchon \cite{BiquardGauduchon} by establishing relations to complex geometry. It was then proved by the first named author in \cite{LiConformallyKahler,LiRicciFlatALE} that in the Hermitian non-K\"ahler setting there are essentially only Taub-bolt metrics, Taub-NUT metric and Eguchi-Hanson metric with reserved orientation, Kerr metrics, and Chen-Teo metrics. The deformation of Hermitian non-K\"ahler gravitational instantons are further studied by \cite{BiquardGauduchonLeBrun,AnderssonAranedaRigidity}.

The half-plane also appears in the work of the first author with Song Sun on conical asymptotically flat four-manifolds \cite{LiSun}. They proved a conjecture of Petrunin and Tuschmann by showing that a simply connected end with $|\Rm|=o(r^{-2})$ cannot have the Euclidean half-plane as its unique asymptotic cone. Their analysis of the circle stabilizers along the two boundary rays also plays a role in our treatment of codimension-two collapse. In the same paper, they asked whether every gravitational instanton is conical, a question answered affirmatively by Theorem \ref{part i:thm:unique-asymptotic-cone}. In subsequent work \cite{LiSunHarmonicMaps}, they used harmonic maps to construct $\mathrm{AF}_\beta$ gravitational instantons on infinitely many distinct smooth four-manifolds for each $\beta\in(0,1)$. For irrational $\beta$, these examples all have the Euclidean half-plane as their asymptotic cone, while their second Betti numbers can be arbitrarily large.

Based upon these new developments in gravitational instantons and collapsing geometry, the authors of the current paper decided to complete the program of classifying gravitaitional instantons in full generality. By the spring of 2026, we managed to identify all possible model geometries. 
Moreover, under a slightly stronger assumptions on the curvature decay and asymptotic cones, we obtained that gravitational instantons are  asymptotic to these geometric models at a polynomial rate. Especially when the asymptotic cone is the half-plane, we established a new framework to describe the asymptotic geometry.
By the end of the summer of 2026, we had assembled most parts of the whole package.

\bigskip

\centerline{\bf The use of AI.}

\medskip

In the fall of 2026, with the help of AI, we resolved the remaining cases and completed the classification. We describe here how we used AI and which ideas it contributed to the proof.

Our program of classifying   asymptotic geometries of gravitational instantons in fact began with the questions treated in Part \ref{part ii:part:asymptotic-geometry}, where the essential ideas are formed by the authors before AI time. By the spring of 2026, we had worked out most of the proof that a gravitational instanton admits an asymptotic model at infinity under the assumption that its asymptotic cone is unique and is a metric cone. At that stage, we had made only partial progress on proving uniqueness of the asymptotic cone itself.

\medskip

Consider the one-dimensional case. If one asymptotic cone is one-dimensional, there is a sequence of scales tending to infinity along which the rescaled geometry is close to an interval. In the spirit of \cite{CFG,SunZhang}, one expects that the geometry at each of these scales to be well approximated on local covers by a Ricci-flat metric with a three-dimensional group of symmetries, which would be solutions to ODEs. Our initial idea was to use the geometry at two such scales to prescribe boundary data for elliptic equations and thereby construct canonical coordinates on the region between them. This led to the construction of the harmonic radial function and the canonical one-forms in Section \ref{part i:sec:one-dimensional-asymptotic-cones}, which turns out to be very useful in Part \ref{part ii:part:asymptotic-geometry}. The approach worked when we could control the topology of the intervening region, for example when a finite cover was diffeomorphic to the product of an interval with a three-torus or a Heisenberg nilmanifold. If, in addition, the geometry remained sufficiently close to an interval at each intermediate scale, we could propagate the collapse across the entire region. We expected this propagation from the Kasner and Bianchi II model geometries we had in mind at the time, since in all but the flat Kasner case the collapsing even improves as the scale increases. The difficulty was that the geometry at the two chosen scales gave us no such control a priori. 

In early fall, AI suggested a stopping argument to overcome this difficulty. As explained in Section \ref{part i:subsec:outline}, the idea is to start at a sufficiently collapsed scale and consider the first larger scale at which the collapsing weakens to a prescribed threshold. Up to that scale, the collapsing is still strong enough to construct the fibration and apply the averaging scheme of Cheeger--Fukaya--Gromov \cite{CFG}. This gives us the control we need throughout the intervening region, and the propagation estimate then shows that the collapsing cannot reach the threshold (Section~\ref{part i:subsec:one-dimensional-closure}).

\medskip

We then sought to extend the stopping argument to the two-dimensional case. The first difficulty was to decide how to measure the collapsing. In the one-dimensional case,  the diameter of the metric sphere of radius $r$ is a natural choice, since we expect it to be $o(r)$. In the two-dimensional case, the authors had the idea to measure how close the geometry at each scale was to being two-dimensional. Through discussions with AI, we discovered the quantity $\mathfrak D(R)$, which measures, in the Gromov--Hausdorff sense, how close a fixed ball of radius $R$ is to the corresponding balls in the set of all two-dimensional asymptotic cones of $M$ (Section \ref{part i:subsec:two-dimensional-geometry}). This choice of $\mathfrak D(R)$ is of course very natural. With this quantity in hand, it is not hard to generalize the stopping argument in one-dimension, where here in two-dimension we just stop at a threshold for $\mathfrak D$. 

We then asked AI how to propagate the collapsing across scales in the two-dimensional case. To our surprise, AI found that the Gau{\ss}--Bonnet theorem on the quotient, together with a few analytic estimates, sufficed to prove propagation, without a detailed understanding of the model geometries. One difficulty is that a two-dimensional asymptotic cone may have boundary, as in the examples of gravitational instantons with half-plane asymptotic cones \cite{LiSun,LiSunHarmonicMaps}. AI observed that across a range of scales meeting a rotational axis, the collapsing propagates with at most a fixed multiplicative loss. Over a sufficiently long interval of locally free scales, the collapsing actually improves enough to absorb this loss (Sections~\ref{part i:subsec:two-dimensional-finite-estimates}--\ref{part i:subsec:two-dimensional-dimension-propagation}). This yet agrees with our earlier understanding of gravitational instantons. In the presence of a rotational boundary, the $\AF_\beta$ models with irrational $\beta$ show that no polynomial rate of improvement in the collapsing holds in general. In the absence of boundary, the collapsing in the $\ALG$ and $\ALG^*$ models does improve at a polynomial rate. The propagation is then enough to conclude all asymptotic cones are two-dimensional.

The remaining question in the two-dimensional case was how to show that every blow-down is a metric cone. The key observation came from the second author and grew out of his earlier work with Song Sun \cite{SunZhang}. The idea was to  \emph{first prove flatness} then use it to establish conicality. AI then observed that finiteness of the energy could be used to prove the required flatness, which allowed us to complete the two-dimensional case (Sections~\ref{part i:subsec:two-dimensional-uniq-free}--\ref{part i:subsec:two-dimensional-uniq-rotation}).

\medskip

We then turned to the three-dimensional case. At this stage, we knew that if one asymptotic cone is three-dimensional, then all of them are. Following the idea in \cite{SunZhang}, we again sought to prove flatness first and then establish conicality. For each sufficiently small ball away from the base point of a blow-down, the universal covers of the corresponding balls in the rescaled manifolds are noncollapsed and admit a four-dimensional Ricci-flat limit. Before AI became involved, we had observed in our work on Part \ref{part ii:part:asymptotic-geometry} that, under the assumption that the asymptotic cone is a unique three-dimensional metric cone, these local limit metrics could be patched together to give a Ricci-flat metric on a line bundle over the punctured cone. Under this assumption, we were able to show that the cone is Ricci-flat hence flat away from its vertex and that each local Ricci-flat limit splits off a line, which even holds in higher dimensional codimension-one situation. AI then extended the patching idea to arbitrary three-dimensional blow-downs and used the classical transgression formula for the Euler form to prove flatness away from the base point (Sections~\ref{part i:subsec:three-dimensional-periods}--\ref{part i:subsec:three-dimensional-cw}). A volume comparison argument then gives conicality, and the connectedness of the family of blow-downs gives uniqueness (Section~\ref{part i:subsec:three-dimensional-conicality}).

\bigskip

We now explain how AI was involved in Part \ref{part ii:part:asymptotic-geometry}. We had developed the main strategy before we began using AI, while AI worked out the technical details of the proof, which of course is very significant part of the program. It is relatively straightforward to identify the possible models by considering Ricci-flat metrics with symmetries. Among these, the Bianchi II family is less well known, and we learned about it from \cite{Lott,DunajskiTod}. We had long recognized that, assuming the asymptotic cone is unique and is a metric cone, the main difficulty would be to find a global gauge on the end in which to compare the Ricci-flat metric $g$ with the model metrics. As mentioned in the outline of the proof of the uniqueness of one-dimensional asymptotic cones, we had the idea of constructing such a gauge using canonical one-forms and a radial harmonic function. Before involving AI, we had also planned to construct a global coframe by exhausting a finite cover of the end by compact annuli, solving boundary value problems on each annulus and passing to a limit as the outer radius tends to infinity. We use this construction in the cases of one-dimensional and two-dimensional asymptotic cones, with the exception of the half-plane case.

As for identifying the asymptotic model and decay rates, before AI era, our original plan was to use a blow-up argument in the spirit of \cite{Simon1983,CheegerTian1994}, which is standard in the study of geometric analysis. Once the global gauge was fixed, we would choose at each scale a model metric as close as possible to $g$ on the corresponding annulus. By blowing up the difference between the two metrics, we expected to obtain a solution of the linearized Ricci-flat equation in the limit. A three-annulus argument would then give a definite rate of decay for the difference, which in turn would imply that the model metrics chosen at successive scales converge to a single model metric on the end. We expected the optimal rate of decay to be determined by the first decaying mode of the linearized equation. One also needs to blow up at different scales in the multi-scale collapsing situations, like Kasner or Bianch II cases. This approach turns out to be successful and we had worked out several cases. 
However, after the involvement of AI, it suggested a substantial simplification of this argument. Since the Ricci-flat equation for metrics with three-dimensional symmetry reduces to a system of evolution ODEs, AI suggested solving this system backwards from an arbitrarily large scale $R$. In the case of codimension-three collapse, we obtain the initial data at scale $R$ by slightly adjusting those of the fiberwise average of $g$ to satisfy the constraint equations. We then prove that the solution exists backwards all the way to a fixed large scale $R_0$ independent of $R$. Passing to a limit as $R\to\infty$ gives the desired Ricci-flat model metric. In the circular case of codimension-two collapse, we further average the base and fiber metrics over the angular variable and integrate the resulting equations to determine their asymptotics as we described before.

Our treatment of codimension-one collapse and the half-plane case of codimension-two collapse is largely based on drafts we wrote before we began using AI. AI subsequently improved both arguments. In the codimension-one case, we had already written a draft following essentially the same approach as in the present paper. In the half-plane case, we had the idea of comparing the metric at each scale with a Euclidean skew quotient after passing to a noncollapsed finite cover. Under the additional assumption of faster than quadratic curvature decay, we had already proved that the metric is asymptotic to an $\AF_\beta$ model at rate $O(r^{-1})$. The faster than quadratic curvature decay can then be provided by the refined Kato inequality and maximum principle. However AI suggested a simpler way based on the authors' draft to determine the limiting screw motion by studying parallel transport along a curve on one of the rotational axes and around the circle orbits through its points, which is the current strategy adopted in this paper.

\bigskip

We finally describe the role of AI in Part III. We had long recognized that the main difficulty in proving Corollaries \ref{part i:cor:exotic-R4} and \ref{part i:cor:compactification} was to understand the geometry at infinity. The first author had previously obtained a much weaker version of Corollary \ref{part i:cor:exotic-R4}. With the classification of asymptotic geometries established in this paper, both corollaries now follow readily. We had also anticipated the remaining results in Part III, and AI worked out their proofs.

\bigskip

Near the end of November,
while we were preparing this manuscript, Daniele Semola informed us that he, Alessandro Cucinotta, and Erik Hupp were also working on the Energy Finiteness Conjecture. They discovered an AI assisted proof of the indication from energy finiteness to topological finiteness. Shortly before their initial contact with us, Tristan Ozuch had posted a proof of the converse implication \cite{Ozuch-finite-energy}; see also  Appendix \ref{app:energy} of our paper for a short proof.  
Semola also mentioned that they had obtained topological compactification of gravitational instantons. In this initial exchange, Semola also invited us to collaborate on their project. In fact, they sent this invitation before learning of our ongoing work on the classification of gravitational instantons.
    In our email response, we explained our goal in this direction and informed that we had completed the classification of asymptotic ends of gravitational instantons. So we decided to proceed separately. At that stage, we were finalizing the manuscript and improving the presentation.

\subsection{Acknowlegements}

    The two authors are grateful to Song Sun for many insightful discussions. Their appreciation also goes to Professor Wilderich Tuschmann, and their discussions on the asymptotically flat manifolds stimulated many crucial ideas of the current paper. The second named author (RZ) also  thanks Professor Song Sun for earlier collaboration and initial discussions in this project. As mentioned in Section \ref{part i:subsec:history-and-ai}, they already jointly obtained several classification results before Song Sun passed this project to the current two authors of this paper.  RZ sincerely thanks Professor Jeff Cheeger, Professor Yu Li, and Professor Xiaochun Rong for numerous discussions on collapsing geometry, which is very helpful in the preparation of this paper.  In addition, RZ  thanks Dr. Xin Qian and Professor Shouhei Honda for communications on the structure of collapsing spaces and RCD spaces.  RZ is also deeply indebted to Professor Mark Haskins for his long-term interests and support in this area. In fact, their communications always encourage further progress of the work. The first named author (ML) thanks Professors Claude LeBrun, Marcus Khuri, Song Sun, and Jeff Viaclovsky for many helpful discussions on Einstein manifolds and for their longstanding support. ML's joint work with Song Sun \cite{LiSun}, which is closely related to the present paper, grew out of a conjecture of Anton Petrunin and Wilderich Tuschmann on the half-plane as an asymptotic cone. ML thanks Professor Petrunin for his interest in the resolution.

    A large part of this project is done during the programs \emph{Geometry and Convergence in Mathematical General Relativity} (Fall 2025) and \emph{Einstein 4-Manifolds and Gravitational Instantons} (Winter 2026) at the Simons Center for Geometry and Physics. They continued this work during visits to IASM at Zhejiang University in the Winter 2026 and to the IMS at ShanghaiTech in Summer 2026. The authors are grateful to all three institutions for their warm hospitality. During the prepartion of this paper, RZ is partially supported by NSF Grants DMS-2304818 and DMS-2550348.

\ 

\noindent\textbf{Notations and Conventions}

\begin{itemize}
    \item Throughout the paper, $(M,g)$ refers to a gravitational instanton unless specified otherwise. The point $p$ always refers to a fixed base point in $M$ and $r=d_g(p,\cdot)$ denotes the distance to $p$. We write $g_R=R^{-2}g$ and $A_g(a,b)=\{a<r<b\}$, where we might omit the subscript $g$ when it is clear from the context.
    \item For positive quantities, $a\sim b$ means $C^{-1}b\le a\le Cb$ for a uniform constant $C\ge1$. For positive quadratic forms the same notation denotes these inequalities as quadratic forms.
    \item We write $\dd V_g$ for the volume form of a Riemannian metric $g$ and $\dd \mu$ as the induced volume form on submanifolds.
    \item We let $\mathcal C(M)$ denote the set of pointed isometry classes of all asymptotic cones of $M$. Elements of $\mathcal C(M)$ are denoted by $(X,d_X,o)$.
\end{itemize}

\ 

\renewcommand{\thepart}{\Roman{part}}
\part{Existence and uniqueness of the asymptotic cone}\label{part i:part:asymptotic-cones}

\section{One-dimensional asymptotic cones}\label{part i:sec:one-dimensional-asymptotic-cones}

We first consider the case where one asymptotic cone has dimension one. We will prove the following theorem in this section.

\begin{theorem}\label{part i:thm:one-dimensional-main}
If one asymptotic cone of $(M,g,p)$ has dimension one, then the asymptotic cone is a unique one-dimensional metric cone. It is either $\R$ or $[0,\infty)$, based at $0$. In the line case there is an isometric splitting
$$(M,g)=\R\times(F^3,h),$$
where $(F,h)$ is compact and flat.
\end{theorem}

It is known that any one-dimensional Ricci limit space is isometric to either $\dR$ or $\dR_+$; see 
\cite{Honda-1d-Ricci-limits}.
Note that the base point of the ray case is not initially known to be its endpoint.

To prove the main theorem in this section, given a point $p \in M$, we let $r (x) \equiv d_g (x, p)$, and let 
\begin{equation}\label{part i:eq:one-dimensional-intro-width}
 W(R) \equiv \frac1R\sup_{R/2\leq s\leq2R}\diam_M S_s(p),
\end{equation}
where $S_s (p)$ is a metric sphere, and 
$\diam_M$ is the \emph{extrinsic diameter} measured under the metric $g$.  The main technical result of this section is the following quantitative estimate for the width. In other words, if the width is sufficiently small at one large scale, then it remains controlled by its value at that scale at all larger scales. This estimate is the main ingredient in the proof of Theorem \ref{part i:thm:one-dimensional-main}.

\begin{theorem}\label{part i:thm:one-dimensional-quantitative}
There are $\varepsilon_*>0$, $C<\infty$ and $R_*<\infty$ such that
\begin{equation}\label{part i:eq:one-dimensional-intro-propagation}
R\geq R_*,\quad W(R)\leq\varepsilon_*
\quad\Longrightarrow\quad
\sup_{S\geq R}W(S)\leq C \cdot W(R).
\end{equation}
\end{theorem}

Before we start, we collect an elementary result here.

\begin{lemma}\label{part i:lem:prelim-derivatives}
For every $k\ge0$, a gravitational instanton $(M,g)$ satisfies
\begin{equation}\label{part i:eq:curvature-derivative-control}
|\nabla^k\Rm_g|\le C_k(1+r)^{-2-k}.    
\end{equation}
\end{lemma}

\begin{proof}
We fix a base point $p\in M$. For any sequence of points $p_i\in M$ that diverges to infinity, consider the scale-down $(M,R_i^{-2}g,p)$, where $R_i=r(p_i)$. After passing to subsequence, there is an asymptotic cone $(M,R_i^{-2}g,p)\to (X,d_X,o)$. For sufficiently small $\varepsilon$, the ball $B_i$ that has radius $\varepsilon$ centered at $p_i$ is converging to the ball $B_\infty$ with radius $\varepsilon$ centered at $p_\infty$, which is the limit of $p_i$. Since $(B_i,R_i^{-2}g)$ has uniformly bounded curvature, by \cite{CFG}, its universal cover $\widetilde B_i$ with the pullback metric is noncollapsed. By the regularity of Einstein metrics, we have its universal cover converges smoothly to a limit Ricci-flat metric. This holds for any sequence of $p_i$ and any subsequence, therefore by a contradiction argument we get \eqref{part i:eq:curvature-derivative-control}.
\end{proof}

\subsection{The fibration and affine structures}\label{part i:subsec:one-dimensional-geometry}

In Section \ref{part i:subsec:one-dimensional-geometry} we construct fibrations with affine structures when the scales are suitably collapsed to an interval. This is essentially due to Cheeger--Fukaya--Gromov \cite{CFG}.

\subsubsection{Construction of fibrations and affine structures}
\label{part i:subsubsec:construction-of-fibrations}

For a smooth submanifold, we write $\diam$ for its diameter with respect to the induced Riemannian metric. In Section \ref{part i:subsubsec:construction-of-fibrations}, we first construct a regularized distance function, then construct a fibration structure across a range of scales, provided the geometry is sufficiently collapsed to interval in each of these scales. We  consider a gravitational instanton $(M,g)$ and fix constants $\vartheta\in(0,1/20),R_0\gg1$.

\begin{lemma}\label{part i:lem:construction-of-smoothed-distance-function}
    For any small constant $a>0$,  the distance function $r$ has a smooth regularization $\rho$ on $\{r>R_0\}$ such that for each $k \in \dZ_+$,
        \begin{align}|\rho-r|\leq a\rho \quad \text{and} \quad |\nabla^k\rho|\leq C_{k,a} r^{1-k}.
        \end{align}     
\end{lemma}
We denote the fibers of the regularized distance function $\rho$ by $\Sigma_s=\rho^{-1}(s)$.
\begin{proof}
    Let $r=d_g(p,\cdot)$. On an end that is sufficiently far out, the curvature estimate of Lemma \ref{part i:lem:prelim-derivatives} gives
\begin{equation}\label{part i:eq:one-dimensional-geo-curvature-derivatives}
    |\nabla^k\Rm_g|\leq C_k r^{-2-k},\qquad k\geq0.
\end{equation}
For each $x$ with $r(x)>R_0$ we use a scale $R$ comparable to $r(x)$, say $r(x)/3<R<3r(x)$. We choose $\ell>0$ small. On $B_g(x,4\ell R)$, the distance to the base point $p$ is comparable to $R$, so \eqref{part i:eq:one-dimensional-geo-curvature-derivatives} gives uniform curvature bounds of every order after rescaling by $R^{-2}$. The Jacobi equation then shows that $\exp_x$ is nonsingular on the tangent ball of radius $4\ell R$ and gives uniform bounds for the rescaled pullback metric and its derivatives in normal coordinates. Taking $\ell$ smaller if necessary, the ball of radius $2\ell R$ in this lift is geodesically convex.

 We then fix a smooth nonnegative cutoff $\chi$ on $[0,\infty)$ that is constant and positive near $0$ and supported in $[0,1)$. For $0<a<\ell/4$, we define the average of $r$ at scale $aR$ as
\begin{equation}\label{part i:eq:one-dimensional-geo-smoothing}
    \begin{aligned}
        F(x,R)&=\frac{1}{Z(x,R)}\int_{T_xM}\chi\left(\frac{|v|}{aR}\right)r(\exp_xv)J_x(v)\dd v,\\
        Z(x,R)&=\int_{T_xM}\chi\left(\frac{|v|}{aR}\right)J_x(v)\dd v.
    \end{aligned}
\end{equation}
Here $\dd v$ is the Euclidean volume measure induced by $g_x$, and $J_x(v)\dd v$ is the volume measure of $\exp_x^*g$. Since $r$ is $1$-Lipschitz and the averaging kernel we used above is supported on $|v|<aR$, we have $|F(x,R)-r(x)|\leq aR$.

We then prove that the function $F$ is smooth in $x$. To see this, fix a center $x_0$ and work on its exponential lift with projection $\pi=\exp_{x_0}$ and metric $\widehat g=\pi^*g$. For $x$ near $x_0$, we let $\widehat x$ be the lift of $x$ near the origin. The ball $B_{aR}(\widehat{x})$ lies in the convex part of this fixed lift, so we have
$$
    F(x,R)=\int K(\widehat x,z,R)(r\circ\pi)(z)\dd V_{\widehat g}(z),\qquad
    K(\widehat x,z,R)=\frac{1}{Z(x,R)}\chi\left(\frac{d_{\widehat g}(\widehat x,z)}{aR}\right).
$$
The kernel $K$ is smooth in $\widehat x$ and $R$. The normalizing integral $Z(x,R)$ is comparable to $(aR)^4$. In coordinates rescaled by $aR$, the metric bounds give a factor $(aR)^{-1}$ for each derivative of the cutoff in the center. At a fixed center each $R$-derivative contributes a factor $R^{-1}$. Applying the same bounds to the normalizing integral gives
\begin{equation}\label{part i:eq:one-dimensional-geo-kernel-estimate}
    \int\left|\nabla_{\widehat x}^k\partial_R^jK(\widehat x,z,R)\right|\dd V_{\widehat g}(z)\leq C_{k,j}(aR)^{-k}R^{-j}.
\end{equation}
Since $K$ has integral one, each derivative of positive order $\nabla_{\widehat x}^k\partial_R^jK$ has integral zero. When differentiating $F$, we may therefore subtract $(r\circ\pi)(\widehat x)$ from $(r\circ\pi)(z)$. The difference is at most $aR$ on the support of $K$, so
\begin{equation}\label{part i:eq:one-dimensional-geo-smoothing-derivatives}
    |\nabla_x^k\partial_R^jF(x,R)|\leq C_{k,j}(aR)^{1-k}R^{-j},\qquad k+j\geq1.
\end{equation}
The constants are uniform for $0<a<\ell/4$. In particular, for every sufficiently small $a$,
\begin{equation}\label{part i:eq:one-dimensional-geo-scale-derivative}
    |\partial_RF(x,R)|\leq Ca\leq\tfrac14.
\end{equation}

Following the implicit regularization of Lieberman \cite{Lieberman1985}, we choose the scale at $x$ by solving
\begin{equation}\label{part i:eq:one-dimensional-geo-implicit-radius}
    F(x,\rho(x))=\rho(x).
\end{equation}
Indeed, $|F(x,R)-r(x)|\leq aR$ implies that $R-F(x,R)$ is nonpositive at $R=r(x)/(1+a)$ and nonnegative at $R=r(x)/(1-a)$. By \eqref{part i:eq:one-dimensional-geo-scale-derivative} its derivative in $R$ is at least $3/4$. Hence there is a unique solution, and the implicit function theorem gives a smooth function $\rho$ on the whole region $\{r>R_0\}$. Substituting $R=\rho(x)$ into the estimate for the average gives
\begin{equation}\label{part i:eq:one-dimensional-geo-radius-location}
    |\rho(x)-r(x)|\leq a\rho(x),\qquad \frac{r(x)}{1+a}\leq\rho(x)\leq\frac{r(x)}{1-a}.
\end{equation}
Differentiating \eqref{part i:eq:one-dimensional-geo-implicit-radius} gives
$$
    \nabla\rho(x)=\frac{\nabla_xF(x,\rho(x))}{1-\partial_RF(x,\rho(x))}.
$$
For higher order estimates, by \eqref{part i:eq:one-dimensional-geo-smoothing-derivatives} and $\rho\sim r$, we have that $|\nabla^k\rho|\leq C_{k,a}r^{1-k}$ for every $k\geq1$. 
\end{proof}

Next, we will work under the following assumption. Suppose that there are constants $B\geq4A\gg1$ and that, for some small constant $\varepsilon > 0$,
\begin{equation}\label{part i:eq:one-dimensional-geo-width}
    \diam_M S_s\leq\varepsilon s\qquad(A\leq s\leq B).
\end{equation}

\begin{proposition}\label{part i:prop:one-dimensional-geometry}
There are constants $\varepsilon_0>0$ and $d_0\in\mathbb N$ such that the following holds. Assume  \eqref{part i:eq:one-dimensional-geo-width} for some $A,B$ and $\varepsilon<\varepsilon_0$. Let
\begin{equation}\label{part i:eq:s_+ and s_-}
    s_-=(1+2\vartheta)A,\qquad s_+=(1-2\vartheta)B,\qquad \Omega=\rho^{-1}([s_-,s_+]).
\end{equation}
Then the restriction $\rho:\Omega\to[s_-,s_+]$ is a fibration with the following properties.
\begin{enumerate}
\item The domain $\Omega\subset M$ contains $\{(1+3\vartheta)A\leq r\leq(1-3\vartheta)B\}$ and its boundary fibers $\Sigma_{s_\pm}$ satisfy
\begin{equation}\label{part i:eq:one-dimensional-geo-boundary-location}
\Sigma_{s_-}\subset\{(1+\vartheta)A<r<(1+3\vartheta)A\},\qquad
\Sigma_{s_+}\subset\{(1-3\vartheta)B<r<(1-\vartheta)B\}.
\end{equation}
\item The map $\rho:\Omega\to[s_-,s_+]$ is a proper smooth submersion with connected fibers, defined on a neighborhood of $\Omega$. There is no critical point for $\rho$.
\item The fibers of $\rho$ are compact infranil three-manifolds. The fibers have the same diffeomorphism type, and there is a finite covering $\widehat\Omega\to\Omega$ of degree at most $d_0$ for which $\widehat\Omega$ is a product of an interval and either $\T^3$ or a Heisenberg nilmanifold. 
\item The function $\rho$, its level sets, and $\mathfrak N:=|\dd \rho|^{-1}$ satisfy
\begin{equation}\label{part i:eq:one-dimensional-geo-radial-estimates}
\begin{aligned}
C^{-1}r\leq\rho\leq Cr,\qquad &c\leq|\dd \rho|\leq C,\qquad |\nabla^k\rho|\leq C_k r^{1-k},\\
|\nabla^k\mathfrak N|\leq C_k r^{-k},\qquad &|\nabla^k\II|\leq C_k r^{-1-k},\qquad \diam \Sigma_s\leq C\diam_M S_s.
\end{aligned}
\end{equation}
Here $\II$ refers to the second fundamental form with normal vector pointing toward the end. We identify the fibers by the flow of $\nabla\rho/|\nabla\rho|^2$ and use $s=\rho$ as the radial coordinate. Writing $\mathsf{g}_s$ for the induced metric on $\Sigma_s$ pulled back to a fixed reference fiber, we have
\begin{equation}\label{part i:eq:one-dimensional-geo-first-variation}
g=\mathfrak N^2\dd s^2+\mathsf{g}_s,
\qquad
|\partial_s\mathsf{g}_s|_{\mathsf{g}_s}+|\partial_s\log \mathfrak N|\leq C/s.
\end{equation}
\item The fibration $\rho$ lifts to the cover $\widehat\rho:\widehat\Omega\to[s_-,s_+]$. The fibers $\widehat\Sigma_s$ carry flat connections $\nabla^{\mathrm{Aff}}_s$ with parallel torsion, depending smoothly on $s$ and preserved by the deck transformations of $\pi$. There is a smooth trivialization
$$
    \widehat\Omega \cong [s_-,s_+]\times(\Gamma\backslash N)
$$
whose restriction to each fiber is an affine diffeomorphism. Here $N$ is either $\mathbb R^3$ or the three-dimensional Heisenberg group $\mathcal{H}^3$, $\Gamma$ is a fixed lattice in $N$, and $\Gamma\backslash N$ carries the connection for which the left-invariant vector fields are parallel.
\end{enumerate}
\end{proposition}

We prove Proposition \ref{part i:prop:one-dimensional-geometry} in the rest of Section \ref{part i:subsubsec:construction-of-fibrations}.  For the rest of the proof choose $a<\vartheta/100$ sufficiently small and use the corresponding $\rho$ throughout. For (1), after we set \eqref{part i:eq:s_+ and s_-}, the levels $\Sigma_{s_-}$ and $\Sigma_{s_+}$ satisfy \eqref{part i:eq:one-dimensional-geo-boundary-location}, and $\Omega$ contains $\{(1+3\vartheta)A\leq r\leq(1-3\vartheta)B\}$. The larger closed region $(1-\vartheta/2)s_-\leq\rho\leq(1+\vartheta/2)s_+$ is compactly contained in $U=A_g((1+\vartheta/2)A,(1-\vartheta/2)B)$.

For (2), we first show that $|\dd\rho|\geq c$ on $U$. By the formula for $\nabla\rho$, it suffices to bound $|\nabla_xF(x,R)|$ from below for $r(x)/2<R<2r(x)$. Fix a unit-speed minimizing ray $\gamma$ from $p$ to infinity. We first estimate the derivative of $F(\gamma(t),R)$ in $t$ with $R$ held fixed. We write $x=\gamma(t)$ and $e=\dot\gamma(t)$, and lift $\gamma$ through the origin of the exponential lift at $x$. Let $\widehat z_\pm$ be the points of this lifted geodesic at distances $\pm\ell R$ from the origin. Since $r(\gamma(t\pm\ell R))=t\pm\ell R$, the triangle inequality gives
\begin{equation}\label{part i:eq:one-dimensional-geo-distance-barriers}
    t+\ell R-d_{\widehat g}(z,\widehat z_+)\leq(r\circ\exp_x)(z)\leq t-\ell R+d_{\widehat g}(z,\widehat z_-).
\end{equation}
The functions on left and right above both have value $t$ and differential $e^\sharp$ at the origin. Since $a<\ell/4$, the distance functions $d_{\widehat g}(\cdot,\widehat z_\pm)$ are smooth on $B_{\widehat g}(0,aR)$ and bounded below by $3\ell R/4$. The curvature bound and Hessian comparison thus give $|\nabla^2 d_{\widehat g}(\cdot,\widehat z_\pm)|\leq C/(\ell R)$ on this ball. From the Hessian bound on the functions on the left and right in \eqref{part i:eq:one-dimensional-geo-distance-barriers}, we obtain
$$
    r(\exp_xv)=t+\langle e,v\rangle+O\left(\frac{|v|^2}{\ell R}\right),\qquad |v|\leq aR.
$$
Since $J_x(v)=1+O(a^2)$ for $|v|\leq aR$, averaging the above expansion gives $F(\gamma(t),R)=t+O(a^2R)$. By \eqref{part i:eq:one-dimensional-geo-smoothing-derivatives}, we have $|\frac{\dd^2}{\dd t^2}F(\gamma(t),R)|\leq C/(aR)$. Hence we obtain
\begin{equation}\label{part i:eq:one-dimensional-geo-ray-derivative}
    \frac{\dd}{\dd t}F(\gamma(t),R)
    =\frac{F(\gamma(t+a^{3/2}R),R)-F(\gamma(t),R)}{a^{3/2}R}+O(\sqrt a)
    =1+O(\sqrt a)\geq\tfrac12
\end{equation}
for sufficiently small $a$.

Finally we use \eqref{part i:eq:one-dimensional-geo-width} to pass the derivative control of $F(\gamma(t),R)$ to $|\nabla_xF(x,R)|$ for an arbitrary $x\in U$, which proves (2). Since $x$ and $\gamma(r(x))$ belong to the same distance sphere,
\begin{equation}\label{part i:eq:one-dimensional-geo-ray-comparison}
    d_g(x,\gamma(r(x)))\leq\varepsilon r(x),\qquad A\leq r(x)\leq B.
\end{equation}
More generally, for $r(x),r(y)\in[A,B]$ comparable to $R$, the path between $\gamma(r(x))$ and $\gamma(r(y))$ gives
\begin{equation}\label{part i:eq:one-dimensional-geo-interval-distance}
    |r(x)-r(y)|\leq d_g(x,y)\leq |r(x)-r(y)|+C\varepsilon R.
\end{equation}
Along a minimizing segment from $x$ to $\gamma(r(x))$, the Hessian bound in \eqref{part i:eq:one-dimensional-geo-smoothing-derivatives} gives $|\nabla_x^2F|\leq C/(aR)$. By \eqref{part i:eq:one-dimensional-geo-ray-comparison}, the gradients at its endpoints therefore differ by, after parallel transport, at most $C\varepsilon/a$. Taking $\varepsilon_0$ sufficiently small for the fixed $a$, we obtain from \eqref{part i:eq:one-dimensional-geo-ray-derivative}
\begin{equation}\label{part i:eq:one-dimensional-geo-smoothing-gradient}
    c\leq|\nabla_xF(x,R)|\leq C,\qquad x\in U,\qquad r(x)/2<R<2r(x).
\end{equation}
The above bound at $R=\rho(x)$ together with \eqref{part i:eq:one-dimensional-geo-scale-derivative} give $c\leq|\dd\rho|\leq C$ on $U$. Every level in the larger closed region meets $\gamma$, since \eqref{part i:eq:one-dimensional-geo-radius-location} gives $\rho(\gamma((1-2a)s))<s<\rho(\gamma((1+2a)s))$. Thus $\rho:\Omega\to[s_-,s_+]$ is a proper smooth submersion. The vector field $\nabla\rho/|\nabla\rho|^2$ increases $\rho$ at unit speed, so its flow identifies the fibers throughout $\Omega$ and extends across both boundary levels to the larger region.

For (4), from the lower bound on $|\dd\rho|$ and the upper derivative bound for $\rho$ we obtain $|\nabla^k\mathfrak N|\leq C_k r^{-k}$ for $\mathfrak N=|\dd\rho|^{-1}$. With $\nu=\mathfrak N\nabla\rho$, the identity $\II=\mathfrak N\nabla^2\rho|_{T\Sigma_s\times T\Sigma_s}$ gives $|\nabla^k\II|\leq C_k r^{-1-k}$. One can then use the flow of $\nabla \rho/|\nabla\rho|^2$ to identify the level sets of $\rho$ and write
$$
    g=\mathfrak N^2\dd s^2+\mathsf{g}_s,\qquad \partial_s\mathsf{g}_s=2\mathfrak N\II,\qquad \partial_s\log\mathfrak N=\nu(\mathfrak N).
$$
Here $\partial_s=\mathfrak N\nu$ is orthogonal to the fibers. These identities give \eqref{part i:eq:one-dimensional-geo-first-variation}. We then prove the connectedness in (2) and the intrinsic diameter bound in (4). We fix $s\in[s_-,s_+]$ and project $\{|\rho-s|\leq\vartheta s/4\}$ onto $\Sigma_s$ along the flow, so in flow coordinates the projection is $P_s(t,z)=(s,z)$. Integrating $|\partial_t\mathsf{g}_t|_{\mathsf{g}_t}\leq C/t$, we have $C^{-1}\mathsf{g}_s\leq \mathsf{g}_t\leq C\mathsf{g}_s$ on this region, so $|\dd P_s|\leq C$. Every trajectory of the flow through $\Sigma_s$ crosses $S_s$, since along it $r<s$ at $\rho=(1-2a)s$ and $r>s$ at $\rho=(1+2a)s$ by \eqref{part i:eq:one-dimensional-geo-radius-location}. Given points $x,y\in\Sigma_s$, we choose their crossing points $x',y'\in S_s$. A minimizing segment from $x'$ to $y'$ has length at most $\diam_M S_s\leq\varepsilon s$, hence $|r-s|\leq\varepsilon s$ along the segment, and \eqref{part i:eq:one-dimensional-geo-radius-location} gives $|\rho-s|\leq(a+\varepsilon)s/(1-a)<\vartheta s/4$ for $\varepsilon_0<\vartheta/100$. The projection of the minimizing segment from $x'$ to $y'$ joins $x$ to $y$ in $\Sigma_s$ and has length at most $C\diam_M S_s$. Thus $\Sigma_s$ is connected and $\diam \Sigma_s\leq C\diam_M S_s$. This completes the proof of (1), (2) and (4). The same estimates hold for $(1-\vartheta/8)s_-<s<(1+\vartheta/8)s_+$, since the region used for each projection is still contained in the larger closed region above.

Finally we prove (3) and (5). By the Gauss equation, \eqref{part i:eq:one-dimensional-geo-curvature-derivatives} and the estimate for $\II$ in (4), the sectional curvature of $\Sigma_s$ is bounded by $C/s^2$. The diameter bound therefore gives
$$
    (\diam \Sigma_s)^2\sup_{\Sigma_s}|\sec_{\mathsf{g}_s}|\leq C\varepsilon^2.
$$
To obtain affine structures on these almost-flat fibers $\Sigma_s$ that vary smoothly with $s$, we apply Cheeger--Fukaya--Gromov \cite{CFG}. We fix $z_0$ on one fiber and follow it by the flow. Equip the total space and the base interval respectively with the metrics
$$
    h=\rho^{-2}g,\qquad h_I=\mathfrak N(s,z_0)^2\frac{\dd s^2}{s^2}.
$$
By (4), after the conformal change, the fibers have $h$-diameter at most $C\varepsilon$ and
$$
\frac{\mathfrak N(s,z_0)}{\mathfrak N(s,z)}=1+O(\varepsilon).
$$
Thus $\rho$ is an almost Riemannian submersion to $I$ equipped with the metric $h_I$. From \eqref{part i:eq:one-dimensional-geo-curvature-derivatives} and (4) after conformal change, we have uniform control on curvature and its derivatives of $h$, derivatives of $\rho$, and second fundamental form of fibers. Hence \cite{CFG} gives the affine structure on fibers. The affine structures on the fibers varying smoothly with $s$, with all estimates independent of $B/A$.

For (3), by \cite{CFG} we have smooth local affine trivializations with a fixed infranil fiber $\Lambda\backslash N$, where $N$ is a simply connected nilpotent Lie group and $\Lambda\subset\Aff(N)$. Since $[s_-,s_+]$ is contractible, there is a global fiberwise affine trivialization. For $\Gamma=\Lambda\cap N$, where $N$ here refers to left-translations on $N$, we also have a universal bound $[\Lambda:\Gamma]\leq d_0$ with $d_0$ depending only on the fiber dimension. We thus have a  finite covering
$$
    \pi:\widehat\Omega=[s_-,s_+]\times(\Gamma\backslash N)\longrightarrow[s_-,s_+]\times(\Lambda\backslash N)\cong\Omega.
$$
A simply connected nilpotent Lie group of dimension three is either $\mathbb R^3$ or the Heisenberg group, so the fiber after passing to $\widehat\Omega$ is either $\T^3$ or a Heisenberg nilmanifold. For (5), $\widehat\rho=\rho\circ\pi$ is the first projection in this trivialization. The lifted fiber connections $\nabla_s^{\mathrm{Aff}}$ depend smoothly on $s$ and are preserved by the deck transformations because they are pulled back from the fibers of $\rho$. Under the affine identification with $\Gamma\backslash N$, the connection is the flat connection for which the left-invariant fields on $N$ are parallel. Its torsion on two such fields $X,Y$ is $-[X,Y]$, which is again parallel. This proves (5) and completes the proof of Proposition~\ref{part i:prop:one-dimensional-geometry}.

\ 

Finally, we note that since $\rho$ is comparable to $r$, under \eqref{part i:eq:one-dimensional-geo-width} with $\varepsilon<\varepsilon_0$, each $\Sigma_s$ separates $M$ into two components for $s\in[s_-,s_+]$. The closure $K_s$ of the component containing $p$ is compact and lies in $\{r\leq(1+a)s\}$, where $a$ is the smoothing parameter in \eqref{part i:eq:one-dimensional-geo-radius-location}. For $s<t$, we have $K_s\subset\operatorname{int}K_t$ and $K_t\setminus\operatorname{int}K_s=\rho^{-1}([s,t])$.

\subsubsection{The invariant averaged metric}\label{part i:subsubsec:one-dimensional-averaging}

We then use the affine structures of Proposition~\ref{part i:prop:one-dimensional-geometry} to average the metric along the fibers of $\rho$. One can  pass to the universal cover $\widetilde\Omega$ of $\Omega$, on which we have the affine trivialization $\widetilde\Omega\cong[s_-,s_+]\times N$. Under this affine trivialization, each $a\in N$ acts by left translation $L_a(s,x)=(s,ax)$. These translations induce local actions on $\Omega$, compatible under the affine changes of coordinates. They define the \emph{$\mathcal N$-structure} of Cheeger--Fukaya--Gromov \cite{CFG} in our setting. A tensor on $\Omega$ is $\mathcal N$-invariant if its lift to $\widetilde\Omega$ is invariant under every $L_a$, and for any tensor one can average along the $\mathcal{N}$-structure. See also \cite{SunZhang} for the application of this averaging technique in hyperk\"ahler setting. In the following we fix a left-invariant coframe $\sigma^1,\sigma^2,\sigma^3$ on $N$. Since the lattice $\Gamma$ acts by left translations, these forms descend to each fiber $\Gamma\backslash N$ of the finite cover $\pi:\widehat\Omega\to\Omega$. We work under the assumption of \eqref{part i:eq:one-dimensional-geo-width}

\begin{proposition}\label{part i:prop:average-to-invariant-metric}
Under \eqref{part i:eq:one-dimensional-geo-width} with $\varepsilon<\varepsilon_0$, there is an $\mathcal N$-invariant metric $\bar g$ on $\Omega$ such that, for every $k\geq0$,
\begin{equation}\label{part i:eq:one-dimensional-geo-invariant-comparison}
    |\nabla^k(\bar g-g)|_g\leq C_k\varepsilon r^{-k}.
\end{equation}
In the affine trivialization $\widehat\Omega\cong[s_-,s_+]\times(\Gamma\backslash N)$, with $s=\rho\circ\pi$, the lifted metric has the form
\begin{equation}\label{part i:eq:one-dimensional-geo-invariant-form}
    \pi^*\bar g=\mathfrak N_0(s)^2\dd s^2+G_{ij}(s)\sigma^i\sigma^j,\qquad c\leq\mathfrak N_0(s)\leq C,
\end{equation}
where $G(s)$ is a smooth family of positive definite symmetric matrices. 
\end{proposition}

\begin{proof}
Note that $\rho$ is already $\mathcal{N}$-invariant since the local nilpotent actions preserve its fiber. We apply the averaging construction of Cheeger--Fukaya--Gromov \cite{CFG} to the metric $h=\rho^{-2}g$ under the $\mathcal N$-structure from Proposition \ref{part i:prop:one-dimensional-geometry}. This gives us an $\mathcal N$-invariant metric $\bar h$ on $\Omega$. The $\rho$-fiber diameters under the metric $h$ are at most $C\varepsilon$. By \cite{CFG}, the error introduced by averaging is controlled by the diameter of fibers, hence we have
$$
    |\nabla_h^k(\bar h-h)|_h\leq C_k\varepsilon,\qquad k\geq0.
$$
The $\mathcal{N}$-average of $g$ is $\bar g=\rho^2\bar h$. The $h$-covariant derivatives of $\log\rho$ are uniformly bounded, so after conformal change we get $|\nabla^k(\bar g-g)|_g\leq C_k\varepsilon\rho^{-k}$. Since $\rho$ is comparable to $r$, this proves \eqref{part i:eq:one-dimensional-geo-invariant-comparison}.

To prove \eqref{part i:eq:one-dimensional-geo-invariant-form}, we identify the fibers by the flow of $\nabla_{\bar g}\rho/|\dd\rho|_{\bar g}^2$. This flow commutes with every $L_a$ on the universal cover. In affine product coordinates the  map induced by this flow between any two levels of $\rho$, which is identified to $N$, commutes with all left translations on $N$, so it is a right translation. It is therefore affine and descends to $\Gamma\backslash N$. In this trivialization $\partial_s$ is orthogonal to the fibers, and left invariance makes the coefficients of $\pi^*\bar g$ in the coframe $\dd s,\sigma^1,\sigma^2,\sigma^3$ constant along each fiber. This gives \eqref{part i:eq:one-dimensional-geo-invariant-form} with $\mathfrak N_0=|\dd\rho|_{\bar g}^{-1}$. The  bounds on $\mathfrak N_0$ follow from \eqref{part i:eq:one-dimensional-geo-invariant-comparison} with $k=0$ and the bounds on $|\dd\rho|_g$ in Proposition \ref{part i:prop:one-dimensional-geometry}.
\end{proof}

\subsubsection{The Poincar\'e inequality}

We write $\dd\mu_s$ for the volume measure of the induced metric $\mathsf{g}_s$ on $\Sigma_s$ from \eqref{part i:eq:one-dimensional-geo-first-variation} and $D_s=\diam \Sigma_s$ for its diameter. In the following proposition, for every $s\in[s_-,s_+]$ and $f\in W^{1,2}(\Sigma_s)$,  we let $f_{\Sigma_s}=\fint_{\Sigma_s}f\dd\mu_s$.

\begin{proposition}\label{part i:prop:poincare-inequality-and-fibration}
Under \eqref{part i:eq:one-dimensional-geo-width} with $\varepsilon<\varepsilon_0$, the following estimates hold.
\begin{enumerate}
\item We have
\begin{equation}\label{part i:eq:one-dimensional-geo-poincare}
    \int_{\Sigma_s}|f-f_{\Sigma_s}|^2\dd\mu_s\leq CD_s^2\int_{\Sigma_s}|\dd_{\Sigma_s}f|_{\mathsf{g}_s}^2\dd\mu_s.
\end{equation}
\item There are constants $0<c_1<c_2<1/2$ such that the following holds for every $R\in[s_-,s_+]$. Let $U_R=\{x\in\Omega:|\rho(x)-R|<c_2R\}$ and let $\widetilde B$ be the ball of radius $c_1R$ centered at any lift of a point of $\Sigma_R$ in $\widetilde \Omega$. For every $L^2$ tensor $T$ on $U_R$ and its lift $\widetilde T$, we have
\begin{equation}\label{part i:eq:one-dimensional-geo-cover-integrals}
    \fint_{\widetilde B}|\widetilde T|_{\widetilde g}^2\dd V_{\widetilde g}\leq C\fint_{U_R}|T|_g^2\dd V_g.
\end{equation}
\end{enumerate}
Both estimates also hold on the finite cover $\widehat\Omega$, using the intrinsic diameters of its fibers and the averages with respect to the lifted metric.
\end{proposition}

\begin{proof}
For (1), recall from the proof of Proposition \ref{part i:prop:one-dimensional-geometry} that $|\sec_{\mathsf{g}_s}|\leq Cs^{-2}$ by the Gauss equation. Since $D_s\leq C\varepsilon s$, the rescaled metric $D_s^{-2}\mathsf{g}_s$ has diameter one and sectional curvatures bounded by $C\varepsilon^2$. For a smooth function $f$, Cauchy--Schwarz along a minimizing segment bounds $|f(x)-f(y)|^2$ by the length of the segment times the integral of $|\dd f|^2$ along it. One can then apply the segment inequality on the unit-diameter fiber and scale back to obtain
$$
    \int_{\Sigma_s\times\Sigma_s}|f(x)-f(y)|^2\dd\mu_s(x)\dd\mu_s(y)\leq CD_s^2\Vol(\Sigma_s)\int_{\Sigma_s}|\dd_{\Sigma_s}f|_{\mathsf{g}_s}^2\dd\mu_s.
$$
Noticing that the left-hand side equals $2\Vol(\Sigma_s)\int_{\Sigma_s}|f-f_{\Sigma_s}|^2\dd\mu_s$, this proves \eqref{part i:eq:one-dimensional-geo-poincare}. The same proof applies on $\widehat\Omega$, since the intrinsic diameter of each covering fiber is at most $2d_0D_s$.

For (2), we use the flow of $\nabla\rho/|\nabla\rho|^2$ to identify the fibers over $U_R$ with $\Sigma_R$ and lift this identification to the universal cover. By \eqref{part i:eq:one-dimensional-geo-first-variation}, the metric on $U_R$ is uniformly comparable to the product of $\dd s^2$ and the induced metric on $\Sigma_R$. We choose $c_2$ fixed and $c_1$ small enough so that $\widetilde B$ projects into $U_R$. Write $B(t)$ for the intrinsic ball of radius $t$ in $\widetilde\Sigma_R$ with the same center as $\widetilde B$. By Proposition \ref{part i:prop:average-to-invariant-metric}, the ball $\widetilde B$ is contained in the product of the  radial interval of $U_R$ with $B(CR)$. The ball $\widetilde B$ also contains  a product of $B(cR)$ with a radial interval of length $cR$, for some uniform $c>0$. At boundary of $[s_-,s_+]$ we take this interval on the side inside $\Omega$. Consequently,
$$
    \Vol(\widetilde B)\geq cR\Vol(B(cR)),\qquad C^{-1}R\Vol(\Sigma_R)\leq\Vol(U_R)\leq CR\Vol(\Sigma_R).
$$

Fix $x\in\Sigma_R$ and we choose a lift $\widetilde x\in\widetilde\Sigma_R$. We take a  fundamental domain of the cover $\widetilde\Sigma_R\to\Sigma_R$ that is the set of points at least as close to $\widetilde x$ as to any other lift of $x$. Every point of this domain is within $D_R$ of $\widetilde x$. Thus every translate of the fundamental domain meeting $B(CR)$ lies in $B(CR+2D_R)$. The translates have disjoint interiors and volume $\Vol(\Sigma_R)$. Since the lifted fiber has Ricci curvature bounded below by $-CR^{-2}$ and $D_R\leq C\varepsilon R$, Bishop--Gromov comparison gives $\Vol(B(CR+2D_R))\leq C\Vol(B(cR))$. Thus $\widetilde B$ meets at most $C\Vol(B(cR))/\Vol(\Sigma_R)$ of the product regions obtained by transporting these fundamental domains along the $\nabla\rho/|\nabla\rho|^2$-flow. Integrating $|\widetilde T|^2$ over any one such region gives exactly $\int_{U_R}|T|^2\dd V_g$. Summing over the regions meeting $\widetilde B$ and dividing by its volume proves \eqref{part i:eq:one-dimensional-geo-cover-integrals}. The same argument applies to a tensor defined on the finite cover.
\end{proof}

The above proof also gives the following consequence. For every fixed $L>0$ and every nonnegative integrable function $f$ on $\Sigma_R$ with lift $\widetilde f$, we have
\begin{equation}\label{part i:eq:one-dimensional-geo-lifted-fiber-integral}
    \int_{B(LR)}\widetilde f\dd\widetilde\mu_R\leq C(L)R^3\fint_{\Sigma_R}f\dd\mu_R.
\end{equation}
To see this, the union of the domains meeting $B(LR)$ has volume at most $\Vol(B(LR+2D_R))\leq C(L)R^3$ by the same Ricci lower bound.

\

Finally, we have the following fact. Suppose that, at scales $R_i\to\infty$, a sequence of annuli $(A(c_1R_i,c_2R_i),R_i^{-2}g)$ for some fixed constants $c_1,c_2$ converges to an interval in the Gromov--Hausdorff sense. Over compact subintervals of the interior, the universal covers are then noncollapsed, which is a consequence of Cheeger-Fukaya-Gromov \cite{CFG} by the fibration structures. By equivariant compactness and the curvature derivative bounds, these noncollapsed covers converge smoothly, after passing to a subsequence, to a limit Ricci-flat metric. The deck transformation group of the universal cover also converges to a limit group action, which abstractly is either $\R^3$ or the Heisenberg group $\mathcal H^3$, and acts freely as an isometric action on the noncollapsed limit.

\subsection{Harmonic functions and one-forms}\label{part i:subsec:one-dimensional-harmonic}

Let $\pi:\widehat\Omega\to\Omega$ be the finite nilmanifold cover of Proposition \ref{part i:prop:one-dimensional-geometry}. Recall that $\widehat\Omega\cong[s_-,s_+]\times P$, where $P=\Gamma\backslash N$ and $N$ is either $\R^3$ or the three-dimensional Heisenberg group $\mathcal H^3$. As before we write $s=\widehat\rho=\rho\circ\pi$ and $\widehat\Sigma_s=\widehat\rho^{-1}(s)$. The local left translations by $N$ on each fiber define the $\mathcal{N}$-structure. On the universal cover $\widetilde\Omega$, these left translations by $N$ are globally defined and in an affine trivialization of $\widetilde\Omega$, each element of $N$ fixes $s$ and acts on the second factor by left translation. On $N$ we fix a left-invariant coframe $\sigma^1,\sigma^2,\sigma^3$. Throughout this section we denote $\pi^{*}g$ by $g$. We again work under the assumption of \eqref{part i:eq:one-dimensional-geo-width}. Our goal in this section is to construct a canonical radial function and three fiber one-forms on the range $[s_-,s_+]$ from Proposition \ref{part i:prop:one-dimensional-geometry}, and prove that they provide a canonical coordinates on this region.

We first specify the left-invariant coframe on $N$. In the torus case choose affine coordinates $(x,y,z)$ on $N=\R^3$ in which $\Gamma=\Z^3$ and $P=\T^3$. Left translation by $(a,b,c)$ and the invariant coframe are then given by
$$
    L_{(a,b,c)}(x,y,z)=(x+a,y+b,z+c),\qquad (\sigma^1,\sigma^2,\sigma^3)=(\dd x,\dd y,\dd z).
$$
In the Heisenberg case the central circles give $P=\Gamma\backslash\mathcal H^3$ the structure of a circle bundle over $\T^2$. We let $m\in\Z\setminus\{0\}$ be the Euler number of this bundle. Choose coordinates $(x,y,z)$ on $\mathcal H^3$ so that $\dd x,\dd y$ represent an oriented integral basis on the base torus and the oriented generator of the central lattice translates $z$ by one. In these coordinates left translation by $(a,b,c)$ is
$$
    L_{(a,b,c)}(x,y,z)=\left(x+a,y+b,z+c+\frac m2(bx-ay)\right).
$$
The left-invariant coframe in this case is
$$
    \sigma^1=\dd x,\qquad \sigma^2=\dd y,\qquad \sigma^3=\dd z+\frac m2(x\dd y-y\dd x).
$$
In both cases the coframe descends to $P$ since $\Gamma$ acts by left translations. In the torus case all left translations descend to $P$. In the Heisenberg case the central translations $L_{(0,0,c)}$ descend, and they induce a circle action on $P$. With this convention, in the Heisenberg case the generator of $\Gamma\cap Z(N)$ acts by $(x,y,z)\mapsto(x,y,z+1)$.

We now introduce the following boundary value problems \eqref{part i:eq:one-dimensional-harm-radial-problem}, \eqref{part i:eq:one-dimensional-harm-angular-problem}, and \eqref{part i:eq:one-dimensional-harm-central-equations} that give harmonic coordinates for $g$ on $\widehat \Omega$. We will prove in Theorem \ref{part i:thm:one-dimensional-harmonic} that there exists unique solutions.

Let $\nu$ be the outward unit normal to $\partial\widehat\Omega$. For the radial coordinate we seek a function $u$ satisfying
\begin{equation}\label{part i:eq:one-dimensional-harm-radial-problem}
    \begin{aligned}
        \Delta_g u&=0\quad\text{on }\widehat\Omega, &\int_{\widehat\Sigma_{s_+}}\dd u(\nu)\dd\mu_{s_+}=1,\\
        u&=0\quad\text{on }\widehat\Sigma_{s_-}, &u=\text{constant}\quad\text{on }\widehat\Sigma_{s_+}.
    \end{aligned}
\end{equation}
The flux condition fixes the value of $u$ on the outer boundary at $s_+$.

Put $k=3$ in the torus case and $k=2$ in the Heisenberg case. The forms $\sigma^1,\ldots,\sigma^k$ represent an integral basis of $H^1(P;\Z)$. We denote their pullbacks under the affine product projection $\widehat\Omega\to P$ by $\alpha_0^1,\ldots,\alpha_0^k$. For $1\leq A\leq k$ we seek the representative $\alpha^A$ of $[\alpha_0^A]$ satisfying
\begin{equation}\label{part i:eq:one-dimensional-harm-angular-problem}
    \dd\alpha^A=0,\qquad \dd^*\alpha^A=0\quad\text{on }\widehat\Omega,\qquad
    \alpha^A(\nu)=0\quad\text{on }\partial\widehat\Omega.
\end{equation}
We write $\alpha^A=\alpha_0^A+\dd f^A$, with $\int_{\widehat\Omega}f^A\dd V_g=0$.

In the Heisenberg case let $\theta_0$ be the pullback of $\sigma^3$ under the same projection. The model coframe gives
$$
    \dd\theta_0=m\alpha_0^1\wedge\alpha_0^2.
$$
To prescribe the central form, we set
\begin{equation}\label{part i:eq:one-dimensional-harm-central-reference}
    \theta_{\mathrm{ref}}=\theta_0+m\left(f^1\alpha_0^2-f^2\alpha_0^1+\frac12(f^1\dd f^2-f^2\dd f^1)\right).
\end{equation}
Then $\dd\theta_{\mathrm{ref}}=m\alpha^1\wedge\alpha^2$. We seek $\eta$ with $\eta-\theta_{\mathrm{ref}}$ exact and
\begin{equation}\label{part i:eq:one-dimensional-harm-central-equations}
    \dd\eta=m\alpha^1\wedge\alpha^2,\qquad \dd^*\eta=0\quad\text{on }\widehat\Omega,\qquad
    \eta(\nu)=0\quad\text{on }\partial\widehat\Omega.
\end{equation}

We write $\omega^0=\dd u$. For the three angular forms on $\widehat\Omega$, we write
$$
    (\omega^1,\omega^2,\omega^3)=
    \begin{cases}
        (\alpha^1,\alpha^2,\alpha^3) & \text{in the torus case},\\
        (\alpha^1,\alpha^2,\eta) & \text{in the Heisenberg case}.
    \end{cases}
$$
Given a solution, we lift the forms and functions to $\widetilde\Omega$, and denote the lifts by tildes. Using the affine product projection to regard $x,y,z$ as functions on this cover, we set $X=x+\widetilde f^1$ and $Y=y+\widetilde f^2$. In the torus case we also set $Z=z+\widetilde f^3$, while in the Heisenberg case we write $\eta=\theta_{\mathrm{ref}}+\dd w$ and set
$$
    Z=z+\widetilde w+\frac m2(\widetilde f^1 y-\widetilde f^2 x).
$$
Then one has  $\dd X=\widetilde\alpha^1$, $\dd Y=\widetilde\alpha^2$, and in the Heisenberg case $\widetilde\eta=\dd Z+\frac m2(X\dd Y-Y\dd X)$. On the product $u(\widehat\Omega)\times N$, we let $\tau$ be the coordinate on the interval $u(\widehat\Omega)$ and let $(x,y,z)$ be the coordinates on $N$ chosen above. In these coordinates we define a developing map $\widetilde\Phi:\widetilde\Omega\to u(\widehat\Omega)\times N$ by
$$
    \tau\circ\widetilde\Phi=\widetilde u,\qquad x\circ\widetilde\Phi=X,\qquad y\circ\widetilde\Phi=Y,\qquad z\circ\widetilde\Phi=Z.
$$
Since  $f^A$ and, in the Heisenberg case, $w$ are single-valued functions on $\widehat\Omega$, the functions $(X,Y,Z)$ transform under $\Gamma$ by the same left translations as $(x,y,z)$. Thus $\widetilde\Phi$ descends to $\widehat\Omega$ and induces a map $\widehat\Phi:\widehat\Omega\to u(\widehat\Omega)\times P$. Regarding the $\sigma^i$ as forms on the product, one has
$$
    \widehat\Phi^*\dd\tau=\omega^0,\qquad \widehat\Phi^*\sigma^i=\omega^i\qquad(1\leq i\leq3).
$$

\begin{theorem}\label{part i:thm:one-dimensional-harmonic}
Under \eqref{part i:eq:one-dimensional-geo-width} with $\varepsilon<\varepsilon_0$ and after decreasing $\varepsilon_0$, the problems \eqref{part i:eq:one-dimensional-harm-radial-problem} and \eqref{part i:eq:one-dimensional-harm-angular-problem} have unique solutions. In the Heisenberg case there is also a unique smooth solution of \eqref{part i:eq:one-dimensional-harm-central-equations} with $\eta-\theta_{\mathrm{ref}}$ exact. Moreover, the following properties hold.
\begin{enumerate}
\item The map $\widehat\Phi$ is a diffeomorphism up to the boundary. In particular, $\omega^0,\omega^1,\omega^2,\omega^3$ form a coframe on $\widehat\Omega$. The function $u$ has positive derivative along the flow of $\nabla s/|\nabla s|_g^2$. For every $p_1\in\widehat\Omega$, the $u$-level through $p_1$ has intrinsic diameter at most $C\varepsilon s(p_1)$.
\item For every constant linear combination $\zeta$ of $\omega^0,\omega^1,\omega^2,\omega^3$, every integer $k\geq0$, and all $p_1,p_2\in\widehat\Omega$ with $s(p_1)/2\leq s(p_2)\leq2s(p_1)$, we have
$$
    s(p_1)^k|\nabla^k\zeta(p_1)|_g\leq C_k|\zeta(p_2)|_g.
$$
\end{enumerate}
\end{theorem}

The theorem above has the following corollary, where we can use $\widehat\Phi$ to compare the metric on each scale with a product metric on $u(\widehat\Omega)\times P$. Fix an integral curve $\gamma$ of $\nabla s/|\nabla s|_g^2$ with $s(\gamma(R))=R$. We partition $[s_-,s_+]$ into intervals $[R_j,R_{j+1}]$ satisfying $\sqrt{2}<R_{j+1}/R_{j}<4\sqrt2$ and let $u_j=u(\gamma(R_j))$ and $I_j=[u_j,u_{j+1}]$.

\begin{corollary}\label{part i:cor:one-dimensional-harmonic-scales}
Under \eqref{part i:eq:one-dimensional-geo-width} with $\varepsilon<\varepsilon_0$, for each $j$ there exist a constant $a_j>0$ and a metric $H_j=(H_{j})_{AB}\sigma^A\sigma^B$ on $P$ whose lift to $N$ is left-invariant, such that  the pullback metric
$$h_j=\widehat\Phi^*(a_j^2\dd\tau^2+H_j)=a_j^2\dd u^2+(H_{j})_{AB}\omega^{A}\omega^B$$
satisfies
\begin{equation}\label{part i:eq:one-dimensional-harm-block-metric-statement}
    \begin{aligned}
        C^{-1}h_j&\leq g\leq Ch_j\qquad\text{on }u^{-1}(I_i)\text{ for }|i-j|\leq1,\\
        C^{-1}R_j&\leq a_j(u_{j+1}-u_j)\leq CR_j,\qquad \diam(P,H_j)\leq C\varepsilon R_j,\\
        |(\nabla^{h_j})^k g|_{h_j}&\leq C_k R_j^{-k}\qquad\text{on }u^{-1}(I_j),\quad k\geq1.
    \end{aligned}
\end{equation}
\end{corollary}

The constants in Theorem \ref{part i:thm:one-dimensional-harmonic} and Corollary \ref{part i:cor:one-dimensional-harmonic-scales} are independent of $s_+/s_-$ and of the choice of integral basis for the torus. In the rest of Section \ref{part i:subsec:one-dimensional-harmonic}, we prove Theorem \ref{part i:thm:one-dimensional-harmonic} and Corollary \ref{part i:cor:one-dimensional-harmonic-scales}. Throughout Section \ref{part i:subsec:one-dimensional-harmonic} we assume \eqref{part i:eq:one-dimensional-geo-width} with $B\geq4A\gg1$ and $0<\varepsilon\leq\varepsilon_0$.

\subsubsection{Boundary value problems and energy estimates}

We first solve the boundary value problems in Theorem \ref{part i:thm:one-dimensional-harmonic} on $\widehat\Omega$. By standard theory, the Dirichlet problem \eqref{part i:eq:one-dimensional-harm-radial-problem} has a unique solution $u$. 

In the next we solve \eqref{part i:eq:one-dimensional-harm-angular-problem} and \eqref{part i:eq:one-dimensional-harm-central-equations} in the Heisenberg case. For each $1\leq A\leq k$, minimize $\int_{\widehat\Omega}|\alpha_0^A+\dd f|_g^2\dd V_g$ over $f\in W^{1,2}(\widehat\Omega)$ with integral zero. By standard Neumann theory, the minimizer $f^A$ gives the unique solution $\alpha^A=\alpha_0^A+\dd f^A$ of \eqref{part i:eq:one-dimensional-harm-angular-problem} with the corresponding boundary conditions. In the Heisenberg case, the same minimization with $\theta_{\mathrm{ref}}$ in place of $\alpha_0^A$ gives the unique solution $\eta$ of \eqref{part i:eq:one-dimensional-harm-central-equations}, because of  $\dd\theta_{\mathrm{ref}}=m\alpha^1\wedge\alpha^2$.  Thus each of the three angular forms satisfies
$$
    \int_{\widehat\Omega}\langle\omega^i,\dd\phi\rangle_g\dd V_g=0\qquad\text{for every }\phi\in W^{1,2}(\widehat\Omega).
$$
By coclosedness and the boundary condition, each angular form has zero flux across every fiber. With $\nu_s=\nabla s/|\nabla s|_g$ denoting the unit normal pointing towards increasing $s$, one has 
$$
    \int_{\widehat\Sigma_s}\omega^i(\nu_s)\dd\mu_s=0\qquad\text{for all }s\in[s_-,s_+]\text{ and }1\leq i\leq3.
$$

\ 

We next compare the average energy of $c_0\dd u+\zeta_c$ on two radial intervals of the same scale, where $\zeta_c=\sum_{i=1}^k c_i\alpha^i$ and $c_0,\ldots,c_k\in\R$. This includes all three angular forms in the torus case and the two closed angular forms in the Heisenberg case. We first treat this case in Proposition \ref{part i:prop:one-dimensional-harm-affine-energy}, and then treat the Heisenberg central form in Proposition \ref{part i:prop:one-dimensional-central-energy}.  On each fiber $\widehat\Sigma_s$ we consider the weighted energy defined by $L^2$ integral against the volume form $\mathfrak N\dd\mu_s$. We first notice that we have a lower bound for the energy of $c_0\dd u+\zeta_c$ on each fiber $\widehat\Sigma_s$. To see this, we let $\beta_s$ minimize $\int_{\widehat\Sigma_s}|\beta|_{\mathsf{g}_s}^2\mathfrak N\dd\mu_s$ among the representatives $\beta$ of $[\zeta_c|_{\widehat\Sigma_s}]$. Let
\begin{equation}\label{part i:eq:one-dimensional-harm-mass}
    \mathcal W_s=\int_{\widehat\Sigma_s}\mathfrak N^{-1}\dd\mu_s,\qquad
    \mathfrak m_s(c_0,\zeta_c)=\frac{c_0^2}{\mathcal W_s}+\int_{\widehat\Sigma_s}|\beta_s|_{\mathsf{g}_s}^2\mathfrak N\dd\mu_s.
\end{equation}
The flux of $c_0\dd u+\zeta_c$ is $c_0$, and its tangential restriction represents the same class as $\beta_s$. Cauchy--Schwarz inequality applied to its normal component and the minimizing property of $\beta_s$ therefore give
$$
    \int_{\widehat\Sigma_s}|c_0\dd u+\zeta_c|_g^2\mathfrak N\dd\mu_s\geq\mathfrak m_s(c_0,\zeta_c).
$$
We moreover notice that when $s_1$ and $s_2$ are comparable, the energies $\mathfrak m_{s_1}(c_0,\zeta_c)$ and $\mathfrak m_{s_2}(c_0,\zeta_c)$ are also comparable. Too see this, because $\zeta_c$ is closed, its fiber cohomology class is fixed under the identification in \eqref{part i:eq:one-dimensional-geo-first-variation}. For any $s_1,s_2\in[s_-,s_+]$ satisfying $s_2\leq s_1\leq2s_2$, we can integrate \eqref{part i:eq:one-dimensional-geo-first-variation} from $s_2$ to $s_1$ and conclude that the fiber metrics and $\mathfrak N$ at these two levels are uniformly comparable. Thus $\mathcal W_{s_1}$ and $\mathcal W_{s_2}$, and the weighted energies of each representative of the fixed fiber class are uniformly comparable. After taking the minimum over this class we get
\begin{equation}\label{part i:eq:comparability of fiberwise minimizing energy}
        C^{-1}\mathfrak m_{s_2}(c_0,\zeta_c)\leq\mathfrak m_{s_1}(c_0,\zeta_c)\leq C\mathfrak m_{s_2}(c_0,\zeta_c),
\end{equation}
where $C$ is independent of $s_1,s_2$ and the coefficients $c_i$. For the following proposition we fix a constant $K\geq2$.

\begin{proposition}\label{part i:prop:one-dimensional-harm-affine-energy}
Let $R>0$ and $J'\subset J\subset[s_-,s_+]\cap[R/K,KR]$ be intervals with $|J'|\geq R/K$. Then
\begin{equation}\label{part i:eq:one-dimensional-harm-restriction}
    \fint_{s^{-1}(J)}|c_0\dd u+\zeta_c|_g^2\dd V_g\leq C_K\fint_{s^{-1}(J')}|c_0\dd u+\zeta_c|_g^2\dd V_g
\end{equation}
and
\begin{equation}\label{part i:eq:one-dimensional-harm-separation}
    \int_{s^{-1}(J)}\bigl(|c_0\dd u|_g^2+|\zeta_c|_g^2\bigr)\dd V_g\leq C_K\int_{s^{-1}(J)}|c_0\dd u+\zeta_c|_g^2\dd V_g.
\end{equation}
The constant $C_K$ is independent of $s_+/s_-$, the coefficients $c_i$, and the choice of integral basis.
\end{proposition}

\begin{proof}
We consider the $\varphi=c_0\dd u$ case and the $\varphi=\zeta_c$ case separately. In the former case we write $\mathfrak m_s=\mathfrak m_s(c_0,0)$, and in the latter case we  write $\mathfrak m_s=\mathfrak m_s(0,\zeta_c)$. For the partition $[R_j,R_{j+1}]$ introduced above, we denote $Q_j=s^{-1}([R_j,R_{j+1}])$ and define
$$
    E_j=\int_{Q_j}|\varphi|_g^2\dd V_g,\qquad M_j=\int_{R_j}^{R_{j+1}}\mathfrak m_s\dd s.
$$
From the definition of $\mathfrak m_s$ we clearly have $M_j\leq E_j$. We now prove that $E_j\leq CM_j$ for every $j$, with $C$ independent of $j$ and the coefficients $c_i$. Once this is proven, from the comparability \eqref{part i:eq:comparability of fiberwise minimizing energy} we can conclude proposition directly.

To prove  $E_j\leq CM_j$, it suffices to  choose $j_0$ for which $E_{j_0}/M_{j_0}$ is largest and bound this ratio. Multiplying $\varphi$ by a constant scales every $E_i$ and $M_i$ by the square of that constant, so we may normalize $\varphi$ by setting $E_{j_0}=\Vol(Q_{j_0})$. Fix large $K\geq2$ and consider any $i$ with $R_{j_0}/K\leq R_i\leq KR_{j_0}$. Since $R_{i+1}-R_i$ is comparable to $R_i$, the preceding comparison of $\mathfrak m_s$ gives $M_i\leq C_KM_{j_0}$, and \eqref{part i:eq:one-dimensional-geo-first-variation} gives $\Vol(Q_{j_0})\leq C_K\Vol(Q_i)$. By the choice of $j_0$, one has
$$
    \fint_{Q_i}|\varphi|_g^2\dd V_g=\frac{E_i}{\Vol(Q_i)}
    \leq\frac{M_i}{M_{j_0}}\frac{E_{j_0}}{\Vol(Q_i)}
    =\frac{M_i}{M_{j_0}}\frac{\Vol(Q_{j_0})}{\Vol(Q_i)}\leq C_K.
$$
With this control on the average of $\varphi$, one can use the harmonic equation to bound $\varphi$ and $\nabla\varphi$ at each point of $Q_{j_0}$. To do this, we fix $x\in Q_{j_0}$ and choose a lift $\widetilde x$ in the universal cover $(\widetilde\Omega,\widetilde g)$ of $\widehat\Omega$. Let $\widetilde B$ be the ball in $\widetilde\Omega$ centered at $\widetilde x$ whose radius is the fixed multiple of $s(x)$ specified in \eqref{part i:eq:one-dimensional-geo-cover-integrals}. We choose the constant $K$ large enough to include all $Q_i$ meeting $U_{s(x)}$. The corresponding region $U_{s(x)}$ in $\widehat\Omega$ meets only a bounded number of the $Q_i$ considered above, and its volume is comparable to $\Vol(Q_{j_0})$ by \eqref{part i:eq:one-dimensional-geo-first-variation}. Thus the preceding energy bound and \eqref{part i:eq:one-dimensional-geo-cover-integrals} give
$$
    \fint_{\widetilde B}|\widetilde\varphi|_{\widetilde g}^2\dd V_{\widetilde g}
    \leq C\fint_{U_{s(x)}}|\varphi|_g^2\dd V_g\leq C,
$$
where $\widetilde\varphi$ is the lift of $\varphi$. As $\widetilde\varphi$ is closed and coclosed, we can write $\widetilde\varphi=\dd h$ locally for a harmonic function $h$. The radius of $\widetilde B$ is comparable to $R_{j_0}$, and after rescaling to unit radius, the local elliptic estimate for $h$ bounds its first and second derivatives at $\widetilde x$ by the $L^2$ norm of $\dd h$ when $\widetilde B$ does not touch the boundary. When $\widetilde B$ meets a boundary fiber, we just use the corresponding boundary estimate: if $\varphi=c_0\dd u$, then $h$ is constant along the boundary fiber since $u$ is constant there; if $\varphi=\zeta_c$, then the outward normal derivative of $h$ vanishes there, since $\partial_\nu h=\widetilde\zeta_c(\nu)=0$. Scaling back the local elliptic estimate we obtain
\begin{equation}\label{part i:eq:derivative controlled by average codim 3 torus}
    |\varphi(x)|_g+R_{j_0}|\nabla\varphi(x)|_g
    \leq C\Big(\fint_{\widetilde B}|\widetilde\varphi|_{\widetilde g}^2\dd V_{\widetilde g}\Big)^{1/2}
    \leq C
\end{equation}
for every $x\in Q_{j_0}$. In the following, to control $E_{j_0}$, we separate into the normal part of $E_{j_0}$ and tangential part of $E_{j_0}$.

We then estimate the normal component $\varphi(\nu_s)$ on each fiber $\widehat\Sigma_s\subset Q_{j_0}$. Differentiating along the fiber and using \eqref{part i:eq:derivative controlled by average codim 3 torus} one gets $|\dd_{\widehat\Sigma_s}(\varphi(\nu_s))|_{\mathsf{g}_s}\leq|\nabla\varphi|_g+|\varphi|_g|\II|_{\mathsf{g}_s}\leq C/R_{j_0}$. By \eqref{part i:eq:one-dimensional-geo-width} and the diameter estimate on the finite cover, $\widehat\Sigma_s$ has intrinsic diameter at most $C\varepsilon R_{j_0}$. Thus $\varphi(\nu_s)$ differs from its average on $\widehat\Sigma_s$ by at most $C\varepsilon$. This average is $c_0/\Vol(\widehat\Sigma_s)$ when $\varphi=c_0\dd u$ and zero when $\varphi=\zeta_c$, by the flux identities. Since $\mathcal W_s\sim\Vol(\widehat\Sigma_s)$, we then obtain
$$
    \int_{\widehat\Sigma_s}|\varphi(\nu_s)|^2\mathfrak N\dd\mu_s
    \leq \frac{C}{\mathcal W_s}\left(\int_{\widehat\Sigma_s}\varphi(\nu_s)\dd\mu_s\right)^2+C\varepsilon^2\Vol(\widehat\Sigma_s).
$$

For the tangential component of $\varphi$, write $\varphi^\top$ for the restriction of $\varphi$ to $\widehat\Sigma_s$. When $\varphi=\zeta_c$, we let $\beta_s$ be the minimizing representative in \eqref{part i:eq:one-dimensional-harm-mass}. When $\varphi=c_0\dd u$, its restriction is exact, so $\beta_s=0$. In either case, write $\varphi^\top=\beta_s+\dd_{\widehat\Sigma_s}f$, where $f$ has mean zero on $\widehat\Sigma_s$. Since $\beta_s$ is orthogonal to exact forms with respect to $\mathfrak N\dd\mu_s$, the tangential energy exceeds its minimum by $\int_{\widehat\Sigma_s}|\dd_{\widehat\Sigma_s}f|_{\mathsf{g}_s}^2\mathfrak N\dd\mu_s$. By the same orthogonality and integration by parts on the fiber, we have
$$
\int_{\widehat\Sigma_s}|\dd_{\widehat\Sigma_s}f|_{\mathsf{g}_s}^2\mathfrak N\dd\mu_s=\int_{\widehat\Sigma_s}\langle\varphi^\top,\dd_{\widehat\Sigma_s}f\rangle_{\mathsf{g}_s}\mathfrak N\dd\mu_s=-\int_{\widehat\Sigma_s}f\diver_{\mathsf{g}_s}\bigl(\mathfrak N(\varphi^\top)^\sharp\bigr)\dd\mu_s.
$$
The estimates for $\varphi$, $\nabla\varphi$, $\nabla\mathfrak N$, and $\II$ bound the divergence above by $C/R_{j_0}$. Thus the last integral is at most $CR_{j_0}^{-1}\Vol(\widehat\Sigma_s)^{1/2}\|f\|_{L^2(\widehat\Sigma_s)}$. Because $f$ has mean zero and the fiber has intrinsic diameter at most $C\varepsilon R_{j_0}$, the Poincar\'e inequality \eqref{part i:eq:one-dimensional-geo-poincare} gives $\|f\|_{L^2(\widehat\Sigma_s)}\leq C\varepsilon R_{j_0}\|\dd_{\widehat\Sigma_s}f\|_{L^2(\widehat\Sigma_s)}$. Combining these estimates and using the lower bound for $\mathfrak N$, we obtain
$$
    \int_{\widehat\Sigma_s}|\dd_{\widehat\Sigma_s}f|_{\mathsf{g}_s}^2\mathfrak N\dd\mu_s\leq C\varepsilon^2\Vol(\widehat\Sigma_s).
$$
Since $\dd V_g=\mathfrak N\dd\mu_s\dd s$, we get $E_{j_0}\leq CM_{j_0}+C\varepsilon^2\Vol(Q_{j_0})$ by adding the normal and tangential estimates and integrating from $R_{j_0}$ to $R_{j_0+1}$. By our normalization we have $\Vol(Q_{j_0})=E_{j_0}$, so taking $\varepsilon_0$ sufficiently small gives $E_{j_0}\leq CM_{j_0}$. As $j_0$ maximizes $E_j/M_j$, we conclude that $E_i\leq CM_i$ for every interval of the partition.

Finally to finish the proof, we fix $s_*\in J'$. Since $J\subset[R/K,KR]$, it meets at most $C_K$ intervals of the partition $[R_j,R_{j+1}]$. Each such interval has length at most $C_KR$, and every radius in it is comparable to $s_*$ with constants depending only on $K$. Thus $\mathfrak m_s(c_0,\zeta_c)$ is uniformly comparable to $\mathfrak m_{s_*}(c_0,\zeta_c)$ throughout these intervals. Summing $E_i\leq CM_i$ over them, first for $c_0\dd u$ and then for $\zeta_c$, and using $\mathfrak m_s(c_0,0)+\mathfrak m_s(0,\zeta_c)=\mathfrak m_s(c_0,\zeta_c)$, we obtain
$$
    \int_{s^{-1}(J)}\bigl(|c_0\dd u|_g^2+|\zeta_c|_g^2\bigr)\dd V_g\leq C_K R\mathfrak m_{s_*}(c_0,\zeta_c).
$$
On the other hand, integrating the fiberwise energy lower bound for $c_0\dd u+\zeta_c$ over $J'$ and using $|J'|\geq R/K$ we have
$$
    \int_{s^{-1}(J')}|c_0\dd u+\zeta_c|_g^2\dd V_g
    \geq\int_{J'}\mathfrak m_s(c_0,\zeta_c)\dd s
    \geq C_K^{-1}R\mathfrak m_{s_*}(c_0,\zeta_c).
$$
Combining the two estimates bounds the sum of the separate energies over $s^{-1}(J)$ by $C_K$ times the energy of $c_0\dd u+\zeta_c$ over $s^{-1}(J')$. Since $|c_0\dd u+\zeta_c|_g^2\leq2(|c_0\dd u|_g^2+|\zeta_c|_g^2)$ and $\Vol(s^{-1}(J'))\leq\Vol(s^{-1}(J))$, after dividing by the respective volumes gives \eqref{part i:eq:one-dimensional-harm-restriction}. Taking $J'=J$ in the above gives \eqref{part i:eq:one-dimensional-harm-separation}.
\end{proof}

As a consequence of the above proof, we show that the restrictions of $\alpha^1,\ldots,\alpha^k$ to every fiber are linearly independent with a uniform estimate on each scale, where $k=2$ in the Heisenberg case and $k=3$ in the torus case. It suffices to show this for $\alpha^1$ and $\alpha^2$. We use the $Q_j$ as before and normalize a constant linear combination $\beta$ of $\alpha^1,\alpha^2$ by $\fint_{Q_j}|\beta|_g^2\dd V_g=1$. The bound $E_j\leq CM_j$ in the proof of Proposition \ref{part i:prop:one-dimensional-harm-affine-energy} gives
$$
    \Vol(Q_j)\leq C\int_{R_j}^{R_{j+1}}\mathfrak m_s(0,\beta)\dd s.
$$
Here both $\mathfrak m_s(0,\beta)$ and $\Vol(\widehat\Sigma_s)$ are uniformly comparable at any two levels in $Q_j$. Since $\mathfrak N$ is bounded above and below, the inequality gives $\mathfrak m_s(0,\beta)\geq c\Vol(\widehat\Sigma_s)$ at every such level. The tangential restriction $\beta^\top$ is a representative of the minimizing class, so $\sup_{\widehat\Sigma_s}|\beta^\top|_{\mathsf{g}_s}\geq c$. By \eqref{part i:eq:one-dimensional-harm-restriction} the normalization on $Q_j$ bounds the average energy on a fixed enlargement. The elliptic estimates for closed forms used in Proposition \ref{part i:prop:one-dimensional-harm-affine-energy} then give $|\nabla^p\beta|_g\leq C_pR_j^{-p}$ on $Q_j$ for $p\geq0$. In particular, $|\nabla^{\mathsf{g}_s}\beta^\top|_{\mathsf{g}_s}\leq C/R_j$ by the bound for $\II$. Since $\diam \widehat\Sigma_s\leq C\varepsilon R_j$, the norm of $\beta^\top$ varies by at most $C\varepsilon$ on the fiber. Decreasing $\varepsilon_0$ if necessary gives $|\beta^\top|_{\mathsf{g}_s}\geq c$ throughout $Q_j$ for every such normalized combination, which is our desired uniform linear independence.

For the Heisenberg case, in the next proposition we extend \eqref{part i:eq:one-dimensional-harm-restriction} and \eqref{part i:eq:one-dimensional-harm-separation} to include $\eta$ as well. We define
\begin{equation}\label{part i:eq:one-dimensional-harm-full-space}
    \mathcal V=\operatorname{span}\{\dd u,\alpha^1,\alpha^2,\eta\}.
\end{equation}

\begin{proposition}\label{part i:prop:one-dimensional-central-energy}
In the Heisenberg case, the estimates of Proposition \ref{part i:prop:one-dimensional-harm-affine-energy} hold for $\zeta_c=c_1\alpha^1+c_2\alpha^2+c_3\eta$ and all $c_0,c_1,c_2,c_3\in\R$, with the same conditions on $J'$ and $J$.
\end{proposition}

\begin{proof}
To prove the proposition, we identify the $s$-fibers by a flow that preserves $\alpha^1$ and $\alpha^2$. Let $\Pi$ be the orthogonal projection onto $\ker\alpha^1\cap\ker\alpha^2$. The lower bound for $|\beta^\top|$ and upper bound for $|\beta|$ give a uniform positive angle between $\dd s$ and the span of $\alpha^1,\alpha^2$. Thus $|\Pi\nabla s|_g\geq c$, and we consider the vector field
\begin{equation}\label{part i:eq:one-dimensional-harm-horizontal-flow}
    V=\frac{\Pi\nabla s}{|\Pi\nabla s|_g^2},\qquad \dd s(V)=1,\qquad \alpha^1(V)=\alpha^2(V)=0.
\end{equation}
On each $Q_j$, we choose two linear combinations $\beta^1,\beta^2$ of $\alpha^1,\alpha^2$, with coefficients constant on $Q_j$, such that
$$
    \fint_{Q_j}\langle\beta^a,\beta^b\rangle_g\dd V_g=\delta_{ab}\qquad(1\leq a,b\leq2).
$$
Then every combination $c_1\beta^1+c_2\beta^2$ with $c_1^2+c_2^2=1$ has average squared norm one on $Q_j$. The preceding linear independence estimates therefore bound the eigenvalues of $G_{ab}=\langle\beta^a,\beta^b\rangle_g$ above and away from zero throughout $Q_j$. Writing $G^{ab}$ for the entries of the inverse matrix, we have
$$
    \Pi X=X-\sum_{a,b=1}^2G^{ab}\beta^a(X)(\beta^b)^\sharp.
$$
Differentiating this formula and using $|\nabla\beta^a|_g\leq C/s$ gives $|\nabla\Pi|_g\leq C/s$. Since $|\Pi\nabla s|_g\geq c$, the formula for $V$ in \eqref{part i:eq:one-dimensional-harm-horizontal-flow} and the bounds for $\nabla s$ and $\nabla^2s$ in \eqref{part i:eq:one-dimensional-geo-radial-estimates} give $| V|_g\leq C$ and $|\nabla V|_g\leq C/s$. Hence $|\mathcal L_Vg|_g\leq C/s$, and the bound for $\nabla\mathfrak N$ in \eqref{part i:eq:one-dimensional-geo-radial-estimates} gives $|V(\log\mathfrak N)|\leq C/s$. We identify the $s$-fibers by the flow of $V$. Since $\dd s(V)=1$, integrating these bounds from $s_2$ to $s_1$ shows that whenever $s_2\leq s_1\leq2s_2$, the fiber metrics $\mathsf{g}_{s_1}$ and $\mathsf{g}_{s_2}$, and the fiber measures $\mathfrak N\dd\mu_{s_1}$ and $\mathfrak N\dd\mu_{s_2}$, are uniformly comparable under the identification induced by the flow of $V$.

On each fiber define $\mathfrak m_s(0,\zeta_c)$ to be the minimum of
$$
    \int_{\widehat\Sigma_s}|\zeta_c^\top+\dd_{\widehat\Sigma_s}f|_{\mathsf{g}_s}^2\mathfrak N\dd\mu_s
$$
over smooth functions $f$. Since $\dd\zeta_c=c_3m\alpha^1\wedge\alpha^2$ and $\alpha^1(V)=\alpha^2(V)=0$, Cartan's formula gives $\mathcal L_V\zeta_c=\dd(\zeta_c(V))$. Thus the restrictions of $\zeta_c$ to two fibers differ by an exact form after identification by the flow of $V$. The minimum is therefore taken over the same family of forms, and $\mathfrak m_s(0,\zeta_c)$ is comparable for comparable $s_1$ and $s_2$. We may assume $c_3\ne0$, since the case $c_3=0$ is Proposition \ref{part i:prop:one-dimensional-harm-affine-energy}. The minimum is then positive on every fiber since $\dd_{\widehat\Sigma_s}\zeta_c^\top=c_3m(\alpha^1)^\top\wedge(\alpha^2)^\top$ is nowhere zero.

For each $j$, we  set as before
$$
    E_j=\int_{Q_j}|\zeta_c|_g^2\dd V_g,\qquad M_j=\int_{R_j}^{R_{j+1}}\mathfrak m_s(0,\zeta_c)\dd s.
$$
As before we choose $j_0$ maximizing $E_j/M_j$ and multiply $\zeta_c$ by a constant so that $E_{j_0}=\Vol(Q_{j_0})$. As in the proof of Proposition \ref{part i:prop:one-dimensional-harm-affine-energy}, maximality and the comparison of the fiberwise minima give a uniform bound for the average of $|\zeta_c|_g^2$ on $Q_{j_0}$ and its adjacent partition intervals. To apply elliptic estimates on $\zeta_c$, we also need to control $\dd\zeta_c=c_3m\alpha^1\wedge\alpha^2$. We work with the rescaled metric $g_{R_{j_0}}=R_{j_0}^{-2}g$, for which $R_{j_0}^{-1}\zeta_c$ has average squared norm one on $Q_{j_0}$. Take the forms $\beta^1,\beta^2$ chosen above on $Q_{j_0}$ and use the same coefficients to extend them to the adjacent intervals. The forms $R_{j_0}^{-1}\beta^1,R_{j_0}^{-1}\beta^2$ are orthonormal for the averaged inner product on $(Q_{j_0},g_{R_{j_0}})$. We let
$$
    \Omega_2=R_{j_0}^{-2}\beta^1\wedge\beta^2.
$$
The pointwise lower bound for their Gram matrix gives $|\Omega_2|_{g_{R_{j_0}}}\geq c$ on $Q_{j_0}$, and the estimates for the closed forms bound its covariant derivatives on $Q_{j_0}$ and the adjacent intervals in the rescaled metric. Since $\beta^1,\beta^2$ are constant linear combinations of $\alpha^1,\alpha^2$ and span the same space, we have $\dd(R_{j_0}^{-1}\zeta_c)=\lambda\Omega_2$ for a constant $\lambda$.

To bound $\lambda$, we choose a smooth function $0\leq\chi(s)\leq1$ supported in $(R_{j_0},R_{j_0+1})$ and equal to one on its middle third, with $|\dd\chi|_{g_{R_{j_0}}}\leq C$. By \eqref{part i:eq:one-dimensional-geo-first-variation}, the fibers over the middle third account for a uniform fraction of the volume of $Q_{j_0}$. Taking the inner product with $\chi\Omega_2$ and integrating by parts in the rescaled metric we get
\begin{equation}\label{part i:eq:one-dimensional-harm-curl-control}
    \lambda\fint_{Q_{j_0}}\chi|\Omega_2|^2\dd V_{g_{R_{j_0}}}
    =\fint_{Q_{j_0}}\langle R_{j_0}^{-1}\zeta_c,\dd^*(\chi\Omega_2)\rangle\dd V_{g_{R_{j_0}}}.
\end{equation}
The average on the left is bounded below by a positive constant. On the right, $|\dd^*(\chi\Omega_2)|\leq C$, so Cauchy--Schwarz and the normalization of $\zeta_c$ give $|\lambda|\leq C$. Since $\dd^*\zeta_c=0$, the rescaled form satisfies $\Delta_H(R_{j_0}^{-1}\zeta_c)=\lambda\dd^*\Omega_2$. The average energy bounds above and \eqref{part i:eq:one-dimensional-geo-cover-integrals} give local $L^2$ bounds for the lifted form on the universal cover. Interior elliptic estimates then bound the form and its first derivative. At a boundary fiber the corresponding boundary estimates apply, since $\zeta_c(\nu)=0$ and $i_\nu\dd\zeta_c=c_3m i_\nu(\alpha^1\wedge\alpha^2)=0$ by the boundary conditions for the angular forms. Scaling back we obtain
\begin{equation}\label{part i:eq:derivative controlled by average codim 3 heisenberg}
    |\zeta_c(x)|_g+R_{j_0}|\nabla\zeta_c(x)|_g
    \leq C\Big(\fint_{Q_{j_0}}|\zeta_c|_g^2\dd V_g\Big)^{1/2}
    \leq C
\end{equation}
for every $x\in Q_{j_0}$.

We finally apply the fiberwise estimates from the proof of Proposition \ref{part i:prop:one-dimensional-harm-affine-energy}. On each fiber in $Q_{j_0}$, the normal component $\zeta_c(\nu_s)$ has mean zero and oscillation at most $C\varepsilon$. The tangential restriction $\zeta_c^\top$ differs from its minimizing representative by an exact form. The same integration by parts and the Poincar\'e inequality \eqref{part i:eq:one-dimensional-geo-poincare} bound the energy of this exact form by $C\varepsilon^2\Vol(\widehat\Sigma_s)$. Integrating over $[R_{j_0},R_{j_0+1}]$ and using $\Vol(Q_{j_0})=E_{j_0}$ gives $E_{j_0}\leq CM_{j_0}+C\varepsilon^2E_{j_0}$. After taking $\varepsilon_0$ sufficiently small we have $E_{j_0}\leq CM_{j_0}$, and from the choice of $j_0$ we obtain $E_j\leq CM_j$ for every $j$. Proposition \ref{part i:prop:one-dimensional-harm-affine-energy} already gives the upper bound for the energy of $c_0\dd u$. For the lower bound, $c_0\dd u+\zeta_c$ has flux $c_0$, and its tangential restriction differs from $\zeta_c^\top$ by an exact form. Its fiberwise energy is therefore at least $c_0^2/\mathcal W_s+\mathfrak m_s(0,\zeta_c)$. Summing the separate upper bounds over the partition intervals meeting $J$ and integrating the lower bound over $J'$ gives \eqref{part i:eq:one-dimensional-harm-restriction}. We similarly obtain \eqref{part i:eq:one-dimensional-harm-separation} with $J'=J$.
\end{proof}

We end with a derivative estimate that holds on every $Q_j$ in both the torus and Heisenberg cases. Fix $Q_j$ and let $\zeta=\sum_{i=0}^3c_i\omega^i$ be a constant linear combination normalized by $\fint_{Q_j}|\zeta|_{g_{R_j}}^2\dd V_{g_{R_j}}=1$. By \eqref{part i:eq:one-dimensional-harm-restriction} and \eqref{part i:eq:one-dimensional-harm-separation}, the radial and angular parts of $\zeta$ each have bounded average squared norm on $Q_j$ and its adjacent partition intervals in the rescaled metric $g_{R_j}$. In the torus case both parts are closed and coclosed. In the Heisenberg case, the integration by parts in \eqref{part i:eq:one-dimensional-harm-curl-control}, applied on this $Q_j$, bounds the coefficient of $\Omega_2$ in the exterior derivative of the angular part. The interior and boundary elliptic estimates used in Propositions \ref{part i:prop:one-dimensional-harm-affine-energy} and \ref{part i:prop:one-dimensional-central-energy}, applied separately to the radial and angular parts, therefore give uniform bounds for all covariant derivatives of $\zeta$ in the rescaled metric. Scaling back and removing the normalization, we obtain
\begin{equation}\label{part i:eq:derivative estimates on harmonic forms}
    R_j^k|\nabla^k\zeta(x)|_g
    \leq C_k\Big(\fint_{Q_j}|\zeta|_g^2\dd V_g\Big)^{1/2}
    \qquad (x\in Q_j,\ k\geq0).
\end{equation}

\subsubsection{Pointwise estimates for the harmonic coframe}
\label{part i:subsubsec:coframe}

We first prove that $\omega^0,\ldots,\omega^3$ form a coframe and (2) of Theorem \ref{part i:thm:one-dimensional-harmonic}. We use the same $Q_j$ as before and consider a constant linear combination $\zeta=c_0\dd u+\zeta_c$ of $\omega^0,\omega^1,\omega^2,\omega^3$. On each fiber $\widehat\Sigma_s$, we write as before
$$
    \mathfrak m_s(c_0,\zeta_c)=\frac{c_0^2}{\mathcal W_s}+\mathfrak m_s(0,\zeta_c),
$$
where the second term is the minimum of the weighted tangential energy among forms differing from $\zeta_c^\top$ by an exact form. The flux of $\zeta$ is $c_0$, and its tangential restriction belongs  to $[\zeta_c]$ since the restriction of $\dd u$ is exact. Thus $\mathfrak m_s(c_0,\zeta_c)$ is a lower bound for the weighted energy $\int_{\widehat\Sigma_s}|\zeta|_g^2\mathfrak N\,d\mu_s$ of $\zeta$ on $\widehat\Sigma_s$. On the other hand, applying the upper bounds $E_j\leq CM_j$ from the proofs of Propositions \ref{part i:prop:one-dimensional-harm-affine-energy} and \ref{part i:prop:one-dimensional-central-energy} separately to $c_0\dd u$ and $\zeta_c$ it follows
$$
    \int_{Q_j}|\zeta|_g^2\dd V_g\leq C\int_{R_j}^{R_{j+1}}\mathfrak m_s(c_0,\zeta_c)\dd s.
$$
Both $\mathfrak m_s(c_0,\zeta_c)$ and $\Vol(\widehat\Sigma_s)$ are uniformly comparable at any two levels in $Q_j$. Since $\dd V_g=\mathfrak N\dd\mu_s\dd s$ and $\mathfrak N$ is bounded above and below, the two energy bounds give, for every $s\in[R_j,R_{j+1}]$,
$$
    \fint_{Q_j}|\zeta|_g^2\dd V_g
    \leq C\frac{\mathfrak m_s(c_0,\zeta_c)}{\Vol(\widehat\Sigma_s)}
    \leq C\fint_{\widehat\Sigma_s}|\zeta|_g^2\dd\mu_s.
$$

We normalize $\zeta$ so that its average squared norm on $Q_j$ is one for $g$. The last inequality above gives $\sup_{\widehat\Sigma_s}|\zeta|_g\geq c$ on every fiber in $Q_j$. Since $R_j^{-1}\zeta$ has average squared norm one for $g_{R_j}$, the derivative estimate \eqref{part i:eq:derivative estimates on harmonic forms} gives $|\nabla\zeta|_g\leq C/R_j$ on $Q_j$. Each fiber has intrinsic diameter at most $C\varepsilon R_j$, so $|\zeta|_g$ varies by at most $C\varepsilon$ on that fiber. Taking $\varepsilon_0$ sufficiently small gives that $|\zeta|_g\geq c$ throughout $Q_j$. Using also the upper estimate, we obtain that, for every $x\in Q_j$,
\begin{equation}\label{part i:eq:harmonic coframe average estimate codim 3}
    C^{-1}\Big(\fint_{Q_j}|\zeta|_g^2\dd V_g\Big)^{1/2}
    \leq|\zeta(x)|_g
    \leq C\Big(\fint_{Q_j}|\zeta|_g^2\dd V_g\Big)^{1/2}.
\end{equation}
Consequently, a combination vanishing at one point of $Q_j$ vanishes throughout $Q_j$. When $\zeta$ vanishes, the coefficient $c_0,\ldots,c_3$ vanish as well. To see this, the flux of $\zeta$ being zero gives $c_0=0$. In the Heisenberg case, taking its exterior derivative gives $c_3=0$. In either case $\alpha^1,\ldots,\alpha^k$ form a basis for the $H^1$ of the torus, so the coefficients $c_1,\ldots,c_k$ vanish. Hence we have proven that when a linear combination $\zeta$ vanishes at one point, it vanishes identically and all of its coefficient vanishes, thus $\omega^0,\omega^1,\omega^2,\omega^3$ form a coframe up to the boundary.

At a point of the common fiber of two adjacent regions $Q_i,Q_{i+1}$, the preceding estimate \eqref{part i:eq:harmonic coframe average estimate codim 3} shows that the averages of $|\zeta|_g^2$ on the two regions are uniformly comparable. If $s(p_1)/2\leq s(p_2)\leq2s(p_1)$, the regions containing $p_1$ and $p_2$ are separated by at most a fixed number of $[R_j,R_{j+1}]$, since $R_{j+1}/R_j>\sqrt{2}$. Applying \eqref{part i:eq:derivative estimates on harmonic forms} on the region containing $p_1$ and the lower bound in \eqref{part i:eq:harmonic coframe average estimate codim 3} on the region containing $p_2$, we obtain
$$
    s(p_1)^k|\nabla^k\zeta(p_1)|_g\leq C_k|\zeta(p_2)|_g
$$
for every integer $k\geq0$. This proves Theorem \ref{part i:thm:one-dimensional-harmonic} (2).

We next show that $u$ increases along the flow of $\nabla s/|\nabla s|_g^2$, which is part of the claim in Theorem \ref{part i:thm:one-dimensional-harmonic} (1). Denote by $\partial_s$ the differentiation along this flow. For $\dd u$, the fiberwise minimum is $1/\mathcal W_s$. The two bounds $M_j\leq E_j\leq CM_j$ and the comparability of $\mathcal W_s$ and $\Vol(\widehat\Sigma_s)$ indicate
$$
    \fint_{Q_j}|\dd u|_g^2\dd V_g\sim\mathcal W_{R_j}^{-2}.
$$
Hence $|\nabla^k\dd u|_g\leq C_kR_j^{-k}\mathcal W_{R_j}^{-1}$ on $Q_j$. By the bound for $\II$ in \eqref{part i:eq:one-dimensional-geo-radial-estimates}, the tangential derivative of $\dd u(\nu_s)$ is at most $C/(R_j\mathcal W_{R_j})$. The diameter bound then shows that $\dd u(\nu_s)$ differs from its fiber average by at most $C\varepsilon/\mathcal W_{R_j}$. By the unit flux condition this average is $1/\Vol(\widehat\Sigma_s)$, which is uniformly comparable to $\mathcal W_{R_j}^{-1}$. Thus $\partial_su=\mathfrak N\dd u(\nu_s)$ is positive. Because $\mathcal W_s$ is uniformly comparable at radii differing by a factor of at most two, for every $R\in[s_-,s_+]$ and $R/2\leq s\leq2R$ in this interval we moreover have
\begin{equation}\label{part i:eq:one-dimensional-harm-radial-size}
    C^{-1}\mathcal W_R^{-1}\leq\partial_su\leq C\mathcal W_R^{-1},\qquad
    |\nabla^k\dd u|_g\leq C_k R^{-k}\mathcal W_R^{-1}\qquad(k\geq0).
\end{equation}

We now prove the diameter assertion in Theorem \ref{part i:thm:one-dimensional-harmonic} (1). Fix $x\in\widehat\Omega$ and put $R=s(x)$. Since $\partial_su>0$ and $u$ is constant on each boundary fiber, every flow line intersects $\{u=u(x)\}$ exactly once. By \eqref{part i:eq:one-dimensional-harm-radial-size}, the oscillation of $u$ on $\widehat\Sigma_R$ is at most $C\varepsilon R/\mathcal W_R$. The lower bound for $\partial_su$ then implies that $|s-R|\leq C\varepsilon R$ on $\{u=u(x)\}$. In this region the fiber metrics are uniformly comparable to $\mathsf{g}_R$ by \eqref{part i:eq:one-dimensional-geo-first-variation}. For any two points $(s_1,z_1),(s_2,z_2)$ on this level, we have
$$
\frac{c}{\mathcal W_R}|s_1-s_2|
\leq |u(s_1,z_1)-u(s_2,z_1)|
= |u(s_2,z_2)-u(s_2,z_1)|
\leq \frac{C}{\mathcal W_R}d_{\mathsf{g}_R}(z_1,z_2).
$$
Thus the projection onto $\widehat\Sigma_R$ along the flow is uniformly bi-Lipschitz. In particular,
\begin{equation}\label{part i:eq:one-dimensional-harm-small-level}
    \diam\{u=u(x)\}\leq C\diam\widehat\Sigma_R\leq C\varepsilon s(x).
\end{equation}

Finally,  we finish the proof of Theorem \ref{part i:thm:one-dimensional-harmonic} by showing that $\widehat\Phi:\widehat\Omega\to u(\widehat\Omega)\times P$ is a diffeomorphism. The pullbacks of $\dd\tau,\sigma^1,\sigma^2,\sigma^3$ under $\widehat\Phi$ form a coframe by the preceding Section \ref{part i:subsubsec:coframe}, so $\widehat\Phi$ is a local diffeomorphism. This holds up to the boundary since $u$ is constant on each boundary fiber and $\partial_su>0$. So $\widehat\Phi$ is a finite covering. Both fundamental groups of $\widehat\Omega$ and $u(\widehat\Omega)\times P$ are identified with $\Gamma$, and its lift $\widetilde\Phi$ is equivariant for the action of $\Gamma$. Thus $\widehat\Phi$ induces an isomorphism of fundamental groups, so the covering has degree one. This proves Theorem \ref{part i:thm:one-dimensional-harmonic} (1).

\subsubsection{The developing map and the comparison metrics}
\label{part i:subsubsec:developing map}
In Section \ref{part i:subsubsec:developing map} we prove 
Corollary \ref{part i:cor:one-dimensional-harmonic-scales}. Note that the developing map defined before Theorem \ref{part i:thm:one-dimensional-harmonic} provides a harmonic coordinates on the universal cover $\widetilde\Omega$. To see this, $u$ is clearly harmonic. In the torus case $(X,Y,Z)$ is harmonic due to the coclosedness of $\alpha^1,\alpha^2,\alpha^3$; in the Heisenberg case $X,Y$ are harmonic for the same reason. As for $Z$ in the Heisenberg case, recall that $\widetilde\eta=\dd Z+\frac m2(X\dd Y-Y\dd X)$. Since $X$ and $Y$ are harmonic, we have
$$
    \dd^*(X\dd Y-Y\dd X)=-\langle\dd X,\dd Y\rangle+\langle\dd Y,\dd X\rangle=0.
$$
It follows from $\dd^*\widetilde\eta=0$ that $Z$ is harmonic as well.

We now prove Corollary \ref{part i:cor:one-dimensional-harmonic-scales}. We first prove the comparability between $h_j$ and $g$. Recall that $I_j=[u_j,u_{j+1}]$ and $u_j=u(\gamma(R_j))$. For $x\in u^{-1}(I_i)$ there is a unique $R\in[R_i,R_{i+1}]$ such that $u(x)=u(\gamma(R))$. By \eqref{part i:eq:one-dimensional-harm-small-level}, the intrinsic distance from $x$ to $\gamma(R)$ on this level is at most $C\varepsilon R$. The bound for $|\dd s|_g$ therefore gives $|s(x)-R|\leq C\varepsilon R$. In particular, $s$ is uniformly comparable to $R_j$ on $u^{-1}(I_i)$ whenever $|i-j|\leq1$. We then define $a_j>0$ and the positive definite matrix $H_j$ by
$$
    a_j^{-2}=\fint_{u^{-1}(I_j)}|\dd u|_g^2\dd V_g,\qquad
    (H_j^{-1})^{AB}=\fint_{u^{-1}(I_j)}\langle\omega^A,\omega^B\rangle_g\dd V_g
    \qquad(1\leq A,B\leq3).
$$
For simplicity we also write $H_j$ for the metric $(H_j)_{AB}\sigma^A\sigma^B$ on $P$, and set $h_j=\widehat\Phi^*(a_j^2\dd\tau^2+H_j)$. Each $\omega^A$, $1\leq A\leq3$, is coclosed and has zero normal component on the inner boundary at $s_-$. By the divergence theorem its flux across each $u$-level is zero. Writing $\nu_\tau$ for the unit normal to $\{u=\tau\}$ towards the increasing $u$ direction, we have
$$
    \int_{u^{-1}(I_j)}\langle\dd u,\omega^A\rangle_g\dd V_g
    =\int_{u_j}^{u_{j+1}}\left(\int_{\{u=\tau\}}\omega^A(\nu_\tau)\dd\mu_\tau\right)\dd\tau=0.
$$
Consequently by the definitions of $a_j$ and $H_j$, for every constant linear combination $\zeta$ of $\omega^0,\omega^1,\omega^2,\omega^3$, we have
$$
    |\zeta|_{h_j}^2=\fint_{u^{-1}(I_j)}|\zeta|_g^2\dd V_g.
$$ 
For $x\in u^{-1}(I_i)$ with $|i-j|\leq1$, Theorem \ref{part i:thm:one-dimensional-harmonic} (2) compares $|\zeta(x)|_g^2$ with this average.  Applying this comparison to every $\zeta$ we get $C^{-1}h_j\leq g\leq Ch_j$ on $u^{-1}(I_i)$. In particular, $h_j$ and $h_{j+1}$ are uniformly comparable on their overlap.

We then prove the diameter bound in Corollary \ref{part i:cor:one-dimensional-harmonic-scales}.  By \eqref{part i:eq:one-dimensional-harm-radial-size}, $|\dd u|_g$ is uniformly comparable to $\mathcal W_{R_j}^{-1}$ on $u^{-1}(I_j)$, so $a_j$ is uniformly comparable to $\mathcal W_{R_j}$. Integrating the estimate for $\partial_su$ along $\gamma$ from $R_j$ to $R_{j+1}$ gives $a_j(u_{j+1}-u_j)\sim R_{j+1}-R_j\sim R_j$. The restriction of $\widehat\Phi$ identifies the $u_j$-level with $P$ and its induced $h_j$-metric with $H_j$. The metric comparison on this level and \eqref{part i:eq:one-dimensional-harm-small-level} give $\diam(P,H_j)\leq C\varepsilon R_j$.

Finally, to prove the derivative estimate in \eqref{part i:eq:one-dimensional-harm-block-metric-statement},  we choose an orthonormal coframe for $R_j^{-2}h_j$ consisting of $\xi^0=a_j\dd u/R_j$ and three constant linear combinations $\xi^1,\xi^2,\xi^3$ of the angular forms. Each $\xi^A$ has average squared norm one on $u^{-1}(I_j)$ for $g_{R_j}$. Theorem \ref{part i:thm:one-dimensional-harmonic} (2) therefore bounds all its $g_{R_j}$-covariant derivatives on $u^{-1}(I_i)$ for $|i-j|\leq1$. Since $R_j^{-2}h_j=\sum_{A=0}^3\xi^A\otimes\xi^A$, the same bounds hold for the covariant derivatives of $R_j^{-2}h_j$. The two rescaled metrics are uniformly equivalent, so the formula for the difference of their Levi-Civita connections bounds this difference and all its $g_{R_j}$-covariant derivatives. Applying the connection difference to $g_{R_j}$ and differentiating gives uniform bounds for its covariant derivatives with respect to $R_j^{-2}h_j$. Scaling back gives $|(\nabla^{h_j})^k g|_{h_j}\leq C_kR_j^{-k}$ on $u^{-1}(I_j)$ for every $k\geq1$. This completes the proof of Corollary \ref{part i:cor:one-dimensional-harmonic-scales}.

\subsection{Diameter control}\label{part i:subsec:one-dimensional-estimates}

Throughout this subsection we work under the assumption of \eqref{part i:eq:one-dimensional-geo-width}. By uniqueness, the harmonic function $u$ from Theorem \ref{part i:thm:one-dimensional-harmonic} is invariant under the finite deck transformation group so descends to $\Omega$, and for simplicity we use $u$ also for the induced function on $\Omega$. Recall that $I_j=[u_j,u_{j+1}]$ corresponds to the scale $R_j$, with $R_0=s_-$ and $u_0=0$. Theorem \ref{part i:thm:one-dimensional-harmonic} bounds the diameter of every $u$-level with value in $I_j$ by $C\varepsilon R_j$. In the following, we show that a small normalized diameter on the inner boundary at $s_-$ gives a correspondingly small bound on the normalized diameter across all the scales, provided \eqref{part i:eq:one-dimensional-geo-width} holds on these scales.

\begin{proposition}\label{part i:prop:one-dimensional-diameter}
If $\varepsilon$ in \eqref{part i:eq:one-dimensional-geo-width} is sufficiently small, then on $\widehat\Omega$ we have
\begin{equation}\label{part i:eq:small diameter propogation}
    \frac{\diam \bigl(u^{-1}(\tau)\bigr)}{R_j}
    \leq C\frac{\diam \widehat\Sigma_{s_-}}{s_-}
    \qquad\text{for every }\tau\in I_j.
\end{equation}
The same estimate holds for the fibers in $\Omega$, with $\Sigma_{s_-}$ on the right. The constant $C$ is independent of $s_+/s_-$.
\end{proposition}

We briefly explain the idea of the proof. To prove the proposition, we average the metric $g$ in the harmonic coordinates and estimate the Ricci curvature of the averaged metric. The averaged metric will be almost Ricci-flat with a small error. The estimate is summable over the scales $R_j$, which allows us to integrate the Ricci equations from the inner boundary to any later harmonic fiber, and leads to \eqref{part i:eq:small diameter propogation}. In the rest of Section \ref{part i:subsec:one-dimensional-estimates}, we prove this proposition.

\subsubsection{Averaging in harmonic coordinates}

We first recall the setup from Section \ref{part i:subsec:one-dimensional-harmonic}. By Theorem \ref{part i:thm:one-dimensional-harmonic}, the diffeomorphism $\widehat\Phi$ and its lift $\widetilde\Phi$ identify
$$
    \widehat\Omega\cong u(\widehat\Omega)\times P,\qquad
    \widetilde\Omega\cong u(\widehat\Omega)\times N,\qquad
    P=\Gamma\backslash N.
$$
In these coordinates $N$ acts on $\widetilde\Omega$ by left translations $(\tau,z)\mapsto(\tau,az)$ for $a\in N$. This action preserves each lifted $u$-level and induces a local nilpotent action on $\widehat\Omega$.

Recall also the partition of $[s_-,s_+]$ into intervals $[R_j,R_{j+1}]$ with $\sqrt{2}<R_{j+1}/R_j<4\sqrt{2}$. As before, we write
$$
    u_j=u(\gamma(R_j)),\qquad I_j=[u_j,u_{j+1}],\qquad
    \widehat\Omega_j=u^{-1}(I_j),\qquad 0\leq j\leq J.
$$
On each $\widehat\Omega_j$ we use the comparison metric $h_j$ from Corollary \ref{part i:cor:one-dimensional-harmonic-scales}.

Let $E_0,\ldots,E_3$ be the frame dual to $\omega^0=\dd u,\omega^1,\omega^2,\omega^3$. Then $E_0=\partial_u$ and $E_1,E_2,E_3$ lift to left-invariant vector fields on $N$. We denote by $\dd\nu$ the measure on $P$ induced by the Haar measure on $N$, normalized so that $\int_P\dd\nu=1$. With our choice of periods in Section \ref{part i:subsec:one-dimensional-harmonic}, we have
$$
    \dd\nu=\omega^1\wedge\omega^2\wedge\omega^3.
$$
Since $N$ is nilpotent, the Haar measure is also invariant under right translations, which are the flows of the left-invariant vector fields. As $\dd\nu$ is independent of $u$, all four vector fields $E_a$ have zero divergence with respect to $\dd u\dd\nu$.

We now construct an averaged metric $g_{\mathrm{av}}$ for which $(\widetilde u,X,Y,Z)$ remain harmonic coordinates on $\widetilde\Omega$. Write $g=g_{ab}\omega^a\omega^b$ and $\dd V_g=\mu\dd u\dd\nu$, where $\mu=\sqrt{\det(g_{ab})}$. We put
$$
    A^{ab}=\mu g^{ab},\qquad
    \overline A^{ab}(u)=\int_P A^{ab}(u,z)\dd\nu(z).
$$
One can recover the metric $g$ from $A$ by $g=T(A)=(\det A)^{1/2}A^{-1}$, so we define the averaged metric as $g_{\mathrm{av}}=T(\overline A)$. The advantage of averaging $A$ instead of the metric $g$ directly is that the equations $\dd_g^*\omega^a=0$ are linear in $A$. In fact, since each $E_b$ has zero divergence with respect to $\dd u\dd\nu$, the equations $\dd_g^*\omega^a=0$ take the form
\begin{equation}\label{part i:eq:one-dimensional-est-divergence}
    \sum_{b=0}^3 E_b A^{ba}=0\qquad(0\leq a\leq3).
\end{equation}
From the definition of $\overline A$, we obtain $\partial_u\overline A^{0a}=0$. Thus $\overline A$ satisfies \eqref{part i:eq:one-dimensional-est-divergence}, and by linearity so does $\overline A+\lambda(A-\overline A)$ for every $0\leq\lambda\leq1$. The forms $\omega^a$ are therefore coclosed for all the metrics corresponding to $\overline A+\lambda(A-\overline A)$. By the same argument as in Section \ref{part i:subsubsec:developing map}, $(\widetilde u,X,Y,Z)$ are harmonic coordinates for each of these metrics. To write $g_{\mathrm{av}}$ explicitly, we notice that $\overline A^{0a}$ is the flux of $\omega^a$ across each $u$-level. Since $\omega^a$ with $1\leq a\leq3$ has zero normal boundary value and is coclosed under $g$, by divergence theorem we know they all have zero flux. Together with \eqref{part i:eq:one-dimensional-harm-radial-problem}, we have
$$
    \overline A(u)=\begin{pmatrix}1&0\\0&C(u)\end{pmatrix}.
$$
Consequently,
\begin{equation}\label{part i:eq:averaged metric}
    g_{\mathrm{av}}=(\det G)\dd u^2+G_{ik}(u)\omega^i\omega^k,
    \qquad G=(\det C)^{1/2}C^{-1}.
\end{equation}
For each $u$, the metric $G(u)$ lifts to a left-invariant metric on $N$. Finally, each deck transformation $f$ for the cover $\widehat\Omega\to\Omega$ fixes $u$ and, by uniqueness in \eqref{part i:eq:one-dimensional-harm-angular-problem}, acts on the torus forms $\alpha^k$ by a constant matrix $B$. In the Heisenberg case, $f^*\eta-(\det B)\eta$ is closed and coclosed with zero normal component, hence it is a constant linear combination of $\alpha^1,\alpha^2$. Thus the deck transformations act on the angular coframe by constant matrices and preserve the measure $\dd\nu$ of mass one. The averaging commutes with pullback by these transformations, so $g_{\mathrm{av}}$ descends to $\Omega$.

We show that $g_{\mathrm{av}}$ and $h_j$ are comparable on $\widehat\Omega_j$. By Corollary \ref{part i:cor:one-dimensional-harmonic-scales}, we have $g\sim h_j$ on $\widehat\Omega_j$. Since the coefficients of $h_j$ in the coframe $\omega^0,\ldots,\omega^3$ are constant, for each $u\in I_j$ we have
$$
    \overline A(u)=\int_P(\det g)^{1/2}g^{-1}\dd\nu
    \sim\int_P(\det h_j)^{1/2}h_j^{-1}\dd\nu
    =(\det h_j)^{1/2}h_j^{-1}.
$$
It follows that $g_{\mathrm{av}}=T(\overline A)\sim h_j$ on $\widehat\Omega_j$. We next introduce the arclength coordinate $t$ for $g_{\mathrm{av}}$ by
$$
    t(u)=s_-+\int_0^u\sqrt{\det G(v)}\dd v.
$$
In this coordinate the averaged metric becomes $g_{\mathrm{av}}=\dd t^2+G(t)$, where $G(t)$ denotes the metric on $P$. For later use we observe that $t(u)\sim R_j$ for every $u\in I_j$: by the comparison of $g_{\mathrm{av}}$ and $h_j$,
$$
    t'(u)=|\partial_u|_{g_{\mathrm{av}}}\sim|\partial_u|_{h_j}=a_j
    \qquad\text{on }I_j.
$$
We integrate over $I_j$ and use \eqref{part i:eq:one-dimensional-harm-block-metric-statement} to obtain
$$
    t(u_{j+1})-t(u_j)\sim a_j|I_j|\sim R_j\sim R_{j+1}-R_j.
$$
Since $t(u_0)=s_-=R_0$, after summing over $I_j$, we obtain $t(u_j)\sim R_j$. For $u\in I_j$, the assertion then follows from $t(u_j)\leq t(u)\leq t(u_{j+1})$ and $R_{j+1}\sim R_j$.

\subsubsection{Decay of error}
\label{part i:subsubsec:decay-of-noninvariant}

Our goal in Section \ref{part i:subsubsec:decay-of-noninvariant} is to estimate the Ricci curvature of $g_{\mathrm{av}}$. Recall that $g=T(A)$ and $g_{\mathrm{av}}=T(\overline A)$. Since $g$ is Ricci-flat, it suffices to estimate the error $e=A-\overline A$ in our averaging process up to its second derivatives. We first prove in Lemma \ref{part i:lem:one-dimensional-est-energy} that the average of $|e|^2$ decays exponentially away from the two boundary intervals in the partition by $[R_{j},R_{j=+}]$. In Proposition \ref{part i:prop:one-dimensional-est-ricci-error} we then use interpolation to obtain the $C^2$ estimate for $g-g_{\mathrm{av}}$ and the Ricci curvature estimate for $g_{\mathrm{av}}$.

On each $\widehat\Omega_j$, let $\mu_j$ be the constant such that $\dd V_{h_j}=\mu_j\dd u\dd\nu$. We use the comparison metric $h_j$ to measure $e$ and define
$$
    |e|_j=\big|\mu_j^{-1}e^{ab}E_a\otimes E_b\big|_{h_j},\qquad
    \mathcal E_j=\frac{1}{|I_j|}\int_{I_j}\int_P|e|_j^2\dd\nu\dd u.
$$
To estimate $e$, we normalize the harmonic coordinates on $\widetilde\Omega$ so that the coefficients of $R_j^{-2}h_j$ and $R_j^{-2}g$ have uniform $C^k$ bounds. Fix $j$ and choose an orthonormal basis $V_1,V_2,V_3$ of the Lie algebra of $N$ with respect to the invariant metric $R_j^{-2}H_j$. In the Heisenberg case we choose $V_3$ in the center and write $[V_1,V_2]=-\kappa_j V_3$. We take $a_j(\widetilde u-u_j)/R_j$ as the first coordinate and, near each $q\in N$, use the fiber coordinates $(v^1,v^2,v^3)$ defined by
$$
    (v^1,v^2,v^3)\longmapsto q\exp_N(v^1V_1+v^2V_2+v^3V_3).
$$
Since left translations on $N$ are affine in $(X,Y,Z)$, these four coordinates are affine functions of $(\widetilde u,X,Y,Z)$ and are therefore harmonic. As $a_j|I_i|/R_j\sim1$ for $|i-j|\leq1$, we may use coordinate balls of fixed radius over $\widehat\Omega_j$.

\begin{lemma}\label{part i:lem:one-dimensional-est-energy}
For $\varepsilon$ sufficiently small and every $0\leq j\leq J$, we have
$$
    \mathcal E_j\leq C\varepsilon^2(2^{-j}+2^{j-J}).
$$
\end{lemma}

\begin{proof}
To prove the lemma, we will show that
$$
    4\mathcal E_j\leq\mathcal E_{j-1}+\mathcal E_{j+1}
    \qquad(1\leq j\leq J-1).
$$
We use $\int_P e\dd\nu=0$ twice, first to eliminate the term involving $\Ric(g_{\mathrm{av}})$ in the energy estimate for $e$ and then to apply the Poincar\'e inequality on each fiber.

Let $\xi^1,\xi^2,\xi^3$ be the left-invariant coframe dual to $V_1,V_2,V_3$ and put $\xi^0=a_j\dd\widetilde u/R_j$. Then $R_j^{-2}h_j=\sum_{a=0}^3(\xi^a)^2$. In the torus case we have $\xi^i=\dd v^i$ for $1\leq i\leq3$. In the Heisenberg case, as in Section \ref{part i:subsec:one-dimensional-harmonic}, we have
$$
    \xi^1=\dd v^1,\qquad \xi^2=\dd v^2,\qquad
    \xi^3=\dd v^3+\frac{\kappa_j}{2}(v^1\dd v^2-v^2\dd v^1).
$$
In particular, $\dd\xi^3=\kappa_j\xi^1\wedge\xi^2$. By the proof of Corollary \ref{part i:cor:one-dimensional-harmonic-scales}, the covariant derivatives of $\xi^a$ with respect to $R_j^{-2}g$ are uniformly bounded. Since $g\sim h_j$, we obtain
$$
    |\kappa_j|=|\dd\xi^3|_{R_j^{-2}h_j}\leq C.
$$
Thus in both cases the coefficients of $R_j^{-2}h_j$ and its inverse have uniform $C^k$ bounds on coordinate balls of fixed radius introduced above for every $k\geq0$. By \eqref{part i:eq:one-dimensional-harm-block-metric-statement}, the coefficients of $R_j^{-2}g$ and its inverse also have uniform $C^k$ bounds. Write $D$ for componentwise differentiation along the fields $E_a$, with derivative indices measured using $h_j$. In the orthonormal coframe $\xi^0,\ldots,\xi^3$ of $R_j^{-2}h_j$, the volume density of $R_j^{-2}g$ is $\mu/\mu_j$. By the definition of $A$ and the above estimates, we have $|D^kA|_j\leq C_kR_j^{-k}$. Since $\partial_u$ commutes with integration against $\dd\nu$ and $\overline A$ is constant on each fiber, we obtain
$$
    |D^kA|_j+|D^k\overline A|_j\leq C_kR_j^{-k}
    \qquad\text{on }\widehat\Omega_i,\quad |i-j|\leq1.
$$

We now derive the equation for $e$. Recall that the coordinates above are harmonic for $T(B)$ along the entire segment $B=\overline A+\lambda e$, $0\leq\lambda\leq1$. In the frame $E_a$ we write
$$
    \mathcal F(B)=-2(DT_B)^{-1}\bigl(\Ric(T(B))\bigr).
$$
In harmonic coordinates the principal part of $-2\Ric$ is the scalar Laplacian acting on each metric coefficient. Derivatives of the frame contribute only lower order terms, so the second order part of $\mathcal F(B)$ is $[T(B)^{-1}]^{ab}E_aE_b B$ by the chain rule. We integrate the derivative of $\mathcal F(\overline A+\lambda e)$ in $\lambda$ from $0$ to $1$. Since $\Ric(g)=0$, we obtain
$$
    Le=\mathcal F(A)-\mathcal F(\overline A)=-\mathcal F(\overline A),
    \qquad L=\mathsf a^{ab}E_aE_b+\mathsf b^aE_a+\mathsf c.
$$
The principal coefficient $\mathsf a^{ab}=\int_0^1[T(\overline A+\lambda e)^{-1}]^{ab}\dd\lambda$ is uniformly comparable to $h_j^{-1}$. Since $A,\overline A\sim\mu_j h_j^{-1}$, we have
$$
    C^{-1}\mu_j h_j^{-1}\leq B\leq C\mu_j h_j^{-1}
    \qquad\text{for every }0\leq\lambda\leq1.
$$ 
The derivative estimates for $A$ and $\overline A$ therefore bound the coefficients of $L$ at unit scale. In the original scale we have
$$
    R_j(|D\mathsf a|+|\mathsf b|)+R_j^2|\mathsf c|\leq C
    \qquad\text{on }\widehat\Omega_i,\quad |i-j|\leq1.
$$

For $1\leq j\leq J-1$, choose a cutoff $\chi(u)$ supported in the interior of $I_{j-1}\cup I_j\cup I_{j+1}$, equal to one on $I_j$, with $|\dd\chi|_{h_j}\leq C/R_j$. We test the equation for $e$ against $\chi^2e$ using the inner product defining $|\cdot|_j$. Since the lift of $g_{\mathrm{av}}$ is invariant under left translations by $N$, the entries of $\mathcal F(\overline A)$ depend only on $u$. Hence on each fiber
$$
    \int_P\langle\mathcal F(\overline A),\chi^2e\rangle_j\dd\nu
    =\chi^2\left\langle\mathcal F(\overline A),\int_P e\dd\nu\right\rangle_j=0.
$$
Each $E_a$ has zero divergence with respect to $\dd u\dd\nu$. After integration by parts, we use the coefficient bounds and the Cauchy--Schwarz inequality to absorb half of the gradient term and obtain
$$
    \int\chi^2|De|_j^2\dd\nu\dd u
    \leq\frac{C}{R_j^2}\int_{\widehat\Omega_{j-1}\cup\widehat\Omega_j\cup\widehat\Omega_{j+1}}|e|_j^2\dd\nu\dd u.
$$
On $(P,H_j)$ we have $|\sec_{H_j}|\leq C/R_j^2$ and $\diam(P,H_j)\leq C\varepsilon R_j$, and the normalized volume measure is $\dd\nu$. Since each entry of $e$ has mean zero on $P$, the Poincar\'e inequality on $(P,H_j)$ yields
$$
    \int_P|e|_j^2\dd\nu\leq C\varepsilon^2R_j^2\int_P|De|_j^2\dd\nu.
$$
We integrate over $I_j$, where $\chi=1$, and use the bound for the integral of $\chi^2|De|_j^2$. Since $|\cdot|_i\sim|\cdot|_j$ and $|I_i|\sim|I_j|$ for $|i-j|\leq1$, we obtain
$$
    \mathcal E_j\leq C\varepsilon^2(\mathcal E_{j-1}+\mathcal E_j+\mathcal E_{j+1}).
$$
For $\varepsilon$ sufficiently small we thus have $4\mathcal E_j\leq\mathcal E_{j-1}+\mathcal E_{j+1}$, so $\mathcal E_j\leq\frac12\max\{\mathcal E_{j-1},\mathcal E_{j+1}\}$. Each step changes the index by one, so we may iterate this inequality $\min\{j,J-j\}$ times. We then use $\mathcal E_i\leq C\varepsilon^2$ for all $i$ to conclude that
$$
    \mathcal E_j\leq C\varepsilon^2 2^{-\min\{j,J-j\}}
    \leq C\varepsilon^2(2^{-j}+2^{j-J}).
$$
\end{proof}

We now estimate the difference between $g$ and $g_{\mathrm{av}}$ up to second order. For each $0\leq j\leq J$, put
$$
    D_j=\sup_{\widehat\Omega_j}\sum_{k=0}^2 R_j^k\big|(\nabla^{h_j})^k(g-g_{\mathrm{av}})\big|_{h_j},
$$
which is basically the error introduced by the average. We define $D(t)=D_j$ on $t(I_j)$, choosing either value at a common endpoint of the interval $t(I_j)$. For the diameter estimate in the next subsection, we will need a bound on the integral of $\sqrt{D(t)}/t$ independent of $J$.

\begin{proposition}\label{part i:prop:one-dimensional-est-ricci-error}
For $\varepsilon$ sufficiently small, we have
$$
    \max_{0\leq j\leq J}D_j\leq C\varepsilon,\qquad
    \sum_{j=0}^J\sqrt{D_j}\leq C\varepsilon^{1/10}.
$$
Moreover,
\begin{equation}\label{part i:eq:one-dimensional-est-ricci-error-integral}
    |\Ric(g_{\mathrm{av}})|_{g_{\mathrm{av}}}\leq CD(t)t^{-2},\qquad
    \int_{t(0)}^{t(u_{J+1})}\sqrt{D(t)}\frac{\dd t}{t}\leq C\varepsilon^{1/10}.
\end{equation}
\end{proposition}

\begin{proof}
We first show that $D_j\leq C\varepsilon$ for every $0\leq j\leq J$. Recall that $g=T(A)$ and $g_{\mathrm{av}}=T(\overline A)$. By the chain rule and the estimates for $A$, $\overline A$ and the coframe $\xi^0,\ldots,\xi^3$ in the proof of Lemma \ref{part i:lem:one-dimensional-est-energy}, we have
$$
    D_j\leq C\sum_{k=0}^2 R_j^k\sup_{\widehat\Omega_j}|D^ke|_j.
$$
Each component of $e$ has zero average on every fiber. Since $E_0=\partial_u$ commutes with fiber averaging and the flows of $E_1,E_2,E_3$ preserve $\dd\nu$, each component of $D^ke$ also has zero average. Thus for $u\in I_j$ and $0\leq k\leq2$,
$$
    \sup_P|D^ke(u,\cdot)|_j
    \leq \diam(P,H_j)\sup_P|D^{k+1}e(u,\cdot)|_j
    \leq C\varepsilon R_j^{-k},
$$
where we used $\diam(P,H_j)\leq C\varepsilon R_j$ and $|D^{k+1}e|_j\leq C R_j^{-k-1}$. This proves the uniform bound for $D_j$.

To bound $\sum_{j=0}^J\sqrt{D_j}$ independently of $J$, we use the decay of $\mathcal E_j$ in Lemma \ref{part i:lem:one-dimensional-est-energy}. Fix $1\leq j\leq J-1$. In the harmonic coordinates $x$ introduced before the lemma, let $U$ be a ball centered at a lift of any point of $\widehat\Omega_j$. Since $a_j|I_i|/R_j\sim1$ for $|i-j|\leq1$, we can choose a fixed radius small enough that $U$ projects into $\widehat\Omega_{j-1}\cup\widehat\Omega_j\cup\widehat\Omega_{j+1}$. At each $u$, the slice of $U$ lies in a ball of bounded radius in $(N,R_j^{-2}H_j)$. By the counting argument for \eqref{part i:eq:one-dimensional-geo-lifted-fiber-integral}, the integral of $|e(u,\cdot)|_j^2$ over this ball is bounded by $C\int_P|e(u,z)|_j^2\dd\nu(z)$. Here $\dd x=(a_j/R_j)\dd\widetilde u\dd V_{R_j^{-2}H_j}$. We integrate in $\widetilde u$ and use $|\cdot|_j\sim|\cdot|_i$ for $|i-j|\leq1$ to obtain
$$
    \int_U|e|_j^2\dd x
    \leq C\sum_{|i-j|\leq1}\frac{a_j|I_i|}{R_j}\mathcal E_i
    \leq C\sum_{|i-j|\leq1}\mathcal E_i.
$$
One can then interpolate between this $L^2$ estimate and the uniform $C^3$ bound for $e$. By interpolation, we have at the center of $U$
$$
    \sum_{|\alpha|\leq2}|\partial_x^\alpha e|_j
    \leq C\Big(\int_U|e|_j^2\dd x\Big)^{1/10}
    \leq C\Big(\sum_{|i-j|\leq1}\mathcal E_i\Big)^{1/10}.
$$
The vector fields dual to $\xi^0,\ldots,\xi^3$ have uniformly bounded coefficients and first derivatives in these coordinates. Thus the above estimate also bounds $R_j^k|D^ke|_j$ for $0\leq k\leq2$. Since the center of $U$ can be chosen over any point of $\widehat\Omega_j$, we conclude that
$$
    D_j\leq C\Big(\sum_{|i-j|\leq1}\mathcal E_i\Big)^{1/10}.
$$
For $1\leq j\leq J-1$, the decay estimate in Lemma \ref{part i:lem:one-dimensional-est-energy} now implies
$$
    \sqrt{D_j}\leq C\varepsilon^{1/10}
    \left(2^{-j/20}+2^{-(J-j)/20}\right).
$$
Both geometric series have sums bounded independently of $J$. Since $D_0,D_J\leq C\varepsilon$, we obtain $\sum_{j=0}^J\sqrt{D_j}\leq C\varepsilon^{1/10}$.

Finally, the Ricci tensor depends smoothly on the metric coefficients and their derivatives up to order two. Since $\Ric(g)=0$, the definition of $D_j$ and the uniform bounds for the rescaled metrics imply
$$
    R_j^2|\Ric(g_{\mathrm{av}})|_{g_{\mathrm{av}}}\leq CD_j
    \qquad\text{on }\widehat\Omega_j.
$$
As $t(u)\sim R_j$ on $I_j$, we have $|\Ric(g_{\mathrm{av}})|_{g_{\mathrm{av}}}\leq CD(t)t^{-2}$ and
$$
    \int_{t(0)}^{t(u_{J+1})}\sqrt{D(t)}\frac{\dd t}{t}
    =\sum_{j=0}^J\sqrt{D_j}\log\frac{t(u_{j+1})}{t(u_j)}
    \leq C\sum_{j=0}^J\sqrt{D_j}\leq C\varepsilon^{1/10}.
$$
\end{proof}

\subsubsection{Evolution of the fiber diameter}

We now use \eqref{part i:eq:one-dimensional-est-ricci-error-integral} to prove Proposition \ref{part i:prop:one-dimensional-diameter}. Recall that in the arclength coordinate $t$ the metric in \eqref{part i:eq:averaged metric} takes the form $g_{\mathrm{av}}=\dd t^2+G(t)$. Put $t_0=t(0)=s_-$. Since $g\sim g_{\mathrm{av}}$ and $t(u)\sim R_j$ on $I_j$, it suffices to show that
$$
    \frac{\diam(P,G(t))}{t}\leq C\frac{\diam(P,G(t_0))}{t_0}
    \qquad\text{for }t_0\leq t\leq t(u_{J+1}),
$$
where $C$ is independent of $s_+/s_-$.

We call the level sets of $u$ as harmonic fibers. With respect to $g_{\mathrm{av}}$ and the unit normal $\partial_t$, their shape operator $S$ and mean curvature $H$ are
$$
    S=\frac12G^{-1}G',\qquad H=\tr S,
$$
where the prime denotes differentiation in $t$. Since the fibers are totally geodesic for $h_j$, the first derivative bounds in \eqref{part i:eq:one-dimensional-harm-block-metric-statement} and Proposition \ref{part i:prop:one-dimensional-est-ricci-error} imply $|S|\leq C/R_j\leq C/t$ on $\widehat\Omega_j$. We first use the Ricci-flatness of $g$ to bound $H$ from below.

\begin{lemma}\label{part i:lem:one-dimensional-est-mean-curvature}
On every harmonic fiber we have $H(t)\geq-CD(t)/t$.
\end{lemma}

\begin{proof}
Fix a harmonic fiber in $M$ and denote its mean curvature with respect to $g$ and the normal pointing towards increasing $u$ by $H_g$. Since $u$ increases along the flow of $\nabla\rho/|\nabla\rho|^2$ and is constant on each boundary fiber, the harmonic fiber separates the compact region containing $p$ from the unbounded exterior. A limit of minimizing segments from the fiber to points tending to infinity in the exterior is an outward normal ray minimizing distance from the fiber. Let $x$ be its initial point. Along the ray the mean curvature of the parallel hypersurfaces satisfies the Riccati inequality $H_g'\leq-H_g^2/3$, where the derivative is taken with respect to distance along the ray. If $H_g(x)<0$, the ray would have a focal point in finite time. Thus $H_g(x)\geq0$. At a lift of $x$ to $\widehat\Omega$, the $C^1$ bound in the definition of $D_j$ implies $|H_g(x)-H(t)|\leq CD(t)/t$. Since $H(t)$ is constant on the fiber, the assertion follows.
\end{proof}

In the Heisenberg case we will estimate the quotient metric on the base torus of the central circle bundle. The following lemma allows us to control the diameter of the entire fiber by that of the base.

\begin{lemma}\label{part i:lem:one-dimensional-est-nil-diameter}
For every invariant metric $G$ on $P=\Gamma\backslash\mathcal H^3$ with quotient metric $h$ on $\T^2$, we have $\diam(P,G)\leq C\diam(\T^2,h)$ for a universal constant $C$.
\end{lemma}

\begin{proof}
Put $d=\diam(\T^2,h)$. Choose a shortest nonzero lattice vector $U$ of the flat torus and complete it to an oriented lattice basis $U,V$. Then $|U|\leq2d$. By adding an integer multiple of $U$ to $V$ we may assume that the component of $V$ along $U$ has length at most $|U|/2$. The length of its perpendicular component is the circumference of the quotient circle obtained by projecting onto $U^\perp$, hence is at most $2d$. Thus $|U|+|V|\leq Cd$.

We claim that any two points on the same central circle can be joined by a horizontal path of length at most $Cd$. In the coframe of Section \ref{part i:subsec:one-dimensional-harmonic}, the connection orthogonal to the central circles is $\sigma^3+b_1\sigma^1+b_2\sigma^2$ for constants $b_1,b_2$, so its curvature is $m\sigma^1\wedge\sigma^2$. In the universal cover of $\T^2$, take the parallelogram with sides $U,\lambda V$ based at a lift of the common projection of the two points. Its $\sigma^1\wedge\sigma^2$-area is $\lambda$. We project its positively oriented boundary to $\T^2$ and lift the resulting loop horizontally from the first point. By Stokes' theorem the displacement along the central circle is $-m\lambda$ modulo one. As $\lambda$ varies from $0$ to $1/|m|$, the endpoint runs through the entire central circle and the length of the lift is at most $2(|U|+|V|)\leq Cd$.

For arbitrary points of $P$, we first lift a minimizing geodesic between their projections horizontally. The lift has length at most $d$ and ends on the central circle through the second point, so the claim proves the lemma.
\end{proof}

\begin{proof}[Proof of Proposition \ref{part i:prop:one-dimensional-diameter}]
The radial and tangential components of the Ricci tensor of $g_{\mathrm{av}}$ are
$$
    \Ric(g_{\mathrm{av}})_{tt}=-H'-\tr(S^2),\qquad
    \Ric(g_{\mathrm{av}})|_{TP}=\Ric(G)-G(S'+HS),
$$
where $S'=\nabla_{\partial_t}S$. We take the trace of the tangential equation and use the radial equation to eliminate $H'$. By \eqref{part i:eq:one-dimensional-est-ricci-error-integral}, we obtain
\begin{equation}\label{part i:eq:one-dimensional-est-constraint}
    H'+H^2=\Scal(G)+O(D(t)/t^2),\qquad
    H^2-\tr(S^2)=\Scal(G)+O(D(t)/t^2).
\end{equation}

For any fixed nonzero vector $X$ in the Lie algebra of $N$,
$$
    \frac{\dd}{\dd t}\log\frac{G(t)(X,X)}{t^2}
    =2\frac{G(t)(SX,X)}{G(t)(X,X)}-\frac2t.
$$
To bound $G(t)(X,X)/t^2$ from above, we only need to integrate the positive part of the right hand side. For this purpose we use the following estimate. Suppose $v$ is locally Lipschitz and satisfies
$$
    v'+v^2\leq CD(t)/t^2\quad\text{almost everywhere},\qquad t_0v(t_0)\leq C.
$$
Put $z=tv-1$ and $z_+=\max\{z,0\}$. Since $tz'\leq-z-z^2+CD(t)$, we have $z_+'+z_+/t\leq CD(t)/t$ almost everywhere. We integrate from $t_0$ to $t$ and use $0\leq D\leq1$ and \eqref{part i:eq:one-dimensional-est-ricci-error-integral} to obtain
\begin{equation}\label{part i:eq:one-dimensional-est-integrated-growth}
    \int_{t_0}^t\Big(v(\tau)-\frac1\tau\Big)_+\dd\tau
    \leq z_+(t_0)+C\int_{t_0}^t D(\tau)\frac{\dd\tau}{\tau}\leq C.
\end{equation}

\emph{Case 1. $P=\T^3$.} Since $G(t)$ is flat, \eqref{part i:eq:one-dimensional-est-constraint} reduces to
$$
    H'+H^2=O(D(t)/t^2),\qquad |S|^2=H^2+O(D(t)/t^2).
$$
By Lemma \ref{part i:lem:one-dimensional-est-mean-curvature}, the largest eigenvalue of $S$ satisfies
$$
    \lambda_{\max}(S)\leq |S|\leq |H|+\frac{C\sqrt{D(t)}}t
    \leq H+\frac{C\sqrt{D(t)}}t.
$$
It follows that
$$
    \frac{\dd}{\dd t}\log\frac{G(t)(X,X)}{t^2}
    \leq 2\Big(H-\frac1t\Big)_++\frac{C\sqrt{D(t)}}t.
$$
Since $t_0|H(t_0)|\leq C$, we can apply \eqref{part i:eq:one-dimensional-est-integrated-growth} with $v=H$. The integral of the second term is bounded by \eqref{part i:eq:one-dimensional-est-ricci-error-integral}. We conclude that $t^{-2}G(t)\leq Ct_0^{-2}G(t_0)$, and hence $\diam(P,G(t))/t\leq C\diam(P,G(t_0))/t_0$.

\emph{Case 2. $P=\Gamma\backslash\mathcal H^3$.} Let $h(t)$ be the quotient metric on the base torus. By Lemma \ref{part i:lem:one-dimensional-est-nil-diameter}, it suffices to prove $t^{-2}h(t)\leq Ct_0^{-2}h(t_0)$. In the fixed coframe $\sigma^1,\sigma^2,\sigma^3$ we write
$$
    G(t)=h_{ab}(t)\sigma^a\sigma^b+c(t)^2\big(\sigma^3+b_a(t)\sigma^a\big)^2,
    \qquad 1\leq a,b\leq2.
$$
Let $E_3$ be the period-one generator of the central circle. We choose an invariant orthonormal frame $e_1,e_2,e_3$ with $e_3=c^{-1}E_3$ and $e_1,e_2$ horizontal, such that $\langle\nabla_{\partial_t}e_a,e_b\rangle=0$ for $1\leq a,b\leq2$. This is possible by parallel transport with respect to the projection of the Levi-Civita connection onto the horizontal planes. Under the identification of the horizontal plane with the tangent plane of the base torus, we have
$$
    S=\begin{pmatrix} B&w\\ w^T&\ell\end{pmatrix},
    \qquad B=\frac12h^{-1}h',\qquad \ell=c'/c.
$$
Write $[e_1,e_2]=\kappa e_3$. By the Koszul formula the horizontal plane has sectional curvature $-3\kappa^2/4$ and each plane containing $e_3$ has sectional curvature $\kappa^2/4$. In this frame $\Ric(G)=\frac12\kappa^2\operatorname{diag}(-1,-1,1)$. Since $E_3$ is independent of $t$, we have $\nabla_{\partial_t}e_3=w_ae_a$ and $\nabla_{\partial_t}e_a=-w_ae_3$. Thus
$$
    B'_{ab}=\frac{\dd}{\dd t}\langle Se_a,e_b\rangle
    =\langle S'e_a,e_b\rangle-2w_aw_b.
$$
The horizontal components of the Ricci equation and \eqref{part i:eq:one-dimensional-est-constraint} now read
$$
    \begin{aligned}
        B'+HB&=-\tfrac12\kappa^2 I-2ww^T+O(D(t)/t^2),\\
        H'+H^2&=-\tfrac12\kappa^2+O(D(t)/t^2),\\
        H^2-\tr(B^2)-\ell^2-2|w|^2&=-\tfrac12\kappa^2+O(D(t)/t^2).
    \end{aligned}
$$

Let $a\geq b$ be the eigenvalues of $B$. For any fixed nonzero vector $X$ on the base torus, $h'(X,X)\leq2a h(X,X)$. To apply \eqref{part i:eq:one-dimensional-est-integrated-growth}, we show that the locally Lipschitz function $v=\max\{a,H,0\}$ satisfies $v'+v^2\leq CD(t)/t^2$ almost everywhere. We work at points where $a$ and $v$ are differentiable. If $v=0$, then $v'=0$. If $v=H$, then $v'=H'$ and we use the equation for $H$. Suppose $v=a$, so $v'=a'$. For any unit eigenvector of $B$ with eigenvalue $a$, the Rayleigh quotient with its components held fixed has derivative $a'$, since it is bounded above by $a$ and agrees with $a$ at this point. We evaluate the first equation on this vector and use the third to eliminate $-\kappa^2/2$. Since $H=a+b+\ell$ and the terms involving $w$ are nonpositive, we obtain
$$
    a'+a^2\leq a(b+\ell)+2b\ell+CD(t)/t^2
    =\tfrac12(H^2-a^2)-\tfrac12(b-\ell)^2+CD(t)/t^2.
$$
If $H\geq0$, then $H^2\leq a^2$. If $H<0$, Lemma \ref{part i:lem:one-dimensional-est-mean-curvature} implies $H^2\leq CD(t)^2/t^2$. This proves the claimed inequality $v'+v^2\leq CD(t)/t^2$.

Since $t_0|S(t_0)|\leq C$, we have $t_0v(t_0)\leq C$. By \eqref{part i:eq:one-dimensional-est-integrated-growth},
$$
    \log\frac{h(t)(X,X)/t^2}{h(t_0)(X,X)/t_0^2}
    \leq 2\int_{t_0}^t\Big(v(\tau)-\frac1\tau\Big)_+\dd\tau\leq C.
$$
Thus $t^{-2}h(t)\leq Ct_0^{-2}h(t_0)$. By Lemma \ref{part i:lem:one-dimensional-est-nil-diameter} and the fact that the quotient projection does not increase distances, we have
$$
    \frac{\diam(P,G(t))}{t}
    \leq C\frac{\diam(\T^2,h(t))}{t}
    \leq C\frac{\diam(\T^2,h(t_0))}{t_0}
    \leq C\frac{\diam(P,G(t_0))}{t_0}.
$$

We now return to $g$. For $\tau\in I_j$ we have $t(\tau)\sim R_j$ and $g\sim g_{\mathrm{av}}$ on $\widehat\Omega_j$. Thus in both cases
$$
    \frac{\diam(u^{-1}(\tau))}{R_j}
    \leq C\frac{\diam(P,G(t(\tau)))}{t(\tau)}
    \leq C\frac{\diam(P,G(t_0))}{t_0}
    \leq C\frac{\diam\widehat\Sigma_{s_-}}{s_-}.
$$
The covering $\widehat\Omega\to\Omega$ maps each harmonic fiber onto the corresponding fiber without increasing distances. On the inner boundary, $\diam\widehat\Sigma_{s_-}\leq2d_0\diam\Sigma_{s_-}$ by the proof of Proposition \ref{part i:prop:poincare-inequality-and-fibration}. Hence \eqref{part i:eq:small diameter propogation} also holds on $\Omega$.
\end{proof}

\subsection{Propagation of small diameter and the proof of Theorem \ref{part i:thm:one-dimensional-main}}\label{part i:subsec:one-dimensional-closure}\label{part i:subsec:one-dimensional-line}

Proposition \ref{part i:prop:one-dimensional-diameter} bounds the normalized diameters of the harmonic fibers in terms of that of the inner boundary fiber. We first use this estimate to prove Theorem \ref{part i:thm:one-dimensional-quantitative}. We then prove Theorem \ref{part i:thm:one-dimensional-main} by considering separately the ray and line cases.

\begin{proof}[Proof of Theorem \ref{part i:thm:one-dimensional-quantitative}]
Let $R\geq R_*$ and put $\varepsilon=W(R)$. We keep $R$ fixed and extend the interval of scales on which $W$ is small. More precisely, we claim that there are constants $\eta>0$ and $C_0\geq1$, independent of $R$ and $T$, such that for every $T\geq R$,
\begin{equation}\label{part i:eq:one-dimensional-close-continuation}
    \sup_{R\leq S\leq T}W(S)\leq\eta
    \quad\Longrightarrow\quad
    \sup_{T\leq S\leq3T/2}W(S)\leq C_0\varepsilon.
\end{equation}
The bound on the right depends only on the initial $W(R)$. Thus we may take $\varepsilon_*=\eta/C_0$. If $W(R)\leq\varepsilon_*$, then $C_0\varepsilon\leq\eta$, so we can apply \eqref{part i:eq:one-dimensional-close-continuation} successively at $T=R,3R/2,(3/2)^2R,\ldots$ to obtain \eqref{part i:eq:one-dimensional-intro-propagation}.

For $T\leq S\leq3T/2$, the definition of $W(S)$ involves distance spheres of radii up to $3T$. We first show that the normalized diameters remain small up to radius $4T$. Fix $\delta>0$ sufficiently small that Propositions \ref{part i:prop:one-dimensional-geometry} and \ref{part i:prop:one-dimensional-diameter} apply whenever $\diam_M S_s\leq\delta s$ throughout the interval $[A,B]$. We claim that for $\eta$ sufficiently small and $R_*$ sufficiently large,
\begin{equation}\label{part i:eq:propogation to next scale smallness}
    T\geq R_*,\qquad W(T)\leq\eta\quad\Longrightarrow\quad\diam_M S_s\leq\delta s\qquad(2T\leq s\leq4T).
\end{equation}
Otherwise, we could find $T_i\to\infty$ with $W(T_i)\to0$, radii $s_i\in[2T_i,4T_i]$ and points $x_i,y_i\in S_{s_i}$ such that $d_g(x_i,y_i)\geq\delta s_i$. After passing to a subsequence, we may assume that
$$
    (M,T_i^{-2}g,p)\to(X,d_X,o)
$$
and that unit-speed minimizing segments from $p$ to $x_i$ and $y_i$ in the rescaled metrics converge to two minimizing segments of the same length from $o$. For each $t\in[1/2,2]$, the points at time $t$ on the two segments in $M$ belong to $S_{tT_i}$, so their distance in the rescaled metric is at most $W(T_i)$. The limiting segments therefore coincide on $[1/2,2]$. By \eqref{part i:eq:one-dimensional-geo-curvature-derivatives}, the rescaled metrics have uniformly bounded sectional curvature on each fixed annulus away from the base point. Toponogov comparison passes to the limit locally on $X\setminus\{o\}$, so geodesics cannot branch there. The two limiting segments must have the same endpoint, which shows that the limits of $x_i$ and $y_i$ coincide, contradicting $T_i^{-1}d_g(x_i,y_i)\geq2\delta$. Hence we have proved \eqref{part i:eq:propogation to next scale smallness}.

We may then assume that $2\eta\leq\delta$. To prove \eqref{part i:eq:one-dimensional-close-continuation}, suppose that $W(S)\leq\eta$ for $R\leq S\leq T$. By definition, $\diam_M S_s\leq2\eta s$ for $R/2\leq s\leq2T$. Together with \eqref{part i:eq:propogation to next scale smallness}, this shows that $\diam_M S_s\leq\delta s$ for $R/2\leq s\leq4T$. We next apply Proposition \ref{part i:prop:one-dimensional-geometry} with $A=R/2$ and $B=4T$. By \eqref{part i:eq:one-dimensional-geo-radial-estimates},
$$
    \diam\Sigma_{s_-}\leq C\diam_M S_{s_-}\leq C\varepsilon R.
$$
For $x\in\Omega$ with $u(x)\in I_j$, the radius $r(x)$ is comparable to $R_j$. It follows from Proposition \ref{part i:prop:one-dimensional-diameter} that
$$
    \diam\bigl(u^{-1}(u(x))\bigr)
    \leq Cr(x)\frac{\diam\Sigma_{s_-}}{s_-}
    \leq C\varepsilon r(x).
$$
By Proposition \ref{part i:prop:one-dimensional-geometry} (1), $\Omega$ contains $\{R\leq r\leq3T\}$. Fix $s\in[R,3T]$ and $x,y\in S_s$. We may assume that $u(x)\leq u(y)$. Since the harmonic fibers separate $p$ from infinity and are ordered by increasing $u$, a minimizing segment from $p$ to $y$ meets the harmonic fiber through $x$ at some point $z$. As $r(x)=r(y)=s$, we have $d_g(y,z)=s-r(z)\leq d_g(x,z)$. Hence
$$
    d_g(x,y)\leq2d_g(x,z)\leq2\diam\bigl(u^{-1}(u(x))\bigr)\leq C\varepsilon s.
$$
For $R/2\leq s\leq R$, we already have $\diam_M S_s\leq\varepsilon R\leq2\varepsilon s$ by the definition of $W(R)$. Thus $\diam_M S_s\leq C\varepsilon s$ throughout $[R/2,3T]$. Since $[S/2,2S]\subset[R/2,3T]$ for every $T\leq S\leq3T/2$, we obtain \eqref{part i:eq:one-dimensional-close-continuation}. This completes the proof.
\end{proof}

\begin{proposition}\label{part i:prop:one-dimensional-ray}
If $W(R_i)\to0$ for some sequence $R_i\to\infty$, then
$$
    (M,R^{-2}g,p)\to([0,\infty),\dd t^2,0)
$$
as $R\to\infty$. In particular, if one asymptotic cone is isometric to a ray, then it is the unique asymptotic cone and its base point is the boundary point of the ray.
\end{proposition}

\begin{proof}
By Theorem \ref{part i:thm:one-dimensional-quantitative}, we have $\sup_{S\geq R_i}W(S)\leq CW(R_i)$ for all sufficiently large $i$. Thus $W(S)\to0$ as $S\to\infty$. Fix a unit-speed minimizing ray $\gamma$ from $p$. For each $L>0$, the segment $\gamma([0,LR])$ is isometric to $[0,L]$ in the metric $R^{-2}g$. It therefore suffices to show that the Hausdorff distance between this segment and the closed ball of radius $L$ about $p$ in the rescaled metric tends to zero. Fix $0<\delta<L$. For $\delta R\leq r(x)\leq LR$, we have
$$
    \frac{d_g(x,\gamma(r(x)))}{R}
    \leq\frac{\diam_M S_{r(x)}}{R}
    \leq L\sup_{s\geq\delta R}W(s)\to0
$$
as $R\to\infty$. The remaining points lie within distance $\delta$ of $p$ in the rescaled metric. Since $\delta$ is arbitrary, we obtain the desired convergence.

For the last assertion, suppose that $(M,R_i^{-2}g,p)\to([0,\infty),\dd t^2,a)$ along some sequence $R_i\to\infty$, where $a\geq0$. We choose $c>2a$ so that for every $c/2\leq t\leq2c$, the only point on the ray at distance $t$ from $a$ is $a+t$. Under pointed Gromov--Hausdorff approximations on the rescaled ball of radius $2c+1$, all points of $S_s$ therefore map within $o(1)$ of $a+s/R_i$, uniformly for $cR_i/2\leq s\leq2cR_i$. Hence
$$
    W(cR_i)=\frac{1}{cR_i}\sup_{cR_i/2\leq s\leq2cR_i}\diam_M S_s\to0.
$$
By the first assertion, the asymptotic cone is unique and $a=0$.
\end{proof}

We now consider the case where one asymptotic cone is a line. The main point is to rule out the possibility that the two sides of the limiting line arise from a single end of $M$.

\begin{proposition}\label{part i:prop:one-dimensional-line}
If one asymptotic cone of $(M,g,p)$ is isometric to $\R$, then
$$
    (M,g)\cong(\R\times F^3,\dd t^2+h)
$$
for a compact flat three-manifold $(F,h)$. In particular, $(M,R^{-2}g,p)$ converges to $(\R,0)$ as $R\to\infty$.
\end{proposition}

We will use the following lemma to separate the unbounded part of $M$ from $p$ by a single connected hypersurface.

\begin{lemma}\label{part i:lem:one-dimensional-line-separating}
Let $M$ be a complete connected noncompact manifold with non-negative Ricci curvature. Every compact connected smooth embedded two-sided hypersurface without boundary separates $M$.
\end{lemma}

\begin{proof}
Suppose that $\Sigma$ is such a hypersurface and that $M\setminus\Sigma$ is connected. After cutting $M$ along $\Sigma$, we obtain a connected manifold with two boundary components $\Sigma_+$ and $\Sigma_-$. We take three copies of this manifold and identify $\Sigma_+$ in each copy with $\Sigma_-$ in the next one cyclically. This defines a connected three-sheeted Riemannian cover of $M$. The complement of the three lifts of $\Sigma$ consists of three unbounded components, one from each copy. The cover therefore has at least three ends, contrary to the Cheeger--Gromoll splitting theorem \cite{CheegerGromoll}.
\end{proof}

\begin{proof}[Proof of Proposition \ref{part i:prop:one-dimensional-line}]
Let $R_i\to\infty$ be a sequence such that $(M,R_i^{-2}g,p)\to(\R,0)$. Suppose that $M$ has only one end. We will find an unbounded region $E_i$ with compact complement such that the portions of the distance spheres in $E_i$ have small normalized diameter at scale $2R_i$. Once we extend this bound to all larger scales, it will apply to the entire distance spheres sufficiently far from $p$.

We extend $\rho$ smoothly across a fixed compact set and choose regular values $s_i$ with $s_i/R_i\to1/2$. Let $U_i$ be the component of $\{\rho<s_i\}$ containing $p$. By \eqref{part i:eq:one-dimensional-geo-radius-location}, for all sufficiently large $i$,
$$
    \overline B(p,2R_i/5)\subset U_i\subset\overline U_i\subset B(p,3R_i/5).
$$
Let $\Sigma_i$ be a component of $\partial U_i$ adjacent to the unique unbounded component of $M\setminus\overline U_i$. By Lemma \ref{part i:lem:one-dimensional-line-separating}, $\Sigma_i$ separates $M$. We take $E_i$ to be the component of $M\setminus\Sigma_i$ opposite $U_i$. Then $E_i$ is unbounded and $M\setminus E_i$ is compact since $M$ has only one end.

For $S\geq2R_i$, put
$$
    W_{E_i}(S)=\frac1S\sup_{S/2\leq s\leq2S}\diam_M(S_s\cap E_i).
$$
We claim that $W_{E_i}(2R_i)\to0$. Otherwise, after passing to a subsequence, we can find $t_i\in[R_i,4R_i]$ and $x_i,y_i\in S_{t_i}\cap E_i$ with $d_g(x_i,y_i)\geq cR_i$ for some $c>0$. Choose minimizing segments from $p$ to $x_i$ and $y_i$, both of which cross $\Sigma_i$. The portions of these segments from the crossing points to $x_i$ and $y_i$, together with $\Sigma_i$, form a compact connected set in $\{2R_i/5\leq r\leq4R_i\}$. After rescaling by $R_i^{-2}$ and passing to a subsequence, these sets converge in the Hausdorff sense to a connected subset of
$$
    [-4,-2/5]\cup[2/5,4].
$$
Thus the limits of $x_i$ and $y_i$ lie on the same side of $0$. Since they are equidistant from $0$, they coincide, contradicting the choice of $x_i$ and $y_i$.

We now prove \eqref{part i:eq:one-dimensional-close-continuation} with $R=2R_i$ and $W_{E_i}$ in place of $W$. Choose $\delta$ as in the proof of Theorem \ref{part i:thm:one-dimensional-quantitative} and suppose that $W_{E_i}(S)\leq\eta$ for $2R_i\leq S\leq T$, where $\eta$ is sufficiently small. Then $\diam_M(S_s\cap E_i)\leq 2\eta s$ for $R_i\leq s\leq2T$. To extend the bound to $2T\leq s\leq4T$, fix $x,y\in S_s\cap E_i$ and consider minimizing segments from $p$ to $x$ and $y$. Since $\Sigma_i\subset B(p,3R_i/5)$ and $T/2\geq R_i$, both segments stay in $E_i$ from radius $T/2$ onwards. At each radius in $[T/2,2T]$ the corresponding points on the two segments are therefore at distance at most $T W_{E_i}(T)$ from each other. The proof of \eqref{part i:eq:propogation to next scale smallness} now applies to these segments. Thus for $\eta$ sufficiently small and $i$ sufficiently large,
$$
    \diam_M(S_s\cap E_i)\leq\delta s\qquad(R_i\leq s\leq4T).
$$

To construct the fibration in $E_i$, fix a minimizing ray from $p$. Since $M\setminus E_i$ is compact and the ray can only cross $\Sigma_i$ before radius $3R_i/5$, it lies in $E_i$ at every radius $s\geq R_i$. Moreover, for $x\in E_i$ with $r(x)\geq R_i$,
$$
    d_g(x,M\setminus E_i)\geq r(x)-\max_{\Sigma_i}r\geq 2r(x)/5.
$$
Thus the balls used to define $\rho$ and the short minimizing segments in the proof of Proposition \ref{part i:prop:one-dimensional-geometry} stay in $E_i$. With $A=R_i$ and $B=4T$, the construction in that proof yields a fibration of $E_i\cap\{s_-\leq\rho\leq s_+\}$. For $s_-\leq s\leq s_+$, the fiber $E_i\cap\{\rho=s\}$ is connected, has diameter at most $C\diam_M(S_s\cap E_i)$ and bounds the compact region
$$
    (M\setminus E_i)\cup\{x\in E_i:\rho(x)\leq s\}.
$$
On $E_i\cap\{s_-\leq\rho\leq s_+\}$ we construct the harmonic function $u$ as in Theorem \ref{part i:thm:one-dimensional-harmonic}. By part (1) of that theorem, $u$ increases along the flow of $\nabla\rho/|\nabla\rho|^2$. Since $u$ is constant on each boundary fiber, every harmonic fiber also separates $p$ from infinity. We can therefore apply Proposition \ref{part i:prop:one-dimensional-diameter} and compare the harmonic fibers with $S_s\cap E_i$ as in the proof of Theorem \ref{part i:thm:one-dimensional-quantitative}. We conclude that
$$
    \sup_{T\leq S\leq3T/2}W_{E_i}(S)\leq C_0 W_{E_i}(2R_i)
$$
with $C_0$ independent of $i$ and $T$. Since $W_{E_i}(2R_i)\to0$, we can iterate this estimate to obtain
$$
    \sup_{S\geq2R_i}W_{E_i}(S)\leq C W_{E_i}(2R_i)
$$
for all sufficiently large $i$. 

Choose $S_i\geq2R_i$ so large that $M\setminus E_i\subset B(p,S_i/2)$. Then $W(S_i)=W_{E_i}(S_i)\to0$. By Proposition \ref{part i:prop:one-dimensional-ray}, the unique asymptotic cone is a ray, contradicting the convergence to a line along $R_i$.

Thus $M$ has at least two ends. By the Cheeger--Gromoll splitting theorem \cite{CheegerGromoll}, $M$ splits isometrically as $\R\times F^3$ with $F$ compact. Since $F$ is Ricci-flat and three-dimensional, it is flat. Its diameter in the rescaled metric tends to zero, so $(M,R^{-2}g,p)\to(\R,0)$ as $R\to\infty$.
\end{proof}

\begin{proof}[Proof of Theorem \ref{part i:thm:one-dimensional-main}]
Let $(X,d_X,o)$ be a one-dimensional asymptotic cone of $(M,g,p)$. By  \cite[Theorem 1.1]{Honda-1d-Ricci-limits}, $X$ is isometric to a ray or a line. Propositions \ref{part i:prop:one-dimensional-ray} and \ref{part i:prop:one-dimensional-line} settle the two cases, respectively.
\end{proof}

\section{Two-dimensional asymptotic cones}\label{part i:sec:two-dimensional-asymptotic-cones}

We prove the following analogue of Theorem \ref{part i:thm:one-dimensional-main} for two-dimensional asymptotic cones.

\begin{theorem}\label{part i:thm:two-dimensional-main}
If one asymptotic cone of $(M,g)$ has dimension two, then $(M,g_R,p)$ converges as $R\to\infty$ to one of the pointed metric cones
\begin{equation}\label{part i:eq:two-dimensional-cone-models}
    C(S^1_L),\qquad 0<L\leq2\pi,\qquad\text{or}\qquad C([0,\alpha]),\qquad 0<\alpha\leq\pi,
\end{equation}
with the base point at the vertex. Here $S^1_L$ is the circle of circumference $L$ and $C([0,\alpha])$ is the closed Euclidean sector of opening angle $\alpha$.
\end{theorem}

We prove the theorem for oriented $M$. In the non-orientable case we can simply pass to the orientation double cover, which again has a two dimensional asymptotic cone. The isometric $\mathbb Z_2$-action converge to an isometric $\mathbb Z_2$-action on the asymptotic cone that fixes the cone vertex. Since the link is either a circle or an interval, there are only finitely many such quotients up to pointed isometry, all of the form \eqref{part i:eq:two-dimensional-cone-models}, which finishes the proof for the non-orientable case. The proof of Theorem \ref{part i:thm:two-dimensional-main} consists of two steps.

\begin{proposition}\label{part i:prop:two-dimensional-dimension}
If one asymptotic cone of $M$ has dimension two, then every asymptotic cone of $M$ has dimension two.
\end{proposition}

We briefly explain the idea for Proposition \eqref{part i:prop:two-dimensional-dimension}. Theorem \ref{part i:thm:one-dimensional-main} rules out a one-dimensional limit, so it remains to exclude a three-dimensional limit. In the ray case of Section \ref{part i:sec:one-dimensional-asymptotic-cones}, we measured the collapse by the normalized diameters of distance spheres. When the limit is two-dimensional, however, points at the same distance from the base point can remain far apart. We thus need a different way to measure the collapse.

Suppose that after rescaling, the geometry stays close to two-dimensional over a finite interval of scales $[R_-,R_+]$. We apply the construction of Cheeger--Fukaya--Gromov \cite{CFG} to the corresponding annuli. Since the fibrations on $M$ may have singular fibers, we work on the frame bundle. The fibers of the fibrations at frame bundle level are two-dimensional tori, and that the fibrations on different annuli can be patched together. We then use the rescaled diameters of these torus fibers to measure the collapse. The fibrations induce local torus actions on $M$ with a two-dimensional quotient. Using the equations on the quotient, we bound the rescaled fiber diameters throughout $[R_-,R_+]$ by a constant times their maximum at scale $R_-$. The constant is independent of $R_+/R_-$, which allows us to propagate the collapse to all larger scales.

\begin{proposition}\label{part i:prop:two-dimensional-all-two}
If every asymptotic cone of $M$ has dimension two, then all asymptotic cones of $M$ are pointed isometric to a single cone in \eqref{part i:eq:two-dimensional-cone-models} based at its vertex.
\end{proposition}

For Proposition \ref{part i:prop:two-dimensional-all-two},  once we know that every asymptotic cone has dimension two, we can construct compatible local torus actions on the entire end outside a compact set. There will be two cases. If the actions are locally free outside a compact set, the quotient may still have boundary arising from finite reflections. In Section \ref{part i:subsec:two-dimensional-uniq-free} we first prove that every blow-down is flat away from the base point. We then show that it is a metric cone and that its opening angle is independent of the blow-down sequence. If circle stabilizers occur arbitrarily far out on the end, the quotient end is a half-strip whose two boundary rays are rotational axes. In Section \ref{part i:subsec:two-dimensional-uniq-rotation} we use the reduced Einstein equations to show that every blow-down is the Euclidean half-plane.

Throughout Section \ref{part i:sec:two-dimensional-asymptotic-cones}, we assume $(M,g)$ is oriented.

\subsection{Torus fibrations on annuli close to a two-dimensional limit}\label{part i:subsec:two-dimensional-geometry}

Assume that one asymptotic cone of $(M, g)$ is two-dimensional. We denote by $\mathcal C_2(M)$ the collection of all such two-dimensional asymptotic cones. To measure how close the geometry at scale $R$ is to a two-dimensional limit, we compare the closed ball of radius two about $p$ in the rescaled metric $g_R=R^{-2}g$ with the corresponding balls in $\mathcal C_2(M)$. We define
\begin{align}
    \mathfrak D(R) \equiv  \inf_{(X,o)\in\mathcal C_2(M)}d_{\mathrm{GH}}\bigl(\overline B_{g_R}(p,2),\overline B_X(o,2)\bigr).
\end{align}
When $\mathfrak D(R)$ is small throughout an interval of scales, we construct {\it compatible} local torus actions on the corresponding annuli. We work on the oriented frame bundle, where the fibers are two-tori, to avoid the issue of singular fibrations.

Let $\rho$ be the regularized distance function of Lemma \ref{part i:lem:construction-of-smoothed-distance-function}, extended across a compact set as a smooth positive function on $M$. On each annulus $A(R,3R/2)$ the metric $h=\rho^{-2}g$ is uniformly comparable to $g_R$. We apply the construction of Cheeger--Fukaya--Gromov \cite{CFG} to the   frame bundle $P \equiv F(M)$ of {$(M, h)$}. Here $P$ is the principal $\SO(4)$-bundle whose fiber over $x\in M$ consists of all positively oriented $h$-orthonormal bases of $T_xM$. We call each $e\in P$ over $x$ a \emph{frame} at $x$ and identify it with an orientation-preserving linear isometry $e:\R^4\to (T_xM,h_x)$. We will prove that when $\mathfrak D$ is small throughout an interval of scales, the local frame fibrations that we obtained have rank two and can be patched on overlaps throughout the corresponding region.

\begin{proposition}\label{part i:prop:two-dimensional-geo-structure}
There are constants $\varepsilon_*>0$ and $R_*<\infty$ and a nondecreasing function $\omega:(0,\varepsilon_*]\to[0,\infty)$ with $\omega(s)\to0$ as $s\to0$ such that the following holds. Suppose $R_*\leq R_-\leq R_+$ and $\mathfrak D(R)\leq\varepsilon_*$ for every $R\in[R_-,R_+]$. On a neighborhood $U$ of $A(R_-,3R_+/2)$, there is an {$\SO(4)$}-equivariant affine $T^2$-bundle
    $$f:P|_U\longrightarrow Q$$
over a smooth manifold $Q$ with $\dim (Q) = 8$. For each $R\in[R_-,R_+]$, every fiber of $f$ has diameter at most $\omega(\mathfrak D(R))$ in the {connection metric} of $P$.
Passing to the quotient by $\SO(4)$ gives the singular fibration
    $$U\longrightarrow Q/\SO(4),\qquad x\longmapsto [f(e)],$$
where $e$ is any oriented frame over $x$. Here $Q/\SO(4)$ is a two-dimensional orbifold, possibly with boundary, and the fibers of the quotient map are the orbits of the induced local torus actions.
\end{proposition}

If every asymptotic cone has dimension two, then $\mathfrak D(R)\to0$ as $R\to\infty$, and the fibration is defined over the entire end outside a compact set. We will then average the metric along the fibration as in Cheeger--Fukaya--Gromov to obtain an invariant metric. Proposition \ref{part i:prop:two-dimensional-geo-quotients} then gives uniform metric bounds and a positive lower bound for the injectivity radius on smaller charts of $Q/\SO(4)$. We will prove Proposition \ref{part i:prop:two-dimensional-geo-structure} in the rest of Section \ref{part i:subsec:two-dimensional-geometry}.

\subsubsection{Two-dimensional limits and the choice of scales}
\label{part i:subsubsec:subsubsub-2d-limits-and-choice-of-scales}

We collect some simple facts in Section \ref{part i:subsubsec:subsubsub-2d-limits-and-choice-of-scales}.

\begin{lemma}\label{part i:lem:two-dimensional-geo-limits}
The space of two-dimensional asymptotic cones $\mathcal C_2(M)$ is nonempty and compact under the pointed Gromov--Hausdorff topology. If $(X,d_X,o)\in\mathcal C(M)$, then every rescaling of $X$ based at $o$, every tangent cone at $o$, and every asymptotic cone based at $o$ also belong to $\mathcal C(M)$. For each $(X,d_X,o)\in\mathcal C(M)$, $(X\setminus\{o\},d_X)$ is a smooth Riemannian orbifold of dimension $k\in\{2,3\}$, possibly with reflection boundary. The essential dimension of $(X,d_X,o)$ also equals $k$.
\end{lemma}

\begin{proof}
The family $\mathcal C(M)$ is compact and invariant under centered rescaling. The statements about tangent cone at $o$ and asymptotic cone based at $o$ are standard.

Choose $R_i\to\infty$ such that $(M,g_{R_i},p)\to(X,d_X,o)$. For each $0<a<b$, Lemma \ref{part i:lem:prelim-derivatives} gives uniform bounds on $A(aR_i,bR_i)$ for the curvature of $g_{R_i}$ and all its covariant derivatives. Then \cite[Theorem 1.1 and Remark 1.2]{NaberTianI} gives smooth Riemannian orbifold charts on $X\setminus\{o\}$. It is clear that the essential dimension equals the dimension of the orbifold.

Let $(X_i,o_i)\in\mathcal C_2(M)$ converge to $(X,o)\in\mathcal C(M)$. On each fixed annulus away from the base points, the $X_i$ have a common lower curvature bound in the Alexandrov sense. Hence the dimension of $X\setminus\{o\}$ is at most two by lower semicontinuity of dimension \cite{BGP}. Thus $\mathcal C_2(M)$ is closed in the compact space $\mathcal C(M)$ and is therefore compact.
\end{proof}

\begin{lemma}\label{part i:lem:two-dimensional-geo-detector}
The function $\mathfrak D$ is continuous. For $R_i\to\infty$, one has $\mathfrak D(R_i)\to0$ if and only if every subsequential limit of $(M,g_{R_i},p)$ is two-dimensional.
\end{lemma}

\begin{proof}
    The pointed Gromov--Hausdorff convergence to asymptotic cones gives convergence of the closed balls of radius two with their based point. Thus the ball of $(M,g_R,p)$ varies continuously with $R$, and the balls of the members of $\mathcal C_2(M)$ form a compact family by Lemma \ref{part i:lem:two-dimensional-geo-limits}. Distance to this family is continuous. The second statement is clear.
\end{proof}

\begin{lemma}\label{part i:lem:two-dimensional-geo-enlargement}
Given $F\geq1$ and $\eta>0$, there are $\varepsilon>0$ and $R_0<\infty$ such that
$$
    R\geq R_0,\quad\mathfrak D(R)\leq\varepsilon
    \quad\Longrightarrow\quad
    \sup_{F^{-1}\leq t\leq F}\mathfrak D(tR)\leq\eta.
$$
\end{lemma}

\begin{proof}
Otherwise there are $R_i\to\infty$ and $t_i\in[F^{-1},F]$ with $\mathfrak D(R_i)\to0$ and $\mathfrak D(t_iR_i)>\eta$. Pass to a subsequence with $t_i\to t>0$ and $(M,g_{R_i},p)\to(X,d_X,o)$. Lemma \ref{part i:lem:two-dimensional-geo-detector} gives $\dim X=2$. The rescalings at $t_iR_i$ converge to $(X,t^{-1}d_X,o)$, which also belongs to $\mathcal C_2(M)$. This contradicts the choice of $t_i$.
\end{proof}

\begin{lemma}\label{part i:lem:two-dimensional-geo-paths}
The manifold $M$ and every $(X,o)\in\mathcal C(M)$ have one end, and $X\setminus\{o\}$ is connected. There are constants $0<a<1<2<A$ and $C<\infty$ such that any two points with $R\leq r\leq2R$ can be joined by a path of length at most $CR$ in $\{aR<r<AR\}$ for all sufficiently large $R$. The same assertion holds at every radius in every $(X,o)\in\mathcal C(M)$, with $r=d_X(o,\cdot)$.
\end{lemma}

\begin{proof}
If $M$ or $X$ had more than one end, the splitting theorem would give a product of $\R$ with a compact factor, whose asymptotic cone is a line. If $X\setminus\{o\}$ were disconnected, then every tangent cone of $X$ at $o$ would be a line by \cite[Proposition 4.3]{Watanabe}. By Lemma \ref{part i:lem:two-dimensional-geo-limits}, either case would give a one-dimensional asymptotic cone of $M$, contrary to Theorem \ref{part i:thm:one-dimensional-main}.

Suppose the uniform path estimate fails. For each sufficiently large $j$, we can then rescale distances by the annulus radius and find two points at distances in $[1,2]$ from the base point that cannot be joined by a path of length at most $j$ inside $\{1/j<r<j\}$. Here $r$ denotes distance from the base point after rescaling. For annuli in $M$ we may take the radii tending to infinity. For annuli in members of $\mathcal C(M)$, the rescaled spaces themselves belong to $\mathcal C(M)$ by Lemma \ref{part i:lem:two-dimensional-geo-limits}. In either case, after passing to a subsequence, the spaces converge to some $(X,o)\in\mathcal C(M)$ and the two points converge to $x,y\in X\setminus\{o\}$. The connected orbifold $X\setminus\{o\}$ contains a finite-length path from $x$ to $y$, which is a contradiction. 
\end{proof}

\begin{lemma}\label{part i:lem:two-dimensional-geo-topology}
Every $(X,o)\in\mathcal C_2(M)$ is homeomorphic to the plane, the closed half-plane, or $S^1\times[0,\infty)$.
\end{lemma}

\begin{proof}
With a normalized limit measure, $X$ is an $\mathrm{RCD}(0,4)$ space of essential dimension two by Lemma \ref{part i:lem:two-dimensional-geo-limits}. Besides those stated in this lemma, up to isometry, the classification in \cite[Theorem 1.5(iii)]{BD} also gives a flat strip, an open flat cylinder and an open flat M\"obius strip, but each of them would have a one-dimensional centered asymptotic cone, which Lemma \ref{part i:lem:two-dimensional-geo-limits} excludes.
\end{proof}

\subsubsection{Compatible fibrations on the frame bundle}
Our goal here is to construct the fibration and prove Proposition \ref{part i:prop:two-dimensional-geo-structure}.
We first consider a single annulus $A(R,3R/2)$ for $R$ sufficiently large and $\mathfrak D(R)$ sufficiently small. Recall that $h=\rho^{-2}g$ is uniformly comparable to $g_R$ on $A(R/2,2R)$. The advantage of using $h$ is that we can work with a single metric on all the annuli under consideration. By Lemma \ref{part i:lem:construction-of-smoothed-distance-function}, we have
\begin{equation}\label{part i:eq:two-dimensional-geo-radius}
    \rho\sim 1+r,\qquad |\nabla^k\rho|_g\leq C_k(1+r)^{1-k}\qquad(k\geq1).
\end{equation}
In particular, $h$ is complete. By the conformal change formula, \eqref{part i:eq:two-dimensional-geo-radius} and Lemma \ref{part i:lem:prelim-derivatives}, the curvature of $h$ and all its covariant derivatives are uniformly bounded. Moreover, for a fixed small $b>0$ and $r(x)=R$, we have
$$
    \Vol_h B_h(x,b)\leq CR^{-4}\Vol_g B_g(p,CR)\to0
$$
as $R\to\infty$.

We equip the frame bundle $P$ of $(M,h)$ with the connection metric determined by $h$ and a fixed bi-invariant metric on $\SO(4)$. For $U\subset M$, write $\mathcal F U=P|_U$ and denote by $\mathcal F A[a,b]$ the restriction of $P$ to $\{a\leq r\leq b\}$, with distances measured in $P$. To apply the equivariant fibration theorem of Cheeger--Fukaya--Gromov \cite{CFG} over $A(R,3R/2)$, we first examine the limits of the frame bundle over the larger annulus $A(R/2,2R)$.

\begin{lemma}\label{part i:lem:two-dimensional-geo-frame}
Suppose $R_i\to\infty$ and $\mathfrak D(R_i)\to0$. After passing to a subsequence, the pairs
$$
    \bigl(\mathcal F A[R_i/2,2R_i],\mathcal F A[R_i,3R_i/2]\bigr)
$$
converge in the $\SO(4)$-equivariant Gromov--Hausdorff sense to a compact pair $(Y,K)$. On a neighborhood of $K$, $Y$ is a smooth eight-dimensional Riemannian manifold with uniformly bounded curvature and curvature derivatives and a uniform positive lower bound for the injectivity radius.
\end{lemma}

\begin{proof}
It is clear that $\mathcal F A[R_i/2,2R_i]$ has a uniform diameter bound and Gromov-Hausdorff compactness applies.  By Fukaya's frame bundle construction \cite{FukayaHausdorff}, $Y$ is smooth near $K$ with uniform bounds on its curvature and curvature derivatives. The limit has dimension eight since its quotient by $\SO(4)$ is two-dimensional and the principal orbits have dimension six. The injectivity radius lower bound follows from compactness.
\end{proof}

\begin{proof}[Proof of Proposition \ref{part i:prop:two-dimensional-geo-structure}]
The family of limiting pairs $(Y,K)$ in Lemma \ref{part i:lem:two-dimensional-geo-frame} is compact by a diagonal argument. For each $R$ we choose a pair in this family closest to
$$
    \bigl(\mathcal F A[R/2,2R],\mathcal F A[R,3R/2]\bigr)
$$
in the equivariant Gromov--Hausdorff distance. By Lemma \ref{part i:lem:two-dimensional-geo-frame}, this distance tends to zero as $R\to\infty$ and $\mathfrak D(R)\to0$. For $R$ sufficiently large and $\mathfrak D(R)$ sufficiently small, the equivariant fibration theorem of Cheeger--Fukaya--Gromov provides an $\SO(4)$-equivariant fibration by two-tori
\begin{equation}\label{part i:eq:two-dimensional-local-fibration}
    f_R:\mathcal F U_R\to V_R,\qquad
    \{R\leq r\leq 3R/2\}\subset U_R\subset A(R/2,2R),
\end{equation}
where $V_R$ is a neighborhood of $K$ in $Y$. The diameters of the fibers are bounded by a constant times the approximation error.

We now consider the whole interval $[R_-,R_+]$. Take $R_j=(4/3)^jR_-$ for $j\geq0$ up to the first $R_j\geq R_+$. By Lemma \ref{part i:lem:two-dimensional-geo-enlargement}, we may include the last scale after decreasing $\varepsilon_*$ and increasing $R_*$ if necessary. Since $4/3<3/2<(4/3)^2$, the annuli $A(R_j,3R_j/2)$ cover $A(R_-,3R_+/2)$ and only consecutive annuli overlap. As the fibers are sufficiently small, we may restrict the fibrations in \eqref{part i:eq:two-dimensional-local-fibration} to slightly larger neighborhoods of these annuli consisting of whole fibers.
The fibrations obtained on two consecutive annuli need not agree on their overlap. The argument to make them compatible is already essentially in \cite{CFG}. We briefly explain it in our setting.

Consider the two projections $f_{R_j}$ and $f_{R_{j+1}}$ on the overlap. Since they have different targets, we first need to identify the corresponding regions in $V_{R_j}$ and $V_{R_{j+1}}$. For $y=f_{R_j}(e)$, we associate to $y$ the point $f_{R_{j+1}}(e)$. The choice of the frame $e$ over $y$ introduces only a small error since the fibers of $f_{R_j}$ have small diameter and $f_{R_{j+1}}$ has uniformly bounded differential. By equivariant smoothing of this approximate identification as in \cite{CFG}, we obtain a local diffeomorphism $\phi_j$ between the corresponding regions of the two targets $V_{R_j},V_{R_{j+1}}$ such that
$$
    \phi_j\circ f_{R_j}\qquad\text{and}\qquad f_{R_{j+1}}
$$
are $C^1$-close on a smaller overlap.

The two maps now take values in the same manifold. Normal projection between corresponding fibers defines an equivariant diffeomorphism close to the identity. We cut off this deformation near the boundary of the overlap and modify $f_{R_{j+1}}$ so that on a smaller overlap
\begin{equation}\label{part i:eq:two-dimensional-compatible-fibrations}
    f_{R_{j+1}}=\phi_j\circ f_{R_j}.
\end{equation}
We also use the construction in \cite{CFG} to make the affine structures agree on the common fibers. Since the overlap regions between $A(R_j,3R_j/2)$ are disjoint, we can perform these modifications independently.

By \eqref{part i:eq:two-dimensional-compatible-fibrations}, the local targets form charts on the space $Q$ of fibers with transition maps $\phi_j$. The modified projections define an $\SO(4)$-equivariant affine $T^2$-bundle $f:\mathcal F U\to Q$ for some neighborhood $U$ of $A(R_-,3R_+/2)$. The quotient $Q/\SO(4)$ is a two-dimensional orbifold, possibly with boundary, and the fibers of $U\to Q/\SO(4)$ are the orbits of the induced local torus actions.

It remains to estimate the fiber diameters. Since each fiber is modified at most once by a diffeomorphism uniformly $C^1$-close to the identity, its diameter after the modification is at most $C$ times its original diameter, where $C$ is independent of $R_+/R_-$. For a fiber meeting $\mathcal F A[R,3R/2]$, the scales $R_j$ involved are comparable to $R$. By Lemma \ref{part i:lem:two-dimensional-geo-enlargement}, the approximation errors at these scales tend uniformly to zero as $\mathfrak D(R)\to0$. We may therefore take $\omega(s)$ to be the supremum of the diameters of all such fibers over scales with $\mathfrak D(R)\leq s$.
\end{proof}

If we already have $\mathfrak D(R)\to0$ as $R\to\infty$ on $(M,g)$, then we can start the construction at a sufficiently large $R_-$ and take $R_j=(4/3)^jR_-$ for all $j\geq0$. In this situation, the above construction gives us a compatible fibration on the entire end outside a compact set.

\subsection{The invariant metric and the equations on the quotient}\label{part i:subsec:two-dimensional-invariant}

Our goal in this subsection is to derive equations on the two-dimensional orbit space that allow us to compare the diameters of the torus fibers at different scales. Throughout this subsection we assume that
\begin{equation}\label{part i:eq:two-dimensional-geo-annular-hypothesis}
    R_*\leq R_-\leq R_+,\qquad \sup_{R_-\leq R\leq R_+}\mathfrak D(R)\leq\varepsilon_*.
\end{equation}

For each $R\in[R_-,R_+]$, our estimates on $A(R,3R/2)$ will involve the fiber diameters on the larger annulus $A(R/2,2R)$. In particular, we need the fibration to be defined beyond both ends of $A(R_-,3R_+/2)$. For any fixed $F\geq2$, Lemma \ref{part i:lem:two-dimensional-geo-enlargement} applied at $R_-$ and $R_+$ allows us to apply Proposition \ref{part i:prop:two-dimensional-geo-structure} on $[R_-/F,FR_+]$ after decreasing $\varepsilon_*$ and increasing $R_*$ if necessary. We choose $F$ sufficiently large for the estimates below and fix the resulting affine torus fibration $f:\mathcal F U\to Q$. We denote by $B=Q/\SO(4)$ the orbit space of the induced local torus actions on $U$.

We first construct a metric $\bar g$ on $U$ invariant under the local torus actions by averaging. Although $\bar g$ need not be Ricci-flat, we can estimate its Ricci curvature in terms of the diameters of the frame fibers. Where the torus orbits are two-dimensional, the horizontal trace of $\Ric_{\bar g}$ gives an equation for the logarithm of the orbit area. This equation contains a nonnegative term that controls the variation of the orbit diameter. At a rotational axis, however, one of the circle directions collapses and the orbit area vanishes. Near such an axis we derive a second equation for the length of the remaining circle direction. We will integrate these two equations in the next subsection.

\subsubsection{The invariant metric and the quotient geometry}

We construct a metric $\bar g$ on $U$ invariant under the local torus actions. We also want to identify the original frame bundle with the frame bundle of $\bar g$ so that the translations along the fibers of $f$ correspond to the differential lifts of the torus actions on $U$. For this reason we average the coframes associated with $g$.

Recall that $P|_U=\mathcal F_hU$ is the frame bundle of $h=\rho^{-2}g$. We denote its connection metric by $\mathcal F h$ and the frame projection by $\pi:P|_U\to U$. In an affine trivialization of $f$ over $V\subset Q$, each $a\in\T^2$ acts by translation on the fibers of $f^{-1}(V)$. We denote this translation by $\Phi_a$ and the induced local action on $U$ by $\varphi_a$. On overlaps the translation parameters differ by a locally constant matrix in $\GL(2,\Z)$. Since these matrices preserve the normalized Haar measure $\dd a$ on $\T^2$, the averages defined in different affine trivializations agree. For each frame $e$ over $x$, the frame $e/\rho(x)$ is orthonormal for $g$. We write $\Theta$ for the $\R^4$-valued one-form on $P|_U$ associated with its dual coframe, namely
$$
    \Theta_e(W)=(e/\rho(x))^{-1}(\dd\pi_e W),\qquad W\in T_eP.
$$
We average $\Theta$ and $\rho$ under the respective torus actions and put
$$
    \bar\Theta=\int_{\T^2}\Phi_a^*\Theta\dd a,
    \qquad
    \bar\rho=\int_{\T^2}\varphi_a^*\rho\dd a.
$$
Since $\Phi_a$ projects to $\varphi_a$, the form $\bar\Theta_e$ induces a linear map $\alpha_e:T_xU\to\R^4$. We will verify that for $\varepsilon_*$ sufficiently small, its components $\alpha_e^1,\ldots,\alpha_e^4$ form a coframe and that the metric
$$
    \bar g_x=\sum_{i=1}^4\alpha_e^i\otimes\alpha_e^i
$$
is independent of the choice of $e$ over $x$. We denote the dual frame of the coframe $\alpha^1_e,\ldots,\alpha_e^4$ by $J(e)$. The invariant function $\bar\rho$ satisfies $\bar\rho\sim r$ and $|\nabla^j\bar\rho|_g\leq C_jr^{1-j}$ through the prescribed order.

We next explain how to measure the diameters of the fibers of $f$ in terms of $\bar g$. Let $\mathfrak a$ be the Lie algebra of the local torus action and $\Lambda=\ker(\exp:\mathfrak a\to\T^2)$ its integral lattice. Note that this is well-defined since the $\mathbb{T}^2$-actions on overlaps differ by a locally constant matrix in $\GL(2,\mathbb Z)$. We use the same letter $X$ for an element of $\mathfrak a$ and the vector field it generates on $U$. We call such a field parallel if the corresponding element of $\mathfrak a$ is constant in an affine trivialization. This definition is independent of the trivialization since the changes of basis in $\mathfrak a$ are locally constant. A parallel field $X$ may vanish at $x$ even though its flow acts nontrivially on the frames over $x$. To measure the length of its lift to the frame bundle, we therefore need to take into account both $X(x)$ and the infinitesimal rotation of the frame represented by $\nabla^{\bar g}X(x)$. We define a quadratic form on $\mathfrak a$ by
\begin{equation}\label{part i:eq:two-dimensional-geo-h}
    H_x(X,X)=\bar\rho(x)^{-2}|X(x)|_{\bar g}^2+|\nabla^{\bar g}X(x)|_{\bar g}^2.
\end{equation}
The diameter of the flat torus $(\mathfrak a/\Lambda,H_x)$ is the covering radius of $\Lambda$ with respect to $H_x$. We denote it by
$$
    \delta(x)=\covrad_{H_x}\Lambda
    =\sup_{z\in\mathfrak a}\inf_{\lambda\in\Lambda}|z-\lambda|_{H_x}.
$$
For $R\in[R_-,R_+]$, put
$$
    \delta(R)=\sup_{x\in A(R/2,2R)}\delta(x),
$$
unless a different annulus is specified.

We may prescribe any finite order of differentiation in the following estimates. We fix this order in advance and allow the constants, including $\varepsilon_*$ and $R_*$, to depend on it.

\begin{proposition}\label{part i:prop:two-dimensional-geo-average}
The metric $\bar g$ is invariant under the local torus actions and $J:P|_U\to\mathcal F_{\bar g}U$ is an $\SO(4)$-equivariant bundle isomorphism over the identity on $U$. For every local torus element $a$ and every frame $e$ over $x$ in its domain,
\begin{equation}\label{part i:eq:two-dimensional-geo-frame-lift}
    J(\Phi_a(e))=\dd(\varphi_a)_x\circ J(e).
\end{equation}
The quadratic form $H_x$ is positive definite, and $\delta(x)$ is uniformly comparable to the diameter of the fiber of $f$ through $e$ with respect to $\mathcal F h$. For $x\in A(R,3R/2)$ and every $k$ up to the prescribed order, we have
\begin{equation}\label{part i:eq:two-dimensional-geo-average-estimates}
    R^k|(\nabla^{\bar g})^k(\bar g-g)|_{\bar g}(x)\leq C_k\delta(x),
    \qquad R^2|\Ric_{\bar g}|_{\bar g}(x)\leq C\delta(x).
\end{equation}
Moreover, $\delta(R_i)\to0$ whenever $R_i\to\infty$ and $\mathfrak D(R_i)\to0$.
\end{proposition}

\begin{proof}
Fix a frame $e$ over $x\in A(R,3R/2)$. We first estimate the difference between $\Theta$ and $\bar\Theta$ in terms of the diameter of the frame fiber through $e$. For this purpose it is convenient to equip the fiber with a translation-invariant metric. We average the connection metric $\mathcal F h$ under the local torus translations and obtain
$$
    \int_{\T^2}\Phi_a^*(\mathcal F h)\dd a.
$$
By \cite{CFG}, this metric is uniformly comparable to $\mathcal F h$. Its restriction to the fiber through $e$ is a flat metric invariant under translations. Let $d$ be the diameter of this flat torus. For each $a\in\T^2$, a shortest geodesic from $e$ to $\Phi_a(e)$ in the flat torus determines a translation field of length at most $d$ whose time-one map is $\Phi_a$. We extend this field to nearby fibers using the affine trivialization and denote the resulting field by $\widetilde X$. The estimates for the local translation fields in \cite{CFG} imply that
$$
    |\nabla^j\widetilde X|_{\mathcal F h}\leq C_jd
$$
in the local covering charts, where $\nabla$ is the Levi-Civita connection of $\mathcal F h$. Let $\Psi_t$ be the flow of $\widetilde X$. Since $\Theta/R$ has uniformly bounded derivatives in these charts, we can estimate the difference between $\Phi_a^*\Theta$ and $\Theta$ using
$$
    \Phi_a^*\Theta-\Theta=\int_0^1\Psi_t^*(\mathcal L_{\widetilde X}\Theta)\dd t.
$$
The derivative bounds on $\widetilde X$ are uniform in $a$. We therefore obtain, after averaging over $\T^2$,
\begin{equation}\label{part i:eq:two-dimensional-geo-coframe-estimate}
    \Big|\nabla^j\Big(\frac{\bar\Theta-\Theta}{R}\Big)\Big|_{\mathcal F h}(e)\leq C_jd.
\end{equation}
The same argument applied to $\rho/R$, together with \eqref{part i:eq:two-dimensional-geo-radius}, shows that $\bar\rho\sim r$ and $|\nabla^j\bar\rho|_g\leq C_jr^{1-j}$.

By Proposition \ref{part i:prop:two-dimensional-geo-structure}, we can make $d$ uniformly small by choosing $\varepsilon_*$ sufficiently small. It follows from \eqref{part i:eq:two-dimensional-geo-coframe-estimate} with $j=0$ that $\alpha_e$ is a coframe with the same orientation as the original one. Since the frame fibration is $\SO(4)$-equivariant, the average $\bar\Theta$ satisfies the same equivariance relation as $\Theta$. In particular,
$$
    \alpha_{eb}=b^{-1}\alpha_e,\qquad b\in\SO(4).
$$
Thus the definition of $\bar g_x$ is independent of $e$, and $J(e)=\alpha_e^{-1}$ defines an $\SO(4)$-equivariant bundle isomorphism. On the other hand, the invariance of $\bar\Theta$ under the torus translations means that
$$
    \alpha_{\Phi_a(e)}\circ\dd(\varphi_a)_x=\alpha_e.
$$
Hence $\varphi_a$ preserves $\bar g$, and \eqref{part i:eq:two-dimensional-geo-frame-lift} follows by taking inverses.

We next estimate $\bar g-g$. By the definitions of $\Theta$ and $\bar\Theta$,
$$
    \pi^*g=\sum_{i=1}^4\Theta^i\otimes\Theta^i,\qquad
    \pi^*\bar g=\sum_{i=1}^4\bar\Theta^i\otimes\bar\Theta^i.
$$
In a local covering chart at scale $R$, choose a local $h$-orthonormal frame through $e$ with uniformly bounded derivatives. We pull back these two identities by this local section and divide by $R^2$. By \eqref{part i:eq:two-dimensional-geo-coframe-estimate}, the coefficients of $R^{-2}(\bar g-g)$ and their derivatives of order $k$ at $x$ are bounded by $C_kd$. Since $R^{-2}\bar g$ and its inverse have uniformly bounded coefficients and derivatives in these charts, we have
$$
    R^k|(\nabla^{\bar g})^k(\bar g-g)|_{\bar g}(x)\leq C_kd.
$$
In particular, the estimates through second order and the Ricci-flatness of $g$ imply
$$
    R^2|\Ric_{\bar g}|_{\bar g}(x)\leq Cd.
$$

It remains to compare $d$ with $\delta(x)$. The map $e\mapsto RJ(e)$ identifies $P|_U$ with the frame bundle of $R^{-2}\bar g$. Under this identification, the connection metrics of $h$ and $R^{-2}\bar g$ are uniformly comparable on $A(R,3R/2)$. Indeed, the two base metrics are uniformly comparable, and the first derivative bounds for $\rho/R$ and the rescaled coframes bound the difference of their connection forms. Let $X\in\mathfrak a$ and denote the corresponding translation field on the frame bundle by $\widetilde X$. By \eqref{part i:eq:two-dimensional-geo-frame-lift}, this field corresponds to the differential lift of $X$ to the frame bundle of $R^{-2}\bar g$. Its horizontal component projects to $X(x)$, while its vertical component is represented by $\nabla^{\bar g}X(x)$. Since $\bar\rho(x)\sim R$, we have
$$
    |\widetilde X(e)|_{\mathcal F h}^2
    \sim R^{-2}|X(x)|_{\bar g}^2+|\nabla^{\bar g}X(x)|_{\bar g}^2
    \sim H_x(X,X).
$$
The translation action on the frame fiber is free, so $H_x$ is positive definite. Moreover, $H_x$ and the flat metric used to define $d$ are uniformly comparable inner products on $\mathfrak a$ with the same integral lattice $\Lambda$. Their covering radii are therefore uniformly comparable, namely
$$
    \delta(x)=\covrad_{H_x}\Lambda\sim d.
$$
This proves \eqref{part i:eq:two-dimensional-geo-average-estimates} and the asserted comparison with the intrinsic diameter in $\mathcal F h$. Finally, suppose $R_i\to\infty$ and $\mathfrak D(R_i)\to0$. By Lemma \ref{part i:lem:two-dimensional-geo-enlargement},
$$
    \sup_{R_i/2\leq R\leq 2R_i}\mathfrak D(R)\to0.
$$
Proposition \ref{part i:prop:two-dimensional-geo-structure} then implies that the diameters of the frame fibers over $A(R_i/2,2R_i)$ tend uniformly to zero. Hence $\delta(R_i)\to0$.
\end{proof}

We now consider the orbit space $B=Q/\SO(4)$ with the quotient metric $g_B$ induced by $\bar g$. For each $x\in U$, let $\mathcal O_x$ be the local torus orbit through $x$. We define a continuous radius function on $B$ by
$$
    r_B([x])=\min_{y\in\mathcal O_x}r(y).
$$
The frame torus fiber through any frame over $x$ projects onto $\mathcal O_x$ by $\pi$. Since $\pi$ is a Riemannian submersion with respect to $\mathcal F h$ and $h$, Proposition \ref{part i:prop:two-dimensional-geo-average} implies that the $h$-diameter of $\mathcal O_x$ is at most $C\delta(x)$. For $x\in A(R,3R/2)$, we have $\rho\sim R$ throughout $\mathcal O_x$ since $\rho\sim\bar\rho$ and $\bar\rho$ is constant along the orbit. Recalling that $g=\rho^2h$, we obtain
\begin{equation}\label{part i:eq:two-dimensional-geo-orbit-radius}
    0\leq r(x)-r_B([x])\leq\diam_M\mathcal O_x\leq CR\delta(x)\leq CR\delta(R).
\end{equation}
To study the geometry of $(B,R^{-2}g_B)$, we first work on the smooth frame quotient $Q$. As in the proof of Proposition \ref{part i:prop:two-dimensional-geo-average}, we identify $P|_U$ with the frame bundle of $R^{-2}\bar g$ by the map $e\mapsto RJ(e)$. By \eqref{part i:eq:two-dimensional-geo-frame-lift}, the translations along the fibers of $f$ preserve the connection metric $\mathcal F(R^{-2}\bar g)$. We denote the induced quotient metric on $Q$ by $q_R$. The $\SO(4)$-quotient of $(Q,q_R)$ is precisely $(B,R^{-2}g_B)$.

\begin{proposition}\label{part i:prop:two-dimensional-geo-quotients}
Under \eqref{part i:eq:two-dimensional-geo-annular-hypothesis}, the metrics $q_R$ have uniformly bounded geometry to the prescribed order over $A(R,3R/2)$. If $R_i\to\infty$, $\mathfrak D(R_i)\to0$ and $(M,g_{R_i},p)\to(X,d_X,o)$, then $(B,R_i^{-2}g_B)$ converges locally in the Gromov--Hausdorff sense to the corresponding annulus in $X\setminus\{o\}$.
\end{proposition}

\begin{proof}
By Lemma \ref{part i:lem:two-dimensional-geo-frame}, the local targets in \eqref{part i:eq:two-dimensional-local-fibration} admit normal coordinate charts of uniform radius. In these charts the submersion estimates of \cite{CFG} for $f$, together with \eqref{part i:eq:two-dimensional-geo-radius} and \eqref{part i:eq:two-dimensional-geo-coframe-estimate}, imply that $q_R$ is uniformly equivalent to the Euclidean metric with uniformly bounded derivatives through the required order. In particular, its injectivity radius is uniformly bounded below on smaller charts.

By Proposition \ref{part i:prop:two-dimensional-geo-average}, we have $\delta(R_i)\to0$. Thus $R_i^{-2}\bar g$ and $g_{R_i}$ are locally $(1+o(1))$-bi-Lipschitz by \eqref{part i:eq:two-dimensional-geo-average-estimates}. Since the rescaled orbit diameters tend uniformly to zero by \eqref{part i:eq:two-dimensional-geo-orbit-radius}, the quotient projection has locally vanishing distance distortion. This proves the asserted convergence, with $r_B/R_i$ converging to the distance function $d_X(o,\cdot)$.
\end{proof}

\subsubsection{The integral lattice and isotropy}

The quotient $B=Q/\SO(4)$ could have boundaries. Recall that the local $\T^2$-actions on $P|_U$ are free since they act by translations on the fibers of $f$. After passing to the quotient by $\SO(4)$, the induced local $\T^2$-actions on $U$ may have nontrivial isotropies. Boundaries of $B$ appear due to isotropies of the local $\T^2$-actions. We call a boundary arc of $B$ a \emph{rotational axis} if the identity component of the stabilizer along it is a circle. Boundary arcs can also occur due to finite isotropies. Near a two-dimensional orbit $\mathcal O_x$ in $U$, on a local finite cover of its neighborhood we have $D^2\times(\mathfrak a/\Lambda)$ with $\T^2$ acts on the torus $\mathfrak a/\Lambda$. For this finite cover,  each deck transformation acts on the torus over the center of the disk by $z\mapsto Az+c$, where $A$ preserves $H_x$ and $\Lambda$. If the transformation acts on the disk by reflection, the fixed line of the disk projects to a boundary arc of $B$, which we call a \emph{mirror}. Since $U$ is oriented, $\det A=-1$ in this case. Thus $A$ is a reflection of $(\mathfrak a,H_x)$. We let $\nu_\pm$ be primitive lattice generators of its $\pm1$ eigenlines in this mirror case. If the group acting on $D^2$ is dihedral of order $2m$ for some $m\geq2$, then two mirror arcs meet at $[x]$ at an angle $\pi/m$. We call such a point $[x]$ a \emph{mirror corner}.
At each isolated orbifold point $[x]$ of $B$, by going around $[x]$ we have the \emph{monodromy} on the $\mathbb T^2$.

\begin{lemma}\label{part i:lem:two-dimensional-geo-isotropy}
There is no fixed point of the local $\T^2$-action on $U$. Along a rotational axis the primitive period-one generator of the stabilizer circle rotates the normal plane at speed $2\pi$. At an interior orbifold point of $B$ the finite monodromy acts on the torus by translations.
At a mirror point $[x]$ we have $|\nu_\pm|_{H_x}\leq 4\delta(x)$. A mirror and a rotational axis cannot meet in the interior of the annular region.
\end{lemma}

\begin{proof}
The tangent representation of the stabilizer at $x$ is faithful by \eqref{part i:eq:two-dimensional-geo-frame-lift}, since the translations act freely on frames. Suppose that by contradiction there is a torus fix point. At a torus fixed point every nonzero $\lambda\in\Lambda$ would therefore rotate some tangent two-plane at speed at least $2\pi$. By \eqref{part i:eq:two-dimensional-geo-h}, the shortest nonzero lattice vector would have $H_x$-norm at least $2\pi$. The midpoint of the corresponding segment from the origin would then be at distance at least $\pi$ from $\Lambda$, a contradiction. 

At an interior orbifold point $[x]\in B$, after lifting its neighborhood to a finite cover we get $D^2\times(\mathfrak a/\Lambda)$. Each deck transformation acts on $D^2$ by a rotation. Since $U$ is oriented, its action $z\mapsto Az+c$ on the torus over the center of $D^2$ also preserves orientation. Thus $A\in\SL(2,\Z)$ has finite order. If $A\ne I$, then $I-A$ is invertible on $\mathfrak a$ and hence surjective on $\mathfrak a/\Lambda$. A solution of $(I-A)z=c$ would give a fixed point of the deck transformation, a contradiction. Thus $A=I$ and the monodromy acts by translations.

At a mirror the maps $I\pm A$ send $(\mathfrak a/\Lambda,H_x)$ onto the circles generated by $\nu_\pm$. Both maps are $2$-Lipschitz for the intrinsic circle metrics, so $|\nu_\pm|_{H_x}/2\leq 2\delta(x)$. At a junction with a rotational axis the reflection would preserve the singular orbit and hence its stabilizer circle. The primitive generator of this circle would lie on one of the two eigenlines. By continuity its $H_x$-norm would be at most $4\delta(x)<2\pi$, contrary to its rotation speed.
\end{proof}

We next compare the $H$-norms of a parallel field at different points. Write $\nabla=\nabla^{\bar g}$. For locally defined parallel fields $X,Y$, put $D^kH(X,Y)=\nabla^k(H(X,Y))$. By \eqref{part i:eq:two-dimensional-geo-h}, the Killing field identity $\nabla^2X=\Rm*X$ and the bounds on the curvature of $\bar g$ and the derivatives of $\bar\rho$, we have 
\begin{equation}\label{part i:eq:two-dimensional-geo-h-derivatives}
    |D^kH(X,Y)|\leq C_kr^{-k}|X|_H|Y|_H.
\end{equation}
In particular, $|\dd\log |X|_H|\leq C/r$ for $X\ne0$. If we continue $X$ along a path of length at most $LR$ in $\{R/L\leq r_B\leq LR\}$ using the affine trivializations, its $H$-norms at the endpoints are comparable with constants depending on $L$.

Near a rotational axis we choose the primitive generator $V$ of the stabilizer circle and a complementary parallel field $W$. Off the axis their \emph{Gram matrix} under $\bar g$ is
\begin{equation}\label{part i:eq:two-dimensional-geo-triangular}
    G=\begin{pmatrix}\mathtt{f}^2&\mathtt{f}^2\mathtt{a}\\ \mathtt{f}^2\mathtt{a}&\mathtt{f}^2\mathtt{a}^2+\mathtt{b}^2\end{pmatrix},
    \qquad \mathtt{f}=|V|_{\bar g},\qquad \mathtt{a}=\frac{\langle V,W\rangle_{\bar g}}{\mathtt{f}^2},\qquad \mathtt{b}=|W-\mathtt{a}V|_{\bar g}.
\end{equation}
While $\mathtt{f}$ vanishes on the axis, $\mathtt{b}$ measures the length of the remaining orbit direction. Fix $R\in[R_-,R_+]$, $L>2$ and a sufficiently small $c>0$. We consider points $[x]$ with $R\leq r_B([x])\leq 3R/2$ and take all balls and paths below in the region where the fibration is defined.

\begin{lemma}\label{part i:lem:two-dimensional-geo-jets}
If $B_{g_B}([x],cR)$ contains no rotational axis, then every parallel field $X$ satisfies
\begin{equation}\label{part i:eq:two-dimensional-geo-value-jet}
    H_x(X,X)\leq CR^{-2}|X(x)|_{\bar g}^2.
\end{equation}
If in addition we continue $V,W$ from an axis to $[x]$ along a path of length at most $LR$ in $\{R/L\leq r_B\leq LR\}$, then at $x$ we have
\begin{equation}\label{part i:eq:two-dimensional-geo-away-axis}
    \mathtt{f}\sim R,\qquad |\dd\log\mathtt{b}|\leq C/R,\qquad |\dd\mathtt{a}|\leq C\mathtt{b}/R^2.
\end{equation}
If $[x]$ lies on a rotational axis, then $\mathtt{b}$ extends by reflection across the axis to a smooth positive function and
\begin{equation}\label{part i:eq:two-dimensional-geo-on-axis}
    |\dd\log\mathtt{b}|\leq C/R\qquad\text{on }B_{g_B}([x],cR/2).
\end{equation}
\end{lemma}

\begin{proof}
We rescale to $R=1$, dividing $\bar\rho$ by $R$ as well so that our quadratic form $H$ is unchanged. If \eqref{part i:eq:two-dimensional-geo-value-jet} fails, there are parallel fields $X_i$ with $|X_i|_{H_{x_i}}=1$ and $|X_i(x_i)|\to0$ while $B_{g_B}([x_i],c)$ contains no rotational axis. Choose frames over $x_i$ and let $q_i$ be their images in the frame quotients. By \eqref{part i:eq:two-dimensional-geo-h}, after passing to a subsequence the matrices of $\nabla X_i(x_i)$ converge to a nonzero $L_0\in\mathfrak{so}(4)$.
By Proposition \ref{part i:prop:two-dimensional-geo-quotients} and equivariant compactness \cite{GroveKarcher}, after passing to a subsequence the frame quotients converge smoothly and $\SO(4)$-equivariantly near the orbits of $q_i$. Write $q_\infty=\lim q_i$. By \eqref{part i:eq:two-dimensional-geo-frame-lift}, the differential lift of $X_i$ is tangent to the fibers of $f_i$. Since $|X_i(x_i)|\to0$, the limiting rotation $L_0$ belongs to the stabilizer algebra of $q_\infty$. By equivariance, there are points arbitrarily close to $q_i$ with positive-dimensional stabilizers, contradicting the absence of rotational axes in $B_{g_B}([x_i],c)$. The same argument gives, for any $H_x$-orthonormal pair $X,Y$, even when the ball meets a rotational axis,
\begin{equation}\label{part i:eq:two-dimensional-geo-pair-bound}
    |X(x)|_{\bar g}+|Y(x)|_{\bar g}\geq C^{-1}R.
\end{equation}
Otherwise the two limiting rotations would be linearly independent, forcing a torus fixed point contrary to Lemma \ref{part i:lem:two-dimensional-geo-isotropy}.

We now prove \eqref{part i:eq:two-dimensional-geo-away-axis}. Since $V$ rotates the normal plane at speed $2\pi$ along the rotational axis, we have $|V|_H\sim1$ there. Applying \eqref{part i:eq:two-dimensional-geo-h-derivatives} along the path from the axis to $[x]$, we obtain $|V|_{H_x}\sim1$. Thus $\mathtt{f}(x)\sim1$ by \eqref{part i:eq:two-dimensional-geo-h} and \eqref{part i:eq:two-dimensional-geo-value-jet}. For $y$ near $x$, set $W_0(y)=W(y)-\mathtt{a}(x)V(y)$. Then $W_0$ is parallel, $W_0(x)$ is perpendicular to $V(x)$ and $|W_0(x)|=\mathtt{b}(x)$. Differentiating \eqref{part i:eq:two-dimensional-geo-triangular} at $x$ and applying \eqref{part i:eq:two-dimensional-geo-value-jet} to $V$ and $W_0$, we obtain
    $$|\dd\mathtt{b}|\leq|\nabla W_0|\leq C\mathtt{b},\qquad |\dd\mathtt{a}|\leq\mathtt{f}^{-2}\bigl(\mathtt{b}|\nabla V|+\mathtt{f}|\nabla W_0|\bigr)\leq C\mathtt{b}. $$
Rescaling back gives \eqref{part i:eq:two-dimensional-geo-away-axis}.

Finally, suppose that $[x]$ lies on a rotational axis. Since replacing $W$ by $\lambda W+\mu V$ for constants $\lambda\ne0$ and $\mu$ only multiplies $\mathtt{b}$ by $|\lambda|$, we may assume that $|W|_{H_x}=1$ and $H_x(V,W)=0$. Since $V(x)=0$, applying \eqref{part i:eq:two-dimensional-geo-pair-bound} to $V/|V|_{H_x}$ and $W$ gives $|W(x)|_{\bar g}\geq C^{-1}$. Let $s$ denote the distance to the axis and $z$ the arclength parameter along it. By rotational invariance and the fact that $V$ rotates the normal plane at speed $2\pi$, we can write
    $$\mathtt{f}^2=s^2\psi(s^2,z),\qquad\langle V,W\rangle_{\bar g}=s^2\chi(s^2,z),\qquad \psi(0,z)=4\pi^2,$$
where $\psi$ and $\chi$ are smooth. Derivative bounds for $V$ and $W$ give uniform $C^1$ bounds for $\psi$ and $\chi$. Since $|W|_{\bar g}^2$ is also a smooth function of $s^2$ and $z$, it follows that $\mathtt{b}^2=|W|_{\bar g}^2-\frac{s^2\chi^2}{\psi}$ extends smoothly by reflection across the axis with a uniform $C^1$ bound. As $\mathtt{b}(x)=|W(x)|_{\bar g}\geq C^{-1}$, for sufficiently small $c$ we have $\mathtt{b}\geq C^{-1}$ and hence $|\dd\log\mathtt{b}|\leq C$ on $B_{g_B}([x],c/2)$. Rescaling back gives \eqref{part i:eq:two-dimensional-geo-on-axis}.
\end{proof}

Finally, we mention the convergence of the parallel fields under blow-down. Suppose $R_i\to\infty$, $\mathfrak D(R_i)\to0$ and $(M,g_{R_i},p)\to(X,d_X,o)$. Let $q_i\in(M,g_{R_i})$ converge to $q_\infty\in X\setminus\{o\}$. As in the proof of Lemma \ref{part i:lem:prelim-derivatives}, for sufficiently small $\varepsilon>0$ independent of $i$, the universal covers $\widetilde B_i$ of $B_i=B_{g_{R_i}}(q_i,\varepsilon)$ are non-collapsed. By \eqref{part i:eq:two-dimensional-geo-average-estimates}, after passing to a subsequence, the lifts of $g_{R_i}$ and $\bar g_i=R_i^{-2}\bar g$ converge to the same Ricci-flat metric $g_\infty$. On each $\widetilde B_i$, we choose a parallel basis $V_i,W_i$ of $\mathfrak a$ such that, at a lift of $q_i$, we have
    $$|aV_i+bW_i|_H^2\sim a^2+b^2$$
uniformly for all $a,b\in\R$. All of the following convergence holds to the prescribed order.

\begin{proposition}\label{part i:prop:two-dimensional-geo-reduced-data}
    After passing to a subsequence, $V_i,W_i$ converge to commuting Killing fields $V,W$ of $g_\infty$ whose first jets $(V,\nabla V)$ and $(W,\nabla W)$ are linearly independent. The Gram matrices of $V_i,W_i$ converge to that of $V,W$. Wherever $V,W$ are linearly independent, the curvature forms of the connections orthogonal to the orbits converge to those of the limiting connection. 
\end{proposition}

\begin{proof}
    For any $a,b\in\R$, put $Y_i=aV_i+bW_i$. By \eqref{part i:eq:two-dimensional-geo-h} and \eqref{part i:eq:two-dimensional-geo-h-derivatives}, we have
        $$|Y_i|_{\bar g_i}^2+|\nabla^{\bar g_i}Y_i|_{\bar g_i}^2\sim a^2+b^2.$$
    The Killing field identity gives uniform bounds on the higher derivatives of $V_i,W_i$. On overlaps, the same estimate bounds the changes of basis and their inverses. The proposition follows by passing to a subsequence.
\end{proof}

\subsubsection{The Ricci tensor of the invariant metric}\label{part i:subsubsec:two-dimensional-propagation}

We now use the local torus symmetry of $\bar g$ to derive the equations that control the variation of the fiber diameters. We first recall the formulas for the horizontal and vertical components of $\Ric_{\bar g}$. On a chart where the local torus action is free, let $x^1,x^2$ be coordinates on the quotient $B$ and $y^1,y^2\in\R/\Z$ the period-one coordinates along the torus corresponding to a parallel integral basis of $\Lambda$. At a two-dimensional orbit with finite monodromy we work on the local finite cover. With $G_{IJ}=\bar g(\partial_{y^I},\partial_{y^J})$, we can write
    $$\bar g=g_B+G_{IJ}(\dd y^I+A^I)(\dd y^J+A^J),\qquad F^I=\dd A^I.$$
The two-forms $F^1,F^2$ represent the curvature of this connection.

Let $v=\sqrt{\det G}$ and $D_f$ be the area and diameter of the flat torus $(\mathfrak a/\Lambda,G)$, respectively, and put $u=\log v$. Both $v$ and $D_f$ are independent of the choice of integral basis since the changes of basis lie in $\GL(2,\Z)$. We use $g_B$ for all derivatives and contractions in the base variables, with $\Delta=\operatorname{tr}_{g_B}\operatorname{Hess}$. Denote by $D_aG$ the derivative of the entries of $G$ in the chosen parallel basis and put
$$
    P_a=G^{-1}D_aG,\qquad \operatorname{tr}(P^2)=g_B^{ab}\operatorname{tr}(P_aP_b),\qquad
    |F|^2=\tfrac12 G_{IJ}F^I_{ab}F^{J,ab}.
$$
Since $\dd u=\tfrac12\operatorname{tr}(G^{-1}DG)$, the formulas in \cite{Lott} for the horizontal and vertical components of $\Ric_{\bar g}$ take the form
\begin{equation}\label{part i:eq:two-dimensional-eq-horizontal}
    \Ric^{\rm hor}_{ab}(\bar g)=\Ric_{ab}(g_B)-\nabla_a\nabla_bu-\tfrac14\operatorname{tr}(P_aP_b)-\tfrac12 G_{IJ}g_B^{cd}F^I_{ac}F^J_{bd}
\end{equation}
and
\begin{equation}\label{part i:eq:two-dimensional-eq-vertical}
    \Ric^{\rm vert}_{IJ}(\bar g)=-\tfrac12\bigl(\Delta G+\langle\dd u,DG\rangle-g_B^{ab}(D_aG)G^{-1}(D_bG)\bigr)_{IJ}
    +\tfrac14 G_{IK}G_{JL}F^K_{ab}F^{L,ab}.
\end{equation}
In the following we let $K$ denote the Gauss curvature of $g_B$.

\begin{proposition}\label{part i:prop:two-dimensional-reduction}
On the open set $\{[x]\in B:\dim\mathcal O_x=2\}$, we have
\begin{equation}\label{part i:eq:two-dimensional-eq-free}
    K-\tfrac12\Delta u=\mathcal D+e,\qquad
    \mathcal D=\tfrac18\operatorname{tr}(P^2)+\tfrac12|F|^2\geq0,\qquad
    e=\tfrac12\operatorname{tr}_{g_B}\Ric^{\rm hor}(\bar g).
\end{equation}
Moreover, $\log D_f$ is locally Lipschitz and satisfies the following almost everywhere
\begin{equation}\label{part i:eq:two-dimensional-eq-diameter-gradient}
    |\dd\log D_f|^2\leq\tfrac14\operatorname{tr}(P^2)\leq2\mathcal D.
\end{equation}
\end{proposition}

\begin{proof}
Equation \eqref{part i:eq:two-dimensional-eq-free} is half the $g_B$-trace of \eqref{part i:eq:two-dimensional-eq-horizontal}. In a $g_B$-orthonormal frame, $\operatorname{tr}(P^2)$ is the sum of the squared norms of the symmetric matrices $G^{-1/2}(D_aG)G^{-1/2}$. Thus along any unit speed curve in $B$, every nonzero parallel vector $w\in\mathfrak a$ satisfies
$$
    \Big|\frac{\dd}{\dd t}\log |w|_{G(t)}\Big|\leq\tfrac12\|G^{-1/2}\dot G G^{-1/2}\|_{\rm op}\leq\tfrac12\sqrt{\operatorname{tr}(P^2)}.
$$
Since the right hand side is independent of $w$, the integrated inequality also holds for $\log D_f$ by the formula $D_f=\sup_z\inf_{\lambda\in\Lambda}|z-\lambda|_G$. Hence $\log D_f$ is locally Lipschitz and satisfies \eqref{part i:eq:two-dimensional-eq-diameter-gradient} wherever it is differentiable.
\end{proof}

Finally, we derive an analogue of \eqref{part i:eq:two-dimensional-eq-free} for  domains meeting a rotational axis.
Since $v$ vanishes along a rotational axis of $B$, the function $u=\log v$ in \eqref{part i:eq:two-dimensional-eq-free} is singular there. Let $V$ be the primitive generator of the stabilizer circle and choose $W$ so that $(V,W)$ is a parallel integral basis of $\Lambda$. Recall from \eqref{part i:eq:two-dimensional-geo-triangular} that $v=\mathtt{f}\mathtt{b}$. While $\mathtt{f}$ vanishes along the axis, by Lemma \ref{part i:lem:two-dimensional-geo-jets}, $\mathtt{b}$ extends smoothly by reflection across the axis and remains positive. In particular, $\log\mathtt{b}$ has zero normal derivative along the axis. We therefore derive an analogue of \eqref{part i:eq:two-dimensional-eq-free} for $\log\mathtt{b}$. Off the axis, let $F^1,F^2$ be the components of $F$ in the basis $(V,W)$ and put
	$$
	\begin{aligned}
		e_1&=V/\mathtt{f},\qquad e_2=(W-\mathtt{a}V)/\mathtt{b},\qquad q=(\mathtt{f}/\mathtt{b})^2|\dd\mathtt{a}|^2,\\
		Q_1&=\mathtt{f}^2|F^1+\mathtt{a}F^2|^2,\qquad Q_2=\mathtt{b}^2|F^2|^2.
	\end{aligned}
	$$
Taking the $G$-trace and the $(e_2,e_2)$-component of \eqref{part i:eq:two-dimensional-eq-vertical}, respectively, we obtain
\begin{equation}\label{part i:eq:two-dimensional-eq-vertical-components}
	\begin{aligned}
		\Delta u+|\dd u|^2
			&=\tfrac12(Q_1+Q_2)-\Ric_{\bar g}(e_1,e_1)-\Ric_{\bar g}(e_2,e_2),\\
		\Delta\log\mathtt{b}+\langle\dd u,\dd\log\mathtt{b}\rangle
			&=-\tfrac12q+\tfrac12Q_2-\Ric_{\bar g}(e_2,e_2).
	\end{aligned}
\end{equation}
To see the second identity, fix a point $x$ and compute in the parallel basis $(V,W-\mathtt{a}(x)V)$. In this basis $G$ is diagonal at $x$, and the $(e_2,e_2)$-component of $\Delta G-g_B^{ab}(D_aG)G^{-1}(D_bG)$ equals $2\Delta\log\mathtt{b}+q$. By \eqref{part i:eq:two-dimensional-geo-triangular}, we also have
	$$|F|^2=Q_1+Q_2,\qquad \operatorname{tr}(P^2)=4|\dd\log\mathtt{f}|^2+4|\dd\log\mathtt{b}|^2+2q.$$
To eliminate $\Delta u$ from \eqref{part i:eq:two-dimensional-eq-free}, we add half the first equation in \eqref{part i:eq:two-dimensional-eq-vertical-components} and subtract the second. Using $u=\log\mathtt{f}+\log\mathtt{b}$, we obtain
\begin{equation}\label{part i:eq:two-dimensional-eq-residual}
	K-\Delta\log\mathtt{b}=|\dd\log\mathtt{b}|^2+\tfrac34q+\tfrac34Q_1+\tfrac14Q_2+e
	-\tfrac12\Ric_{\bar g}(e_1,e_1)+\tfrac12\Ric_{\bar g}(e_2,e_2).
\end{equation}
By \eqref{part i:eq:two-dimensional-geo-average-estimates}, the terms involving $\Ric_{\bar g}$ in \eqref{part i:eq:two-dimensional-eq-free} and \eqref{part i:eq:two-dimensional-eq-residual} are bounded in absolute value by $C\delta(x)R^{-2}$ for $x\in A(R,3R/2)$.

\subsection{Diameter estimates}\label{part i:subsec:two-dimensional-finite-estimates}

We continue to assume \eqref{part i:eq:two-dimensional-geo-annular-hypothesis} and work on the orbit space $(B,g_B)$ of $(U,\bar g)$. Since $H$ is invariant along each orbit, we write $H_{[x]}=H_x$ for $x\in U$. Recall that $\delta([x])=\covrad_{H_{[x]}}\Lambda$ is comparable to the diameter of the torus fiber of $f$ through any frame over $x$. Our goal is to estimate $\delta(R)$ for $R\in[R_-,R_+]$ in terms of $\delta(R_-)$. We first prove decay of $\delta(R)$ in regions of $B$ without rotational axes. For regions of $B$ bounded by two rotational arcs, we prove that $\delta(R)\leq C\delta(R_-)$ with $C$ independent of $R_+/R_-$.

We measure all lengths and areas on $B$ with respect to $g_B$. Set $R_0=R_-$ and $R_j=2^jR_0$, and let $N$ be the unique integer such that $R_N\leq R_+<2R_N$. We consider the annuli
	$$A_j=\{R_j\leq r_B\leq 2R_j\},\qquad 0\leq j\leq N.$$
For later use, we also choose connected domains $E_j\subset B$ with uniformly bounded geometry in the rescaled metric $R_j^{-2}g_B$ such that, for some fixed $L>4$,
	$$A_j\cup A_{j+1}\subset E_j\subset\{R_j/L<r_B<LR_j\},\qquad 0\leq j<N,$$
whose existence is guanrateed by compactness of $\mathcal C_2(M)$. For later application of Gauss--Bonnet theorem, we will use regular level sets of $\bar\rho$ as boundary curves. Since $\bar\rho$ is comparable to $r_B$, we can fix $a,b>0$ such that $2aR_j<\bar\rho<bR_j$ whenever $R_j/L<r_B<LR_j$. Note that $A_j$ and $\{aR_j\leq\bar\rho\leq2bR_j\}$ need not be connected. By Lemma \ref{part i:lem:two-dimensional-geo-paths}, we can enlarge the latter to a connected set $A_j^*$ on which $r_B\sim R_j$ and within which any two points can be joined by a path of length at most $CR_j$.

\subsubsection{Regions without rotational boundary}

We first consider the case in which the $cR_j$-neighborhood of $A_j^*$ in $(B,g_B)$ contains no rotational axis for any $0\leq j\leq N$, with $c>0$ as in Lemma \ref{part i:lem:two-dimensional-geo-jets}. We still allow interior orbifold points and mirrors. Recall from Section \ref{part i:subsubsec:two-dimensional-propagation} that $D_f$ denotes the diameter of the flat torus $(\mathfrak a/\Lambda,G)$. Set
	$$\lambda_j=R_j^{-1}\sup_{A_j^*}D_f.$$
By Lemma \ref{part i:lem:two-dimensional-geo-jets}, we have $H\sim R_j^{-2}G$ on $A_j^*$ and hence $\sup_{A_j^*}\delta\sim\lambda_j$. It therefore suffices to prove decay of $\lambda_j$. Lemma \ref{part i:lem:two-dimensional-geo-jets} also gives $|\nabla^{\bar g}X|\leq C|X|_{\bar g}/R_j$ on $A_j^*$ for every parallel field $X$. Differentiating the entries of $G$ in a parallel basis and using \eqref{part i:eq:two-dimensional-eq-diameter-gradient}, we obtain
	$$|\dd u|+|\dd\log D_f|\leq C/R_j$$
almost everywhere on $A_j^*$. Moreover, for $x\in U$ with $[x]\in A_j$, the pointwise estimate in the proof of Proposition \ref{part i:prop:two-dimensional-geo-average} gives
	$$R_j^2|\Ric_{\bar g}|_{\bar g}(x)\leq C\delta([x])\leq C\lambda_j.$$

To prove the decay of $\lambda_j$ in Proposition \ref{part i:prop:two-dimensional-free}, we will compare the averages of $\log D_f$ on $A_0$ and $A_n$. For this purpose, we first use the Gauss--Bonnet theorem to estimate the integral of $\mathcal D$ over $E_0\cup\cdots\cup E_{n-1}$. Let $V$ be the union of the $cR_j$-neighborhoods of $A_j^*$ for $0\leq j\leq N$. By assumption, $V$ contains no rotational axis but may have mirrors. In the presence of mirrors, we let $\widehat V$ be the double of $V$ along the mirrors and $\pi:\widehat V\to V$ the natural projection. Each mirror corner then becomes an isolated orbifold point of $\widehat V$. Otherwise, we take $\widehat V=V$ and $\pi=\Id$. We use the same notation for functions and tensors on $V$ and their pullbacks to $\widehat V$. For each isolated orbifold point $q\in\widehat V$, let $\ell_q$ denote its order.

\begin{lemma}\label{part i:lem:two-dimensional-free-energy}
	For each $1\leq n\leq N$, there is a compact connected domain $D_n\subset V$ containing $E_0\cup\cdots\cup E_{n-1}$ such that $\Omega_n=\pi^{-1}(D_n)$ satisfies
	\begin{equation}\label{part i:eq:two-dimensional-eq-free-energy}
		\int_{\Omega_n}\mathcal D\dd A+\sum_{q\in\Omega_n}2\pi(1-\ell_q^{-1})\leq C+C\sum_{j=0}^n\lambda_j,
	\end{equation}
	where the sum on the left is over the isolated orbifold points of $\Omega_n$ and $C$ is independent of $n$ and $N$.
\end{lemma}

\begin{proof}
	By the choice of $a,b$,
		$$E_0\cup\cdots\cup E_{n-1}\subset\{2aR_0<\bar\rho<bR_n\}.$$
	We choose regular values $t_-\in[aR_0,2aR_0]$ and $t_n\in[bR_n,2bR_n]$ of $\bar\rho$ on $\widehat V$ as follows. For either interval $I$, write $R$ for the corresponding radius $R_0$ or $R_n$. The region $\{\bar\rho\in I\}$ has area at most $CR^2$. From our control for $\bar\rho$ on $U$, we have  $|\dd\bar\rho|\leq C$ and $|\Hess\bar\rho|\leq C/R$ there. For a unit tangent $T$ to a regular level of $\bar \rho$, we have $|k_{g_B}||\dd\bar\rho|=|\Hess\bar\rho(T,T)|$. Thus the coarea formula gives
		$$\int_I\int_{\{\bar\rho=t\}}(R^{-1}+|k_{g_B}|)\dd s\dd t\leq CR.$$
	As $|I|\sim R$, we can choose a regular level in each interval with length at most $CR$ and total absolute geodesic curvature at most $C$. We use the same $t_-$ for all $n$.

	The union $E_0\cup\cdots\cup E_{n-1}$ is connected since $A_{j+1}\subset E_j\cap E_{j+1}$ for $0\leq j<n-1$. Let $D_n$ be the component of $\{t_-\leq\bar\rho\leq t_n\}$ in $V$ containing this union. Then $\Omega_n=\pi^{-1}(D_n)$ has smooth boundary and at most two connected components, each with nonempty boundary. Hence the underlying surface $|\Omega_n|$ has Euler characteristic at most two. Integrating \eqref{part i:eq:two-dimensional-eq-free} over $\Omega_n$ and applying the Gau{\ss}--Bonnet theorem and the divergence theorem, we obtain
		$$\int_{\Omega_n}\mathcal D\dd A+\sum_{q\in\Omega_n}2\pi(1-\ell_q^{-1})=2\pi\chi(|\Omega_n|)-\int_{\partial\Omega_n}\bigl(k_{g_B}+\tfrac12\partial_\nu u\bigr)\dd s-\int_{\Omega_n}e\dd A,$$
	where $\nu$ is the outward unit normal. Since $\{\bar\rho=t_-\}\subset\pi^{-1}(A_0^*)$ and $\{\bar\rho=t_n\}\subset\pi^{-1}(A_n^*)$, we have $|\partial_\nu u|\leq C/R_0$ on $\partial\Omega_n\cap\{\bar\rho=t_-\}$ and $|\partial_\nu u|\leq C/R_n$ on $\partial\Omega_n\cap\{\bar\rho=t_n\}$. By our choice of $t_-$ and $t_n$, the boundary integral is bounded in absolute value by $C$.

	Since $R_{j+1}=2R_j$, the regions $\{aR_j\leq\bar\rho\leq2bR_j\}\subset A_j^*$ for $0\leq j\leq n$ cover $D_n$. Each has area at most $CR_j^2$ by the uniform bounds on the quotient metrics. Moreover, \eqref{part i:eq:two-dimensional-geo-average-estimates} gives $|e|\leq C\lambda_j/R_j^2$ there since $r_B\sim R_j$ and $\sup_{A_j^*}\delta\sim\lambda_j$. Since $\pi$ is at most two-to-one, $\int_{\Omega_n}|e|\dd A\leq C\sum_{j=0}^n\lambda_j$, proving \eqref{part i:eq:two-dimensional-eq-free-energy}.
\end{proof}

\begin{proposition}\label{part i:prop:two-dimensional-free}
	There are $\eta,c>0$ and $C<\infty$, independent of $N$, such that if $\lambda_j\leq\eta$ for every $j$, then
	\begin{equation}\label{part i:eq:two-dimensional-eq-free-decay}
		\lambda_j\leq C\lambda_0\exp\bigl(-cj+C\sqrt{j+1}\bigr),\qquad 0\leq j\leq N.
	\end{equation}
\end{proposition}

\begin{proof}
	Let $m_j$ be the average of $\log D_f$ on $A_j$ with respect to $g_B$. Since $A_j$ and $A_{j+1}$ each take a fixed fraction of the area of $E_j$, the Poincar\'e inequality on $E_j$ and \eqref{part i:eq:two-dimensional-eq-diameter-gradient} give
		$$|m_{j+1}-m_j|^2\leq C\int_{E_j}|\dd\log D_f|^2\dd A\leq C\int_{E_j}\mathcal D\dd A.$$
	For $1\leq n\leq N$, let $D_n$ and $\Omega_n$ be as in Lemma \ref{part i:lem:two-dimensional-free-energy}. Since $E_j\subset\{R_j/L<r_B<LR_j\}$ and $R_j=2^jR_0$, each point of $D_n$ belongs to at most $C$ of the sets $E_j$. By Cauchy--Schwarz and \eqref{part i:eq:two-dimensional-eq-free-energy},
		$$|m_n-m_0|^2\leq n\sum_{j=0}^{n-1}|m_{j+1}-m_j|^2\leq Cn\int_{\Omega_n}\mathcal D\dd A\leq Cn\biggl(1+\sum_{j=0}^n\lambda_j\biggr).$$
	Since $\lambda_j\leq\eta$ for every $j$, we obtain
	\begin{equation}\label{part i:eq:two-dimensional-eq-free-means}
		|m_n-m_0|\leq C\sqrt{n+1}+C\sqrt{\eta}(n+1).
	\end{equation}

	Any two points of $A_j^*$ can be joined in $A_j^*$ by a path of length at most $CR_j$. Since $|\dd\log D_f|\leq C/R_j$ there, we have $|\log(R_j\lambda_j)-m_j|\leq C$. Applying this estimate at $j=0$ and $j=n$ and using \eqref{part i:eq:two-dimensional-eq-free-means} together with $R_n=2^nR_0$, we obtain
		$$\log(\lambda_n/\lambda_0)\leq C+C\sqrt{n+1}-(\log 2-C\sqrt{\eta})n.$$
	Choosing $\eta$ sufficiently small that $C\sqrt{\eta}\leq(\log 2)/2$ proves \eqref{part i:eq:two-dimensional-eq-free-decay}.
\end{proof}

\subsubsection{Regions with two rotational boundary arcs}\label{part i:subsubsec:two-dimensional-two-rotational-arcs}

We now consider the case of two rotational boundary arcs extending across the scales $R_0,\ldots,R_N$. Our goal is to prove that $\lambda_j\leq C\lambda_0$ for all $0\leq j\leq N$, with $C$ independent of $N$ (Proposition \ref{part i:prop:two-dimensional-rotation}). To compare the generators of the two stabilizer circles at different scales in a fixed parallel basis of $\Lambda$, we work on topological rectangles. We specify here the geometric assumptions on these rectangles and leave their construction to Section \ref{part i:subsubsec:two-dimensional-finite-boundary}.

Let $S\subset B$ be homeomorphic to a closed rectangle with two opposite sides $\Gamma_+$ and $\Gamma_-$ lying on rotational axes of $B$. We call the other two sides the inner and outer boundary curves of $S$. Assume that $S$ admits an enlargement $S^*\subset B$ of the same form such that
	$$S\subset\bigcup_{j=0}^N A_j^*\subset S^*\subset\{C^{-1}R_0\leq r_B\leq CR_N\}.$$
The two rotational sides of $S^*$ extend $\Gamma_+$ and $\Gamma_-$, respectively, and we continue to denote them by $\Gamma_\pm$. At scale $R$, we use the metric $R^{-2}g_B$, which under \eqref{part i:eq:two-dimensional-geo-annular-hypothesis} has uniformly bounded geometry where $r_B\sim R$. We assume the following conditions on $S$ and $S^*$, with constants $\kappa,C>0$ independent of $j$ and $N$.

\begin{enumerate}[(i)]
	\item For each $0\leq j\leq N$, there is a connected domain $C_j\subset S\cap A_j$ with a point $p_j\in C_j$. At scale $R_j$, we have
		$$\operatorname{Area}(C_j)\geq\kappa,\qquad \operatorname{diam}(C_j)\leq C,\qquad d(C_j,\Gamma_\pm)\geq\kappa,$$
	where the diameter is intrinsic. For $j<N$, there is a connected domain $E'_j\subset S^*\cap E_j$ containing $C_j\cup C_{j+1}$. At scale $R_j$, we have $d(E'_j,\Gamma_\pm)\geq\kappa$, the Poincar\'e constant of $E'_j$ is at most $C$, and $p_j$ and $p_{j+1}$ can be joined in $E'_j$ by a path of length at most $C$.

	\item At scale $R_j$, the area of $A_j^*$ is at most $C$ and the two rotational arcs are separated by at least $\kappa$ on $A_j^*$. Moreover, $p_j$ can be joined to each of $\Gamma_\pm$ and to every point of $A_j^*$ by paths in $S^*$ of length at most $C$ along which $r_B\sim R_j$.

	\item For each $1\leq n\leq N$, there is a rectangle $\Omega_n$ with two opposite sides on $\Gamma_+$ and $\Gamma_-$ such that
		$$E'_0\cup\cdots\cup E'_{n-1}\subset\Omega_n\subset\bigcup_{j=0}^n A_j^*.$$
	The inner and outer boundary curves of $\Omega_n$ lie in $\{r_B\sim R_0\}$ and $\{r_B\sim R_n\}$, respectively. Both curves avoid the isolated orbifold points of $B$ and meet $\Gamma_\pm$ orthogonally. At scales $R_0$ and $R_n$, respectively, their lengths and total absolute geodesic curvatures are bounded by $C$.
\end{enumerate}

By Lemma \ref{part i:lem:two-dimensional-geo-isotropy}, the monodromy around each isolated orbifold point in the interior of $S^*$ acts by translations and hence induces the identity on $\Lambda$. Since $S^*$ is homeomorphic to a rectangle, we can therefore fix a parallel integral basis of $\Lambda$ on $S^*$. Let $\nu_\pm$ be the primitive period-one generators of the stabilizer circles along $\Gamma_\pm$, extended by parallel transport to $S^*$. Along $\Gamma_\pm$, $\nu_\pm$ rotates the normal plane at speed $2\pi$, so $|\nu_\pm|_H\sim1$ there. Applying \eqref{part i:eq:two-dimensional-geo-h-derivatives} along the paths in (ii) and Lemma \ref{part i:lem:two-dimensional-geo-jets} at $p_j$, we obtain
\begin{equation}\label{part i:eq:two-dimensional-eq-jet-bounds}
	|\nu_+|_H\sim|\nu_-|_H\sim1\quad\text{on }A_j^*,\qquad H_{p_j}\sim R_j^{-2}G_{p_j}.
\end{equation}
Moreover, $H_{[x]}\sim H_{p_j}$ for every $[x]\in A_j^*$, so $\delta([x])\sim\delta(p_j)$. Since $R_j^{-2}G\leq CH$ on $A_j^*$, comparing the covering radii of $\Lambda$ with respect to these two quadratic forms gives $R_j^{-1}D_f\leq C\delta$ on $A_j^*$ and $R_j^{-1}D_f(p_j)\sim\delta(p_j)$ by \eqref{part i:eq:two-dimensional-eq-jet-bounds}. Thus
	$$\lambda_j=R_j^{-1}\sup_{A_j^*}D_f\sim\sup_{A_j^*}\delta\sim\delta(p_j).$$

\begin{proposition}\label{part i:prop:two-dimensional-rotation}
There are $\eta>0$ and $C<\infty$, independent of $N$, such that if $\lambda_j\leq\eta$ for every $j$, then
$$
    \lambda_j\leq C\lambda_0,\qquad 0\leq j\leq N.
$$
\end{proposition}

\begin{proof}
	Since $\lambda_j\sim\delta(p_j)=\covrad_{H_{p_j}}\Lambda$, our goal is to prove $H_{p_j}\leq CH_{p_0}$ for all $j$. Let $\vartheta$ be the sine of the angle between $\nu_+$ and $\nu_-$ with respect to $H$. For $\alpha>0$ sufficiently small, it suffices to prove
		$$\max_{0\leq j\leq n}\vartheta(p_j)<\alpha\quad\Longrightarrow\quad H_{p_n}\leq CH_{p_0}.$$
	To see this, if $\vartheta(p_j)\geq\alpha$ for some $j$, we let $j_0$ be the first such index. For any $X\in\mathfrak a$, write $X=s\nu_++t\nu_-$. By \eqref{part i:eq:two-dimensional-eq-jet-bounds} and $\vartheta(p_{j_0})\geq\alpha$,
		$$H_{p_j}(X,X)\leq C(s^2+t^2)\leq C\alpha^{-2}H_{p_{j_0}}(X,X),\qquad 0\leq j\leq N.$$
	If $j_0=0$, we are done. Otherwise, \eqref{part i:eq:two-dimensional-geo-h-derivatives} along the path in (i) gives $H_{p_{j_0}}\leq CH_{p_{j_0-1}}$. By the choice of $j_0$, we have $\vartheta(p_j)<\alpha$ for all $0\leq j\leq j_0-1$. Thus, once we prove the above implication, applying it with $n=j_0-1$ gives $H_{p_{j_0-1}}\leq CH_{p_0}$. Combining these estimates, we obtain
	$$H_{p_j}\leq C\alpha^{-2}H_{p_{j_0}}\leq C\alpha^{-2}H_{p_{j_0-1}}\leq C\alpha^{-2}H_{p_0}$$
    for every $0\leq j\leq N$.

	Fix $1\leq n\leq N$ with $\max_{0\leq j\leq n}\vartheta(p_j)<\alpha$ and now we would like to prove $H_{p_n}\leq CH_{p_0}$. Complete $V=\nu_+$ to a parallel integral basis $(V,W)$ of $\Lambda$ and write $\mathtt a_j=\mathtt a(p_j)$, $\mathtt b_j=\mathtt b(p_j)$. By \eqref{part i:eq:two-dimensional-geo-triangular} and \eqref{part i:eq:two-dimensional-eq-jet-bounds}, for $X=sV+tW$ we have
		$$H_{p_j}(X,X)\sim R_j^{-2}G_{p_j}(X,X)\sim(s+\mathtt a_jt)^2+(\mathtt b_j/R_j)^2t^2.$$
	We will bound both $\mathtt b_n/R_n$ and $|\mathtt a_n-\mathtt a_0|$ by $C\mathtt b_0/R_0$.

	\begin{claim}
		For $1\leq k\leq n$, we have
		\begin{equation}\label{part i:eq:two-dimensional-eq-strip-energy}
			\int_{E'_0\cup\cdots\cup E'_{k-1}}|\dd\log\mathtt b|^2\dd A\leq C+C(\eta+\alpha)(k+1),
		\end{equation}
		where $C$ is independent of $\eta,\alpha,k$ and $N$.
	\end{claim}

	\begin{proof}[Proof of the claim]
		On the two-dimensional orbits set $\mathtt b_\pm=v/|\nu_\pm|_{\bar g}$, so that $\mathtt b_+=\mathtt b$. By Lemma \ref{part i:lem:two-dimensional-geo-jets}, $\log\mathtt b_\pm$ extends smoothly across $\Gamma_\pm$ with zero normal derivative. We combine the two gradients to obtain a vector field tangent to both arcs.

		For $j\leq k$ and $[x]\in A_j^*$, we have $H_{[x]}\sim H_{p_j}$, so $\vartheta([x])\leq C\vartheta(p_j)\leq C\alpha$. If $d_{g_B}([x],\Gamma_\pm)\geq cR_j$, then
		\begin{equation}\label{part i:eq:two-dimensional-eq-strip-gradients}
			|\dd\log\mathtt b_--\dd\log\mathtt b_+|\leq C\alpha/R_j.
		\end{equation}
		Indeed, choose a constant $s$ so that $Z=\nu_--s\nu_+$ is $H_x$-orthogonal to $\nu_+$. By \eqref{part i:eq:two-dimensional-eq-jet-bounds} and the angle bound, $|s|\sim1$ and $|Z|_{H_x}\leq C\alpha$. At $x$, \eqref{part i:eq:two-dimensional-geo-h} and Lemma \ref{part i:lem:two-dimensional-geo-jets} give
			$$R_j^{-1}|Z|_{\bar g}+|\nabla^{\bar g}Z|_{\bar g}\leq C\alpha,\qquad |\nu_\pm|_{\bar g}\sim R_j,\qquad |\nabla^{\bar g}\nu_\pm|_{\bar g}\leq C.$$
		Differentiating $\log|s\nu_+|_{\bar g}-\log|s\nu_++Z|_{\bar g}$ at $x$ gives \eqref{part i:eq:two-dimensional-eq-strip-gradients}.

		Choose a smooth cutoff $\psi:[0,\infty)\to[0,1]$ equal to $1$ on $[0,1]$ and $0$ on $[2,\infty)$. On $\Omega_k$ put
			$$\chi=\psi\biggl(\frac{d_{g_B}(\cdot,\Gamma_-)}{\varepsilon\bar\rho}\biggr),\qquad J=(1-\chi)\nabla\log\mathtt b_++\chi\nabla\log\mathtt b_-.$$
		By (i) and (ii), we can fix $\varepsilon>0$ small enough that $\chi=0$ near $\Gamma_+$ and on $E'_0\cup\cdots\cup E'_{k-1}$. On $\Omega_k\cap A_j^*$, $|\dd\chi|\leq C/R_j$ almost everywhere and $d_{g_B}(\cdot,\Gamma_\pm)\geq cR_j$ on the support of $\dd\chi$.

		Since $\delta\leq C\lambda_j\leq C\eta$ on $A_j^*$, \eqref{part i:eq:two-dimensional-geo-average-estimates} and \eqref{part i:eq:two-dimensional-eq-residual} give, off the axes,
			$$K-\Delta\log\mathtt b_\pm\geq|\dd\log\mathtt b_\pm|^2-C\eta R_j^{-2}.$$
		Moreover, \eqref{part i:eq:two-dimensional-eq-strip-gradients} gives $|\langle\dd\chi,\dd\log\mathtt b_--\dd\log\mathtt b_+\rangle|\leq C\alpha R_j^{-2}$. Hence
		\begin{equation}\label{part i:eq:two-dimensional-eq-patched}
			K-\diver J\geq(1-\chi)|\dd\log\mathtt b_+|^2+\chi|\dd\log\mathtt b_-|^2-C(\eta+\alpha)R_j^{-2}.
		\end{equation}

		The rotational sides are geodesic, the four exterior angles sum to $2\pi$ and the interior orbifold points have positive angle defects. Thus Gau{\ss}--Bonnet and (iii) give $\int_{\Omega_k}K\dd A\leq C$. The field $J$ is tangent to both rotational sides. By Lemma \ref{part i:lem:two-dimensional-geo-jets}, $|J|\leq C/R_0$ on the inner curve and $|J|\leq C/R_k$ on the outer curve. Hence by (iii) and the divergence theorem, $\bigl|\int_{\Omega_k}\diver J\dd A\bigr|\leq C$. Since $\chi=0$ on $E'_0\cup\cdots\cup E'_{k-1}$, the claim follows by integrating \eqref{part i:eq:two-dimensional-eq-patched} over $\Omega_k$ and using the area bound in (ii).
	\end{proof}

	Let $m_j$ be the average of $\log\mathtt b$ on $C_j$. By (i) and the Poincar\'e inequality on $E'_j$,
		$$|m_{j+1}-m_j|^2\leq C\int_{E'_j}|\dd\log\mathtt b|^2\dd A.$$
	Also $|\log\mathtt b_j-m_j|\leq C$ by \eqref{part i:eq:two-dimensional-geo-away-axis} and the diameter bound in (i). For $1\leq k\leq n$, Cauchy--Schwarz, the bounded overlap of the $E'_j$ and \eqref{part i:eq:two-dimensional-eq-strip-energy} give
		$$|\log\mathtt b_k-\log\mathtt b_0|\leq C+\biggl(k\sum_{j=0}^{k-1}|m_{j+1}-m_j|^2\biggr)^{1/2}\leq C\sqrt{k+1}+C\sqrt{\eta+\alpha}(k+1).$$
	Choose $\eta$ and $\alpha$ so that $C\sqrt{\eta+\alpha}\leq(\log 2)/4$. Since $C\sqrt{k+1}\leq C'+k(\log 2)/4$ and $R_k=2^kR_0$, we obtain
	\begin{equation}\label{part i:eq:two-dimensional-eq-b-decay}
		\frac{\mathtt b_k}{R_k}\leq C2^{-k/2}\frac{\mathtt b_0}{R_0},\qquad 0\leq k\leq n.
	\end{equation}
	Along the path from $p_j$ to $p_{j+1}$ in (i), \eqref{part i:eq:two-dimensional-geo-away-axis} gives $|\dd\log\mathtt b|\leq C/R_j$ and $|\dd\mathtt a|\leq C\mathtt b/R_j^2$. Since its length is at most $CR_j$, we have $\mathtt b\leq C\mathtt b_j$ along the path and hence $|\mathtt a_{j+1}-\mathtt a_j|\leq C\mathtt b_j/R_j$. By \eqref{part i:eq:two-dimensional-eq-b-decay},
	\begin{equation}\label{part i:eq:two-dimensional-eq-shear}
		|\mathtt a_n-\mathtt a_0|\leq C\sum_{j=0}^{n-1}\frac{\mathtt b_j}{R_j}\leq C\frac{\mathtt b_0}{R_0}.
	\end{equation}
	Returning to $H_{p_n}$, we obtain for $X=sV+tW$
	\begin{equation}\label{part i:eq:two-dimensional-eq-form-propagation}
		H_{p_n}(X,X)\leq C\bigl((s+\mathtt a_0t)^2+(\mathtt b_0/R_0)^2t^2\bigr)\leq CH_{p_0}(X,X).
	\end{equation}
	This proves the proposition. Since $S\subset\bigcup_{j=0}^N A_j^*$, we also have $\sup_S\delta\leq C\sup_{A_0^*}\delta$.
\end{proof}

\begin{remark}\label{part i:rem:two-dimensional-reflection}
If one side of the strip is a mirror and the other is rotational, double the strip across the mirror. The two rotational sides of the double have generators $\nu$ and $A\nu$, where $A\in \GL(2,\Z)$ is the linear part of the mirror monodromy. Pullback preserves the period lattice and the forms $G$ and $H$, so Proposition \ref{part i:prop:two-dimensional-rotation} gives the same bound for $\lambda_j$ on the original strip. If both sides are mirrors, the double is locally free and Proposition \ref{part i:prop:two-dimensional-free} gives decay.
\end{remark}

\subsection{Propagation of two-dimensional collapse}\label{part i:subsec:two-dimensional-dimension-propagation}

We prove Proposition \ref{part i:prop:two-dimensional-dimension} by comparing the torus diameter at different scales. Under \eqref{part i:eq:two-dimensional-geo-annular-hypothesis}, let $(B,g_B)$ be the quotient of $(U,\bar g)$ and let $\delta(t)$ be the supremum of $\delta([x])$ on the fixed enlarged annulus at scale $t$, as in Section \ref{part i:subsec:two-dimensional-finite-estimates}. Lemma \ref{part i:lem:two-dimensional-geo-enlargement} allows the same fixed enlargements at the two endpoint scales $R_-$ and $R_+$.

\begin{proposition}\label{part i:prop:two-dimensional-finite}
There are $\varepsilon>0$, $R_*<\infty$ and $C_*<\infty$ such that if $R_*\leq R_-<R_+$ and $\mathfrak D(t)\leq\varepsilon$ for $R_-\leq t\leq R_+$, then
\begin{equation}\label{part i:eq:two-dimensional-eq-finite}
    \sup_{R_-\leq t\leq R_+}\delta(t)\leq C_*\delta(R_-).
\end{equation}
The constant $C_*$ is independent of $R_+/R_-$.
\end{proposition}

\subsubsection{Rotational boundary components}\label{part i:subsubsec:two-dimensional-finite-boundary}

A finite annulus in $B$ may meet just one rotational boundary component. If the component has radial range $[a,b]$ with $b/a$ bounded, then \eqref{part i:eq:two-dimensional-geo-h-derivatives} gives $\delta(t)\sim\delta(a)$ for every $a\leq t\leq b$. We now consider a component that meets many dyadic annuli. In the middle of its radial range we will construct a rectangle with two sides on $\partial B$. One side lies on the given component. The other may lie on the same component, on a different rotational component, or on a mirror.

We let $\mathcal H\subset\mathcal C_2(M)$ consist of those $(X,d_X,o)$ for which $X$ is homeomorphic to a closed half-plane and $o\in\partial X$. The boundary line with $o$ removed has two components. We fix constants $0<\alpha<\beta$. We seek a compact rectangle containing the whole annulus $\{\alpha\leq d_X(o,\cdot)\leq\beta\}$, with one side on each of these components. Its inner and outer curves are to lie in $\{d_X(o,\cdot)<\alpha\}$ and $\{d_X(o,\cdot)>\beta\}$, respectively, and to meet $\partial X$ orthogonally.

\begin{lemma}\label{part i:lem:two-dimensional-rectangles}
The family $\mathcal H$ is compact. Given $0<\alpha<\beta$, there are $0<\alpha^*<\alpha<\beta<\beta^*<\infty$ such that every $(X,o)\in\mathcal H$ admits a compact rectangle $S$ satisfying
$$
    \{\alpha\leq d_X(o,\cdot)\leq\beta\}
    \subset S\subset
    \{\alpha^*<d_X(o,\cdot)<\beta^*\}.
$$
Two opposite sides of $S$ lie on the two components of $\partial X\setminus\{o\}$, one on each. The inner and outer curves lie in $\{d_X(o,\cdot)<\alpha\}$ and $\{d_X(o,\cdot)>\beta\}$, respectively. They avoid the isolated orbifold points, meet $\partial X$ orthogonally, and satisfy the length and total absolute geodesic curvature bounds in (iii) of Section \ref{part i:subsubsec:two-dimensional-two-rotational-arcs} at scales $\alpha$ and $\beta$, respectively.

For the dyadic scales in $[\alpha,\beta]$, the domains $C_j,E'_j$, the points $p_j$ and the connecting paths can be chosen to satisfy the geometric bounds in (i) and (ii) of that section, with the two sides of $S$ on $\partial X$ as the boundary arcs. All these bounds are uniform over $\mathcal H$.
\end{lemma}

\begin{proof}
By Lemma \ref{part i:lem:two-dimensional-geo-topology}, $(X,o)\in\mathcal C_2(M)$ belongs to $\mathcal H$ precisely when $\partial X$ meets every positive distance from $o$. This condition persists under convergence in $\mathcal C_2(M)$. At each fixed positive radius, boundary points have a subsequential limit on the boundary, by the equivariant identifications of the frame quotients used in the proof of Lemma \ref{part i:lem:two-dimensional-geo-jets}. These identifications preserve stabilizers and their action on the normal spaces. Thus $\mathcal H$ is closed in the compact family $\mathcal C_2(M)$.

Fix $(X,o)\in\mathcal H$. Choose nested compact half-disks $D_-$ and $D_+$ about $o$ in $X$, with $D_-\subset B(o,\alpha/2)$ and $\overline{B(o,2\beta)}\subset\operatorname{int}_X D_+$. Their boundaries relative to $X$ can be chosen smooth, avoiding the isolated orbifold points in the interior and meeting $\partial X$ orthogonally at smooth boundary points. Then $D_+\setminus\operatorname{int}_X D_-$ is the required rectangle. It is compact in $X\setminus\{o\}$, so it lies between two positive finite radii. Its inner and outer curves have bounded length and total absolute geodesic curvature. For the dyadic scales in the prescribed annulus, choose small closed disks in the interior of the rectangle and of the corresponding annuli. Join consecutive disks in the interior and take smooth connected neighborhoods of the disks and joining paths. These choices give the area, distance, path and Poincar\'e bounds of Section \ref{part i:subsec:two-dimensional-finite-estimates}. Paths in the rectangle also join the disks to both boundary sides.

Fix $(X,o)\in\mathcal H$. For $(X',o')\in\mathcal H$ sufficiently close to $(X,o)$, the $\SO(4)$-equivariant identifications used in the proof of Lemma \ref{part i:lem:two-dimensional-geo-jets} identify the frame quotients over a neighborhood of $S$, with the pulled-back metrics $C^2$-close. The induced map from $X$ to $X'$ on this neighborhood preserves the boundary and carries $S$, the domains $C_j,E'_j$, and the chosen paths to $X'$. Their geometric bounds therefore hold with slightly weaker constants. At the endpoints of the inner and outer curves, a small adjustment ensures that the curves meet $\partial X'$ orthogonally. By pointed convergence and the strict radial inequalities for these curves, the resulting rectangle contains the whole annulus $\{\alpha\leq d_{X'}(o',\cdot)\leq\beta\}$. Thus the same radial enlargement and geometric bounds work throughout a neighborhood of $(X,o)$ in $\mathcal H$. By compactness, finitely many such neighborhoods cover $\mathcal H$, giving common values of $\alpha^*,\beta^*$ and uniform geometric bounds.
\end{proof}

We continue to assume \eqref{part i:eq:two-dimensional-geo-annular-hypothesis} and work on the finite quotient $(B,g_B)$. If the local torus actions are locally free on the enlarged annuli of Proposition \ref{part i:prop:two-dimensional-free}, that proposition gives the decay estimate for $\delta$, using the double across the mirror boundary when mirrors are present. So we now consider the case in which the region meets a rotational boundary component of $B$. Let $\Gamma$ be a compact arc of this component, or the whole component if it is a circle, and write $r_B(\Gamma)=[a,b]$. For each fixed $\sigma>1$, we have $\delta(t)\sim\delta(s)$ whenever $a\leq s\leq t\leq b$ and $t/s\leq\sigma$, with comparison constants depending only on $\sigma$. 

\begin{lemma}\label{part i:lem:two-dimensional-rotational-rectangles}
There is a fixed $L>2$, independent of $\Gamma$ and $b/a$, such that if $La\leq b/L$, there are rectangles $S\subset S^*\subset B$ satisfying
$$
    \{La\leq r_B\leq 2b/L\}\subset S.
$$
Two opposite sides $\Gamma_+$ and $\Gamma_-$ of $S$ lie on $\partial B$. The side $\Gamma_+$ lies on the rotational boundary component containing $\Gamma$. The side $\Gamma_-$ lies on the same rotational component, on another rotational component, or on a mirror. Set $R_0=La$ and $R_j=2^jR_0$, and choose $N$ so that $R_N\leq b/L<2R_N$. At these scales, the rectangles $S$ and $S^*$ satisfy the geometric bounds in (i)--(iii) of Section \ref{part i:subsubsec:two-dimensional-two-rotational-arcs}, with constants independent of $\Gamma$ and $b/a$.
\end{lemma}

\begin{proof}
Fix $0<\alpha<\beta$. We first claim that, for some fixed $L_0>1$, the annulus $\{\alpha R\leq r_B\leq\beta R\}$ is contained in a rectangle with the bounds of Lemma \ref{part i:lem:two-dimensional-rectangles} in the metric $R^{-2}g_B$ whenever $L_0a\leq R\leq b/L_0$. Suppose for contradiction that this fails. There are then counterexamples with $R_i\to\infty$, $\mathfrak D(R_i)\to0$ and $r_{B_i}(\Gamma_i)=[a_i,b_i]$, where $a_i/R_i\to0$ and $b_i/R_i\to\infty$. By Lemma \ref{part i:lem:two-dimensional-geo-detector}, a subsequence has a two-dimensional limit $(X,o)$. For each $\tau>0$, the arc or circle $\Gamma_i$ meets $\{r_{B_i}=\tau R_i\}$ for all large $i$. Since $r_{B_i}/R_i$ converges to $d_X(o,\cdot)$ and the equivariant identifications preserve the boundary, $\partial X$ meets every positive radius. Thus $(X,o)\in\mathcal H$. By Proposition \ref{part i:prop:two-dimensional-geo-quotients} and the equivariant identifications used in Lemma \ref{part i:lem:two-dimensional-rectangles}, the rectangle in $X$ transfers to $B_i$ with uniform bounds. A small adjustment makes its inner and outer curves orthogonal to $\partial B_i$. The strict radial inequalities for these curves ensure that the transferred rectangle contains the whole prescribed annulus, a contradiction.

For $[\alpha,\beta]=[1,2]$, the outer curve $\gamma_R$ lies in $\{2R<r_B<C_0R\}$ for a fixed $C_0>2$. It separates $\{r_B<R\}$ from $\{r_B>C_0R\}$, since a path between these sets must leave the rectangle through $\gamma_R$ after it last meets $\{r_B=R\}$. Fix a dyadic factor $q>C_0$ and choose $L_0$ large enough for both $[1,2]$ and $[1/2,2C_0q]$. Select the scales $L_0a,qL_0a,\ldots$ up to $b/L_0$. For consecutive selected scales $R,qR$, the rectangle for $[1/2,2C_0q]$ at scale $R$ contains both $\gamma_R$ and $\gamma_{qR}$, which have disjoint radial ranges. If both endpoints of $\gamma_R$ lay on the same side of this larger rectangle in $\partial B$, the opposite side would join its inner and outer curves without crossing $\gamma_R$. Thus $\gamma_R$ joins the two sides on $\partial B$, and the same holds for $\gamma_{qR}$. The two curves and the boundary arcs between their endpoints therefore bound a rectangle. Gluing consecutive rectangles gives a rectangle between any two selected curves.

We now choose $L$ sufficiently large, depending only on the fixed factors above, and assume $La\leq b/L$. Choose $\gamma_{\rm in}$ and $\gamma_{\rm out}$ to be the nearest selected curves lying entirely below $cLa$ and above $2Cb/L$, respectively, where $c,C$ allow for the paths of Lemma \ref{part i:lem:two-dimensional-geo-paths} and the fixed radial ranges of the comparison domains. Let $S$ be the rectangle between $\gamma_{\rm in}$ and $\gamma_{\rm out}$. For $La\leq R\leq 2b/L$, each side of $S$ on $\partial B$ meets $\{r_B=R\}$. Lemma \ref{part i:lem:two-dimensional-geo-paths} joins every point of this level to that side by a path in $\{cR<r_B<CR\}$. The path therefore avoids $\gamma_{\rm in}$ and $\gamma_{\rm out}$, so it stays in $S$. This proves $\{La\leq r_B\leq 2b/L\}\subset S$. We choose one selected curve sufficiently far below $\gamma_{\rm in}$ and another sufficiently far above $\gamma_{\rm out}$ so that, for the rectangle $S^*$ between them, the same path argument gives $\bigcup_{j=0}^N A_j^*\subset S^*$. As $\Gamma$ meets $\{r_B=La\}$, one side of $S$ lies on its rotational component. Lemma \ref{part i:lem:two-dimensional-geo-isotropy} excludes a junction of a rotational arc and a mirror, giving the stated alternatives for the opposite side.

For (i) and (ii), in each scale, we transfer the domains and paths of Lemma \ref{part i:lem:two-dimensional-rectangles} from the corresponding $X$ to $B$ as in the first paragraph of the proof. This gives the domains $C_j\subset S\cap A_j$, the points $p_j\in C_j$, and the domains $E'_j$ containing $C_j\cup C_{j+1}$, with the required bounds in the rescaled metric. For (iii), fix $1\leq n\leq N$. Let $\gamma_n$ be the first selected curve lying entirely above $CR$ for every radius $R$ attained on $E'_0\cup\cdots\cup E'_{n-1}$, and let $\Omega_n$ be the rectangle between $\gamma_{\rm in}$ and $\gamma_n$. By the choice of $\gamma_{\rm in}$, it lies below $cR$ for all these radii. Thus the path in $\{cR<r_B<CR\}$ from a point of $E'_0\cup\cdots\cup E'_{n-1}$ to a side of $\Omega_n$ on $\partial B$ avoids both $\gamma_{\rm in}$ and $\gamma_n$. This gives $E'_0\cup\cdots\cup E'_{n-1}\subset\Omega_n$. Since $r_B\sim R_j$ on $E'_j$ and consecutive selected scales differ by the fixed factor $q$, $\gamma_n$ lies at scale comparable to $R_n$. Each rectangle used to form $\Omega_n$ lies in a fixed radial enlargement at its scale, so the initial choice of the $A_j^*$ gives $\Omega_n\subset\bigcup_{j=0}^n A_j^*$. The length and total absolute geodesic curvature bounds for $\gamma_{\rm in}$ and $\gamma_n$ follow from their construction.
\end{proof}

\begin{lemma}\label{part i:lem:two-dimensional-long-component}
There is a constant $C<\infty$, independent of $\Gamma$ and $b/a$, such that
$$
    \delta(t)\leq C\delta(s),\qquad a\leq s\leq t\leq b.
$$
\end{lemma}

\begin{proof}
Fix $a\leq s\leq t\leq b$, and let $L$ be the constant in Lemma \ref{part i:lem:two-dimensional-rotational-rectangles}. If $t/s\leq 2L^2$, the fixed-ratio comparison gives $\delta(t)\leq C\delta(s)$. Suppose $t/s>2L^2$. Follow an arc in $\Gamma$ from a point of radius $a$ to a point of radius $b$. Take the first point of radius $t$ and the last point of radius $s$ before it. The subarc $\Gamma'$ between these points satisfies $r_B(\Gamma')=[s,t]$. Since $Ls<t/L$, Lemma \ref{part i:lem:two-dimensional-rotational-rectangles} applied to $\Gamma'$ gives rectangles $S\subset S^*$ for the dyadic scales $R_j=2^jLs$, where $R_N\leq t/L<2R_N$.

By Proposition \ref{part i:prop:two-dimensional-geo-average} and the comparison $\lambda_j\sim\delta(R_j)$, choosing $R_*$ sufficiently large and $\varepsilon_*$ sufficiently small in \eqref{part i:eq:two-dimensional-geo-annular-hypothesis} ensures that $\lambda_j\leq\eta$ for every $j$, where $\eta$ is the constant in Proposition \ref{part i:prop:two-dimensional-rotation}. If $\Gamma_-$ is rotational, that proposition gives $\lambda_N\leq C\lambda_0$. If $\Gamma_-$ is a mirror, doubling across $\Gamma_-$ gives the same estimate by Remark \ref{part i:rem:two-dimensional-reflection}. Thus $\delta(R_N)\leq C\delta(R_0)$. Since $R_0/s=L$ and $L\leq t/R_N<2L$, the fixed-ratio comparison at the two ends gives
$$
    \delta(t)\leq C\delta(R_N)\leq C\delta(R_0)\leq C\delta(s).
$$
\end{proof}

Recall that we work under assumption \eqref{part i:eq:two-dimensional-geo-annular-hypothesis} on the quotient $B$. A rotational boundary circle is a connected component of $\partial B$ that is homeomorphic to a circle and consists of rotational points. Lemma \ref{part i:lem:two-dimensional-long-component} bounds the growth of $\delta$ across the radial range of each such circle by a fixed factor. However, when $B$ extends over many scales, it may meet many distinct rotational boundary circles. Applying Lemma \ref{part i:lem:two-dimensional-long-component} to each circle separately gives a bound that depends on their number. The following lemma separates their radial ranges so that we can use the decay from Proposition \ref{part i:prop:two-dimensional-free} on the intervening locally free annuli.

\begin{lemma}\label{part i:lem:two-dimensional-isolation}
For every $\sigma>1$, there are $L_\sigma>1$, $\varepsilon>0$, and $R_*<\infty$ with the following property. Suppose $R\geq R_*$, the quotient $B$ is defined over the interval of scales $[R/L_\sigma,L_\sigma\sigma R]$, and $\mathfrak D\leq\varepsilon$ throughout this interval. If the annulus $\{R\leq r_B\leq\sigma R\}$ meets a rotational boundary circle $\Gamma$, then $\Gamma$ is the only rotational boundary component of $B$ meeting this annulus.
\end{lemma}

\begin{proof}
Suppose the conclusion fails for some $\sigma>1$. Take counterexamples with $L_i,R_i\to\infty$ and $\sup_{[R_i/L_i,L_i\sigma R_i]}\mathfrak D\to0$. In $\{R_i\leq r_{B_i}\leq\sigma R_i\}$, choose $[x_i]$ on a rotational boundary circle $\Gamma_i$ and $[y_i]$ on another rotational boundary component. By Lemma \ref{part i:lem:two-dimensional-geo-detector}, a subsequential limit at scale $R_i$ is some $(X,o)\in\mathcal C_2(M)$. If the limits of $[x_i]$ and $[y_i]$ lie on the same component of $\partial X\setminus\{o\}$, transferring a boundary arc containing both in its relative interior puts $[x_i]$ and $[y_i]$ on the same component for large $i$, a contradiction.

By Lemma \ref{part i:lem:two-dimensional-geo-topology}, the remaining case is a half-plane with the two limits on opposite boundary rays from $o$. Transfer the rectangle of Lemma \ref{part i:lem:two-dimensional-rectangles} for $[1,\sigma]$ to $B_i$ as in Lemma \ref{part i:lem:two-dimensional-rotational-rectangles}. It contains the whole annulus, with $[x_i]$ and $[y_i]$ on opposite sides. The side through $[x_i]$ lies on $\Gamma_i$. Since $\Gamma_i$ is a circle, its complementary arc in $\Gamma_i$ joins an endpoint below $R_i$ to one above $\sigma R_i$, so it meets $\{r_{B_i}=R_i\}$ on the opposite side. Both sides therefore lie on $\Gamma_i$, contradicting $[y_i]\notin\Gamma_i$.
\end{proof}

In Lemma \ref{part i:lem:two-dimensional-rotational-rectangles}, if $\Gamma$ is a rotational boundary circle, the same argument shows that $\Gamma_-\subset\Gamma$. Indeed, the complementary arc to $\Gamma_+$ in $\Gamma$ joins $\gamma_{\rm in}$ to $\gamma_{\rm out}$ and hence meets $\{r_B=La\}\subset S$ on $\Gamma_-$.

\subsubsection{Propagation of the torus diameter}

We now prove Propositions \ref{part i:prop:two-dimensional-finite} and \ref{part i:prop:two-dimensional-dimension}. We first bound $\delta$ throughout $[R_-,R_+]$ in terms of $\delta(R_-)$. We then use this bound to show that if one asymptotic cone is two-dimensional, every asymptotic cone is two-dimensional.

\begin{proof}[Proof of Proposition \ref{part i:prop:two-dimensional-finite}]
Let $K\geq1$ be the constant in Lemma \ref{part i:lem:two-dimensional-long-component}. If a rotational boundary arc or circle has radial range $[a,b]$, then
$$
    \delta(t)\leq K\delta(s),\qquad a\leq s\leq t\leq b.
$$
We also need an estimate across a range of radii containing no rotational boundary. Suppose $R_-\leq s<t\leq R_+$ and $\{s<r_B<t\}$ contains no rotational boundary point. Fix $\ell>1$ large enough that, whenever $\ell s\leq R_j\leq t/\ell$, the enlarged annulus $A_j^*$ and its $cR_j$-neighborhood in Proposition \ref{part i:prop:two-dimensional-free} lie in $\{s<r_B<t\}$. If $t/s<\ell^2$, the fixed-ratio comparison from \eqref{part i:eq:two-dimensional-geo-h-derivatives} gives $\delta(t)\leq C\delta(s)$. Otherwise take $R_0=\ell s$ and $R_j=2^jR_0$, with $R_n\leq t/\ell<2R_n$. Proposition \ref{part i:prop:two-dimensional-free}, the comparison $\lambda_j\sim\delta(R_j)$, and the fixed-ratio comparisons from $s$ to $R_0$ and from $R_n$ to $t$ give
$$
    \delta(t)\leq C\exp(-cn+C\sqrt{n+1})\delta(s).
$$
Thus $\delta(t)\leq C_f\delta(s)$ for a fixed $C_f\geq1$ on every such interval. Since the factor in the display tends to zero as $n\to\infty$, we can fix $\sigma>1$ so that $\delta(t)\leq(2K)^{-1}\delta(s)$ whenever $t/s\geq\sigma$.

We now bound the number of rotational boundary arcs that must be considered separately. If $R_+<2R_-$, then they are in the same scale and \eqref{part i:eq:two-dimensional-geo-h-derivatives} already gives \eqref{part i:eq:two-dimensional-eq-finite}. We may therefore assume that $N\geq1$. Recall from Section \ref{part i:subsec:two-dimensional-finite-estimates} that each $E_j$ is connected and contains $A_j\cup A_{j+1}$. Thus $E_0\cup\cdots\cup E_{N-1}$ is connected and contains $\{R_-\leq r_B\leq R_+\}$.

We choose inner and outer curves $\Sigma_-$ and $\Sigma_+$ in $B$ so that each meets the rotational boundary in a uniformly bounded number of points. At each endpoint scale, choose a compact neighborhood of $o$ in the corresponding limit space $X$ whose relative boundary consists of finitely many smooth curves avoiding the isolated orbifold points and meeting $\partial X$ transversely at smooth boundary points. Recall that $R_j/L<r_B<LR_j$ on $E_j$. At scale $R_-$ choose the neighborhood inside $B_X(o,1/L)$, and at scale $R_+$ choose it to contain $\overline{B_X(o,L)}$ in its relative interior. By compactness, $\Sigma_-$ and $\Sigma_+$ can be chosen such that each has most $N_0$ intersections with the rotational boundary in $B$ for a uniform $N_0$. By the choice of the two neighborhoods, $\Sigma_-$ separates $\bigcup_j E_j$ from sufficiently small radii, and $\Sigma_+$ separates it from sufficiently large radii. Since $\bigcup_j E_j$ is connected, it lies in one component of $B\setminus(\Sigma_-\cup\Sigma_+)$. The closure of this component is compact and contains the whole annulus $\{R_-\leq r_B\leq R_+\}$, since the annulus is contained in $\bigcup_j E_j$.

In this compact region, by Lemma \ref{part i:lem:two-dimensional-long-component}, we know $\delta$ grows by at most a factor $K$ across the radial range of any one rotational boundary arc or circle. There are at most $2N_0$ rotational boundary arcs $\Gamma_k$ in our compact region, since each has endpoints on $\Sigma_-\cup\Sigma_+$. Write $I_k=r_B(\Gamma_k)$ for their radial ranges. Use $R_-,R_+$ and all endpoints of the $I_k$ strictly between them as partition points to decompose $[R_-,R_+]$ to intervals. This gives at most $4N_0+1$ intervals. Each such interval $J$ is either contained in some $I_k$, in which case Lemma \ref{part i:lem:two-dimensional-long-component} gives the desired bound on $J$, or its interior misses all the arc ranges.

On an interval $J$ of the second kind, only rotational boundary circles occur at interior radii. By Lemma \ref{part i:lem:two-dimensional-geo-enlargement}, we may choose $R_*$ and $\varepsilon$ so that Lemma \ref{part i:lem:two-dimensional-isolation} applies with the $\sigma$ fixed above. If one circle range ends at $b$ and the next begins at $a$, then $a>\sigma b$, since otherwise both circles would meet $\{b\leq r_B\leq\sigma b\}$. The gap $\{b<r_B<a\}$ is rotationally free, so $\delta(a)\leq(2K)^{-1}\delta(b)$. Thus the decay across each full gap offsets the possible growth across the next circle range. Indeed, if $[s,t]\subset J$ meets $m\geq1$ circle ranges, there are $m-1$ full gaps between them. The portions before the first range and after the last each contribute at most $C_f$, giving
$$
    \delta(t)\leq C_f^2 K^m(2K)^{-(m-1)}\delta(s)\leq C_f^2K\delta(s).
$$
If $[s,t]$ meets no circle range, the locally free estimate gives $\delta(t)\leq C_f\delta(s)$. Combining these bounds over at most $4N_0+1$ intervals proves \eqref{part i:eq:two-dimensional-eq-finite}.
\end{proof}

\begin{proof}[Proof of Proposition \ref{part i:prop:two-dimensional-dimension}]
Choose scales $R_i\to\infty$ along which the blow-downs converge to a two-dimensional limit. By Lemma \ref{part i:lem:two-dimensional-geo-detector}, $\mathfrak D(R_i)\to0$. Suppose there is also a three-dimensional asymptotic cone. Along a sequence converging to this cone, $\mathfrak D$ is bounded below by a positive constant. Fix $\varepsilon>0$ smaller than this constant and than the threshold in Proposition \ref{part i:prop:two-dimensional-finite}. For all large $i$, continuity of $\mathfrak D$ gives a first scale $S_i>R_i$ at which $\mathfrak D(S_i)=\varepsilon$. Since $\mathfrak D\leq\varepsilon$ on $[R_i,S_i]$, Proposition \ref{part i:prop:two-dimensional-finite} applies. Proposition \ref{part i:prop:two-dimensional-geo-average} gives $\delta(R_i)\to0$, so
$$
    \delta(S_i)\leq C_*\delta(R_i)\longrightarrow0.
$$

Pass to a subsequence along which $(M,g_{S_i},p)$ converges. Since $\delta(S_i)\to0$m the blow-down is two-dimensional. Lemma \ref{part i:lem:two-dimensional-geo-detector} now gives $\mathfrak D(S_i)\to0$ along this subsequence, contradicting $\mathfrak D(S_i)=\varepsilon$. This proves Proposition \ref{part i:prop:two-dimensional-dimension}.
\end{proof}

\subsection{The quotient at infinity}\label{part i:subsec:two-dimensional-uniqueness}

By Proposition \ref{part i:prop:two-dimensional-dimension}, every asymptotic cone has dimension two. Thus $\mathfrak D(R)\to0$ by Lemma \ref{part i:lem:two-dimensional-geo-detector}, and Proposition \ref{part i:prop:two-dimensional-geo-structure} gives compatible local torus actions on the end $E$ outside a compact set. Write $\pi:E\to B$ for the quotient map, $\bar g$ for the invariant metric on $E$, and $g_B$ for the induced metric on $B$. We show that outside a compact set either the local torus actions are locally free or the underlying quotient end is homeomorphic to a half-strip $[0,1]\times[0,\infty)$ whose two boundary rays are rotational axes. These are the cases treated in Sections \ref{part i:subsec:two-dimensional-uniq-free} and \ref{part i:subsec:two-dimensional-uniq-rotation}, respectively.
We use the quotient radius $r_B([x])=\min_{y\in\mathcal O_x}r(y)$ and the smooth invariant radius $\bar\rho$ of Section \ref{part i:subsec:two-dimensional-invariant}. For $x\in A(R,3R/2)$, Proposition \ref{part i:prop:two-dimensional-geo-average} gives
$$
    0\leq r(x)-r_B([x])\leq CR\delta(R),\qquad \delta(R)\longrightarrow0.
$$
Hence along any blow-down $(M,g_{R_i},p)\to(X,d_X,o)$, the rescaled quotient radii $r_B/R_i$ converge on compact annuli to $d_X(o,\cdot)$.

\subsubsection{Topology and isotropy of the quotient end}

We say a connected noncompact surface $S$ has one end if, for every compact subsurface $C\subset S$, exactly one component of $S\setminus C$ has noncompact closure in $S$.

\begin{lemma}\label{part i:lem:two-dimensional-uniq-surface-collar}
Let $S$ be a connected surface, possibly with noncompact boundary. Suppose that $S$ has one end and that $\pi_1(S)$ is finitely generated. Then there exist a compact connected subsurface $K$ and a subsurface $T=\overline{S\setminus K}$ such that the following hold.
\begin{itemize}
    \item If $\partial S$ is compact or empty, there is a homeomorphism from $T$ to $S^1\times[0,\infty)$ that maps the circle $K\cap T$ onto $S^1\times\{0\}$.
    \item If $\partial S$ is noncompact, there is a homeomorphism from $T$ to $[0,1]\times[0,\infty)$ that maps the arc $K\cap T$ onto $[0,1]\times\{0\}$ and the two rays of $T\cap\partial S$ onto $\{0,1\}\times[0,\infty)$.
\end{itemize}
\end{lemma}

\begin{proof}
Choose a compact connected subsurface of $\operatorname{Int}S$ containing loops that generate $\pi_1(S)$. Since $S$ has one end, we may add the relatively compact components of its complement to obtain a compact connected subsurface $K_0$ with connected complement. Glue a disk to $\overline{S\setminus K_0}$ along each circle it shares with $K_0$, and call the resulting surface $P$. This changes only a compact part of $S$, so $P$ still has one end. By van Kampen, $\pi_1(P)$ is a quotient of $\pi_1(S)$ in which every loop in $K_0$ becomes trivial. Thus $P$ is simply connected.

The boundary of $P$ consists of the components of $\partial S$ outside $K_0$. A boundary circle of $P$ would bound a disk by simple connectivity, forcing $P$ itself to be a disk. Thus if $\partial S$ is compact or empty, $P$ has no boundary and is a plane by the classification of surfaces \cite{Richards}. If $\partial S$ is noncompact, $\partial P$ contains at least one line. If there were two, a compact embedded arc joining them would separate $P$ by simple connectivity. The two tails of either line would then lie in different components, contradicting one-endedness. Hence $\partial P$ is a single line. Doubling $P$ along this line gives a simply connected noncompact surface without boundary, hence a plane. A homeomorphism of the plane takes the common boundary line to the horizontal axis, so each copy of $P$ is a closed half-plane.

Choose a round disk in the plane, or a round half-disk in the half-plane, large enough to contain all the added disks in its interior. Within this disk or half-disk, replace the added disks by $K_0$ to obtain the compact connected subsurface $K\subset S$. Then $T=\overline{S\setminus K}$ is the closed exterior of the disk or half-disk. Polar coordinates give the stated homeomorphisms. In the plane, $K\cap T$ is the cutting circle. In the half-plane, $K\cap T$ is the cutting semicircle, and $T\cap\partial S$ consists of the two rays of the horizontal axis beyond its endpoints.
\end{proof}

In the following we let $|B|$ denote the underlying surface of $B$, forgetting isolated orbifold points.

\begin{proposition}\label{part i:prop:two-dimensional-uniq-tail-topology}
There is a compact connected subsurface $K\subset |B|$ such that $T=\overline{|B|\setminus K}$ is homeomorphic to a half-cylinder $S^1\times[0,\infty)$ if $\partial |B|$ is compact or empty, and to a half-strip $[0,1]\times[0,\infty)$ if $\partial |B|$ is noncompact. In the half-strip case, the homeomorphism maps $T\cap\partial |B|$ onto the two rays $\{0,1\}\times[0,\infty)$.
\end{proposition}

\begin{proof}
Choose a large regular value $R$ of $\bar\rho$. The level $\Sigma=\{\bar\rho=R\}$ is a compact invariant hypersurface. Its image in the quotient avoids the isolated orbifold points and mirror corners and meets the smooth boundary arcs transversely, whenever they meet. By Lemma \ref{part i:lem:two-dimensional-geo-paths}, $M$ has one end. We take $E$ to be the unique noncompact component of $\{\bar\rho\geq R\}$ and $B$ to be its quotient. Thus $E$ also has one end.

We first show that $|B|$ has one end. The quotient map $\pi:E\to |B|$ is proper, has connected fibers, and admits local path lifting. For each compact subsurface $C\subset |B|$, the components of $E\setminus\pi^{-1}(C)$ are therefore the preimages of the components of $|B|\setminus C$. By properness, a component downstairs has noncompact closure if and only if its preimage does. Since $\pi^{-1}(C)$ is compact and $E$ has one end, exactly one component of $|B|\setminus C$ has noncompact closure.

We next show that $\pi_1(|B|)$ is finitely generated. Since $|B|$ is a noncompact surface, its fundamental group is free. Fix a free basis $\mathcal A$ of $\pi_1(|B|)$. Let $\Sigma_1,\ldots,\Sigma_m$ be the components of $\Sigma$ along which the compact part of $M$ meets $E$. For each $i$, choose a finite set of generators of $\pi_1(\Sigma_i)$ and a path from a fixed base point in $E$ to the base point of $\Sigma_i$. Under the maps
$$
    \pi_1(\Sigma_i)\longrightarrow\pi_1(E)\xrightarrow{\pi_*}\pi_1(|B|),
$$
the chosen generators give finitely many words in $\mathcal A$. Only finitely many elements of $\mathcal A$ occur in these words.

Suppose that $\mathcal A$ is infinite. Choose two elements $x,y\in\mathcal A$ that occur in none of these words. Sending $x,y$ to the generators of the free group $F_2$ and every other element of $\mathcal A$ to the identity gives a surjection $\pi_1(|B|)\to F_2$. The map $\pi_*$ is onto, since any loop in $|B|$ lifts to a path in $E$ whose endpoints can be joined in the same fiber. Thus the composite $\pi_1(E)\to F_2$ is onto and, by the choice of $x,y$, is trivial on each $\pi_1(\Sigma_i)$. Taking the trivial map on the compact pieces, van Kampen gives a surjection $\pi_1(M)\to F_2$. Any two preimages of the free generators generate a copy of $F_2$ in $\pi_1(M)$, since a relation between them would give the same relation in $F_2$. This contradicts Milnor's polynomial growth bound for finitely generated subgroups of $\pi_1(M)$ \cite{Milnor}. Hence $\pi_1(|B|)$ is finitely generated, and Lemma \ref{part i:lem:two-dimensional-uniq-surface-collar} gives the conclusion.
\end{proof}

Proposition \ref{part i:prop:two-dimensional-uniq-tail-topology} determines the topology of the quotient end. In the half-strip case, we now show that if one boundary ray is a rotational axis, then so is the other.

\begin{proposition}\label{part i:prop:two-dimensional-uniq-dichotomy}
Outside a compact set, one of the following holds.
\begin{enumerate}
\item The local torus actions are locally free, with possible mirror boundary.
\item The underlying quotient end is a half-strip, and both boundary rays are rotational axes. On the interior of the half-strip with the isolated orbifold points removed, the period lattice $\Lambda$ admits a global parallel integral basis.
\end{enumerate}
\end{proposition}

\begin{proof}
Positive-dimensional stabilizers occur only along rotational axes, thus the actions are locally free on a half-cylinder end. On a half-strip end, each boundary ray is either rotational or a mirror, since a rotational axis cannot meet a mirror. If both rays are mirrors, the actions are again locally free.

Consider the interior of the half-strip. The interior of the half-strip is simply connected, so after removing the isolated orbifold points its fundamental group is generated by loops around those points. By Lemma \ref{part i:lem:two-dimensional-geo-isotropy}, their monodromy acts on the torus fiber by translations, so its linear action on $\Lambda$ is trivial. We may therefore fix a parallel integral basis of $\Lambda$ throughout the principal interior.

It remains to rule out a half-strip with one rotational ray and one mirror ray. In the chosen parallel integral basis, let $\nu$ be the primitive period-one generator of the stabilizer circle on the rotational ray, with a fixed choice of sign. Choose a sufficiently small neighborhood $V\subset B$ of a point on the mirror ray. Then $\pi^{-1}(V)$ has a finite cover $p:D^2\times T^2\to\pi^{-1}(V)$ with deck group $G$. Each deck transformation acts on $D^2\times T^2$ and takes torus fibers to torus fibers, so $G$ acts on the transverse disk $D^2$ with quotient $V$. At a point of a smooth mirror arc, the effective action on $D^2$ is generated by reflection across a line. A deck transformation inducing this reflection acts on the torus fiber over a point of the line by $z\mapsto Az+c$. Its linear part $A$ is a reflection on the period lattice with $\det A=-1$. In the chosen parallel basis, $A$ is locally constant and hence constant along each smooth mirror arc. At a mirror corner, the disk quotient is a sector whose edges are the two adjacent smooth mirror arcs. In the cover $p$ over this corner, choose deck transformations inducing the reflections across the two lines bounding the sector, and let $A_1,A_2$ be their linear parts on the torus. Their composition fixes the center of the disk and acts on the fiber $\{0\}\times T^2$ by $z\mapsto A_1A_2z+d$. If $A_1A_2\ne I$, this finite-order matrix in ${\SL}(2,\Z)$ has no eigenvalue $1$, so $(I-A_1A_2)z=d$ has a solution on $T^2$. This would give a fixed point of the composition on $\{0\}\times T^2$, contradicting the free action of the deck group. Hence $A_1A_2=I$, and since $A_2^2=I$, we have $A_1=A_2$. Thus the same reflection $A$ acts on the period lattice along the whole mirror ray.

Let $v_+,v_-$ be primitive lattice generators of the two eigenlines of $A$. Write $\nu=c_+v_++c_-v_-$, where the coefficients are fixed along the end. Lemma \ref{part i:lem:two-dimensional-geo-isotropy} gives, at every smooth point $[x]$ of the mirror,
$$
    |\nu|_{H_{[x]}}\leq 4(|c_+|+|c_-|)\delta([x]).
$$
Take such points with $R=r_B([x])\to\infty$. The rotational ray meets every sufficiently large radius, so choose $[y]$ on it with $r_B([y])=R$. By Lemma \ref{part i:lem:two-dimensional-geo-paths}, the two points can be joined by a path of length at most $CR$ along which $r_B\sim R$. Integrating \eqref{part i:eq:two-dimensional-geo-h-derivatives} along this path gives $|\nu|_{H_{[y]}}\leq C|\nu|_{H_{[x]}}$. On the rotational ray, however, $\nu$ rotates the normal plane at speed $2\pi$, so \eqref{part i:eq:two-dimensional-geo-h} gives
$$
    2\pi\leq |\nu|_{H_{[y]}}\leq 4C(|c_+|+|c_-|)\delta([x])\longrightarrow 0.
$$
This contradiction excludes the mixed case and proves the proposition.
\end{proof}

\subsubsection{Transverse curves and the boundary of a blow-down}

By Propositions \ref{part i:prop:two-dimensional-uniq-tail-topology} and \ref{part i:prop:two-dimensional-uniq-dichotomy}, the local torus actions are either locally free on the end, or the quotient end is a half-strip with two rotational boundary rays. In the locally free case, the quotient end is a half-cylinder or a half-strip with two mirror rays, which may have corners. We record two lemmas for use in Sections \ref{part i:subsec:two-dimensional-uniq-free} and \ref{part i:subsec:two-dimensional-uniq-rotation}.

\begin{lemma}\label{part i:lem:two-dimensional-uniq-annular-estimates}
There are constants $c,C>0$ and $L>4$ such that, for all sufficiently large $R$,
$$
    cR^2\leq\operatorname{Area}\{R<r_B<2R\}\leq CR^2,\qquad
    \operatorname{Length}\bigl(\partial B\cap\{R<r_B<2R\}\bigr)\leq CR.
$$
For the domains $E_j$ of Section \ref{part i:subsec:two-dimensional-finite-estimates} and every smooth function $w$ on $E_j$,
$$
    |w_{A_{j+1}}-w_{A_j}|^2\leq C\int_{E_j}|\dd w|^2\dd A,
$$
where $w_A$ denotes the mean of $w$ on $A$.

There is a smooth simple curve $\gamma_R\subset\{R/L<r_B<LR\}$ separating the compact part of the end from infinity, with
$$
    \operatorname{Length}(\gamma_R)\leq CR,\qquad
    \int_{\gamma_R}|k_{g_B}|\dd s\leq C.
$$
On a half-cylinder, $\gamma_R$ is a circle. On a half-strip, it is an arc joining the two boundary rays orthogonally at smooth points. If the rays are mirrors, the mean estimate holds on the double, and the doubled arc is a separating circle satisfying the same bounds after increasing $C$.
\end{lemma}

\begin{proof}
Work first at unit scale. In each $(X,o)\in\mathcal C_2(M)$, a compact neighborhood of $\{1\leq d_X(o,\cdot)\leq2\}$ in $X\setminus\{o\}$ has finite area and meets $\partial X$ in finite length. The open annulus contains a closed disk of positive area about a regular point. By Proposition \ref{part i:prop:two-dimensional-geo-quotients} and the boundary identifications used in Lemma \ref{part i:lem:two-dimensional-rectangles}, the neighborhood and the disk transfer to nearby rescaled quotient annuli. Compactness of $\mathcal C_2(M)$ makes the bounds uniform, and scaling back gives the area and boundary length estimates. The control on $|w_{A_{j+1}}-w_{A_j}|$ holds since $E_j$ has uniformly bounded geometry.

To choose the curve, take a closed disk neighborhood $K\subset B_X(o,1)$ of $o$, or a closed half-disk neighborhood if $o\in\partial X$, as allowed by Lemma \ref{part i:lem:two-dimensional-geo-topology}. Choose its relative boundary smooth, avoiding the isolated orbifold points and mirror corners, and take $a>0$ such that $\overline B_X(o,2a)\subset\operatorname{int}_X K$. Transfer the curve together with a neighborhood of the whole annulus $\{a\leq d_X(o,\cdot)\leq2\}$ to $B$ at scale $R$. Every path from the compact part to infinity crosses this annulus from $r_B=aR$ to $r_B=2R$. Under the identification these levels lie inside and outside $K$, respectively, so the path meets the transferred curve. At any endpoints we may adjust the curve to follow short geodesics normal to the boundary. As above, compactness makes its radial range, length and total absolute geodesic curvature uniform at unit scale. Scaling back gives the stated bounds for $\gamma_R$.

On a half-cylinder the curve is a circle. On a half-strip it must meet both boundary rays, since each ray gives a path from the compact part to infinity. In the mirror case the doubled arc is therefore a smooth separating circle with twice the length and twice the total absolute geodesic curvature. The mean on a doubled annulus is the average of the means on its two copies, so the mean estimate follows by applying it on each copy.
\end{proof}

We now determine the topology of the blow-downs when the quotient end has two rotational boundary rays or two mirror rays without corners near infinity.

\begin{lemma}\label{part i:lem:two-dimensional-uniq-double}
Suppose the quotient end is a half-strip whose two boundary rays are rotational axes, or whose two boundary rays are mirrors with no corners outside a compact set. Then every asymptotic cone $(X,o)$ is homeomorphic to a closed half-plane with $o\in\partial X$. With $r=d_X(o,\cdot)$, the estimates of Lemma \ref{part i:lem:two-dimensional-uniq-annular-estimates} hold on $X\setminus\{o\}$ at every scale $R>0$. In the mirror case, the double of $X\setminus\{o\}$ along $\partial X\setminus\{o\}$ is homeomorphic to $\C^*$, and the same estimates hold on the double.
\end{lemma}

\begin{proof}
Fix a blow-down $(M,g_{R_i},p)\to(X,d_X,o)$ and a boundary ray $\Gamma$ of $B$. Since $r_B$ is continuous and tends to infinity along $\Gamma$, the boundary ray $\Gamma$ survives to the limit $X$. Since $\partial X$ meets every positive radius, the characterization in the proof of Lemma \ref{part i:lem:two-dimensional-rectangles} shows that $X$ is homeomorphic to a closed half-plane with $o\in\partial X$. The estimates of Lemma \ref{part i:lem:two-dimensional-uniq-annular-estimates} similarly follow from compactness.

In the mirror case, doubling the closed half-plane along its boundary and removing $o$ gives a surface homeomorphic to $\C^*$. The same estimates follow by applying it on each copy.
\end{proof}

\subsection{The locally free case}\label{part i:subsec:two-dimensional-uniq-free}

Suppose the local torus actions are locally free outside a compact set. By Proposition \ref{part i:prop:two-dimensional-uniq-tail-topology}, the quotient end is a half-cylinder if it has no boundary near infinity, and a half-strip with two mirror rays otherwise. We prove that every blow-down gives the same flat circular cone in the first case and the same closed flat sector in the second. In each case the quotient metric $g_B$ and the torus fiber area determine the opening angle.

\subsubsection{Finite energy and flatness of the punctured limit}

Recall from Section \ref{part i:subsubsec:two-dimensional-propagation} that the period lattice $\Lambda$ admits a parallel integral basis in each local affine trivialization. At points with nontrivial finite isotropy, we use the corresponding trivialization on the local finite cover. In such a basis $V_1,V_2$, write $G_{IJ}=\bar g(V_I,V_J)$. The flat torus $(\mathfrak a/\Lambda,G)$ has area $v=\sqrt{\det G}$ and diameter $D_f$. On overlaps the bases differ by locally constant matrices in $\GL(2,\Z)$, so $v$ and $D_f$ are globally defined on the quotient end.

With $u=\log v$, the quotient equation \eqref{part i:eq:two-dimensional-eq-free} reads
$$
    K-\tfrac12\Delta u=\mathcal D+e,\qquad
    \mathcal D=\tfrac18\operatorname{tr}(P^2)+\tfrac12|F|^2,\qquad
    e=\tfrac12\operatorname{tr}_{g_B}\Ric^{\rm hor}(\bar g).
$$
This identity follows by taking one half of the $g_B$-trace of the horizontal-horizontal part of the Ricci equation for $\bar g$. Here $K$ and $\Delta$ are the Gaussian curvature and Laplacian of $g_B$. The matrix-valued one-form $P=G^{-1}DG$ measures the variation of the fiber metric in a parallel basis, with $\operatorname{tr}(P^2)=g_B^{ab}\operatorname{tr}(P_aP_b)$. The two-form $F$ is the curvature of the connection orthogonal to the torus orbits, and its norm uses $g_B$ on the base and $G$ on the torus directions. Both terms in $\mathcal D$ are nonnegative and independent of the local basis. The error $e$ is half the horizontal trace of the Ricci tensor of the averaged metric $\bar g$. We use $\dd A$ and $\dd s$ for area and arclength with respect to $g_B$, also on the double in the mirror case.

\begin{proposition}\label{part i:prop:two-dimensional-uniq-free-energy}
For $R_0$ sufficiently large,
$$
    \int_{\{r_B\geq R_0\}}(\mathcal D+|e|)\dd A<\infty,\qquad
    |\log D_f|=o(\log r_B)\quad\text{as }r_B\to\infty.
$$
There are only finitely many isolated orbifold points and mirror corners on this end.
\end{proposition}

\begin{proof}
Set $R_j=2^jR_0$ and $\lambda_j=R_j^{-1}\sup_{A_j^*}D_f$ as in Section \ref{part i:subsec:two-dimensional-finite-estimates}. By Lemma \ref{part i:lem:two-dimensional-geo-jets}, $H$ is uniformly comparable to $R_j^{-2}G$ on $A_j^*$, so $\lambda_j$ is comparable to $\sup_{A_j^*}\delta$. Since $\delta(R)\to0$, we may choose $R_0$ so that Proposition \ref{part i:prop:two-dimensional-free} applies on every finite interval of these scales. Its constants are independent of the final scale, hence
$$
    \lambda_j\leq C\lambda_0\exp(-cj+C\sqrt{j+1}),\qquad
    \sum_{j=0}^\infty\lambda_j<\infty.
$$
On $A_j$ we have $|e|\leq C\lambda_jR_j^{-2}$, and Lemma \ref{part i:lem:two-dimensional-uniq-annular-estimates} gives $\operatorname{Area}(A_j)\leq CR_j^2$. Summing gives the integrability of $|e|$.

If the end has mirrors, take its double across the two mirror rays. Each mirror corner becomes an isolated orbifold point in the double. The domains $\Omega_n$ of \eqref{part i:eq:two-dimensional-eq-free-energy} contain $A_0\cup\cdots\cup A_n$, or its preimage in the double. That estimate gives
$$
    \int_{\Omega_n}\mathcal D\dd A+\sum_{q\in\Omega_n}2\pi(1-1/\ell_q)
    \leq C\bigg(1+\sum_{j=0}^\infty\lambda_j\bigg),
$$
where the sum is over the isolated orbifold points and $\ell_q$ is the order at $q$. Both terms on the left are nonnegative, and each such point contributes at least $\pi$. The bound is independent of $n$, which proves finite energy and finiteness of the singular points.

Let $m_j$ be the mean of $\log D_f$ on $A_j$. By Lemma \ref{part i:lem:two-dimensional-uniq-annular-estimates}, \eqref{part i:eq:two-dimensional-eq-diameter-gradient} and the bounded overlap of the $E_j$, we have $\sum_j|m_{j+1}-m_j|^2<\infty$. Thus $|m_j-m_0|\leq C\sqrt j$. The gradient and path estimates of Section \ref{part i:subsec:two-dimensional-finite-estimates} bound the oscillation of $\log D_f$ on each $A_j$ by $C$. Since $\log R_j=\log R_0+j\log 2$, this gives $|\log D_f|=o(\log r_B)$.
\end{proof}

\begin{proposition}\label{part i:prop:two-dimensional-uniq-free-limit}
For every blow-down $(X,o)$, the metric on $X\setminus\{o\}$ is flat and its boundary, if present, is smooth and geodesic. Every normalized limit measure on $X$ is a positive constant multiple of area.
\end{proposition}

\begin{proof}
Fix a blow-down at scales $R_i\to\infty$. By Proposition \ref{part i:prop:two-dimensional-geo-quotients}, a compact annulus in $X\setminus\{o\}$ is obtained from regions of $B$ on which $r_B$ is comparable to $R_i$. The integral of $\mathcal D$ on these regions tends to zero by Proposition \ref{part i:prop:two-dimensional-uniq-free-energy}. Rescaling the base and fiber metrics by $R_i^{-2}$ leaves $\mathcal D\dd A$ unchanged, so the limiting energy is zero on the annulus. The two terms in $\mathcal D$ therefore give $DG_\infty=0$ and $F_\infty=0$. A constant change of basis adds only a constant to $u$, so $\dd u$ tends to zero in the rescaled metrics. The rescaled error $R_i^2e$ also tends to zero, and \eqref{part i:eq:two-dimensional-eq-free} gives zero Gaussian curvature in the limit.

All isolated orbifold points and mirror corners of the end lie in a compact set. The annular identifications preserve the boundary and its local stabilizers as in Lemma \ref{part i:lem:two-dimensional-rectangles}, so only smooth mirror points can occur on the boundary of $X\setminus\{o\}$, and its interior is smooth. A smooth mirror is geodesic by reflection in the double.

Let $\mu$ be a normalized limit measure on $X$. By \cite{FukayaCollapsingII}, the density of $\mu$ with respect to area is proportional to $\sqrt{\det G_\infty}$ in a parallel basis, which is a constant. Since Bishop--Gromov comparison gives $\mu(\{o\})=0$, we obtain $\mu=c\dd A$ on all of $X$.
\end{proof}

\subsubsection{The metric at the distinguished point}\label{part i:subsubsec:two-dimensional-flat-completion}

In Section \ref{part i:subsubsec:two-dimensional-flat-completion} we prove that each blow-down $(X,o)$ is isometric to a flat cone over a circle or to a closed flat sector, with vertex at $o$ in either case. If the quotient end has no boundary near infinity, the annular identifications exclude boundary in $X\setminus\{o\}$, so $X$ is homeomorphic to the plane by Lemma \ref{part i:lem:two-dimensional-geo-topology}. If the quotient end has boundary near infinity, local freeness implies that its two boundary rays are mirrors. By Proposition \ref{part i:prop:two-dimensional-uniq-free-energy}, these rays have no corners outside a compact set. Lemma \ref{part i:lem:two-dimensional-uniq-double} then shows that $X$ is homeomorphic to a closed half-plane with $o\in\partial X$, and Proposition \ref{part i:prop:two-dimensional-uniq-free-limit} gives a smooth geodesic boundary away from $o$. In this case we double $X$ along $\partial X$ to obtain a space homeomorphic to the plane. Thus, removing $o$ from $X$ in the first case and from its double in the second gives a flat surface homeomorphic to $\C^*$.

\begin{lemma}\label{part i:lem:two-dimensional-uniq-flat-completion}
Let $(Z,d_Z)$ be a proper complete length space homeomorphic to the plane, and fix $z\in Z$. Suppose $Z^*=Z\setminus\{z\}$ carries a flat Riemannian metric whose intrinsic distance agrees with the restriction of $d_Z$. Then $(Z,z)$ is isometric to a flat cone $C(S^1_L)$ for some $L>0$, with $z$ as its vertex.
\end{lemma}

\begin{proof}
Let $\operatorname{dev}:\widetilde{Z^*}\to\R^2$ be a developing map, and let $\phi$ be the orientation-preserving Euclidean isometry on $\mathbb R^2$ corresponding to a generator of $\pi_1(Z^*)$. We first show that $\phi$ fixes a point $c$ such that $\varrho=|\operatorname{dev}-c|$ tends to zero at $z$.

Observe that a circle-valued map with bounded differential on a punctured disk about $z$ extends continuously across $z$. In particular, such a map has degree zero on a loop around $z$. If $\phi$ were a translation of length $\ell>0$, projecting $\operatorname{dev}$ onto the translation direction modulo $\ell$ would give an $S^1$-valued map with bounded differential and degree one around $z$, which is impossible. Thus $\phi$ is the identity or a rotation. In the first case, $\operatorname{dev}$ descends to a $1$-Lipschitz map on $Z^*$, and we take $c$ to be its value at $z$ after continuous extension. In the second case, let $c$ be the center of rotation. Then $\varrho$ descends to a $1$-Lipschitz function on $Z^*$ and extends to $z$. Suppose $\varrho(z)>0$. On the universal cover of a sufficiently small punctured disk about $z$, the developing map avoids $c$, so we may choose a continuous real-valued polar angle $\theta$ about $c$. As we go once around $z$, $\theta$ changes by a constant $\theta_0$. This change agrees modulo $2\pi$ with the angle of the nontrivial rotation $\phi$, so $\theta_0\neq 0$. Thus $\theta$ modulo $|\theta_0|$ defines a map from the punctured disk to a circle of circumference $|\theta_0|$. The map goes once around this circle on a loop around $z$, so it has degree $\pm1$. But its differential has norm $1/\varrho$, which is bounded near $z$, so the preceding observation gives degree zero. This contradiction proves that $\varrho(z)=0$ in both cases.

On the developed plane, the radial vector field $V(y)=y-c$ generates dilations about $c$. Since $\phi$ fixes $c$, it preserves $V$, so the pullback of $V$ by the developing map descends to $Z^*$. Its flow $\Phi_t$ satisfies $\varrho(\Phi_t x)=e^t\varrho(x)$, and the orbit through $x$ has speed $e^t\varrho(x)$. The flow exists for all $t$, since a nonconstant orbit has finite length on bounded time intervals and stays at positive $\varrho$ there, so it can be continued by completeness of $Z$. The flow scales intrinsic distances by $e^t$ and therefore extends to the completion $Z$, fixing $z$. In particular, $d_Z(z,\Phi_t x)=e^t d_Z(z,x)$, so the backward orbit tends to $z$ and has length $\varrho(x)$. Since $\varrho$ is $1$-Lipschitz and vanishes at $z$, we obtain $\varrho(x)=d_Z(z,x)$.

By properness, the level $\{\varrho=1\}$ is compact. It is a smooth one-dimensional manifold, and the radial flow identifies $Z^*$ with $(0,\infty)\times\{\varrho=1\}$. Thus this level is connected and is a circle of some length $L$. The radial direction is orthogonal to the levels, and the flow scales arclength by $\varrho$ from the unit level to the level of radius $\varrho$. In the arclength coordinate $\theta\in\R/L\Z$ on the unit circle, the metric is therefore $\dd\varrho^2+\varrho^2\dd\theta^2$. Its completion is $C(S^1_L)$ with vertex $z$.
\end{proof}

\begin{proposition}\label{part i:prop:two-dimensional-uniq-conicality}
Every blow-down $(X,o)$ is a flat circular cone if the quotient end has no boundary near infinity, and a closed flat sector if it has mirror boundary. In both cases $o$ is the vertex.
\end{proposition}

\begin{proof}
We apply Lemma \ref{part i:lem:two-dimensional-uniq-flat-completion} to $X$ in the first case and to its double in the mirror case. Each is a proper complete length space, and the preceding topological description gives the required neighborhoods of $o$. To check the intrinsic distance after removing $o$, take a minimizing path between two points distinct from $o$. If it enters $B(o,\varepsilon)$, join its first and last points on the sphere of radius $\varepsilon$ by a path of length at most $C\varepsilon$ avoiding $o$, using Lemma \ref{part i:lem:two-dimensional-geo-paths}. On the double, if these points lie in different copies, join each to the same boundary point of radius $\varepsilon$. Such a point exists since $o\in\partial X$ and $\partial X$ is unbounded. Letting $\varepsilon$ tend to zero proves the distance equality.

The lemma gives a circular cone. In the mirror case the involution of the double fixes $o$ and acts on the unit circle by an orientation-reversing isometry. The quotient of that circle is an interval of length $L/2$, so $X$ is the closed sector of angle $L/2$.
\end{proof}

\begin{lemma}\label{part i:lem:two-dimensional-uniq-angle}
The circular cone has angle $0<L\leq2\pi$, and the sector has angle $0<\alpha\leq\pi$.
\end{lemma}

\begin{proof}
Suppose $L>2\pi$ in the circular case or $\alpha>\pi$ in the sector case. In either case the link contains an isometrically embedded interval of length $\pi$ and there is a line not passing through $o$. Since $X$ is a pointed Gromov--Hausdorff limit of Ricci-flat manifolds, the splitting theorem gives an isometric splitting $X=\R\times Y$, which is clearly imposisble.
\end{proof}

\subsubsection{Independence of the opening angle}
Finally we prove the cone angle or the sector angle is independent of the blow-down sequence.

\begin{proposition}\label{part i:prop:two-dimensional-uniq-flux}
In the locally free case the opening angle is independent of the blow-down sequence.
\end{proposition}

\begin{proof}
Enlarge the compact core to contain the isolated orbifold points and mirror corners of Proposition \ref{part i:prop:two-dimensional-uniq-free-energy}. Work on the resulting quotient end if it has no boundary near infinity, and on its double across the mirror rays otherwise. For a smooth simple closed curve $\gamma$ separating the compact core from infinity, let $\nu$ point toward infinity and give the geodesic curvature $k_{g_B}$ the sign for which a Euclidean circle has positive geodesic curvature. Set
$$
    \mathcal J(\gamma)=\int_\gamma k_{g_B}\dd s+\tfrac12\int_\gamma\partial_\nu u\dd s.
$$
If $\gamma_1$ and $\gamma_2$ bound an annulus $\Omega$, with $\gamma_2$ the outer curve, Gau{\ss}--Bonnet, the divergence theorem and \eqref{part i:eq:two-dimensional-eq-free} give
$$
    \mathcal J(\gamma_2)-\mathcal J(\gamma_1)=-\int_\Omega(\mathcal D+e)\dd A.
$$
The integral of $\mathcal D+|e|$ outside $\gamma_1$ tends to zero as $\gamma_1$ tends to infinity. Any two curves sufficiently far out can be compared with a third curve enclosing both. Thus $\mathcal J(\gamma)$ tends to a single value $\mathcal J_\infty$ determined by the quotient end.

Fix a blow-down at scales $R_i$ and let $L$ be the circumference of its unit circle, using the doubled cone in the mirror case. Transfer this circle together with the surrounding annulus to the quotient with metric $R_i^{-2}g_B$, using the boundary identifications on each copy in the mirror case. The transferred circle $\gamma_i$ separates the core from infinity, since the identification covers a whole radial band with its inner and outer levels on opposite sides of $\gamma_i$, as in Lemma \ref{part i:lem:two-dimensional-uniq-annular-estimates}. Both integrals defining $\mathcal J$ are invariant under constant rescaling of the quotient metric. In the rescaled metric the geodesic curvature integral converges to $L$, since the unit circle has geodesic curvature one. The normal derivative integral tends to zero, since $\dd u$ tends uniformly to zero on this annulus by the proof of Proposition \ref{part i:prop:two-dimensional-uniq-free-limit} and the rescaled lengths are bounded. Consequently $L=\mathcal J_\infty$. In the mirror case this gives $2\alpha=\mathcal J_\infty$. The type of cone is fixed by Proposition \ref{part i:prop:two-dimensional-uniq-conicality}, so every sequence gives the same opening angle.
\end{proof}

\subsection{The rotational case}\label{part i:subsec:two-dimensional-uniq-rotation}

Suppose points with positive-dimensional stabilizer occur arbitrarily far out on the end. By Proposition \ref{part i:prop:two-dimensional-uniq-dichotomy}, the quotient end is a half-strip whose two boundary rays are rotational. Lemma \ref{part i:lem:two-dimensional-uniq-double} shows that every blow-down $(X,o)$ is homeomorphic to a closed half-plane with $o\in\partial X$. We prove that every such $(X,o)$ is isometric to the Euclidean half-plane based at a boundary point. In particular, the opening angle in the rotational case is $\pi$.

\subsubsection{The common axis direction and the quotient equations}

By Proposition \ref{part i:prop:two-dimensional-uniq-dichotomy}, the period lattice $\Lambda$ admits a global parallel integral basis on the interior of the quotient end with the isolated orbifold points removed. In this basis let $\nu_+$ and $\nu_-$ be the primitive period-one generators of the stabilizer circles on the two boundary rays. After fixing a sign for each generator, its coefficients are constant along its ray.

Fix a blow-down $(M,g_{R_i},p)\to(X,d_X,o)$. Choose a reference point $q_i$ in the interior of the rescaled quotient annulus. On its own axis each $\nu_\pm$ vanishes and rotates the normal plane at speed $2\pi$. The annular paths of Lemma \ref{part i:lem:two-dimensional-geo-paths} and the comparison \eqref{part i:eq:two-dimensional-geo-h-derivatives} therefore give $c\leq|\nu_\pm|_{H_{q_i}}\leq C$. Set $V_i=\nu_+$ and choose $W_i$ of unit $H_{q_i}$-norm orthogonal to $V_i$ at $q_i$. We then extend this choice by keeping the coefficients of $V_i,W_i$ constant in the global integral basis.

Along the convergence $(M,g_{R_i},p)\to (X,d_X,o)$, for any sufficiently small ball $B_i$ away from $p$ by a definite distance, its universal cover $(\widetilde B_i,\widetilde g_{R_i})$ is noncollapsed and after passing to subsequences converges to a limit Ricci-flat metric. For any such noncollapsed local cover, we can lift $V_i,W_i$ to the cover. By \eqref{part i:eq:two-dimensional-geo-h-derivatives}, the $H$-norm in this basis remains uniformly comparable to its value at $q_i$ on each fixed compact annulus. Proposition \ref{part i:prop:two-dimensional-geo-reduced-data} and a diagonal subsequence then give limiting commuting Killing fields $V,W$ with linearly independent first derivatives on each limiting cover. On an overlap of local balls, the fields from the two charts agree when lifted to a common cover. Their limits therefore agree under the same identifications. We use $V,W$ to denote these compatible local Killing fields. In particular, their inner products give a single Gram matrix on $X\setminus\{o\}$.

\begin{lemma}\label{part i:lem:two-dimensional-uniq-common-axis}
At every point over either boundary ray of $X\setminus\{o\}$, the limiting Killing field $V$ vanishes and $W$ is nonzero.
\end{lemma}

\begin{proof}
This essentially follows from the same argument as in Li and Sun \cite[Section 2]{LiSun}. Write $\nu_-=s_iV_i+t_iW_i$, where $s_i,t_i$ are constant at each scale. Let $k=\det(\nu_+,\nu_-)$ in the fixed integral basis, so $k$ is independent of $i$. At $q_i$, the parallelogram spanned by $\nu_+=V_i$ and $\nu_-=s_iV_i+t_iW_i$ has base length $|V_i|_H$ and height $|t_i|$. Its area is $|k|$ times the area of the flat torus $(\mathfrak a/\Lambda,H)$. Since $\delta(q_i)$ is the torus diameter, the closed disk of radius $\delta(q_i)$ about the origin in $\mathfrak a$ projects onto this torus. Since the projection is a local isometry, we obtain
$$
    |t_i||V_i|_H=|k|\operatorname{Area}_H(\mathfrak a/\Lambda)
    \leq |k|\pi\delta(q_i)^2\longrightarrow0.
$$ 
The lower bound for $|V_i|_H$ gives $t_i\to0$. The bounds for $|\nu_\pm|_H$ then give, after passage to a subsequence, $s_i\to s$ for some $s\ne0$. Thus $\nu_+$ converges to $V$ and $\nu_-$ converges to $sV$ on every limiting cover.

The annular identifications preserve the rotational axes as in Lemma \ref{part i:lem:two-dimensional-rotational-rectangles}. Every point of either limiting axis is therefore approached by points on the rotational rays of $B$. The generator vanishing at those points is $\nu_+$ or $\nu_-$, so $V$ vanishes over both limiting axes. By the proof of Lemma \ref{part i:lem:two-dimensional-geo-jets}, two limiting generators with independent first jets cannot both vanish at an axis, hence $W$ is nonzero there.
\end{proof}

Fix a blow-down $(X,o)$, put $S=X\setminus\{o\}$ and write $r_X=d_X(o,\cdot)$. Denote by $g_X$ the quotient metric on $S$ obtained as the limit of the rescaled metrics $R_i^{-2}g_B$. On the local four-dimensional noncollapsed covers let $g_\infty$ denote the limiting Ricci-flat metric. In the basis $(V,W)$ above, write the Gram matrix on the interior as in \eqref{part i:eq:two-dimensional-geo-triangular},
\begin{equation}\label{part i:eq:two-dimensional-uniq-triangular}
    G=\begin{pmatrix}\mathtt{f}^2&\mathtt{f}^2\mathtt{a}\\ \mathtt{f}^2\mathtt{a}&\mathtt{f}^2\mathtt{a}^2+\mathtt{b}^2\end{pmatrix},
    \qquad \mathtt{f}=|V|,\qquad \mathtt{a}=\frac{\langle V,W\rangle}{\mathtt{f}^2},\qquad \mathtt{b}=|W-\mathtt{a}V|.
\end{equation}
Here the inner products are taken with respect to $g_\infty$. Write $v=\sqrt{\det G}=\mathtt{f}\mathtt{b}$ for the orbit area in this basis and $U=\log\mathtt{b}$. Replacing $W$ by $cW+dV$, with $c\ne0$ and $d$ constant, multiplies $\mathtt{b}$ by $|c|$ and leaves $\dd U$ unchanged. We say that a function $w$ extends smoothly and evenly across an axis if, in local coordinates $(s,t)$ where $s\geq0$ is the distance to the axis and $t$ is a coordinate along it, the reflected function $(s,t)\mapsto w(|s|,t)$ is smooth across $s=0$.

\begin{lemma}\label{part i:lem:two-dimensional-uniq-residual}
The functions $\mathtt{a}$ and $\mathtt{b}$ extend smoothly and evenly across each axis in $S$, with $\mathtt{b}>0$ there. For $V$ normalized as in the proof of Lemma \ref{part i:lem:two-dimensional-uniq-common-axis}, we have uniformly on the punctured blow-downs
$$
    \mathtt{f}\leq Cr_X,\qquad |\dd U|_{g_X}\leq C/r_X.
$$
\end{lemma}

\begin{proof}
In the coordinates $(s,t)$ above, rotation invariance and the nonzero normal rotation generated by $V$ give
$$
    \mathtt{f}^2=s^2\psi(s^2,t),\qquad \langle V,W\rangle=s^2\chi(s^2,t),\qquad |W|^2=\eta(s^2,t),
$$
where $\psi,\chi,\eta$ are smooth and $\psi(0,t)>0$. Thus $\mathtt{a}=\chi/\psi$ and $\mathtt{b}^2=\eta-s^2\chi^2/\psi$ extend smoothly and evenly across the axis. On the axis $\mathtt{b}^2=|W|^2>0$ by Lemma \ref{part i:lem:two-dimensional-uniq-common-axis}, so the same holds for the positive square root $\mathtt{b}$.

Fix $x\in S$ and choose points $x_i\in B$ converging to $x$ under the blow-down at scales $R_i$, so that $r_B(x_i)/R_i\to r_X(x)$. The $H$-norm of $\nu_+$ is uniformly bounded on its axis. Comparing this norm along the annular paths of Lemma \ref{part i:lem:two-dimensional-geo-paths} by \eqref{part i:eq:two-dimensional-geo-h-derivatives} gives the same bound at $x_i$. Hence \eqref{part i:eq:two-dimensional-geo-h} gives $|\nu_+|_{\bar g}\leq C r_B(x_i)$ there. Dividing by $R_i$ and passing to the limit gives $\mathtt{f}(x)\leq C r_X(x)$.

For the gradient estimate, take $x$ in the interior. On the approximating annuli, use $\nu_+$ away from the axes and the primitive generator of the corresponding axis in each half-disk chart. Let $\mathtt{b}_i$ be the length, in the rescaled metric, of the component of $W_i$ perpendicular to the chosen generator. The interior and half-disk estimates of Lemma \ref{part i:lem:two-dimensional-geo-jets} give
$$
    |\dd\log\mathtt{b}_i|_{R_i^{-2}g_B}(x_i)\leq C\frac{R_i}{r_B(x_i)}.
$$
By Lemma \ref{part i:lem:two-dimensional-uniq-common-axis}, either generator converges to a nonzero multiple of $V$, so both choices give the same limiting perpendicular projection. The smooth convergence in Proposition \ref{part i:prop:two-dimensional-geo-reduced-data} therefore gives $|\dd U|_{g_X}(x)\leq C/r_X(x)$. Since $U=\log\mathtt{b}$ extends smoothly and evenly across each axis, the estimate holds there by continuity.
\end{proof}

On each limiting noncollapsed cover over the interior of $S$, the planes orthogonal to the orbits with respect to $g_\infty$ define a connection on the local orbit bundle. The identifications on overlaps preserve $g_\infty$ and the generators $V,W$, so the curvature forms agree in the basis $(V,W)$ and define a single $\mathbb{R}^2$-valued two-form $F$ on the interior of $S$. For the following lemma, see also computations in \cite{LiSunHarmonicMaps}.

\begin{lemma}\label{part i:lem:two-dimensional-uniq-rotation-equations}
The connection orthogonal to the limiting orbits has curvature $F=0$ on the interior. With respect to $g_X$, the Gram matrix and the orbit area satisfy
\begin{equation}\label{part i:eq:two-dimensional-uniq-matrix-equation}
    D^i(vG^{-1}D_iG)=0,\qquad \Delta v=0.
\end{equation}
Moreover, writing $K$ for the Gaussian curvature of $g_X$, we have
\begin{equation}\label{part i:eq:two-dimensional-uniq-rotation-equations-display}
    \begin{aligned}
    \Delta U+\langle\dd\log v,\dd U\rangle
        &=-\frac12\frac{\mathtt{f}^2}{\mathtt{b}^2}|\dd\mathtt{a}|^2,\qquad
    \diver\left(v\frac{\mathtt{f}^2}{\mathtt{b}^2}\nabla\mathtt{a}\right)=0,\\
    K-\Delta U&=\mathcal E,\qquad
    \mathcal E=|\dd U|^2+\frac34\frac{\mathtt{f}^2}{\mathtt{b}^2}|\dd\mathtt{a}|^2.
    \end{aligned}
\end{equation}
\end{lemma}

\begin{proof}
For a Killing field $Y$ on an oriented Ricci-flat four-manifold the one-form $\omega_Y=*(Y^\flat\wedge\dd Y^\flat)$ is closed. Since $V$ and $W$ commute, each preserves the twist one-form of the other. Cartan's formula then shows that $\iota_W\omega_V$ and $\iota_V\omega_W$ are constant. Both vanish where $V=0$, so they vanish throughout the connected interior with the isolated orbifold points removed. These are precisely the two Frobenius conditions for the planes orthogonal to $V,W$. Hence $F=0$.

With $F=0$ and $\Ric(g_\infty)=0$, the vertical equation \eqref{part i:eq:two-dimensional-eq-vertical} gives the matrix equation in \eqref{part i:eq:two-dimensional-uniq-matrix-equation}. Its trace gives $\Delta v=0$, since $\operatorname{tr}(G^{-1}DG)=2\dd\log v$. Its $(2,1)$ entry gives the divergence equation for $\mathtt{a}$. The equation for $\Delta U$ is the vertical equation in the direction $(W-\mathtt{a}V)/\mathtt{b}$ computed in Section \ref{part i:subsubsec:two-dimensional-propagation}. In \eqref{part i:eq:two-dimensional-eq-residual} the connection and Ricci terms now vanish, giving the identity for $K-\Delta U$. At an interior orbifold point the same equations hold on the local finite cover.
\end{proof}

\subsubsection{Finite energy and global Weyl coordinates}

We show that $\mathcal E$ has finite integral on $S$ and use the harmonic orbit area $v$ as a global conformal coordinate.

\begin{proposition}\label{part i:prop:two-dimensional-uniq-rotation-energy}
There are only finitely many isolated orbifold points in the interior of $S$, and
\begin{equation}\label{part i:eq:two-dimensional-uniq-finite-rotation-energy}
    \int_S\left(|\dd U|^2+\frac34\frac{\mathtt{f}^2}{\mathtt{b}^2}|\dd\mathtt{a}|^2\right)\dd A<\infty.
\end{equation}
At the two ends of $S$ we have
\begin{equation}\label{part i:eq:two-dimensional-uniq-inner-volume}
    |U|\leq C+C\sqrt{|\log r|}\quad\text{as }r\to0\text{ or }r\to\infty,\qquad
    v\longrightarrow0\quad\text{as }r\to0.
\end{equation}
\end{proposition}

\begin{proof}
Fix $0<\varepsilon<R$. By Lemma \ref{part i:lem:two-dimensional-uniq-double}, we may choose two transverse arcs in $S$ joining the axes orthogonally, one in $\{r_X<\varepsilon\}$ at scale comparable to $\varepsilon$ and the other in $\{r_X>R\}$ at scale comparable to $R$. Together with the intervening segments of the axes, they bound a rectangle $\Omega$ containing $\{\varepsilon\leq r_X\leq R\}$. The axis segments are geodesic, and $\partial_\nu U=0$ there since $U$ is even across each axis. The four exterior angles sum to $2\pi$. Thus Gau{\ss}--Bonnet and the divergence theorem applied to $K-\Delta U=\mathcal E$ give
$$
    \int_\Omega\mathcal E\dd A+\sum_{q\in\Omega}2\pi(1-1/\ell_q)
    \leq\sum_{\gamma}\int_\gamma\bigl(|k_{g_X}|+|\partial_\nu U|\bigr)\dd s,
$$
where $\gamma$ ranges over the two transverse arcs and $q$ ranges over the interior orbifold points of orders $\ell_q$.  By Lemma \ref{part i:lem:two-dimensional-uniq-double}, an arc at scale $s$ has length at most $Cs$ and total absolute geodesic curvature at most $C$. Since $r_X$ is comparable to $s$ along the arc, Lemma \ref{part i:lem:two-dimensional-uniq-residual} gives $|\partial_\nu U|\leq C/s$ there. The right-hand side is therefore bounded independently of $\varepsilon$ and $R$. Letting $\varepsilon\to0$ and $R\to\infty$ gives \eqref{part i:eq:two-dimensional-uniq-finite-rotation-energy} and finiteness of the interior orbifold points, since $\mathcal E\geq0$ and each such point contributes at least $\pi$.

For $j\in\Z$, let $m_j$ be the mean of $U$ on $A_j=\{2^j\leq r_X\leq2^{j+1}\}$. The estimate for adjacent means in Lemma \ref{part i:lem:two-dimensional-uniq-double} and the bounded overlap of the comparison domains give
$$
    \sum_{j\in\Z}|m_{j+1}-m_j|^2\leq C\int_S|\dd U|^2\dd A<\infty.
$$
Summing the differences from $0$ to $j$ and applying Cauchy--Schwarz gives $|m_j-m_0|\leq C\sqrt{|j|}$. By Lemma \ref{part i:lem:two-dimensional-geo-paths}, any two points of $A_j$ can be joined by a path of length at most $C2^j$ along which $r_X$ is comparable to $2^j$. Since $|\dd U|_{g_X}\leq C/r_X$, the oscillation of $U$ on $A_j$ is bounded by $C$. Thus $|U|\leq C+C\sqrt{|\log r_X|}$ near $o$ and at infinity. Finally, Lemma \ref{part i:lem:two-dimensional-uniq-residual} gives
$$
    v=\mathtt{f}e^U\leq Cr_X\exp\bigl(C+C\sqrt{|\log r_X|}\bigr)\longrightarrow0
    \quad\text{as }r_X\to0,
$$
which proves \eqref{part i:eq:two-dimensional-uniq-inner-volume}.
\end{proof}

As in \cite[Section 2.1]{LiSunHarmonicMaps}, we take the orbit area $\rho=v$ and its harmonic conjugate $z$ as \emph{Weyl coordinates} and show that they are global on the interior of $S$.

\begin{proposition}\label{part i:prop:two-dimensional-uniq-weyl}
There are global conformal coordinates $(\rho,z)$ on the underlying interior of $S$ identifying it with $\{\rho>0\}$, with $\rho=v$. The two axes map to the two rays of $\{\rho=0\}\setminus\{(0,0)\}$, and $o$ maps to the origin.
\end{proposition}

\begin{proof}
We reflect $S$ across its two boundary rays to form its double. The metric $g_X$ extends smoothly by reflection across each axis. At an interior orbifold point of order $\ell$, choose a conformal coordinate $w$ on the local cover in which the cyclic group acts by rotations. Then $w^\ell$ is a conformal coordinate on the underlying surface. By Lemma \ref{part i:lem:two-dimensional-uniq-double}, the double is homeomorphic to $\C^*$.

We show that the double is also conformally $\C^*$. Extend $r_X$ to the double by reflection. Let $\chi_n$ equal one where $|\log_2 r_X|\leq n$, equal zero where $|\log_2 r_X|\geq 2n$, and vary linearly in $|\log_2 r_X|$ in between. On each of the $2n$ dyadic annuli where $\chi_n$ varies, we have $|\dd\chi_n|\leq C/(nr_X)$. The annular area bound in Lemma \ref{part i:lem:two-dimensional-uniq-double} therefore gives $\int|\dd\chi_n|^2\dd A\leq C/n$ on the double. By the conformal classification of annuli, the only other possibility is a round annulus $\{a<|\zeta|<1\}$ with $0\leq a<1$. Fix $a<b<1$. For all large $n$, $\chi_n$ equals one on the circle $|\zeta|=b$ and vanishes near $|\zeta|=1$. Cauchy--Schwarz along each radial segment from $b$ to $1$ gives
$$
    \int_b^1|\partial_s\chi_n(se^{i\theta})|^2s\dd s
    \geq \left(\int_b^1\frac{\dd s}{s}\right)^{-1}
    =\frac{1}{\log(1/b)}.
$$
Integrating in $\theta$ gives a fixed positive lower bound for the Dirichlet integral, contradicting its conformal invariance and the bound $C/n$.

Choose the coordinate $\zeta$ on $\C^*$ so that the end at $o$ corresponds to zero. The reflection is antiholomorphic and preserves both ends, so it has the form $\zeta\mapsto c\overline\zeta$ with $|c|=1$. After a rotation, we may take the reflection to be complex conjugation and the interior of $S$ to be the upper half-plane.

By Lemma \ref{part i:lem:two-dimensional-uniq-rotation-equations}, $v$ is positive and harmonic in the upper half-plane away from the isolated orbifold points. It is bounded near each such point, so it extends harmonically across it in the coordinate $w^\ell$. The function $v=\mathtt{f}\mathtt{b}$ vanishes on both axes, and \eqref{part i:eq:two-dimensional-uniq-inner-volume} gives $v\to0$ at $o$. Thus $v$ extends continuously to the real axis with value zero. By \cite[Theorem 7.22]{ABR}, $v=A\operatorname{Im}\zeta$ for some $A>0$. Taking $\rho=v$ and $z=A\operatorname{Re}\zeta$ gives the required global coordinates, with the two axes mapping to the two rays of $\{\rho=0\}$ and $o$ to the origin. Reflection sends $(\rho,z)$ to $(-\rho,z)$, so $U$ and $\mathtt{a}$ extend smoothly and evenly in $\rho$ across each open ray.
\end{proof}

\subsubsection{Rigidity on the half-plane}

We now show that the finite energy in \eqref{part i:eq:two-dimensional-uniq-finite-rotation-energy} forces $U$ and $\mathtt{a}$ to be constant. The reduced Ricci equations then imply that the blow-down is isometric to the Euclidean half-plane.
In the coordinates $(\rho,z)$ write $g_X=e^{2\lambda}(\dd\rho^2+\dd z^2)$ away from the isolated orbifold points. Since $v=\rho$, we have $\mathtt{f}/\mathtt{b}=\rho e^{-2U}$. The conformal factor cancels from the first two equations of \eqref{part i:eq:two-dimensional-uniq-rotation-equations-display} and from the energy \eqref{part i:eq:two-dimensional-uniq-finite-rotation-energy}. Let $\Delta_{\mathrm{flat}}=\partial_\rho^2+\partial_z^2$ and $\nabla_{\mathrm{flat}}$ denote the Laplacian and gradient of the Euclidean metric $\dd\rho^2+\dd z^2$ on $\{\rho>0\}$. Taking norms and inner products with respect to this metric, the equations become
\begin{equation}\label{part i:eq:two-dimensional-uniq-weyl-pde}
    \begin{aligned}
    \Delta_{\mathrm{flat}}U+\rho^{-1}\partial_\rho U
        &=-\tfrac12\rho^2e^{-4U}|\nabla_{\mathrm{flat}}\mathtt{a}|^2,\\
    \Delta_{\mathrm{flat}}\mathtt{a}+3\rho^{-1}\partial_\rho\mathtt{a}
        &=4\langle\nabla_{\mathrm{flat}}U,\nabla_{\mathrm{flat}}\mathtt{a}\rangle,
    \end{aligned}
\end{equation}
and the energy bound reads
\begin{equation}\label{part i:eq:two-dimensional-uniq-euclidean-energy}
    \int_{\rho>0}\left(|\nabla_{\mathrm{flat}}U|^2+\tfrac34\rho^2e^{-4U}|\nabla_{\mathrm{flat}}\mathtt{a}|^2\right)\dd\rho\dd z<\infty.
\end{equation}

\begin{proposition}\label{part i:prop:two-dimensional-uniq-pohozaev}
The functions $U$ and $\mathtt{a}$ are constant on $S$.
\end{proposition}

\begin{proof}
We first show that $U$ and $\mathtt{a}$ are smooth in the Weyl coordinates at each interior orbifold point. Let $\ell$ be its order and write $\zeta=w^\ell$ in a coordinate centered at the point, with $w$ a coordinate on the local cover. Since the lifts of $U$ and $\mathtt{a}$ are smooth,
$$
    |\nabla_{\mathrm{flat}}U|+|\nabla_{\mathrm{flat}}\mathtt{a}|
    \leq C|\zeta|^{1/\ell-1}.
$$
Thus both gradients lie locally in $L^q$ for some $q>2$, and the flux terms on the circle $|\zeta|=\varepsilon$ are $O(\varepsilon^{1/\ell})$. It follows that \eqref{part i:eq:two-dimensional-uniq-weyl-pde} holds weakly across the point. Since $\rho>0$ there and $U$ is bounded, both flat Laplacians lie in $L^{q/2}$. For $2<q<4$, interior elliptic estimates and Sobolev embedding improve the gradient exponent to $2q/(4-q)$. Iterating gives an exponent greater than four, taking a slightly smaller exponent if necessary. The gradients are then Hölder continuous, and elliptic regularity gives smoothness.

Regard $U$ and $\mathtt{a}$ as axisymmetric functions on $\R^3\setminus\{0\}$ by setting $\rho=(x_1^2+x_2^2)^{1/2}$ and $z=x_3$. Their smooth even extensions in $\rho$ give smoothness across the axis away from the origin. Write $\nabla_3$, $\Delta_3$ and $\diver_3$ for the Euclidean operators on $\R^3$. With $Q=\tfrac14\rho^2e^{-4U}$, equations \eqref{part i:eq:two-dimensional-uniq-weyl-pde} become
$$
    \Delta_3 U=-2Q|\nabla_3\mathtt{a}|^2,\qquad
    \diver_3(Q\nabla_3\mathtt{a})=0.
$$
Set
$$
    e_3=|\nabla_3 U|^2+Q|\nabla_3\mathtt{a}|^2,\qquad
    E_3(R)=\int_{B_R(0)}e_3\dd x.
$$
For axisymmetric functions the three-dimensional gradient has the same norm as the flat gradient in $(\rho,z)$. Thus \eqref{part i:eq:two-dimensional-uniq-euclidean-energy} gives $\int_{\rho>0}e_3\dd\rho\dd z<\infty$. Integrating in the angular variable, we obtain
$$
    \frac{E_3(R)}{R}
    =2\pi\int_{\{\rho>0,\ \rho^2+z^2<R^2\}}\frac{\rho}{R}e_3\dd\rho\dd z
    \longrightarrow0\qquad\text{as }R\to\infty
$$
by dominated convergence.

It remains to show that $E_3(R)/R$ is nondecreasing. For the tensor
$$
    T=2\dd U\otimes\dd U+2Q\dd\mathtt{a}\otimes\dd\mathtt{a}-e_3 I,
$$
the two equations above give
$$
    \diver_3 T=-\tfrac14 e^{-4U}|\nabla_3\mathtt{a}|^2\nabla_3(\rho^2).
$$
Indeed, the term involving $\nabla_3 U$ in $\nabla_3 Q$ cancels the term from $\Delta_3 U$. Since $\operatorname{tr}T=-e_3$ and $x\cdot\nabla_3(\rho^2)=2\rho^2$, we have
$$
    \diver_3(Tx)=-e_3-2Q|\nabla_3\mathtt{a}|^2.
$$
This identity can be integrated across the origin. On $\{\varepsilon<|x|<2\varepsilon\}$ we have $|Tx|\leq C\varepsilon e_3$, so a cutoff with gradient bounded by $C/\varepsilon$ gives an error at most $CE_3(2\varepsilon)$, which tends to zero by local integrability. Integrating over $B_R(0)$ and using $x=R\nu$ on its boundary gives, for almost every $R>0$,
$$
    \left(\frac{E_3(R)}{R}\right)'
    =\frac{2}{R}\int_{\partial B_R(0)}
      \left(|\partial_\nu U|^2+Q|\partial_\nu\mathtt{a}|^2\right)\dd S
     +\frac{2}{R^2}\int_{B_R(0)}Q|\nabla_3\mathtt{a}|^2\dd x
    \geq0.
$$
Hence $E_3(R)/R$ is nonnegative, nondecreasing, and tends to zero at infinity. It follows that $E_3(R)=0$ for every $R>0$. Since $Q>0$ on $\{\rho>0\}$, both $U$ and $\mathtt{a}$ are constant there and hence on $S$ by continuity.
\end{proof}

\begin{corollary}\label{part i:cor:two-dimensional-uniq-rotational-half-plane}
In the rotational case every blow-down is isometric to the Euclidean half-plane based at a boundary point.
\end{corollary}

\begin{proof}
By Proposition \ref{part i:prop:two-dimensional-uniq-pohozaev}, $\mathtt{b}=\mathtt{b}_0>0$ and $\mathtt{a}=\mathtt{a}_0$ are constant. Replace $W$ by $W-\mathtt{a}_0V$. The Gram matrix is then diagonal and $\mathtt{f}=\rho/\mathtt{b}_0$. The vertical and horizontal Ricci equations reduce to
$$
    \Delta_{g_X}\mathtt{f}=0,\qquad \Ric(g_X)=\mathtt{f}^{-1}\Hess_{g_X}\mathtt{f}.
$$
Taking the trace gives $K=0$, so $\Hess_{g_X}\rho=0$. Write $g_X=e^{2\lambda}(\dd\rho^2+\dd z^2)$ on the regular interior. The $\rho\rho$ and $\rho z$ components of $\Hess_{g_X}\rho=0$ give $\partial_\rho\lambda=\partial_z\lambda=0$. Hence the conformal factor is constant. In particular every possible interior orbifold point completes to a Euclidean disk and has angle $2\pi$.

Thus $S$ has the Euclidean half-plane metric up to constant scale, with the boundary origin removed. As in the proof of Proposition \ref{part i:prop:two-dimensional-uniq-conicality}, Lemma \ref{part i:lem:two-dimensional-geo-paths} lets us replace a segment through $o$ inside $B(o,\varepsilon)$ by a path in $S$ of length at most $C\varepsilon$. Hence the intrinsic distance on $S$ agrees with the restriction of $d_X$. Its completion adds $o$ at the boundary origin, and a dilation removes the constant metric factor.
\end{proof}

\begin{proof}[Proof of Proposition \ref{part i:prop:two-dimensional-all-two}]
By Proposition \ref{part i:prop:two-dimensional-uniq-dichotomy} the end is either locally free or has two rotational boundary rays. In the locally free case, Propositions \ref{part i:prop:two-dimensional-uniq-conicality} and \ref{part i:prop:two-dimensional-uniq-flux} determine the type and opening angle of the limit independently of the blow-down sequence, with the angle bounds of Lemma \ref{part i:lem:two-dimensional-uniq-angle}. In the rotational case Corollary \ref{part i:cor:two-dimensional-uniq-rotational-half-plane} gives the pointed Euclidean half-plane for every sequence. Pointed precompactness gives convergence of the full family in either case.
\end{proof}

\begin{proof}[Proof of Theorem \ref{part i:thm:two-dimensional-main}]
For oriented $M$, Proposition \ref{part i:prop:two-dimensional-dimension} gives dimension two for every blow-down, and Proposition \ref{part i:prop:two-dimensional-all-two} gives the asserted unique pointed cone. For the nonorientable case, we simply pass to its orientation double cover as we mentioned before.
\end{proof}

\section{Three-dimensional asymptotic cones}\label{part i:sec:three-dimensional-asymptotic-cones}

In this section we suppose that every asymptotic cone of $(M,g)$ has dimension three. We prove that all blow-down sequences give the same metric cone $\R^3/\Gamma$ with the origin as the cone vertex.

\begin{theorem}\label{part i:thm:three-dimensional-main}
There is a finite subgroup $\Gamma\subset O(3)$ such that
\begin{equation}\label{part i:eq:three-dimensional-full-convergence}
    (M,g_R,p)\longrightarrow(\R^3/\Gamma,[0])\qquad\text{as }R\to\infty
\end{equation}
in the pointed Gromov--Hausdorff topology.
\end{theorem}

The main step in the proof of Theorem \ref{part i:thm:three-dimensional-main} is the following proposition.

\begin{proposition}\label{part i:prop:three-dimensional-cone}
Every asymptotic cone $(X,d_X,o)$ is pointed isometric to $(\R^3/\Gamma_X,[0])$ for a finite subgroup $\Gamma_X\subset O(3)$.
\end{proposition}

Once Proposition \ref{part i:prop:three-dimensional-cone} is established, uniqueness follows readily from the connectedness of $\cC(M)$.
We assume throughout this section that $M$ is orientable. The nonorientable case of Theorem \ref{part i:thm:three-dimensional-main} follows by passing to the orientation double cover $\widehat M$, since the isometric $\mathbb Z_2$-action on $\widehat M$ converges to either the trivial action or an isometric $\mathbb Z_2$-action fixing the vertex of the asymptotic cone of $\widehat M$.

Now we sketch the proof of Theorem \ref{part i:thm:three-dimensional-main}. For a blow-down $(X,d_X,o)$, we write $S=X\setminus\{o\}$ and $r_X=d_X(o,\cdot)$. Inspired by Sun--Zhang \cite{SunZhang}, we study the geometry of $S$ through the data induced by the local noncollapsed covers. For each point of $S$ and a sufficiently small ball centered at the point, one can consider the corresponding balls in the scaled down manifolds converging to $(X,d_X,o)$. The universal covers of these balls are noncollapsed, and converge smoothly to a Ricci-flat four-manifold with a free isometric $\mathbb R$-action along the collapsing direction. Its quotient by $\R$ gives a local orbifold chart for $(S,g_X)$. For such small balls in $S$ centered at different points we obtain different local noncollapsed limits. After suitable normalization, local generators of these $\R$-actions agree up to sign on overlaps, and their lengths define a positive function $\mathsf f$ on $S$. The connection orthogonal to the $\R$-orbits also has a local curvature two-form $\mathsf F$, which changes sign when the generator is reversed. Therefore, by our consideration on the local noncollapsed covers, we have obtained the pair $(\mathsf f,\mathsf F)$ on $S$, where $\mathsf F$ might be only well-defined up to sign. Using the equations for $g_X$, $\mathsf f$, and $\mathsf F$, we show that $\mathsf f$ is constant and $g_X$ is flat. We then identify the completion of $S$ with the metric cone over $S^2/\Gamma_X$ with vertex $o$ and use the connectedness of $\mathcal C(M)$ to prove uniqueness. 

\subsection{The circle fibration and the length of its generator}\label{part i:subsec:three-dimensional-reduction}

Fix a blow-down sequence $(M,g_{R_i},p)\to(X,d_X,o)$. Note that $S$ is a three-dimensional orbifold (see \cite{NaberTianI} for example). In this subsection we use the local noncollapsed covers to define the function $\mathsf f$ and the curvature form $\mathsf F$ on $S$, with $\mathsf F$ defined up to sign on overlaps. We then show that $\mathsf f$ extends continuously to $o$ as a function on $X$. We first have the following elementary fact. 

\begin{lemma}\label{part i:lem:three-dimensional-annular}
Every tangent cone of $X$ at $o$ and every blow-down of $X$ based at $o$ belongs to $\mathcal C(M)$. The orbifold $S$ is connected and has two ends, one approaching $o$ and the other approaching infinity. There are constants $0<b<1<2<B_0$ and $C<\infty$ such that any two points of $\{R\leq r_X\leq 2R\}$ can be joined in $\{bR<r_X<B_0R\}$ by a path of length at most $CR$. The constants are uniform for $R>0$ and $(X,o)\in\mathcal C(M)$. The same statement  holds on $(M,g,p)$ for all sufficiently large $R$.
\end{lemma}

\begin{proof}
The space of asymptotic cones $\mathcal C(M)$ is clearly compact and invariant under rescaling, so every tangent cone of $X$ at $o$ and every blow-down of $X$ based at $o$ belongs to $\mathcal C(M)$. Since every member of $\mathcal C(M)$ has dimension three, the argument of Lemma \ref{part i:lem:two-dimensional-geo-paths} gives the connectedness of $S$ and the stated path estimates for each annulus. 
\end{proof}

We next show that the collapse to three-dimensional asymptotic cones gives a rank-one $\mathcal F$-structure on the end of $M$, which is a locally defined circle action. The local circle action can be made global if the quotient of the end by the local circle action is orientable.

\begin{proposition}\label{part i:prop:three-dimensional-circle-actions}
Outside a compact set, the end $E$ admits an open cover $\{U_\alpha\}$ such that each $U_\alpha$ admits a locally free $\mathbb S^1$-action with primitive period-one generator $Y_\alpha$. On each connected component of $U_\alpha\cap U_\beta$, we have $Y_\alpha=\pm Y_\beta$. There is a metric $\bar g$ on $E$ preserved by all these local circle actions such that, for each $j\geq0$, we have
$$
    R^j|\nabla^j(\bar g-g)|=o(1)
$$
uniformly on $A_g(R,2R)$ as $R\to\infty$. Moreover, on $U_\alpha\cap A_g(R,2R)$, we have
$$
    |\nabla^{\bar g}Y_\alpha|\leq CR^{-1}|Y_\alpha|_{\bar g}.
$$
\end{proposition}

\begin{proof}
We apply the frame bundle construction of Proposition \ref{part i:prop:two-dimensional-geo-structure} to $h=\rho^{-2}g$, with $\rho$ as in \eqref{part i:eq:two-dimensional-geo-radius}. As in the proof of Proposition \ref{part i:prop:two-dimensional-geo-structure}, we obtain an $\SO(4)$-equivariant affine circle bundle $f:\mathcal F_h E\to Q$ after shrinking $E$. We have the locally defined $\mathbb S^1$-action on $\mathcal F_hE$ from the circle bundle structure. To obtain the locally defined $\mathbb S^1$-action on $E$, it suffices to show that this $\mathbb S^1$-action descends to $E$. The stabilizer of each $q\in Q$ preserves the orientation of $f^{-1}(q)$, since an orientation-reversing diffeomorphism of a circle would fix a frame in $\mathcal F_hE$. We can therefore orient the $\mathbb S^1$-fibers equivariantly near each $\SO(4)$-orbit in $Q$. The translations along the fibers then induce $\mathbb S^1$-actions on open sets $U_\alpha$ covering $E$. Since the linear parts of the affine transition maps lie in $\GL(1,\Z)=\{\pm1\}$, the primitive period-one generators satisfy $Y_\alpha=\pm Y_\beta$ on each connected component of $U_\alpha\cap U_\beta$. This locally defined circle action defines the rank-one $\mathcal{F}$-structure on $E$.

To obtain the invariant metric $\bar g$, we average $g$ along the locally defined circle action. On each $U_\alpha$, let $\Lambda=\Z Y_\alpha$ be the integral lattice of the local circle action, which is well-defined since on overlaps $Y_\alpha,Y_\beta$ agree up to sign. With $H_x$ as in \eqref{part i:eq:two-dimensional-geo-h}, put $\delta(x)=\covrad_{H_x}\Lambda$. As in the proof of Proposition \ref{part i:prop:two-dimensional-geo-average}, $\delta(x)$ is uniformly comparable to the diameter of the fiber of $f$ over a frame at $x$, so $\delta(x)\to0$ as $r(x)\to\infty$. Moreover, for each $j\geq0$ and $x\in A_g(R,2R)$, we have
$$
    R^j|\nabla^j(\bar g-g)|(x)\leq C_j\delta(x),\qquad R^2|\Ric_{\bar g}|(x)\leq C\delta(x).
$$

To prove that the circle actions are locally free, note that $\Lambda=\Z Y_\alpha$ on $U_\alpha$, so
\begin{equation}\label{part i:eq:three-dimensional-rankone-lattice}
    |Y_\alpha|_{H_x}=2\delta(x).
\end{equation}
If $Y_\alpha(x)=0$, the circle action rotates some two-plane in $T_xM$ with speed at least $2\pi$. Thus $|Y_\alpha|_{H_x}\geq2\pi$, contradicting \eqref{part i:eq:three-dimensional-rankone-lattice} for $r(x)$ sufficiently large.

As in Proposition \ref{part i:prop:two-dimensional-geo-quotients}, the quotient metrics $q_R$ on $Q$ have uniformly bounded geometry. Since the local circle actions are locally free, the same argument as in the proof of \eqref{part i:eq:two-dimensional-geo-value-jet} in Lemma \ref{part i:lem:two-dimensional-geo-jets} gives
\begin{equation}\label{part i:eq:three-dimensional-jet-value}
    |\nabla^{\bar g}Y_\alpha|_{\bar g}^2\leq H_x(Y_\alpha,Y_\alpha)\leq CR^{-2}|Y_\alpha|_{\bar g}^2
\end{equation}
on $U_\alpha\cap A_g(R,2R)$, as desired.
\end{proof}

Now we fix $x\in S$ and choose $x_i\in M$ converging to $x$ along the given blow-down sequence. Note that $(S,g_X)$ is a Riemannian orbifold, see for example \cite{NaberTianI}. For $\epsilon>0$ sufficiently small independent of $i$, we put $U_i=B_{g_{R_i}}(x_i,\epsilon)$ and $U=B_{d_X}(x,\epsilon)$. Let $\pi_i:\widetilde U_i\to U_i$ be the universal cover with deck group $\Gamma_i$, choose a lift $\widetilde x_i$ of $x_i$, and write $\widetilde g_i=\pi_i^*g_{R_i}$. The universal covers unwrap the collapsing circle and are noncollapsed at $\widetilde x_i$, which is a consequence of \cite{CFG}. After passing to a subsequence, we have the following local equivariant Gromov--Hausdorff convergence, as mentioned in Sun--Zhang \cite[Section 3]{SunZhang}:
$$
\begin{array}{ccc}
(\widetilde U_i,\widetilde g_i,\Gamma_i,\widetilde x_i)
& \xrightarrow{\mathrm{eqGH}} &
(\widetilde U_\infty,g_\infty,\Gamma_\infty,\widetilde x_\infty) \\[3pt]
{\scriptstyle\pi_i}\big\downarrow && \big\downarrow{\scriptstyle\pi_\infty} \\[3pt]
(U_i,g_{R_i},x_i)
& \xrightarrow{\mathrm{GH}} &
(U,g_X,x).
\end{array}
$$
The curvature control gives smooth convergence of the lifted metrics upstairs, so $g_\infty$ is a smooth Ricci-flat four-dimensional metric. The limit group $\Gamma_\infty$ is a closed subgroup of $\operatorname{Isom}(\widetilde U_\infty,g_\infty)$, and $U=\widetilde U_\infty/\Gamma_\infty$. Its identity component is isomorphic to $\mathbb R$ and acts along the lifted fibers, since our $X$ is of dimension three.

We then fix a point $q\in S$ with trivial orbifold group and choose $q_i\in M$ converging to $q$. Let $\eps_i$ be the length at $q_i$ of a primitive period-one generator in the metric $R_i^{-2}\bar g$. By Proposition \ref{part i:prop:three-dimensional-circle-actions}, the lifts of $R_i^{-2}\bar g$ have the same smooth limit $g_\infty$. Dividing each local primitive generator of the local circle action by $\eps_i$ and passing to a subsequence, we obtain on each limiting cover $(\widetilde U_\infty,g_\infty)$ a Killing field $K$ generating the isometric $\mathbb R$-action. These fields agree up to sign on overlaps, so their lengths define a positive function $\mathsf{f}$ on $S$ with $\mathsf{f}(q)=1$. The connection orthogonal to the orbits gives a curvature two-form $\mathsf F$ on $S$, defined up to sign on overlaps. Replacing the local generator $K$ by $-K$ changes the connection one-form by a sign and hence changes $\mathsf F$ by the same sign. A choice of orientation on $S$, together with the fixed orientation of $M$, determines the signs of the local generators $K$ consistently on overlaps, so the local curvature forms define a global two-form $\mathsf{F}$ on $S$ in this case. On each local noncollapsed cover, write $\alpha_K=K^\flat/|K|_{g_\infty}^2$ for the connection one-form. Let $\mu$ be the measure $\mathsf{f}\dd V_{g_X}$ on $S$, extended by zero at $o$.

Let $\Omega\subset X$ be a relatively compact open neighborhood of $o$ with smooth boundary $\Sigma=\partial\Omega\subset S$. The orientation of $M$ lifts to each $\widetilde U_i$ and passes under smooth convergence to the limiting cover $\widetilde U_\infty$. In each chart along $\Sigma$, choose a local orientation of $S$ and choose the sign of $K$ so that $K$ followed by the horizontal lift of a positive frame on $S$ gives the orientation of $\widetilde U_\infty$. Reversing the local orientation of $S$ then reverses both $\mathsf{F}$ and the boundary orientation induced on $\Sigma$ by the outward normal. Thus the flux $\int_\Sigma\mathsf{F}$ is well defined.

\begin{proposition}\label{part i:prop:three-dimensional-rankone}
The space $(S,g_X)$ is a smooth three-dimensional Riemannian orbifold without boundary, and its intrinsic metric completion is $(X,d_X)$. On each local noncollapsed cover,
\begin{equation}\label{part i:eq:three-dimensional-local-lift}
    g_\infty=g_X+\mathsf{f}^2\alpha_K^2,\qquad \dd\alpha_K=\mathsf{F},
\end{equation}
and for every $j\geq0$,
\begin{equation}\label{part i:eq:three-dimensional-annular-bounds}
    |\nabla^j\Rm_{g_\infty}|\leq C_jr_X^{-2-j},\qquad |\nabla K|\leq C\mathsf{f}/r_X.
\end{equation}
The normalized limit measure is a positive constant multiple of $\mu$, and $(X,d_X,\mu)$ is $\RCD(0,4)$. For such $\Sigma$ as above,
\begin{equation}\label{part i:eq:three-dimensional-enclosing-flux}
    \int_\Sigma\mathsf{F}=0.
\end{equation}
\end{proposition}

\begin{proof}
To show that $S$ has no boundary, it suffices to exclude reflections in the local orbifold groups of $S$. By Proposition \ref{part i:prop:three-dimensional-circle-actions}, the annular identifications preserve the local orbifold groups, so we may work in a circle chart on the end of $M$. Suppose a deck transformation induces a reflection on the base. Over any point fixed by the reflection, it maps the circle fiber to itself. Since it preserves the orientation lifted from $M$ and reverses the orientation of the base, it reverses the orientation of that circle. Every orientation-reversing diffeomorphism of a circle has a fixed point, contradicting the freeness of the deck action. Thus $(S,g_X)$ has no boundary.

By Lemma \ref{part i:lem:three-dimensional-annular}, a minimizing geodesic through $o$ can be modified to avoid $o$ at an additional length of at most $Cs$, by joining its two points at radius $s$ within the punctured annulus. Letting $s$ tend to zero shows that the intrinsic distance on $S$ agrees with the restriction of $d_X$. Since $S$ is dense in $X$, its completion is $(X,d_X)$.

On each limiting cover, the orthogonal complement of $K$ carries the quotient metric $g_X$. Since $\alpha_K(K)=1$ and $|K|=\mathsf{f}$, the orthogonal decomposition gives \eqref{part i:eq:three-dimensional-local-lift}, with $\dd\alpha_K=\mathsf{F}$ by the definition of the connection curvature. The curvature derivative estimates of Lemma \ref{part i:lem:prelim-derivatives} pass to the smooth limit on the covers. Applying \eqref{part i:eq:three-dimensional-jet-value} to the normalized generators and passing to the limit gives $|\nabla K|\leq C\mathsf{f}/r_X$. This proves \eqref{part i:eq:three-dimensional-annular-bounds}.

By Fukaya \cite[Section 2]{FukayaCollapsingII}, the normalized limit measure is a positive constant multiple of $\mu=\mathsf{f}\dd V_{g_X}$. Stability under pointed measured Gromov--Hausdorff convergence then gives the $\RCD(0,4)$ assertion.

Finally, let $\mathsf{F}_B$ denote the curvature on the quotient end $B$ with respect to local primitive period-one generators. As with $\mathsf{F}$, it is defined up to sign on overlaps, and its flux through a boundary is well defined. Fix a smooth inner boundary $\Sigma_*$ enclosing the compact core of $B$. Since $\Sigma=\partial\Omega$ encloses $o$, its image $\Sigma_i$ under the annular identification encloses the compact core for all sufficiently large $i$. Thus $\Sigma_*$ and $\Sigma_i$ bound a compact region in $B$, and Stokes' theorem gives $\int_{\Sigma_i}\mathsf{F}_B=\int_{\Sigma_*}\mathsf{F}_B=Q$, independent of $i$. This boundary integrals idea was used in \cite{DonaldsonSun2014} for the study of local singularities.

Let $Z_i$ be a local primitive period-one generator. Replacing $Z_i$ by $K_i=Z_i/\eps_i$ multiplies the connection one-form and its curvature by $\eps_i$. Under the annular identifications, these normalized curvature forms converge smoothly to $\mathsf{F}$ along $\Sigma$. Since $\eps_i\to0$ by \eqref{part i:eq:three-dimensional-rankone-lattice}, we obtain
$$
    \int_\Sigma\mathsf{F}
    =\lim_{i\to\infty}\eps_i\int_{\Sigma_i}\mathsf{F}_B
    =\lim_{i\to\infty}\eps_i Q=0.
$$
\end{proof}

By compactness of $\mathcal C(M)$, for each $X$, the annulus $\{1\leq r_X\leq 2\}$ has uniformly bounded geometry. After scaling, for an asymptotic cone $(X,o)$, this indicates that each annulus $\{R\leq r_X\leq 2R\}$ with the rescaled metric $R^{-2}g_X$ has uniformly bounded geometry. We claim that there are constants $c,C>0$ and $A>1$ such that for every $x\in X$, $s>0$, and every Lipschitz function $w$ on $B_{As}(x)$,
$$
    cs^3\leq\Vol_{g_X}B_s(x)\leq Cs^3,\qquad
    \int_{B_s(x)}|w-w_{B_s(x)}|^2\dd V_{g_X}
    \leq Cs^2\int_{B_{As}(x)}|\dd w|^2\dd V_{g_X},
$$
where $w_{B_s(x)}$ is the mean with respect to $\dd V_{g_X}$.

First take $x=o$. Put $s_j=2^{-j}s$ and $D_j=\{s_j/2<r_X\leq s_j\}$ for $j\geq0$. Each $D_j$ has volume comparable to $s_j^3$, so summing gives the volume bounds for $B_s(o)$. Let $m_j$ be the mean of $w$ on $D_j$. By bounded geometry and the path estimate of Lemma \ref{part i:lem:three-dimensional-annular}, we have Poincar\'e inequality on $D_j\cup D_{j+1}$ for $w$ with energy taken on a fixed enlargement. Put $E=\int_{B_{Ls}(o)}|\dd w|^2\dd V_{g_X}$, where $L>1$ is large enough to contain all these enlargements. Comparing $m_j$ and $m_{j+1}$ with the mean on $D_j\cup D_{j+1}$ gives
$$
    \int_{D_j}|w-m_j|^2\dd V_{g_X}\leq Cs_j^2E,\qquad
    |m_{j+1}-m_j|^2\leq Cs_j^{-1}E.
$$
Hence $|m_j-m_0|\leq CE^{1/2}\sum_{k<j}s_k^{-1/2}\leq Cs_j^{-1/2}E^{1/2}$, and therefore
$$
    \int_{D_j}|w-m_0|^2\dd V_{g_X}
    =\int_{D_j}|w-m_j|^2\dd V_{g_X}+\Vol_{g_X}(D_j)|m_j-m_0|^2
    \leq Cs_j^2E.
$$
Since $\sum_{j\geq0}s_j^2=4s^2/3$, summing over $j$ gives the desired inequality on $B_s(o)$. Replacing $m_0$ by the ball mean only decreases the left-hand side.

For $x\neq o$ and $s$ sufficiently small compared with $r_X(x)$, the volume bounds and the Poincar\'e inequality on $B_s(x)$ follow from the uniformly bounded geometry of the rescaled annuli. Otherwise $B_s(x)$ lies in a ball of comparable radius centered at $o$. Using the mean on that larger ball gives the Poincar\'e inequality on $B_s(x)$ after increasing $A$, and the volume upper bound follows from the same inclusion. For the lower bound, $B_s(x)$ contains $B_{s/2}(o)$ if $r_X(x)\leq s/2$ and contains a ball of radius comparable to $s$ in an orbifold chart about $x$ otherwise.

For the metric \eqref{part i:eq:three-dimensional-local-lift}, the horizontal and vertical components of the Ricci-flat equation give
\begin{align}
    (\Ric_{g_X})_{ab}
    &=\mathsf{f}^{-1}\Hess_{ab}\mathsf{f}
      +\tfrac12\mathsf{f}^2\mathsf{F}_{ac}\mathsf{F}_b{}^c,
      \label{part i:eq:three-dimensional-ric}\\
    \Delta_{g_X}\mathsf{f}
    &=\tfrac12\mathsf{f}^3|\mathsf{F}|^2.
      \label{part i:eq:three-dimensional-lapse}
\end{align}
Here $|\mathsf{F}|^2=\tfrac12\mathsf{F}_{ab}\mathsf{F}^{ab}$. For either local choice of sign of $\mathsf{F}$, the mixed component gives $\dd_{g_X}^*(\mathsf{f}^3\mathsf{F})=0$. Since $\dd\mu=\mathsf{f}\dd V_{g_X}$ on $S$, the weighted Laplacian is $L=\Delta_{g_X}+\langle\nabla\log\mathsf{f},\nabla\cdot\rangle$. Writing $(\mathsf{F}\cdot\mathsf{F})_{ab}=\mathsf{F}_{ac}\mathsf{F}_b{}^c$, we obtain from \eqref{part i:eq:three-dimensional-ric}
\begin{equation}\label{part i:eq:three-dimensional-be-infty}
    \Ric_{\mu,\infty}
    =\Ric_{g_X}-\Hess\log\mathsf{f}
    =\dd\log\mathsf{f}\otimes\dd\log\mathsf{f}
     +\tfrac12\mathsf{f}^2\mathsf{F}\cdot\mathsf{F}\geq0.
\end{equation}

\begin{proposition}\label{part i:prop:three-dimensional-lapse}
The function $\mathsf{f}$ extends continuously to $o$ with a finite value $\mathsf{f}(o)\geq0$.
\end{proposition}

\begin{proof}
We first bound the growth of $\mathsf{f}$ near $o$. Let $\gamma$ be a unit-speed minimizing geodesic from $o$ to a fixed non-orbifold point of $S$, and write $u(s)=\log\mathsf{f}(\gamma(s))$. By \eqref{part i:eq:three-dimensional-ric}, we have $\Ric_{g_X}(\dot\gamma,\dot\gamma)\geq u''+(u')^2$. Applying the second variation inequality in the two normal directions along $\gamma$ gives
$$
    \int\phi^2\bigl(u''+(u')^2\bigr)\dd s
    \leq 2\int(\phi')^2\dd s
$$
for every $\phi$ compactly supported in the interior of the segment. Integrating by parts gives
\begin{equation}\label{part i:eq:three-dimensional-index-square}
    \int(\phi u'-\phi')^2\dd s\leq3\int(\phi')^2\dd s.
\end{equation}

We then fix $s_0>0$ with $2s_0$ less than the length of $\gamma$. For $0<t<s_0/2$, take $\phi=\sqrt{s}$ on $[2t,s_0]$ and extend it linearly to zero at $t$ and $2s_0$. The two intervals where $\phi$ is extended contribute a bounded amount to $\int(\phi')^2\dd s$, uniformly in $t$. Thus, with $T=\log(s_0/(2t))$, \eqref{part i:eq:three-dimensional-index-square} gives
$$
    \int_{2t}^{s_0}\left(su'-\tfrac12\right)^2\frac{\dd s}{s}
    \leq \tfrac34 T+C.
$$
By Cauchy--Schwarz,
$$
    u(2t)-u(s_0)
    \leq -\tfrac12 T+\sqrt{T(\tfrac34 T+C)}
    \leq \tfrac{\sqrt{3}-1}{2}T+C.
$$
Since $\mathsf{f}=|K|$, estimate \eqref{part i:eq:three-dimensional-annular-bounds} gives $|\dd\log\mathsf{f}|\leq C/r_X$. For any $x$ with $r_X(x)=s$, Lemma \ref{part i:lem:three-dimensional-annular} joins $x$ to $\gamma(s)$ by a path of length at most $Cs$ along which $r_X$ is comparable to $s$. Hence $\log\mathsf{f}(x)$ differs from $u(s)$ by at most a constant. We conclude that near $o$,
\begin{equation}\label{part i:eq:three-dimensional-prebound}
    \mathsf{f}\leq Cr_X^{-\beta},
    \qquad \beta=\tfrac{\sqrt{3}-1}{2}<1.
\end{equation}

Choose a relatively compact neighborhood $D$ of $o$ with smooth boundary in $S$. Let $G$ be the Dirichlet Green kernel on $D$ associated with the energy $\int_{D\setminus\{o\}}|\dd v|^2\dd V_{g_X}$. Thus, for each $x\in D$, the function $G(x,\cdot)$ vanishes on $\partial D$ and satisfies $-\Delta_{g_X}G(x,\cdot)=\delta_x$ in the weak sense. The volume and Poincar\'e estimates above hold also on balls centered at $o$, so the pole may be taken at $o$. Integrating the heat kernel bounds of \cite{Sturm} gives $G(x,y)\leq C/d_X(x,y)$ for distinct $x,y\in D$ and $G(x,y)\geq c/d_X(x,y)$ when both points lie in a smaller neighborhood of $o$. In particular, \eqref{part i:eq:three-dimensional-prebound} gives $\mathsf{f}(x)/G(o,x)\leq Cr_X(x)^{1-\beta}\to0$ as $x\to o$. Set $M_0=\max_{\partial D}\mathsf{f}$. For every $\delta>0$, the harmonic function $M_0+\delta G(o,\cdot)$ bounds $\mathsf{f}$ from above on $\partial D$ and on every sufficiently small sphere about $o$. Since $\Delta_{g_X}\mathsf{f}\geq0$ by \eqref{part i:eq:three-dimensional-lapse}, the maximum principle gives the same bound throughout $D\setminus\{o\}$. Letting $\delta\to0$ gives $\mathsf{f}\leq M_0$.

Put $h=\Delta_{g_X}\mathsf{f}$. Since $K^\flat=\mathsf{f}^2\alpha_K$, restricting $\dd K^\flat$ to horizontal vectors gives $\mathsf{f}^2\mathsf{F}$. Hence $\mathsf{f}^2|\mathsf{F}|\leq C|\nabla K|$. By \eqref{part i:eq:three-dimensional-lapse}, \eqref{part i:eq:three-dimensional-annular-bounds}, and the boundedness of $\mathsf{f}$, we have
$$
    0\leq h\leq Cr_X^{-2},
    \qquad |\dd\mathsf{f}|\leq C/r_X.
$$
The volume bound gives $h\in L^1(D)$ and $\dd\mathsf{f}\in L^2(D)$. For $h=\Delta_{g_X}\mathsf{f}$, a cutoff on $B_{2t}(o)\setminus B_t(o)$ with gradient bounded by $C/t$ introduces an error bounded by $Ct^{-2}\Vol_{g_X}B_{2t}(o)\leq Ct$ for each fixed test function. Thus $\Delta_{g_X}\mathsf{f}=h$ holds weakly across $o$. Let $H$ be the harmonic function on $D$ with boundary values $\mathsf{f}$. Green's representation gives, for $x\in D\setminus\{o\}$,
\begin{equation}\label{part i:eq:three-dimensional-potential}
    \mathsf{f}(x)=H(x)-\int_D G(x,y)h(y)\dd V_{g_X}(y).
\end{equation}
The integral is nonnegative and bounded above by $M_0$. Since $G$ is continuous off the diagonal, Fatou's lemma as $x\to o$ gives $\int_D G(o,y)h(y)\dd V_{g_X}(y)\leq M_0$. The lower bound for $G(o,y)$ near $o$ therefore gives
\begin{equation}\label{part i:eq:three-dimensional-q-integrable}
    \int_D\frac{h(y)}{r_X(y)}\dd V_{g_X}(y)<\infty.
\end{equation}

It remains to show that the integral in \eqref{part i:eq:three-dimensional-potential} converges to its value at $o$. Put $s=r_X(x)$ and fix $0<\delta<1/2$. On $B_{\delta s}(x)$ we have $h\leq Cs^{-2}$, so the Green kernel upper bound and the volume bound give
$$
    \int_{B_{\delta s}(x)}G(x,y)h(y)\dd V_{g_X}(y)
    \leq Cs^{-2}\int_{B_{\delta s}(x)}\frac{\dd V_{g_X}(y)}{d_X(x,y)}
    \leq C\delta^2.
$$
Outside $B_{\delta s}(x)$, the triangle inequality gives $r_X(y)\leq s+d_X(x,y)\leq(1+\delta^{-1})d_X(x,y)$. Thus the integrand there is bounded by $C(1+\delta^{-1})h(y)/r_X(y)$, which is integrable by \eqref{part i:eq:three-dimensional-q-integrable}. For each fixed $y\neq o$, we have $G(x,y)\to G(o,y)$ as $x\to o$. Dominated convergence on the complement of $B_{\delta s}(x)$, followed by $\delta\to0$, proves continuity of the integral at $o$. Since $H$ is continuous at $o$, \eqref{part i:eq:three-dimensional-potential} gives a finite limit for $\mathsf{f}$ there. This limit is nonnegative because $\mathsf{f}>0$ on $S$.
\end{proof}

\subsection{The line bundle over the punctured limit}\label{part i:subsec:three-dimensional-periods}

We show that the Ricci-flat metrics on the local noncollapsed covers can be realized on a real line bundle over $S$. In a local fiber coordinate $t$, the generator $\partial_t$ has length $\mathsf{f}$ and the connection has curvature $\mathsf{F}$. Reversing the local orientation of $S$ changes $t$ to $-t$. Thus the identification of $t$ with $t+P$ makes sense on every fiber for each $P>0$. We use volume comparison on the resulting circle bundles to prove that $\mathsf{f}(o)>0$ and that $\mathsf{f}$ grows sublinearly at infinity.

Let $\varpi:\widetilde S\to S$ be the orientation double cover, and let $\tau$ be the involution that reverses the choice of local orientation. If $S$ is orientable, then we simply let $\widetilde S$ consist of two copies of $S$ exchanged by $\tau$. On $\widetilde S$, the chosen orientation fixes the sign of the local generator $K$, so the local curvature forms define a closed two-form $\widetilde{\mathsf{F}}$ satisfying $\tau^*\widetilde{\mathsf{F}}=-\widetilde{\mathsf{F}}$. To construct the connection on the line bundle over $S$, we first show that $\widetilde{\mathsf{F}}$ is exact.

\begin{lemma}\label{part i:lem:three-dimensional-hc}
The map $H_c^1(S;\R)\to H^1(S;\R)$ is zero. If $\chi$ is a smooth function equal to one near $o$ and zero near infinity, then $[\dd\chi]$ generates $H_c^1(S;\R)\simeq\R$.
\end{lemma}

\begin{proof}
Let $\alpha$ be a compactly supported smooth closed one-form on $S$. In $L^2(\mu)$, project $\alpha$ onto the closure of the differentials of functions in $C_c^\infty(S)$. The projection is $\dd\varphi$ for a single function $\varphi\in W^{1,2}_{\mathrm{loc}}(X,\mu)$. Indeed, choose functions $u_j$ whose differentials converge to the projection, extend them by zero at $o$, and subtract their means on a fixed annulus. The Poincar\'e inequality for $(X,d_X,\mu)$ makes the normalized functions Cauchy in $L^2(B_R(o),\mu)$ on every ball containing this annulus.

The form $\eta=\alpha-\dd\varphi$ is closed and, by orthogonality, coclosed with respect to $\mu$. It is therefore smooth in the orbifold charts of $S$. Near $o$ we have $\eta=-\dd\varphi$ and $L\varphi=0$. By Proposition \ref{part i:prop:three-dimensional-lapse}, $\mathsf{f}$ is bounded near $o$, so $\mu(B_{2s}(o))\leq Cs^3$. A cutoff equal to zero on $B_s(o)$ and one outside $B_{2s}(o)$, with gradient bounded by $C/s$, has Dirichlet integral at most $Cs$. Testing with these cutoffs and using $\dd\varphi\in L^2_{\mathrm{loc}}(X,\mu)$ extends the weak equation $L\varphi=0$ across $o$. Local Lipschitz regularity for harmonic functions on $(X,d_X,\mu)$ then bounds $|\eta|$ near $o$.

The weighted Bochner formula and \eqref{part i:eq:three-dimensional-be-infty} give, for every compactly supported cutoff $\psi$ in $S$,
$$
    \int_S\psi^2|\nabla\eta|^2\dd\mu\leq C\int_S|\dd\psi|^2|\eta|^2\dd\mu.
$$
Use the preceding cutoff near $o$ and a cutoff at infinity with gradient bounded by $C/R$ on $B_{2R}(o)\setminus B_R(o)$. The right-hand side is at most $Cs+CR^{-2}\|\eta\|_{L^2(\mu)}^2$. Letting $s\to0$ and $R\to\infty$ gives $\nabla\eta=0$. Since $S$ is connected and has infinite $\mu$-measure, a parallel form in $L^2(\mu)$ vanishes. Thus $\alpha=\dd\varphi$ on $S$. Finally, $S$ has two ends. A primitive of $\alpha$ is constant near each end, and subtracting a constant and a multiple of $\chi$ makes it compactly supported. This proves the second assertion, since $\chi$ takes different values at the two ends.
\end{proof}

\begin{corollary}\label{part i:cor:three-dimensional-exact}
There is a smooth one-form $\mathsf{A}$ on $\widetilde S$ such that $\dd\mathsf{A}=\widetilde{\mathsf{F}}$ and $\tau^*\mathsf{A}=-\mathsf{A}$.
\end{corollary}

\begin{proof}
Let $\beta$ be a compactly supported closed one-form on $\widetilde S$. Since $\tau$ reverses orientation and $\tau^*\widetilde{\mathsf{F}}=-\widetilde{\mathsf{F}}$, averaging $\beta$ with $\tau^*\beta$ preserves its pairing with $\widetilde{\mathsf{F}}$. The average descends to $S$, where its class is $c[\dd\chi]$ by Lemma \ref{part i:lem:three-dimensional-hc}. Taking $\chi$ to decrease from one to zero across $\Sigma=\partial\Omega$, Stokes' theorem and \eqref{part i:eq:three-dimensional-enclosing-flux} give
$$
    \int_{\widetilde S}\beta\wedge\widetilde{\mathsf{F}}
    =-c\int_{\varpi^{-1}(\Sigma)}\widetilde{\mathsf{F}}
    =-2c\int_\Sigma\mathsf{F}=0.
$$
Hence $\widetilde{\mathsf{F}}$ is exact by Poincar\'e duality. For any primitive $\mathsf{A}_0$, the form $\mathsf{A}=(\mathsf{A}_0-\tau^*\mathsf{A}_0)/2$ has the required properties.
\end{proof}

Consider the trivial real line bundle $\widetilde S\times\R$. On $\widetilde S\times\R$, the involution $(y,t)\mapsto(\tau y,-t)$ sends $\dd t+\mathsf{A}$ to $-(\dd t+\mathsf{A})$. Hence the metric $\varpi^*g_X+\mathsf{f}^2(\dd t+\mathsf{A})^2$ descends to the resulting real line bundle over $S$. To compare it with \eqref{part i:eq:three-dimensional-local-lift}, choose an orientation on a simply connected covering chart and write $\alpha_K=\dd t+\mathsf{A}_{\mathrm{loc}}$. Since $\dd\mathsf{A}_{\mathrm{loc}}=\dd\mathsf{A}$ on this chart, we have $\mathsf{A}_{\mathrm{loc}}-\mathsf{A}=\dd u$ for some function $u$. Thus $\alpha_K=\dd(t+u)+\mathsf{A}$, and the change of fiber coordinate identifies the two metrics.

For $P>0$, taking $t$ modulo $P$ gives the circle bundle $\pi:N_P^\circ\to S$ and the Ricci-flat metric
\begin{equation}\label{part i:eq:three-dimensional-gp}
    N_P^\circ=\bigl(\widetilde S\times(\R/P\Z)\bigr)\big/\bigl((y,t)\sim(\tau y,-t)\bigr),\qquad
    g_P=g_X+\mathsf{f}^2(\dd t+\mathsf{A})^2.
\end{equation}
The projection is given by $\pi([y,t])=\varpi(y)$, and the circle over a non-orbifold point $x$ has length $P\mathsf{f}(x)$. Let $N_P$ be the metric completion of $N_P^\circ$ and set $S_P=N_P\setminus N_P^\circ$. Write $m_P$ for the Riemannian orbifold volume of $g_P$, extended by zero on $S_P$. Since $\pi$ is $1$-Lipschitz, it extends to a map $\pi:N_P\to X$. We say that $S_P$ has zero $W^{1,2}$ capacity if, for every $\epsilon>0$, there is a compactly supported Lipschitz function $\chi$ on $N_P$ that equals one on a neighborhood of $S_P$ and satisfies $\int_{N_P}(\chi^2+|\nabla\chi|^2)\dd m_P<\epsilon$.

\begin{lemma}\label{part i:lem:three-dimensional-completion-geometry}
The space $N_P$ is a proper length space. The fiber $S_P=\pi^{-1}(o)$ is compact, has diameter at most $P\mathsf{f}(o)$, and has zero $W^{1,2}$ capacity. For $q\in N_P$ and every Borel set $E\subset X$,
\begin{equation}\label{part i:eq:three-dimensional-coarea-lift}
    \dist(q,S_P)=r_X(\pi q),\qquad m_P(\pi^{-1}(E))=P\mu(E).
\end{equation}
\end{lemma}

\begin{proof}
A Cauchy sequence whose projections converge in $S$ already converges in $N_P^\circ$. Thus for the added points we have $S_P=\pi^{-1}(o)$. For $q\in N_P^\circ$, one can horizontally lift a minimizing geodesic from $\pi(q)$ towards $o$. The lift has length $r_X(\pi(q))$ and converges to a point of $S_P$. Since $\pi$ is $1$-Lipschitz, this gives $\dist(q,S_P)=r_X(\pi(q))$.

For small $s>0$, choose a non-orbifold point $x_s$ with $s<r_X(x_s)<2s$. By Lemma \ref{part i:lem:three-dimensional-annular} at successive dyadic scales, every point of $B_s(o)\setminus\{o\}$ can be joined to $x_s$ in $S$ by a path of length at most $Cs$. Lifting these paths and taking limits shows that $\pi^{-1}(B_s(o))$ lies within distance $Cs$ of the circle over $x_s$.  In particular, $S_P$ lies within distance $Cs$ of the circle over $x_s$. Given $\eps>0$, choose $s$ so that $Cs<\eps/2$. Finitely many balls of radius $\eps/2$ cover this circle, and the balls with the same centres and radius $\eps$ cover $S_P$. Since $S_P$ is closed in the complete space $N_P$, it is compact. Moreover, $\diam S_P\leq 2Cs+P\mathsf{f}(x_s)$, which gives $\diam S_P\leq P\mathsf{f}(o)$ as $s\to0$. Since the circle bundle is proper over compact subsets of $S$, the distance identity and compactness of $S_P$ give compactness of $\pi^{-1}(\overline B_R(o))$ for every $R>0$. Thus $N_P$ is proper, and it is a length space by completion.

Integrating $\mathsf{f}\dd t\dd V_{g_X}$ along the fibers gives $m_P(\pi^{-1}(E))=P\mu(E)$. By the distance identity, the $2s$-neighborhood of $S_P$ has measure $P\mu(B_{2s}(o))\leq C_Ps^3$. A cutoff equal to one within distance $s$ of $S_P$, zero beyond distance $2s$, and linear in between therefore has squared $W^{1,2}$ norm at most $C_P(s^3+s)$. This proves the capacity assertion.
\end{proof}

To apply Bishop--Gromov comparison we need a Ricci lower bound on the completion, including the fiber over $o$.

\begin{proposition}\label{part i:prop:three-dimensional-lift-rcd}
For every $P>0$, $(N_P,d_{g_P},m_P)$ is an $\RCD(0,4)$ space.
\end{proposition}

\begin{proof}
Let $H_t$ denote the heat flow on $(N_P,m_P)$. We apply the criterion of Honda--Sun \cite[Corollary 5.3]{HondaSun}. Since $g_P$ is Ricci-flat on $N_P^\circ$, it suffices to check that $N_P$ is a four-dimensional almost smooth space with the Sobolev-to-Lipschitz property, that $m_P(B_R(q))\leq C\exp(CR^2)$ for some $q\in N_P$, and that $|\nabla H_t h|$ is bounded on $N_P$ for $0<t\leq1$ and for $h$ in a dense subset of $L^2(N_P,m_P)$.

Since $N_P^\circ$ is a four-dimensional Riemannian orbifold without boundary, it is locally almost smooth. By Lemma \ref{part i:lem:three-dimensional-completion-geometry}, the added fiber $S_P$ has zero $W^{1,2}$ capacity, so $N_P$ is almost smooth. A Sobolev function with weak gradient bounded by one has a locally $1$-Lipschitz representative in local orbifold charts. Integrating along paths in $N_P^\circ$ and extending to its metric completion gives a $1$-Lipschitz representative on $N_P$. For the volume bound, fix $q\in S_P$. Since $\pi$ is $1$-Lipschitz, \eqref{part i:eq:three-dimensional-coarea-lift} and Bishop--Gromov comparison on  $(X,d_X,\mu)$ give for $R\geq1$
$$
    m_P(B_R(q))\leq P\mu(B_R(o))\leq P\mu(B_1(o))R^4.
$$

It remains to bound the gradient of the heat flow near $S_P$. Take $h$ smooth and compactly supported in the smooth part of $N_P^\circ$. Such functions are dense in $L^2(N_P,m_P)$. Put $u(t)=H_t h$ and write $r_X$ also for its pullback by $\pi$. Applying the maximum principle for the heat flow to $h$ and to $\Delta h$, and using $\Delta u(t)=H_t\Delta h$, we obtain
$$
    \|u(t)\|_\infty\leq\|h\|_\infty,\qquad
    \|\Delta u(t)\|_\infty\leq\|\Delta h\|_\infty.
$$
On the local noncollapsed covers, the interior gradient estimate for the Poisson equation at scale $s$ gives $|\nabla u(t)|\leq C(s^{-1}\|u(t)\|_\infty+s\|\Delta u(t)\|_\infty)$. Taking $s$ comparable to $\min\{r_X,1\}$ gives
$$
    |\nabla u(t)|\leq C_h\max\{r_X^{-1},1\}
$$
uniformly for $0<t\leq1$.

To improve this estimate near $S_P$, put $b=1+|\nabla u|^2$ and $w=b^{3/8}$. On the Ricci-flat covering charts, the parabolic Bochner formula gives
$$
    (\partial_t-\Delta)w
    =-\frac34 b^{-5/8}\left(|\Hess u|^2-\frac{5}{4b}|(\Hess u)(\nabla u,\cdot)|^2\right).
$$
In dimension four, each eigenvalue $\lambda$ of $\Hess u$ equals $\Delta u$ minus the sum of the other three eigenvalues. Cauchy--Schwarz therefore gives $\lambda^2\leq4(|\Delta u|^2+|\Hess u|^2-\lambda^2)$. Thus, for every unit vector $e$,
$$
    |(\Hess u)(e,\cdot)|^2\leq\frac45\left(|\Hess u|^2+|\Delta u|^2\right).
$$
Since $|\nabla u|^2\leq b$, substitution in the Bochner formula gives $(\partial_t-\Delta)w\leq\frac34 b^{-5/8}|\Delta u|^2\leq C_h$ on $N_P^\circ$. We then choose a larger $C_h$ so that $w(0)\leq C_h$ on $N_P^\circ$ and $w(t)\leq C_h$ on $\{r_X\geq1\}$ for $0<t\leq1$. Then $v=(w-C_h(1+t))_+$ is supported in a fixed compact neighborhood of $S_P$ and satisfies $\partial_t v\leq\Delta_{g_P}v$ weakly on $N_P^\circ$. For small $s>0$, choose a smooth cutoff $0\leq\chi_s\leq1$ on the base that vanishes on $\{r_X\leq s\}$ and equals one on $\{r_X\geq2s\}$. Bounded geometry on the rescaled base annuli allows us to choose $|\nabla\chi_s|\leq C/s$ and $|\Hess\chi_s|\leq C/s^2$. For its lift to $N_P^\circ$, we have $\Delta_{g_P}\chi_s=L\chi_s$. Since $|\nabla\log\mathsf{f}|\leq C/r_X$ by \eqref{part i:eq:three-dimensional-annular-bounds}, it follows that $|\Delta_{g_P}\chi_s|\leq C/s^2$.

As $t\to0$, we have $H_t h\to h$ in $W^{1,2}$. Since $a\mapsto(1+a^2)^{3/8}$ is Lipschitz on $[0,\infty)$ and $w(0)\leq C_h$, it follows that $v(t)\to0$ in $L^1$ on its fixed compact support. We may therefore test the inequality for $v$ against $\chi_s$ and integrate from $0$ to $T$. On $\{s<r_X<2s\}$ the preliminary gradient estimate gives $v\leq C_hs^{-3/4}$, and Lemma \ref{part i:lem:three-dimensional-completion-geometry} bounds the measure of this annulus by $C_Ps^3$. Thus, for $0<T\leq1$,
$$
    \int_{N_P}\chi_s v(T)\dd m_P
    \leq \int_0^T\int_{N_P}v\,\Delta_{g_P}\chi_s\dd m_P\dd t
    \leq C_{P,h}T s^{1/4}.
$$
Letting $s\to0$ gives $v(T)=0$ almost everywhere. Hence $|\nabla H_T h|$ is bounded for every $0<T\leq1$, and \cite{HondaSun} gives $\RCD(0,4)$ on $N_P$.
\end{proof}

\begin{proposition}\label{part i:prop:three-dimensional-positive-and-avr}
We have $\mathsf{f}(o)>0$ and
\begin{equation}\label{part i:eq:three-dimensional-zero-avr}
    \lim_{R\to\infty}\frac{\mu(B_R(o))}{R^4}=0,\qquad
    \lim_{r_X\to\infty}\frac{\mathsf{f}}{r_X}=0.
\end{equation}
\end{proposition}

\begin{proof}
At each non-orbifold point of $N_P^\circ$, the volume density of $m_P$ is Euclidean. By Proposition \ref{part i:prop:three-dimensional-lift-rcd}, Bishop--Gromov comparison gives $m_P(B_s(q))\leq\omega_4s^4$ at such points and hence at every $q\in N_P$ by approximation. Fix $q_P\in S_P$. By Lemma \ref{part i:lem:three-dimensional-completion-geometry}, $\pi^{-1}(B_R(o))\subset B_{R+P\mathsf{f}(o)}(q_P)$, so
$$
    P\mu(B_R(o))\leq\omega_4(R+P\mathsf{f}(o))^4.
$$
If $\mathsf{f}(o)=0$, taking $R=1$ and letting $P\to\infty$ contradicts $\mu(B_1(o))>0$. Dividing by $PR^4$ and letting $R\to\infty$ gives $\limsup_{R\to\infty}\mu(B_R(o))/R^4\leq\omega_4/P$. Since $P>0$ is arbitrary, so the first limit follows.

Fix $x\in S$ with $r_X(x)=R$. Integrating $|\dd\log\mathsf{f}|\leq C/r_X$ from \eqref{part i:eq:three-dimensional-annular-bounds} along the paths of Lemma \ref{part i:lem:three-dimensional-annular} gives $\mathsf{f}\geq c\mathsf{f}(x)$ on $\{R\leq r_X<2R\}$. This annulus has $g_X$-volume at least $cR^3$, so $cR^3\mathsf{f}(x)\leq\mu(B_{2R}(o))=o(R^4)$. This proves the second limit.
\end{proof}

\subsection{Flatness of the punctured limit}\label{part i:subsec:three-dimensional-cw}

We prove flatness of $g_P$ using its Euler form, which is the integrand in the four-dimensional Chern--Gau{\ss}--Bonnet formula. The tangent lines to the circle fibers form a real line subbundle of $TN_P^\circ$, which we use in Lemma \ref{part i:lem:three-dimensional-cw} to construct a global three-form $\mathsf{T}$ where $\dd\mathsf{T}$ is the Euler form. By Stokes' theorem, it then suffices to show that the boundary terms near the fiber over $o$ and at infinity both vanish. To control the term near $o$, we first estimate $|\Rm_{g_\infty}|$ on the local noncollapsed covers. Note that away from $o$, $|\Rm_{g_\infty}|$ is the same as $|\Rm_{g_P}|$

\begin{proposition}\label{part i:prop:three-dimensional-subpower}
For every $\eta>0$ we have $|\Rm_{g_\infty}|=O(r_X^{-\eta})$ as $r_X\to0$. The local generators satisfy $|\nabla K|+|\nabla(K/\mathsf{f})|\leq C$ near $o$.
\end{proposition}

\begin{proof}
We first show that $r_X^2|\Rm_{g_\infty}|\to0$ as $r_X\to0$. Otherwise there are points $x_i\in S$ with $s_i=r_X(x_i)\to0$ and $s_i^2|\Rm_{g_\infty}|(x_i)\geq c>0$. Here the curvature norm descends to $S$ since the local actions are isometric. Rescale by $s_i^{-2}$ about $o$, so that $x_i$ lies at distance one. By the annular convergence of Section \ref{part i:subsec:three-dimensional-reduction}, applied to a diagonal sequence of rescalings of $M$, the four-dimensional metrics and the normalized generators $s_iK/\mathsf{f}(x_i)$ converge smoothly on local covers after passing to a subsequence. The lengths of these generators are $\mathsf{f}/\mathsf{f}(x_i)$, which converge to one on compact annuli by continuity of $\mathsf{f}$ and Proposition \ref{part i:prop:three-dimensional-positive-and-avr}. The limiting Killing field thus has constant length. By the Bochner formula on the Ricci-flat limit it is parallel, so the limit splits locally as a line times a Ricci-flat three-manifold. The latter is flat, contradicting the curvature lower bound at the rescaled points.

We then have the refined Kato inequality for the Weyl tensor of an Einstein four-manifold \cite{CalderbankGauduchonHerzlich}. Together with the Ricci-flat curvature equation it give
$$
    |\nabla\Rm_{g_\infty}|^2\geq\tfrac53\bigl|\nabla|\Rm_{g_\infty}|\bigr|^2,\qquad
    \tfrac12\Delta_{g_\infty}|\Rm_{g_\infty}|^2\geq|\nabla\Rm_{g_\infty}|^2-C|\Rm_{g_\infty}|^3.
$$
On functions constant along the orbits, $\Delta_{g_\infty}$ agrees with the weighted Laplacian $L$ on $S$, given by $Lu=\Delta_{g_X}u+\langle\nabla\log\mathsf{f},\nabla u\rangle_{g_X}$. Hence a computation gives
\begin{equation}\label{part i:eq:three-dimensional-kato-curv}
    \bigl(L+C|\Rm_{g_\infty}|\bigr)|\Rm_{g_\infty}|^{1/3}\geq0.
\end{equation}
At zeros of the curvature the inequality holds weakly by applying the same calculation to $(|\Rm_{g_\infty}|^2+\epsilon)^{1/6}$ and letting $\epsilon\to0$.

Since $\mathsf{f}(o)>0$, the measures $\mu=\mathsf{f}\dd V_{g_X}$ and $\dd V_{g_X}$ are comparable near $o$. The volume and Poincar\'e inequlities of Section \ref{part i:subsec:three-dimensional-reduction} therefore hold there for $\mu$. As in the proof of Proposition \ref{part i:prop:three-dimensional-lapse}, the Dirichlet Green kernel $G_D$ of $-L$ on a small neighborhood $D$ of $o$ satisfies $G_D(x,y)\leq C/d_X(x,y)$ on $D$, with the lower bound $G_D(x,y)\geq c/d_X(x,y)$ on a smaller neighborhood of $o$. For $0<p<1$, we put
$$
    \Phi_p(x)=1+\int_D G_D(x,y)r_X(y)^{-2-p}\dd\mu(y).
$$
We claim that
\begin{equation}\label{part i:eq:three-dimensional-barrier}
    c_pr_X^{-p}\leq\Phi_p\leq C_pr_X^{-p}\quad\text{near }o,\qquad -L\Phi_p=r_X^{-2-p}.
\end{equation}
The equation follows from the Green kernel identity, since $p<1$ and $r_X^{-2-p}$ is locally integrable. Put $s=r_X(x)$. On $B_{s/2}(o)$, $G_D(x,y)$ is comparable to $s^{-1}$, and the cubic volume bounds give $\int_{B_{s/2}(o)}r_X^{-2-p}\dd\mu$ comparable to $s^{1-p}$. Thus this ball contributes an amount comparable to $s^{-p}$, giving the lower bound. For the upper bound, the region $\{s/2\leq r_X(y)\leq2s\}$ contributes at most
$$
    C_ps^{-2-p}\int_{B_{3s}(x)}\frac{\dd\mu(y)}{d_X(x,y)}
    \leq C_ps^{-p}
$$
by the cubic volume bound. On each remaining annulus $\{a\leq r_X(y)<2a\}$ with $a\geq2s$, we have $d_X(x,y)\geq a/2$, so its contribution is at most $C_pa^{-p}$. Summing over $a=2^js$, $j\geq1$, proves the upper bound. Since $r_X^2|\Rm_{g_\infty}|\to0$, \eqref{part i:eq:three-dimensional-barrier} gives $(L+C|\Rm_{g_\infty}|)\Phi_p\leq0$ near $o$.

Fix $0<p<2/3<b<1$ and choose a punctured neighborhood on which both $\Phi_p$ and $\Phi_b$ satisfy this inequality. Choose $C_0$ so that $|\Rm_{g_\infty}|^{1/3}\leq C_0\Phi_p$ on the outer boundary. For each $\delta>0$, we have $|\Rm_{g_\infty}|^{1/3}\leq\delta\Phi_b$ on every sufficiently small sphere about $o$, since $|\Rm_{g_\infty}|^{1/3}=O(r_X^{-2/3})$ and $b>2/3$. Set $w=(|\Rm_{g_\infty}|^{1/3}-C_0\Phi_p-\delta\Phi_b)/\Phi_p$. By \eqref{part i:eq:three-dimensional-kato-curv} and the inequalities for $\Phi_p$ and $\Phi_b$, we have $(L+C|\Rm_{g_\infty}|)(\Phi_p w)\geq0$. Expanding by the product rule and dividing by $\Phi_p>0$ gives
$$
    Lw+2\langle\nabla\log\Phi_p,\nabla w\rangle
    +\frac{(L+C|\Rm_{g_\infty}|)\Phi_p}{\Phi_p}\,w\geq0.
$$
The coefficient of $w$ is nonpositive since $\Phi_p$ is a supersolution. As $w\leq0$ on both boundaries, the maximum principle gives $w\leq0$ throughout the annulus.  Letting the inner radius tend to zero and then letting $\delta$ tend to zero gives $|\Rm_{g_\infty}|=O(r_X^{-3p})$. We may then take $p$ arbitrarily small.

The Killing field identity gives $|\nabla^2K|\leq C|\Rm_{g_\infty}|\mathsf{f}$. Taking $\eta=1/2$ in the curvature estimate bounds $|\nabla^2K|$ by $Cs^{-1/2}$ wherever $r_X$ is comparable to $s$ near $o$. Along a horizontal lift of a path of Lemma \ref{part i:lem:three-dimensional-annular} at this scale, the values of $|\nabla K|$ at the endpoints differ by at most $Cs^{1/2}$. Summing from a fixed annulus towards $o$ over dyadic scales gives a uniform bound for $|\nabla K|$. Since $|\dd\mathsf{f}|\leq|\nabla K|$ and $\mathsf{f}(o)>0$, the same holds for $|\nabla(K/\mathsf{f})|$.
\end{proof}

We use the line tangent to the circle fibers to construct a transgression form $\mathsf{T}$ for the Euler form of $g_P$ and estimate its contribution on the inner and outer annuli. The following lemma is classical.

\begin{lemma}\label{part i:lem:three-dimensional-cw}
Let $(N,g)$ be an oriented Riemannian four-manifold or four-orbifold without boundary, and suppose that $TN$ contains a smooth line subbundle. Then the Euler form of $g$ has a global primitive $\mathsf{T}$ satisfying
\begin{align}
    \dd\mathsf{T}
    &=\frac{|\Rm_g|^2-4|\Ric_g|^2+\Scal_g^2}{32\pi^2}\dd V_g,\label{part i:eq:three-dimensional-euler-identity}\\
    |\mathsf{T}|
    &\leq C|\nabla V|\bigl(|\Rm_g|+|\nabla V|^2\bigr),\label{part i:eq:three-dimensional-t-bound}
\end{align}
where $V$ is any local unit section of the line subbundle.
\end{lemma}

\begin{proof}
Let $\nabla$ be the Levi-Civita connection of $g$. For a local unit section $V$ of the line subbundle, define a one-form $\Psi$ with values in the skew-adjoint endomorphisms of $TN$ by $\Psi(Y)=V\wedge\nabla_YV$, where $(u\wedge v)w=\langle v,w\rangle u-\langle u,w\rangle v$. Replacing $V$ by $-V$ leaves $\Psi$ unchanged, so $\Psi$ is globally defined. Since $\Psi_YV=-\nabla_YV$, the metric connection $\nabla+\Psi$ makes $V$ parallel. Its curvature therefore annihilates $V$, so its Euler form vanishes.

Let $\Omega_t$ be the curvature of $\nabla+t\Psi$ for $0\leq t\leq1$. Differentiating $\Psi$ gives
\begin{equation}\label{part i:eq:three-dimensional-ds}
    (\dd_\nabla\Psi)(Y,Z)=2\nabla_YV\wedge\nabla_ZV+V\wedge\Rm_g(Y,Z)V.
\end{equation}
It follows that
\begin{equation}\label{part i:eq:three-dimensional-omega-t}
    \Omega_t=\Omega_0+t\dd_\nabla\Psi+t^2\Psi\wedge\Psi,\qquad
    |\Omega_t|\leq C\bigl(|\Rm_g|+|\nabla V|^2\bigr).
\end{equation}
Let $\mathcal P$ be the polarized Euler polynomial, normalized so that $\mathcal P(\Omega_0,\Omega_0)$ is the Euler form in \eqref{part i:eq:three-dimensional-euler-identity}. The Bianchi identity gives $\frac{\dd}{\dd t}\mathcal P(\Omega_t,\Omega_t)=2\dd\mathcal P(\Psi,\Omega_t)$. Integrating in $t$ and using $\mathcal P(\Omega_1,\Omega_1)=0$, we obtain \eqref{part i:eq:three-dimensional-euler-identity} with
\begin{equation}\label{part i:eq:three-dimensional-t-explicit}
    \mathsf{T}=-2\int_0^1\mathcal P(\Psi,\Omega_t)\dd t.
\end{equation}
The estimate \eqref{part i:eq:three-dimensional-t-bound} follows from $|\Psi|\leq C|\nabla V|$ and \eqref{part i:eq:three-dimensional-omega-t}. On an oriented orbifold the same construction is invariant under the local chart groups, so $\mathsf{T}$ descends to $N$.
\end{proof}

\begin{theorem}\label{part i:thm:three-dimensional-flatness}
For every $P>0$, the metric $g_P$ is flat on $N_P^\circ$. The local generators $K$ are parallel, $\mathsf{f}\equiv1$, $\mathsf{F}=0$, and $g_X$ is flat on $S$.
\end{theorem}

\begin{proof}
Fix $P>0$. The involution in \eqref{part i:eq:three-dimensional-gp} reverses the orientations of both factors, so the product orientation descends to $N_P^\circ$. Apply Lemma \ref{part i:lem:three-dimensional-cw} to the vertical line with local unit section $V=K/\mathsf{f}$. Since $g_P$ is Ricci-flat, its Euler form is $(32\pi^2)^{-1}|\Rm_{g_P}|^2\dd V_{g_P}$.

For $0<2s<R$, take a cutoff $0\leq\chi\leq1$ on $S$ equal to one on $\{2s\leq r_X\leq R\}$ and zero outside $\{s<r_X<2R\}$. Choose $|\dd\chi|\leq C/s$ on the inner transition annulus and $|\dd\chi|\leq C/R$ on the outer one. Using the same notation for its pullback, Stokes' theorem gives
\begin{equation}\label{part i:eq:three-dimensional-stokes}
    \frac{1}{32\pi^2}\int_{N_P^\circ}\chi|\Rm_{g_P}|^2\dd m_P
    =-\int_{N_P^\circ}\dd\chi\wedge \mathsf T.
\end{equation}
On the inner annulus, Proposition \ref{part i:prop:three-dimensional-subpower} with $\eta=1/2$ gives $|\Rm_{g_P}|\leq Cs^{-1/2}$ and $|\nabla V|\leq C$. Thus $|\mathsf T|\leq Cs^{-1/2}$ by \eqref{part i:eq:three-dimensional-t-bound}. The lifted annulus has volume at most $P\mu(B_{2s}(o))\leq CPs^3$ by \eqref{part i:eq:three-dimensional-coarea-lift}, so its contribution is at most $CPs^{3/2}$. On the outer annulus, \eqref{part i:eq:three-dimensional-annular-bounds} gives $|\Rm_{g_P}|\leq CR^{-2}$ and $|\nabla V|\leq 2|\nabla K|/\mathsf{f}\leq C/R$. Hence $|\mathsf T|\leq CR^{-3}$, and the outer contribution is at most
$$
    CP\frac{\mu(B_{2R}(o))}{R^4}.
$$
This tends to zero by the first limit in \eqref{part i:eq:three-dimensional-zero-avr}. On each compact subset of $N_P^\circ$ we have $\chi=1$ for all sufficiently small $s$ and large $R$. Letting $s\to0$ and $R\to\infty$ in \eqref{part i:eq:three-dimensional-stokes} shows that the integral of $|\Rm_{g_P}|^2$ on each such subset is zero. Thus $g_P$ is flat.

The Killing field identity now gives $\nabla^2K=0$, so $|\nabla K|$ is constant on the connected space $S$. By \eqref{part i:eq:three-dimensional-annular-bounds}, $|\nabla K|\leq C\mathsf{f}/r_X$, and the second limit in \eqref{part i:eq:three-dimensional-zero-avr} forces this constant to be zero. Thus $K$ is parallel and $\mathsf{f}$ is constant, with $\mathsf{f}(q)=1$ by normalization. The vertical equation \eqref{part i:eq:three-dimensional-lapse} gives $\mathsf{F}=0$, and the horizontal equation \eqref{part i:eq:three-dimensional-ric} gives $\Ric_{g_X}=0$. Since $S$ is three-dimensional, $g_X$ is flat.
\end{proof}

\subsection{Uniqueness of asymptotic cones}\label{part i:subsec:three-dimensional-conicality}

We continue to assume that $M$ is oriented and treat the nonorientable case at the end. By Theorem \ref{part i:thm:three-dimensional-flatness}, every blow-down $(X,d_X,o)$ is flat away from $o$. We need three-dimensional Bishop--Gromov comparison to show that $X$ is a metric cone with vertex $o$, so we first show asymptotic cones are $\RCD(0,3)$. We write $\cH^3$ for the Hausdorff measure normalized to agree with Euclidean volume.

\begin{proposition}\label{part i:prop:three-dimensional-rcd3}
For every blow-down $(X,d_X,o)$, the space $(X,d_X,\cH^3)$ is a noncollapsed $\RCD(0,3)$ space.
\end{proposition}

\begin{proof}
By Theorem \ref{part i:thm:three-dimensional-flatness}, $\mathsf{f}\equiv1$, so $\mu=\dd V_{g_X}=\cH^3$ on $S$. Both $\mu$ and $\cH^3$ give zero mass to $o$. Thus Proposition \ref{part i:prop:three-dimensional-rankone} gives $\RCD(0,4)$ on $(X,d_X,\cH^3)$. In particular, for every test function $u$ the Bochner measure
$$
    \frac12\Delta|\nabla u|^2-\langle\nabla u,\nabla\Delta u\rangle\cH^3
$$
is nonnegative, where the first Laplacian is taken in the sense of measures. On the open set of non-orbifold points of $S$, the flat Bochner formula identifies its density with $|\Hess u|^2\geq(\Delta u)^2/3$. The complement has zero $\cH^3$-measure, so the Bochner measure dominates $\frac13(\Delta u)^2\cH^3$ on all of $X$. This is the $\BE(0,3)$ inequality. The Bochner characterization gives $\RCD(0,3)$, and the reference measure is $\cH^3$.
\end{proof}

For $X=(X,d_X,o)\in\cC(M)$, put $\cV(X)=\cH^3(B_1(o))$ and write $\Phi_t X=(X,e^{-t}d_X,o)$. Note that the family $\cC(M)$ is compact and invariant under rescaling. Every member has Hausdorff dimension three, so volume convergence for noncollapsed $\RCD(0,3)$ spaces gives continuity of $\cV$ on $\cC(M)$. In particular, $m=\min_{\cC(M)}\cV>0$. The unit-ball volume after rescaling is
\begin{equation}\label{part i:eq:three-dimensional-volume-lyapunov}
    \cV(\Phi_t X)=\frac{\cH^3(B_{e^t}(o))}{e^{3t}}.
\end{equation}
By Bishop--Gromov comparison, this is nonincreasing in $t$.

\begin{lemma}\label{part i:lem:three-dimensional-finite-values}
For each $X\in\cC(M)$, the limit of $\cV(\Phi_t X)$ as $t\to\infty$ belongs to the finite set
$$
    \left\{\frac{\omega_3}{j}:j\in\mathbb N,\ 1\leq j\leq\frac{\omega_3}{m}\right\},
$$
where $\omega_3$ is the volume of the unit ball in $\R^3$.
\end{lemma}

\begin{proof}
Denote the limit by $a_X$ and choose $t_i\to\infty$ such that $\Phi_{t_i}X$ converges to $(Y,d_Y,o_Y)\in\cC(M)$. For each $s\in\R$, continuity of rescaling and of $\cV$ gives
$$
    \cV(\Phi_sY)=\lim_{i\to\infty}\cV(\Phi_{t_i+s}X)=a_X.
$$
Thus $\cH^3(B_R(o_Y))=a_XR^3$ for every $R>0$. By the equality case of volume comparison, $Y$ is a metric cone with vertex $o_Y$ \cite{DePhilippisGigliCone}.

Write $r_Y=d_Y(o_Y,\cdot)$. The level $r_Y=1$ with its intrinsic metric is the link of the cone. On the flat orbifold $Y\setminus\{o_Y\}$ the cone identity $\Hess(r_Y^2/2)=g_Y$ holds weakly. Taking the trace gives $\Delta(r_Y^2/2)=3$, so $r_Y$ is smooth in orbifold charts away from $o_Y$. Since $|\nabla r_Y|=1$, the link is a compact two-orbifold whose second fundamental form equals its induced metric. The Gauss equation gives curvature one. Its universal orbifold cover is a manifold by \cite[Proposition 13.3.2]{Thurston}. The lifted metric is complete, so this cover is the round $S^2$. Hence the link is $S^2/\Gamma$ for a finite subgroup $\Gamma\subset O(3)$, and $(Y,o_Y)$ is pointed isometric to $(\R^3/\Gamma,[0])$. The quotient map is $|\Gamma|$-to-one away from the fixed subspaces of the nonidentity elements, which have zero volume. Consequently
\begin{equation}\label{part i:eq:three-dimensional-quotient-volume}
    a_X=\cH^3(B_1(o_Y))=\frac{\omega_3}{|\Gamma|}.
\end{equation}
Since $a_X\geq m$, this proves the assertion.
\end{proof}

We now use that all members of $\cC(M)$ are limits of rescalings of the same pointed manifold.

\begin{lemma}\label{part i:lem:three-dimensional-dynamics}
The function $\cV$ is constant on $\cC(M)$.
\end{lemma}

\begin{proof}
Suppose otherwise. Choose $b$ strictly between the minimum and maximum of $\cV$ and outside the finite set in Lemma \ref{part i:lem:three-dimensional-finite-values}. If $\cV(Z)\leq b$, then $\lim_{t\to\infty}\cV(\Phi_tZ)<b$ by monotonicity and the choice of $b$. For each such $Z$ there is a time at which the volume is strictly below $b$, and the same holds in a neighborhood of $Z$ by continuity. A finite cover of the compact set $\{\cV\leq b\}$ and monotonicity give a common time $T>0$. Taking the maximum of $\cV(\Phi_TZ)$ on this set, we obtain $\eta>0$ such that
\begin{equation}\label{part i:eq:three-dimensional-strip-drop}
    \cV(Z)\leq b\quad\Longrightarrow\quad\cV(\Phi_tZ)\leq b-\eta\qquad(t\geq T).
\end{equation}

Write $q(s)=(M,e^{-s}d_g,p)$, and let $\mathcal K$ be the closure of $\{q(s):s\geq0\}$ in the pointed Gromov--Hausdorff topology. Then $\cC(M)\subset\mathcal K$ consists of the limits of $q(s_i)$ along sequences $s_i\to\infty$. The sets
$$
    \{Z\in\cC(M):\cV(Z)\leq b-\eta\},\qquad
    \{Z\in\cC(M):\cV(Z)\geq b\}
$$
are disjoint compact subsets of $\mathcal K$. Choose an open set $U\subset\mathcal K$ containing the first set whose closure is disjoint from the second.

We claim that for all sufficiently large $s$, if $q(s)\in U$, then $q(s+t)\in U$ for every $t\in[T,2T]$. Otherwise, choose $s_i\to\infty$ and $t_i\in[T,2T]$ with $q(s_i)\in U$ and $q(s_i+t_i)\notin U$. Passing to a subsequence, we have $q(s_i)\to Z\in\overline U\cap\cC(M)$ and $t_i\to t\in[T,2T]$. By the choice of $U$, we have $\cV(Z)<b$, so \eqref{part i:eq:three-dimensional-strip-drop} gives $\cV(\Phi_tZ)\leq b-\eta$. Thus $\Phi_tZ\in U$. Since $q(s_i+t_i)$ is obtained from $q(s_i)$ by rescaling distances by $e^{-t_i}$, it converges to $\Phi_tZ$ and hence lies in $U$ for all large $i$. This proves the claim.

Choose $X\in\cC(M)$ with $\cV(X)<b$. By \eqref{part i:eq:three-dimensional-strip-drop}, $\Phi_TX\in U$. Since $\Phi_TX$ is a blow-down of $M$, we can choose $s$ arbitrarily large with $q(s)\in U$. The claim then gives $q(s+t)\in U$ for $T\leq t\leq2T$. Applying it successively at $s+T,s+2T,\ldots$ gives $q(s+t)\in U$ for every $t\geq T$. Hence every blow-down belongs to $\overline U$, contradicting the existence of $Y\in\cC(M)$ with $\cV(Y)>b$.
\end{proof}

\begin{proof}[Proof of Proposition \ref{part i:prop:three-dimensional-cone}]
For every $X\in\cC(M)$, Lemma \ref{part i:lem:three-dimensional-dynamics} and \eqref{part i:eq:three-dimensional-volume-lyapunov} give $\cH^3(B_R(o))=\cV(X)R^3$ for every $R>0$. Volume rigidity gives a metric cone with vertex $o$. As in the proof of Lemma \ref{part i:lem:three-dimensional-finite-values}, its link is a spherical two-orbifold, so $(X,o)$ is pointed isometric to $(\R^3/\Gamma_X,[0])$. If $M$ is non-orientable, we simply pass to its orientation double cover $\widehat M$.
\end{proof}

\begin{proof}[Proof of Theorem \ref{part i:thm:three-dimensional-main}]
Proposition \ref{part i:prop:three-dimensional-cone} and \eqref{part i:eq:three-dimensional-quotient-volume} give $|\Gamma_X|=\omega_3/\cV(X)\leq\omega_3/m$ for every $X\in\cC(M)$. There are only finitely many such groups $\Gamma\subset O(3)$ with $|\Gamma|\leq\omega_3/m$ up to conjugation. Therefore we only have finitely many pointed isometry classes for $\R^3/\Gamma_X$. Since $\cC(M)$ is connected, it consists of a single class. Pointed precompactness gives convergence of the full family in \eqref{part i:eq:three-dimensional-full-convergence}. If $M$ is nonorientable, the oriented case gives uniqueness on its orientation double cover, hence the uniqueness on $M$ follows.
\end{proof}

\

Finally, if one asymptotic cone has dimension four, then Bando--Kasue--Nakajima \cite{BKN} gives that $(M,g)$ is ALE of order four. Hence the asymptotic cone is the unique quotient $(\R^4/\Gamma,[0])$, where $\Gamma\subset O(4)$ is finite and acts freely on $S^3$, and $r^{2+k}|\nabla^k\Rm_g|\to0$ for every $k\geq0$. This concludes the proof of Theorem \ref{part i:thm:unique-asymptotic-cone}

\part{Asymptotic geometry}\label{part ii:part:asymptotic-geometry}

\section{The asymptotic models}

\label{part ii:sec:asymptotic-models}

In this section, we will introduce 
asymptotic models of gravitational instantons. 
Specifically, we will introduce the Kasner, Bianchi II, $\ALG$, $\ALG^*$, $\AF$, $\ALF$, and $\ALE$ model geometries in Theorem \ref{part ii:thm:asymptotic-geometry} according to the dimension of the asympottic cones of gravitational instantons. For the end of a gravitational instanton, we sometimes need to take a finite cover to better describe 
the model geometry, and 
we write $g_0$ for the metric on this finite cover. 
The model $(E_{\mathrm{model}},g_{\mathrm{model}})$ that the original end asymptotic to is a further finite quotient.

\subsection{One-dimensional asymptotic cones}\label{part ii:subsec:models-one-dimensional}

By Theorem \ref{part i:thm:one-dimensional-main}, a line occurs only for a flat product $\R\times F$ with $F$ compact and flat. Thus the one-dimensional asymptotic cone of a {\it non-flat}  gravitational instanton is a ray. Up to a finite covering space, the Ricci-flat model metric has the form
$$
g_0=\dd t^2+\EuScript{G}(t),\qquad \diam_{\EuScript{G}(t)} ( P  )=o(t). 
$$
Here $t$ is the radial arc length, $P$ is the cross section diffeomorphic to $\Gamma\backslash N$, with $N=\R^3$ or $\mathcal H^3$, and $\Gamma \leq N$ is a cocompact lattice. The lift of each fiber metric $\EuScript{G}(t)$ to $N$ is left-invariant. As in Section \ref{part i:subsec:one-dimensional-harmonic}, we use a fixed left-invariant coframe $(\sigma^1,\sigma^2,\sigma^3)$. We choose the coframe to diagonalize the model, keeping the lattice $\Gamma$ fixed.

\subsubsection{The flat cylinder and the Kasner models}\label{part ii:subsubsec:models-kasner}

Let $P=\Gamma\backslash\R^3$ be a three-torus. A fixed flat metric $h$ on $P$ gives the \emph{flat cylinder} $g_0=\dd t^2+h$. For a Kasner model, the fiber metric is
\begin{align} \label{e:Kasner-model}
\EuScript{G}(t)=\sum_{i=1}^3\EuScript{A}_i^2t^{2p_i}(\sigma^i)^2,\qquad \EuScript{A}_i>0,\qquad \sum_{i=1}^3p_i=\sum_{i=1}^3p_i^2=1.
\end{align}
The dual frame vectors have lengths $\EuScript{A}_i t^{p_i}$. We write $p_+=\max\{p_1,p_2,p_3\}$. The \emph{flat Kasner} metrics have exponents $(1,0,0)$ up to permutation. In this order, the first length grows linearly and the other two are constant. The asymptotic cone is a ray precisely when the plane $\ker (\sigma^1) \subset\dR^3$ has dense image in the torus $P=\Gamma\backslash\R^3$. If these planes project to closed two-tori in $P$, the same metric is the flat $\ALG$ model of Section \ref{part ii:subsubsec:models-alg}, and its asymptotic cone on the chosen cover is a cone over a circle. Every other Kasner triple gives a \emph{non-flat Kasner} metric and satisfies $p_+<1$.

\subsubsection{The Bianchi II models}\label{part ii:subsubsec:models-bianchi-ii}

Let $P=\Gamma\backslash\mathcal H^3$ be the circle bundle over $\T^2$ with Euler number $m\ne0$. Let $\sigma^1$ and $\sigma^2$ correspond to the horizontal directions and let $\sigma^3$ be along the direction of the center. Normalize the diagonal coframe so that $\sigma^3$ has integral one on the oriented central circle and $\int_{\T^2}\sigma^1\wedge\sigma^2=1$. Then
$$
\dd\sigma^1=\dd\sigma^2=0,\qquad \dd\sigma^3=m \cdot \sigma^1\wedge\sigma^2.
$$
This preserves the central period and the horizontal area used in Section \ref{part i:subsec:one-dimensional-harmonic}. 

The Ricci-flat Bianchi II models  have the form
\begin{equation}\label{part ii:eq:Bianchi II models}
    g_0=\EuScript{W}(u)(\EuScript{B}_0\EuScript{C}_0)^2e^{2(\lambda+\mu)u}\dd u^2+\EuScript{W}(u)\bigl(\EuScript{B}_0^2e^{2\lambda u}(\sigma^1)^2+\EuScript{C}_0^2e^{2\mu u}(\sigma^2)^2\bigr)+\EuScript{W}(u)^{-1}(\sigma^3)^2,
\end{equation}
where $\EuScript{B}_0,\EuScript{C}_0 \in \dR_+$.  For the complete ends considered here, we take $u>0$ and order the horizontal directions so that $0\leq\lambda\leq\mu$.  Here the function $\EuScript{W}$ is given by 
$$
\EuScript{W}(u)=
\begin{cases}
    \dfrac{|m|}{2\sqrt{\lambda\mu}}\sinh\bigl(2\sqrt{\lambda\mu}u\bigr), & 0<\lambda\leq\mu,\\[6pt]
    |m|u, & 0=\lambda\leq\mu.
\end{cases}
$$

Let $t$ be the parameter of  radial arc length, normalized by $t\to0$ as $u\to0$, satisfies
$$
\frac{\dd t}{\dd u}=\EuScript{B}_0\EuScript{C}_0e^{(\lambda+\mu)u}\sqrt{\EuScript{W}(u)}=\Vol(P,\EuScript{G}(t)).
$$
In \eqref{part ii:eq:Bianchi II models}, $u$ is harmonic for $g_0$ and satisfies
$$
\int_{\{t\}\times P}\partial_t u\dd V_{\EuScript{G}(t)}
=\frac{\dd u}{\dd t}\Vol(P,\EuScript{G}(t))=1.
$$
The integral on the left is the outward flux of $u$ across the fiber. The metric $\EuScript{G}(t)$ of the nilpotent fiber is given by
$$
\EuScript{G}(t) = \EuScript{W}(u)\bigl(\EuScript{B}_0^2e^{2\lambda u}(\sigma^1)^2+\EuScript{C}_0^2e^{2\mu u}(\sigma^2)^2\bigr)+\EuScript{W}(u)^{-1}(\sigma^3)^2
$$
The function $\EuScript{W}$ is given as follows in the three cases of Theorem \ref{part ii:thm:asymptotic-geometry}.

\begin{enumerate}[(i)]
\item {$\sinh$ Bianchi II.} If $0<\lambda\leq\mu$, then
$$
\EuScript{W}(u)=\frac{|m|}{2\sqrt{\lambda\mu}}\sinh\bigl(2\sqrt{\lambda\mu}\,u\bigr).
$$
The two horizontal lengths and the central length are asymptotic to positive multiples of $t^{p_1},t^{p_2},t^{p_3}$, respectively, where
$$
(p_1,p_2,p_3)=\frac{\bigl(\lambda+\sqrt{\lambda\mu},\mu+\sqrt{\lambda\mu},-\sqrt{\lambda\mu}\bigr)}{\lambda+\mu+\sqrt{\lambda\mu}}.
$$
Taking the local noncollapsed limits along the convergence to the asymptotic cone, the noncollapsed Ricci-flat metric that we obtain is a non-flat Kasner metric. The $p_1,p_2,p_3$ are the exponents of the non-flat Kasner limit obtained by rescaling on the universal cover. Since $\lambda\leq\mu$, the largest exponent in Theorem \ref{part ii:thm:asymptotic-geometry} is $p_+=p_2<1$.

\item {$\ALH^*$ Bianchi II.} If $\lambda=\mu=0$, then $\EuScript{W}(u)=|m|u$. The two horizontal lengths are constant multiples of $t^{1/3}$ and the central length is a constant multiple of $t^{-1/3}$. On the universal cover, each dilation of $t$ extends to a homothety of $g_0$. This is the $\ALH^*$ model that appears for hyperk\"ahler gravitational instantons \cite{HSVZ1,HSVZ2}.

\item {Log Bianchi II.} If $\lambda=0<\mu$, then $\EuScript{W}(u)=|m|u$ and $u/\log t\to\mu^{-1}$. The two horizontal lengths and the central length are asymptotic to positive multiples of $(\log t)^{1/2}$, $t$, and $(\log t)^{-1/2}$, respectively. The metric is non-flat, and rescaling on the universal cover gives the flat Kasner limit with exponents $(0,1,0)$. The asymptotic cone is a ray precisely when the line $\ker\sigma^2\subset \R^2$ has dense image in the base torus. If these lines are closed, the same metric is the $\ALG^*$ model of Section \ref{part ii:subsubsec:models-alg}, and its asymptotic cone on the chosen cover is a cone over a circle.
\end{enumerate}

\subsection{Two-dimensional asymptotic cones}\label{part ii:subsec:models-two-dimensional}

We now introduce the asymptotic models whose asymptotic cones have dimension two. There are two distinct cases depending on whether the $2$-dimensional asymptotic cone has boundary.  

If the asymptotic cone $\mathcal{C}_{\infty}(\widehat{E})$ has no boundary, then $\mathcal{C}_{\infty}(\widehat{E})$ is a flat metric cone $C(S^1_L)$, where $L$ is the circumference of the link.  The model geometries in this case are given by the $\ALG$ model, $\ALG^*$ model.

If $\partial \mathcal{C}_{\infty}(\widehat{E}) \neq \emptyset$, then $ \mathcal{C}_{\infty}(\widehat{E}) $ is isometric to the half plane $\mathbb{H}$, and the corresponding model is the flat screw model $\AF_\beta$ for $\beta \notin\mathbb{Q}$.

\subsubsection{The $\ALG$ and $\ALG^*$ models}\label{part ii:subsubsec:models-alg}

Both $\ALG$ and $\ALG^*$ models are $\T^2$-bundles over the annulus $(t_0,\infty)\times(\R/\Z)$ in the flat cone $C(S_L^1)$, and these metrics are $\dT^2$-invariant. We denote the radial coordinate by $t$ and the period-one angular coordinate by $\Theta$.

For the flat $\ALG$ model, the bundle is trivial and the cross-section is a three-torus. We parametrize the $\T^2$ by period-one coordinates $X^1,X^2$, then the metric is
\begin{equation}\label{part ii:eq:two-dimensional-intro-alg}
g_0=\dd t^2+L^2t^2\dd\Theta^2+\EuScript{G}_{ab}(\dd X^a+\mathfrak{p}^a\dd\Theta)(\dd X^b+\mathfrak{p}^b\dd\Theta),
\end{equation}
where $(\EuScript{G}_{ab})$ is a constant positive definite matrix and $\mathfrak{p}^1,\mathfrak{p}^2\in\R$. The quotient metric is the flat metric $\dd t^2+L^2t^2\dd\Theta^2$ on the cone $C(S^1_L)$.

For the $\ALG^*$ model, the bundle is non-trivial and the cross-section is a nilpotent three-manifold. Here we parametrize the $\T^2$ by period-one coordinates $(X,Y)$, and the cross-section is given by
\begin{equation}\label{part ii:eq:models-algstar-identification}
(\Theta,X,Y)\longmapsto(\Theta+1,X,Y-nX),\qquad n\in\Z\setminus\{0\}.
\end{equation}
The cross-section is a Heisenberg nilmanifold, where its central $Y$-circle fibers over the base torus with coordinates $(\Theta\bmod 1,X)$. The identification \eqref{part ii:eq:models-algstar-identification} preserves the one-form $\eta=\dd Y+n\Theta\dd X$, so $\eta$ descends to the cross-section and satisfies $\dd\eta=n\dd\Theta\wedge\dd X$. The $\ALG^*$ metric is the Gibbons--Hawking metric
\begin{equation}\label{part ii:eq:two-dimensional-intro-algstar}
\begin{aligned}
g_0&=\EuScript{W}(t)g_{\mathrm B}+\EuScript{W}(t)^{-1}\bigl(\eta+\mathfrak{p}^2\dd\Theta+\mathfrak{s}(\dd X+\mathfrak{p}^1\dd\Theta)\bigr)^2,\\
g_{\mathrm B}&=\dd t^2+L^2t^2\dd\Theta^2+\ell^2(\dd X+\mathfrak{p}^1\dd\Theta)^2,\qquad
\EuScript{W}(t)=\EuScript{W}_0+\frac{|n|}{L\ell}\log t,
\end{aligned}
\end{equation}
where $\ell>0$, $\mathfrak{s},\mathfrak{p}^1,\mathfrak{p}^2,\EuScript{W}_0\in\R$, and we choose $t_0$ so that $\EuScript{W}(t)>0$ for $t>t_0$. Taking the quotient by the $Y$-circles, we obtain the three-dimensional metric $\EuScript{W}(t) g_{\mathrm B}$. With the orientation $\dd t\wedge\dd\Theta\wedge\dd X$ on the base with the metric $g_{\mathrm B}$, we have $\dd\eta=\operatorname{sgn}(n)*_{g_{\mathrm B}}\dd\EuScript{W}$. The coordinate $t$ is radial arclength for $g_{\mathrm B}$. The quotient metric on the base of the torus fibration is $\EuScript{W}(t)(\dd t^2+L^2t^2\dd\Theta^2)$.

\

We then describe the monodromy of the torus fiber as we go once around the $\Theta$-circle in each model. We fix $t>t_0$, parametrize the circle by $0\leq\Theta\leq1$, and denote the fiber at $\Theta=0$ by $F_0$. For each $x\in F_0$, we can consider the horizontal lift of the $\Theta$-circle in the cone, starting at $x$, with respect to $g_0$. The endpoint of the lift lies in $F_0$, and the map sending $x$ to this endpoint is an affine map $\mathfrak{M}:F_0\to F_0$. In the $\ALG$ model, the horizontal lift satisfies $\dd X^a/\dd\Theta=-\mathfrak{p}^a$. In the $\mathrm{ALG}^*$ model, it satisfies $\dd X/\dd\Theta=-\mathfrak{p}^1$ and $\dd Y/\dd\Theta=n\Theta\mathfrak{p}^1-\mathfrak{p}^2$. With our parametrization of $\T^2$ via $(X^1,X^2)$ and $(X,Y)$, the affine map is
\begin{equation}
\begin{aligned}
\mathfrak{M}\binom{X^1}{X^2}
&=\binom{X^1-\mathfrak{p}^1}{X^2-\mathfrak{p}^2}
&&\text{in the ALG model},\\
\mathfrak{M}\binom{X}{Y}
&=\begin{pmatrix}1&0\\ n&1\end{pmatrix}\binom{X}{Y}
+\binom{-\mathfrak{p}^1}{-\mathfrak{p}^2-\tfrac12 n\mathfrak{p}^1}
&&\text{in the $\mathrm{ALG}^*$ model}.
\end{aligned}
\end{equation}
We denote by $\mathfrak{A}$ the linear part of $\mathfrak{M}$, where $\mathfrak{A}$ is the identity in the $\ALG$ model and is non-trivial and unipotent in the $\mathrm{ALG}^*$ model.

\

Finally, the $\ALG$ and $\ALG^*$ models can be passed to a further finite quotient. If the deck transformation group induces a group $G$ on the link $S^1_L$, then the cone of the original end is $C(S^1_L/G)$. When $G$ contains a reflection, the quotient link is an interval and the cone will be a sector.

\subsubsection{The flat screw models}\label{part ii:subsubsec:models-flat-screw}

We write $(z,w)\in\R\times\C$ for coordinates on $\R^3$ and $y\in\R$ for the coordinate on the last factor of $\R^3\times\R$. Given $\beta\in\R$ and $\ell>0$, we consider the isometry
\begin{equation}\label{part ii:eq:two-dimensional-intro-screw}
\gamma(z,w,y)=(z,e^{2\pi i\beta}w,y+\ell).
\end{equation}
It rotates $\R^3$ about the $z$-axis through angle $2\pi\beta$ and translates the last factor by $\ell$. We set $r_0=(z^2+|w|^2)^{1/2}$ and define $\AF_\beta$ to be the quotient by the cyclic group $\Z$ generated by $\gamma$, with the metric induced by the Euclidean metric $\dd z^2+|\dd w|^2+\dd y^2$. Each cross-section $r_0=\mathrm{const}$ here is diffeomorphic to $S^2\times S^1$.

When $\beta$ is irrational, the rotations generated by $\gamma$ are dense in the circle of rotations about the $z$-axis. The asymptotic cone is the Euclidean half-plane $\mathbb H=\R\times[0,\infty)$ with coordinates $(z,|w|)$. Its boundary is the image of the rotation axis $w=0$. When $\beta=p/q$ with $p,q$ co-prime and $q>0$, the rotation has order $q$ and $\gamma^q$ is a translation by $q\ell$. In this case the asymptotic cone is $\R^3/\Z_q$, where $\Z_q$ acts by rotations about the $z$-axis. If we pass to a further finite quotient and denote by $G$ the group induced on the link, we obtain the cones $\mathbb H/G$ and $(\R^3/\Z_q)/G$, respectively, in Theorem \ref{part ii:thm:asymptotic-geometry}.

\subsection{Three- and four-dimensional asymptotic cones}\label{part ii:subsec:models-three-and-four-dimensional}

This subsection concerns the asymptotic models corresponding to three-dimensional and four-dimensional asymptotic cones.

\subsubsection{Flat rational screw models and $\ALF$ models}\label{part ii:subsubsec:models-circle-bundles}

When the asymptotic cone is $3$-dimensional, the model on the finite cover $\widehat{E}$ is a circle bundle over $\R^3$ outside a compact set. Its cross-section is the principal circle bundle $S^1 \to P_n\to S^2$ with Euler number $n$.

If $n=0$, the model on the finite cover is the flat product of $\R^3$ outside a compact set with a circle, which we call $\AF_0$. The flat rational screw models $\AF_{p/q}$ of Section \ref{part ii:subsubsec:models-flat-screw} are further finite quotients of this product.

If $n\ne0$, the $\ALF$ model on the finite cover is $(R_0,\infty)\times P_n$ with the Taub--NUT metric. Let $K$ generate the circle action with period $2\pi$, and let $\omega_{S^2}$ be the area form of the round unit sphere. Choose a connection $\eta_n$ on $P_n$ with $\eta_n(K)=1$ and $\dd\eta_n=\tfrac n2\omega_{S^2}$. For constant $U_\infty>0$, the metric is
$$
g_0=V(r)(\dd r^2+r^2g_{S^2})+U_\infty^2V(r)^{-1}\eta_n^2,\qquad V(r)=1+\frac{|n|U_\infty}{2r}.
$$
The circle fibers have limiting circumference $2\pi U_\infty$.

In both cases, the asymptotic cone on the finite cover is $\R^3$. On the original end it is $\R^3/\Gamma_3$, where $\Gamma_3\subset O(3)$ is the finite group induced by the deck transformations on $S^2$.

\subsubsection{The noncollapsed case}\label{part ii:subsubsec:models-ale}

When $\dim(\mathcal{C}_{\infty} (E) ) = 4$, the model is the quotient of $\R^4$ by a finite group $\Gamma \subset O(4)$ acting freely on $S^3$. Its cross-section is $S^3/\Gamma$, and its asymptotic cone is $\dR^4/\Gamma$.

\section{Asymptotic geometry in the one-dimensional case}\label{part ii:sec:one-dimensional-case}

In this section, we study the asymptotic geometry of gravitational instantons $(M,g)$ with one-dimensional asymptotic cones. By Theorem \ref{part i:thm:one-dimensional-main}, it suffice to consider the case where the asymptotic cone is a ray. So in this section we work under the assumption that $(M,g)$ is a gravitational instanton whose asymptotic cone is a ray. The main theorem that we will prove is 

\begin{theorem}\label{part ii:thm:ray-main}
Suppose that the asymptotic cone of $(M,g)$ is a ray. Outside a compact set, there is an end $E$ with a finite cover $\pi:\widehat E\to E$ and a diffeomorphism equivariant under the deck transformation group on $\widehat{E}$,
$$
\widehat{\boldsymbol{\Phi}}:\widehat E\to(t_0,\infty)\times P,\qquad P=\Gamma\backslash N,\qquad N=\R^3\ \text{or}\ \mathcal H^3.
$$
There is a model metric $g_0=\dd t^2+\EuScript{G}(t)$ of Section \ref{part ii:subsec:models-one-dimensional} on $(t_0,\infty)\times P$ that is preserved by the deck transformation group. Let $\boldsymbol{\Phi}:E\to E_{\mathrm{model}}$ be the induced diffeomorphism, with $g_{\mathrm{model}}$ being the quotient model metric. Then for every integer $k\geq0$, some $c>0$, and every $A>0$,
$$
t^k\big|\nabla_{g_{\mathrm{model}}}^k\big((\boldsymbol{\Phi}^{-1})^*g-g_{\mathrm{model}}\big)\big|_{g_{\mathrm{model}}}=
\begin{cases}
O(\exp({-ct})) & \text{flat cylinder},\\
O(\exp(-ct^{1-p_+})) & \text{non-flat Kasner or $\sinh$ Bianchi II},\\
O(\exp(-ct^{2/3})) & \text{$\ALH^*$ Bianchi II},\\
O(t^{-A}) & \text{flat Kasner or $\log$ Bianchi II}.
\end{cases}
$$
Here $p_+$ is the parameter as in Section \ref{part ii:subsec:models-one-dimensional}.
\end{theorem}

We first construct harmonic coordinates on the universal cover of the end and classify the invariant Ricci-flat metrics in Sections \ref{part ii:subsec:ray-harmonic} and \ref{part ii:subsec:ray-models}. In Section \ref{part ii:subsec:ray-comparison}, we average $g$ over each fiber and use the averaged data to construct an invariant Ricci-flat metric on each annulus. Then in the same section, we will compare these constructed invariant metrics on overlapping annuli to obtain a single model that descends to the end. Finally, in Section \ref{part ii:subsec:ray-spectral}, we applying the Poincar\'e inequality along the fiber and the averaged Ricci-flat equation to prove the above decay rates.

\subsection{The fibration and harmonic coordinates on the end}\label{part ii:subsec:ray-geo}\label{part ii:subsec:ray-harmonic}

We first recall relevant results from Section \ref{part i:sec:one-dimensional-asymptotic-cones}. Recall that $\rho$ is the regularized distance function constructed in Section \ref{part i:subsec:one-dimensional-geometry} via smoothing $r=d_g(p,\cdot)$. In the setting of asymptotic cone being a ray, the regularized distance function $\rho$ has no critical points sufficiently far away from the reference point.

We denote 
by 
$\Sigma_s \equiv \rho^{-1}(s)$ 
the level set of the regularized distance function $\rho$.
Since the asymptotic cone is a ray, the normalized diameter of the fiber satisfies $ \diam  (s^{-1}\cdot \Sigma_s) \to0$ as $s\to\infty$. Fix $s_0$ sufficiently large and consider a finite annulus $\Omega=\rho^{-1}([s_0,S_0])$. Proposition \ref{part i:prop:one-dimensional-geometry} gives a finite cover $\pi:\widehat\Omega\to\Omega$ diffeomorphic to $[s_0,S_0]\times P$, where $P$ is a three-torus or a compact quotient of $\mathcal H^3$. On this cover, $s=\rho\circ\pi$ is the coordinate on $[s_0,S_0]$. On such $\widehat\Omega$, we then constructed a harmonic coordinates. Theorem \ref{part i:thm:one-dimensional-harmonic} gives a radial harmonic function $u_{S_0}$ with outward flux one and closed and coclosed one-forms $\alpha^A_{S_0}$ representing prescribed integral classes. In the torus case, $(\dd u_{S_0},\alpha^1_{S_0},\alpha^2_{S_0},\alpha^3_{S_0})$ is a coframe. In the Heisenberg case, the coframe is $(\dd u_{S_0},\alpha^1_{S_0},\alpha^2_{S_0},\eta_{S_0})$, where $\eta_{S_0}$ is coclosed and $\dd\eta_{S_0}=m\alpha_{S_0}^1\wedge\alpha_{S_0}^2$. The boundary conditions at $s=S_0$ depend on the outer radius, but the estimates of Theorem \ref{part i:thm:one-dimensional-harmonic} are uniform in $S_0$.

The main goal of Section \ref{part ii:subsec:ray-harmonic} is to obtain a coframe of polynomial growth of energy on one finite cover of the whole end. We fix the inner fiber and the integral classes, use the same normalization there for each finite annulus, and let $S_0\to\infty$.

\

Since $\rho$ has no critical points on the end $E=\{\rho\geq s_0\}$, the vector field $\nabla\rho/|\nabla\rho|^2$ is well defined on $E$. We call its flow the normal flow. The normal flow identifies $E$ with $[s_0,\infty)\times\Sigma_{s_0}$. Because the asymptotic cone is a ray and the regularized distance function $\rho$ has no critical point, sufficiently far out, $\Sigma_s$ is an infrnil three-manifold. There is then a finite cover of the end $\pi:\widehat E\to E$, where $\widehat E=[s_0,\infty)\times P$ and $P=\Gamma\backslash N$ with $N=\R^3$ or $\mathcal H^3$. On $\widehat E$ we write \begin{align}s=\rho\circ\pi,\  \widehat\Sigma_s=\pi^{-1}(\Sigma_s),\ \text{and}\  D_s=\diam  (\widehat\Sigma_s).\end{align} We also write $g$ for the lifted metric $\pi^*g$ on $\widehat E$ for simplicity. In the normal flow coordinates the lifted metric is $g=\mathfrak N^2\dd s^2+\mathsf{g}_s$, where $\mathfrak N=|\dd s|_g^{-1}$ and $\mathsf{g}_s$ is the induced metric on $\widehat\Sigma_s$. The following simple proposition gives some preliminary estimates we need on $\widehat{E}$, which follows from Section \ref{part i:sec:one-dimensional-asymptotic-cones}.

\begin{proposition}\label{part ii:prop:ray-geometry}
The coordinate $s$ is comparable to the radial distance function $r$, and for all $s\geq s_0$,
$$
    c\leq\mathfrak N\leq C,\qquad |\partial_s \mathsf{g}_s|_{\mathsf{g}_s}+|\partial_s\log\mathfrak N|\leq C/s.
$$
Moreover,
$$
    D_s=o(s),\qquad \lambda_1(\widehat\Sigma_s,\mathsf{g}_s)\geq cD_s^{-2},
$$
where $\lambda_1$ denotes the first positive eigenvalue. The comparison of integral averages in \eqref{part i:eq:one-dimensional-geo-cover-integrals} holds.
\end{proposition}

\begin{proof}
The estimates for $s$, $\mathfrak N$, and $\mathsf{g}_s$ follow from Proposition \ref{part i:prop:one-dimensional-geometry}. Since the cover has fixed degree, $D_s\leq C \cdot \diam  (\Sigma_s) = o(s)$. Proposition \ref{part i:prop:poincare-inequality-and-fibration} on the finite annuli gives the eigenvalue estimate and the comparison of integral averages, with constants independent of $S_0$.
\end{proof}

With the identification via the normal flow $\widehat E=[s_0,\infty)\times P\to P$, we have the projection from $\widehat E$ to $P$, which sends each point to the point where its normal flow line meets the inner fiber at $s_0$. 
To describe the refined asymptotic geometry of $\widehat{E}$, we will construct {\it canonical coframes} for comparing the metrics at all large scales. 
We start with the natural coframes on $\widehat{E}$.

\begin{itemize}
\item In the case of $P = \dT^3$,
take period-one coordinates $(x,y,z)$ on $P$ and denote the pullbacks of $\dd x,\dd y,\dd z$ to $\widehat E$ by $\alpha_0^1,\alpha_0^2,\alpha_0^3$ such that $[\alpha_0^i] \in H^1 (\widehat{E})$ for $i \in \{1,2,3\}$. 

\item 
In the case when $P$ is a Heisenberg nilmanifold $\Gamma \backslash   \mathcal{H}^3$, 
we consider the coordinates $(x, y , z)$ on the Heisenberg group $\mathcal{H}^3$, as introduced in Section \ref{part i:subsec:one-dimensional-harmonic}.
Here $z$ corresponds to the center of $\mathcal{H}^3$.
The nilmanfold $P$ can be viewed as a principal circle bundle $S^1 \to P\to\dT^2$ with Euler number $m \in \dZ$. We take  oriented period-one coordinates $(x,y)$ on the $\dT^2$ base.
Since $\Gamma$ acts on $\mathcal{H}^3$ as left translations, the coframes $\dd x$, $\dd y$, and the left-invariant one-form 
$\sigma^3=\dd z+\frac m2(x\dd y-y\dd x)$ naturally descends to $P$. Note that $\int_{S^1} \sigma^3 = 1$ for each each oriented central circle of $P$.

Denote by $\alpha_0^1,\alpha_0^2$ the pullbacks of $\dd x,\dd y$ under $\widehat E\to P\to\T^2$.   
Let $\theta_0$ be the pullback of $\sigma^3$ to $\widehat E$ such that $\dd\theta_0=m\alpha_0^1\wedge\alpha_0^2$. For a fixed $x_0\in\widehat\Sigma_{s_0}$, we write $\alpha^A=\alpha_0^A+\dd f^A$ with normalization $f^A(x_0)=0$.  These functions are used to define $\theta_{\mathrm{ref}}$, as in \eqref{part i:eq:one-dimensional-harm-central-reference}. One also has $\theta_{\mathrm{ref}} = m \alpha_0^1 \wedge \alpha_0^2$.
\end{itemize}

We say that a one-form $\zeta$ on $\widehat E$ has energy of {\it  polynomial growth} if 
$$\int_{\{s_0\leq s\leq R\}}|\zeta|_g^2\dd V_g=O(R^{\nu}),\qquad \text{as }R\to\infty$$ 
for some $\nu > 0$. We say the energy of a function has  polynomial growth if its differential does. We let $\nu_s=\nabla s/|\nabla s|_g$ be the unit normal to $\widehat\Sigma_s$ pointing towards infinity. 
We are ready to construct the {\it canonical coframes} on $\widehat{E}$.
\begin{proposition}[Canonical coframe] \label{part ii:prop:ray-canonical-frame}
Let $\widehat{E}$ be the finite cover of the end $E$ as described above. Then $\widehat{E}$ admits a canonical coframe
\begin{align}
(\omega^0,\omega^1,\omega^2,\omega^3)=
\begin{cases}
(\dd u,\alpha^1,\alpha^2,\alpha^3), & P = \dT^3,\\
(\dd u,\alpha^1,\alpha^2,\eta), & P =\Gamma \setminus \mathcal H^3,
\end{cases}
\end{align}
which satisfies the following properties: 

\begin{enumerate}
\item 
The function $u$ is the unique function on $\widehat{E}$ whose energy has  polynomial growth satisfying
\begin{align}
\Delta_g u=0,\qquad u|_{\widehat\Sigma_{s_0}}=0,\qquad \int_{\widehat\Sigma_s}\partial_{\nu_s}u\dd\mu_s=1\quad(s\geq s_0).
\end{align}

\item 
The canonical one-form $\alpha^A$ is the unique one-form in its class $[\alpha^A] \in H^1(\widehat{E})$ that has polynomial growth of energy and satisfies 
\begin{align}
\dd\alpha^A=0,\quad \dd^*\alpha^A=0,\quad   \alpha^A(\nu_{s_0})=0\ \text{on }\widehat\Sigma_{s_0}.
\end{align}

\item 
The canonical one-form $\eta$ in the Heisenberg case is the unique one-form that has polynomial growth of energy and satsifies
\begin{align}
\eta-\theta_{\mathrm{ref}}\in\dd C^\infty(\widehat E),\qquad \dd^*\eta=0,\qquad \eta(\nu_{s_0})=0\quad\text{on }\widehat\Sigma_{s_0}.
\end{align}
\end{enumerate}
 
\noindent 
Finally, for every $\zeta=\sum_{i=0}^3 a_i\omega^i$ with $a_i\in\R$ and every integer $k\geq0$,
\begin{equation}\label{part ii:eq:ray-har-interior}
s(x)^k|\nabla^k\zeta(x)|_g\leq C_k|\zeta(y)|_g,\qquad s(x)/2\leq s(y)\leq 2s(x).
\end{equation}
\end{proposition}

\begin{proof}
We first prove uniqueness. Let $v$ be a harmonic function of polynomial energy on $\widehat E$ satisfying
$$
\int_{\widehat\Sigma_s}\partial_{\nu_s}v\dd\mu_s=0\quad\text{for every }s\geq s_0,\qquad v|_{\widehat\Sigma_{s_0}}=0\quad\text{or}\quad \partial_{\nu_{s_0}}v|_{\widehat\Sigma_{s_0}}=0.
$$
Put
$$
v_s=\fint_{\widehat\Sigma_s}v\dd\mu_s,\qquad e(s)=\int_{\{s_0\leq\rho\leq s\}}|\dd v|_g^2\dd V_g.
$$
Integration by parts gives
$$
e(s)=\int_{\widehat\Sigma_s}v\partial_{\nu_s}v\dd\mu_s=\int_{\widehat\Sigma_s}(v-v_s)\partial_{\nu_s}v\dd\mu_s.
$$
By the coarea formula, $e'(s)=\int_{\widehat\Sigma_s}\mathfrak N|\dd v|_g^2\dd\mu_s$. Since $\mathfrak N\geq c$, the Cauchy--Schwarz inequality and the fiber Poincar\'e inequality give
$$
e(s)\leq\left(\int_{\widehat\Sigma_s}|v-v_s|^2\dd\mu_s\right)^{1/2}\left(\int_{\widehat\Sigma_s}|\partial_{\nu_s}v|^2\dd\mu_s\right)^{1/2}\leq CD_s e'(s).
$$
By hypothesis, $e(s)=O(s^a)$ for some $a>0$. If $e$ is positive at some radius, we fix a constant $b>a$. Since $D_s=o(s)$, there is $R$ such that $e(R)>0$ and $CD_s\leq s/b$ for all $s\geq R$. Hence $e'(s)/e(s)\geq b/s$, and integration gives $e(s)\geq e(R)(s/R)^b$, a contradiction. Thus $\dd v=0$.  Now for two radial solutions, $v=u_1-u_2$ has zero flux and vanishes on $\widehat\Sigma_{s_0}$, so $u_1=u_2$. Two representatives of the same class $[\alpha_0^A]$ differ by an exact form $\dd v$ of polynomial energy. Coclosedness gives $\Delta_g v=0$, and the boundary condition gives $\partial_{\nu_{s_0}}v=0$. The divergence theorem then gives zero flux across every $\widehat\Sigma_s$, so $\dd v=0$. In the Heisenberg case, once the $\alpha^A$ and hence $\theta_{\mathrm{ref}}$ are fixed, two solutions for $\eta$ also differ by an exact form and the same argument applies.

\

On $\{s_0\leq s\leq S_0\}$, take the solutions $u_{S_0}$ and $\alpha^A_{S_0}$ of Theorem \ref{part i:thm:one-dimensional-harmonic}. Put $K=\{s_0\leq s\leq 2s_0\}$. For every constant linear combination $\zeta$ of the finite annulus coframe, the estimate of Theorem \ref{part i:thm:one-dimensional-harmonic} for $k=0$ bounds the supremum of $|\zeta|_g$ on each dyadic annulus by a fixed multiple of its supremum on the preceding annulus. Iterating from $K$ and then applying the estimate for general $k$ gives, for some $b>0$ independent of $S_0$,
$$
s(x)^k|\nabla^k\zeta(x)|_g\leq C_k\left(\frac{s(x)}{s_0}\right)^b\sup_K|\zeta|_g,\qquad s_0\leq s(x)\leq S_0.
$$
Moreover, $|\partial_s\mathsf{g}_s|_{\mathsf{g}_s}\leq C/s$ gives a polynomial upper bound for $\Vol(\widehat\Sigma_s,\mathsf{g}_s)$. Since $\mathfrak N\leq C$, a uniform bound for $\sup_K|\zeta|_g$ therefore gives a polynomial energy bound with constants independent of $S_0$.

We then claim that $\sup_K|\dd u_{S_0}|_g$ and each $\sup_K|\alpha^A_{S_0}|_g$ remain bounded as $S_0\to\infty$. Otherwise, there is a sequence $S_j\to\infty$ for which one of these suprema tends to infinity. Write $\zeta_j=\dd u_{S_j}$ in the radial case and $\zeta_j=\alpha^A_{S_j}$ for a fixed $A$ in the angular case. Set
$$
L_j=\sup_K|\zeta_j|_g,\qquad \xi_j=L_j^{-1}\zeta_j.
$$
Then $L_j\to\infty$ and $\sup_K|\xi_j|_g=1$. The estimates above give a subsequence converging smoothly on compact subsets of $\widehat E$, up to the inner boundary, to a form $\xi$ of polynomial energy with $\sup_K|\xi|_g=1$.

In the radial case the functions $u_{S_j}/L_j$ vanish on the inner fiber and their differentials converge to $\xi$. Thus $\xi=\dd v$, where $v$ is harmonic, vanishes on the inner fiber, and satisfies
$$
\int_{\widehat\Sigma_s}\partial_{\nu_s}v\dd\mu_s=\lim_{j\to\infty}L_j^{-1}=0.
$$
In the angular case $\xi$ is closed and coclosed, and $\xi(\nu_{s_0})=0$ on the inner fiber. For every closed curve $\gamma$ in the inner fiber,
$$
\int_\gamma\xi=\lim_{j\to\infty}\frac{1}{L_j}\int_\gamma\alpha^A_{S_j}=\lim_{j\to\infty}\frac{1}{L_j}\int_\gamma\alpha_0^A=0.
$$
Since $\widehat E$ retracts onto the inner fiber, $\xi=\dd v$ for a harmonic function $v$ with $\partial_{\nu_{s_0}}v=0$. In both cases the uniqueness argument gives $\xi=0$, contradicting $\sup_K|\xi|_g=1$. This proves the claimed bounds for $\sup_K|\dd u_{S_0}|_g$ and $\sup_K|\alpha^A_{S_0}|_g$ as $S_0\to\infty$. We can therefore pass to limits of $u_{S_0}$ and $\alpha^A_{S_0}$ on compact subsets of $\widehat E$ as $S_0\to\infty$, using $u_{S_0}=0$ on the inner fiber. The limits have polynomial energy and satisfy the prescribed boundary conditions. 

In the Heisenberg case, write $\alpha^A_{S_0}=\alpha_0^A+\dd f^A_{S_0}$ with $f^A_{S_0}(x_0)=0$. Then $f^A_{S_0}\to f^A$ smoothly on compact sets, so \eqref{part i:eq:one-dimensional-harm-central-reference} gives $\theta_{\mathrm{ref},S_0}\to\theta_{\mathrm{ref}}$ there. The central solution of Theorem \ref{part i:thm:one-dimensional-harmonic} and $\theta_{\mathrm{ref},S_0}$ have the same exterior derivative $m\alpha^1_{S_0}\wedge\alpha^2_{S_0}$. Their difference is therefore closed. Since $[\alpha^1_{S_0}],[\alpha^2_{S_0}]$ form a basis of the first real cohomology of the annulus, we can subtract a constant linear combination of these two forms from the central solution to obtain $\eta_{S_0}$ with $\eta_{S_0}-\theta_{\mathrm{ref},S_0}$ exact. The estimates of Theorem \ref{part i:thm:one-dimensional-harmonic} apply to this linear combination as well. If $L_j=\sup_K|\eta_{S_j}|_g\to\infty$ along some sequence $S_j\to\infty$, the forms $\eta_{S_j}/L_j$ again have a smooth limit $\xi$ on compact sets after passing to a subsequence, with polynomial energy and $\sup_K|\xi|_g=1$. This time closedness and vanishing of the periods follow from
$$
\dd\left(\frac{\eta_{S_j}}{L_j}\right)=\frac{m}{L_j}\alpha^1_{S_j}\wedge\alpha^2_{S_j}\to0,\qquad
\int_\gamma\frac{\eta_{S_j}}{L_j}=\frac{1}{L_j}\int_\gamma\theta_{\mathrm{ref},S_j}\to0
$$
for each fixed closed curve $\gamma$ in the inner fiber. Thus $\xi$ is exact and coclosed, with zero normal component on the inner fiber. The uniqueness argument again gives $\xi=0$, a contradiction. Hence $\sup_K|\eta_{S_0}|_g$ remains bounded. Any subsequential limit $\eta$ has polynomial energy, and $\eta-\theta_{\mathrm{ref}}$ is exact since it is closed and its integral over every closed curve in the inner fiber vanishes. Uniqueness now gives $\eta_{S_0}\to\eta$ smoothly on compact sets.

Passing to the limit in Theorem \ref{part i:thm:one-dimensional-harmonic} gives \eqref{part ii:eq:ray-har-interior}. By this estimate with $k=0$, a constant linear combination that vanishes at one point vanishes on each successive dyadic annulus and hence throughout $\widehat E$. For a relation $a_0\dd u+\sum_A a_A\alpha^A=0$, integration over the cycles dual to $[\alpha_0^A]$ gives $a_A=0$ for every $A$, and the unit flux of $u$ then gives $a_0=0$. Thus the closed forms are pointwise independent. In the Heisenberg case, taking the exterior derivative of a relation $a_0\dd u+a_1\alpha^1+a_2\alpha^2+a_3\eta=0$ gives $a_3m\alpha^1\wedge\alpha^2=0$. Since $m\neq0$ and $\alpha^1,\alpha^2$ are pointwise independent, $a_3=0$ as well. This proves the coframe assertion.
\end{proof}

We now use the coframe of Proposition \ref{part ii:prop:ray-canonical-frame} to define the developing map on the end, as in Section \ref{part i:subsec:one-dimensional-harmonic}. We let $\widetilde E$ be the universal cover of $\widehat E$. In the topological product $\widehat E=[s_0,\infty)\times P$ defined by the normal flow of $s$, the projection $(s,\xi)\mapsto\xi$ sends each point to the point of the  fiber at $s_0$ on the same flow line. Its lift $\widetilde E=[s_0,\infty)\times N\to N$ gives the functions $x,y,z$ on $\widetilde E$ by pullback of the coordinates on $N$. Write $\alpha^A=\alpha_0^A+\dd f^A$ with $f^A(x_0)=0$, and put $X=x+\widetilde f^1$ and $Y=y+\widetilde f^2$. In the $T^3$ case, we put $Z=z+\widetilde f^3$. In the Heisenberg case, we write $\eta=\theta_{\mathrm{ref}}+\dd w$ and take
$$
Z=z+\widetilde w+\frac m2(\widetilde f^1y-\widetilde f^2x).
$$
Thus, $\dd X=\widetilde\alpha^1$, $\dd Y=\widetilde\alpha^2$, and the third angular form is
$$
\widetilde\alpha^3=\dd Z\quad\text{in the} \ T^3 \text{-case},\qquad
\widetilde\eta=\dd Z+\frac m2(X\dd Y-Y\dd X)\quad\text{in the Heisenberg case}.
$$
The developing map is $\widetilde\Phi=(\widetilde u,X,Y,Z):\widetilde E\to\R\times N$. Its component functions are harmonic by the equations for $u,\alpha^A,\eta$, and the coframe property makes them local coordinates. Since the correction functions $f^A$ are single-valued on $\widehat E$, the lattice $\Gamma$ acts on $(X,Y,Z)$ by the same left translations as on $(x,y,z)$. Hence $\widetilde\Phi$ descends to a map $\widehat\Phi:\widehat E\to\R\times P$.

We now
equip $\R\times N$ with the {\it canonical affine connection $\nabla^{\aff}$; see \cite{Ruh, CFG}. More precisely, $\nabla^{\aff}$ makes all the left invariant vector fields on $N$ are parallel. Then the torsion $T_{\nabla^{\aff}}$} is also parallel. Notice that $\nabla^{\aff}$ is flat, i.e., $R_{\nabla^{\aff}} \equiv 0$. 
Since the lattice $\Gamma$ acts on $N$ by left translations, the connection naturally descends to the quotient $\dR \times P$.
Indeed, in terms of the coordinates introduced in Section \ref{part i:subsec:one-dimensional-harmonic},
the translation on $N$ is given by
\begin{align}
(x,y,z)\mapsto \left(x+a,y+b,z+c+\frac {m}{2}(bx-ay)\right),
\end{align}
where $m=0$ corresponds to the $T^3$ case.
 We denote its pullback of $\nabla^{\aff}$ by $\widehat\Phi$ to $\widehat E$ by $\nabla^0$. In the developing coordinates $(\widetilde u,X,Y,Z)$, the Christoffel symbols of $\nabla^0$ are vanishing. This gives the finite cover $\widehat E$ a natural affine structure.

\begin{lemma}\label{part ii:lem:ray-harmonic-range}
The harmonic function $u$ of Proposition \ref{part ii:prop:ray-canonical-frame} satisfies
$$
\lim_{s\to\infty}\min_{\widehat\Sigma_s}u=+\infty,\qquad u(\widehat E)=[0,\infty).
$$
\end{lemma}

\begin{proof}
We prove a logarithmic lower bound for $u_{S_0}$ on $\{s_0\leq s\leq S_0\}$ with constants independent of $S_0$. For each value $\tau$ of $u_{S_0}$, the developing map identifies $u_{S_0}^{-1}(\tau)$ with $P=\Gamma\backslash N$. Let $\dd\nu$ be the measure of mass one on $P$ induced by $\sigma^1\wedge\sigma^2\wedge\sigma^3$. Write $(g_{ab})$ for the matrix of $g$ in the harmonic coframe with $\omega^0=\dd u_{S_0}$. Recall from Section \ref{part i:subsec:one-dimensional-estimates} and \eqref{part i:eq:averaged metric} that the averaged metric $g_{\mathrm{av}}$ is given in this coframe by
$$
\overline A^{ab}(\tau)=\int_P\bigl(\sqrt{\det(g_{cd})}\,g^{ab}\bigr)(\tau,z)\dd\nu(z),\qquad
(g_{\mathrm{av}})_{ab}=(\det\overline A)^{1/2}(\overline A^{-1})_{ab}.
$$
In radial arclength $t$ for $g_{\mathrm{av}}$, with $t=s_0$ on the inner fiber, we write $g_{\mathrm{av}}=\dd t^2+G(t)$ and set $V(t)=\Vol(P,G(t))$. By \eqref{part i:eq:one-dimensional-harm-radial-problem}, the outward flux of $u_{S_0}$ through the outer fiber is one. Harmonicity gives the same flux through every level. Its expression $\overline A^{00}(\tau)$ shows that averaging preserves it. Since $\partial_t$ is the outward unit normal for $g_{\mathrm{av}}$ and $u_{S_0}$ is constant on each fiber, we have
$$
1=\int_P\partial_t u_{S_0}\dd\mu_{G(t)}=V(t)\partial_t u_{S_0}.
$$
It remains to bound $V(t)$. As an invariant metric, we have $\operatorname{Scal}(G(t))\leq0$. For the fiber mean curvature $H=(\log V)'$, \eqref{part i:eq:one-dimensional-est-constraint} and \eqref{part i:eq:one-dimensional-est-integrated-growth} give
$$
\log\frac{s_0V(t)}{tV(s_0)}
=\int_{s_0}^t\left(H(v)-\frac1v\right)\dd v\leq C.
$$
The averaged metric $g_{\mathrm{av}}$ is comparable to $g$ so $V(s_0)$ is bounded  independently of $S_0$. Hence $V(t)\leq Ct$. Integrating $\partial_t u_{S_0}=1/V(t)$ from $s_0$ to $t$ and using $cs\leq t\leq Cs$, we obtain $u_{S_0}\geq c\log(s/s_0)-C$. This bound passes to $u$ as $S_0\to\infty$. Finally, \eqref{part i:eq:one-dimensional-harm-radial-size} passes to the limit on each fixed annulus and gives $\partial_su>0$. Since $u=0$ on the inner fiber, $u$ increases from zero to infinity along every normal flow line.
\end{proof}

We now construct a comparison metric with a fixed fiber metric that is independent of the radial direction on each annulus of the harmonic function $u$, as in Corollary \ref{part i:cor:one-dimensional-harmonic-scales}. We fix a normal flow line $\gamma$ parametrized by $s$. For $j\geq0$, let $R_j=2^js_0$, $u_j=u(\gamma(R_j))$, and $\widehat\Omega_j=\{u_j\leq u\leq u_{j+1}\}$. We average the $g$-inner products of the canonical coframe $\dd u,\omega^1,\omega^2,\omega^3$ over $\widehat\Omega_j$ with respect to the Riemannian volume of $g$,  provided by Proposition \ref{part ii:prop:ray-canonical-frame}. As in the proof of Corollary \ref{part i:cor:one-dimensional-harmonic-scales}, for the averaged metric, the radial coefficient $a_j>0$ and the fiber metric $H_j=(H_j)_{AB}\sigma^A\sigma^B$ on $P$ are given by
$$
a_j^{-2}=\fint_{\widehat\Omega_j}|\dd u|_g^2\dd V_g,\qquad
(H_j^{-1})^{AB}=\fint_{\widehat\Omega_j}\langle\omega^A,\omega^B\rangle_g\dd V_g
\qquad(1\leq A,B\leq3).
$$
The mixed averages of $\dd u$ with $\omega^A$ vanish by the coarea formula, since each $\omega^A$ has zero flux through every level of $u$. The resulting comparison metric that we will use is therefore
$$
h_j=\widehat\Phi^*(a_j^2\dd\tau^2+H_j)
   =a_j^2\dd u^2+(H_j)_{AB}\omega^A\omega^B.
$$
By the smooth convergence of the harmonic coframes in Proposition \ref{part ii:prop:ray-canonical-frame}, for each fixed $j$, we may pass to the limit in \eqref{part i:eq:one-dimensional-harm-block-metric-statement} as $S_0\to\infty$, and we obtain
$$
\begin{aligned}
C^{-1}h_j&\leq g\leq Ch_j &&\text{on }\widehat\Omega_i,\quad |i-j|\leq1,\\
|(\nabla^{h_j})^k g|_{h_j}&\leq C_kR_j^{-k} &&\text{on }\widehat\Omega_j,\quad k\geq1,
\end{aligned}
$$
with constants independent of $j$.

\begin{lemma}\label{part ii:lem:ray-har-global-product}
The map $\widehat\Phi:\widehat E\to[0,\infty)\times P$ is a diffeomorphism. If $u^{-1}(\tau)$ meets $\widehat\Sigma_R$ for $R$ sufficiently large, then
$$
\diam  (u^{-1}(\tau) ) \leq C \cdot D_R=o(R),\qquad
\lambda_1(u^{-1}(\tau))\geq\frac{c}{(\diam  (u^{-1}(\tau)))^2},
$$
where $\lambda_1$ denotes the first positive eigenvalue. The flat connection $\nabla^0$ satisfies
\begin{equation}\label{part ii:eq:ray-har-affine-connection}
|\nabla_g^k(\nabla^0-\nabla_g)|_g\leq C_k r^{-1-k},\qquad k\geq0.
\end{equation}
\end{lemma}

\begin{proof}
By Lemma \ref{part ii:lem:ray-harmonic-range}, $u$ increases from zero to infinity along each flow line of $\nabla s/|\nabla s|_g^2$. Thus for every $\tau\geq0$, the level $u^{-1}(\tau)$ is a graph over the inner fiber, in the sense that each such flow line meets it exactly once. By the definition of $\widehat\Phi$, we have $\widehat\Phi^*\sigma^i=\omega^i$ for $1\leq i\leq3$, where the $\sigma^i$ are the invariant one-forms on $P$ from Section \ref{part i:subsec:one-dimensional-harmonic}. Since $(\dd u,\omega^1,\omega^2,\omega^3)$ is a coframe by Proposition \ref{part ii:prop:ray-canonical-frame}, the last three forms restrict to a coframe on $u^{-1}(\tau)$. Hence $\widehat\Phi:u^{-1}(\tau)\to\{\tau\}\times P$ is a local diffeomorphism. Since $u^{-1}(\tau)$ is compact and $P$ is connected, this local diffeomorphism is a covering. We identify $u^{-1}(\tau)$ with $P$ by the graph projection. A loop representing $\gamma\in\Gamma$ lifts to a path from $z$ to $\gamma z$ in $N$. By the $\Gamma$-equivariance of $\widetilde\Phi$, the image loop under $\widehat \Phi$ also represents $\gamma$. Thus the induced map on fundamental groups is surjective, so the covering has one sheet. It follows that $\widehat\Phi$ maps each level $u^{-1}(\tau)$ diffeomorphically onto $\{\tau\}\times P$, hence $\widehat\Phi$ is a diffeomorphism.

\

To prove the diameter and eigenvalue bounds for a level $u^{-1}(\tau)$ meeting $\widehat\Sigma_R$, it suffices to compare the induced metric on $u^{-1}(\tau)$ with $\mathsf{g}_R$ along the flow lines of $\nabla s/|\nabla s|_g^2$, since we have the corresponding estimate for $\widehat \Sigma_R$. We write the level $u^{-1}(\tau)$ as a graph $s=v(z)$ over $\widehat\Sigma_R$. Since $u=\tau$ somewhere on $\widehat\Sigma_R$, estimate \eqref{part i:eq:one-dimensional-harm-radial-size} gives
$$
|u(R,z)-\tau|\leq D_R\sup_{\widehat\Sigma_R}|\dd u|_g\leq CD_R\inf_{\{R/2\leq s\leq2R\}}\partial_su.
$$
Since $D_R=o(R)$, we may integrate this lower bound for $\partial_su$ along each flow line from $R$ to $R\pm CD_R$. This gives $u(R-CD_R,z)\leq\tau\leq u(R+CD_R,z)$, and hence $|v(z)-R|\leq CD_R$. Integrating $|\partial_s\mathsf{g}_s|_{\mathsf{g}_s}\leq C/s$ from Proposition \ref{part ii:prop:ray-geometry} between $R$ and $v(z)$ shows that $\mathsf{g}_{v(z)}$ is uniformly comparable to $\mathsf{g}_R$. A differentiation of $u(v(z),z)=\tau$ in the fiber directions gives $|\dd v|_{\mathsf{g}_{v(z)}}\leq|\dd u|_g/\partial_su\leq C$ by the same radial estimate. Since $\mathfrak N\leq C$, the induced metric on the graph therefore satisfies
$$
C^{-1}\mathsf{g}_R\leq\mathsf{g}_{v(z)}+\mathfrak N^2\dd v^2\leq C\mathsf{g}_R.
$$
Thus the intrinsic diameter of $u^{-1}(\tau)$ is comparable to $D_R$, and the Poincar\'e inequality on $\widehat\Sigma_R$ gives the eigenvalue bound.

To prove \eqref{part ii:eq:ray-har-affine-connection}, we denote
$A=\nabla^0-\nabla_g$. Fix $x\in\widehat E$ and choose constant linear
combinations $\zeta^0,\ldots,\zeta^3$ of $\omega^0 \equiv  du, \omega^1, \omega^2,\omega^3$ that
are orthonormal at $x$ with respect to $g$. Since $\nabla^0\zeta^a=0$,
\begin{align}
(\nabla_g\zeta^a)(U,V)=\zeta^a(A(U,V)).
\end{align}
By \eqref{part ii:eq:ray-har-interior}, we have that 
$|\nabla_g^j\zeta^a(x)|_g\leq C_j s(x)^{-j}$ for all $j\geq0$.
One can also obtain the higher order estimate by differentiating the above identity,
\begin{align}
|\nabla_g^k A|_g(x)
\leq C_k s(x)^{-1-k}
+C_k\sum_{i=1}^k s(x)^{-i}|\nabla_g^{k-i}A|_g(x).
\end{align}
Then
\eqref{part ii:eq:ray-har-affine-connection} immediately follows.
\end{proof}

In the following lemma, we then let $f$ be a deck transformation of the finite cover $\pi:\widehat E\to E$, which preserves the affine connection $\nabla^0$. We identify the fiber $u^{-1}(0)$ with $P$ by $\widehat\Phi$, and denote the restriction of $f$ to this fiber by $\varphi_f:P\to P$.

\begin{lemma}\label{part ii:lem:ray-finite-action}
The map $\varphi_f$ is affine, preserves the normalized Haar measure on $P$, and satisfies
$$
(\widehat\Phi\circ f\circ\widehat\Phi^{-1})(\tau,z)=(\tau,\varphi_f(z))
\qquad\text{for all }(\tau,z)\in[0,\infty)\times P.
$$
\end{lemma}

\begin{proof}
Since $\pi\circ f=\pi$, the map $f$ preserves the lifted metric $g$ and the function $s=\rho\circ\pi$. Thus $u\circ f$ has polynomial energy, vanishes on the inner fiber, and has outward flux one. By uniqueness in Proposition \ref{part ii:prop:ray-canonical-frame}, $u\circ f=u$.

We write $\alpha$ for the column of closed angular forms, with three entries in the torus case and two in the Heisenberg case. Their classes form an integral basis of $H^1(\widehat E;\mathbb Z)$. Let $A$ be the matrix determined by $f^*[\alpha]=A[\alpha]$. The entries of $f^*\alpha$ and $A\alpha$ are closed and coclosed, have polynomial energy, and have zero normal component on the inner fiber. Therefore, our uniqueness gives $f^*\alpha=A\alpha$.

In the Heisenberg case, $\dd\eta=m\alpha^1\wedge\alpha^2$ gives
$$
\dd(f^*\eta)=(\det A)m\alpha^1\wedge\alpha^2.
$$
Hence $\beta=f^*\eta-(\det A)\eta$ is closed. Write $[\beta]=b_1[\alpha^1]+b_2[\alpha^2]$. Then $\beta-b_1\alpha^1-b_2\alpha^2$ is exact and coclosed, has polynomial energy, and has zero normal component on the inner fiber. The uniqueness argument of Proposition \ref{part ii:prop:ray-canonical-frame} then gives
$$
f^*\eta=(\det A)\eta+b_1\alpha^1+b_2\alpha^2.
$$

We let $\partial_\tau$ on $\widehat E$ denote the pullback of the coordinate vector field on $[0,\infty)$ via the diffeomorphism $\widehat\Phi:\widehat E\to[0,\infty)\times P$. Then $\dd u(\partial_\tau)=1$ and $\omega^A(\partial_\tau)=0$ for $1\leq A\leq3$. Since $f^*\dd u=\dd u$ and each $f^*\omega^A$ is a linear combination of the angular forms, we have
$$
\dd u(f_*\partial_\tau)=(f^*\dd u)(\partial_\tau)=1,\qquad \omega^A(f_*\partial_\tau)=(f^*\omega^A)(\partial_\tau)=0.
$$
Thus $f_*\partial_\tau=\partial_\tau$. Following its flow from the inner fiber we get
$$
(\widehat\Phi\circ f\circ\widehat\Phi^{-1})(\tau,z)=(\tau,\varphi_f(z)).
$$
A lift of $\varphi_f$ to $N$ acts on the left-invariant coframe by a constant matrix, so it is a Lie group automorphism followed by a left translation. Hence $\varphi_f$ is affine and multiplies the Haar measure on $P$ by a constant. Integrating over $P$ shows that this constant is one.
\end{proof}

\subsection{The invariant Ricci-flat metrics}\label{part ii:subsec:ray-models}

We classify the invariant Ricci-flat metrics on $I\times P$, where $I$ is an interval and $P=\Gamma\backslash N$ is the fiber on the finite cover $\widehat{E}$. Here invariance means that the lifted metric on $I\times N$ is preserved by left translations in $N$.

\subsubsection{Dimension reduction of Einstein equations} \label{part ii:subsubsec:ray-abelian-symmetry}

We let $\Upupsilon$ be an invariant metric on $I\times P$ and write $t$ for arc length along this flow, measured from a fixed fiber. Then
$$
\Upupsilon=\dd t^2+\EuScript{G}(t),
$$
where each $\EuScript{G}(t)$ lifts to a left-invariant metric on $N$. The shape operator $S$, the mean curvature $H$, and the fiber volume $b$ satisfy
$$
S=\tfrac{1}{2}\EuScript{G}^{-1}\partial_t\EuScript{G},\qquad H=\tr S,\qquad b(t)=\Vol(P,\EuScript{G}(t)),\qquad \partial_t b = b H.
$$
For $X,Y$ tangent to a fiber, the equations $\Ric_\Upupsilon(X,Y)=0$, $\Ric_\Upupsilon(\partial_t,X)=0$, and $\Ric_\Upupsilon(\partial_t,\partial_t)=0$ are respectively equivalent to
\begin{equation}\label{part ii:eq:invariant-Ricci-flat-equation}
\partial_t S=\Ric_{\EuScript{G}}^\sharp-HS,\qquad
\diver_{\EuScript{G}}(\EuScript{G}S)=0,\qquad
\partial_t H=-\tr(S^2),    
\end{equation}
where the second equation uses that $H$ is constant on each fiber. We take the trace of the first equation gives $\partial_t H=\Scal(\EuScript{G})-H^2$, so the radial equation can equivalently be written as
\begin{equation}\label{part ii:eq:invariant-Ricci-flat-equation-radial}
H^2-\tr(S^2)=\Scal(\EuScript{G}).    
\end{equation}

\subsubsection{The torus and Heisenberg fibers}\label{part ii:subsubsec:ray-heisenberg-symmetry}

We divide the classification into two separate cases, depending on whether the fiber $P$
is the torus $\dZ^3\setminus\dR^3$ or a Heisenberg nilmanifold
$\Gamma\setminus\mathcal{H}^3$.

\begin{proposition}[$\dR^3$-invariant Ricci-flat metrics] \label{part ii:prop:ray-models}
If $N=\dR^3$, then every invariant Ricci-flat metric, up to translation and reversal of $t$, is a restriction of the flat cylinder or a Kasner metric of Section \ref{part ii:subsubsec:models-kasner}.
\end{proposition}

\begin{proof}
Each fiber is flat, so the by computations we get $\partial_t(bS)=0$ and $\partial_t b=\tr(bS)$. Thus $b$ is affine in $t$. If $\partial_t b=0$, then $H=0$ and the scalar constraint gives $S=0$. Hence $\EuScript{G}$ is constant. Otherwise, write $b=(\partial_t b)(t-t_*)$ and set $B=bS/\partial_t b$. Then $B$ is constant and
$$
S=\frac{B}{t-t_*},\qquad \tr B=\tr(B^2)=1.
$$
One can then diagonalize $B$ at one fiber and denote its eigenvalues by $p_i$.  We integrate $\partial_t\EuScript{G}=2\EuScript{G}B/(t-t_*)$ in the same invariant coframe and  get
$$
\EuScript{G}(t)=\sum_{i=1}^3\EuScript{A}_i^2|t-t_*|^{2p_i}(\sigma^i)^2,\qquad \sum_{i=1}^3p_i=\sum_{i=1}^3p_i^2=1.
$$
\end{proof}

In the Heisenberg case, we denote by $b(t)$ the volume of the fiber $P$ of the invariant metric and we need the following change of coordinates. We define $u$, up to an additive constant, by $\dd u/\dd t=1/b(t)$. Then
$$
\Delta_\Upupsilon u=\frac{1}{b}\partial_t(b\partial_t u)=0,\qquad \int_P\partial_t u\dd\mu_{\EuScript{G}(t)}=b(t)\partial_tu=1.
$$
Thus this $u$ is our increasing radial harmonic coordinate of flux one for $\Upupsilon$.

\begin{proposition}\label{part ii:prop:ray-nil-models}
If $N=\mathcal H^3$, every invariant Ricci-flat metric is diagonal in a fixed invariant coframe and has the form \eqref{part ii:eq:Bianchi II models} in the coordinate $u$. The parameters are $\EuScript{B}_0,\EuScript{C}_0>0$ and $\lambda,\mu\in\R$, and the positive function $\EuScript{W}$ satisfies
\begin{equation}\label{part ii:eq:ray-mod-harmonic-ode}
(\EuScript{W}')^2=m^2+4\lambda\mu\EuScript{W}^2,\qquad \EuScript{W}''=4\lambda\mu\EuScript{W},
\end{equation}
where primes denote differentiation in $u$, and $m$ is the Euler number for $P=\Gamma\backslash N$. 
\end{proposition}

\begin{proof}
At one fiber choose an invariant orthonormal frame $e_1,e_2,e_3$ with $e_3$ central and $[e_1,e_2]=\kappa e_3$. Write $S_{ij}=\langle Se_i,e_j\rangle_{\EuScript{G}}$. The Koszul formula gives
$$
\big(\diver_{\EuScript{G}}(\EuScript{G}S)(e_i)\big)_{i=1}^3=(\kappa S_{23},-\kappa S_{13},0),\qquad
\Ric_{\EuScript{G}}^\sharp=\tfrac12\kappa^2\operatorname{diag}(-1,-1,1).
$$
Since $\kappa\ne0$, the mixed Ricci equations $\Ric_\Upupsilon(\partial_t,e_i)=0$ give $S_{13}=S_{23}=0$. Choose $e_1,e_2$ to diagonalize $S$ on the orthogonal complement of the center. For every metric diagonal in this fixed frame, the Ricci endomorphism is diagonal as well. Uniqueness for the evolution equations therefore keeps $\EuScript{G}(t)$ and $S(t)$ diagonal. As before, we choose that $\sigma^3$ has period one on the oriented central circle and $\sigma^1\wedge\sigma^2$ has integral one on the base torus. Then $\dd\sigma^3=m\sigma^1\wedge\sigma^2$.

We write $\EuScript{G}(t)=\sum_{i=1}^3 f_i(t)^2(\sigma^i)^2$ and put $q_i=\log f_i$. The eigenvalues of $S$ are $\partial_t q_i$. In the orthonormal frame obtained by dividing the dual fields by their lengths $f_i$, we have $\kappa(t)=-mf_3/(f_1f_2)$ and $b=f_1f_2f_3$. Since $\partial_t b=bH$, the tangential Ricci equations give
$$
\partial_t(b\partial_t q_1)=\partial_t(b\partial_t q_2)=-\partial_t(b\partial_t q_3),\qquad
\partial_t(b\partial_t q_3)=\tfrac12 b\kappa^2.
$$
Thus $b\partial_t(q_1+q_3)=\lambda$ and $b\partial_t(q_2+q_3)=\mu$ for constants $\lambda,\mu$. Substituting these first integrals into $H^2-\tr(S^2)=\Scal(\EuScript{G})=-\kappa^2/2$ and using $b^2\kappa^2=m^2e^{4q_3}$ gives
$$
(b\partial_t q_3)^2=\lambda\mu+\tfrac14m^2e^{4q_3}.
$$

In the unit-flux coordinate $u$ we have $\partial_u=b\partial_t$. Hence $q_1+q_3=\lambda u+\log\EuScript{B}_0$ and $q_2+q_3=\mu u+\log\EuScript{C}_0$. The equations for $q_3$ become
$$
q_3''=\tfrac12m^2e^{4q_3},\qquad (q_3')^2=\lambda\mu+\tfrac14m^2e^{4q_3}.
$$
Setting $\EuScript{W}=e^{-2q_3}$ we get \eqref{part ii:eq:ray-mod-harmonic-ode} and
$$
(f_1,f_2,f_3)=\big(\EuScript{B}_0e^{\lambda u}\sqrt{\EuScript{W}},\EuScript{C}_0e^{\mu u}\sqrt{\EuScript{W}},\EuScript{W}^{-1/2}\big).
$$
Substituting these lengths and $\dd t=f_1f_2f_3\dd u$ into $\Upupsilon$ gives \eqref{part ii:eq:Bianchi II models}. 
\end{proof}

\subsubsection{The complete ends} Now we determine which models may serve as an asymptotic end of a complete Ricci-flat four-manifold.

\begin{proposition}\label{part ii:prop:ray-complete-models}
The invariant Ricci-flat ends of infinite radial arclength are, up to translation and reversal of $t$, the flat cylinder, the Kasner ends, and the $\sinh$, $\ALH^*$, and $\log$ Bianchi II ends of Section \ref{part ii:subsec:models-one-dimensional}. On each such end, for all sufficiently large $t$,
$$
|S|_{\EuScript{G}}+|\kappa|\leq Ct^{-1},\qquad |\nabla_\Upupsilon^j\Rm_\Upupsilon|_\Upupsilon\leq C_jt^{-2-j}\qquad(j\geq0),
$$
where $\kappa=0$ on the torus.
\end{proposition}

\begin{proof}
The flat cylinder extends to infinite arclength in either direction. For Kasner the complete direction is $|t-t_*|\to\infty$. For a Heisenberg fiber, one can solve \eqref{part ii:eq:ray-mod-harmonic-ode} on the maximal interval where $\EuScript{W}>0$. After we translate $u$ and choose a sign for $u$, the solutions are the following. 
$$
\EuScript{W}(u)=
\begin{cases}
\dfrac{|m|}{2\sqrt{\lambda\mu}}\sinh\big(2u\sqrt{\lambda\mu}\big), & \lambda\mu>0,\\[4pt]
|m|u, & \lambda\mu=0,\\[2pt]
\dfrac{|m|}{2\sqrt{-\lambda\mu}}\sin\big(2u\sqrt{-\lambda\mu}\big), & \lambda\mu<0.
\end{cases}
$$
From these formulas, infinite radial arclength occurs precisely as $u\to\infty$ when $\sinh$ Bianchi II for $0<\lambda\leq\mu$, $\ALH^*$ Bianchi II for $\lambda=\mu=0$, and $\log$ Bianchi II for $\lambda=0<\mu$.

These explicit formulas give $|\partial_t\log f_i|+|\kappa|\leq C/t$. Since the eigenvalues of $S$ are $\partial_t\log f_i$, this gives the first estimate. In the invariant orthonormal frame, the connection coefficients are linear in $\partial_t\log f_i$ and $\kappa$. These quantities depend only on $t$, and a direct computation then gives $|\nabla_\Upupsilon^j\Rm_\Upupsilon|_\Upupsilon\leq C_jt^{-2-j}$ by induction on $j$.
\end{proof}

For the quotient by the given lattice, the flat Kasner and $\log$ Bianchi II ends have the lattice conditions of Section \ref{part ii:subsec:models-one-dimensional}. In the flat Kasner case with $p_1=1$, the cone is a ray precisely when $\ker\sigma^1$ has dense image in $P$. In the $\log$ Bianchi II case, the cone is a ray precisely when the line $\ker\sigma^2\subset\R^2$ has dense image in the base torus. In all the other complete cases the fiber diameter is $o(t)$ and the cone is a ray.

\subsubsection{Comparison in fixed harmonic coordinates}\label{part ii:subsubsec:ray-initial-data}

We now return to the setting of gravitational instanton $M$ whose asymptotic cone is a  ray.
Let $E$ be its end, and let $(\widehat{E}, g)$ be a finite cover, where one has the harmonic function $u$ and the map $\widehat\Phi$ constructed from $g$ in Section \ref{part ii:subsec:ray-harmonic}. With the diffeomorphism $\widehat\Phi:\widehat E\to [0,\infty)\times P$, we pull back the canonical flat affine connection $\nabla^{\Aff}$ on $[0,\infty)\times P$, and then we obtain the flat connection $\nabla^0$ on $\widehat E$. This gives us the affine structure on $\widehat E$. The diffeomorphism $\widehat \Phi$ also provides a canonical $\mathcal{N}$-structure, which corresponds to the local left translations on $u^{-1}(\tau)$ pulled back from the local left translations on $P$. By the definition of our developing map $\widetilde\Phi:\widetilde E\to [0,\infty)\times N$ with $(\tau,x,y,z)$ parametrizing the product $[0,\infty)\times N$, the coordinates $(\tau,x,y,z)$ is harmonic for $\widetilde\Phi_*g$.

For any interval $I\subset[0,\infty)$, $\widehat \Phi$ identifies $u^{-1}(I)$ with $I\times P$. On this same product we look for a second metric $\Upupsilon$, which is {\it invariant} under left translations on the $I\times N$, Ricci-flat, and has $(\tau,x,y,z)$ as harmonic coordinates. Section \ref{part ii:subsubsec:ray-annular-model} will use these equations to construct an invariant Ricci-flat metric approximating $g$ on each annulus. Section \ref{part ii:subsubsec:ray-stabilization} will use continuous dependence on the initial data to compare the resulting metrics on overlapping annuli.

Let $\sigma^1,\sigma^2,\sigma^3$ be the invariant coframe of Section \ref{part i:subsec:one-dimensional-harmonic}, with dual fields $E_1,E_2,E_3$. Under our product identification, every invariant metric has the form
$$
\Upupsilon=a^2\dd u^2+Q_{ij}(\sigma^i+v^i\dd u)(\sigma^j+v^j\dd u),
$$
where $a>0$, the positive definite matrix $Q=(Q_{ij})$, and the coefficients of $v=v^iE_i$ depend only on $u$. The induced metric on a fiber is $Q_{ij}\sigma^i\sigma^j$, and its unit normal towards increasing $u$ is $\nu=a^{-1}(\partial_u-v)$. Since $\sigma^1\wedge\sigma^2\wedge\sigma^3$ has integral one on $P$, the fiber volume is $b=\sqrt{\det Q}$. Thus the flux of $u$ for $\Upupsilon$ is $\int_P\dd u(\nu)\dd\mu_Q=b/a$.

Since $E_i$ are dual to the coframe $\sigma^i$, they are given by
$$
(E_1,E_2,E_3)=
\begin{cases}
(\partial_x,\partial_y,\partial_z), & N=\R^3,\\[2pt]
\big(\partial_x+\tfrac{m}{2}y\partial_z,\partial_y-\tfrac{m}{2}x\partial_z,\partial_z\big), & N=\mathcal H^3.
\end{cases}
$$
These formulas give $E_iE_jf+E_jE_if=0$ for each $f=x,y,z$. The volume density of $\Upupsilon$ in the fixed coframe is $ab$, and each $E_i$ has zero divergence with respect to Haar measure. Thus the functions $u$ and $f=x,y,z$ being harmonic is equivalent to 
$$
\partial_u(b/a)=0,\qquad
\sum_{i=1}^3\partial_u\big((b/a)v^i\big)E_if=0\qquad(f=x,y,z).
$$
These equations hold precisely when $b/a$ and $v^1,v^2,v^3$ are constant. In that case $u$ has constant flux $b/a$ for $\Upupsilon$, so $ua/b$ is the true unit-flux radial harmonic coordinate up to an additive constant. In the following we allow this $u$ to have non-unit flux for simplicity.

For an invariant metric $\Upupsilon$, Ricci-flatness and harmonicity of the fixed coordinates $(u,x,y,z)$ are then equivalent to a first-order evolution system in $u$ with two conditions on the initial data. Let $S$ be the shape operator of the fibers with respect to $\nu$, and we set $H=\tr S$. By direct computation, the definition of $S$, the tangential Ricci equation, and the harmonic coordinate equations give
$$
\begin{aligned}
\partial_u Q&=2aQS+\mathcal L_vQ, &
\partial_u S&=a(\Ric_Q^\sharp-HS)+\mathcal L_vS,\\
\partial_u a&=a^2H, &
\partial_u v&=0.
\end{aligned}
$$
The radial and mixed Ricci equations hold along a solution precisely when, at one level $u=u_0$,
\begin{equation}\label{part ii:eq:initial condition}
    H^2-\tr(S^2)=\Scal(Q),\qquad \diver_Q(QS)=0,
\end{equation}
since the evolution preserves both identities. Thus any initial data $(a,v,Q,S)$ satisfying these two conditions, with $a>0$, $Q$ positive definite, and $S$ self-adjoint with respect to $Q$, determine a unique solution for $u$ near $u_0$. The resulting metric is Ricci-flat and has the prescribed harmonic coordinates.

Finally, let $\mathbf y_i=(a_i,v_i,Q_i,S_i),\ i=1,2$ be two solutions of the evolution system on a compact interval $I_0$ containing $u_0$. Gronwall's inequality and the evolution equations then give
$$
\|\mathbf y_1-\mathbf y_2\|_{C^1(I_0)}\leq C|\mathbf y_1(u_0)-\mathbf y_2(u_0)|,
$$
where $C$ depends only on the length of $I_0$ and on uniform upper bounds for $a_i$, $a_i^{-1}$, $|v_i|$, $|Q_i|$, $|Q_i^{-1}|$, and $|S_i|$ on $I_0$.

\subsection{Comparison with invariant metrics on annuli} \label{part ii:subsec:ray-comparison}

Recall that in the previous Section \ref{part ii:subsubsec:ray-initial-data}, we have the evolution system setup for invariant Ricci-flat metrics. For the orginal Ricci-flat metric $g$ on the finite cover $\widehat E$,  we will first prove that comparing to its average $\check g$ along the collapsing fiber, the error $q \equiv g-\check g$ decays faster than any polynomial rate. Then for each scale, with the evolution system setup, we will construct a comparing invariant Ricci-flat metric, with a small modification of the data associated to $\check g$ on a fiber as the initial data.

We use the diffeomorphism $\widehat{\Phi}:\widehat{E} \to [0,\infty)\times P$ and the annuli $\widehat\Omega_j=\{u_j\leq u\leq u_{j+1}\}$ of Section \ref{part ii:subsec:ray-harmonic}, where $R_j=2^js_0$. At scale $R_j$ we use $g_j=R_j^{-2}g$, the radial coordinate $a_j(u-u_j)/R_j$, and an invariant angular coframe orthonormal for $R_j^{-2}H_j$.

\subsubsection{The fiber mean zero part}\label{part ii:subsubsec:ray-averaging-in-the-fixed-harmonic-frame}

We let $\Pi$ denote the operation of averaging a tensor under the $\mathcal N$-structure. More precisely, $\Pi$ stands for averaging the coefficients of a tensor in the coframe $\dd u,\sigma^1,\sigma^2,\sigma^3$ over each copy of $P$ with respect to Haar measure of total mass one. Via the diffeomorhism $\widehat\Phi$,  $\sigma^A$ is identified with $\omega^A$ on $\widehat E$. We take
$$
\check g=\Pi g,\qquad q=g-\check g,\qquad \check g_j=R_j^{-2}\check g,\qquad q_j=R_j^{-2}q.
$$
The averaged metric $\check g$ is invariant, and every coefficient of $q$ has fiber mean zero. The projection $\Pi$ commutes with constant changes of coframe and with radial differentiation. On each fiber, $\Pi$ is the $L^2$-orthogonal projection onto the invariant tensors with respect to the invariant metric $\check g_j$.

To obtain the refined decay rate of the error $q_j$, an effective idea is to carry out linear estimate with respect to a gauged Ricci tensor.
For this, we will consider the following gauged  operators.
Let $h$ be any smooth Riemannian metric on $\widehat\Omega_j$, and let $\nabla^0$ be the flat affine connection constructed in Section \ref{part ii:subsec:ray-geo}. By Lemma \ref{part ii:lem:ray-har-global-product}, $\nabla^0$ satisfies \eqref{part ii:eq:ray-har-affine-connection}.
We now define following operators in terms of $\nabla^0$,
\begin{align}
\mathcal B(h)=\tr_h(\nabla^h-\nabla^0),\qquad \mathscr R(h)=\Ric(h)-\tfrac12\mathcal L_{\mathcal B(h)}h. \label{e:gauged-Ricci-operator}
\end{align}
In the affine coordinates $(\widetilde u,X,Y,Z)$ on the universal cover, the operator $\mathscr R(h)$ is elliptic with principal part $-\tfrac12 h^{ab}\partial_a\partial_b h$. 
The Christoffel symbols of $\nabla^0$ satisfy
$\Gamma^k_{ij}(\nabla^0)=-\Gamma^k_{ji}(\nabla^0)$, and thus
$h^{ij}\Gamma^k_{ij}(\nabla^0)=0$ for every $h$. Therefore,
\begin{align}
\mathcal{B}(h) = - \sum\limits_{i = 0}^3 (\Delta_h \xi^i) \frac{\p}{\p \xi^i}.
\end{align}
So it follows that $\mathcal B(h)=0$ precisely when the coordinates are harmonic for $h$. By Proposition \ref{part ii:prop:ray-canonical-frame}, the coordinates 
 $(\widetilde u,X,Y,Z)$ 
are $g_j$-harmonic, and thus $\mathcal B(g_j)=0$. Furthermore, Ricci-flatness of $g_j$ implies that $\mathscr R(g_j)=0$.

Using the guaged operator $\mathscr{R}$, we obtain the refined estimate of the error $q_j$ in
the proposition below.

\begin{proposition}\label{part ii:prop:ray-averaging}
For every integer $k\geq0$ and every $A>0$,
\begin{equation}\label{part ii:eq:ray-cmp-rapid-average}
\|q_j\|_{C^k(\widehat\Omega_j)}
+\|\Ric(\check g_j)\|_{C^k(\widehat\Omega_j)}
+\|\mathcal B(\check g_j)\|_{C^k(\widehat\Omega_j)}
\leq C_{k,A}R_j^{-A}.
\end{equation}
\end{proposition}

\begin{proof}
We consider the metric $g_j$ on the union of three adjacent annulus $\widehat\Omega_{j-1}\cup\widehat\Omega_j\cup\widehat\Omega_{j+1}$. We let $\delta_j$ be the largest intrinsic diameter, measured in $g_j$, of a fiber of $u$ in $\widehat\Omega_{j-1}\cup\widehat\Omega_j\cup\widehat\Omega_{j+1}$. By Lemma \ref{part ii:lem:ray-har-global-product}, $\delta_j\to0$. The metrics $\check g_j+\theta q_j$, $0\leq\theta\leq1$, are uniformly equivalent to $R_j^{-2}h_j$ on the three annuli and have uniform $C^k$ bounds for every $k\geq0$.

We show that the $L^2$ norm of $q_j$ on $\widehat\Omega_j$ is controlled by its $L^2$ norm on the two neighbouring annuli, with a factor tending to zero as $j\to\infty$. Since $g_j=\check g_j+q_j$ and $\mathscr R(g_j)=0$, we have
$$
\int_0^1 D\mathscr R_{\check g_j+\theta q_j}(q_j)\dd\theta
=\mathscr R(g_j)-\mathscr R(\check g_j)
=-\mathscr R(\check g_j).
$$
The right-hand side is invariant because the local left translations preserve both $\check g_j$ and $\nabla^0$. We then choose a cutoff function $\zeta$ depending only on $u$, equal to one on $\widehat\Omega_j$, supported in the three annuli, and satisfying $|\dd\zeta|_{g_j}\leq C$. We take the $\check g_j$-inner product of the above with $\zeta^2q_j$ and integrate over the three annuli. The integral of the right-hand side vanishes since on each fiber $\mathscr R(\check g_j)$ is invariant and $\zeta^2q_j$ has mean zero, thus
$$
\int_0^1\int
\big\langle D\mathscr R_{\check g_j+\theta q_j}(q_j),\zeta^2q_j\big\rangle_{\check g_j}
\dd V_{\check g_j}\dd\theta=0.
$$
The principal part of the linearized operator is uniformly elliptic for $0\leq\theta\leq1$. Integrating by parts and using Young's inequality to absorb the terms linear in $\zeta|\nabla^{\check g_j}q_j|_{\check g_j}$ gives
$$
\int \zeta^2|\nabla^{\check g_j}q_j|_{\check g_j}^2\dd V_{\check g_j}
\leq C\int \bigl(\zeta^2+|\dd\zeta|_{\check g_j}^2\bigr)|q_j|_{\check g_j}^2\dd V_{\check g_j}.
$$
By Lemma \ref{part ii:lem:ray-har-global-product} and the uniform comparison of $g_j$ and $\check g_j$, the Poincar\'e inequality for the metric induced by $\check g_j$ on each fiber has constant at most $C\delta_j^2$ because of the eigenvalue bound. We apply this Poincar\'e inequality to $q_j$ on each fiber and multiply by  by $\zeta^2$ then integrate in the radial direction, and get
$$
\int \zeta^2|q_j|_{\check g_j}^2\dd V_{\check g_j}
\leq C\delta_j^2\int \zeta^2\bigl(|\nabla^{\check g_j}q_j|_{\check g_j}^2+|q_j|_{\check g_j}^2\bigr)\dd V_{\check g_j}.
$$
Substituting the preceding gradient estimate and absorbing $C\delta_j^2\int\zeta^2|q_j|_{\check g_j}^2\dd V_{\check g_j}$ for large $j$ leaves only the term containing $|\dd\zeta|_{\check g_j}^2$. Since $\zeta=1$ on $\widehat\Omega_j$ and $\dd\zeta$ is supported in the two neighbouring annuli, we obtain
$$
\int_{\widehat\Omega_j}|q_j|_{\check g_j}^2\dd V_{\check g_j}
\leq C\delta_j^2\int_{\widehat\Omega_{j-1}\cup\widehat\Omega_{j+1}}|q_j|_{\check g_j}^2\dd V_{\check g_j}.
$$

We put $\mathcal{Q}_j=\fint_{\widehat\Omega_j}|q|_g^2\dd V_g$. The three annuli clearly have comparable volumes. Since $|q_j|_{g_j}=|q|_g$, the preceding estimate gives
$$
\mathcal{Q}_j\leq C\delta_j^2(\mathcal{Q}_{j-1}+\mathcal{Q}_{j+1}).
$$
From this, since $\delta_j\to0$, it is simple to conclude $\mathcal{Q}_j=O(R_j^{-A})$ for any $A>0$. We then fix $x\in\widehat\Omega_j$ and a lift $\widetilde x$ to the universal cover. Let $B$ be a ball centred at $\widetilde x$ in the lift of $g_j=R_j^{-2}g$. whose radius is independent of $x$ and $j$, and is sufficiently small so that $B$ projects into $\widehat\Omega_{j-1}\cup\widehat\Omega_j\cup\widehat\Omega_{j+1}$. By \eqref{part i:eq:one-dimensional-geo-lifted-fiber-integral}, after scaling by $R_j$ and integrating along the radial direction, we have
$$
\int_B |\mathcal{Q}_j|_{g_j}^2\dd V_{g_j}\leq C(\mathcal{Q}_{j-1}+\mathcal{Q}_j+\mathcal{Q}_{j+1}).
$$
The right-hand side decays faster than every power of $R_j^{-1}$. Since we have uniform $C^k$ bound on $q_j$, it then follows $\|q_j\|_{C^k(\widehat\Omega_j)}\leq C_{k,A}R_j^{-A}$ for every $k\geq0$ and $A>0$. The same decay follows for $\Ric(\check g_j)$ and $\mathcal B(\check g_j)$ by comparison with $g_j$, since $q_j=g_j-\check g_j$.
\end{proof}

\subsubsection{An invariant model on each annulus}\label{part ii:subsubsec:ray-annular-model}

In the next step, for each scale $j$, we construct an invariant Ricci-flat metric $g_{0,j}$ on $\widehat\Omega_{j-1}\cup\widehat\Omega_j\cup\widehat\Omega_{j+1}$ to compare with $g_j$. Recall that our diffeomorphism $\widetilde\Phi:\widetilde E\to [0,\infty)\times N$ is given by the harmonic functions $(\widetilde u,X,Y,Z)$.

\begin{proposition}\label{part ii:prop:ray-annular-model}
For each sufficiently large $j$ there is an invariant Ricci-flat metric $g_{0,j}$ on $\widehat\Omega_{j-1}\cup\widehat\Omega_j\cup\widehat\Omega_{j+1}$, for which the fixed developing coordinates $(\widetilde u,X,Y,Z)$ on $\widetilde\Omega_{j-1}\cup\widetilde\Omega_j\cup\widetilde\Omega_{j+1}$ are harmonic. On this union, for every integer $k\geq0$ and every $A>0$,
$$
\|R_j^{-2}(g-g_{0,j})\|_{C^k}\leq C_{k,A}R_j^{-A}.
$$
\end{proposition}

\begin{proof}
We choose one $u$-level in the interior of $\widehat\Omega_j$. Let $Q$ be the metric induced on this fiber by $\check g_j$, and we let $\nu$ be the unit normal pointing towards increasing $u$. As in Section \ref{part ii:subsubsec:ray-initial-data}, we write $\partial_u=a\nu+v$, where $a>0$ and $v$ is tangent to the fiber. Let $S$ be the shape operator and $H=\tr S$. At this level we keep $a,v,Q$ fixed and adjust $S$ to satisfy the initial identities for the radial and mixed Ricci equations.

We first modify $S$ at the chosen fiber so that the mixed identity in \eqref{part ii:eq:initial condition} holds exactly, while keeping the error in the scalar identity of order $O(R_j^{-A})$ for every $A>0$. For the original $S$, the traced Gauss equation and \eqref{part ii:eq:ray-cmp-rapid-average} give
$$
H^2-\tr(S^2)-\Scal(Q)=2\Ric(\check g_j)(\nu,\nu)-\Scal(\check g_j)=O(R_j^{-A}).
$$
On the torus, $\diver_Q(QS)=0$ holds for all invariant data, so we set $S'=S$ unchanged. In the Heisenberg case, we choose a $Q$-orthonormal invariant frame with $e_3$ central and $[e_1,e_2]=\kappa e_3$, and write $S_{ab}=Q(Se_a,e_b)$. By Proposition \ref{part ii:prop:ray-nil-models}, the mixed identity is equivalent to $S_{13}=S_{23}=0$. We therefore define a new $S'$, by setting these entries and their transposes equal to zero in our original $S$. To estimate $|S'-S|_Q$, the Codazzi equation gives
$$
|\kappa|\sqrt{S_{13}^2+S_{23}^2}\leq C|\Ric(\check g_j)|_{\check g_j}.
$$
We then need to bound $|\kappa|$ from below. The fiber metrics $R_j^{-2}H_j$ and $R_{j+1}^{-2}H_{j+1}$ are uniformly equivalent. Therefore the norm of the Lie bracket at scale $R_{j+1}$ is at least a fixed positive multiple of its norm at scale $R_j$. Since the bracket is non-zero and $R_j=2^js_0$, we can iterate this and get a lower bound $cR_j^{-p}$ for some $p>0$ for $|\kappa|$. Applying \eqref{part ii:eq:ray-cmp-rapid-average} with exponent $A+p$ now gives $|S_{13}|+|S_{23}|=O(R_j^{-A})$ for every $A>0$. Setting these entries and their transposes equal to zero preserves $H$ and decreases $\tr(S^2)$ by $2(S_{13}^2+S_{23}^2)$. Thus $S'$ satisfies the mixed identity $\diver_Q(QS')=0$ exactly. Since $\tr S'=H$ and $\tr((S')^2)=\tr(S^2)-2(S_{13}^2+S_{23}^2)$, we still have $H^2-\tr((S')^2)-\Scal(Q)=O(R_j^{-A})$ for every $A>0$.

Now we eventually revise $S$ to a $\widetilde S$, such that  $(a,v,Q,\widetilde S)$ satisfies \eqref{part ii:eq:initial condition}. We write $S'=\frac H3\Id+T$ with $\tr T=0$. If $T\ne0$, we define
$$
\widetilde S=\frac H3\Id+\frac{\sqrt{2H^2/3+\kappa^2/2}}{|T|_Q}T.
$$
If $T=0$, we take $\widetilde S$ to be $\frac H3\Id$ plus any trace-free $Q$-self-adjoint endomorphism of norm $\sqrt{2H^2/3+\kappa^2/2}$, preserving the central line in the Heisenberg case. In either case, $\tr\widetilde S=H$ and $H^2-\tr(\widetilde S^2)=-\kappa^2/2=\Scal(Q)$. The mixed identity is automatic on the torus and holds in the Heisenberg case because $\widetilde S$ preserves the central line. Thus both initial identities hold. Moreover,
$$
|\widetilde S-S'|_Q
=\left|\sqrt{2H^2/3+\kappa^2/2}-|T|_Q\right|
\leq \sqrt{\left|H^2-\tr((S')^2)-\Scal(Q)\right|}.
$$
Applying the preceding scalar error estimate with exponent $2A$ and using the bound for $|S'-S|_Q$ we get $|\widetilde S-S|_Q=O(R_j^{-A})$ for every $A>0$.

\

By Section \ref{part ii:subsubsec:ray-initial-data}, the data $(a,v,Q,\widetilde S)$ determine an invariant Ricci-flat metric near the chosen $u$-level for which the fixed coordinates are harmonic. We then show it is defined on the whole three annuli. This follows from that $\check g_j$ almost satisfies the evolution equation since it is almost Ricci-flat. On all three annuli, $\check g_j$ satisfies the same evolution system up to an error of order $O(R_j^{-A})$ in every $C^k$ norm, for every $A>0$. The initial data differ only by $\widetilde S-S=O(R_j^{-A})$. By integrating the evolution system, we get the desired existence and bounds.
\end{proof}

\subsubsection{Convergence to one model on the end}\label{part ii:subsubsec:ray-stabilization}

We now show that there is a Ricci-flat metric $g_0$ invariant along the fiber that approximates $g$ in a faster than any polynomial rate on the finite cover. The metric $g_0$ will be defined on the end $\{u>C\}\subset\widehat E$ for a large constant $C$. Then we show it descends to the original end. Recall that our annulus $\widehat\Omega_j=\{u_j\leq u\leq u_{j+1}\}$.

\begin{theorem}\label{part ii:thm:ray-stabilization}
There is a unique invariant Ricci-flat metric $g_0$ for which the coordinates $(u,X,Y,Z)$ on $\widetilde E$ are harmonic and, for every $A>0$ and integer $k\geq0$,
\begin{equation}\label{part ii:eq:ray-cmp-single-model}
|\nabla_g^k(g-g_0)|_g\leq C_{k,A}r^{-k-A},
\end{equation}
where $r(\cdot) = d_g(\cdot, p)$ is the distance to a fixed reference point $p\in \widehat{E}$. 
In its normal coordinates $g_0=\dd t^2+\EuScript{G}(t)$, the arc length $t$ is comparable to $r$.
\end{theorem}

\begin{proof}
We construct $g_0$ by an exhaustion argument and we will extend the metrics $g_{0,n}$ of Proposition \ref{part ii:prop:ray-annular-model} inward to a common $u$-level. Then taking a limit, one obtains $g_0$. For two invariant metrics $h_1,h_2$, let $d_j(h_1,h_2)$ denote the norm of the difference of their data $(a,v,Q,S)$ at $u=u_j$, measured in the scale at $R_j$, with the fiber metric $R_j^{-2}H_j$. Since $g_{0,j}$ and $g_{0,j+1}$ both approximate $g$ on their overlap and the data depend on the metric and its first derivatives, Proposition \ref{part ii:prop:ray-annular-model} gives, for every $A>0$,
$$
d_{j+1}(g_{0,j},g_{0,j+1})\leq C_A R_j^{-A}.
$$

Fix $n>j$ and we would like to continue $g_{0,n}$ inward from $u_n$. Suppose that $g_{0,n}$ is defined at the scale of $j+1$. At $u_{j+1}$, the difference between $g_{0,n}$ and $g_{0,j}$ is
$$d_{j+1}(g_{0,n},g_{0,j})\leq d_{j+1}(g_{0,n},g_{0,j+1})+C_AR_{j}^{-A}.$$
If $d_{j+1}(g_{0,n},g_{0,j})$ is sufficiently small, by integrating the evolution system of Section \ref{part ii:subsubsec:ray-initial-data}, $g_{0,n}$ extends to $u_j$ and the difference is bounded as
$$d_j(g_{0,n},g_{0,j})\leq Ld_{j+1}(g_{0,n},g_{0,j}),$$
with a constant $L$ independent of $j$. We choose $A$ large enough so that $L2^{-A}<1$. We then iterate from $u_n$ and using $R_\ell=2^{\ell-j}R_j$ gives
\begin{equation}\label{part ii:eq:invariant-metric-control-scale-j}
    d_j(g_{0,n},g_{0,j})\leq LC_A\sum_{\ell=j}^{n-1}L^{\ell-j}R_\ell^{-A}\leq \frac{LC_A}{1-L2^{-A}}R_j^{-A}.    
\end{equation}
Since this bound is independent of $n$, by choosing $J$ sufficiently large, we can keep $g_{0,n}$ and $g_{0,j}$ close at every step. By induction, this gives the estimate and continues every $g_{0,n}$ down to $u_J$. At $u_J$, the $(a,v,Q,\widetilde S)$ for $g_{0,n}$ lie in a compact set. By passing to a subsequence as $n\to\infty$, the $g_{0,n}$ converges to a limit invariant Ricci-flat metric $g_0$ on $\{u>u_J\}\subset\widehat E$ for which the fixed coordinates $(\widetilde u,X,Y,Z)$ are harmonic. The control \eqref{part ii:eq:ray-cmp-single-model} comes from taking the limit of \eqref{part ii:eq:invariant-metric-control-scale-j}.

For uniqueness, suppose $h$ is another invariant Ricci-flat metric satisfying the same harmonic coordinate condition and decay estimate. Then we have $d_n(h,g_0)\leq C_A R_n^{-A}$ for every $A>0$. For each fixed sufficiently large $j$, we have
$$
d_j(h,g_0)\leq L^{n-j}d_n(h,g_0)
\leq C_A R_j^{-A}(L2^{-A})^{n-j}.
$$
Choosing $A$ with $L2^{-A}<1$ and letting $n\to\infty$ gives equality of the data at $u_j$. Uniqueness for the evolution system then gives $h=g_0$.
\end{proof}

\begin{corollary}\label{part ii:cor:ray-model-descent}
The finite covering group acts freely by isometries of $g_0$, hence the metric $g_0$ descends to the end $E$.
\end{corollary}
\begin{proof}
By Lemma \ref{part ii:lem:ray-finite-action},
every deck transformation $f \in \pi_1(P)$
fixes $u$ and preserves the flat affine connection $\nabla^0$. Then $f^*g_0$ is an $\mathcal{N}$-invariant Ricci-flat metric.
Moreover, we have $\mathcal B(f^*g_0)=f^*\mathcal B(g_0)=0$. Therefore,  the same developing
coordinates are harmonic for the pull-back metric $f^*g_0$. 
Since $f^*g=g$, the metric $f^*g_0$ satisfies
\eqref{part ii:eq:ray-cmp-single-model}. The uniqueness property in the preceding theorem
implies that $f^*g_0=g_0$. The identification of
Lemma \ref{part ii:lem:ray-har-global-product} intertwines this action with
the original free deck transformation. Therefore, this induces the quotient diffeomorphism.
\end{proof}

\subsection{Decay rates and proof of the theorem}\label{part ii:subsec:ray-spectral}

This subsection will provide refined estimates for the asymptotics of the Ricci-flat $g$ to the invariant Ricci-flat metric $g_0$ obtained in Theorem \ref{part ii:thm:ray-stabilization}. We work on $\{u>C\}\subset\widehat E$ and we write $g_0=\dd t^2+\EuScript{G}(t)$ on $(t_0,\infty)\times P$, with $P=\Gamma\backslash N$ and $t = t(u)$.

Here we outline the proof of the refined error estimate. 
To estimate the error $g-g_0$,
we use the fiberwise averaging operator $\Pi$
from Section \ref{part ii:subsec:ray-comparison}. 
Let $\check g=\Pi g$ be the invariant metric obtained by averaging $g$  along the collapsing fiber, and let $q=g-\check g$ be the difference from the invariant metric. 
 We now take the decomposition
 \begin{align*}
g - g_0 = \underbrace{g-\check g}_{\text{fiber mean-zero part}}
+\underbrace{\check g-g_0}_{\mathcal{N}-\text{invariant part}},
\end{align*}
 where the coefficients of $q$ in the invariant coframe have zero average
on each fiber, and $\check g-g_0$ is invariant along the collapsing fiber. 
To estimate these two parts, let us consider the gauged operator $\mathscr{R}$ as introduced in \eqref{e:gauged-Ricci-operator}.
The Ricci-flat metric $g$ satisfies the gauged equation
 \begin{align}
\mathscr{R}(g) = \mathscr{R}( \check{g} + q)  = 0.  \label{e:guaged-Einstein-g}
\end{align}
Averaging this equation gives an invariant equation $\mathscr{R} (\check g) = \mathcal{F}(q)$, where the error $\mathcal{F}$ depending on $q$ and its derivatives. Since the coefficients of the invariant metrics $\check g$ and $g_0$ in the canonical coframe depend only on $t$, combining the above with $\mathscr{R}(g_0) = 0$ gives a second-order ODE for the coefficients of $\check{g} - g_0$.

 In the following, we will estimate $q$ by combining the
gauged Einstein equation 
\eqref{e:guaged-Einstein-g} with the Poincar\'e inequality along the fiber.
We first carry out this argument for the flat cylinder,
where both the metric of the fiber and its first eigenvalue are fixed. This  yields
exponential decay of the error $q$. For the remaining models, we express the decay of $q$
in terms of the first positive eigenvalue of
$(P,\EuScript{G}(t))$ and then derive the rates for each model.

\subsubsection{The flat cylinder}\label{part ii:subsubsec:ray-static-cylinder}

We now consider the case when $g_0$ is the flat cylinder. An affine change of the fixed harmonic coordinates on the lift puts $g_0$ in the form $\dd t^2+h$, where $h$ is a fixed flat metric on the torus $P$. The new coordinates remain harmonic for $g$. We show that, for some $c>0$ and every $k\geq0$,
$$
t^k|\nabla_{g_0}^k(g-g_0)|_{g_0}\leq C_k e^{-ct}.
$$

We first estimate $q=g-\check g$. On the lift, write the affine product coordinates as $(x^0,x^1,x^2,x^3)$, where $x^0=t$ and $x^1,x^2,x^3$ are the torus directions. Write $\partial_i=\partial/\partial x^i$. Since $g_0$ has constant coefficients in these coordinates, $\nabla_{g_0}^k$ consists of the ordinary derivatives of order $k$ in all four directions. Fix $\alpha\in\{1,2,3\}$ and set $V_{ab}=\partial_\alpha g_{ab}$. Under this harmonic coordinate, we differentiate the Ricci-flat equation in this torus direction and use \eqref{part ii:eq:ray-cmp-single-model}, then we get
$$
\partial_i(g^{ij}\partial_jV)=B^j\partial_jV+B_0V,\qquad |B^j|\leq Ct^{-2},\qquad |B_0|\leq Ct^{-3}.
$$
Each component of $V$ has mean zero on the torus. We then set
$$
E(s)=\int_{(s,\infty)\times P}\bigl(|\nabla_{g_0}V|_{g_0}^2+|V|_{g_0}^2\bigr)\dd V_{g_0}.
$$
We test the equation against $\zeta^2V$, where $\zeta$ vanishes for $t\leq s$, equals one for $t\geq s+1$, and has bounded derivative. For large $s$, uniform ellipticity and the torus Poincar\'e inequality absorb the lower-order terms and give
$$
E(s+1)\leq C\int_{(s,s+1)\times P}|V|_{g_0}^2\dd V_{g_0}\leq C\bigl(E(s)-E(s+1)\bigr).
$$
Iteration and interior elliptic estimates give $|\nabla_{g_0}^kV|_{g_0}\leq C_ke^{-bt}$ for some $b>0$ and every $k\geq0$. This holds in all three torus directions. Applying this estimate to $\partial_\alpha q=\partial_\alpha g$ in all three torus directions and using the zero fiber mean of $\partial_t^k q$ to bound it by its torus derivatives, we get $|\nabla_{g_0}^k q|_{g_0}\leq C_k e^{-bt}$ for every $k\geq0$.

We next estimate $\check g-g_0$. Then together with above estimate on $q=g-\check g$ we get the conclusion. Let $U(t)$ denote the coefficients of $\check g-g_0$ in the harmonic coordinates $(x^0,x^1,x^2,x^3)$, with primes denoting differentiation in $x^0=t$. The Ricci-flat equation for $g$ is
$$
g^{ij}\partial_i\partial_j g_{ab}=P_{ab}(\partial g),
$$
where $P_{ab}$ is quadratic in the first derivatives of $g$, with coefficients depending smoothly on $g$. We then substitute with $g_{ab}=(g_0)_{ab}+U_{ab}(t)+q_{ab}$, then divide by $g^{00}$, and average over the torus. It follows
$$
U''_{ab}(t)=\frac{P_{ab}(\partial\check g)}{\check g^{00}}+F_{ab}(t),
$$
where
$$
F_{ab}(t)=\Pi\left( \frac{P_{ab}(\partial g)}{g^{00}} -\frac{P_{ab}(\partial\check g)}{\check g^{00}} -\frac{g^{ij}}{g^{00}}\partial_i\partial_j q_{ab} \right).
$$
Here $P_{ab}(\partial \check g)$ has coefficients determined by $\check g$. Any term involves $q$ is controlled through the previous paragraph. The difference of the first two terms contains $q$ or a first derivative of $q$. Thus the exponential bounds for $q$ and its derivatives give $|\partial_t^kF(t)|\leq C_ke^{-bt}$ for every $k\geq0$. Finally, the only nonzero first derivatives of $\check g$ are $\partial_t\check g_{ij}=U'_{ij}$, so the $P_{ab}(\partial \check g)$ term is quadratic in $U'$. Writing it as $B(t)U'$ gives
$$
U''=B(t)U'+F(t),\qquad |B(t)|\leq C|U'(t)|.
$$
By \eqref{part ii:eq:ray-cmp-single-model}, $U'$ is integrable and both $U$ and $U'$ tend to zero. Since $B$ is integrable, Gronwall's inequality applied on $[t,T]$ gives $|U'(t)|\leq C\bigl(|U'(T)|+\int_t^T |F(s)|\dd s\bigr)$ with $C$ independent of $T$, so we let $T\to\infty$ and get $|U'(t)|\leq Ce^{-bt}$. We integrate once more and get $|U(t)|\leq Ce^{-bt}$, and differentiating the equation gives the same decay for all derivatives.

\subsubsection{Decay in terms of the fiber spectrum}\label{part ii:subsubsec:ray-geometry-on-the-spectral-scale}

In the rest of Section \ref{part ii:subsec:ray-spectral}, for models other than flat cylinder, we let $\lambda_1(t)$ be the first positive scalar Laplace eigenvalue of $(P,\EuScript{G}(t))$. We define
$$
\ell(t)=\lambda_1(t)^{-1/2},\qquad \mathcal S(t)=\int_{t_0}^t\sqrt{\lambda_1(s)}\dd s.
$$
Thus $\ell(t)^2$ is the  constant appearing in the Poincar\'e inequality applied on the collapsing fiber $P$, and $\mathcal S'(t)=1/\ell(t)$.  We prove the following theorem in the rest of Section \ref{part ii:subsubsec:ray-geometry-on-the-spectral-scale}.

\begin{theorem}\label{part ii:thm:ray-spectral}
For models other than flat cylinder, $\mathcal S(t)/\log t\to\infty$. For every $0<a<1$ and integer $k\geq0$,
$$
t^k|\nabla^k(g-g_0)|_{g_0}\leq C_{k,a}e^{-a\mathcal S(t)}.
$$
\end{theorem}

We prove the first statement of Theorem \ref{part ii:thm:ray-spectral}. To prove this, we compare $\ell(t)$ with the intrinsic diameter $d(t)$ of $(P,\EuScript{G}(t))$. We claim that $d(t)$ is comparable to $\ell(t)$. The slices $t=\mathrm{const}$ are harmonic levels since $t$ is a function of $u$ only. By Lemma \ref{part ii:lem:ray-har-global-product} and the uniform equivalence between $g$ and $g_0$, we have $d(t)=o(t)$ and  $\lambda_1(t)\geq c/d(t)^2$, hence $\ell(t)\leq d(t)/\sqrt{c}$. For the reverse inequality, the formulas for the model metrics give $\Ric_{\EuScript{G}(t)}\geq-Ct^{-2}\EuScript{G}(t)$. We take intrinsic balls of radius $d(t)/8$ about two points realizing the diameter in the fiber. They are disjoint, and volume comparison shows that each concentric ball of radius $d(t)/16$ has at least a fixed fraction of the total volume of the fiber. Then we choose a cutoff function on each ball with radius $d(t)/8$ which equals one on the ball of radius $d(t)/16$ and has gradient bounded by $C/d(t)$. We subtract a positive multiple of the second cutoff from the first so that the resulting function has mean zero. The function has Rayleigh quotient at most $C/d(t)^2$. Hence $\lambda_1(t)\leq C/d(t)^2$. Consequently $\ell(t)$ is comparable to $d(t)$. In particular $\ell(t)=o(t)$, and integrating $1/\ell(t)$ gives $\mathcal S(t)/\log t\to\infty$.

\

We now prove the estimate of Theorem \ref{part ii:thm:ray-spectral} for $q=g-\check g$. We use the gauged operator $\mathscr R$ of Section \ref{part ii:subsec:ray-comparison}, defined with respect to $\nabla^0$. The fixed coordinates are harmonic for both metrics, so $\mathscr R(g)=\mathscr R(g_0)=0$. Since $\mathscr R(\check g)$ is invariant, we have
$$
(1-\Pi)\int_0^1D\mathscr R_{\check g+\theta q}(q)\dd\theta=(1-\Pi)(\mathscr R(g)-\mathscr R(\check g))=0.
$$
As in the proof of Proposition \ref{part ii:prop:ray-averaging}, we let $w=w(t)$ be smooth and compactly supported in $(t_0,\infty)$, for a fixed $t_0\gg1$. At each $t$, we take the $g_0$-inner product of the preceding equation with $w(t)^2q$ and integrate over the fiber $P$. Since $w(t)$ is constant on the fiber and $\Pi q=0$, the tensor $w(t)^2q$ is orthogonal to every invariant tensor in this integral. We may therefore omit $1-\Pi$, and after integration in $t$ we obtain
\begin{equation}\label{part ii:eq:testing and integration by parts}
    \int_{t_0}^{\infty}\int_P
\left\langle \int_0^1 D\mathscr{R}_{\check g+\theta q}(q)\dd\theta,\ w(t)^2q\right\rangle_{g_0}
\dd V_{\EuScript{G}(t)}\dd t=0.
\end{equation}
We then integrate by parts for \eqref{part ii:eq:testing and integration by parts} with respect to $g_0$. For each $\theta$, the second order term of $2D\mathscr R_{\check g+\theta q}(q)$ is $-(\check g+\theta q)^{ij}(\nabla_{g_0}^2q)_{ij}$. Integrating in $\theta$, this gives $-A^{ij}(\nabla_{g_0}^2q)_{ij}$, where $A^{ij}=\int_0^1(\check g+\theta q)^{ij}\dd\theta$. By \eqref{part ii:eq:ray-cmp-single-model}, $g-g_0$ and its fiber average $\check g-g_0=\Pi(g-g_0)$ tend to zero, so $|A-g_0^{-1}|_{g_0}=o(1)$. When we integrate by parts, the derivative falls either on $A$ or on $w^2q$. The derivative of $A$ contributes a first order term in $q$, while the contribution from differentiating $w^2q$ is
$$
\int A^{ij}\big\langle(\nabla_{g_0}(wq))_i,(\nabla_{g_0}(wq))_j\big\rangle_{g_0}\dd V_{g_0}-\int A^{ij}\partial_iw\partial_jw|q|_{g_0}^2\dd V_{g_0}.
$$
It remains to estimate the first and zeroth order terms of $2\int_0^1D\mathscr R_{\check g+\theta q}(q)\dd\theta$, together with the term $(\nabla_{g_0,i}A^{ij})\nabla_{g_0,j}q$ from integration by parts. By \eqref{part ii:eq:ray-har-affine-connection}, the model connection bounds, and \eqref{part ii:eq:ray-cmp-single-model} applied also to the fiber average, their sum is bounded in norm by $Ct^{-1}|\nabla_{g_0}q|_{g_0}+Ct^{-2}|q|_{g_0}$. To estimate their pairing with $w^2q$, we use $w\nabla_{g_0}q=\nabla_{g_0}(wq)-\dd w\otimes q$ and write $t^{-1}|wq|_{g_0}=(\ell(t)/t)\ell(t)^{-1}|wq|_{g_0}$. Young's inequality then bounds the absolute value of the first order contribution pointwise by
$$
C\frac{\ell(t)}{t}\left(|\nabla_{g_0}(wq)|_{g_0}^2+|\dd w|_{g_0}^2|q|_{g_0}^2+\ell(t)^{-2}|wq|_{g_0}^2\right).
$$
The zeroth order contribution is bounded by $C(\ell(t)/t)^2\ell(t)^{-2}|wq|_{g_0}^2$. Given $\epsilon>0$, we choose $T_\epsilon$ so large that $|A-g_0^{-1}|_{g_0}+C\ell(t)/t+C(\ell(t)/t)^2\leq\epsilon$ for $t>T_\epsilon$. We absorb the gradient error on the left and obtain the following estimate for every smooth $w=w(t)$ compactly supported in $\{t>T_\epsilon\}$
\begin{equation}\label{part ii:eq:ray-weighted-energy}
(1-\epsilon)\int|\nabla_{g_0}(wq)|_{g_0}^2\dd V_{g_0}
\leq (1+\epsilon)\int|\dd w|_{g_0}^2|q|_{g_0}^2\dd V_{g_0}
+\epsilon\int\ell(t)^{-2}|wq|_{g_0}^2\dd V_{g_0}.
\end{equation}
We now use the Poincar\'e inequality on each fiber to control the above term involving $\ell(t)^{-2}|wq|_{g_0}^2$. Fix $t$ and choose a $g_0$-orthonormal frame $E_0=\partial_t,E_1,E_2,E_3$, with $E_1,E_2,E_3$ invariant and tangent to the fiber. Each function $(wq)(E_a,E_b)$ has mean zero on the fiber, so the Poincar\'e inequality applies to it with constant $\ell(t)^2$. For $\alpha=1,2,3$, the product rule gives
$$
E_\alpha\big((wq)(E_a,E_b)\big) =(\nabla_{g_0}(wq))(E_\alpha,E_a,E_b) +(wq)(\nabla_{g_0,E_\alpha}E_a,E_b) +(wq)(E_a,\nabla_{g_0,E_\alpha}E_b).
$$
The model connection bounds give $|\nabla_{g_0,E_\alpha}E_a|_{g_0}\leq C/t$. Thus, summing the fiber Poincar\'e inequalities over $a,b$ and taking square roots, we obtain on each fiber
$$
\ell(t)^{-1}\|wq\|_{L^2} \leq \|\nabla_{g_0}(wq)\|_{L^2}+Ct^{-1}\|wq\|_{L^2}.
$$
Since $\ell(t)/t\to0$, we can absorb the last term into the left-hand side. Squaring and integrating in $t$ gives, after increasing $T_\epsilon$,
\begin{equation}\label{part ii:eq:ray-fiber-poincare}
\int\ell(t)^{-2}|wq|_{g_0}^2\dd V_{g_0}
\leq (1+\epsilon)\int|\nabla_{g_0}(wq)|_{g_0}^2\dd V_{g_0}.
\end{equation}

We fix $0<a<a_1<1$. In \eqref{part ii:eq:ray-weighted-energy}, with a large constant $J$ we take
$$
w(t)=\chi(t)\chi_R(t)\exp\bigl(a_1\min\{\mathcal S(t),J\}\bigr),
$$
where $\chi$ vanishes near $\{t\leq T_\epsilon\}$ and equals one for $t\geq T_1$, for some fixed $T_1>T_\epsilon$. We choose $\chi_R$ equal to one for $t\leq R$, equal to zero for $t\geq 2R$, and with $|\chi_R'|\leq C/R$. On the region where both cutoffs equal one, we have $|w'|\leq a_1w/\ell(t)$ because $\mathcal S'(t)=1/\ell(t)$. Thus the two terms on the right of \eqref{part ii:eq:ray-weighted-energy} contribute at most $((1+\epsilon)a_1^2+\epsilon)\int\ell(t)^{-2}|wq|_{g_0}^2\dd V_{g_0}$, apart from the cutoff terms. By \eqref{part ii:eq:ray-fiber-poincare}, we can absorb this contribution on the left once we choose $\epsilon$ so small that $(1+\epsilon)((1+\epsilon)a_1^2+\epsilon)<1-\epsilon$. For fixed $J$, the contribution from $[R,2R]$ tends to zero as $R\to\infty$ by \eqref{part ii:eq:ray-cmp-single-model} and polynomial volume growth. The contribution from the fixed interval where $\chi$ varies is bounded independently of $J$. We now use $w\nabla_{g_0}q=\nabla_{g_0}(wq)-\dd w\otimes q$ and let $J\to\infty$ to obtain
\begin{equation}\label{part ii:eq:ray-q-integral}
\int_{\{t>T_1\}}e^{2a_1\mathcal S(t)}
\left(|\nabla_{g_0}q|_{g_0}^2+\ell(t)^{-2}|q|_{g_0}^2\right)\dd V_{g_0}<\infty.
\end{equation}

To pass from \eqref{part ii:eq:ray-q-integral} to a pointwise estimate, we fix a point over $t=T$ on the universal cover and take the ball $B$ of radius $\ell(T)$ about this point in the lifted metric $g_0$. We compare the first eigenvalues of the fiber at levels $t$ and $T$. All the metrics $\EuScript{G}(t)$ have the same normalized Haar measure $\dd\mu$ on $P$ since they are invariant metrics. Thus, for each nonzero function $f$ with $\int_P f\dd\mu=0$, only the numerator of its Rayleigh quotient depends on $t$:
$$
\frac{\int_P|\dd f|_{\EuScript{G}(t)}^2\dd\mu}{\int_P f^2\dd\mu}.
$$
For every fixed nonzero tangent vector $v$, the bound $|\partial_t\EuScript{G}|_{\EuScript{G}}\leq C/t$ gives $|\partial_t\log\EuScript{G}(t)(v,v)|\leq C/t$. We integrate this inequality between $T$ and $t$ and obtain
$$
e^{-C|\log(t/T)|}\EuScript{G}(T)\leq\EuScript{G}(t)\leq e^{C|\log(t/T)|}\EuScript{G}(T).
$$
So the Rayleigh quotients of $f$ at $t$ and $T$ differ by at most the factor $e^{C|\log(t/T)|}$ in either direction. We take the infimum over the same mean-zero functions at both levels and use $\ell(t)=\lambda_1(t)^{-1/2}$ to conclude that
$$
\left|\log\frac{\ell(t)}{\ell(T)}\right|=\frac12\left|\log\frac{\lambda_1(t)}{\lambda_1(T)}\right|\leq C\left|\log\frac{t}{T}\right|.
$$ 
Since $\ell(T)=o(T)$, the preceding estimate gives $\ell(t)/\ell(T)\to1$ uniformly for $|t-T|\leq 2\ell(T)$. In particular, $\mathcal S'(t)=1/\ell(t)\leq 2/\ell(T)$ on this interval for large $T$, so $|\mathcal S(t)-\mathcal S(T)|\leq 2$ whenever $|t-T|\leq\ell(T)$. We rescale $g_0$ by $\ell(T)^{-2}$, so that $B$ has radius one. At each level $t$ met by $B$, the comparison of the fiber metrics places the slice of $B$ in a fiber ball of bounded rescaled radius. As in \eqref{part i:eq:one-dimensional-geo-lifted-fiber-integral}, the fundamental domains meeting this slice have uniformly bounded total rescaled volume. The average of $|q|_{g_0}^2$ on each fundamental domain equals its average on the compact fiber $(P,\EuScript{G}(t))$. Hence the integral over the slice is bounded by a fixed multiple of this fiber average. We integrate in the rescaled radial arclength $\dd t/\ell(T)$ and use $|\ell(T)^{-2}q|_{\ell(T)^{-2}g_0}=|q|_{g_0}$ to obtain
$$
\int_B|\ell(T)^{-2}q|_{\ell(T)^{-2}g_0}^2\dd V_{\ell(T)^{-2}g_0}
\leq \frac{C}{\ell(T)}\int_{T-\ell(T)}^{T+\ell(T)}
\fint_P |q|_{g_0}^2\dd V_{\EuScript{G}(t)}\dd t.
$$
On this interval, $e^{2a_1\mathcal S(t)}$ is comparable to $e^{2a_1\mathcal S(T)}$, and the model lengths in Section \ref{part ii:subsec:models-one-dimensional} give a polynomial bound in $T$ for $\ell(t)^2/(\ell(T)\Vol(P,\EuScript{G}(t)))$. We therefore apply \eqref{part ii:eq:ray-q-integral} to the right-hand side and conclude that, for some $C>0$ and all sufficiently large $T$,
$$
\int_B|\ell(T)^{-2}q|_{\ell(T)^{-2}g_0}^2\dd V_{\ell(T)^{-2}g_0}
\leq T^C e^{-2a_1\mathcal S(T)}.
$$

Finally, we use the preceding $L^2$ estimate on $B$ to bound the derivatives of $q$ at its center, where $t=T$. For the metric $\ell(T)^{-2}g_0$, the ball $B$ has radius one. In the invariant frame orthonormal at $t=T$ for this metric, the Lie bracket coefficients and the shape operator are $O(\ell(T)/T)$. The model formulas in Section \ref{part ii:subsec:models-one-dimensional} give uniform bounds for the rescaled metric, its inverse, and its derivatives on $B$ in the coordinates of Section \ref{part ii:subsubsec:ray-initial-data}, with radial coordinate $(t-T)/\ell(T)$. By \eqref{part ii:eq:ray-cmp-single-model} and its fiber average, the tensor $\ell(T)^{-2}q$ also has uniform bounds for derivatives of every order on $B$. Fix $k\geq0$. On the concentric ball of half the radius, Sobolev embedding in dimension four bounds the $C^k$ norm by the $H^{k+3}$ norm. One can then estimate this $H^{k+3}$ norm by interpolation between the preceding $L^2$ bound and the uniform $H^m$ bound, where $m>k+3$. The $L^2$ norm enters with exponent $1-(k+3)/m$, so at the center of $B$ we obtain
$$
\ell(T)^k|\nabla_{g_0}^k q|_{g_0}
\leq T^C\exp\left(-a_1\left(1-\frac{k+3}{m}\right)\mathcal S(T)\right).
$$
Since $a<a_1$, we choose $m$ large enough that $a_1(1-(k+3)/m)>a$. We multiply by $(T/\ell(T))^k$ to recover the factor $T^k$. This costs at most a power of $T$, which we absorb using $\mathcal S(T)/\log T\to\infty$ and the strict inequality between the exponents. Since the center was arbitrary, we conclude that
\begin{equation}\label{part ii:eq:ray-q-pointwise}
t^k|\nabla_{g_0}^k q|_{g_0}\leq C_{k,a}e^{-a\mathcal S(t)}
\qquad (0<a<1,\ k\geq0).
\end{equation}

\

We now estimate $\check g-g_0$ by averaging the equation $\mathscr R(g)=0$ over each fiber. In the $\nabla^0$-parallel frame, the coefficients of $D\mathscr R_{\check g}$  depend only on $u$. Hence $\Pi D\mathscr R_{\check g}(q)=D\mathscr R_{\check g}(\Pi q)=0$. Since $g=\check g+q$ and $\mathscr R(\check g)$ is invariant, we have
$$
\mathscr R(\check g)=-\Pi\int_0^1(1-\theta)D^2\mathscr R_{\check g+\theta q}(q,q)\dd\theta.
$$
Each term on the right contains two factors from $q$ and its derivatives. Given $0<b<2$, we choose $b/2<a<1$ and apply \eqref{part ii:eq:ray-q-pointwise} to both factors. Their product contributes $e^{-2a\mathcal S(t)}$. The model coefficient bounds contribute at most polynomial factors in $t$, which we absorb since $2a>b$ and $\mathcal S(t)/\log t\to\infty$. The same argument applies after differentiation, so for every $k\geq0$ we have
$$
|\nabla_{g_0}^k\mathscr R(\check g)|_{g_0}\leq C_{k,b}e^{-b\mathcal S(t)}.
$$
We write $U(t)$ for the components of $\check g-g_0$ in a $g_0$-orthonormal invariant frame that is parallel along the radial geodesics. Since $\mathscr R(g_0)=0$, we have
$$
\mathscr R(\check g)=\int_0^1D\mathscr R_{g_0+\theta(\check g-g_0)}(\check g-g_0)\dd\theta.
$$
The components $U$ depend only on $t$, so this identity gives an ordinary differential equation. The coefficient of $U''$ is a scalar bounded away from zero in absolute value, since the metrics $g_0+\theta(\check g-g_0)$ are uniformly equivalent to $g_0$. We divide by this coefficient and obtain
\begin{equation}\label{part ii:eq:ray-average-radial-ode}
U''+A_1(t)U'+A_0(t)U=F(t),\qquad |A_1(t)|\leq C/t,\qquad |A_0(t)|\leq C/t^2.
\end{equation}
These bounds follow from the coefficient estimates used in \eqref{part ii:eq:ray-weighted-energy} and the model connection bounds, since tangential covariant derivatives of an invariant tensor act on its components through the frame connection. The vector $F$ consists of the components of $\mathscr R(\check g)$ divided by the coefficient of $U''$. The preceding estimate therefore gives $|F^{(k)}(t)|\leq C_{k,b}e^{-b\mathcal S(t)}$ for every $k\geq0$ and $0<b<2$.

We put $Y=(U,tU')$. By \eqref{part ii:eq:ray-average-radial-ode}, the first-order equation for $Y$ has coefficient matrix bounded by $C/t$ and forcing term $(0,tF)$. Gronwall's inequality on $[t,T]$ gives
$$
|Y(t)|\leq (T/t)^C|Y(T)|+\int_t^T(s/t)^C s|F(s)|\dd s.
$$
By \eqref{part ii:eq:ray-cmp-single-model} and its fiber average, $Y(T)$ decays faster than every inverse power of $T$, so the first term tends to zero as $T\to\infty$. Fix $0<b<b_1<2$ and use the estimate for $F$ with exponent $b_1$. Since $\mathcal S$ is increasing, we can take $e^{-b\mathcal S(t)}$ outside the integral. The remaining factor $e^{-(b_1-b)\mathcal S(s)}$ is integrable against every power of $s$, so $|Y(t)|\leq C_b e^{-b\mathcal S(t)}$. We differentiate \eqref{part ii:eq:ray-average-radial-ode} to bound the higher radial derivatives of $U$, and we use the frame connection bounds for the tangential derivatives. For any prescribed $b<2$, we may start with a slightly larger exponent below $2$ to absorb the resulting powers of $t$. We obtain
$$
t^k|\nabla_{g_0}^k(\check g-g_0)|_{g_0}\leq C_{k,b}e^{-b\mathcal S(t)}
\qquad (0<b<2,\ k\geq0).
$$
Since $g-g_0=q+(\check g-g_0)$, this estimate and \eqref{part ii:eq:ray-q-pointwise} prove Theorem \ref{part ii:thm:ray-spectral}. The metric and connection bounds from \eqref{part ii:eq:ray-cmp-single-model} give the same estimates with derivatives and norms taken with respect to $g$.

\subsubsection{Rates for the individual models}\label{part ii:subsubsec:ray-rates-for-the-individual-models}
Finally we obtain the specific rates for each model.

\begin{proposition}\label{part ii:prop:ray-phase}
For a non-flat Kasner or $\sinh$ Bianchi II model, $\mathcal S(t)\geq ct^{1-p_+}-C$, where $p_+$ is as in Section \ref{part ii:subsec:models-one-dimensional}. For an $\ALH^*$ Bianchi II model, $\mathcal S(t)$ is comparable to $t^{2/3}$. For a flat Kasner or $\log$ Bianchi II model, $\mathcal S(t)/\log t\to\infty$.
\end{proposition}

\begin{proof}
For non-flat Kasner and $\sinh$ Bianchi II, the largest of the three lengths in the fixed diagonal frame is bounded by $Ct^{p_+}$ with $p_+<1$. From the asymptotic to the model we have $d(t)\leq Ct^{p_+}$. Since $\ell(t)\leq Cd(t)$, by integrating $1/\ell(t)$ we get the first bound. For $\ALH^*$ Bianchi II the two horizontal lengths are constant multiples of $t^{1/3}$ and the central length is a constant multiple of $t^{-1/3}$. The same diameter estimate gives $\ell(t)\leq Ct^{1/3}$. Since $P$ projects by a $1$-Lipschitz map onto the base torus of diameter $ct^{1/3}$, we have $d(t)\geq ct^{1/3}$ and hence $\ell(t)\geq c' t^{1/3}$, since $\ell(t)$ is comparable $d(t)$, which gives the claimed estimate for $\mathcal S(t)$ by integration. The last statement for flat Kasner and $\log$ Bianchi II follows from Theorem \ref{part ii:thm:ray-spectral}.
\end{proof}

\begin{proof}[Proof of Theorem \ref{part ii:thm:ray-main}]
Theorem \ref{part ii:thm:ray-stabilization} and Proposition \ref{part ii:prop:ray-complete-models} identify the model on the finite cover, which descends to $E$ by Corollary \ref{part ii:cor:ray-model-descent}. Section \ref{part ii:subsubsec:ray-static-cylinder}, Theorem \ref{part ii:thm:ray-spectral}, and Proposition \ref{part ii:prop:ray-phase} give the decay.
\end{proof}

\section{Asymptotic geometry in the two-dimensional case}\label{part ii:sec:two-dimensional-case}

In this section, we study the asymptotic geometry of gravitational instantons $(M,g)$ with two-dimensional asymptotic cones. The main result that we will prove is as follows.

\begin{theorem}\label{part ii:thm:two-dimensional-main}
Let $(M,g)$ be a gravitational instanton with a two-dimensional asymptotic cone. Then there exists a diffeomorphism $\boldsymbol{\Phi}:E\to E_{\mathrm{model}}$ from and end of $M$ to a finite isometric quotient of an $\ALG$, $\ALG^*$, or $\AF_\beta$ model of Section \ref{part ii:subsec:models-two-dimensional}, with $\beta$ irrational in the $\AF_\beta$ case. Let $g_{\mathrm{model}}$ denote the quotient metric and let $r$ be the corresponding distance function. Then the following estimates hold for every integer $k\geq0$:
\begin{enumerate}
\item For an $\ALG$ or $\ALG^*$ model, let $C(S_L^1)$ be the asymptotic cone of the finite cover. For every $0<\gamma<2\pi/L$, we have
\begin{equation}\label{part ii:eq:two-dimensional-main-decay}
\left|\nabla_{g_{\mathrm{model}}}^k\big((\boldsymbol{\Phi}^{-1})^*g-g_{\mathrm{model}}\big)\right|_{g_{\mathrm{model}}}
\leq C_{k,\gamma}r^{-k-\gamma}.
\end{equation}
\item For an $\AF_\beta$ model, we have
\begin{equation}\label{part ii:eq:two-dimensional-hp-main-rate}
\left|\nabla_{g_{\mathrm{model}}}^k\big((\boldsymbol{\Phi}^{-1})^*g-g_{\mathrm{model}}\big)\right|_{g_{\mathrm{model}}}
\leq C_k r^{-k-1}.
\end{equation}
\end{enumerate}
\end{theorem}

We first recall some basic results proved in Part I. From Section \ref{part i:sec:two-dimensional-asymptotic-cones}, we already know that the asymptotic cone is unique and must be a metric cone. Moreover, every local universal cover of $E$ is noncollapsed and converges smoothly to a flat limit:
in the locally free case Proposition \ref{part i:prop:two-dimensional-uniq-free-limit} gives a flat base, parallel fiber metric and flat connection; in the rotational case Lemma \ref{part i:lem:two-dimensional-uniq-rotation-equations} and Corollary \ref{part i:cor:two-dimensional-uniq-rotational-half-plane} give the Euclidean metric with a rotation in one plane and a translation perpendicular to it. Moreover, in the rotational case, the rotational boundary of the asymptotic cone is precisely where the rotation has continuous isotropy. Smooth convergence on the local universal covers implies, for each integer $k\geq0$,
\begin{equation}\label{part ii:eq:two-dimensional-littleo}
|\nabla_g^k\Rm_g|_g=o(r^{-2-k}).
\end{equation}

Next, let us recall the fibration structure on the end from Part I. Proposition \ref{part i:prop:two-dimensional-geo-structure} gives a singular fibration of the end $\pi:E\to B$ over an orbifold $B$ whose fibers are the orbits of local $\T^2$-actions. All isolated orbifold points and mirror corners lie in a compact set of $B$, so we may take out a larger compact set so that $B$ does not contain any such point. In the locally free case, if there is mirror boundary in $B$, we can double the base $B$ and pass the original end $E$ to a double cover correspondingly. Then up to passing to a further finite cover of $E$, we end with $\widehat E$, which is a regular affine $T^2$-bundle $\widehat\pi:\widehat E\to\widehat B$, where the base $\widehat B$ diffeomorphically is $S^1\times (R_0,\infty)$.
In the rotational case, by Proposition \ref{part i:prop:two-dimensional-uniq-dichotomy}, there is no mirror boundary and $B$ is diffeomorphically a half-strip with two rotational boundary. Proposition \ref{part i:prop:two-dimensional-uniq-dichotomy} also gives a global parallel basis of the period lattice, so the local actions define a smooth $\T^2$-action on $\widehat E$. Its orbit space $B$ is the half-strip, with torus fibers over the interior and circle fibers over the two boundary rays. We will prove in Section \ref{part ii:subsec:two-dimensional-half-plane} that the same circle subgroup of $\T^2$ is the stabilizer at every point over either ray.

In the case when $\mathcal{C}_{\infty}(\widehat{E}) = C(S_L^1)$, we will first construct harmonic coordinates in Section \ref{part ii:subsec:two-dimensional-coordinates}. With respect to these coordinates, we will use the Ricci-flat equation to identify the model and prove the decay in Section \ref{part ii:subsec:two-dimensional-central-errors}. Finally, in Section \ref{part ii:subsec:two-dimensional-half-plane}, we will handle the case  $\mathcal{C}_{\infty}(\widehat{E}) = \mathbb{H}$.

\subsection{Global harmonic coordinates in the circular case}\label{part ii:subsec:two-dimensional-coordinates}

Let $\widehat E$ be the finite cover as described above.
We now consider the case when the asymptotic cone $\mathcal{C}_{\infty}(\widehat{E})$ is a flat cone $C(S_L^1)$. In this case, we have the affine $T^2$-bundle $\widehat \pi:\widehat E\to \widehat B$, with $\widehat B$ diffeomorphically being $S^1\times (R_0,\infty)$  and the induced $T^2$-action on $\widehat{E}$ is locally free.

\subsubsection{Monodromy of the affine torus bundle}\label{part ii:subsubsec:two-dimensional-fixed-affine-end}

In Section \ref{part ii:subsubsec:two-dimensional-fixed-affine-end}, we determine the monodromy of the affine $T^2$-bundle $\widehat\pi$ around the circle in $\widehat B$. There is the local $\T^2$-action on $\widehat E$ whose orbits are the $T^2$-fibers, and by averaging along the $T^2$ fiber, we obtain an invariant metric $\bar g$, which is identical to the invariant metric $\bar g$ in Proposition \ref{part i:prop:two-dimensional-geo-average}. The local $\T^2$-actions preserve the planes orthogonal to the fibers, so via horizontal lifts of the circle in $\widehat B$, we obtain an affine map of a $T^2$-fiber to itself. As in Section \ref{part ii:subsubsec:models-alg}, we denote the linear part of this affine map  by $\mathfrak A$. 

Let $h$ be the quotient metric of $\bar g$, $G$ be the restriction of $\bar g$ to the torus fibers. For each sufficiently small open set $U\subset\widehat B$, the torus $\T^2$ acts on $\widehat\pi^{-1}(U)$ by translation on the fibers. So locally on each such $U$ we have the lattice $\Lambda$ of period-one generators of the $\T^2$-action. On overlaps, the integral bases of these lattices differ by locally constant matrices in $\GL(2,\dZ)$, so the lattices define a local system $\{\Lambda_b\}_{b\in \widehat{B}}$ on $\widehat B$ with $\Lambda_b \cong \dZ^2$. The extension $\mathfrak{a} \equiv \{\mathfrak{a}_b\}_{b\in \widehat{B}}$ with $\mathfrak a_b \equiv \Lambda_b \otimes_{\Z}\R$ with $b\in \widehat{B}$ gives the associated rank-two vector bundle. Then   $\mathfrak a$ admits the flat connection $\bnabla$  for which the local sections of $\Lambda$ are parallel.

Next, we construct coordinates $(\tau,\theta)$ on $\widehat B$ near infinity which agree asymptotically with the logarithmic radius and the period-one angle on the cone. Note that $\widehat{B}$ near infinity is approaching to the cone $C(S^1_{L})$ in Gromov-Hausdorff sense after scaling down. We denote the radius function on the cone $C(S^1_L)$ as $r_{\mathrm{cone}}$. Then for each scale $R=2^j$, we pull back $\log R+\log r_{\mathrm{cone}}$ and the period-one angle function $\theta$ from the cone to the scale. On the overlap of two successive annuli, one can then make a change that is $o(1)$ in $C^k$ norm to patch the two logarithmic radii and the two angles. By repeating this process, we therefore get coordinates $(\tau,\theta)$ near infinity. In these coordinates $e^\tau/r\to1$ and
\begin{equation}\label{part ii:eq:two-dimensional-quotient-coordinates}
e^{-2\tau}h=\dd\tau^2+L^2\dd\theta^2+o(1).
\end{equation}

We then fix a choice of coordinates for the torus. On the universal cover $\widetilde B$, we can pullback the rank-two bundle $\mathfrak a$ to get $\widetilde{\mathfrak{a}}$ and choose a $\bnabla$-parallel integral basis $V_1,V_2$ for $\widetilde{\Lambda}$ on $\widetilde B$, where $V_1,V_2$ have period-one. We can then choose coordinates $y^1,y^2$ along the torus on the pullback of the torus bundle to the universal cover $\widetilde B$, such that $\partial_{y^1}=V_1,\partial_{y^2}=V_2$ and $y^1=y^2=0$ defines a section of the torus bundle on $\widetilde B$ that descends to a section of the torus bundle on $\widehat B$. In this trivialization,  
\begin{equation}\label{part ii:eq:two-dimensional-averaged-metric}
\bar g=h+G_{ab}(\dd y^a+\bar{\mathcal A}^a)(\dd y^b+\bar{\mathcal A}^b).
\end{equation}
Here $G_{ab}=\bar g(V_a,V_b)$, and 
$$\bar{\mathcal A}^1=\bar{\mathcal A}^1_\tau \dd\tau+\bar{\mathcal A}^1_\theta \dd\theta,\qquad \bar{\mathcal A}^2=\bar{\mathcal A}^2_\tau \dd\tau+\bar{\mathcal A}^2_\theta \dd\theta$$ 
are the one-forms on $\widetilde B$ determined by the condition that $\dd y^a+\bar{\mathcal A}^a$ vanishes on the horizontal planes of $\bar g$ for $a=1,2$. By extending $y^1,y^2$ horizontally, we can make $\bar{\mathcal{A}}^a_\tau=0$. That is we choose the coordinate $y^a$ to put the connections in radial gauge. In this trivialization, the curvature $\mathsf F$ of the horizontal connection has components $\dd\bar{\mathcal A}^1,\dd\bar{\mathcal A}^2$.

We now recall the estimates on the torus fibers. As we have seen in the proof of Proposition \ref{part i:prop:two-dimensional-uniq-free-limit}, the limiting fiber metric is parallel and the limiting horizontal connection is flat. In the fixed parallel basis $V_1,V_2$, we take covariant derivatives of the functions $G_{ab}$ and the two-forms $\dd\bar{\mathcal A}^a$ with respect to $h$. We use $h$ and $G$ to measure the base and fiber indices, respectively. Smooth convergence on the noncollapsed local covers then gives, for every integer $k\geq0$,
$$
|(\nabla^h)^{k+1}G|_{h,G}+|(\nabla^h)^k\mathsf F|_{h,G}=o(e^{-(k+1)\tau}).
$$
By Proposition \ref{part i:prop:two-dimensional-geo-average}, we also have $e^{k\tau}|(\nabla^{\bar g})^k(g-\bar g)|_{\bar g}=o(1)$ for each $k\geq0$.

In the follow, we restrict ourselves to the angular interval $0\leq\theta\leq1$. We denote by $F_{\tau,\theta}$ the torus fiber over $(\tau,\theta)$ and by $\diam (F_{\tau,\theta})$ its intrinsic diameter with respect to $g$. We use $\|\cdot\|$ for the Euclidean operator norm of matrices in the fixed basis $V_1,V_2$ and write $\bar{\mathcal A}_\theta=\bar{\mathcal A}_\theta^aV_a$. Since we have chosen the radial gauge, we have $\partial_\tau\bar{\mathcal A}_\theta^a=\mathsf F_{\tau\theta}^a$.

\begin{lemma}\label{part ii:lem:two-dimensional-preparation}
As $\tau\to\infty$, we have uniformly for $0\leq\theta\leq1$,
\begin{equation}\label{part ii:eq:two-dimensional-reference-estimates}
\|G\|+\|G^{-1}\|\leq \textcolor{red}{ e^{o(\tau)} },\qquad
e^{-\tau}|\bar{\mathcal A}_\theta|_G\to0,\qquad
\diam (F_{\tau,\theta}) = \textcolor{red}{e^{o(\tau)} }.
\end{equation}
The second fundamental form of the $T^2$-fiber satisfies $|\II_{F_{\tau,\theta}}|_g = o(e^{-\tau})$. Moreover, for $a=1,2$ and every integer $k\geq0$, we have
$$
|\nabla_g^k\dd y^a|_g\leq e^{-k\tau+o(\tau)},\qquad
|\nabla_g^k\dd\theta|_g\leq C_ke^{-(k+1)\tau}.
$$
\end{lemma}
\begin{proof}
We first estimate the variation of the lengths of the torus generators. Let $V=v^1V_1+v^2V_2$, where $v^1,v^2$ are constants and $V\neq0$. Since $|V|_G^2=G_{ab}v^av^b$, the estimate on $\nabla^h G$ and \eqref{part ii:eq:two-dimensional-quotient-coordinates} give
$$
\big|\partial_\tau\log|V|_G\big|+\big|\partial_\theta\log|V|_G\big|=o(1)
$$
uniformly in $V$. Given $\varepsilon>0$, we integrate the first estimate along the curves of constant $\theta$. For all sufficiently large $\sigma$ and all $\tau\geq\sigma$, we obtain
$$
e^{-\varepsilon(\tau-\sigma)}|V|_{G(\sigma,\theta)}
\leq |V|_{G(\tau,\theta)}
\leq e^{\varepsilon(\tau-\sigma)}|V|_{G(\sigma,\theta)}.
$$
Since $\varepsilon>0$ is arbitrary, this gives $\|G\|+\|G^{-1}\|\leq e^{o(\tau)}$. In our fiber coordinates, the restriction of $\bar g$ to $F_{\tau,\theta}$ is the flat metric $G_{ab}(\tau,\theta)\dd y^a\dd y^b$, hence $\diam _{\bar g}(F_{\tau,\theta})=e^{o(\tau)}$. Since $|g-\bar g|_{\bar g}=o(1)$, we obtain the diameter estimate under $g$ as well. Moreover, the torus fibers in the local noncollapsed cover limits are totally geodesic, so smooth convergence gives the estimate on the second fundamental form.

We next estimate $\bar{\mathcal A}_\theta$. By \eqref{part ii:eq:two-dimensional-quotient-coordinates}, both $\partial_\tau$ and $\partial_\theta$ have $h$-length bounded by $Ce^\tau$. Hence
$$
|\mathsf F_{\tau\theta}|_G
\leq Ce^{2\tau}|\mathsf F|_{h,G}=o(e^\tau).
$$
Since we have chosen the radial gauge, we have
$$
\bar{\mathcal A}_\theta(\tau,\theta)
=\bar{\mathcal A}_\theta(\sigma_0,\theta)
+\int_{\sigma_0}^\tau\mathsf F_{\tau\theta}(\sigma,\theta)\dd\sigma.
$$
Given $\delta>0$, we choose $\sigma_0$ sufficiently large so that $|\mathsf F_{\tau\theta}(\sigma,\theta)|_{G(\sigma,\theta)}\leq\delta e^\sigma$ for all $\sigma\geq\sigma_0$ and the preceding comparison of fiber metrics holds with $\varepsilon=1/2$. We then measure both sides of the above identity with respect to $G(\tau,\theta)$ and obtain
$$
\begin{aligned}
e^{-\tau}|\bar{\mathcal A}_\theta(\tau,\theta)|_{G(\tau,\theta)}
&\leq C_{\sigma_0}e^{-(\tau-\sigma_0)/2}
+\delta\int_{\sigma_0}^\tau e^{-(\tau-\sigma)/2}\dd\sigma\\
&\leq C_{\sigma_0}e^{-(\tau-\sigma_0)/2}+2\delta.
\end{aligned}
$$
We first let $\tau\to\infty$ and then let $\delta\to0$. This proves \eqref{part ii:eq:two-dimensional-reference-estimates}.

We finally estimate the derivatives of $\dd y^a$ and $\dd\theta$. By \eqref{part ii:eq:two-dimensional-quotient-coordinates} and the higher derivative estimates on $G$ and $\mathsf F$, we have
$$
|\partial_\tau^i\partial_\theta^jG|_G\leq C_{i,j},\qquad
|\partial_\tau^i\partial_\theta^j\mathsf F_{\tau\theta}|_G\leq C_{i,j}e^\tau
$$
for all $i,j\geq0$. We differentiate the integral formula for $\bar{\mathcal A}_\theta$ in $\theta$ and apply the same comparison of fiber metrics to obtain $|\partial_\theta^j\bar{\mathcal A}_\theta|_G\leq C_je^\tau$. Since $\partial_\tau\bar{\mathcal A}_\theta=\mathsf F_{\tau\theta}$, we therefore have
$$
|\partial_\tau^i\partial_\theta^j\bar{\mathcal A}_\theta|_G\leq C_{i,j}e^\tau
$$
for all $i,j\geq0$. On the region $|\tau-\log R|\leq1$ and $0\leq\theta\leq1$, we put $G_R=G(\log R,0)$ and consider the flat product metric
$$
\dd\tau^2+L^2\dd\theta^2+R^{-2}(G_R)_{ab}\dd y^a\dd y^b.
$$
The estimates for $\partial_\tau\log|V|_G$ and $\partial_\theta\log|V|_G$ show that $G$ and $G_R$ are uniformly equivalent on this region. By \eqref{part ii:eq:two-dimensional-averaged-metric} and the preceding derivative estimates, $R^{-2}\bar g$ is uniformly equivalent to this flat metric and has uniformly bounded covariant derivatives of every order with respect to it. Proposition \ref{part i:prop:two-dimensional-geo-average} gives the same conclusion for $R^{-2}g$. With respect to the flat product metric, the one-forms $\dd\theta$ and $\dd y^a$ are parallel and have norms $L^{-1}$ and $R\sqrt{(G_R^{-1})^{aa}}\leq R^{1+o(1)}$, respectively. Therefore
$$
|\nabla_{R^{-2}g}^k\dd y^a|_{R^{-2}g}\leq R^{1+o(1)},\qquad
|\nabla_{R^{-2}g}^k\dd\theta|_{R^{-2}g}\leq C_k.
$$
After rescaling back to $g$ we obtain the desired estimates.
\end{proof}

We now determine the linear monodromy $\mathfrak A$ of the affine torus bundle $\widehat\pi$. Recall that in the coordinates of \eqref{part ii:eq:two-dimensional-averaged-metric}, the horizontal lift of $\partial_\theta$ is
$$
\partial_\theta-\bar{\mathcal A}_\theta^a\partial_{y^a}.
$$
Since $\bar{\mathcal A}_\theta^a$ is independent of the fiber coordinates, horizontal transport along the angular circle in the cone $C(S^1_L)$ carries the generators $V_1,V_2$ at $\theta=0$ to the corresponding generators at $\theta=1$, which is then identified back to the torus at $\theta=0$. Thus the linear part $\mathfrak A$ of the affine map defined by horizontal transport agrees with the monodromy of the flat connection $\bnabla$ on $\mathfrak a$. In particular, in our fixed parallel integral basis, $\mathfrak A\in\GL(2,\Z)$ is independent of $\tau$. In the following lemma, we show that up to passing to a further finite cover of the end, still denoted by $\widehat E$, we can classify the monodromy.

\begin{lemma}\label{part ii:lem:two-dimensional-monodromy}
There exists a  finite cover $\widehat E$ and the integral basis $\{V_1,V_2\} \subset \Lambda$ so that
$$
\mathfrak A=\Id\qquad\text{or}\qquad
\mathfrak A=\begin{pmatrix} 1& n\\ 0 &1\end{pmatrix},\qquad n\in\Z\setminus\{0\}.
$$
Corresondingly, the cross-section $P$ of $\widehat E$ at fixed $\tau$ is $T^3$ and a Heisenberg nilmanifold, respectively.
\end{lemma}
\begin{proof}
Let $V=v^1V_1+v^2V_2$ be a non-zero parallel section of $\widetilde{\mathfrak a}$. In the proof of Lemma \ref{part ii:lem:two-dimensional-preparation}, we have shown that $|\partial_\theta\log|V|_G|=o(1)$ uniformly in $V$. We integrate this estimate from $\theta=0$ to $\theta=1$ and obtain
$$
\left|\log\frac{|\mathfrak A V|_{G(\tau,0)}}{|V|_{G(\tau,0)}}\right|
=\left|\log\frac{|V|_{G(\tau,1)}}{|V|_{G(\tau,0)}}\right|=o(1).
$$
Since $\mathfrak A$ is independent of $\tau$, every real eigenvalue of $\mathfrak A$ has absolute value one. If the eigenvalues $\lambda_1, \lambda_2$ are non-real, we have $\lambda_2 = \bar{\lambda}_1$ so that $\lambda_1 \lambda_2 = \det\mathfrak A=1$, and thus $|\lambda_1| = |\lambda_2| = 1$.

If $\det\mathfrak A=-1$, the eigenvalues are $1$ and $-1$, hence $\mathfrak A^2=\Id$. If $\det\mathfrak A=1$, we have
$\tr\mathfrak A\in\{-2,-1,0,1,2\}.
$
For $\tr\mathfrak A=-1,0,1$, the characteristic polynomial gives $\mathfrak A^3=\Id$, $\mathfrak A^4=\Id$, $\mathfrak A^6=\Id$, respectively. For $\tr\mathfrak A=2$, the matrix $\mathfrak A$ is unipotent, and for $\tr\mathfrak A=-2$, the matrix $\mathfrak A^2$ is unipotent. Since passing to a $d$-cover replaces $\mathfrak A$ by $\mathfrak A^d$, we may assume that $\mathfrak A$ is unipotent.

Suppose $\mathfrak A\neq\Id$. Since $\mathfrak A$ is an integral matrix, its fixed line contains a primitive lattice vector. We take this vector as $V_1$ and complete it to an integral basis $V_1,V_2$. Since $\det\mathfrak A=1$, we have
\begin{align}
 \mathfrak A V_1=V_1,  \quad \mathfrak A V_2= n V_1 + V_2, \quad n\in\Z\setminus\{0\}.
\end{align}
This gives the asserted matrix representation.

It remains to identify the cross-section $P$.  If $\mathfrak A=\Id$, we have $P=T^3$. Otherwise, we write $(x,y)=(y^1,y^2)$ in the integral basis chosen above, after one turn in the angular circle in the base, the identification is given by
$$
(\theta,x,y)\longmapsto(\theta+1,x - ny, y).
$$
The resulting cross-section is a Heisenberg nilmanifold.
\end{proof}

In the following, we keep the notation $\widehat\pi:\widehat E\to\widehat B$ for the affine torus bundle on the finite cover obtained in Lemma \ref{part ii:lem:two-dimensional-monodromy}. We also fix the integral basis $V_1,V_2$ and the corresponding fiber coordinates obtained in the proof of Lemma \ref{part ii:lem:two-dimensional-monodromy}.

\subsubsection{Harmonic coordinates on the cone}\label{part ii:subsubsec:two-dimensional-base-coordinates}

We now construct a real harmonic function $u$ and a circle-valued harmonic function $\Theta$ on $\widehat E$ corresponding to the radial and angular directions on $\widehat B$. We write $g$ for the lifted metric and as in Section \ref{part ii:subsubsec:two-dimensional-fixed-affine-end} we use $\tau,\theta$ for the constructed coordinates on $\widehat B$. 

Fix $s_0$ sufficiently large and put $\tau_0=\log s_0$. For $s,R\geq s_0$ we denote
$$
\widehat\Sigma_s=\{x\in\widehat E:e^{\tau(x)}=s\},\qquad \Omega_R=\{x\in\widehat E:s_0\leq e^{\tau(x)}\leq R\}.
$$
We restrict $\widehat E$ to $\{e^\tau\geq s_0\}$. On $\widehat\Sigma_s$ we denote by $\nu_s=\nabla_g\tau/|\dd\tau|_g$ the unit normal pointing towards infinity and by $\dd\mu_s$ the induced volume measure. Fix $x_0\in\widehat\Sigma_{s_0}$.

As in Section \ref{part ii:subsec:ray-harmonic}, we say that a one-form $\zeta$ has polynomial energy growth if $\int_{\Omega_R}|\zeta|_g^2\dd V_g=O(R^a)$ for some $a>0$. Here we will need the stronger condition of \emph{subpolynomial energy growth}, by which we mean that
\begin{equation}\label{part ii:eq:two-dimensional-subpoly}
\int_{\Omega_R}|\zeta|_g^2\dd V_g\leq C_\varepsilon R^\varepsilon\qquad\text{for every }\varepsilon>0.
\end{equation}
We use the same terminology for a function if its differential satisfies the corresponding condition. We use the exhaustion argument as in the proof of Proposition \ref{part ii:prop:ray-canonical-frame}. On each $\Omega_R$ we solve the boundary value problems of Section \ref{part i:subsec:one-dimensional-harmonic} for the radial function and the angular class $[\dd\theta]$. We then derive estimates independent of $R$ and pass to the limit as $R\to\infty$. Here the angular circle in the quotient has length comparable to $s$, so the intrinsic diameter of $\widehat\Sigma_s$ is no longer $o(s)$. This is why we require subpolynomial energy growth for uniqueness.

The $\bar g$-area of the torus fiber $F_{\tau,\theta}$ is $\sqrt{\det G(\tau,\theta)}$. We put $\mathsf{V}(\tau)=L\sqrt{\det G(\tau,0)}$. We prove the followin proposition in the rest of Section \ref{part ii:subsubsec:two-dimensional-base-coordinates}.

\begin{proposition}\label{part ii:prop:two-dimensional-base-pair}
On $\widehat E$, there are unique harmonic functions $u:\widehat E\to\R$ and $\Theta:\widehat E\to\R/\Z$ of subpolynomial energy growth such that
\begin{align}
&u|_{\widehat\Sigma_{s_0}}=0,\qquad \int_{\widehat\Sigma_s}\partial_{\nu_s}u\dd\mu_s=1\qquad(s\geq s_0),\label{part ii:eq:two-dimensional-h-data}\\
&[\dd\Theta]=[\dd\theta],\qquad \dd\Theta(\nu_{s_0})|_{\widehat\Sigma_{s_0}}=0,\qquad \Theta(x_0)=\theta(x_0).\label{part ii:eq:two-dimensional-theta-data}
\end{align}
For each integer $k\geq0$, as $\tau\to\infty$,
\begin{equation}\label{part ii:eq:two-dimensional-base-asymptotic}
|\nabla_g^k(\mathsf{V}(\tau)\dd u-\dd\tau)|_g+|\nabla_g^k(\dd\Theta-\dd\theta)|_g=o(e^{-(k+1)\tau}).
\end{equation}
On the part of $\widehat E$ beyond a sufficiently large $u$-level, $(u,\Theta)$ is a proper $T^2$-fibration over $I\times S^1$, where the interval $I$ is the range of $u$.
\end{proposition}

We denote the deck transformation group of $\widehat E$ as $\bGamma$. From the uniqueness of $u$ and the $\bGamma$-invariance of $\widehat\Sigma_{s_0}$, we know $u$ is $\bGamma$-invariant as well. So the radial harmonic function $u$ descends to the original end $E=\widehat E/\bGamma$. We may further assume that $\tau$ is $\bGamma$-invariant by averaging it over $\bGamma$. Indeed, since $e^\tau/r\to1$, this changes $\tau$ by $o(1)$ with all derivatives on rescaled annuli by interpolation, so \eqref{part ii:eq:two-dimensional-quotient-coordinates} is preserved.

\

Now we prove Proposition \ref{part ii:prop:two-dimensional-base-pair}.
We first write out the Dirichlet energy in the coordinates of Section \ref{part ii:subsubsec:two-dimensional-fixed-affine-end}. Horizontal transport for $\bar g$ along the curves of constant $\theta$ in the cone identifies $\widehat E$ with $[\tau_0,\infty)\times P$, where $P=\widehat\Sigma_{s_0}$. In our radial gauge the fiber coordinates $y^1,y^2$ are constant along these horizontal lifts. On $P$ we use the fixed probability measure $\dd\mu$ obtained by integrating the Haar probability measures of the torus fibers against $\dd\theta$. In the fiber coordinates $y^1,y^2$ this is just $\dd\theta\dd y^1\dd y^2$.

In this product we write $\partial_\tau$ for the radial vector field and $D_\theta=\partial_\theta-\bar{\mathcal A}_\theta^a\partial_{y^a}$ for the $\bar g$-horizontal lift of $\partial_\theta$. Note that since we are under radial gauge, $\partial_\tau$ is horizontal already. Writing $(G^{ab})=G^{-1}$, we set for any one-form $\zeta$
$$
|\zeta|_{0,\tau}^2=\zeta(\partial_\tau)^2+L^{-2}\zeta(D_\theta)^2+e^{2\tau}G^{ab}\zeta(V_a)\zeta(V_b)
$$
and denote the associated bilinear form by $\mathsf{B}_{0,\tau}$. This is just the squared norm of $\zeta$ with respect to the metric
$$\dd\tau^2+L^2\dd\theta^2+e^{-2\tau}G_{ab}(\dd y^a+\bar{\mathcal A}^a)(\dd y^b+\bar{\mathcal A}^b).
$$
By the estimates for $G$ in Section \ref{part ii:subsubsec:two-dimensional-fixed-affine-end}, we have $\partial_\tau\log\det G=o(1)$ and $\partial_\theta\log\det G=o(1)$. In particular, $\sqrt{\det G(\tau,\theta)}=(1+o(1))\mathsf{V}(\tau)/L$ uniformly in $\theta$. Writing $\mathsf{J}$ for the density of $\dd V_g$ relative to $e^{2\tau}\mathsf{V}(\tau)\dd\tau\dd\mu$, we obtain from \eqref{part ii:eq:two-dimensional-quotient-coordinates}, \eqref{part ii:eq:two-dimensional-averaged-metric} and the comparison of $g$ with $\bar g$ that
\begin{equation}\label{part ii:eq:two-dimensional-slow-m}
\dd V_g=e^{2\tau}\mathsf{V}(\tau)\mathsf{J}\dd\tau\dd\mu,\qquad \mathsf{J}=1+o(1),\qquad
(\log \mathsf{V})'=o(1),\qquad \mathsf{V}^{\pm1}=e^{o(\tau)}.
\end{equation}
Thus, with $\mathsf{B}_\tau=\mathsf{J}e^{2\tau}g^{-1}$ and $T=\log R$, we have
\begin{equation}\label{part ii:eq:two-dimensional-cylinder-energy}
\int_{\Omega_R}|\zeta|_g^2\dd V_g=\int_{\tau_0}^T \mathsf{V}(\tau)\int_P \mathsf{B}_\tau(\zeta,\zeta)\dd\mu\dd\tau,\qquad
|\mathsf{B}_\tau-\mathsf{B}_{0,\tau}|_{\mathsf{B}_{0,\tau}}\leq\epsilon(\tau)
\end{equation}
for some $\epsilon(\tau)\to0$. This is the Dirchlet energy for the one-form $\zeta$ on $\Omega_R$.

For every smooth function $f$ on $P$ we have, with $C$ independent of $\tau$,
\begin{equation}\label{part ii:eq:two-dimensional-section-poincare}
\int_P\left|f-\int_P f\dd\mu\right|^2\dd\mu\leq C\int_P|\dd_P f|_{0,\tau}^2\dd\mu.
\end{equation}
Here $\dd_P$ denotes differentiation at fixed $\tau$. To prove this, we first subtract the fiber average of $f$. By the Poincar\'e inequality on the flat torus fibers, the squared $L^2$ norm of this difference is bounded by the vertical part of the energy multiplied by
$$
Ce^{-2\tau}\sup_\theta\diam _{\bar g}(F_{\tau,\theta})^2=o(1)
$$
by Lemma \ref{part ii:lem:two-dimensional-preparation}. The $\theta$-derivative of the fiber average is the fiber average of $D_\theta f$, since the integral of each $\partial_{y^a}f$ over the fiber vanishes. Applying the circle Poincar\'e inequality to the fiber average proves \eqref{part ii:eq:two-dimensional-section-poincare}.

\ 

We next solve the two boundary value problems on $\Omega_R$. Let $u_R$ be harmonic, zero on $\widehat\Sigma_{s_0}$ and constant on $\widehat\Sigma_R$, with the constant chosen so that the outward flux is one. For the angular coordinate we minimize
$$
\int_{\Omega_R}|\dd\theta+\dd f|_g^2\dd V_g
$$
over real functions $f$ modulo constants. We normalize the minimizer $f_R^\Theta$ by $f_R^\Theta(x_0)=0$. Then $\Theta_R=\theta+f_R^\Theta\bmod\Z$ is harmonic with zero normal derivative on both boundary components. To estimate the solutions uniformly in $R$, we compare $\dd u_R$ and $\dd\Theta_R$ with $\dd u_0$ and $\dd\theta$, respectively, where
$$
u_0(\tau)=\int_{\tau_0}^\tau\frac{\dd\sigma}{\mathsf{V}(\sigma)}.
$$
The reason for this choice is that $u_0$ and $\theta$ solve the same two problems for the energy defined by $\mathsf{B}_{0,\tau}$. To see this, if $\phi$ vanishes on the inner boundary and is constant on the outer boundary, then
$$
\int_{\tau_0}^T \mathsf{V}(\tau)\int_P \mathsf{B}_{0,\tau}(\dd u_0,\dd\phi)\dd\mu\dd\tau
=\int_{\tau_0}^T\int_P\partial_\tau\phi\dd\mu\dd\tau
=\phi|_{\widehat\Sigma_R}.
$$
The same identity holds for $\mathsf{B}_\tau$ and $u_R$ by integration by parts and the flux normalization. In the angular case $\int_P \mathsf{B}_{0,\tau}(\dd\theta,\dd\phi)\dd\mu=L^{-2}\int_P D_\theta\phi\dd\mu=0$ for every $\phi$.

Write $(\zeta_0,f)=(\dd u_0,u_R-u_0)$ in the radial case and $(\zeta_0,f)=(\dd\theta,f_R^\Theta)$ in the angular case. We have
$$
\int_{\tau_0}^T \mathsf{V}\int_P \mathsf{B}_\tau(\dd f,\dd\phi)\dd\mu\dd\tau
=\int_{\tau_0}^T \mathsf{V}\int_P (\mathsf{B}_{0,\tau}-\mathsf{B}_\tau)(\zeta_0,\dd\phi)\dd\mu\dd\tau.
$$
In the radial case, here we take $\phi$ satisfies the boundary conditions just specified above, and in the angular case there is no restriction on $\phi$.

We then estimate $\dd f$ near any $\tau_*\in[\tau_0,T]$. Put $w(\tau)=e^{-2\delta|\tau-\tau_*|}$ for a small constant $\delta>0$ and let $\bar f(\tau)=\int_P f(\tau,\cdot)\dd\mu$. We use the following test function
$$
\phi=w f-\int_{\tau_0}^\tau w'(\sigma)\bar f(\sigma)\dd\sigma,\qquad
\dd\phi=w\dd f+w'(f-\bar f)\dd\tau.
$$
In the radial case $\phi$ still vanishes on the inner boundary and is constant on the outer boundary. The integral in the definition of $\phi$ ensures that only $f-\bar f$ occurs in the term involving $w'$. By \eqref{part ii:eq:two-dimensional-section-poincare} and $|w'|\leq2\delta w$,
$$
\int_P|w'(f-\bar f)\dd\tau|_{0,\tau}^2\dd\mu
\leq C\delta^2w^2\int_P|\dd f|_{0,\tau}^2\dd\mu.
$$
Thus the contribution of this term on the left is bounded by $C\delta$ times the weighted energy of $f$. Taking $\delta$ sufficiently small and applying Cauchy--Schwarz on the right gives the energy estimate
\begin{equation}\label{part ii:eq:codim-2-radial-angular-estimate}
\int_{\tau_0}^T w\mathsf{V}\int_P|\dd f|_{0,\tau}^2\dd\mu\dd\tau\leq C\int_{\tau_0}^T w\mathsf{V}\epsilon(\tau)^2|\zeta_0|_{0,\tau}^2\dd\tau.    
\end{equation}
By \eqref{part ii:eq:two-dimensional-slow-m} we may now take $\tau_0$ large enough that $|\log \mathsf{V}(\tau)-\log \mathsf{V}(\tau_*)|\leq\delta|\tau-\tau_*|$. Since $|\dd u_0|_{0,\tau}=\mathsf{V}(\tau)^{-1}$ and $|\dd\theta|_{0,\tau}=L^{-1}$, \eqref{part ii:eq:codim-2-radial-angular-estimate} for the radial and angular cases on $J_*=[\tau_*-1,\tau_*+1]\cap[\tau_0,T]$ give
\begin{equation}\label{part ii:eq:two-dimensional-localized-base}
\int_{J_*}\int_P\left(\mathsf{V}(\tau_*)^2|\dd u_R-\dd u_0|_{0,\tau}^2+|\dd\Theta_R-\dd\theta|_{0,\tau}^2\right)\dd\mu\dd\tau\leq C\int_{\tau_0}^{\infty}e^{-\delta|\tau-\tau_*|}\epsilon(\tau)^2\dd\tau.
\end{equation}
The right hand side is bounded independently of $R$, and tends to zero as $\tau_*\to\infty$ since $\epsilon(\tau)\to0$. 

It follows that the energies of $u_R$ and $\Theta_R$ are uniformly bounded on every fixed compact region. By elliptic estimates up to the inner boundary and the chosen normalizations, a subsequence of $u_R,f_R^\Theta$ converges smoothly on compact subsets to $u,f^\Theta$ as $R\to\infty$. By the divergence theorem the fluxes of $u_R$ and $\Theta_R$ across each intermediate cross-section are one and zero, respectively. Passing to the limit gives the same fluxes for $u$ and $\Theta=\theta+f^\Theta\bmod\Z$, as well as \eqref{part ii:eq:two-dimensional-h-data} and \eqref{part ii:eq:two-dimensional-theta-data}. By \eqref{part ii:eq:two-dimensional-cylinder-energy} and \eqref{part ii:eq:two-dimensional-localized-base}, their combined energy on $[\tau_*,\tau_*+1]\times P$ is at most $C(\mathsf{V}(\tau_*)+\mathsf{V}(\tau_*)^{-1})$. Summing over unit intervals and using \eqref{part ii:eq:two-dimensional-slow-m} proves \eqref{part ii:eq:two-dimensional-subpoly}.

\

For uniqueness, let $f$ be the difference of two radial solutions or the difference of the two real-valued corrections $f^\Theta$ in the angular case. In either case, $f$ is harmonic with zero flux across every $\widehat\Sigma_s$ and satisfies homogeneous Dirichlet or Neumann boundary conditions on $\widehat\Sigma_{s_0}$. Put $E_f(s)=\int_{\Omega_s}|\dd f|_g^2\dd V_g$ and let $\bar f_s$ be the mean of $f$ on $\widehat\Sigma_s$ with respect to $\dd\mu_s$. By integration by parts,
$$
E_f(s)=\int_{\widehat\Sigma_s}(f-\bar f_s)\partial_{\nu_s}f\dd\mu_s.
$$
Since $|\dd(e^\tau)|_g=1+o(1)$, \eqref{part ii:eq:two-dimensional-slow-m} gives $\dd\mu_s=(1+o(1))s \mathsf{V}(\log s)\dd\mu$. Hence \eqref{part ii:eq:two-dimensional-section-poincare} bounds the $L^2$ norm of $f-\bar f_s$ on $\widehat\Sigma_s$ by $Cs$ times the $L^2$ norm of its tangential differential. By Cauchy--Schwarz and the coarea formula,
\begin{equation}\label{part ii:eq:two-dimensional-fixed-growth}
E_f(s)\leq Cs\int_{\widehat\Sigma_s}|\dd f|_g^2\dd\mu_s\leq Cs E_f'(s).
\end{equation}
If $E_f(s_1)>0$, integration gives $E_f(s)\geq E_f(s_1)(s/s_1)^{1/C}$ for $s\geq s_1$. This contradicts subpolynomial energy growth, hence $\dd u$ and $\dd\Theta$ are unique. The inner boundary value of $u$ and the value of $\Theta$ at $x_0$ fix the additive constants.

\

We next prove \eqref{part ii:eq:two-dimensional-base-asymptotic}. We put $R=e^{\tau_*}$ and consider the rescaled metric $g_R=R^{-2}g$. On $|\tau-\tau_*|\leq1$, we have $\mathsf{V}(\tau)/\mathsf{V}(\tau_*)=1+o(1)$. By \eqref{part ii:eq:two-dimensional-slow-m}, the normalized volume measure of this annulus is uniformly comparable to $\dd\tau\dd\mu$. Thus \eqref{part ii:eq:two-dimensional-localized-base} gives
$$
\fint_{\{|\tau-\tau_*|\leq1\}}
\left(|\mathsf{V}(\tau_*)\dd u-\dd\tau|_{g_R}^2+|\dd\Theta-\dd\theta|_{g_R}^2\right)\dd V_{g_R}=o(1).
$$
Since $\Ric_g=0$ and harmonicity, the Bochner formula shows that $|\mathsf{V}(\tau_*)\dd u|_{g_R}^2$ and $|\dd\Theta|_{g_R}^2$ are subharmonic. The mean value inequality and relative volume comparison give uniform bounds for these forms on $|\tau-\tau_*|\leq 3/4$. Interior estimates for harmonic one-forms on the noncollapsed local covers give uniform bounds for all their derivatives on smaller annuli. The same derivative bounds for $\dd\tau,\dd\theta$ follow from the construction in Section \ref{part ii:subsubsec:two-dimensional-fixed-affine-end}, hence they also converge smoothly in noncollapsed local covers. Since the above average converges to zero, from the smooth convergence in noncollapsed local covers we have that $\mathsf V(\tau_*)\dd u,\dd\tau$ and $\dd\Theta,\dd\theta$ converges to the same limit respectively. Rescaling back proves \eqref{part ii:eq:two-dimensional-base-asymptotic}.

\

Finally, by \eqref{part ii:eq:two-dimensional-base-asymptotic}, $\partial_\tau u=(1+o(1))/\mathsf{V}(\tau)>0$ for large $\tau$. The cross-section at $\tau$ has bounded intrinsic diameter under $e^{-2\tau}g$. Estimating the tangential differential of $u$ given by \eqref{part ii:eq:two-dimensional-base-asymptotic} and integrating $\partial_\tau u$ over a unit interval, we obtain
$$
\operatorname{osc}_P u(\tau,\cdot)=o(\mathsf{V}(\tau)^{-1}),\qquad
u(\tau+1,p)-u(\tau,p)=\frac{1+o(1)}{\mathsf{V}(\tau)}
$$
uniformly in $p\in P$. Thus $\max_P u(\tau,\cdot)<\min_P u(\tau+1,\cdot)$ for large $\tau$. Both extrema therefore increase to the same limit $u_\infty$, possibly infinite. Since $u$ is non-negative and harmonic, the maximum principle allows us to choose $u_*<u_\infty$ above the maximum of $u$ on the preceding compact region. Each level hypersurface of $u$ in $I=(u_*,u_\infty)$ meets every radial curve exactly once and is a smooth graph over $P$ under the flow associated to $u$. The uniform convergence to $u_\infty$ gives properness over $I$. 

We then consider a $u$-level hypersurface. Consider the vector field tangent to $u$-level hypersurfaces
$$
W=D_\theta-\frac{\dd u(D_\theta)}{\partial_\tau u}\partial_\tau.
$$
By \eqref{part ii:eq:two-dimensional-base-asymptotic}, $\dd\theta(W)=1$ and $\dd\Theta(W)=1+o(1)$. Thus $\Theta_\sigma=\theta+\sigma f^\Theta\bmod\Z$ satisfies $\dd\Theta_\sigma(W)>0$ for $0\leq\sigma\leq1$. The flow of $-f^\Theta W/\dd\Theta_\sigma(W)$ on the compact graph identifies the fibrations of $\theta$ and $\Theta$. The fibers of $\theta$ are two-tori, so the same holds for $\Theta$ on each level of $u$. This proves the last claim.

\subsubsection{Harmonic coordinates on the fiber}\label{part ii:subsubsec:two-dimensional-full-coframe}

Proposition \ref{part ii:prop:two-dimensional-base-pair} gives a $T^2$-fibration $(u,\Theta)$ sufficiently far from a fixed reference point of $\widehat E$. We now construct the two remaining harmonic coordinates along the directions of the $T^2$-fiber, which is eventually given by Proposition \ref{part ii:prop:two-dimensional-coordinates}. Let $s=e^\tau$, and continue to write $F_{\tau,\theta}$ for the fibers of the original affine bundle $\widehat\pi$. We will estimate the differentials of the new coordinates along $F_{\tau,\theta}$ and then compare these fibers with the fibers of $(u,\Theta)$. Recall that we have the fiber coordinates $y^1,y^2$ fixed after Lemma \ref{part ii:lem:two-dimensional-monodromy}. 

\ 

Consider first the case $\mathfrak A=\Id$. As in Section \ref{part ii:subsec:ray-harmonic}, we seek $S^1$-valued harmonic functions $X^a=y^a+f^a\bmod\Z$, where $a=1,2$ and the corrections $f^a$ are real-valued. Note that the monodromy for $\dd y^a$ is trivial, so they are well-defined one-forms on $\widehat E$. Requiring $\dd X^a$ to be co-closed and to have zero normal component on the inner boundary, the equation we would like to solve is 
\begin{align*}
\Delta_g f^a=\dd^*\dd y^a\quad\text{on }\widehat E,\qquad
\partial_{\nu_{s_0}}f^a=-\dd y^a(\nu_{s_0})\quad\text{on }\widehat\Sigma_{s_0}.
\end{align*}
By Lemma \ref{part ii:lem:two-dimensional-preparation}, $|\nabla_g^j\dd^*\dd y^a|_g\leq s^{-1-j+o(1)}$ for every $j\geq0$. We therefore look for corrections satisfying $|\nabla_g^j f^a|_g\leq s^{1-j+o(1)}$.  The expression for the Dirichlet energy is given by \eqref{part ii:eq:two-dimensional-cylinder-energy}. We define the Neumann operator $\mathcal L_g$ in the weak sense by
$$
\langle\mathcal L_g v,\phi\rangle
=-\int_{\tau_0}^\infty\mathsf{V}(\tau)\int_P\mathsf{B}_\tau(\dd v,\dd\phi)\dd\mu\dd\tau.
$$
Here we initially take $v$ and the test function $\phi$ to be smooth up to $\widehat\Sigma_{s_0}$ and to vanish for all sufficiently large $\tau$. Since $\nu_{s_0}$ points towards infinity, integration by parts gives
$$
\langle\mathcal L_g v,\phi\rangle
=\int_{\widehat E}\phi\Delta_g v\dd V_g
+\int_{\widehat\Sigma_{s_0}}\phi\partial_{\nu_{s_0}}v\dd\mu_{s_0}.
$$
For $\delta\in\R$, let $\mathcal H^1_\delta$ be the completion of the above test functions in the norm
$$
\|v\|_{\mathcal H^1_\delta}^2
=\int_{\tau_0}^\infty\mathsf{V}(\tau)\int_P
\left(|e^{-\delta\tau}v|^2+|\dd(e^{-\delta\tau}v)|_{0,\tau}^2\right)\dd\mu\dd\tau.
$$
We denote by $\mathcal H^{-1}_\delta$ the dual of $\mathcal H^1_{-\delta}$. We identify a function $\psi$ with the functional
$$
\langle\psi,\phi\rangle
=\int_{\tau_0}^\infty\mathsf{V}(\tau)\int_P\psi\phi\dd\mu\dd\tau
$$
whenever this pairing is continuous on $\mathcal H^1_{-\delta}$. Thus, by \eqref{part ii:eq:two-dimensional-slow-m}, for smooth $v$ the equation $\mathcal L_g v=\mathsf{J}e^{2\tau}f$ is equivalent to
$$
\Delta_g v=f\quad\text{on }\widehat E,\qquad
\partial_{\nu_{s_0}}v=0\quad\text{on }\widehat\Sigma_{s_0}.
$$
By \eqref{part ii:eq:two-dimensional-cylinder-energy} and $|\dd\tau|_{0,\tau}=1$, applying Cauchy--Schwarz to $e^{-\delta\tau}\dd v$ and $e^{\delta\tau}\dd\phi$ gives
$$
|\langle\mathcal L_g v,\phi\rangle|
\leq C_\delta\|v\|_{\mathcal H^1_\delta}\|\phi\|_{\mathcal H^1_{-\delta}}.
$$
Hence $\mathcal L_g$ extends by density to a bounded linear operator $\mathcal L_g:\mathcal H^1_\delta\to\mathcal H^{-1}_\delta$ for every $\delta\in\R$. We call the numbers $2\pi k/L$, $k\in\Z$ the exceptional weights. These are precisely the real numbers $\delta$ for which $e^{\delta\tau}\cos(2\pi k\theta)$ is harmonic on the flat cylinder with metric $\dd\tau^2+L^2\dd\theta^2$ for some $k\in\Z$. Our next lemma addresses the solvability of the equation.

\begin{lemma}\label{part ii:lem:two-dimensional-poisson}
For $\delta>0$ with $\delta\notin(2\pi/L)\Z$, the operator $\mathcal L_g:\mathcal H^1_\delta\to\mathcal H^{-1}_\delta$ is surjective with finite-dimensional kernel $\mathcal K_\delta$. The kernel is constant between adjacent exceptional weights. If $f$ is smooth and $|\nabla_g^j f|_g\leq s^{\sigma-2-j+o(1)}$ for all $j\geq0$ and some $\sigma<\delta$, then $\Delta_g v=f$ on $\widehat E$ admits a solution in $\mathcal H^1_\delta$ for any smooth Neumann boundary data on $\widehat\Sigma_{s_0}$. Every such solution satisfies
\begin{equation}\label{part ii:eq:two-dimensional-poisson-growth}
|\nabla_g^j v|_g\leq C_{j,\varepsilon}s^{\delta-j+\varepsilon}\qquad(j\geq0,\ \varepsilon>0).
\end{equation}
\end{lemma}

\begin{proof}
We follow the weighted Fredholm argument on a cylinder (for example \cite{LockhartMcOwen}). Fix $\delta>0$ with $\delta\notin(2\pi/L)\Z$. Write $\mathcal H^{\pm1}=\mathcal H^{\pm1}_0$ and put $\mathcal L_{g,\delta}=e^{-\delta\tau}\mathcal L_g e^{\delta\tau}$. To prove that the range is closed and the kernel is finite-dimensional, we first show that for some $\tau_1>\tau_0$,
\begin{equation}\label{part ii:eq:weighted-estimate-sobolev-cylinder}
    \|v\|_{\mathcal H^1}\leq C_\delta\|\mathcal L_{g,\delta}v\|_{\mathcal H^{-1}}
\qquad\text{for all }v\in C_c^\infty(\{\tau>\tau_1\}).
\end{equation}
For $\phi\in\mathcal H^1$, the definition of $\mathcal L_g$ gives
$$
-\langle\mathcal L_{g,\delta}v,\phi\rangle
=-\langle\mathcal L_g(e^{\delta\tau}v),e^{-\delta\tau}\phi\rangle=\int_{\tau_0}^\infty\mathsf{V}(\tau)\int_P\mathsf{B}_\tau(\dd v+\delta v\dd\tau,\dd\phi-\delta\phi\dd\tau)\dd\mu\dd\tau.
$$
By \eqref{part ii:eq:two-dimensional-cylinder-energy}, replacing $\mathsf{B}_\tau$ by $\mathsf{B}_{0,\tau}$ in this integral introduces an error bounded by $o(1)\|v\|_{\mathcal H^1}\|\phi\|_{\mathcal H^1}$, where $o(1)\to0$ as $\tau_1\to\infty$.

Let $\bar v(\tau,\theta)$ be the average of $v$ over $F_{\tau,\theta}$ with respect to Haar probability measure and put $v^\perp=v-\bar v$. As in the proof of \eqref{part ii:eq:two-dimensional-section-poincare}, the fiber averages of $\partial_\tau v$ and $D_\theta v$ are $\partial_\tau\bar v$ and $\partial_\theta\bar v$, respectively. Thus the integral with $\mathsf{B}_{0,\tau}$ has no mixed terms between functions constant on each fiber and functions of mean zero on each fiber.

We first estimate $v^\perp$ by taking $\phi=v^\perp$. The integral with $\mathsf{B}_{0,\tau}$ is then
$$
\int_{\tau_0}^\infty\mathsf{V}(\tau)\int_P
\left(|\dd v^\perp|_{0,\tau}^2-\delta^2|v^\perp|^2\right)\dd\mu\dd\tau.
$$
By the Poincar\'e inequality on the torus fibers and Lemma \ref{part ii:lem:two-dimensional-preparation},
$$
\int_P|v^\perp|^2\dd\mu
\leq Ce^{-2\tau}\sup_\theta\diam _{\bar g}(F_{\tau,\theta})^2
\int_P|\dd v^\perp|_{0,\tau}^2\dd\mu
=o(1)\int_P|\dd v^\perp|_{0,\tau}^2\dd\mu.
$$
Thus for $\tau_1$ sufficiently large we can absorb the term involving $\delta^2|v^\perp|^2$. The integral with $\mathsf{B}_{0,\tau}$ is then at least $\tfrac12\|v^\perp\|_{\mathcal H^1}^2$. Including the error from \eqref{part ii:eq:two-dimensional-cylinder-energy} gives
$$
\|v^\perp\|_{\mathcal H^1}\leq C_\delta\|\mathcal L_{g,\delta}v\|_{\mathcal H^{-1}}+o(1)\|v\|_{\mathcal H^1}.
$$

To estimate $\bar v$, put $w=\mathsf{V}^{1/2}\bar v$ and extend $w$ by zero to the full cylinder $\R\times(\R/\Z)$. For any smooth compactly supported function $\psi$ on this cylinder, we take $\phi=\mathsf{V}^{-1/2}\psi$ on the end. With this choice the two factors of $\mathsf{V}^{-1/2}$ cancel the density $\mathsf{V}$ in the integral. We have
$$
\partial_\tau\bar v=\mathsf{V}^{-1/2}\left(\partial_\tau w-\tfrac12(\log\mathsf{V})'w\right)
$$
and similarly for $\phi$. By \eqref{part ii:eq:two-dimensional-slow-m}, $(\log\mathsf{V})'=o(1)$. Thus in the usual Sobolev norm on the full cylinder we have
$$
c\|\bar v\|_{\mathcal H^1}\leq\|w\|_{H^1}\leq C\|v\|_{\mathcal H^1},\qquad
\|\phi\|_{\mathcal H^1}\leq C\|\psi\|_{H^1}.
$$
Substituting in the integral with $\mathsf{B}_{0,\tau}$ and including the error from \eqref{part ii:eq:two-dimensional-cylinder-energy}, we obtain
$$-\langle\mathcal L_{g,\delta}v,\phi\rangle=\int_{\R\times(\R/\Z)}
\left((\partial_\tau w+\delta w)(\partial_\tau\psi-\delta\psi)+L^{-2}\partial_\theta w\partial_\theta\psi\right)\dd\tau\dd\theta+o(1)\|v\|_{\mathcal H^1}\|\psi\|_{H^1}.$$
Integration by parts gives $-\langle((\partial_\tau+\delta)^2+L^{-2}\partial_\theta^2)w,\psi\rangle$ for the integral. Since $\delta\notin(2\pi/L)\Z$, the standard Fourier estimate on the flat cylinder gives
$$
\|w\|_{H^1}\leq C_\delta\|((\partial_\tau+\delta)^2+L^{-2}\partial_\theta^2)w\|_{H^{-1}}.
$$
Taking the supremum over $\|\psi\|_{H^1}\leq1$ in the preceding identity, we therefore obtain
$$
\|\bar v\|_{\mathcal H^1}\leq C_\delta\|\mathcal L_{g,\delta}v\|_{\mathcal H^{-1}}+o(1)\|v\|_{\mathcal H^1}.
$$
Adding the two estimates and taking $\tau_1$ sufficiently large, we absorb the term $o(1)\|v\|_{\mathcal H^1}$ and obtain the desired estimate \eqref{part ii:eq:weighted-estimate-sobolev-cylinder}.

We then choose a smooth cutoff $\chi$ supported in $\{\tau>\tau_1\}$ and equal to one near infinity. Applying this estimate to $\chi v$ and using the local elliptic estimate for $(1-\chi)v$ gives, for some fixed $R_1$,
$$
\|v\|_{\mathcal H^1}\leq C_\delta\left(\|\mathcal L_{g,\delta}v\|_{\mathcal H^{-1}}+\|v\|_{L^2(\Omega_{R_1},g)}\right).
$$
Indeed, $[\mathcal L_{g,\delta},\chi]$ is of first order with coefficients supported in the interior of $\Omega_{R_1}$, so integration by parts gives $\|[\mathcal L_{g,\delta},\chi]v\|_{\mathcal H^{-1}}\leq C\|v\|_{L^2(\Omega_{R_1},g)}$. The local estimate follows by testing against $(1-\chi)^2v$. By density the displayed estimate holds for all $v\in\mathcal H^1$. Rellich compactness on $\Omega_{R_1}$ gives closed range and finite-dimensional kernel for $\mathcal L_{g,\delta}$. By conjugation the same holds for $\mathcal L_g:\mathcal H^1_\delta\to\mathcal H^{-1}_\delta$.

To prove surjectivity, suppose $z\in\mathcal H^1_{-\delta}$ satisfies $\langle\mathcal L_g v,z\rangle=0$ for all $v\in\mathcal H^1_\delta$. Since $\delta>0$, we have $\mathcal H^1_{-\delta}\subset\mathcal H^1_\delta$. Taking $v=z$ gives $\int_{\widehat E}|\dd z|_g^2\dd V_g=0$. Thus $z$ is constant, and by \eqref{part ii:eq:two-dimensional-slow-m} the only constant in $\mathcal H^1_{-\delta}$ is zero. Since the range is closed, $\mathcal L_g$ is surjective.

The operators $\mathcal L_{g,\delta}:\mathcal H^1\to\mathcal H^{-1}$ depend continuously on $\delta$, so their Fredholm index is constant between adjacent exceptional weights. The kernels $\mathcal K_\delta$ of $\mathcal L_g$ are nested and have the same dimension on each such interval of positive weights, hence coincide.

Finally, $e^{-\delta\tau}\mathsf{J}e^{2\tau}f=O(e^{(\sigma-\delta)\tau+o(\tau)})$ is square integrable with respect to $\mathsf{V}\dd\tau\dd\mu$ by \eqref{part ii:eq:two-dimensional-slow-m} and $\sigma<\delta$. Thus $\mathsf{J}e^{2\tau}f\in\mathcal H^{-1}_\delta$. For any smooth Neumann data on $\widehat\Sigma_{s_0}$, the boundary integral in the weak formulation also defines an element of $\mathcal H^{-1}_\delta$ by the trace theorem. Surjectivity and elliptic regularity therefore give a smooth solution $v\in\mathcal H^1_\delta$.

To prove \eqref{part ii:eq:two-dimensional-poisson-growth} for any such solution, put $A_R=\{R/2<s<2R\}$ and $A'_R=\{3R/4<s<3R/2\}$. By \eqref{part ii:eq:two-dimensional-slow-m} and the definition of the weighted norm,
$$
\Vol_g(A_R)=R^{2+o(1)},\qquad
\int_{A_R}|v|^2\dd V_g\leq C_\delta R^{2+2\delta}\|v\|_{\mathcal H^1_\delta}^2.
$$
The interior estimate for the Poisson equation and relative volume comparison give
\begin{equation}\label{part ii:eq:two-dimensional-weighted-pointwise}
\sup_{A'_R}|v|\leq C\left(\fint_{A_R}|v|^2\dd V_g\right)^{1/2}+CR^2\sup_{A_R}|f|
\leq R^{\delta+o(1)}.
\end{equation}
On the noncollapsed local covers for $R^{-2}g$, the equation is $\Delta_{R^{-2}g}v=R^2 f$ and $|\nabla_{R^{-2}g}^j(R^2 f)|_{R^{-2}g}\leq R^{\sigma+o(1)}$ for every $j\geq0$. Interior elliptic estimates and rescaling back to $g$ give \eqref{part ii:eq:two-dimensional-poisson-growth}.
\end{proof}

We return to the case $\mathfrak A=\Id$ and construct the circle-valued harmonic functions $X^a=y^a+f^a\bmod\Z$ for $a=1,2$. By the estimates for $\dd y^a$ in Lemma \ref{part ii:lem:two-dimensional-preparation}, we can apply Lemma \ref{part ii:lem:two-dimensional-poisson} with $\sigma=1$ to solve the Neumann problem for $f^a$ in $\mathcal H^1_\delta$ for each non-exceptional weight $\delta>1$. To obtain the desired growth bound on $f^a$, we want to apply \eqref{part ii:eq:two-dimensional-poisson-growth} to the same solution for $\delta$ arbitrarily close to $1$ from above.

We take
\begin{equation}\label{e:weights-delta}
\delta_* \equiv \min\left(\{2\}\cup\{2\pi k/L:k\in\Z,\ 2\pi k/L>1\}\right),\qquad
\mathcal K=\mathcal K_\delta\quad(1<\delta<\delta_*).
\end{equation}
By Lemma \ref{part ii:lem:two-dimensional-poisson}, the kernel $\mathcal K$ is independent of $\delta$ in this interval. The same holds for the set of solutions of the Neumann problem for $f^a$. Taking $\delta$ arbitrarily close to $1$ and $\varepsilon$ arbitrarily small in \eqref{part ii:eq:two-dimensional-poisson-growth}, we obtain
$$
|\nabla_g^j f^a|_g\leq s^{1-j+o(1)},\qquad
|\nabla_g^j\dd X^a|_g\leq s^{-j+o(1)}\qquad(j\geq0).
$$
The correction $f^a$ is determined up to addition of an element of $\mathcal K$, which need not be constant. We choose a unique $f^a$ by requiring
\begin{equation}\label{part ii:eq:two-dimensional-kernel-normalization}
\int_{\Omega_{2s_0}}\langle\dd X^a,\dd v\rangle_g\dd V_g=0\quad(v\in\mathcal K),\qquad f^a(x_0)=0.
\end{equation}
To achieve the first condition, we subtract from $\dd X^a$ its $L^2(\Omega_{2s_0},g)$ orthogonal projection onto $\dd\mathcal K$, which determines $\dd f^a$ uniquely. The second condition fixes the additive constant. For $a=1,2$, put $\alpha_0^a=\dd y^a$ and $\alpha^a=\dd X^a=\alpha_0^a+\dd f^a$. Thus $\alpha^a$ is closed and coclosed, has the same periods as $\alpha_0^a$ and has zero normal component on $\widehat\Sigma_{s_0}$.

Finally we show that $(u,\Theta,X^1,X^2)$ provides a global coordinate system of the end $\widehat{E}$. Note that in this trivial monodromy case, $y^1,y^2$, hence our $X^1,X^2$, are circle-valued functions. We first prove that the four differentials are linearly independent. Global invertibility will then follow from their periods. The estimate $|\dd f^a|_g\leq s^{o(1)}$ actually improves by a factor of $s^{-1}$ along the original torus fibers $F=F_{\tau,\theta}$. We write $\dd_F f$ for the restriction of $\dd f$ to $TF$. The following lemma applies to both cases of monodromy.

\begin{lemma}\label{part ii:lem:two-dimensional-vertical-derivative}
Let $f$ be a real-valued function. If $|\nabla_g^j f|_g\leq s^{d-j+o(1)}$ for $j=1,2$, then $|\dd_F f|_g\leq s^{d-2+o(1)}$.
\end{lemma}
\begin{proof}
The restriction of $f$ to $F$ has a critical point. Integrating its intrinsic Hessian along minimizing geodesics in $F$ from this point, we obtain
$$
\sup_F|\dd_F f|_g
\leq\diam (F)\sup_F|\Hess_F f|
\leq\diam (F)\sup_F\left(|\nabla_g^2 f|_g+|\II_F|_g|\dd f|_g\right).
$$
By Lemma \ref{part ii:lem:two-dimensional-preparation}, $\diam (F)=s^{o(1)}$ and $|\II_F|_g=o(s^{-1})$. This proves the estimate.
\end{proof}

Applying Lemma \ref{part ii:lem:two-dimensional-vertical-derivative} to $f^1,f^2$ with $d=1$, we obtain
\begin{equation}\label{part ii:eq:two-dimensional-torus-vertical}
(\dd_F X^1,\dd_F X^2)=(\dd_F y^1,\dd_F y^2)+O(s^{-1+o(1)}).
\end{equation}
By \eqref{part ii:eq:two-dimensional-base-asymptotic} and \eqref{part ii:eq:two-dimensional-slow-m}, $|\nabla_g^j u|_g+|\nabla_g^j f^\Theta|_g\leq s^{-j+o(1)}$ for $j=1,2$. Applying the same lemma to $u,f^\Theta$ with $d=0$ and using $\dd_F\theta=0$, we obtain
$$
|\dd_F u|_g+|\dd_F\Theta|_g=|\dd_F u|_g+|\dd_F f^\Theta|_g\leq s^{-2+o(1)}.
$$
Since $(u,\Theta)$ is a submersion by Proposition \ref{part ii:prop:two-dimensional-base-pair}, it suffices to show that $\dd X^1,\dd X^2$ are linearly independent on its fibers to get local invertibility. To this end we perturb the original fiber generators $V_a=\partial_{y^a}$ to vector fields $W_a$ tangent to $(u,\Theta)$-fibers. We have $|\partial_\tau|_g+|\partial_\theta|_g\leq Cs$ by \eqref{part ii:eq:two-dimensional-quotient-coordinates}, \eqref{part ii:eq:two-dimensional-averaged-metric} and Lemma \ref{part ii:lem:two-dimensional-preparation}. Thus \eqref{part ii:eq:two-dimensional-base-asymptotic} gives
\begin{equation}\label{part ii:eq:deviation-base}
\begin{pmatrix}
\mathsf{V}(\tau)\partial_\tau u & \mathsf{V}(\tau)\partial_\theta u\\
\partial_\tau\Theta & \partial_\theta\Theta
\end{pmatrix}=\Id+o(1).    
\end{equation}
Hence there are unique $b_a,c_a$ such that
$$
W_a=V_a+b_a\partial_\tau+c_a\partial_\theta,\qquad
\dd u(W_a)=\dd\Theta(W_a)=0.
$$
Solving this system using the matrix above and $|V_a|_g\leq s^{o(1)}$, we obtain
$$
|b_a|+|c_a|\leq C\left(\mathsf{V}(\tau)|\dd_F u|_g+|\dd_F\Theta|_g\right)|V_a|_g\leq s^{-2+o(1)}.
$$
Thus $|W_a-V_a|_g\leq s^{-1+o(1)}$. By \eqref{part ii:eq:two-dimensional-torus-vertical} and $|\dd X^b|_g\leq s^{o(1)}$,
$$
\dd X^b(W_a)=\dd X^b(V_a)+O(s^{-1+o(1)})=\delta_a^b+O(s^{-1+o(1)}).
$$
This proves local invertibility.

By the proof of Proposition \ref{part ii:prop:two-dimensional-base-pair}, each sufficiently large $u$-level meets every integral curve of $\partial_\tau$ exactly once and transversely. Hence $(\theta,y^1,y^2)$ identifies this level with $T^3$. Under this identification the local diffeomorphism $(\Theta,X^1,X^2):T^3\to T^3$ is homotopic to the identity since the corrections $f^\Theta,f^1,f^2$ are real-valued. It is therefore a covering of degree one, hence a diffeomorphism. Recall that we set the range of $u$ to be the interval $I$. After taking out a larger compact set to get $E$ and adjusting $I$ if necessary, we conclude that $(u,\Theta,X^1,X^2)$ gives a diffeomorphism from $\widehat E$ onto $I\times T^3$.

\

We now consider the case $\mathfrak A\neq\Id$. We write $(x,y)=(y^1,y^2)$. Recall that $x,y$ are period-one fiber coordinates on the pullback of $\widehat E$ to the universal cover $\widetilde B$ of $\widehat B$. By Lemma \ref{part ii:lem:two-dimensional-monodromy}, we recover $\widehat E$ by 
$$
(\theta,x,y)\longmapsto(\theta+1,x -n y, y).
$$
Thus $y$ is a well-defined $S^1$-valued function on $\widehat E$, whereas $\dd x$ changes by $-n\dd y$. We therefore use the three globally defined one-forms
$$
\beta_0=\dd\theta,\qquad \alpha_0=\dd y,\qquad \eta_0=\dd x + n\theta\dd y.
$$
As in the $T^3$-case, we apply Lemma \ref{part ii:lem:two-dimensional-poisson} to correct $y$ to an $S^1$-valued harmonic function $Y = y + f^Y \bmod\Z$, with the normalization \eqref{part ii:eq:two-dimensional-kernel-normalization}. We write $\Theta=\theta+f^\Theta\bmod\Z$ as in Proposition \ref{part ii:prop:two-dimensional-base-pair} and put $\beta=\dd\Theta$, $\alpha=\dd Y$. For every $j\geq0$ we have
$$
|\nabla_g^j f^\Theta|_g\leq s^{-j+o(1)},\qquad
|\nabla_g^j f^Y|_g\leq s^{1-j+o(1)}.
$$
For $f^\Theta$ this follows from \eqref{part ii:eq:two-dimensional-base-asymptotic} when $j\geq1$, and for $j=0$ we integrate along the radial curves.

For the last direction, we seek a coclosed one-form $\eta$ satisfying $\dd\eta=n\beta\wedge\alpha$. Since $\dd\eta_0=n\beta_0\wedge\alpha_0$ and adding an exact form leaves the exterior derivative unchanged, we first replace $\eta_0$ by a form with the required exterior derivative. As in \eqref{part i:eq:one-dimensional-harm-central-reference}, put
\begin{equation}\label{part ii:eq:two-dimensional-central-reference}
\eta_{\mathrm{ref}}=\eta_0+n\left(f^\Theta\alpha_0-f^Y \beta_0+
\tfrac12(f^\Theta\dd f^Y - f^Y\dd f^\Theta)\right).
\end{equation}
Direct differentiation gives $\dd\eta_{\mathrm{ref}}=n\beta\wedge\alpha$. Estimating on $0\leq\theta\leq1$ using Lemma \ref{part ii:lem:two-dimensional-preparation} and the preceding bounds, we obtain $|\nabla_g^j\eta_{\mathrm{ref}}|_g\leq s^{-j+o(1)}$ for every $j\geq0$. We can therefore apply Lemma \ref{part ii:lem:two-dimensional-poisson} with $\sigma=1$ to solve
$$
\Delta_g f^Z=\dd^*\eta_{\mathrm{ref}}\quad\text{on }\widehat E,\qquad
\partial_{\nu_{s_0}}f^Z=-\eta_{\mathrm{ref}}(\nu_{s_0})\quad\text{on }\widehat\Sigma_{s_0}.
$$
This gives
\begin{equation}\label{part ii:eq:two-dimensional-central-harmonic}
\eta=\eta_{\mathrm{ref}}+\dd f^Z,\qquad
\dd\eta=n\beta\wedge\alpha,\qquad \dd^*\eta=0,\qquad
\eta(\nu_{s_0})|_{\widehat\Sigma_{s_0}}=0.
\end{equation}
We impose \eqref{part ii:eq:two-dimensional-kernel-normalization} with $\eta,f^Z$ in place of $\dd X^a,f^a$. As in the torus case, this determines the same $f^Z\in\mathcal H^1_\delta$ for every $1<\delta<\delta_*$ and gives $|\nabla_g^j f^Z|_g\leq s^{1-j+o(1)}$ for every $j\geq0$.

To obtain the last harmonic coordinate, we lift $\theta,x,y$ to real-valued functions on the universal cover $\widetilde E$ of $\widehat E$. We write $\Theta=\theta+f^\Theta$, $X=x+f^X$ and put
$$
Z=y+\tfrac n2\theta x+\tfrac n2(xf^\Theta-\theta f^X)+f^Z.
$$
Expanding \eqref{part ii:eq:two-dimensional-central-reference} gives
$$
\eta=\dd Z+\tfrac n2(\Theta\dd X-X\dd\Theta).
$$
Since $\Theta$ and $X$ are harmonic, $\dd^*(\Theta\dd X-X\dd\Theta)=-\langle\dd\Theta,\dd X\rangle_g+\langle\dd X,\dd\Theta\rangle_g=0$. Thus $\dd^*\eta=0$ implies that $Z$ is harmonic.

Recall that the universal cover $\widetilde E$ is an $\R^2$-bundle over $\widetilde B$ with coordinates $(\tau,\theta,x,y)$. The deck transformation group is generated by the unit translations in $x,y$ and the angular identification $(\theta,x,y)\mapsto(\theta+1,x,y-nx)$. As in Section \ref{part ii:subsubsec:models-alg}, we put
\begin{equation}\label{part ii:eq:two-dimensional-asymmetric-y}
    X=Z-\frac n2\Theta Y
     =x-n\theta f^Y-\frac n2 f^\Theta f^Y+f^Z.
\end{equation}
Then $\eta=\dd X + n\Theta\dd Y$. Since $f^\Theta,f^Y,f^Z$ are single-valued on $\widehat E$, the same identifications hold with $(\theta,x,y)$ replaced by $(\Theta,X,Y)$. Consequently, the three generators of the deck transformation group act on the harmonic functions $(\Theta, Y , Z)$ by
$$
(\Theta,Y+1,Z+\tfrac n2\Theta),\qquad (\Theta,Y ,Z+1),\qquad (\Theta+1,Y,Z-\tfrac n2 Y),
$$
respectively. Since $(\Theta,X,Y)$ satisfies the same identifications as $(\theta,x,y)$, the harmonic functions $(u,\Theta, Y,Z)$ define a map
$$
\widehat E\longrightarrow I\times P,\qquad
p\longmapsto\left(u(p),[\Theta, Y,Z-\tfrac n2\Theta Y]\right),
$$
where the three functions inside the brackets are evaluated at any lift of $p$.

Finally we show that $(u,\Theta, Y, Z)$ gives a diffeomorphism of the end onto $I\times P$. By Lemma \ref{part ii:lem:two-dimensional-vertical-derivative},
$$
|\dd_F f^\Theta|_g\leq s^{-2+o(1)},\qquad
|\dd_F f^Y|_g+|\dd_F f^Z|_g\leq s^{-1+o(1)}.
$$
Since $|f^\Theta|\leq s^{o(1)}$ and $|f^Y|\leq s^{1+o(1)}$, it follows from \eqref{part ii:eq:two-dimensional-asymmetric-y} that on $0\leq\theta\leq1$,
\begin{equation}\label{part ii:eq:two-dimensional-nil-vertical}
(\dd_F X,\dd_F Y)=(\dd_F x,\dd_F y)+O(s^{-1+o(1)}).
\end{equation}
As in the trivial monodromy case, we perturb $V_1=\partial_x,V_2=\partial_y$ to vector fields $W_1,W_2$ tangent to the fibers of $(u,\Theta)$ with $|W_a-V_a|_g\leq s^{-1+o(1)}$. Since $|\dd X|_g+|\dd Y|_g\leq s^{o(1)}$ on $0\leq\theta<1$ by \eqref{part ii:eq:two-dimensional-asymmetric-y}, we obtain from \eqref{part ii:eq:two-dimensional-nil-vertical} that
\begin{equation}\label{part ii:eq:deviation-fiber}
    \begin{pmatrix}
\dd X(W_1)&\dd X(W_2)\\
\dd Y(W_1)&\dd Y(W_2)
\end{pmatrix}
=\Id+O(s^{-1+o(1)}).
\end{equation}
This proves local invertibility.

By the proof of Proposition \ref{part ii:prop:two-dimensional-base-pair}, $(\theta,x,y)$ identifies each sufficiently large $u$-level with $P$. Since $(\theta,x,y)$ and $(\Theta,X,Y)$ transform by the same affine maps, the straight-line homotopy between them on the universal cover descends to $P$. Hence the local diffeomorphism $(\Theta,X,Y):P\to P$ is homotopic to the identity and is therefore a covering of degree one. After adjusting $E$ and $I$ as in the trivial monodromy case, we obtain the desired diffeomorphism $\widehat E\to I\times P$. Lifting to $\widetilde E$ and replacing $Y$ by $Z=Y+\tfrac n2\Theta X$ gives global harmonic coordinates $(u,\Theta,X,Z)$.

\

The closed forms $\dd\Theta,\alpha^1,\alpha^2$ in the torus case and $\dd\Theta,\alpha$ in the Heisenberg case represent independent period classes. Extending by linearity gives a harmonic representative of each class in their span. For each fiber form $\zeta$ in $(\alpha^1,\alpha^2)$ or $(\alpha,\eta)$, the preceding estimates and \eqref{part ii:eq:two-dimensional-slow-m} give
\begin{equation}\label{part ii:eq:derivative of harmonic frame codim 2}
|\nabla_g^j\zeta|_g\leq s^{-j+o(1)}\quad(j\geq0),\qquad\int_{\Omega_R}|\zeta|_g^2\dd V_g\leq R^{2+o(1)}.    
\end{equation}

We have thus proved the following proposition.

\begin{proposition}\label{part ii:prop:two-dimensional-coordinates}
By adjusting the interval $I$, the end $E$, and the finite cover $\widehat E$ suitably, the monodromy $\mathfrak A$ is either $\Id$ or unipotent and the following coordinates identify $\widehat E$ with $I\times P$.
\begin{enumerate}
\item If $\mathfrak A=\Id$, the harmonic functions $(u,\Theta,X^1,X^2)$ give a diffeomorphism from $\widehat E$ to $I\times T^3$, with $\Theta,X^1,X^2$ circle-valued.
\item If $\mathfrak A\neq\Id$, the harmonic functions $(u,\Theta, Y ,Z)$ give a diffeomorphism from $\widehat E$ to $I\times P$. 
\end{enumerate}
\end{proposition}

\subsection{Construction of the comparison metric in the circular case}\label{part ii:subsec:two-dimensional-central-errors}

We now prove the circular case of Theorem \ref{part ii:thm:two-dimensional-main}. Recall that we have the harmonic coordinates from Proposition \ref{part ii:prop:two-dimensional-coordinates}, which identifies the end $\widehat E$ to $I\times P$, with $P$ being $T^3$ or a Heisenberg nilmanifold. This provides an affine structure on $\widehat E$ that is the pullback of the standard affine structure on $I\times P$. In particular, we have the local torus action or Heisenberg action pulled back from $I\times P$, and in both cases we have local $T^2$-actions by translations along the fibers of $(u,\Theta)$. We perform the averaging in two steps. We first average $g$ over the two-tori on which $u$ and $\Theta$ are constant. We then average the quotient metric and the fiber metric of the resulting invariant metric over the angular circle parametrized by $\Theta$ at fixed $u$.  At scale $R$ these two-tori have rescaled diameter at most $R^{-1+o(1)}$, whereas the angular circle in the base has rescaled length bounded away from zero. This distinction accounts for the two decay estimates below. The error of fiber averaging decays faster than every inverse power of $R$. For the angular dependence of the quotient and fiber metrics the first non-zero frequency on the link gives the threshold $2\pi/L$.
We then use the radial equations of Section \ref{part ii:subsec:ray-models} to identify a single invariant Ricci-flat metric approximating the quotient and fiber metrics. To compare the full metrics we must also determine the torus connection. We do this by a translation on each torus fiber and finally descend the comparison to $E$.

Throughout Section \ref{part ii:subsec:two-dimensional-central-errors}, we work on the finite cover $\widehat E$ with trivial or non-trivial unipotent monodromy as in Lemma \ref{part ii:lem:two-dimensional-monodromy}, and identify $\widehat E$ with $I\times P$ via the diffeomorphism of Proposition \ref{part ii:prop:two-dimensional-coordinates}. For simplicity, in the Heisenberg case we will also write $(X^1,X^2)=(Y, X)$.

\subsubsection{fiber and angular averages}\label{part ii:subsubsec:two-dimensional-fiber-angular-averages}

Write $F_{u,\Theta}$ for a fiber of $(u,\Theta)$ and keep $F_{\tau,\theta}$ for a $(\tau,\theta)$-fiber. We use the following column of one-forms on $\widehat E$,
$$
\boldsymbol\alpha=
\begin{cases}
(\alpha^1,\alpha^2)^T=(\dd X^1,\dd X^2)^T & \text{if }\mathfrak A=\Id,\\
(\alpha,\eta)^T=(\dd Y,\dd X + n\Theta\dd Y)^T & \text{if }\mathfrak A\ne\Id.
\end{cases}
$$
Recall that $X = Z-\tfrac n2\Theta Y$ in the second case. The one-form $\eta$ is globally defined on $\widehat E$. Putting $n=0$ in the first case, we have
\begin{equation}\label{part ii:eq:two-dimensional-model-coframe}
\dd\boldsymbol\alpha=N_0\dd\Theta\wedge\boldsymbol\alpha,\qquad
N_0=\begin{pmatrix}0&0\\ n&0\end{pmatrix}.
\end{equation}

As in Section \ref{part ii:subsubsec:ray-averaging-in-the-fixed-harmonic-frame}, we average the coefficients of a tensor in the coframe $(\dd u,\dd\Theta,\boldsymbol\alpha)$ over $F_{u,\Theta}$ with respect to Haar probability measure. In the period-one coordinates $(X^1,X^2)$ or $(X,Y)$ this is the usual integral over the unit torus. Denote this operation by $\Pi_F$ and set
$$
\check g=\Pi_Fg,\qquad q=g-\check g.
$$
Note that $\check g$ is precisely the average of $g$ along the local two-torus action provided by the affine structure of $I\times P$.  This is different from the $\bar g$ of Section \ref{part ii:subsubsec:two-dimensional-fixed-affine-end}, which was obtained by averaging over the original fibers. From now on $\check h,\check G$ denote the quotient and fiber metrics of $\check g$. More precisely, we write
\begin{equation}\label{part ii:eq:two-dimensional-central-reduction}
\check g=\check h+\check G_{ab}(\boldsymbol\alpha^a+\mathcal A^a)(\boldsymbol\alpha^b+\mathcal A^b),\qquad v=\sqrt{\det \check G},
\end{equation}
where the one-forms $\mathcal A^a$ on $I\times S^1$ are determined by requiring $\boldsymbol\alpha^a+\mathcal A^a$ to vanish on the $\check g$-horizontal planes. Thus $v$ is the $\check g$-area of $F_{u,\Theta}$.

As in Section \ref{part ii:subsubsec:two-dimensional-fixed-affine-end}, let $\bnabla$ be the flat connection on the rank-two bundle $\check{\mathfrak{a}}$ determined by the period lattice of the torus bundle $(u,\Theta):\widehat E\to I\times S^1$. We denote by $\check{\mathsf F}$ the curvature of the horizontal connection of this torus bundle determined by $\check g$, which is a two-form with value being  a section of $\check{\mathfrak a}$. Since $\boldsymbol\alpha=(I_2+\Theta N_0)(\dd Y,\dd X)^T$ in the Heisenberg case and $N_0=0$ in the torus case, we have in both cases
$$
\bnabla \check G=\dd \check G+(N_0^T\check G+\check GN_0)\dd\Theta,\qquad
\check{\mathsf F}=\dd\mathcal A-N_0\dd\Theta\wedge\mathcal A.
$$
We denote by $\Pi_\Theta$ the average of the coefficients in the coframe $(\dd u,\dd\Theta,\boldsymbol\alpha)$ over $0\leq\Theta\leq1$ at fixed $u$.

We let $\bar u(\tau)$ be the average of $u$ over the cross-section $\widehat\Sigma_{e^\tau}$ with respect to the probability measure $\dd\mu$ on $P$, that is,
$$
\bar u(\tau)=\int_P u(\tau,p)\dd\mu(p).
$$
By \eqref{part ii:eq:two-dimensional-base-asymptotic}, we have $\bar u'(\tau)=(1+o(1))/\mathsf V(\tau)>0$ for sufficiently large $\tau$. We therefore put $\lambda(u)=\bar u^{-1}(u)$. Then
\begin{equation}\label{part ii:eq:two-dimensional-radial-radius-comparison}
\lambda(u)=\tau+o(1),\qquad
\frac{\dd\lambda}{\dd u}=(1+o(1))\mathsf V(\lambda).
\end{equation}
Note that by construction $u$ radial harmonic function, and here $e^{\lambda}$ is comparable to the distance function $r$. For each sufficiently large $R$, we put
$$
A_R=\{R/2<e^{\lambda(u)}<2R\},\qquad g_R=R^{-2}g.
$$
We say that a quantity \emph{decays rapidly} if for every $N>0$, it is $O(R^{-N})$ on $A_R$ as $R\to\infty$, together with all its covariant derivatives measured in $g_R$. 

\begin{lemma}\label{part ii:lem:two-dimensional-central-fiber-twist}
Both $q$ and $\check{\mathsf F}$ decay rapidly. More precisely, for every integer $k\geq0$ and every $N>0$, we have
\begin{equation}\label{part ii:eq:two-dimensional-fiber-twist-decay}
\|R^{-2}q\|_{C^k(A_R,g_R)}+\|\check{\mathsf F}\|_{C^k(A_R,R^{-2}\check h,R^{-2}\check G)}
\leq C_{k,N}R^{-N}.
\end{equation}
In the second norm we use the Levi-Civita connection of $\check h$ on the base indices and the flat connection $\bnabla$ on the fiber indices. In particular, the pointwise norm is $R|\check{\mathsf F}|_{\check h,\check G}$. Moreover, $\Ric_{\check g}$, $\Delta_{\check g}u$ and $\Delta_{\check g}\Theta$ decay rapidly.
\end{lemma}
\begin{proof}
We first prove the rapid decay of $q$, which follows from the decay of the diameter of fibers. We restrict ourselves to $0\leq\Theta<1$. We claim that
$$
\|\partial_{X^a}\|_{C^k(A_R,g_R)}\leq R^{-1+o(1)}\qquad(k\geq0).
$$
Indeed, by \eqref{part ii:eq:two-dimensional-base-asymptotic} and \eqref{part ii:eq:derivative of harmonic frame codim 2}, the differential of the local coordinate map $(u,\Theta,R^{-1}X^1,R^{-1}X^2)$ and all its covariant derivatives in $g_R$ are bounded by $R^{o(1)}$. The estimates \eqref{part ii:eq:deviation-base} and \eqref{part ii:eq:deviation-fiber} give the same bound for its inverse, hence for all derivatives of the inverse by differentiation. This proves the claim since the last two coordinate vector fields are $R\partial_{X^1}$ and $R\partial_{X^2}$.

Denote the local $T^2$-action by $\Phi_t$. For any tensor $T$, we have
$$
(1-\Pi_F)T=\int_{[0,1]^2}(T-\Phi_t^*T)\dd t=-\int_{[0,1]^2}\int_0^1\Phi_{\sigma t}^*\mathcal L_{t^a\partial_{X^a}}T\dd\sigma\dd t.
$$
By the preceding estimate, the pullbacks $\Phi_{\sigma t}^*$ are uniformly bounded in every $C^k$ norm. Thus, measuring all norms on $A_R$ with respect to $g_R$, we obtain
$$
\|(1-\Pi_F)T\|_{C^k}
\leq C_k\sum_{a=1}^2\|\partial_{X^a}\|_{C^{k+1}}\|T\|_{C^{k+1}}
\leq R^{-1+o(1)}\|T\|_{C^{k+1}}.
$$
Since $\Pi_F$ is a projection, $(1-\Pi_F)^m=1-\Pi_F$ for every positive integer $m$. Iterating the above estimate gives
$$
\|R^{-2}q\|_{C^k}
=\|(1-\Pi_F)^m g_R\|_{C^k}
\leq R^{-m+o(1)}\|g_R\|_{C^{k+m}}
\leq R^{-m+o(1)}.
$$
This proves the rapid decay of $q$. Since $\Ric_g=0$ and $\Delta_g u=\Delta_g\Theta=0$, the rapid decay of $\Ric_{\check g}$, $\Delta_{\check g}u$ and $\Delta_{\check g}\Theta$ follows immediately.

We next estimate $\check{\mathsf F}$ using the mixed Ricci equation. Put $\kappa_a=\check g(\partial_{X^a},\cdot)$ and express $\check G$ and $\check{\mathsf F}$ in the local $\bnabla$-parallel basis $\partial_{X^1},\partial_{X^2}$ of $\check{\mathfrak a}$. With compatible orientations, we have
$$
\mathfrak c_a:=\iota_{\partial_{X^2}}\iota_{\partial_{X^1}}*_{\check g}\dd\kappa_a
=v\check G_{ab}*_{\check h}\check{\mathsf F}^b.
$$
To see this, the restriction of $\dd\kappa_a$ to the horizontal planes is $\check G_{ab}\check{\mathsf F}^b$, and the fiber area form evaluates to $v$ on $(\partial_{X^1},\partial_{X^2})$. The preceding estimates for $\partial_{X^a}$ and the rapid decay of $q$ give $|\partial_{X^a}|_{\check g}\leq R^{o(1)}$ and $|\dd\kappa_a|_{\check g}\leq R^{-1+o(1)}$. Hence $\mathfrak c_a\to0$ at infinity. Since $\partial_{X^1},\partial_{X^2}$ are commuting Killing fields for $\check g$, Cartan's formula and the Killing field identity $\dd^*_{\check g}\dd\kappa_a=2\Ric_{\check g}(\partial_{X^a},\cdot)$ give
$$
\dd\mathfrak c_a=2\iota_{\partial_{X^2}}\iota_{\partial_{X^1}}*_{\check g}\big(\Ric_{\check g}(\partial_{X^a},\cdot)\big).
$$
Thus $\dd\mathfrak c_a$ decays rapidly with all its $u,\Theta$ derivatives by the rapid decay of $\Ric_{\check g}$. Since $\dd u/\dd\lambda=e^{o(\lambda)}$ by \eqref{part ii:eq:two-dimensional-radial-radius-comparison} and \eqref{part ii:eq:two-dimensional-slow-m}, integrating from infinity at fixed $\Theta$ gives the rapid decay of $\mathfrak c_a$.

Finally, the preceding coordinate estimates give $R^{o(1)}$ bounds for $R^{-2}\check h,\check G$, their inverses and all their $u,\Theta$ derivatives. Hence $\check{\mathsf F}^a=v^{-1}\check G^{ab}\mathfrak c_b\dd V_{\check h}$ decays rapidly with all its derivatives, proving \eqref{part ii:eq:two-dimensional-fiber-twist-decay}.
\end{proof}

In the next we will average $\check h$ and $\check G$ along $\Theta$-circle as well. Before averaging $\check h$ and $\check G$ in $\Theta$, we show that on rescaled annuli $\check h$ approaches the flat cone metric and $\check G$ varies little relative to its value at one point. To compare the harmonic coordinate $u$ with the logarithmic radius $\tau$ at scale $R_*$, we put
$$
u_*=\bar u(\log R_*),\qquad v_*=\frac{\mathsf V(\log R_*)}{L},\qquad \xi=v_*(u-u_*).
$$
Here $v_*$ is the $\bar g$-area of the original fiber $F_{\log R_*,0}$. This choice of scale makes $L\dd\xi$ agree asymptotically with $\dd\tau$. We measure the variation of $\check G$ relative to $\check G_*=\check G(u_*,0)$.

\begin{lemma}\label{part ii:lem:two-dimensional-harmonic-cylinder}
As $R_*\to\infty$, on every bounded $\xi$-interval we have
\begin{equation}\label{part ii:eq:two-dimensional-harmonic-cylinder}
(LR_*)^{-2}\check h\to h_*=e^{2L\xi}(\dd\xi^2+\dd\Theta^2),\qquad
|\partial_\xi^i\partial_\Theta^j(\check G-\check G_*)|_{\check G_*}\to0
\quad(i,j\geq0).
\end{equation}
The first limit holds smoothly in $(\xi,\Theta)$. Moreover, $\lambda(u)-\log R_*=L\xi+o(1)$, $v/v_*\to1$ and $|N_0|_{\check G_*}\to0$.
\end{lemma}
\begin{proof}
We transfer the estimates for $h,G$ in Section \ref{part ii:subsubsec:two-dimensional-fixed-affine-end} to $\check h,\check G$ by comparing the two fibrations. We have $R_*^{-2}(\check g-\bar g)\to0$ smoothly in $g_{R_*}$. For the base, \eqref{part ii:eq:two-dimensional-slow-m} and \eqref{part ii:eq:two-dimensional-radial-radius-comparison} give, on $|\lambda-\log R_*|\leq T$ for any fixed $T>0$,
$$
\frac{\dd\xi}{\dd\lambda}=(1+o(1))\frac{v_*}{\mathsf V(\lambda)}=\frac1L+o(1).
$$
Integrating from $\lambda=\log R_*$ gives $\lambda(u)-\log R_*=L\xi+o(1)$ and shows that the $\xi$-intervals exhaust $\R$. Since $\mathsf V(\tau)/\mathsf V(\log R_*)\to1$ smoothly by the estimates for $G$ in Section \ref{part ii:subsubsec:two-dimensional-fixed-affine-end}, \eqref{part ii:eq:two-dimensional-base-asymptotic} gives
$$
\dd\xi=L^{-1}\dd\tau+o(1),\qquad \dd\Theta=\dd\theta+o(1)
$$
smoothly in $g_{R_*}$. Since the coefficients of $\check h^{-1}$ are the inner products of $\dd\xi,\dd\Theta$ with respect to $\check g$, the preceding estimates and \eqref{part ii:eq:two-dimensional-quotient-coordinates} give the asserted limit of $\check h$.

For the fibers we first estimate the metric in the coordinates $X^1,X^2$. On $0\leq\theta\leq1$, the proof of Proposition \ref{part ii:prop:two-dimensional-coordinates} gives $|\partial_{X^a}-V_a|_g\leq R_*^{-1+o(1)}$. Hence by Lemma \ref{part ii:lem:two-dimensional-central-fiber-twist},
$$
H_{ab}:=\check g(\partial_{X^a},\partial_{X^b})=g(V_a,V_b)+O(R_*^{-1+o(1)}).
$$
By the proofs of Lemmas \ref{part ii:lem:two-dimensional-preparation} and \ref{part ii:lem:two-dimensional-central-fiber-twist}, $\|G^{-1}\|$ and all derivatives of the error are bounded by $R_*^{o(1)}$. Thus the error tends smoothly to zero relative to $G$ by interpolation. The estimates for $G$ in Section \ref{part ii:subsubsec:two-dimensional-fixed-affine-end} and the preceding comparison of base coordinates now give
$$
\sqrt{\det H}=(1+o(1))v_*,\qquad
|\partial_\xi^i\partial_\Theta^j H|_H=o(1)\quad(i+j\geq1).
$$
These estimates also hold on $0\leq\Theta\leq1$, since the angular identification acts on the fiber coordinates by a constant matrix of determinant one.

To pass from $H$ to $\check G$, recall that $\boldsymbol\alpha=(\Id+\Theta N_0)(\dd X^1,\dd X^2)^T$. Hence
$$
H=(\Id+\Theta N_0)^T\check G(\Id+\Theta N_0),\qquad v=\sqrt{\det H}.
$$
For every constant vector $w\ne0$, both derivatives of $\log H(w,w)$ are uniformly $o(1)$. Integrating from $(u_*,0)$, where $H=\check G_*$, gives $H=(1+o(1))\check G_*$ as quadratic forms. At $\Theta=1$, periodicity of $\check G$ therefore gives
$$
2+|N_0|_{\check G_*}^2=\tr\big(\check G_*^{-1}H(u_*,1)\big)=2+o(1).
$$
Thus $\Id+\Theta N_0\to\Id$ smoothly in the norm of $\check G_*$ on $0\leq\Theta\leq1$, and the estimates for $H$ give the asserted convergence of $\check G$.
\end{proof}

We now estimate the error in replacing $\check h,\check G$ by their angular averages. Recall that in the Heisenberg case the identification $(\Theta,X,Y)\mapsto(\Theta+1,X - nY, Y)$ preserves both $\dd Y$ and $\dd X + n\Theta\dd Y$. Thus in both cases the coefficients of $\check h,\check G$ in the coframe $(\dd u,\dd\Theta,\boldsymbol\alpha)$ are periodic in $\Theta$. We can therefore average them along $\Theta$, which we denote the average by $\Pi_\Theta$. On $A_R$ we take $R_*=R$ in Lemma \ref{part ii:lem:two-dimensional-harmonic-cylinder}. In the $C^k(A_R)$ norm below we rescale the base tensor by $(LR)^{-2}$, measure the fiber tensor using $\check G_*$ and differentiate the coefficients in $\xi,\Theta$ up to order $k$.

\begin{lemma}\label{part ii:lem:two-dimensional-central-angular-decay}
For every $0<\gamma<2\pi/L$ and integer $k\geq0$,
\begin{equation}\label{part ii:eq:two-dimensional-geometric-angular-decay}
\|(1-\Pi_\Theta)(\check h,\check G)\|_{C^k(A_R)}\leq C_{k,\gamma}R^{-\gamma}.
\end{equation}
\end{lemma}
\begin{proof}
It suffices to estimate the ordinary angular derivatives $\partial_\Theta\check h,\partial_\Theta\check G$, since we can then integrate in $\Theta$. These derivatives have zero angular mean. This follows from a simple blow-up argument. If the estimate fails, we will rescale them to obtain a non-zero solution on the full cylinder whose growth excludes every non-zero angular frequency.

By Lemma \ref{part ii:lem:two-dimensional-central-fiber-twist}, the terms involving $\Ric_{\check g}$ and $\check{\mathsf F}$ in \eqref{part i:eq:two-dimensional-eq-vertical} and \eqref{part i:eq:two-dimensional-eq-horizontal} decay rapidly. Denoting rapidly decaying errors by $\mathcal E$, we obtain
\begin{align}
\Delta_{\check h}^{\bnabla}\check G+\langle\dd\log v,\bnabla\check G\rangle_{\check h}
-\check h^{ij}(\bnabla_i\check G)\check G^{-1}(\bnabla_j\check G)&=\mathcal E,\label{part ii:eq:two-dimensional-central-vertical-system}\\
\Ric(\check h)_{ij}-(\Hess_{\check h}\log v)_{ij}
-\tfrac14\tr(\check G^{-1}\bnabla_i\check G \check G^{-1}\bnabla_j\check G)&=\mathcal E_{ij}.\label{part ii:eq:two-dimensional-central-horizontal-system}
\end{align}
Here $\Delta_{\check h}^{\bnabla}$ uses $\bnabla$ on the fiber indices and the Levi-Civita connection of $\check h$ on the base. The rapid decay of $\Delta_{\check g}u,\Delta_{\check g}\Theta$ gives
\begin{equation}\label{part ii:eq:two-dimensional-central-base-gauge}
\partial_i(v\sqrt{\det\check h}\check h^{ij})=\mathcal E^j,\qquad
\check h^{ik}\Gamma^j_{ik}(\check h)=\check h^{ij}\partial_i\log v+\widetilde{\mathcal E}^j.
\end{equation}
Substituting the second identity in \eqref{part ii:eq:two-dimensional-central-base-gauge} for the contracted Christoffel symbols in $\Ric(\check h)$ cancels the second derivatives of $\log v$ in \eqref{part ii:eq:two-dimensional-central-horizontal-system}. After multiplying the horizontal equation by $-2$, both equations have principal part $\check h^{ij}\partial_i\partial_j$. Since $N_0$ is constant, $\partial_\Theta$ commutes with $\bnabla$ on the fiber indices. Differentiating in $\Theta$ therefore gives a linear elliptic system for the angular derivatives, with uniform interior estimates on rescaled annuli by \eqref{part ii:eq:two-dimensional-harmonic-cylinder}.

We first prove the pointwise estimate. Put
$$
a(\lambda(u))=\max_{\Theta\in\R/\Z}\big(|\partial_\Theta\check h|_{\check h}+|\partial_\Theta\check G|_{\check G}\big).
$$
By \eqref{part ii:eq:two-dimensional-harmonic-cylinder}, $a(\lambda)\to0$. If $a(\lambda)$ is not $O(e^{-\gamma\lambda})$, choose $t_i\to\infty$ with $e^{\gamma t_i}a(t_i)\to\infty$. For a fixed large $T$, choose $\lambda_i$ maximizing $a(\lambda)e^{-\gamma|\lambda-t_i|}$ on $[T,\infty)$. Comparison with the value at $t_i$ and the triangle inequality give
$$
e^{\gamma\lambda_i}a(\lambda_i)\to\infty,\qquad
a(\lambda)\leq a(\lambda_i)e^{\gamma|\lambda-\lambda_i|}.
$$
Thus $\lambda_i\to\infty$. Take $R_*=e^{\lambda_i}$ in \eqref{part ii:eq:two-dimensional-harmonic-cylinder}. On each cylinder express the fiber matrices in a fixed basis orthonormal for $\check G_*$, so that $\check G\to\Id$. After division by $a(\lambda_i)$, the first estimate ensures that the rapidly decaying errors still tend to zero. The second gives local bounds for the rescaled angular derivatives since $\lambda-\lambda_i=L\xi+o(1)$. Interior estimates give, along a subsequence,
$$
\frac{1}{a(\lambda_i)}\partial_\Theta\big((LR_*)^{-2}\check h,\check G\big)
\to(e^{2L\xi}J,K)
$$
smoothly on compact subsets of $\R\times(\R/\Z)$. Both $J$ and $K$ have zero angular mean, and
$$
|J|+|K|\leq e^{\gamma L|\xi|},\qquad
\max_\Theta (|J|+|K|)(0,\Theta)=1.
$$
Differentiating \eqref{part ii:eq:two-dimensional-central-vertical-system}, the first identity in \eqref{part ii:eq:two-dimensional-central-base-gauge} and \eqref{part ii:eq:two-dimensional-central-horizontal-system} in $\Theta$, dividing by $a(\lambda_i)$ and passing to the limit, we obtain respectively
$$
\begin{aligned}
(\partial_\xi^2+\partial_\Theta^2)K&=0,\\
\partial_p\big(J_{pq}-\tfrac12(\tr J)\delta_{pq}\big)&=\tfrac12\partial_q\tr K,\\
\left.\frac{\dd}{\dd t}\right|_{t=0}\Ric(h_*+te^{2L\xi}J)&=\tfrac12\Hess_{h_*}(\tr K).
\end{aligned}
$$
Indeed, $\check G\to\Id$ and $|N_0|_{\check G_*}\to0$ imply $\bnabla\check G\to0$. Thus the quadratic terms in $\bnabla\check G$ disappear and the vertical equation gives $\Delta_{h_*}K=0$. For the second equation we use $v/v_*\to1$ and the identities obtained by differentiating the determinants in $(\xi,\Theta)$,
$$
\frac{\partial_\Theta\log v}{a(\lambda_i)}\to\tfrac12\tr K,\qquad
\frac{\partial_\Theta(\sqrt{\det\check h}\check h^{-1})}{a(\lambda_i)}
\to\tfrac12(\tr J)\Id-J.
$$
The third equation follows by the chain rule, since constant rescaling leaves the Ricci tensor unchanged and $\dd\log v\to0$.

A harmonic function on the flat cylinder with zero angular mean and growth $O(e^{\gamma L|\xi|})$ vanishes, hence the first equation gives $K=0$. If $(b,c)$ is the first row of the trace-free part of $J$, the second equation now gives $b_\xi+c_\Theta=0$ and $c_\xi-b_\Theta=0$. Hence $b,c$ are harmonic and vanish by the same argument. Thus $J=z\Id$. By the conformal change formula in dimension two, the third equation becomes
$$
0=\left.\frac{\dd}{\dd t}\right|_{t=0}\Ric((1+tz)h_*)
=-\tfrac12(\partial_\xi^2+\partial_\Theta^2)z\Id.
$$
Thus $z$ also vanishes, contradicting the normalization at $\xi=0$.

It follows that $a(\lambda)=O(e^{-\gamma\lambda})$. Interior estimates give the same decay for all derivatives on rescaled annuli. Integrating in $\Theta$ proves \eqref{part ii:eq:two-dimensional-geometric-angular-decay}.
\end{proof}

\subsubsection{The radial Ricci-flat metric}\label{part ii:subsec:two-dimensional-polynomial-model}

We now approximate $\check h$ and $\check G$ by the quotient and fiber metrics of a single radial Ricci-flat metric. We denote the base metric and fiber metrics after angular averaged as 
$$h^0=\Pi_\Theta\check h,\qquad G_0=\Pi_\Theta\check G.$$
The coefficient of the averaged base and fiber metrics only depend on $u$. We further write
$$
\check U=\Pi_\Theta\check h_{\Theta\Theta},\qquad v_0=\sqrt{\det G_0}.
$$
By Lemma \ref{part ii:lem:two-dimensional-harmonic-cylinder} and \eqref{part ii:eq:two-dimensional-radial-radius-comparison}, as $\lambda=\lambda(u)\to\infty$,
$$
\check U=(1+o(1))L^2e^{2\lambda},\qquad v_0=(1+o(1))\frac{\mathsf V(\lambda)}L,\qquad \lambda'=(1+o(1))Lv_0,
$$
where primes denote $u$ derivatives. Recall that our $A_R$ is the annulus $A_R=\{R/2<e^{\lambda(u)}<2R\}$.

We first consider the averaged base metric
$$
h^0=h^0_{uu}\dd u^2+2h^0_{u\Theta}\dd u\dd\Theta+\check U\dd\Theta^2.
$$
We show that
\begin{equation}\label{part ii:eq:decay after Theta average}
\frac{h^0_{u\Theta}}{\check U}=\mathcal E,\qquad
\frac{h^0_{uu}}{\check U}=v_0^2+\mathcal E,    
\end{equation}
where here and below $\mathcal E$ denotes an error of order $O(R^{-\gamma})$ on $A_R$ with all $u,\Theta$ derivatives for every $0<\gamma<2\pi/L$. By Proposition \ref{part ii:prop:two-dimensional-base-pair} and the divergence theorem, the fluxes of $\dd u$ and $\dd\Theta$ across each sufficiently large $u$-level are $1$ and $0$, respectively. By Lemmas \ref{part ii:lem:two-dimensional-central-fiber-twist} and \ref{part ii:lem:two-dimensional-central-angular-decay}, replacing $g$ by $\check g$ and then replacing $\check h,\check G$ by their angular averages gives
$$
(1,0)
=\int_0^1\frac{v}{\sqrt{\det\check h}}(\check h_{\Theta\Theta},-\check h_{u\Theta})\dd\Theta+\mathcal E
=\frac{v_0}{\sqrt{\det h^0}}(\check U,-h^0_{u\Theta})+\mathcal E.
$$
Taking the ratio of the second component to the first gives $h^0_{u\Theta}/\check U=\mathcal E$. Substituting this into the first component and using $\det h^0=\check Uh^0_{uu}-(h^0_{u\Theta})^2$ gives the other one.

We now construct an approximately Ricci-flat radial metric. In \eqref{part ii:eq:two-dimensional-central-reduction}, we replace $\check h$ and $\check G$ by $\check U(v_0^2\dd u^2+\dd\Theta^2)$ and $G_0$, respectively, and take the flat torus connection given by $\mathcal A=0$. This gives
\begin{equation}\label{part ii:eq:two-dimensional-radial-calibrated-metric}
g_Q:=\check U(v_0^2\dd u^2+\dd\Theta^2)+(G_0)_{ab}\boldsymbol\alpha^a\boldsymbol\alpha^b.
\end{equation}
Recall that we first average $g$ along the local two-torus action to obtain $\check g$, and then average its quotient and fiber metrics in $\Theta$. In constructing $g_Q$, we further simplify using \eqref{part ii:eq:decay after Theta average} and set $\mathcal A=0$. Since the horizontal and vertical Ricci equations involve the torus connection only through its curvature, which decays rapidly by Lemma \ref{part ii:lem:two-dimensional-central-fiber-twist}, this last step introduces only rapidly decaying errors in these equations.
By the preceding estimates and Lemma \ref{part ii:lem:two-dimensional-central-angular-decay}, on $A_R$, the errors in replacing $R^{-2}\check h$ and $\check G$ are both of order $\mathcal E$. Substituting the new quotient and fiber metrics into \eqref{part ii:eq:two-dimensional-central-horizontal-system} and \eqref{part ii:eq:two-dimensional-central-vertical-system}, on $A_R$ we obtain
\begin{equation}\label{part ii:eq:g_Q horizontal and vertical}
    \Ric^{\rm hor}(g_Q)=\mathcal E,\qquad
\Ric^{\rm vert}(g_Q)=R^{-2}\mathcal E,
\end{equation}
where the factor $R^{-2}$ comes from the inverse base metric in the vertical equation. The mixed Ricci parts vanish since the torus connection is flat in $g_Q$. Since $\check U$ is comparable to $R^2$ on $A_R$ and $v_0^{-1},G_0^{-1}$ are bounded by $R^{o(1)}$, we obtain
$$
|\Ric(g_Q)|_{g_Q}=O(R^{-2-\gamma})\qquad\text{on }A_R
$$
for every $0<\gamma<2\pi/L$.

We now seek a Ricci-flat metric $g_{\mathrm{rad}}$ that approximates $g_Q$ and is invariant under the local three-torus action or the local Heisenberg action. To this end, we apply the evolution equations of Section \ref{part ii:subsec:ray-models} to the metrics induced by $g_Q$ on the three-dimensional $u$-levels. In the invariant coframe $\sigma=(\dd\Theta,\boldsymbol\alpha^1,\boldsymbol\alpha^2)^T$, the induced metric has matrix $Q=\operatorname{diag}(\check U,G_0)$. Since $\det Q=\check Uv_0^2$, we can write
\begin{equation}\label{part ii:eq:two-dimensional-model-harmonic-ansatz}
g_Q=(\det Q)\dd u^2+Q_{ij}\sigma^i\sigma^j.
\end{equation}
In particular, $u$ is also a harmonic function of unit flux for $g_Q$, since $\int_P\sigma^1\wedge\sigma^2\wedge\sigma^3=1$. As in Section \ref{part ii:subsubsec:ray-initial-data}, we write $b=\sqrt{\det Q}$ for the volume of each $u$-level, $S$ for its shape operator with respect to the unit normal $\nu=b^{-1}\partial_u$ and $H=\tr S$ for its mean curvature. Thus $bS=\tfrac12Q^{-1}Q'$. We denote by $P_{X^2}$ the $Q$-orthogonal projection onto $\R \partial_{X^2}$.

\begin{lemma}\label{part ii:lem:two-dimensional-model-ode}
An invariant metric of the form \eqref{part ii:eq:two-dimensional-model-harmonic-ansatz} is Ricci-flat if and only if
\begin{equation}\label{part ii:eq:two-dimensional-model-general-ode}
(bS)'=b^2\Ric_Q^\sharp,\qquad H^2-\tr(S^2)=\Scal(Q),
\end{equation}
and, when $n\ne0$, $S(\partial_{X^2})\in\R\partial_{X^2}$.
\end{lemma}
\begin{proof}
Since $\dd t=b\dd u$, we have $b'=b\partial_t b=b^2H$ and hence
$$
(bS)'=b^2(\partial_t S+HS).
$$
Thus the tangential and radial equations in \eqref{part ii:eq:invariant-Ricci-flat-equation} and \eqref{part ii:eq:invariant-Ricci-flat-equation-radial} are equivalent to \eqref{part ii:eq:two-dimensional-model-general-ode}. In a $Q$-orthonormal invariant frame with $e_3=\partial_{X^2}/|\partial_{X^2}|_Q$, we have $[e_1,e_2]=\kappa e_3$ with $\kappa^2=n^2Q(\partial_{X^2},\partial_{X^2})^2/b^2$ by \eqref{part ii:eq:two-dimensional-model-coframe}. By the computation in the proof of Proposition \ref{part ii:prop:ray-nil-models}, the mixed equation in \eqref{part ii:eq:invariant-Ricci-flat-equation} is equivalent to $\kappa S_{13}=\kappa S_{23}=0$. This holds automatically when $n=0$ and is equivalent to $S(\partial_{X^2})\in\R\partial_{X^2}$ when $n\ne0$. 
\end{proof}

Note that our metric $g_Q$ with $Q=\operatorname{diag}(\check U,G_0)$ is almost Ricci-flat. We now derive the approximate form of \eqref{part ii:eq:two-dimensional-model-general-ode} for $g_Q$. In Proposition \ref{part ii:prop:two-dimensional-radial-geometric-model}, we will use these equations to determine the asymptotic behavior of $\check U$ and $G_0$ and thereby construct the desired invariant Ricci-flat metric $g_{\mathrm{rad}}$. Since $b^2=\check Uv_0^2=R^{2+o(1)}$ on $A_R$, the preceding Ricci estimates give $b^2\Ric(g_Q)^\sharp=\mathcal E$. Thus the tangential equation and the scalar constraint in \eqref{part ii:eq:two-dimensional-model-general-ode} hold up to errors of order $\mathcal E$ after multiplying the latter by $b^2$. The curvature formulas in the proof of Proposition \ref{part ii:prop:ray-nil-models} give
\begin{equation}\label{part ii:eq:two-dimensional-model-nil-ode}
b^2\Ric_Q^\sharp=n^2(G_0)_{22}^2(P_{X^2}-\tfrac12\Id),\qquad
b^2\Scal(Q)=-\tfrac12n^2(G_0)_{22}^2.
\end{equation}
Since $Q=\operatorname{diag}(\check U,G_0)$, we have
$$
bS=\tfrac12\operatorname{diag}\big((\log\check U)',G_0^{-1}G_0'\big),\qquad
bH=\tfrac12(\log\check U)'+(\log v_0)'.
$$
Substituting these expressions into \eqref{part ii:eq:two-dimensional-model-general-ode} and using \eqref{part ii:eq:two-dimensional-model-nil-ode}, we obtain
\begin{equation}\label{part ii:eq:two-dimensional-approximate-radial-ode}
\begin{aligned}
(\log\check U)''=-n^2(G_0)_{22}^2+\mathcal E,\\
(G_0^{-1}G_0')'=n^2(G_0)_{22}
\begin{pmatrix}
-(G_0)_{22}&0\\
2(G_0)_{12}&(G_0)_{22}
\end{pmatrix}+\mathcal E,\\
(\log\check U)'(\log v_0)'+((\log v_0)')^2
-\tfrac14\tr\big((G_0^{-1}G_0')^2\big)
&=-\tfrac12n^2(G_0)_{22}^2+\mathcal E.
\end{aligned}
\end{equation}

\begin{proposition}\label{part ii:prop:two-dimensional-radial-geometric-model}
As $r\to\infty$ on $\widehat E$, we have $u\to\infty$ and $v_0\to v_\infty>0$. There is a Ricci-flat metric
$$
g_{\mathrm{rad}}=h_{\mathrm{rad}}+(G_{\mathrm{rad}})_{ab}\boldsymbol\alpha^a\boldsymbol\alpha^b
$$
invariant under the local three-torus action if $n=0$ and the local Heisenberg action if $n\ne0$. Its torus fibers have constant area $v_\infty$, and its quotient metric $h_{\mathrm{rad}}$ and fiber metric $G_{\mathrm{rad}}$ satisfy
$$
\|(\check h-h_{\mathrm{rad}},\check G-G_{\mathrm{rad}})\|_{C^k(A_R)}
\leq C_{k,\gamma}R^{-\gamma}\qquad(k\geq0,\ 0<\gamma<2\pi/L).
$$
\end{proposition}

\begin{proof}
We first show that $u\to\infty$ and $v_0\to v_\infty>0$ as $r\to\infty$. Recall that the range of $u$ on $\widehat E$ is the interval $I=[u_*,u_\infty)$. By \eqref{part ii:eq:two-dimensional-slow-m} and \eqref{part ii:eq:two-dimensional-radial-radius-comparison}, $\dd u/\dd\lambda=e^{o(\lambda)}$. Thus integrating $\mathcal E$ from $u$ to $u_\infty$ preserves the decay estimate for every $0<\gamma<2\pi/L$ by starting with a slightly larger exponent. The first equation in \eqref{part ii:eq:two-dimensional-approximate-radial-ode} bounds $(\log\check U)''$ from above by an integrable function. Hence $(\log\check U)'$ is bounded above. Integrating once more, we obtain
$$
2\lambda=\log\check U+O(1)\leq Cu+C.
$$
Since $\lambda\to\infty$ as $r\to\infty$, we conclude that $u_\infty=\infty$ and $\lambda=O(u)$. Taking the trace of the second equation gives
$$
2(\log v_0)''=\tr\big((G_0^{-1}G_0')'\big)=\mathcal E.
$$
Thus $(\log v_0)'$ has a limit, which must be zero since $\log v_0=o(\lambda)$ and $\lambda=O(u)$. Integrating twice from infinity gives $(\log v_0)'=\mathcal E$ and $v_0=v_\infty+\mathcal E$ for some $v_\infty>0$. Hence $\lambda'\to Lv_\infty$, so $\lambda/u\to Lv_\infty$ and $(\log\check U)/u\to 2Lv_\infty$. The scalar equation in \eqref{part ii:eq:two-dimensional-approximate-radial-ode} now gives
$$
\tr\big((G_0^{-1}G_0')^2\big)=2n^2(G_0)_{22}^2+\mathcal E.
$$

Suppose first that $n=0$. Integrating $(\log\check U)''=\mathcal E$ twice gives $\check U=Ae^{2Lv_\infty u}(1+\mathcal E)$ for some $A>0$. Since $G_0^{-1}G_0'$ is self-adjoint with respect to $G_0$, the preceding trace is its squared $G_0$-norm. Thus $G_0^{-1}G_0'\to0$ in the fixed frame as $G_0$ and $G_0^{-1}$ are bounded by $R^{o(1)}$. Integrating $(G_0^{-1}G_0')'=\mathcal E$ from infinity gives $G_0^{-1}G_0'=\mathcal E$, hence $G_0'=\mathcal E$. A further integration gives $G_0=\EuScript G+\mathcal E$ for a constant positive definite matrix $\EuScript G$ with $\det\EuScript G=v_\infty^2$. We take
\begin{equation}\label{part ii:eq:two-dimensional-stabilized-torus-geometric}
g_{\mathrm{rad}}=Ae^{2Lv_\infty u}(v_\infty^2\dd u^2+\dd\Theta^2)+\EuScript G_{ab}\alpha^a\alpha^b.
\end{equation}

Suppose next that $n\ne0$. Using $\det G_0=v_0^2$, we write the fiber metric of $g_Q$ as
$$
(G_0)_{ab}\boldsymbol\alpha^a\boldsymbol\alpha^b
=\frac{v_0^2}{(G_0)_{22}}\alpha^2
+(G_0)_{22}\left(\eta+\frac{(G_0)_{12}}{(G_0)_{22}}\alpha\right)^2.
$$
Since we have already determined the asymptotic behavior of $v_0$, it remains to determine that of $(G_0)_{12}/(G_0)_{22}$ and $(G_0)_{22}$. For the former, we use the $u\Theta$ component of \eqref{part ii:eq:two-dimensional-central-horizontal-system} for $g_Q$. Since the quotient metric is diagonal and depends only on $u$, the Ricci and Hessian terms vanish in this component. Using $\bnabla_u G_0=G_0'$ and $\bnabla_\Theta G_0=N_0^TG_0+G_0N_0$, we obtain
$$
\tfrac14\tr\big(G_0^{-1}G_0'G_0^{-1}(N_0^TG_0+G_0N_0)\big)
=\tfrac n2(G_0^{-1}G_0')_{12}
=\frac{n(G_0)_{22}^2}{2v_0^2}\left(\frac{(G_0)_{12}}{(G_0)_{22}}\right)'=\mathcal E.
$$
Since $1/(G_0)_{22}\leq R^{o(1)}$, integration gives $(G_0)_{12}/(G_0)_{22}=\mathfrak s+\mathcal E$ for some constant $\mathfrak s$. To determine $(G_0)_{22}$, observe that the preceding computation also gives $(G_0^{-1}G_0')_{12}=\mathcal E$. Taking the $(2,2)$ entry of $G_0'=G_0(G_0^{-1}G_0')$, we obtain
$$
(G_0^{-1}G_0')_{22}=(\log (G_0)_{22})'+\mathcal E.
$$
Since $\tr(G_0^{-1}G_0')=2(\log v_0)'=\mathcal E$, it follows that
$$
\tr\big((G_0^{-1}G_0')^2\big)=2\big((\log (G_0)_{22})'\big)^2+\mathcal E.
$$
Thus the $(2,2)$ entry of the matrix equation in \eqref{part ii:eq:two-dimensional-approximate-radial-ode} and the scalar constraint give, respectively,
$$
(\log (G_0)_{22})''=n^2(G_0)_{22}^2+\mathcal E,\qquad
\big((\log (G_0)_{22})'\big)^2=n^2(G_0)_{22}^2+\mathcal E.
$$
Adding the first identity to the equation for $\log\check U$ gives $(\log(\check U(G_0)_{22}))''=\mathcal E$. Since $\log (G_0)_{22}=o(u)$ and $(\log\check U)/u\to 2Lv_\infty$, an integration gives $\check U(G_0)_{22}=Ae^{2Lv_\infty u}(1+\mathcal E)$ for some $A>0$. The second identity gives $|(1/(G_0)_{22})'|=|n|+\mathcal E$. The derivative has constant sign near infinity and cannot be negative, since then $1/(G_0)_{22}$ would eventually become negative. Thus for some constant $w_0$ we have
$$
\frac{1}{(G_0)_{22}}=\EuScript W+\mathcal E,\qquad \EuScript W=w_0+|n|u.
$$
Substituting these asymptotic expressions into the quotient and fiber metrics of $g_Q$, we take
\begin{equation}\label{part ii:eq:two-dimensional-stabilized-nil-geometric}
g_{\mathrm{rad}}=\EuScript W\big(Ae^{2Lv_\infty u}(v_\infty^2\dd u^2+\dd\Theta^2)+v_\infty^2\alpha^2\big)
+\EuScript W^{-1}(\eta+\mathfrak s\alpha)^2.
\end{equation}

In both cases put $t=(\sqrt A/L)e^{Lv_\infty u}$. Then
$$
Ae^{2Lv_\infty u}(v_\infty^2\dd u^2+\dd\Theta^2)=\dd t^2+L^2t^2\dd\Theta^2.
$$
In the Heisenberg case $\EuScript W=\EuScript W_0+\frac{|n|}{Lv_\infty}\log t$ for a constant $\EuScript W_0$. Thus \eqref{part ii:eq:two-dimensional-stabilized-torus-geometric} and \eqref{part ii:eq:two-dimensional-stabilized-nil-geometric} are the Ricci-flat models \eqref{part ii:eq:two-dimensional-intro-alg} and \eqref{part ii:eq:two-dimensional-intro-algstar} with $\mathfrak p^1=\mathfrak p^2=0$ and, in the second case, $\ell=v_\infty$. Both have constant torus fiber area $v_\infty$. Combining the estimates for $\check U,v_0,G_0$ with \eqref{part ii:eq:decay after Theta average} and Lemma \ref{part ii:lem:two-dimensional-central-angular-decay} we get $R^{-2}(\check h-h_{\mathrm{rad}})=\mathcal E$ and $\check G-G_{\mathrm{rad}}=\mathcal E$. Since $v_*\to v_\infty$ and $\check G_*^{\pm1}$ are bounded by $R^{o(1)}$, this gives the $C^k(A_R)$ estimate.
\end{proof}

\subsubsection{The torus connection and the full metric estimate}\label{part ii:subsec:two-dimensional-sharper-rates}

Proposition \ref{part ii:prop:two-dimensional-radial-geometric-model} determines the quotient and fiber metrics of the model. We also need to determine the connection part, and thereby construct the true invariant Ricci-flat model metric $g_0$ on $\widehat E$. We then prove the improved decay estimate for $g-g_0$ and descend the comparison to $E$, completing the circular case of Theorem \ref{part ii:thm:two-dimensional-main}.

To match the mixed terms in \eqref{part ii:eq:two-dimensional-central-reduction}, we seek a flat connection $\mathcal C$ such that $\mathcal A-\mathcal C$ decays rapidly. Since the curvature $\check{\mathsf F}$ decays rapidly by Lemma \ref{part ii:lem:two-dimensional-central-fiber-twist}, we put
$$
\mathcal C=\mathcal A+\left(\int_u^\infty\check{\mathsf F}_{u\Theta}(u',\Theta)\dd u'\right)\dd\Theta.
$$
The integral decays rapidly with all its $u,\Theta$ derivatives since $\lambda'\to Lv_\infty>0$. Its $u$ derivative is $-\check{\mathsf F}_{u\Theta}$, so $\dd\mathcal C-N_0\dd\Theta\wedge\mathcal C=0$ as desired. We put $\vartheta=\boldsymbol\alpha+\mathcal C$ and define
\begin{equation}\label{part ii:eq:two-dimensional-completed-comparison}
g_0=h_{\mathrm{rad}}+(G_{\mathrm{rad}})_{ab}\vartheta^a\vartheta^b.
\end{equation}

We then show that a translation on each torus fiber reduces $\mathcal C$ to the connection in the model situations of Section \ref{part ii:subsubsec:models-alg}. Since $\dd\mathcal C^1=0$, we can write $\mathcal C^1=\mathfrak p^1\dd\Theta+\dd f$, where $\mathfrak p^1$ is its period around the angular circle. Then $\dd\mathcal C^2=n\dd\Theta\wedge\dd f$, so $\mathcal C^2+nf\dd\Theta$ is also closed. Applying the same argument gives
\begin{equation}\label{part ii:eq:two-dimensional-connection-closed-decomposition}
\mathcal C^1=\mathfrak p^1\dd\Theta+\dd f,\qquad
\mathcal C^2=\mathfrak p^2\dd\Theta+\dd w-nf\dd\Theta,
\end{equation}
where $\mathfrak p^1,\mathfrak p^2$ are constants and $f,w$ are real functions on $I\times S^1$. With $t=(\sqrt A/L)e^{Lv_\infty u}$ as in the proof of Proposition \ref{part ii:prop:two-dimensional-radial-geometric-model}, define
\begin{equation}\label{part ii:eq:two-dimensional-connection-exact-translation}
\widehat{\bPhi}(u,\Theta,X^1,X^2)=(t,\Theta,X^1+f,X^2+w-n\Theta f).
\end{equation}
For $n\ne0$, replacing $(\Theta,X^2)$ by $(\Theta+1,X^2-nX^1)$ changes the last coordinate by $-n(X^1+f)$, as required by \eqref{part ii:eq:models-algstar-identification}. Thus $\widehat{\bPhi}$ is a diffeomorphism in both cases. By \eqref{part ii:eq:two-dimensional-connection-closed-decomposition},
$$
\widehat{\bPhi}^*(\boldsymbol\alpha^a+\mathfrak p^a\dd\Theta)=\vartheta^a,\qquad a=1,2.
$$
It follows from \eqref{part ii:eq:two-dimensional-stabilized-torus-geometric} and \eqref{part ii:eq:two-dimensional-stabilized-nil-geometric} that $g_0$ is the pullback of the Ricci-flat metric \eqref{part ii:eq:two-dimensional-intro-alg} or \eqref{part ii:eq:two-dimensional-intro-algstar}, respectively.

We next compare $g$ and $g_0$, which gives us the desired asymptotic.

\begin{lemma}\label{part ii:lem:two-dimensional-sharp-harmonic-completion}
For every integer $k\geq0$ and every $0<\gamma<2\pi/L$, we have
$$
|\nabla_{g_0}^k(g-g_0)|_{g_0}\leq C_{k,\gamma}r^{-k-\gamma}.
$$
\end{lemma}
\begin{proof}
Since $r$ is comparable to $R$ on $A_R$, we only need to estimate $R^{-2}(g-g_0)$ in $g_R=R^{-2}g$. By Lemma \ref{part ii:lem:two-dimensional-central-fiber-twist}, $R^{-2}(g-\check g)$ decays rapidly. It remains to estimate $R^{-2}(\check g-g_0)$.

We work in the coframe $(\dd u,\dd\Theta,R^{-1}\boldsymbol\alpha)$. By the proof of Lemma \ref{part ii:lem:two-dimensional-central-fiber-twist}, this coframe and its dual frame are bounded by $R^{o(1)}$ with all covariant derivatives in $g_R$. The same bounds hold for the coefficients of $R^{-2}\check g=g_R-R^{-2}q$ in this coframe and for $\check G^{-1}$. Since the mixed block of $R^{-2}\check g$ is $R^{-1}\check G\mathcal A$ by \eqref{part ii:eq:two-dimensional-central-reduction}, we obtain the same bounds for $R^{-1}\mathcal A$ and hence for $R^{-1}\vartheta$. By \eqref{part ii:eq:two-dimensional-central-reduction} and \eqref{part ii:eq:two-dimensional-completed-comparison}, we have
$$
\check g-g_0=\check h-h_{\mathrm{rad}}+(\check G-G_{\mathrm{rad}})_{ab}\vartheta^a\vartheta^b
+\check G_{ab}(\mathcal A-\mathcal C)^a\big(2\vartheta^b+(\mathcal A-\mathcal C)^b\big).
$$
By the proof of Proposition \ref{part ii:prop:two-dimensional-radial-geometric-model}, $R^{-2}(\check h-h_{\mathrm{rad}})$ and $\check G-G_{\mathrm{rad}}$ are of order $\mathcal E$, while $\mathcal A-\mathcal C$ decays rapidly. Thus, taking a slightly larger exponent to absorb the factors $R^{o(1)}$, we obtain
$$
\|R^{-2}(g-g_0)\|_{C^k(A_R,g_R)}
\leq C_{k,\gamma}R^{-\gamma}.
$$
Scaling back proves this lemma.
\end{proof}

It remains to descend the comparison between $g$ and $g_0$ to $E$. For this we need to make the construction of $g_0$ equivariant under the action of deck transformation group $\bGamma$. Our radial harmonic function $u$ is $\bGamma$-invariant by uniqueness, but the fiber forms $\boldsymbol{\alpha}$ might not be equivariant. We handle this by averaging along the $\bGamma$-action.

\begin{lemma}\label{part ii:lem:two-dimensional-circular-equivariance}
The fiber forms $\boldsymbol{\alpha}$ can be chosen so that the deck transformation group $\bGamma$ preserves $g_0$.
\end{lemma}
\begin{proof}
We first choose the fiber forms by averaging so that $\bGamma$ acts on $(\dd\Theta,\boldsymbol\alpha)$ by constant matrices. As in Section \ref{part ii:subsubsec:two-dimensional-base-coordinates}, we take $\tau$ to be $\bGamma$-invariant before fixing $s_0$. Each $a\in\bGamma$ preserves the original torus fibration and hence $[\dd\theta]$ up to sign. By uniqueness in Proposition \ref{part ii:prop:two-dimensional-base-pair},
$$
u\circ a=u,\qquad \Theta\circ a=\epsilon_a\Theta+c_a,\qquad \epsilon_a=\pm1,\quad c_a\in\R/\Z.
$$
Let $\omega=(\dd\Theta,\alpha^1,\alpha^2)^T$ if $n=0$ and $\omega=(\dd\Theta,\alpha)^T$ if $n\ne0$. The classes of these closed forms constitute a basis of $H^1(\widehat E;\R)$. Write $[a^*\omega]=A_a[\omega]$. We put
$$
\omega_{\mathrm{av}}=\frac1{|\bGamma|}\sum_{a\in\bGamma}A_a^{-1}a^*\omega.
$$
Since $[A_a^{-1}a^*\omega]=[\omega]$, we have $[\omega_{\mathrm{av}}]=[\omega]$. Moreover, the first component of $\omega_{\mathrm{av}}$ remains $\dd\Theta$.
Since $A_{a\circ b}=A_aA_b$, one has $b^*\omega_{\mathrm{av}}=A_b\omega_{\mathrm{av}}$. 

In the Heisenberg case, write $\omega_{\mathrm{av}}=(\dd\Theta,\alpha_{\mathrm{av}})^T$. Since $[\alpha_{\mathrm{av}}]=[\alpha]$, we have $\alpha_{\mathrm{av}}=\dd Y + \dd f$ for some real-valued function $f$ on $\widehat E$. Put $Y_{\mathrm{av}}= Y + f\bmod\Z$. We first modify $\eta$ to obtain a coclosed one-form with exterior derivative $n\dd\Theta\wedge\alpha_{\mathrm{av}}$. For this we put
$$
\widetilde\eta=\eta-nf\dd\Theta+\dd w,
$$
where, by Lemma \ref{part ii:lem:two-dimensional-poisson}, we choose a real-valued function $w$ on $\widehat E$ satisfying
$$
\Delta_g w=n\langle\dd f,\dd\Theta\rangle_g,\qquad
\partial_{\nu_{s_0}}w=0\quad\text{on }\widehat\Sigma_{s_0}.
$$
Thus $\widetilde\eta$ is coclosed with zero normal component and $\dd\widetilde\eta=n\dd\Theta\wedge\alpha_{\mathrm{av}}$. Since $a^*\omega_{\mathrm{av}}=A_a\omega_{\mathrm{av}}$, we have $a^*\dd\widetilde\eta=(\det A_a)\dd\widetilde\eta$, where $\det A_a=\pm1$. We now put
$$
\eta_{\mathrm{av}}=\frac1{|\bGamma|}\sum_{a\in\bGamma}(\det A_a)a^*\widetilde\eta
-c_1\dd\Theta-c_2\alpha_{\mathrm{av}},
$$
where $c_1,c_2$ are chosen so that $\eta_{\mathrm{av}}-\widetilde\eta=\dd\psi$ for some real-valued function $\psi$ on $\widehat E$. Such constants exist since the difference between the signed average and $\widetilde\eta$ is closed and $[\dd\Theta],[\alpha_{\mathrm{av}}]$ form a basis of $H^1(\widehat E;\R)$. By construction, $a^*\eta_{\mathrm{av}}-(\det A_a)\eta_{\mathrm{av}}$ is a constant linear combination of $\dd\Theta,\alpha_{\mathrm{av}}$. On the universal cover $\widetilde E$, put
$$
X_{\mathrm{av}}= X + w + \psi -n\Theta f.
$$
Then $\eta_{\mathrm{av}}=\dd X_{\mathrm{av}} + n\Theta\dd Y_{\mathrm{av}}$. Since $f,w,\psi$ are globally defined on $\widehat E$, under the transformation $(\Theta,X,Y)\mapsto(\Theta+1,X- nY, Y)$ we have
$$
(\Theta,X_{\mathrm{av}},Y_{\mathrm{av}})\longmapsto
(\Theta+1,X_{\mathrm{av}}- n Y_{\mathrm{av}}, Y_{\mathrm{av}}).
$$
Thus the monodromy is unchanged. From now on, $\boldsymbol\alpha$ denotes the last two components of $\omega_{\mathrm{av}}$ in the torus case and $(\alpha_{\mathrm{av}},\eta_{\mathrm{av}})^T$ in the Heisenberg case.

We use this averaging procedure in place of the orthogonality condition in \eqref{part ii:eq:two-dimensional-kernel-normalization}. We first check that the proof of Proposition \ref{part ii:prop:two-dimensional-coordinates} still applies. Since $\bGamma$ preserves $g$ and $\tau$, averaging preserves coclosedness, the zero normal boundary condition and the estimates \eqref{part ii:eq:derivative of harmonic frame codim 2}. In particular, the exact corrections to the closed harmonic forms have real primitives of growth at most $s^{1+o(1)}$ by integration along radial curves. In the Heisenberg case, this gives $|f|\leq s^{1+o(1)}$. By Lemma \ref{part ii:lem:two-dimensional-poisson}, we can choose $w$ satisfying $|\nabla_g^j w|_g\leq s^{1-j+o(1)}$ for every $j\geq0$. Thus $\widetilde\eta$ and hence $\eta_{\mathrm{av}}$ satisfy \eqref{part ii:eq:derivative of harmonic frame codim 2}, giving the same growth estimates for $\psi$ as for $w$. Therefore the preceding construction of $g_0$ applies with our choice of $\boldsymbol\alpha$.

Finally we show that $g_0$ is $\bGamma$-invariant. By our averaging construction, for each $a\in\bGamma$ there are a constant matrix $M_a$ and a constant vector $b_a$ such that
$$
a^*\boldsymbol\alpha=M_a\boldsymbol\alpha+b_a\dd\Theta,\qquad
M_aN_0=\epsilon_aN_0M_a,
$$
where the second identity follows by differentiating the first and using \eqref{part ii:eq:two-dimensional-model-coframe}. In particular, $a$ acts affinely between the torus fibers and preserves their Haar probability measures. Thus fiber averaging commutes with $a^*$ and $a^*\check g=\Pi_F(a^*g)=\check g$. Comparing the fiber metrics and horizontal distributions in \eqref{part ii:eq:two-dimensional-central-reduction}, we obtain
$$
M_a^T\check G(u,\epsilon_a\Theta+c_a)M_a=\check G(u,\Theta),\qquad
a^*\mathcal A=M_a\mathcal A-b_a\dd\Theta.
$$
The second identity gives $a^*\check{\mathsf F}=M_a\check{\mathsf F}$. Since $a$ fixes $u$, integrating the curvature in the definition of $\mathcal C$ gives
$$
a^*\mathcal C=M_a\mathcal C-b_a\dd\Theta.
$$
Consequently, $a^*\vartheta=a^*(\boldsymbol\alpha+\mathcal C)=M_a\vartheta$. It remains to show that $M_a^TG_{\mathrm{rad}}M_a=G_{\mathrm{rad}}$. Taking the angular average of the identity for $\check G$ gives $M_a^TG_0M_a=G_0$. By the proof of Proposition \ref{part ii:prop:two-dimensional-radial-geometric-model}, $G_0-G_{\mathrm{rad}}=\mathcal E$ and $\lambda/u\to Lv_\infty>0$. Hence
$$
M_a^TG_{\mathrm{rad}}M_a-G_{\mathrm{rad}}=\mathcal E
$$
decays exponentially in $u$. On the other hand, its entries are rational functions of $u$ by \eqref{part ii:eq:two-dimensional-stabilized-torus-geometric} and \eqref{part ii:eq:two-dimensional-stabilized-nil-geometric}, so they vanish identically. Since $h_{\mathrm{rad}}$ is diagonal and depends only on $u$, we also have $a^*h_{\mathrm{rad}}=h_{\mathrm{rad}}$. Therefore \eqref{part ii:eq:two-dimensional-completed-comparison} gives
$$
a^*g_0=h_{\mathrm{rad}}+\vartheta^TM_a^TG_{\mathrm{rad}}M_a\vartheta=g_0.
$$
\end{proof}

Thus $\widehat{\bPhi}$ descends to a diffeomorphism $\bPhi:E\to E_{\mathrm{model}}$, and the model metric $g_0$ descends to a quotient metric $g_{\mathrm{model}}$ as well. This proves the circular case of Theorem \ref{part ii:thm:two-dimensional-main}.

\subsection{The half-plane case}\label{part ii:subsec:two-dimensional-half-plane}

We now prove the half-plane case of Theorem \ref{part ii:thm:two-dimensional-main}. We work on the orientable cover $\widehat E$ of the end, taking $\widehat E=E$ if $E$ is orientable. We first determine the topology of $\widehat E$ and improve the curvature decay. Then we use parallel transport along one of the two axes to determine the screw motion \eqref{part ii:eq:two-dimensional-intro-screw} and construct a diffeomorphism to the corresponding flat model. Finally, we use harmonic coordinates to prove \eqref{part ii:eq:two-dimensional-hp-main-rate} and descend the model metric to $E$.

\subsubsection{The topology of the end and curvature decay}\label{part ii:subsubsec:two-dimensional-the-torus-action-and-topology}\label{part ii:subsubsec:two-dimensional-curvature-decay}

Recall that in the rotational case, by Propositions \ref{part i:prop:two-dimensional-geo-structure} and \ref{part i:prop:two-dimensional-uniq-dichotomy}, we have a smooth $\T^2$-action on $\widehat E$ whose orbit space $B$ is a half-strip with two rotational boundary rays. By Corollary \ref{part i:cor:two-dimensional-uniq-rotational-half-plane}, the asymptotic cone of $\widehat E$ is the Euclidean half-plane. As in Section \ref{part ii:subsubsec:models-flat-screw}, we use coordinates $(z,w,y)\in\R\times\C\times\R$ on the flat local covering limits, in which the limiting actions are rotations in $w$ and translations in $y$. The quotient map to the half-plane $\mathbb H$ and the radial function on the cone are given by
\begin{equation}\label{part ii:eq:two-dimensional-hp-cone-coordinates}
(z,w,y)\mapsto(z,|w|),\qquad r_{\mathrm{cone}}=(z^2+|w|^2)^{1/2}.
\end{equation} 
Let $\bar g$ be the invariant metric of Proposition \ref{part i:prop:two-dimensional-geo-average}. One can prescribe arbitrary order of derivatives control in Proposition \ref{part i:prop:two-dimensional-geo-average}, so for simplicity we prescribe the order to 100. Then By \eqref{part ii:eq:two-dimensional-littleo} and \eqref{part i:eq:two-dimensional-geo-average-estimates},
\begin{equation}\label{part ii:eq:two-dimensional-hp-assumptions}
|\nabla_g^k\Rm_g|_g=o(r^{-2-k})\quad(k\geq0),\qquad
|\nabla_{\bar g}^k(g-\bar g)|_{\bar g}=o(r^{-k})\quad(0\leq k\leq100).
\end{equation}
The following is due to Li--Sun \cite{LiSun}.

\begin{proposition}\label{part ii:prop:two-dimensional-hp-local-geometry}\label{part ii:prop:two-dimensional-halfplane-fixed-torus}
The stabilizer at every point over either boundary ray is the same circle subgroup of $\T^2$. Near infinity, $\widehat E$ is diffeomorphic to $(R_0,\infty)\times S^2\times S^1$.
\end{proposition}
\begin{proof}
Let $\nu_-,\nu_+\in\Lambda$ be the primitive generators of the stabilizer circles over the two boundary rays. If they were linearly independent, passing to the finite cover corresponding to the sublattice $\Z\nu_-+\Z\nu_+$ would give an end diffeomorphic to $(R_0,\infty)\times S^3$, since the two coordinate circles collapse at opposite endpoints of the quotient interval. The lifted torus orbits still have diameter $o(r)$, so the asymptotic cone remains the Euclidean half-plane. Together with \eqref{part ii:eq:two-dimensional-hp-assumptions}, this contradicts \cite[Theorem 1.2]{LiSun} after capping the inner boundary by a ball. Thus $\nu_+=\pm\nu_-$. Collapsing the same circle at both endpoints gives the cross-section $S^2\times S^1$, as desired.
\end{proof}

Choose a parallel integral basis $V_1,V_2$ of $\Lambda$ such that $V_1$ generates the common stabilizer along the two rotational boundaries and the period-one orbits of $V_2$ represent a generator of $\pi_1(\widehat E)$. We use the regularized distance $\rho$ of Lemma \ref{part i:lem:construction-of-smoothed-distance-function} with a fixed small $a>0$ and its torus average $\bar\rho$.

\begin{lemma}\label{part ii:lem:two-dimensional-hp-radius}
For some constant $c_a>0$, the function $r_{\mathrm{inv}}=c_a^{-1}\bar\rho$ satisfies
\begin{equation}\label{part ii:eq:two-dimensional-hp-radius}
\begin{aligned}
r_{\mathrm{inv}}/r&\to1,\qquad |\dd r_{\mathrm{inv}}|_g^2\to1,\qquad r_{\mathrm{inv}}\Delta_g r_{\mathrm{inv}}\to2,\\
|\nabla_g^k r_{\mathrm{inv}}|_g&\leq C_k r^{1-k}\qquad(1\leq k\leq 10).
\end{aligned}
\end{equation}
\end{lemma}
\begin{proof}
On the noncollapsed local covers of the rescaled annuli, $r/R$ converges locally uniformly to $r_{\mathrm{cone}}$ in \eqref{part ii:eq:two-dimensional-hp-cone-coordinates}. The rescaled kernels in \eqref{part i:eq:one-dimensional-geo-smoothing} converge smoothly. By \eqref{part i:eq:one-dimensional-geo-scale-derivative} and \eqref{part i:eq:one-dimensional-geo-implicit-radius}, $\rho/R$ therefore converges smoothly to the same regularization of $r_{\mathrm{cone}}$. This limit is independent of $y$, invariant under rotations of $(z,w)\in\R^3$ and homogeneous of degree one. Hence it equals $c_a r_{\mathrm{cone}}$ for some $c_a>0$. The orbits have diameter $o(R)$, so $(\bar\rho-\rho)/R\to0$ uniformly. The derivative bounds for $\bar\rho/R$ preceding Proposition \ref{part i:prop:two-dimensional-geo-average} and interpolation give convergence through order ten. Now \eqref{part ii:eq:two-dimensional-hp-radius} follows from $|\dd r_{\mathrm{cone}}|=1$ and $\Delta r_{\mathrm{cone}}=2/r_{\mathrm{cone}}$ on the flat covers, including at $w=0$.
\end{proof}

\begin{proposition}\label{part ii:prop:two-dimensional-hp-curvature}
For every $\varepsilon>0$ and every integer $k\geq0$,
\begin{equation}\label{part ii:eq:two-dimensional-hp-improved-curvature}
|\nabla_g^k\Rm_g|_g=O(r^{-3+\varepsilon-k}).
\end{equation}
\end{proposition}
\begin{proof}
Put $f=|\Rm_g|_g$. As in the proof of \eqref{part i:eq:three-dimensional-kato-curv}, the refined Kato inequality \cite{CalderbankGauduchonHerzlich} and the Ricci-flat equation give
\begin{equation}\label{part ii:eq:two-dimensional-hp-kato}
(\Delta_g+Cf)f^{1/3}\geq0\qquad\text{where }f>0.
\end{equation}
By \eqref{part ii:eq:two-dimensional-hp-assumptions} and \eqref{part ii:eq:two-dimensional-hp-radius}, for $0<b<1$ we have
\begin{equation}\label{part ii:eq:two-dimensional-hp-barrier}
(\Delta_g+Cf)r_{\mathrm{inv}}^{-b}
=\big(b(b-1)+o(1)\big)r_{\mathrm{inv}}^{-b-2}<0
\end{equation}
near infinity. Fix $0<\varepsilon<1$ and choose $R_0$ sufficiently large so that \eqref{part ii:eq:two-dimensional-hp-barrier} holds on $\{r_{\mathrm{inv}}\geq R_0\}$ for $b=1/2$ and $b=1-\varepsilon/3$. Choose $A$ sufficiently large so that
$$
q=\frac{f^{1/3}-Ar_{\mathrm{inv}}^{-1+\varepsilon/3}}{r_{\mathrm{inv}}^{-1/2}}
$$
is non-positive on $\{r_{\mathrm{inv}}=R_0\}$. By \eqref{part ii:eq:two-dimensional-hp-assumptions}, $q\to0$ at infinity. At a positive interior maximum, \eqref{part ii:eq:two-dimensional-hp-kato} and \eqref{part ii:eq:two-dimensional-hp-barrier} would give
$$
0<(\Delta_g+Cf)(r_{\mathrm{inv}}^{-1/2}q)
\leq q(\Delta_g+Cf)r_{\mathrm{inv}}^{-1/2}<0.
$$
Thus $f\leq A^3 r_{\mathrm{inv}}^{-3+\varepsilon}$. Interior estimates for the curvature equation on the local covers give \eqref{part ii:eq:two-dimensional-hp-improved-curvature}.
\end{proof}

\subsubsection{Construction of the flat screw model}\label{part ii:subsubsec:two-dimensional-flat-comparison-metrics-on-annuli}\label{part ii:subsubsec:two-dimensional-hp-annular-gluing}

We now construct a diffeomorphism from $\widehat E$ near infinity to a flat screw model $\AF_\beta$ as in Section \ref{part ii:subsubsec:models-flat-screw}. We first approximate each annulus by a flat screw annulus with rotation number $\beta_R$ and translation length $\ell_R$ depending on the scale $R$. We then use the curvature decay in Proposition \ref{part ii:prop:two-dimensional-hp-curvature} to determine a single screw motion and construct the desired diffeomorphism. By \eqref{part ii:eq:two-dimensional-hp-improved-curvature} with $\varepsilon=1/4$, on every fixed enlargement of $A_g(R/2,2R)$ after rescaling the metric to $g_R$, we have
\begin{equation}\label{part ii:eq:two-dimensional-hp-rescaled-curvature}
|\nabla_{g_R}^k\Rm_{g_R}|_{g_R}\leq C_k R^{-3/4}\qquad(k\geq0).
\end{equation}

For $\beta_R\in\R$ and $\ell_R>0$, consider the flat screw model $\AF_{\beta_R}$ of Section \ref{part ii:subsubsec:models-flat-screw} with rotation $\beta_R$ and translation length $\ell_R$. By a \emph{flat screw annulus} at scale $R$, we mean the region
$$
\{R/2<r_0<2R\}\subset\AF_{\beta_R},\qquad r_0=(z^2+|w|^2)^{1/2},
$$
equipped with the induced flat metric. On its universal cover, the $\T^2$-action on $\AF_{\beta_R}$ lifts to the $\R^2$-action
\begin{equation}\label{part ii:eq:two-dimensional-hp-annular-action}
(z,w,y)\mapsto(z,e^{2\pi i t}w,y),\qquad
(z,w,y)\mapsto(z,e^{2\pi i\beta_R t}w,y+\ell_R t).
\end{equation}

\begin{lemma}\label{part ii:lem:two-dimensional-hp-qualitative-fits}
For all sufficiently large $R$, the annulus $R/2<r_{\mathrm{inv}}<2R$ admits a $\T^2$-equivariant diffeomorphism $\widehat{\boldsymbol{\Phi}}_R$ to a flat screw annulus $R/2<r_0<2R$ with $\ell_R/R\to0$. Under the unscaled flat metric $g_{0,R}$, it satisfies
\begin{equation}\label{part ii:eq:two-dimensional-hp-annular-comparison}
\sup_{R/2<r_{0}<2R} R^k|\nabla_{g_{0,R}}^k((\widehat{\boldsymbol{\Phi}}_R)_*g-g_{0,R})|_{g_{0,R}}=o(1)\qquad(0\leq k\leq 10).
\end{equation}
\end{lemma}
\begin{proof}
Take any sequence $R_j\to\infty$. By Proposition \ref{part i:prop:two-dimensional-geo-quotients} and Corollary \ref{part i:cor:two-dimensional-uniq-rotational-half-plane}, after passing to a subsequence, $(B,R_j^{-2}g_B)$ converges to $\mathbb H$ away from the origin. We choose $q_j\in\widehat E$ so that their images $[q_j]\in B$ converge under this rescaling to the point $(z,|w|)=(0,1)$ of $\mathbb H$ in the coordinates \eqref{part ii:eq:two-dimensional-hp-cone-coordinates}. We then normalize the torus generators at $q_j$ with respect to $R_j^{-2}\bar g$. Taking $V=V_1$ and $W=V_2$ in the Gram matrix \eqref{part i:eq:two-dimensional-geo-triangular}, we put
\begin{equation}\label{part ii:eq:two-dimensional-hp-normalization}
a_j=\mathtt a(q_j),\qquad \lambda_j=\frac{\mathtt b(q_j)}{R_j},\qquad W_j=\frac{V_2-a_jV_1}{\lambda_j}.
\end{equation}
Thus $W_j$ is perpendicular to $V_1$ and has unit length at $q_j$ in $R_j^{-2}\bar g$. In this metric the quotient of $\T^2\cdot q_j$ by the circle generated by $V_1$ has circumference $\lambda_j$. Since the orbit has diameter at most $C\delta(R_j)$ by Proposition \ref{part i:prop:two-dimensional-geo-average}, we have $\lambda_j/2\leq C\delta(R_j)\to0$. Since $V_1$ is the rotational Killing field and $W_j$ is orthogonal to it, we know the limit of $W_j$ is a unit translation in the noncollapsed cover limits, which we take to be $\partial_y$.

In the next we construct a finite cover of the annulus $\{R/2<r_{\mathrm{inv}}<2R\}$ that is noncollapsed. We take the cyclic cover corresponding to $N_j\Z\subset\pi_1(\widehat E)$, where $N_j=\lceil\lambda_j^{-1}\rceil$. Then $N_j\lambda_j\to1$. Choose $k_j\in\Z$ nearest to $N_ja_j$. Since the period-one orbit of $V_2$ generates $\pi_1(\widehat E)$, a basis of the  lattice on this cover is
\begin{equation}\label{part ii:eq:two-dimensional-hp-cover-basis}
V_1,\qquad N_jV_2-k_jV_1=N_j\lambda_jW_j+(N_ja_j-k_j)V_1.
\end{equation}
Both vector fields in \eqref{part ii:eq:two-dimensional-hp-cover-basis} have uniformly bounded length in $R_j^{-2}\bar g$. Since $V_1$ and $W_j$ are orthogonal at $q_j$, $|V_1|_{R_j^{-2}\bar g}(q_j)\to2\pi$ and $N_j\lambda_j\to1$, the shortest nonzero lattice vector in \eqref{part ii:eq:two-dimensional-hp-cover-basis} has length uniformly bounded below at $q_j$. Thus the lifted torus orbit through $q_j$ is noncollapsed. Hence this finite cover of $\{R_j/2<r_{\mathrm{inv}}<2R_j\}$ is noncollapsed.

We then consider the limit of the above noncollapsed finite cover. We pass to a subsequence such that $N_ja_j-k_j\to\beta_*$. By compactness, \eqref{part ii:eq:two-dimensional-hp-assumptions} and the Killing field equation, the metrics $R_j^{-2}\bar g$ and the generators in \eqref{part ii:eq:two-dimensional-hp-cover-basis} converge in $C^{50}$ on the covers after passage to a further subsequence. We choose the convergence maps $\T^2$-equivariant by the center of mass construction of \cite{GroveKarcher}, as in the proof of Lemma \ref{part i:lem:two-dimensional-geo-jets}. By Lemma \ref{part i:lem:two-dimensional-uniq-rotation-equations}, the connection orthogonal to the limiting orbits is flat. Hence it admits a horizontal section over the simply connected region $\{1/4<r_{\mathrm{cone}}<4,\ |w|>0\}\subset\mathbb H$. In the period-one coordinates $s,t$ given by this section and \eqref{part ii:eq:two-dimensional-hp-cover-basis}, the limiting metric on this finite noncollapsed cover is
$$
\dd z^2+(\dd |w|)^2+4\pi^2|w|^2(\dd s+\beta_*\dd t)^2+\dd t^2.
$$
This is the flat screw metric with parameters $\beta_*,1$ under $(z,|w|,s,t)\mapsto(z,|w|e^{2\pi i(s+\beta_*t)},t)$ modulo the screw motion. We then show that the convergence maps can be modified to identify $r_{\mathrm{inv}}/R_j$ on the finite covers with $r_0$ on the flat screw model. Indeed, in these coordinates $r_{\mathrm{inv}}/R_j\to r_0$ in $C^{11}$ by the interpolation argument in the proof of Lemma \ref{part ii:lem:two-dimensional-hp-radius}, using the bounds for $\bar\rho$ in the proof of Proposition \ref{part i:prop:two-dimensional-geo-average} through order twelve. We therefore compose the convergence maps with the $\T^2$-equivariant change of coordinates
$$
(z,w,y)\mapsto\left(\frac{r_{\mathrm{inv}}}{R_jr_0}z,\frac{r_{\mathrm{inv}}}{R_jr_0}w,y\right).
$$
Since this change of coordinates converges to the identity in $C^{11}$, we now have $r_0=r_{\mathrm{inv}}/R_j$ and have the $C^{10}$ convergence of the metrics on $1/3\leq r_0\leq3$.

It remains to descend the equivariant diffeomorphisms on the finite cover to the original annuli and determine the corresponding screw motions. The time-one map of $V_2$ generates the deck transformation group of the cyclic cover. In the basis \eqref{part ii:eq:two-dimensional-hp-cover-basis} it acts by $(k_j/N_j,1/N_j)$, hence on the flat model by
$$
(z,w,y)\mapsto\left(z,e^{2\pi i(k_j+\beta_*)/N_j}w,y+\frac1{N_j}\right).
$$
Taking the quotient and scaling lengths by $R_j$ we get a $\T^2$-equivariant diffeomorphism $\widehat{\bPhi}_{R_j}$ on $R_j/3<r_{\mathrm{inv}}<3R_j$ with
$$
\beta_{R_j}=\frac{k_j+\beta_*}{N_j},\qquad \ell_{R_j}=\frac{R_j}{N_j},\qquad r_0\circ\widehat{\bPhi}_{R_j}=r_{\mathrm{inv}}.
$$
In particular $\ell_{R_j}/R_j\to0$. By \eqref{part ii:eq:two-dimensional-hp-assumptions} the $C^{10}$ convergence holds also for $R_j^{-2}g$. The estimate descends because the covering maps are local isometries. Scaling back and restricting to $R_j/2<r_0<2R_j$ gives \eqref{part ii:eq:two-dimensional-hp-annular-comparison} for $(\widehat{\bPhi}_{R_j})_*g$ and the unscaled flat metric $g_{0,R_j}$. 

If the conclusion failed, there would exist $\varepsilon>0$ and a sequence $R_j\to\infty$ such that for each $j$ no $\T^2$-equivariant diffeomorphism to a flat screw annulus with $\ell_{R_j}/R_j<\varepsilon$ makes the left-hand side of \eqref{part ii:eq:two-dimensional-hp-annular-comparison} less than $\varepsilon$ for all $0\leq k\leq10$. Applying the preceding construction to this sequence gives such diffeomorphisms along a subsequence, a contradiction.
\end{proof}

We now determine the screw motion of the final $\AF$ model by parallel transport in $g$. On one component of the fixed set of $V_1$, choose a curve $x(s)$ with $r_{\mathrm{inv}}(x(s))=s$ and $\bar g(x'(s),V_2)=0$. With $\mathtt b$ as in \eqref{part i:eq:two-dimensional-geo-triangular}, write
$$
c(s,t)=\exp(tV_2)x(s),\qquad 0\leq t\leq1,\qquad
\mathtt b(s)=\mathtt b(x(s))=|V_2(x(s))|_{\bar g}.
$$
In Lemma \ref{part ii:lem:two-dimensional-hp-qualitative-fits}, we choose the sign of $z$ so that $\widehat{\bPhi}_R$ maps the chosen component of the fixed set of $V_1$ into $\{z>0,w=0\}$ and orient the $y$-direction along $(\widehat{\bPhi}_R)_*V_2$ there. By \eqref{part ii:eq:two-dimensional-hp-assumptions}, \eqref{part ii:eq:two-dimensional-hp-radius} and \eqref{part ii:eq:two-dimensional-hp-annular-comparison},
\begin{equation}\label{part ii:eq:two-dimensional-hp-axis-length}
\begin{aligned}
|\partial_s c|_g&=1+o(1),\qquad |\partial_t c|_g=(1+o(1))\mathtt b(s),\\
\ell_s&=(1+o(1))\mathtt b(s)=o(s),\qquad
\sup_{s\leq u\leq2s}\left|\frac{\mathtt b(u)}{\mathtt b(s)}-1\right|\to0.
\end{aligned}
\end{equation}
We then parallel transport a $g$-orthonormal coframe along $x$ and then along each $c(s,\cdot)$. Regard the resulting coframe $\mathsf E(s,t)$ as an isometry from $T_{c(s,t)}\widehat E$ to $\R^4$ and put
\begin{equation}\label{part ii:eq:two-dimensional-hp-development}
\mathsf R(s)=\mathsf E(s,1)\mathsf E(s,0)^{-1},\qquad
\mathbf d(s)=\int_0^1\mathsf E(s,t)\partial_t c(s,t)\dd t.
\end{equation}
In $\R\times\C\times\R$ let $\mathsf R_\beta(z,w,y)=(z,e^{2\pi i\beta}w,y)$, let $\operatorname{pr}_{\mathrm{fix}}$ be orthogonal projection onto $w=0$, and let $e_4$ be the unit vector in the $y$-direction. The above $\mathsf R(s)$ records the information about the rotation angle $\beta$ at infinity, while $\mathbf d(s)$ records the information about the translation at infinity.

\begin{lemma}\label{part ii:lem:two-dimensional-hp-holonomy-stabilization}
After a fixed orthogonal change of coordinates for $\R^4$, there are $\beta\notin\Q$ and $\ell>0$ such that
\begin{equation}\label{part ii:eq:two-dimensional-hp-parameter-power-limits}
|\mathsf R(s)-\mathsf R_\beta|\leq Cs^{-1-3/4},\qquad
|\operatorname{pr}_{\mathrm{fix}}\mathbf d(s)-\ell e_4|\leq Cs^{-3/4}.
\end{equation}
Moreover, $\mathtt b(s)\to\ell$.
\end{lemma}
\begin{proof}
Since $\nabla_s\mathsf E(s,0)=0$ and $\nabla_t\mathsf E=0$, commuting covariant derivatives and using \eqref{part ii:eq:two-dimensional-hp-rescaled-curvature} and \eqref{part ii:eq:two-dimensional-hp-axis-length} gives
\begin{equation}\label{part ii:eq:two-dimensional-hp-transport}
|\nabla_s\mathsf E(s,t)|\leq\int_0^t|\Rm_g|_g|\partial_s c(s,u)|_g|\partial_u c(s,u)|_g\dd u
\leq C\mathtt b(s)s^{-2-3/4}.
\end{equation}
In particular $|\mathsf R'(s)|\leq C\mathtt b(s)s^{-2-3/4}$. By \eqref{part ii:eq:two-dimensional-hp-axis-length}, $\mathtt b(2^js)\leq 2^j\mathtt b(s)$ for large $s$ and all $j\geq0$. Summing over dyadic intervals gives a limit $\mathsf R_\infty$ with
\begin{equation}\label{part ii:eq:two-dimensional-hp-rotation-tail}
|\mathsf R(s)-\mathsf R_\infty|\leq C\mathtt b(s)s^{-1-3/4}.
\end{equation}

To identify $\mathsf R_\infty$, we compare the parallel transport along $c(s,\cdot)$ with that in the flat screw model given by Lemma \ref{part ii:lem:two-dimensional-hp-qualitative-fits}. Using $\widehat{\bPhi}_s$, we lift the metric and the loop to the universal cover of the flat screw annulus. In the Euclidean coordinates rescaled by $s^{-1}$, after a translation in $y$, the lifted curve is
$$
t\mapsto(1,0,t\ell_s/s),\qquad 0\leq t\leq1.
$$
Let $\mathsf E_s(t)$ denote the matrix of the lifted coframe $s^{-1}\mathsf E(s,t)$ in these coordinates. By \eqref{part ii:eq:two-dimensional-hp-annular-comparison}, $\mathsf E_s(0)^T\mathsf E_s(0)=\Id+o(1)$ and the Christoffel symbols of the rescaled metric are $o(1)$. Since the lifted curve has Euclidean length $\ell_s/s$, the parallel transport equation gives
$$
\mathsf E_s(t)=\mathsf E_s(0)+o(\ell_s/s)
$$
uniformly for $0\leq t\leq1$. The endpoints of the lifted curve are identified by the screw motion with rotation matrix $\mathsf R_{\beta_s}$. Thus by \eqref{part ii:eq:two-dimensional-hp-development},
$$
\mathsf R(s)\mathsf E_s(0)=\mathsf E_s(1)\mathsf R_{\beta_s},\qquad
\mathbf d(s)=\ell_s\int_0^1\mathsf E_s(t)e_4\dd t.
$$
Together with \eqref{part ii:eq:two-dimensional-hp-axis-length}, this gives
\begin{equation}\label{part ii:eq:two-dimensional-hp-axis-chart}
\mathsf E_s(0)^{-1}\mathsf R(s)\mathsf E_s(0)
=\mathsf R_{\beta_s}+o(\ell_s/s),\qquad
\frac{\mathbf d(s)}{\mathtt b(s)}=\mathsf E_s(0)e_4+o(1).
\end{equation}
Since $\mathsf E_s(0)^T\mathsf E_s(0)=\Id+o(1)$, we may take a sequence $s_j\to\infty$ such that $\mathsf E_{s_j}(0)\to O\in O(4)$ and $\beta_{s_j}\to\beta$ modulo $\Z$. Passing to the limit in \eqref{part ii:eq:two-dimensional-hp-axis-chart} gives
$$
O^{-1}\mathsf R_\infty O=\mathsf R_\beta.
$$
Thus after a fixed orthogonal change of coordinates, we have $\mathsf R_\infty=\mathsf R_\beta$.

We next show that $\beta$ is irrational. We claim that for every integer $m\ne0$,
\begin{equation}\label{part ii:eq:two-dimensional-hp-deck-density}
\frac{\dist(m\beta_s,\Z)}{\ell_s/s}\to\infty.
\end{equation}
Otherwise, along a sequence $s\to\infty$ we have $|m\beta_s-k_s|\leq C\ell_s/s$ for some $k_s\in\Z$. On the flat torus orbit $\{z=0,\ |w|=s\}$, write $w=se^{i\theta}$. The function
$$
F(\theta,y)=\exp\left(im\theta-2\pi i(m\beta_s-k_s)y/\ell_s\right)
$$
is invariant under the screw motion and hence defines a surjection from this torus onto the unit circle. Since
$$
|\dd F|_{s^{-2}g_{0,s}}^2=m^2+4\pi^2(m\beta_s-k_s)^2s^2/\ell_s^2\leq C_m,
$$
the intrinsic diameter of this torus in $s^{-2}g_{0,s}$ is bounded below by a positive constant, contradicting Proposition \ref{part i:prop:two-dimensional-geo-average} and \eqref{part ii:eq:two-dimensional-hp-annular-comparison}. This proves \eqref{part ii:eq:two-dimensional-hp-deck-density}. If $\beta$ were rational, then $\mathsf R_\infty^m=\Id$ for some positive integer $m$. By \eqref{part ii:eq:two-dimensional-hp-axis-length}, \eqref{part ii:eq:two-dimensional-hp-rotation-tail} and \eqref{part ii:eq:two-dimensional-hp-axis-chart}, we would have
$$
|\mathsf R_{\beta_s}^m-\Id|=o(\ell_s/s),
$$
contradicting \eqref{part ii:eq:two-dimensional-hp-deck-density}.

By \eqref{part ii:eq:two-dimensional-hp-axis-chart}, every limit of $\mathbf d(s)/\mathtt b(s)$ is a unit vector fixed by $\mathsf R_\beta$. Thus $|\operatorname{pr}_{\mathrm{fix}}\mathbf d(s)|/\mathtt b(s)\to1$. Differentiating \eqref{part ii:eq:two-dimensional-hp-development} and integrating $\mathsf E\nabla_t\partial_s c$ in $t$ gives
$$
\mathbf d'(s)=(\mathsf R(s)-\Id)\mathsf E(s,0)x'(s)
+\int_0^1(\nabla_s\mathsf E)\partial_t c\dd t.
$$
Since $\operatorname{pr}_{\mathrm{fix}}(\mathsf R_\beta-\Id)=0$, \eqref{part ii:eq:two-dimensional-hp-transport} and \eqref{part ii:eq:two-dimensional-hp-rotation-tail} give
$$
|(\operatorname{pr}_{\mathrm{fix}}\mathbf d)'(s)|\leq C\mathtt b(s)s^{-1-3/4},\qquad
\left|\frac{\dd}{\dd s}\log|\operatorname{pr}_{\mathrm{fix}}\mathbf d(s)|\right|\leq Cs^{-1-3/4}.
$$
Thus $|\operatorname{pr}_{\mathrm{fix}}\mathbf d(s)|$ and $\mathtt b(s)$ have the same positive finite limit $\ell$. We can now integrate $|(\operatorname{pr}_{\mathrm{fix}}\mathbf d)'(s)|\leq Cs^{-1-3/4}$ from $s$ to infinity. Choosing $e_4$ in the direction of the limit and using \eqref{part ii:eq:two-dimensional-hp-rotation-tail} gives \eqref{part ii:eq:two-dimensional-hp-parameter-power-limits}.
\end{proof}

Let $\widetilde E$ be the universal cover of $\widehat E$ and note that $V_2$-orbit generates the fundamental group of $\widehat E$. We let $\gamma_{\widehat E}$ be the covering transformation corresponding to the $V_2$-orbit. We fix a lift of $x(s)$ to $\widetilde E$. By \eqref{part ii:eq:two-dimensional-hp-axis-chart} and Lemma \ref{part ii:lem:two-dimensional-hp-holonomy-stabilization}, every limit of $\mathsf E(s,0)x'(s)$ is a unit vector in the fixed plane perpendicular to $e_4$. By continuity we can choose the sign of $z$ so that $\mathsf E(s,0)x'(s)\to e_z$, the positive unit vector along the  $z$-axis. Let $\gamma$ be the screw motion \eqref{part ii:eq:two-dimensional-intro-screw} with the parameters given by Lemma \ref{part ii:lem:two-dimensional-hp-holonomy-stabilization}. We will construct a diffeomorphism $\Psi$ from $\widetilde E$ into $\R\times\C\times \R$ satisfying $\Psi\circ\gamma_{\widehat E}=\gamma\circ\Psi$. We write $g_0$ for the flat metric on the model space $\AF_\beta$.

\begin{proposition}\label{part ii:prop:two-dimensional-hp-single-power-chart}
There exists a diffeomorphism near infinity
$$
\Psi:\widetilde E\longrightarrow\R\times\C\times\R,\qquad
\Psi\circ\gamma_{\widehat E}=\gamma\circ\Psi,
$$
which descends to a diffeomorphism near infinity $\widehat\Psi:\widehat E\longrightarrow\AF_\beta$ satisfying
\begin{equation}\label{part ii:eq:two-dimensional-hp-coarse-power-chart}
|\nabla_{g_0}^k(\widehat\Psi_*g-g_0)|_{g_0}
\leq C_kr_0^{-3/4-k}\qquad(0\leq k\leq3).
\end{equation}
\end{proposition}
\begin{proof}
For all sufficiently large $j$, put $R_j=2^j$ and $A_j=\{R_{j-1}<r_{\mathrm{inv}}<R_{j+1}\}\subset\widehat E$. Let $\widetilde A_j$ be the cover of $A_j$ in $\widetilde E$ and $\widetilde{\bPhi}_{R_j}$ a lift of the $\T^2$-equivariant diffeomorphism $\widehat{\bPhi}_{R_j}$ of Lemma \ref{part ii:lem:two-dimensional-hp-qualitative-fits}. Writing $y_{R_j}=y\circ\widetilde{\bPhi}_{R_j}$, we have that after a translation in $y$
$$
r_0\circ\widetilde{\bPhi}_{R_j}=r_{\mathrm{inv}},\qquad
y_{R_j}\circ\gamma_{\widehat E}=y_{R_j}+\ell_{R_j},\qquad y_{R_j}(x(R_j))=0.
$$
We first construct $\Psi_{R_j}$ on $\{q\in\widetilde A_j:|y_{R_j}(q)|<5R_j\}$ using two normal coordinate maps. We then average its translates to make it equivariant and glue the resulting maps on successive annuli.

In the coordinates $(z,\widetilde w,y)=R_j^{-1}\widetilde{\bPhi}_{R_j}$, let $q_\pm=(\pm1,0,0)$. By our choices of $z$ and $y_{R_j}$, $x(R_j)$ has coordinates $q_+$. For small fixed $\varepsilon>0$, put
$$
U_+=\{1/2<r_0<2,\ |y|<5,\ z>-\varepsilon\},\qquad
U_-=\{1/2<r_0<2,\ |y|<5,\ z<\varepsilon\}.
$$
For $q\in\overline U_\pm$ and $0\leq t\leq1$, we have
$$
r_0((1-t)q_\pm+tq)^2\geq(1-t)^2+t^2/4-2\varepsilon t(1-t)>1/9.
$$
Thus these segments stay in $\{1/3<r_0<3\}$, where \eqref{part ii:eq:two-dimensional-hp-annular-comparison} holds by the proof of Lemma \ref{part ii:lem:two-dimensional-hp-qualitative-fits}. For large $j$ the geodesic equation therefore gives normal coordinates
$$
F_\pm:U_\pm\to\R^4,\qquad F_\pm(q)=(\exp^g_{q_\pm})^{-1}(q),
$$
using $g$-orthonormal bases at $q_\pm$ and the geodesics close to the above segments.

We match their values and differentials at $q_*=(0,1,0)$ by setting
$$
\widetilde F_-=F_+(q_*)+\dd F_+(q_*)\big(\dd F_-(q_*)\big)^{-1}\big(F_--F_-(q_*)\big).
$$
Choose a fixed smooth cutoff $\eta$ equal to zero for $z\leq-\varepsilon/2$ and one for $z\geq\varepsilon/2$, and put
$$
\Psi_{R_j}=\eta(z)F_++(1-\eta(z))\widetilde F_-\qquad\text{on }U_+\cup U_-.
$$
Since $\Psi_{R_j}=F_+$ near $x(R_j)$, its differential there is an isometry. We can therefore compose $\Psi_{R_j}$ with a Euclidean isometry so that
\begin{equation}\label{part ii:eq:two-dimensional-hp-initial-data}
\begin{gathered}
\Psi_{R_j}(x(R_j))=p_{R_j},\qquad \dd\Psi_{R_j}(x(R_j))=\mathsf E(R_j,0),\\
\operatorname{pr}_{\mathrm{fix}}p_{R_j}=\int_{s_0}^{R_j}\operatorname{pr}_{\mathrm{fix}}\mathsf E(s,0)x'(s)\dd s,\qquad
(\mathsf R_\beta-\Id)p_{R_j}=(\Id-\operatorname{pr}_{\mathrm{fix}})\mathbf d(R_j).
\end{gathered}
\end{equation}
Here $s_0$ is fixed and $\mathsf E(s,0)$ is the coframe parallel along $x$. The last two equations determine $p_{R_j}$ uniquely since $\mathsf R_\beta-\Id$ is invertible on the $w$-plane. By \eqref{part ii:eq:two-dimensional-hp-parameter-power-limits},
\begin{equation}\label{part ii:eq:two-dimensional-hp-displacement}
|\gamma(p_{R_j})-p_{R_j}-\mathbf d(R_j)|=|\ell e_4-\operatorname{pr}_{\mathrm{fix}}\mathbf d(R_j)|\leq CR_j^{-3/4}.
\end{equation}

We claim that
\begin{equation}\label{part ii:eq:two-dimensional-hp-flat-fit-curvature-bound}
|\Psi_{R_j}^*g_{\mathrm{Euc}}-g|_g\leq CR_j^{-3/4},\qquad
|\nabla_g^k\dd\Psi_{R_j}|_g\leq C_kR_j^{-3/4-k}\qquad(1\leq k\leq3).
\end{equation}
From the smallness of curvature \eqref{part ii:eq:two-dimensional-hp-rescaled-curvature} and the standard Jacobi field estimates, \eqref{part ii:eq:two-dimensional-hp-flat-fit-curvature-bound} holds for $F_\pm$, hence also for $\widetilde F_-$ since the linear part of the affine transformation is $O(R_j^{-3/4})$-close to an orthogonal map. Since $F_+$ and $\widetilde F_-$ agree to first order at $q_*$, these estimates give
$$
|\nabla_g^k(F_+-\widetilde F_-)|_g\leq C_kR_j^{1/4-k}\qquad(0\leq k\leq4)
$$
on $U_+\cap U_-$. For $k=0,1$ we integrate the Hessian bounds from $q_*$ along paths of length at most $CR_j$. Thus \eqref{part ii:eq:two-dimensional-hp-flat-fit-curvature-bound} follows from the product rule and $|\nabla_g^k\eta(z)|_g\leq C_kR_j^{-k}$.

We now average the translates of $\Psi_{R_j}$ to make it equivariant on $\widetilde A_j$. For $|y_{R_j}(q)|\leq R_j$ and $|m|\ell_{R_j}\leq3R_j$, we claim that
\begin{equation}\label{part ii:eq:two-dimensional-hp-derived-flat-fits}
|\nabla_g^k(\gamma^{-m}\circ\Psi_{R_j}\circ\gamma_{\widehat E}^m-\Psi_{R_j})|_g(q)
\leq C_kR_j^{1/4-k}\qquad(0\leq k\leq4).
\end{equation}
Lift $c(R_j,\cdot)$ to $\widetilde c$ starting at $x(R_j)$. By \eqref{part ii:eq:two-dimensional-hp-axis-length} and Lemma \ref{part ii:lem:two-dimensional-hp-holonomy-stabilization}, $\ell_{R_j}\to\ell>0$, so $|m|\leq CR_j$. For each integer $i$ between $0$ and $m$, the parallel coframe at $\gamma_{\widehat E}^i\widetilde c(t)$ pulls back by $\gamma_{\widehat E}^i$ to $\mathsf R(R_j)^i\mathsf E(R_j,t)$ by \eqref{part ii:eq:two-dimensional-hp-development}. Integrating the Hessian bound in \eqref{part ii:eq:two-dimensional-hp-flat-fit-curvature-bound} along the lifted $V_2$-orbit and using \eqref{part ii:eq:two-dimensional-hp-parameter-power-limits} we get
\begin{equation}\label{part ii:eq:two-dimensional-hp-iterates}
\left|\dd(\Psi_{R_j}\circ\gamma_{\widehat E}^i)(\widetilde c(t))-\mathsf R_\beta^i\mathsf E(R_j,t)\right|_g
\leq CR_j^{-3/4}+C|i|R_j^{-7/4}\leq CR_j^{-3/4}.
\end{equation}
Taking $i=m$ and $t=0$ proves the claim at $x(R_j)$ for $k=1$. By \eqref{part ii:eq:two-dimensional-hp-displacement}, integrating \eqref{part ii:eq:two-dimensional-hp-iterates} over one turn gives the displacement $\gamma^{i+1}p_{R_j}-\gamma^ip_{R_j}+O(R_j^{-3/4})$. Summing over $|m|$ turns gives the claim there for $k=0$. For $k\geq2$ the claim follows directly from \eqref{part ii:eq:two-dimensional-hp-flat-fit-curvature-bound}. For the remaining bounds, it follows by integration from $x(R_j)$ to $q$ along a path of length $O(R_j)$ in $\{|y_{R_j}|\leq R_j\}$. Choose $0\leq\chi\in C_c^\infty((-2,2))$ equal to one on $[-1,1]$ and set
\begin{equation}\label{part ii:eq:two-dimensional-hp-averaged-chart}
\Psi_{R_j,\mathrm{av}}(q)=
\frac{\displaystyle\sum_{m\in\Z}\chi\left(\frac{y_{R_j}(q)+m\ell_{R_j}}{R_j}\right)
\gamma^{-m}\big(\Psi_{R_j}(\gamma_{\widehat E}^m q)\big)}
{\displaystyle\sum_{m\in\Z}\chi\left(\frac{y_{R_j}(q)+m\ell_{R_j}}{R_j}\right)}.
\end{equation}
Here only terms with $|y_{R_j}(\gamma_{\widehat E}^m q)|<2R_j$ enter the sum. Shifting the index by one gives $\Psi_{R_j,\mathrm{av}}\circ\gamma_{\widehat E}=\gamma\circ\Psi_{R_j,\mathrm{av}}$. Since $\ell_{R_j}\to\ell>0$, the denominator lies between $cR_j$ and $CR_j$. By \eqref{part ii:eq:two-dimensional-hp-annular-comparison} each of the $O(R_j)$ normalized weights has $k$-th covariant derivative bounded by $C_kR_j^{-1-k}$ for $0\leq k\leq4$. On $\{|y_{R_j}|\leq R_j\}$ only terms with $|m|\ell_{R_j}<3R_j$ contribute, so \eqref{part ii:eq:two-dimensional-hp-derived-flat-fits} gives
\begin{equation}\label{part ii:eq:two-dimensional-hp-average-error}
|\nabla_g^k(\Psi_{R_j,\mathrm{av}}-\Psi_{R_j})|_g\leq C_kR_j^{1/4-k}
\qquad(|y_{R_j}|\leq R_j,\ 0\leq k\leq4).
\end{equation}
By equivariance, \eqref{part ii:eq:two-dimensional-hp-flat-fit-curvature-bound} holds for $\Psi_{R_j,\mathrm{av}}$ on all of $\widetilde A_j$.

We now glue the maps on successive annuli. On $\widetilde A_j\cap\widetilde A_{j+1}$ we have
\begin{equation}\label{part ii:eq:two-dimensional-hp-overlap}
|\nabla_g^k(\Psi_{R_j,\mathrm{av}}-\Psi_{R_{j+1},\mathrm{av}})|_g
\leq C_kR_j^{1/4-k}\qquad(0\leq k\leq4).
\end{equation}
For $R_j<s<R_{j+1}$ and $i=j,j+1$, we integrate the Hessian bound in \eqref{part ii:eq:two-dimensional-hp-flat-fit-curvature-bound} along $x$ from $x(R_i)$. By \eqref{part ii:eq:two-dimensional-hp-initial-data} and \eqref{part ii:eq:two-dimensional-hp-average-error},
$$
\dd\Psi_{R_i,\mathrm{av}}(x(s))=\mathsf E(s,0)+O(R_j^{-3/4}),\qquad
\operatorname{pr}_{\mathrm{fix}}\Psi_{R_i,\mathrm{av}}(x(s))=\int_{s_0}^s\operatorname{pr}_{\mathrm{fix}}\mathsf E(u,0)x'(u)\dd u+O(R_j^{1/4}).
$$
It remains to compare the $w$-components. Write $\Psi_{R_i,\mathrm{av}}(x(s))=(z_i,w_i,y_i)$. By equivariance, the lift of $c(s,\cdot)$ starting at $x(s)$ is mapped to a curve joining $(z_i,w_i,y_i)$ to $(z_i,e^{2\pi i\beta}w_i,y_i+\ell)$. By \eqref{part ii:eq:two-dimensional-hp-flat-fit-curvature-bound} and Lemma \ref{part ii:lem:two-dimensional-hp-holonomy-stabilization},
$$
|e^{2\pi i\beta}-1||w_i|\leq C\operatorname{Length}_g(c(s,\cdot))\leq C.
$$
Since $\beta\notin\Q$, both $w$-components are uniformly bounded. Thus \eqref{part ii:eq:two-dimensional-hp-overlap} holds along $x$ and along $\gamma_{\widehat E}^m\circ x$ for all $m\in\Z$. Since $A_j\cap A_{j+1}$ has intrinsic diameter $O(R_j)$ by \eqref{part ii:eq:two-dimensional-hp-annular-comparison}, integration along lifts of paths of length $O(R_j)$ gives \eqref{part ii:eq:two-dimensional-hp-overlap} throughout the overlap. Choose $\zeta\in C_c^\infty((1/2,2))$ with $\sum_j\zeta(s/R_j)=1$ for all large $s$ and put
$$
\Psi=\sum_j\zeta(r_{\mathrm{inv}}/R_j)\Psi_{R_j,\mathrm{av}}.
$$
Since $\gamma$ is affine, $\Psi\circ\gamma_{\widehat E}=\gamma\circ\Psi$. By \eqref{part ii:eq:two-dimensional-hp-radius} and \eqref{part ii:eq:two-dimensional-hp-overlap}, $\Psi$ satisfies \eqref{part ii:eq:two-dimensional-hp-flat-fit-curvature-bound} on $\widetilde A_j$.

By equivariance and \eqref{part ii:eq:two-dimensional-hp-flat-fit-curvature-bound}, $\Psi$ descends to a local diffeomorphism $\widehat\Psi:\widehat E\to\AF_\beta$ near infinity. We claim that $(r_0\circ\Psi)/r_{\mathrm{inv}}\to1$. Indeed, since $\mathsf E(s,0)x'(s)\to e_z$, the estimates along $x$ give $\Psi(x(s))=se_z+o(s)$. By \eqref{part ii:eq:two-dimensional-hp-annular-comparison} and \eqref{part ii:eq:two-dimensional-hp-flat-fit-curvature-bound}, in the coordinates $R_j^{-1}\widetilde{\bPhi}_{R_j}$ the maps $R_j^{-1}\Psi$ subconverge locally in $C^1$ to a Euclidean isometry $F$. For $1/2<z<2$, the translates of $x(zR_j)$ have spacing $\ell_{R_j}/R_j\to0$ along the line $\{z\}\times\{0\}\times\R$. Thus by equivariance $F$ preserves each such line and hence also the $y$-axis since $F$ is affine. Consequently $r_0\circ F=r_0$. Since this holds for every subsequential limit, the claim follows by equivariance. For sufficiently large $S$, $\widehat\Psi$ therefore restricts to a proper local diffeomorphism from a connected neighborhood of infinity onto $\{r_0>S\}$. This covering has degree one since the image of a $V_2$-orbit represents the generator $\gamma$. Thus $\widehat\Psi$ and its lift $\Psi$ are diffeomorphisms near infinity. Finally, \eqref{part ii:eq:two-dimensional-hp-coarse-power-chart} follows from \eqref{part ii:eq:two-dimensional-hp-flat-fit-curvature-bound} and $\nabla_g\dd\Psi=\dd\Psi\circ(\nabla_{\Psi^*g_{\mathrm{Euc}}}-\nabla_g)$.
\end{proof}

\subsubsection{Harmonic coordinates, improved decay and descent}\label{part ii:subsubsec:two-dimensional-half-plane-harmonic-module}

We use $\Psi$ from Proposition \ref{part ii:prop:two-dimensional-hp-single-power-chart} to identify $\widetilde E$ near infinity with $\{r_0>R_0\}\subset\R\times\C\times\R$ and write $g$ for $\Psi_*g$ in these coordinates. Recall that $r_0(z,w,y)=(z^2+|w|^2)^{1/2}$ is the Euclidean distance to the $y$-axis. We seek harmonic coordinates $\Psi_{\mathrm{har}}=(\Id+u)\circ\Psi$ with $\Psi_{\mathrm{har}}\circ\gamma_{\widehat E}=\gamma\circ\Psi_{\mathrm{har}}$. Since $\gamma(q)=\mathsf R_\beta q+\ell e_4$ by \eqref{part ii:eq:two-dimensional-intro-screw}, it suffices to solve
$$
\Delta_g u=-\Delta_g\Id,\qquad u\circ\gamma=\mathsf R_\beta u.
$$
Here $\Id(z,w,y)=(z,w,y)$ and the Laplacian acts componentwise.

\begin{lemma}\label{part ii:lem:two-dimensional-hp-sublinear-poisson}
Suppose $f:\{r_0>R_0\}\to\R^4$ is smooth and satisfies
\begin{equation}\label{part ii:eq:two-dimensional-hp-poisson-source}
f\circ\gamma=\mathsf R_\beta f,\qquad |\nabla_{g_0}^k f|_{g_0}\leq C_k r_0^{-7/4-k}\qquad(0\leq k\leq2).
\end{equation}
Then $\Delta_g u=f$ has a solution near infinity satisfying
\begin{equation}\label{part ii:eq:two-dimensional-hp-poisson-bound}
u\circ\gamma=\mathsf R_\beta u,\qquad |\nabla_{g_0}^k u|_{g_0}\leq C_k r_0^{1/4-k}\qquad(0\leq k\leq3).
\end{equation}
\end{lemma}
\begin{proof}
We first solve $\Delta_{g_0}v=f$ by comparing Dirichlet solutions at successive scales. Using a radial cutoff, extend $f$ to $\R^4$ so that it vanishes near $r_0=0$. For $R_j=2^j$, solve
\begin{equation}\label{part ii:eq:two-dimensional-hp-flat-dirichlet}
\Delta_{g_0}v_j=f\quad\text{on }\{r_0<R_j\},\qquad v_j|_{r_0=R_j}=0,\qquad v_j\circ\gamma=\mathsf R_\beta v_j.
\end{equation}
On $\{r_0\leq R_j\}\subset\AF_\beta$ this is the Dirichlet problem for sections of the flat vector bundle defined by $(q,\xi)\sim(\gamma q,\mathsf R_\beta\xi)$. Since $\Delta_{g_0}(1+r_0^2)^{1/8}\geq c(1+r_0)^{-7/4}$, comparison of $|v_j|$ with $C((1+R_j^2)^{1/8}-(1+r_0^2)^{1/8})$ gives $|v_j|\leq CR_j^{1/4}$.

Subtract $\operatorname{pr}_{\mathrm{fix}}v_j(0)$ from each $v_j$ and put $h_j=v_{j+1}-v_j$. By \eqref{part ii:eq:two-dimensional-hp-flat-dirichlet}, $h_j$ is harmonic on $\{r_0<R_j\}$. The interior gradient estimate on Euclidean balls of radius $R_j/2$ gives
\begin{equation}\label{part ii:eq:two-dimensional-hp-dirichlet-difference}
|\dd h_j|_{g_0}\leq CR_j^{-3/4}\qquad(r_0<R_j/2).
\end{equation}
Since $\operatorname{pr}_{\mathrm{fix}}h_j(0)=0$, we integrate \eqref{part ii:eq:two-dimensional-hp-dirichlet-difference} from $0$ to $\gamma(0)$ and get
$$
|e^{2\pi i\beta}-1||h_j(0)|=|h_j(\gamma(0))-h_j(0)|\leq C\ell R_j^{-3/4}.
$$
Integrating from $0$ in $\{0\leq y\leq\ell\}$ and using equivariance, we obtain $|h_j|\leq C(1+r_0)R_j^{-3/4}$ on $\{r_0<R_j/2\}$. Thus $v_j$ converges smoothly on compact sets to an equivariant solution $v$ of $\Delta_{g_0}v=f$. For $2r_0<R_j\leq4r_0$ and $r_0$ large, $|v|\leq |v_j|+\sum_{i\geq j}|h_i|\leq Cr_0^{1/4}$. Interior estimates and \eqref{part ii:eq:two-dimensional-hp-poisson-source} give
\begin{equation}\label{part ii:eq:two-dimensional-hp-flat-poisson-bound}
|\nabla_{g_0}^k v|_{g_0}\leq C_k r_0^{1/4-k}\qquad(0\leq k\leq2).
\end{equation}

By \eqref{part ii:eq:two-dimensional-hp-coarse-power-chart} and \eqref{part ii:eq:two-dimensional-hp-flat-poisson-bound},
$$
|(\Delta_{g_0}-\Delta_g)v|\leq Cr_0^{-5/2},\qquad -\Delta_g r_0^{-1/2}=(1/4+o(1))r_0^{-5/2}.
$$
For fixed $N$ sufficiently large, solve $\Delta_g b_R=(\Delta_{g_0}-\Delta_g)v$ on $\{N<r_0<R\}$ with zero boundary values and $b_R\circ\gamma=\mathsf R_\beta b_R$. The maximum principle gives $|b_R|\leq Cr_0^{-1/2}$ independently of $R$. Passing to a subsequence as $R\to\infty$ we get a solution $b$ on $\{r_0>N\}$. Then $u=v+b$ satisfies $\Delta_g u=f$ and \eqref{part ii:eq:two-dimensional-hp-poisson-bound} follows by interior estimates on rescaled Euclidean balls.
\end{proof}

\begin{proposition}\label{part ii:prop:two-dimensional-half-plane-harmonic-improvement}
Near infinity on $\widetilde E$ there are harmonic coordinates
\begin{equation}\label{part ii:eq:two-dimensional-hp-harmonic-monodromy}
\Psi_{\mathrm{har}}=(z_{\mathrm{har}},w_{\mathrm{har}},y_{\mathrm{har}}),\qquad \Psi_{\mathrm{har}}\circ\gamma_{\widehat E}=\gamma\circ\Psi_{\mathrm{har}}.
\end{equation}
They induce a diffeomorphism near infinity from $\widehat E$ to $\AF_\beta$ in which
\begin{equation}\label{part ii:eq:two-dimensional-hp-harmonic-rate}
|\nabla_{g_0}^k(g-g_0)|_{g_0}\leq C_k r_0^{-3/4-k}\qquad(k\geq0).
\end{equation}
\end{proposition}
\begin{proof}
Since $\gamma$ is affine and preserves $g$, \eqref{part ii:eq:two-dimensional-hp-coarse-power-chart} gives \eqref{part ii:eq:two-dimensional-hp-poisson-source} for $f=-\Delta_g\Id$. We take $u$ from Lemma \ref{part ii:lem:two-dimensional-hp-sublinear-poisson} and put
\begin{equation}\label{part ii:eq:two-dimensional-hp-coordinate-correction}
\Psi_{\mathrm{har}}=(\Id+u)\circ\Psi,\qquad |\nabla_{g_0}^k u|_{g_0}\leq C_k r_0^{1/4-k}\qquad(0\leq k\leq3).
\end{equation}
Then $\Delta_g(\Id+u)=0$ and \eqref{part ii:eq:two-dimensional-hp-poisson-bound} gives \eqref{part ii:eq:two-dimensional-hp-harmonic-monodromy}. Since $|\dd u|_{g_0}\to0$ and $r_0\circ(\Id+u)=r_0+O(r_0^{1/4})$, the induced map is a covering of degree one near infinity as in Proposition \ref{part ii:prop:two-dimensional-hp-single-power-chart}.

We now write $g$ in the coordinates $\Psi_{\mathrm{har}}$. By \eqref{part ii:eq:two-dimensional-hp-coarse-power-chart} and \eqref{part ii:eq:two-dimensional-hp-coordinate-correction}, \eqref{part ii:eq:two-dimensional-hp-harmonic-rate} holds through order two. In $(z_{\mathrm{har}},\Re w_{\mathrm{har}},\Im w_{\mathrm{har}},y_{\mathrm{har}})$ the Ricci-flat equation gives
\begin{equation}\label{part ii:eq:two-dimensional-hp-harmonic-ricci}
\Delta_g g_{ij}=g^{ab}\partial_a\partial_b g_{ij}=Q_{ij}(g^{-1},\partial g),\qquad |Q_{ij}|\leq C|\nabla_{g_0}(g-g_0)|_{g_0}^2.
\end{equation}
Here $Q_{ij}$ is quadratic in $\partial g$ with coefficients smooth in $g^{-1}$. Interior Schauder estimates on rescaled Euclidean balls then give \eqref{part ii:eq:two-dimensional-hp-harmonic-rate} for every $k$.
\end{proof}

\begin{proposition}\label{part ii:prop:two-dimensional-hp-one-chart-all-powers}
In the harmonic coordinates of Proposition \ref{part ii:prop:two-dimensional-half-plane-harmonic-improvement},
\begin{equation}\label{part ii:eq:two-dimensional-hp-sharp-rate}
|\nabla_{g_0}^k(g-g_0)|_{g_0}\leq C_k r_0^{-1-k}\qquad(k\geq0).
\end{equation}
\end{proposition}
\begin{proof}
By \eqref{part ii:eq:two-dimensional-hp-harmonic-monodromy}, $|g-g_0|_{g_0}$ is a function on $\AF_\beta$ near infinity. By \eqref{part ii:eq:two-dimensional-hp-harmonic-rate} and \eqref{part ii:eq:two-dimensional-hp-harmonic-ricci}, wherever $g\ne g_0$,
$$
\Delta_g|g-g_0|_{g_0}\geq-Cr_0^{-7/2},\qquad
\Delta_g(r_0^{-1}-r_0^{-5/4})=-\tfrac5{16}r_0^{-13/4}+O(r_0^{-15/4}).
$$
Thus $|g-g_0|_{g_0}-A(r_0^{-1}-r_0^{-5/4})$ is strictly subharmonic wherever positive for $r_0$ sufficiently large and $A\geq1$. Choose $A$ so that this difference is non-positive on the inner boundary. Since it tends to zero at infinity, the maximum principle gives $|g-g_0|_{g_0}\leq Ar_0^{-1}$. By \eqref{part ii:eq:two-dimensional-hp-harmonic-rate}, $|\nabla_{g_0}^k Q_{ij}|_{g_0}\leq C_k r_0^{-7/2-k}$. Interior estimates for \eqref{part ii:eq:two-dimensional-hp-harmonic-ricci} then give \eqref{part ii:eq:two-dimensional-hp-sharp-rate}.
\end{proof}

It remains to descend the comparison to $E$. Let $\bGamma$ and $\widetilde\bGamma$ be the deck transformation groups of $\widehat E\to E$ and $\widetilde E\to E$, respectively. Then
\begin{equation}\label{part ii:eq:two-dimensional-hp-deck-extension}
\bGamma=\widetilde\bGamma/\langle\gamma_{\widehat E}\rangle,\qquad
a\gamma_{\widehat E}a^{-1}=\gamma_{\widehat E}^{s_a},\qquad s_a\in\{1,-1\}\quad(a\in\widetilde\bGamma).
\end{equation}

\begin{lemma}\label{part ii:lem:two-dimensional-halfplane-equivariance}
We can choose harmonic coordinates so that $\bGamma$ acts isometrically on $\AF_\beta$ and \eqref{part ii:eq:two-dimensional-hp-sharp-rate} holds.
\end{lemma}
\begin{proof}
Write $D$ for Euclidean differentiation in the coordinates $\Psi_{\mathrm{har}}$. For $a\in\widetilde\bGamma$, we have $c r_0\leq r_0\circ a\leq C r_0$ near infinity since $a$ preserves $g$ and $r_0$ is comparable to the distance from a fixed inner cross-section of $\widehat E$. By \eqref{part ii:eq:two-dimensional-hp-sharp-rate}, $a^*g=g$ and $\nabla_g\dd a=0$ give
\begin{equation}\label{part ii:eq:two-dimensional-hp-deck-higher}
|Da|\leq C,\qquad |D^k a|\leq C_k r_0^{-k}\qquad(k\geq2).
\end{equation}
On $\{0\leq y_{\mathrm{har}}\leq\ell\}$, integration along radial rays gives a limit of $Da$ on each ray. These limits agree since any two points in this strip at $r_0=R$ can be joined there at the same radius by a path of length at most $CR$. Thus $a^*g=g$ and \eqref{part ii:eq:two-dimensional-hp-deck-higher} give $A_a\in O(4)$ with
\begin{equation}\label{part ii:eq:two-dimensional-hp-deck-derivative}
|Da-A_a|\leq Cr_0^{-1},\qquad |\Psi_{\mathrm{har}}\circ a-A_a\Psi_{\mathrm{har}}|\leq C_a\log r_0
\end{equation}
on this strip.

By \eqref{part ii:eq:two-dimensional-hp-harmonic-monodromy} and \eqref{part ii:eq:two-dimensional-hp-deck-extension}, $(Da\circ\gamma_{\widehat E})\mathsf R_\beta=\mathsf R_\beta^{s_a}Da$. Letting $r_0\to\infty$ with $y_{\mathrm{har}}=0$ we get $A_a\mathsf R_\beta=\mathsf R_\beta^{s_a}A_a$. Hence the derivative estimate in \eqref{part ii:eq:two-dimensional-hp-deck-derivative} holds on every translate of the strip. For $\Psi_{\mathrm{har}}(q)=(R,0,0)$, integrating $Da$ along the segment from $q$ to $\gamma_{\widehat E}q$ gives
$$
\ell A_a e_4+O(R^{-1})=(\mathsf R_\beta^{s_a}-\Id)\Psi_{\mathrm{har}}(aq)+s_a\ell e_4.
$$
Since $A_a$ preserves the fixed plane of $\mathsf R_\beta$, we project onto this plane and let $R\to\infty$. Together with the chain rule we obtain
\begin{equation}\label{part ii:eq:two-dimensional-hp-deck-linear}
A_a e_4=s_a e_4,\qquad A_a\mathsf R_\beta=\mathsf R_\beta^{s_a}A_a,\qquad A_{ab}=A_aA_b.
\end{equation}

We choose one representative $a$ of each class in $\bGamma$ and set
\begin{equation}\label{part ii:eq:two-dimensional-hp-deck-average}
\Psi_{\mathrm{av}}=\frac1{|\bGamma|}\sum_{[a]\in\bGamma}A_a^{-1}(\Psi_{\mathrm{har}}\circ a).
\end{equation}
Each summand is harmonic since $a$ is an isometry of $g$, and satisfies \eqref{part ii:eq:two-dimensional-hp-harmonic-monodromy} by \eqref{part ii:eq:two-dimensional-hp-deck-extension} and \eqref{part ii:eq:two-dimensional-hp-deck-linear}. Replacing $a$ by $\gamma_{\widehat E}^m a$ adds $m s_a\ell e_4$ to the summand. Thus by $A_a^{-1}=A_b A_{ab}^{-1}$ we have
\begin{equation}\label{part ii:eq:two-dimensional-hp-affine-action}
\Psi_{\mathrm{av}}\circ b=A_b\Psi_{\mathrm{av}}+c_b e_4,\qquad c_b\in\R\quad(b\in\widetilde\bGamma).
\end{equation}
By \eqref{part ii:eq:two-dimensional-hp-deck-linear} these Euclidean isometries preserve $r_0$ and induce isometries of $\AF_\beta$. By \eqref{part ii:eq:two-dimensional-hp-deck-higher} and \eqref{part ii:eq:two-dimensional-hp-deck-derivative}, first on $\{0\leq y_{\mathrm{har}}\leq\ell\}$ and then everywhere by equivariance, we have
$$
|\Psi_{\mathrm{av}}-\Psi_{\mathrm{har}}|\leq C\log r_0,\qquad
|D^k(\Psi_{\mathrm{av}}-\Psi_{\mathrm{har}})|\leq C_k r_0^{-k}\qquad(k\geq1).
$$
As in Proposition \ref{part ii:prop:two-dimensional-hp-single-power-chart}, $\Psi_{\mathrm{av}}$ induces a diffeomorphism $\widehat{\bPhi}:\widehat E\to\AF_\beta$ near infinity and \eqref{part ii:eq:two-dimensional-hp-sharp-rate} holds in these coordinates. By \eqref{part ii:eq:two-dimensional-hp-affine-action}, $\widehat{\bPhi}$ is $\bGamma$-equivariant, so $\bGamma$ acts freely on $\{r_0>R_0\}$ for large $R_0$.
\end{proof}

\begin{proof}[Proof of the half-plane case of Theorem \ref{part ii:thm:two-dimensional-main}]
By Lemma \ref{part ii:lem:two-dimensional-halfplane-equivariance}, we obtain a diffeomorphism near infinity
$$
\bPhi:E\to E_{\mathrm{model}}=\AF_\beta/\bGamma,\qquad \bPhi([q])=[\widehat{\bPhi}(q)].
$$
Since both quotient maps are local isometries and $r_0$ is comparable to the distance $r$ in $g_{\mathrm{model}}$, \eqref{part ii:eq:two-dimensional-hp-sharp-rate} gives \eqref{part ii:eq:two-dimensional-hp-main-rate}.
\end{proof}

\section{Asymptotic geometry in the three-dimensional case}

We now consider the three-dimensional case.

\begin{theorem}\label{part ii:thm:three-dimensional-main}
Let $(M,g)$ be a gravitational instanton with a three-dimensional asymptotic cone. There exists a diffeomorphism near infinity $\bPhi:E\to E_{\mathrm{model}}$ to a finite isometric quotient of an $\ALF$ or $\AF_0$ model from Section \ref{part ii:subsubsec:models-circle-bundles} such that
\begin{equation}\label{part ii:eq:three-dimensional-main-decay}
\left|\nabla_{g_{\mathrm{model}}}^k(\bPhi_*g-g_{\mathrm{model}})\right|_{g_{\mathrm{model}}}\leq C_kr^{-1-k}\qquad(k\geq0).
\end{equation}
\end{theorem}

We first recall results from Part I. By Theorems \ref{part i:thm:unique-asymptotic-cone} and \ref{part i:thm:three-dimensional-main}, $(M,g_R,p)\to(\R^3/\Gamma_3,[0])$ for a finite subgroup $\Gamma_3\subset O(3)$. By Proposition \ref{part i:prop:three-dimensional-circle-actions}, outside a compact set we have a circle fibration $\pi:E\to B$ over a three-dimensional orbifold. The fibers are the orbits of locally free $\mathbb S^1$-actions whose primitive period-one generators $Z$ agree up to sign on overlaps. These actions preserve a metric $\bar g$ satisfying $|\nabla_g^k(\bar g-g)|_g=o(r^{-k})$ for every $k\geq0$. 

By Proposition \ref{part i:prop:three-dimensional-rankone} and Theorem \ref{part i:thm:three-dimensional-flatness}, the noncollapsed local covers of the rescaled annuli have smooth flat limits and the generators of the local $\mathbb S^1$-actions, after rescaling to have unit length at the chosen base points in the rescaled metrics, converge to parallel unit vector fields. In local Euclidean coordinates $(x,y)\in\R^3\times\R$ we have $g_\infty=g_{\R^3}+\dd y^2$, $K_\infty=\partial_y$ and the radial distance function on the cone is $r_{\mathrm{cone}}=|x|$. In particular,
\begin{equation}\label{part ii:eq:three-dimensional-rough-split}
r^{2+k}|\nabla_g^k\Rm_g|_g\to0\quad(k\geq0),\qquad
\frac{r|\nabla_{\bar g}Z|_{\bar g}}{|Z|_{\bar g}}\to0.
\end{equation}
We will first pass to a finite cover $\widehat E$ and improve the curvature decay as in Section \ref{part ii:subsubsec:two-dimensional-curvature-decay}. We then use the Killing field equation to estimate the length of the circle fibers and the curvature of the connection. Finally we construct harmonic coordinates on the base, identify the model metric $g_0$ and descend the comparison between $g$ and $g_0$ to $E$.

\subsection{The circle fibration and curvature decay}

Let $\Phi_t$ be the local flow of $Z$ and put $\Pi_F T=\int_0^1\Phi_t^*T\dd t$ for a tensor $T$, which is just the average along the local $\mathbb S^1$-action. Let $\rho$ be the regularized distance function of Lemma \ref{part i:lem:construction-of-smoothed-distance-function} and put $\bar\rho=\Pi_F\rho$.

\begin{lemma}
For some $c_a>0$, the function $r_{\mathrm{inv}}=c_a^{-1}\bar\rho$ satisfies
\begin{equation}\label{part ii:eq:three-dimensional-radius}
r_{\mathrm{inv}}/r\to1,\qquad |\dd r_{\mathrm{inv}}|_g^2\to1,\qquad r_{\mathrm{inv}}\Delta_g r_{\mathrm{inv}}\to2.
\end{equation}
Near infinity $B$ is diffeomorphic to $(R_0,\infty)\times S^2/\Gamma_3$. Pulling back by $(R_0,\infty)\times S^2\to B$ gives a finite cover $\widehat E\to E$ and a principal circle bundle $\widehat\pi:\widehat E\to\widehat B=(R_0,\infty)\times S^2$.
\end{lemma}
\begin{proof}
As in Lemma \ref{part ii:lem:two-dimensional-hp-radius}, on the local covers $\rho/R$ converges smoothly to $c_a|x|$ by the homogeneity and rotational invariance of the regularization of $|x|$. Since the orbits have diameter $o(R)$ and $\Phi_t$ preserves $\bar g$, $(\bar\rho-\rho)/R\to0$ uniformly with bounded derivatives of every order in the rescaled metric. Thus $\bar\rho/R$ has the same smooth limit, which gives \eqref{part ii:eq:three-dimensional-radius}.

Since $r_{\mathrm{inv}}$ is invariant under the local $\mathbb S^1$-actions, it descends to a proper function on $B$ without critical points near infinity by \eqref{part ii:eq:three-dimensional-radius}. Due to the smooth convergence of $B$ to the asymptotic cone $\R^3/\Gamma_3$, the large level sets of $r_{\mathrm{inv}}$ are diffeomorphic to $S^2/\Gamma_3$. Thus near infinity $B$ is diffeomorphic to $(R_0,\infty)\times S^2/\Gamma_3$. Pulling back the circle fibration to the orbifold cover $\widehat B=(R_0,\infty)\times S^2$ gives a finite cover $\widehat E$ of $E$. Since $\widehat B$ is simply connected, the local generators can be chosen consistently and define a free $\mathbb S^1$-action on $\widehat E$.
\end{proof}

We now work on $\widehat E$ and use the same notation for the lifted tensors. Let $\bGamma$ denote the deck transformation group of $\widehat E\to E$. As in Section \ref{part ii:subsubsec:models-circle-bundles}, let $K=Z/(2\pi)$ have period $2\pi$. Put $\check g=\Pi_Fg$, $q=g-\check g$ and write
$$
\check g=\widehat\pi^*\check h+U^2\eta^2,\qquad U=|K|_{\check g},\qquad \eta=U^{-2}\check g(K,\cdot),\qquad \mathsf F_\eta=\dd\eta.
$$
Here we identify forms on $\widehat B$ with their pullbacks. Throughout this section we write $T=O_\infty(f(r))$ if $r^k|\nabla^k T|\leq C_k f(r)$ for every $k\geq0$.

\begin{proposition}
For every $\varepsilon>0$ and $N>0$ we have
\begin{equation}\label{part ii:eq:three-dimensional-averaging}
\begin{aligned}
\Rm_g&=O_\infty(r^{-3+\varepsilon}),& C_\varepsilon^{-1}r^{-\varepsilon}&\leq U\leq C_\varepsilon r^\varepsilon,\\
q&=O_\infty(r^{-N}),& \Ric_{\check g}&=O_\infty(r^{-N}).
\end{aligned}
\end{equation}
\end{proposition}
\begin{proof}
Put $f=|\Rm_g|_g$. By \eqref{part ii:eq:three-dimensional-rough-split} and \eqref{part ii:eq:three-dimensional-radius}, for $0<b<1$ we have
$$
(\Delta_g+Cf)r_{\mathrm{inv}}^{-b}=(b(b-1)+o(1))r_{\mathrm{inv}}^{-b-2}.
$$
Applying the maximum principle to $f^{1/3}$ as in Proposition \ref{part ii:prop:two-dimensional-hp-curvature}, with $b=1/2$ and $b=1-\varepsilon/3$ for $0<\varepsilon<1$, we get the curvature estimate.

By \eqref{part ii:eq:three-dimensional-rough-split}, $|\dd\log |K|_{\bar g}|_{\bar g}=o(r^{-1})$. Thus on each sufficiently large dyadic annulus the oscillation of $\log |K|_{\bar g}$ is at most $\varepsilon\log2$. Summing over successive annuli we get the stated bounds for $|K|_{\bar g}$ and hence for $U$, since $\check g$ and $\bar g$ are uniformly equivalent.

The Killing field equation for $\bar g$ gives $|\nabla_{\bar g}^k K|_{\bar g}\leq C_kr^{-k}|K|_{\bar g}$ for $k\geq1$. On $\{R<r_{\mathrm{inv}}<2R\}$ we thus have $\|Z\|_{C^k(R^{-2}\bar g)}\leq R^{-1+o(1)}$. Since $\Phi_t$ preserves $\bar g$, iterating $T-\Pi_F T=-\int_0^1(1-t)\Phi_t^*\mathcal L_Z T\dd t$ as in Lemma \ref{part ii:lem:two-dimensional-central-fiber-twist} gives, with all norms taken in $R^{-2}\bar g$,
$$
\|R^{-2}q\|_{C^k}=\|(1-\Pi_F)^m g_R\|_{C^k}
\leq C_{k,m}R^{-m+o(1)}\|g_R\|_{C^{k+m}}.
$$
The last norm is bounded by Proposition \ref{part i:prop:three-dimensional-circle-actions}. Since $m$ is arbitrary and $\Ric_g=0$, this proves \eqref{part ii:eq:three-dimensional-averaging}.
\end{proof}

\subsection{Asymptotic behavior of the circle fibration}

We first estimate $U$ and $\mathsf F_\eta$ using the Killing field equation for $\check g$. On $\widehat B$ we take covariant derivatives with respect to $\check h$ and use $|\mathsf F_\eta|^2=\tfrac12(\mathsf F_\eta)_{ij}(\mathsf F_\eta)^{ij}$.

\begin{proposition}
There exists a constant $U_\infty>0$ such that for every $\varepsilon>0$,
\begin{equation}\label{part ii:eq:three-dimensional-fiber-decay}
U-U_\infty=O_\infty(r^{-1+\varepsilon}),\qquad
\mathsf F_\eta=O_\infty(r^{-2+\varepsilon}).
\end{equation}
\end{proposition}
\begin{proof}
Since $K$ is Killing for $\check g$, by \eqref{part ii:eq:three-dimensional-averaging} we have
$$
|\nabla_{\check g}^2 K|_{\check g}\leq C|\Rm_{\check g}|_{\check g}U\leq C_\varepsilon r^{-3+\varepsilon}.
$$
By \eqref{part ii:eq:three-dimensional-rough-split} and $|\nabla_{\bar g}(\check g-\bar g)|_{\bar g}=o(r^{-1})$, we have $|\nabla_{\check g}K|_{\check g}\to0$. Integrating from infinity along the flow of $\nabla_{\check g}r_{\mathrm{inv}}/|\dd r_{\mathrm{inv}}|_{\check g}^2$, whose speed is bounded by \eqref{part ii:eq:three-dimensional-radius} and \eqref{part ii:eq:three-dimensional-averaging}, we get $|\nabla_{\check g}K|_{\check g}\leq C_\varepsilon r^{-2+\varepsilon}$. Since $\check g(K,\cdot)=U^2\eta$, we obtain
$$
|\dd U|_{\check h}+U^2|\mathsf F_\eta|_{\check h}\leq C|\nabla_{\check g}K|_{\check g}\leq C_\varepsilon r^{-2+\varepsilon}.
$$
Taking $\varepsilon/2$ here and in the lower bound for $U$ in \eqref{part ii:eq:three-dimensional-averaging} gives $|\dd\log U|_{\check h}\leq C_\varepsilon r^{-2+\varepsilon}$. Thus $\log U$ has a finite limit along each flow line. These limits agree by Lemma \ref{part i:lem:three-dimensional-annular}, since $U$ descends to $E$. This proves \eqref{part ii:eq:three-dimensional-fiber-decay} in order zero with $U_\infty>0$. Differentiating the Killing field equation we obtain $|\nabla_{\check g}^{k+1}K|_{\check g}\leq C_{k,\varepsilon}r^{-2+\varepsilon-k}$. Differentiating $U^2=\check g(K,K)$ and $\eta=U^{-2}\check g(K,\cdot)$ and taking horizontal components gives the higher derivative estimates.
\end{proof}

We next construct harmonic coordinates on $\widehat B$ for the metric $\gamma=U^2\check h$. We write $u=\log U$. In what follows $\mathcal E$ denotes a tensor, possibly different at each occurrence, which is $O_\infty(r^{-N})$ for every $N>0$. By \eqref{part ii:eq:three-dimensional-averaging}, the circle reduction as in \eqref{part i:eq:three-dimensional-ric} and \eqref{part i:eq:three-dimensional-lapse} gives
\begin{equation}\label{part ii:eq:three-dimensional-reduction}
\begin{aligned}
\Ric_{\check h}&=U^{-1}\Hess_{\check h}U+\tfrac12U^2\mathsf F_\eta\cdot\mathsf F_\eta+\mathcal E,\\
\Delta_{\check h}U&=\tfrac12U^3|\mathsf F_\eta|_{\check h}^2+\mathcal E,\qquad
\dd(U^3*_{\check h}\mathsf F_\eta)=\mathcal E.
\end{aligned}
\end{equation}
Here $(\mathsf F_\eta\cdot\mathsf F_\eta)_{ij}=(\mathsf F_\eta)_{ik}(\mathsf F_\eta)_j{}^k$. The conformal change cancels the Hessian of $U$ hence gives
$$
\Ric_\gamma=2\dd u\otimes\dd u-\tfrac12U^2(*_{\check h}\mathsf F_\eta)\otimes(*_{\check h}\mathsf F_\eta)+\mathcal E.
$$
Taking $\varepsilon=1/4$ in \eqref{part ii:eq:three-dimensional-fiber-decay} and using $\dim\widehat B=3$, we obtain $\Rm_\gamma=O_\infty(r^{-7/2})$.

Let $n=(2\pi)^{-1}\int_{\{r_{\mathrm{inv}}=R\}}\mathsf F_\eta$ be the Euler number of the circle bundle over a large sphere in $\widehat B$. We use the outward orientation on the sphere and denote by $\omega_{S^2}$ the area form of the round unit sphere, pulled back by radial projection in Euclidean coordinates.

\begin{proposition}\label{part ii:prop:three-dimensional-endpoint}
There are $\gamma$-harmonic coordinates $x$ near infinity on $\widehat B$ such that $x\circ a=A_ax$ for $a\in\bGamma$ and $A_a\in O(3)$. Writing $s=|x|$, we have
\begin{equation}\label{part ii:eq:three-dimensional-monopole}
\check h-g_{\R^3}=O_\infty(s^{-1}),\qquad U-U_\infty=O_\infty(s^{-1}),\qquad
\mathsf F_\eta=\tfrac n2\omega_{S^2}+O_\infty(s^{-3}\log s).
\end{equation}
\end{proposition}
\begin{proof}
By smooth convergence of the rescaled quotient annuli on $\widehat B$ to Euclidean annuli and $U\to U_\infty>0$, $\gamma$ has Euclidean volume growth. We then extend $\gamma$ across a compact ball. Since $\widehat B$ under $\gamma$ has asymptotic cone $\R^3$, Bando--Kasue--Nakajima \cite[Theorem 1.1 and Remark 1.8(1)]{BKN} give harmonic coordinates $x_0$ of order $3/4$. After a constant rescaling, $\gamma-U_\infty^2g_{\R^3}=O_\infty(|x_0|^{-3/4})$, where the higher derivative bounds follow from the harmonic coordinate equation and the bounds on $\Rm_\gamma$. For $a\in\bGamma$, the induced action on $\widehat B$ preserves $\gamma$. Thus $\nabla_\gamma\dd a=0$ gives $D^2a=O_\infty(|x_0|^{-7/4})$ in these coordinates. Integrating along rays and on spheres gives $Da=A_a+O_\infty(|x_0|^{-3/4})$ with $A_a\in O(3)$ and $A_{ab}=A_aA_b$. We put
$$
x=\frac1{|\bGamma|}\sum_{a\in\bGamma}A_a^{-1}x_0\circ a.
$$
Then $x\circ a=A_ax$ and $x$ is harmonic. Since $x-x_0=O_\infty(|x_0|^{1/4})$, it is a diffeomorphism near infinity with the same metric estimate. From now on we take derivatives in $x$ and write $s=|x|$, so $s\sim r$.

We improve the decay by writing \eqref{part ii:eq:three-dimensional-reduction} as an elliptic system for $\gamma$, $u$ and a twist potential $\psi$. The use of twist potential is classical in the study of Ricci-flat metrics with symmetry \cite{LiSunHarmonicMaps,MarsSimon}. We write $\xi=U^3*_{\check h}\mathsf F_\eta$. By \eqref{part ii:eq:three-dimensional-fiber-decay} and \eqref{part ii:eq:three-dimensional-reduction}, we have $\xi=O_\infty(s^{-7/4})$ and $\dd\xi=\mathcal E$. Writing $x=s\theta$ with $\theta\in S^2$, we define $\psi$ by integrating $\xi$ along rays,
$$
\psi(s,\theta)=-\int_s^\infty\xi(\partial_t)(t,\theta)\dd t.
$$
Then $\psi=O_\infty(s^{-3/4})$ and $\dd\psi=\xi+\mathcal E$, since for any vector field $Y$ on $S^2$ independent of $s$, we have $(\dd\psi-\xi)(Y)=\int_s^\infty\dd\xi(\partial_t,Y)\dd t$.

Since $\Delta_\gamma u=U^{-3}\Delta_{\check h}U$, $\mathsf F_\eta=U^{-4}*_\gamma\dd\psi+\mathcal E$ and $\dd\mathsf F_\eta=0$, the system in the harmonic coordinates $x$ is
\begin{equation}\label{part ii:eq:three-dimensional-system}
\begin{aligned}
\Delta_\gamma\gamma_{ij}&=Q_{ij}(\gamma^{-1},\partial\gamma)-4\partial_i u\partial_j u+U^{-4}\partial_i\psi\partial_j\psi+\mathcal E,\\
\Delta_\gamma u&=\tfrac12U^{-4}|\dd\psi|_\gamma^2+\mathcal E,\qquad
\Delta_\gamma\psi=4\langle\dd u,\dd\psi\rangle_\gamma+\mathcal E,
\end{aligned}
\end{equation}
where $Q_{ij}$ is quadratic in $\partial\gamma$. Let $v=(\gamma_{ij}-U_\infty^2\delta_{ij},u-\log U_\infty,\psi)$. Up to $\mathcal E$, the right hand side of \eqref{part ii:eq:three-dimensional-system} is quadratic in $\partial v$. Hence $v=O_\infty(s^{-\alpha})$ implies
$$
\Delta_{\R^3}v=U_\infty^2\Delta_\gamma v+(\delta^{kl}-U_\infty^2\gamma^{kl})\partial_k\partial_l v=O_\infty(s^{-2-2\alpha}).
$$
Initially $\alpha=3/4$, so $\Delta_{\R^3}v=O_\infty(s^{-7/2})$. Since $v\to0$, by standard estimates on $\R^3$ we have $v=O_\infty(s^{-1})$. Taking $\alpha=1$ now gives $\Delta_{\R^3}\psi=O_\infty(s^{-4})$, so the same estimates yield $\psi=b/s+O_\infty(s^{-2}\log s)$ for some constant $b$. This proves the estimates for $\check h=U^{-2}\gamma$ and $U=e^u$. Choosing $x$ positively oriented, we have $*_{\R^3}\dd(s^{-1})=-\omega_{S^2}$ and hence
$$
\mathsf F_\eta=U^{-3}*_{\check h}\dd\psi+\mathcal E=-bU_\infty^{-3}\omega_{S^2}+O_\infty(s^{-3}\log s).
$$
Integrating over $\{|x|=s\}$ and letting $s\to\infty$ we get $-bU_\infty^{-3}=n/2$, which proves \eqref{part ii:eq:three-dimensional-monopole}.
\end{proof}

\subsection{Construction of the model}

Finally we construct the model and descend it to $E$.

\begin{proof}[Proof of Theorem \ref{part ii:thm:three-dimensional-main}]
We work with the harmonic coordinates of Proposition \ref{part ii:prop:three-dimensional-endpoint} and construct the model connection directly from $\eta$. For a vector field $Y$ on $S^2$ independent of $s$, put
$$
\Omega=\mathsf F_\eta-\tfrac n2\omega_{S^2},\qquad
\mathcal A(\partial_s)=0,\qquad \mathcal A(Y)(s)=-\int_s^\infty\Omega(\partial_t,Y)\dd t.
$$
By \eqref{part ii:eq:three-dimensional-monopole}, $\mathcal A=O_\infty(s^{-2}\log s)$. Since $\dd\Omega=0$ and the pullback of $\Omega$ by $\theta\mapsto s\theta$ tends to zero, $\dd\mathcal A=\Omega$. Thus $\eta_n=\eta-\mathcal A$ satisfies $\dd\eta_n=\tfrac n2\omega_{S^2}$. The $\eta_n$-horizontal lift of $\partial_s$ preserves $\eta_n$. Let $\varphi_t$ denote its flow. For a large $s_0$ we  put $P_n=\widehat\pi^{-1}(\{s=s_0\})$. We then obtain a diffeomorphism
$$
\widehat{\bPhi}:\{v\in\widehat E:s(v)>s_0\}\to(s_0,\infty)\times P_n,\qquad
\widehat{\bPhi}(v)=(s(v),\varphi_{s_0-s(v)}(v)).
$$
In this identification $\eta_n$ is independent of $s$.

Let $g_0$ be the metric of Section \ref{part ii:subsubsec:models-circle-bundles} with this connection, namely
$$
g_0=Vg_{\R^3}+U_\infty^2V^{-1}\eta_n^2,\qquad V=1+\frac{|n|U_\infty}{2s}.
$$
By \eqref{part ii:eq:three-dimensional-averaging} and \eqref{part ii:eq:three-dimensional-monopole}, comparing $\check g=\check h+U^2(\eta_n+\mathcal A)^2$ with $g_0$ gives
\begin{equation}\label{part ii:eq:three-dimensional-model}
\left|\nabla_{g_0}^k(\widehat{\bPhi}_*g-g_0)\right|_{g_0}\leq C_ks^{-1-k}\qquad(k\geq0).
\end{equation}
For $a\in\bGamma$, write $a_*K=\epsilon_aK$ with $\epsilon_a\in\{\pm1\}$. Then $a^*\eta=\epsilon_a\eta$, and integrating $a^*\mathsf F_\eta=\epsilon_a\mathsf F_\eta$ over a sphere gives $n\det A_a=n\epsilon_a$. Since $x\circ a=A_ax$ and $A_a\in O(3)$, radial integration gives $a^*\mathcal A=\epsilon_a\mathcal A$. Hence $a^*\eta_n=\epsilon_a\eta_n$ and $a$ commutes with $\varphi_t$. Thus $\bGamma$ acts freely and isometrically on the model, and near infinity $\widehat{\bPhi}$ descends to the diffeomorphism
$$
\bPhi:E\to E_{\mathrm{model}}=\big((s_0,\infty)\times P_n\big)/\bGamma,\qquad \bPhi([v])=[\widehat{\bPhi}(v)].
$$
Since $s\sim r$, \eqref{part ii:eq:three-dimensional-model} gives \eqref{part ii:eq:three-dimensional-main-decay}.
\end{proof}

Finally we can finish the proof of Theorem \ref{part ii:thm:asymptotic-geometry}.

\begin{proof}[Proof of Theorem \ref{part ii:thm:asymptotic-geometry}]
If $M$ has more than one end, the splitting theorem gives $M=\R\times N^3$ with $N$ compact and Ricci-flat, hence flat. Thus $M$ has one end. By Theorem \ref{part i:thm:unique-asymptotic-cone} the asymptotic cone is unique. Theorems \ref{part ii:thm:ray-main}, \ref{part ii:thm:two-dimensional-main} and \ref{part ii:thm:three-dimensional-main} give the conclusion in dimensions one, two and three, respectively. In dimension four, Bando--Kasue--Nakajima \cite{BKN} give the $\ALE$ model with $g-g_{\euc}=O_\infty(r^{-4})$.
\end{proof}

\

\part{Global geometry of complete Ricci-flat four-manifolds}

\section{Trivial homology and Ricci flat metrics}
\label{s:homology-and-Riccif-flat-metrics}

In this section, we will
classify complete Ricci-flat metrics on integral homology $\dR^4$. The main result is Corollary \ref{part i:cor:exotic-R4}. Its proof relies on the smooth compaticification of gravitational instantons. 
So we first prove Corolllary \ref{part i:cor:compactification}.

\begin{proof}[Proof of Corollary \ref{part i:cor:compactification}]
From Theorem \ref{part ii:thm:asymptotic-geometry}, we know any gravitational instanton is asymptotic to a model geometry at infinity, in particular is diffeomorphic to the interior of a compact smooth manifold. 
\end{proof}

\begin{proof}[Proof of Corollary \ref{part i:cor:exotic-R4}]
Since $b_2(M)=0$, Theorem \ref{app:thm:energy} gives finite curvature energy, and hence quadratic curvature decay by \cite{CheegerTianCurvature}. Thus Theorem \ref{part i:thm:unique-asymptotic-cone} and Corollary \ref{part i:cor:compactification} apply. The assumption $H_1(M;\Z)=0$ implies that $M$ is orientable. It also implies that $M$ has one end, since otherwise the splitting theorem \cite{CheegerGromoll} gives $M=\R\times F$ for a closed flat three-manifold $F$, and every such $F$ has nonzero integral first homology.

We write $M=\operatorname{int}W$, where $W$ is compact with connected boundary $Y$ by Corollary \ref{part i:cor:compactification}.  Since $H_1(W; \dZ)=0$ and $b_2(W; \dZ)=0$, by the universal coefficient theorem, we have $H^2(W; \dZ)=0$. By Poincar\'e-Lefschetz duality, $H_2(W,Y)=0$, so the exact sequence of the pair implies $H_1(Y; \dZ)=0$. Then $H_2(Y; \dZ)=0$ and  $H_2(W; \dZ)=0$. 
Finally, since $Y$ is connected and $H^1(W; \dZ)=0$, we have $H^1(W,Y)=0$ and hence $H_3(W; \dZ)=0$. Therefore, $W$ is an integral homology ball and $Y$ is an integral homology sphere. In particular, we have $\chi(M)=1$ and $\tau(M)=0$.

We denote by $d$ the dimension of the asymptotic cone.     
 If $d=1$, by Proposition \ref{part i:prop:one-dimensional-geometry}, the asymptotic cone is a ray and $Y$ is an infranilmanifold. Then $\pi_1(Y)$ is infinite and virtually nilpotent, so $\pi_1(Y)/[\pi_1(Y), \pi_1(Y)] \neq 0$, which contradicts $H_1(Y)=0$.

We consider the case $d=2$. In the locally free case of Theorem \ref{part ii:thm:two-dimensional-main}, the quotient end is either a half-cylinder or a half-strip with two mirror rays. In the first case, the $T^2$-fibration provides a surjection $\pi_1(Y) \to \dZ$. In the second case, doubling the base along the mirror rays, we obtain a double cover of the end, which provides a surjection $\pi_1(Y) \to \dZ/2 \dZ$. Finally, in the rotational case, since $M$ is orientable, Proposition \ref{part ii:prop:two-dimensional-hp-local-geometry} gives $Y$ is diffeomorphic to $S^2\times S^1$. All three cases contradict $H_1(Y)=0$.

It remains to consider $d=3,4$. By the description of the models in Section \ref{part ii:subsec:models-three-and-four-dimensional}, $Y$ is finitely covered by either $S^2\times S^1$ or $S^3$. The only closed orientable three-manifolds covered by $S^2\times S^1$ are $S^2\times S^1$ and $\mathbb{RP}^3\#\mathbb{RP}^3$, both contradicting $H_1(Y)=0$. Thus $Y$ is a spherical space form. Since $Y$ is an integral homology sphere, it is diffeomorphic to either $S^3$ or the Poincar\'e homology sphere $S^3/I^*$, where $I^*\subset\mathrm{SU}(2)$ is the binary icosahedral group of order $120$. The latter cannot bound a smooth integral homology ball by Rokhlin's theorem. Hence $Y$ is diffeomorphic to $S^3$ and the finite covering is trivial. If $d=4$, the metric is asymptotically Euclidean and hence isometric to the Euclidean $\R^4$. If $d=3$, the end is $\ALF$ with Euler number $\pm1$. Since $\chi(M)=1$ and $\tau(M)=0$, then Chen--Li \cite{ChenLiAF} identifies $(M,g)$ with Taub--NUT up to scaling.
\end{proof}

\section{Gravitational instantons with infinite fundamental groups}

\label{s:infinite-fundamental-groups}

This section concerns the geometry of a gravitational instanton when its fundamental group is infinite. 
It is known that in the hyperk\"ahler case, every {\it non-flat} gravitational instanton has finite fundamental group. In fact, this follows from the vanishing first Betti number obtained in \cite[corollary 7.6]{SunZhang}, together with elementary and standard group-theoretic
arguments. In the general Ricci-flat setting, however, gravitational
instantons $(M,g)$ with $\# ( \pi_1(M) ) = \infty$ can exhibit very
rich geometry.

We first classify the ends of the gravitational instantons with infinite fundamental groups.

\begin{theorem}
\label{thm:Kasner-end} Let $(M,g)$ be a non-flat graviational instanton with infinite fundamental group.
Then $M$ has precisely one end $E$, which is asymptotic to a
    finite quotient of a non-flat Kasner model.
\end{theorem}

\begin{proof}

We first prove item (1). 
To start with,
one can show that
every covering space of $M$ has one end. Otherwise, by Cheeger-Gromoll's 
splitting theorem, $M$ is isometric to $\dR \times W^3$, where $W^3$ is Ricci-flat and thus flat. Therefore, every covering space of the non-flat space $M$ has precisely one end.

Since $\Gamma$ is infinite, 
by volume comparison and elementary covering argument, there exists a constant $C_0 > 0$ such that on the universal cover $\pi: (\widetilde{M} , \tilde{p}) \to M$, we have
$\Vol_{\tilde{g}}(B_R(\tilde p))\ge C_0 \cdot R \cdot \Vol_g( B_R(p))$, where  $p = \pi(\tilde{p})$. 
This implies that, $\Vol_g (B_R(p)) = o(R^3)$ as $R \to \infty$. Otherwise,
the universal cover $(\widetilde{M}, \tilde{g})$ has Euclidean volume growth, by Cheeger-Naber \cite{CheegerNaber2015},
\begin{align}
\int_{\widetilde{M}} |\Rm_{\tilde{g}}|^2 < \infty.
 \end{align}
This contradicts the assumption that $\Gamma$
is infinite. Applying Theorem \ref{part ii:thm:asymptotic-geometry}, the  possible models that $M$ can admit are ALG ALG$^*$, Kasner, or Bianchi II. In particular, all these models have at most quadratic volume growth.

In the proof, we need the following claim.

\medskip 

\noindent {\bf Claim.}  Let $M'$ be any finite cover of $M$, and let $\beta$ be a bounded closed one-form on $M'$. Then $\beta$ is exact. 
\medskip

We will consider the minimization problem 
\begin{align}
\inf \left\{ \int_{\Omega_R} |\beta + du|^2 : u \in W^{1, 2}(\Omega_R),\ \int_{\Omega_R} u = 0 \right\},
\end{align}
where  $B_{2R}(\hat{p}) \subset \Omega_R \subset B_{3R}(\hat{p})$. Let $u_R$ be a minimizer
and let us define
 $\alpha_R \equiv \beta+du_R$. By the Euler-Lagrangian equation, one can see that $\dd^* \alpha_R = 0$ in $\Omega_R$. Since 
$\dd \beta = 0$, we have $\dd \alpha_R = 0$. 
Then applying Bochner's formula, 
$|\alpha_R|^2$ is subharmonic. By the mean value
inequality, we have
\begin{align}
 \sup_{B_R (\hat{p})}|\alpha_R|^2\le
 C \fint_{B_{2R}(\hat{p})}|\alpha_R|^2
 \le C' \cdot \|\beta\|_{L^{\infty}}^2 .
\end{align}
A subsequence converges locally smoothly to a bounded harmonic form $\alpha$
such that 
\begin{align}
\int_{\gamma} \alpha = \int_{\gamma} \alpha_R = \int_{\gamma} \beta
\end{align}
for every smooth closed curve $\gamma$. 

Next, using the Bochner's formula $\frac{1}{2}\Delta |\alpha|^2 = |\nabla \alpha|^2$, integration by parts with logarithmic cut function 
defined at the scales between $R$ and $R^2$, one obtains $\int_{B_R(\hat{p})}|\nabla\alpha|^2\le C/\log R$.
Letting $R \to \infty$, we have $|\nabla \alpha | \equiv 0$. Then 
$|\alpha|$ is constant.
Observe that if $\alpha \neq 0$, then the universal cover $\widetilde{M}$ isometrically splits off an $\dR$, which further implies that $g$ is flat. Therefore, $\alpha = 0$ and thus $\beta$ is exact.

For each of the ALG, ALG$^*$, Kasner, and Bianchi II model geometries, the end $E$ is diffeomorphic to $(R, \infty) \times N^3$ and 
the cross section $N^3$ is finitely covered by $T^3$ or a Heisenberg nilmanifold. We also denote by $\widehat{M}$ the corresponding finite cover of $M$.  
Since $\pi_1(M) = \infty$ and the nilpotency of $\pi_1(N^3)$, one can also show that $b_1(\widehat{M}) > 0$. 
On the other hand,
for the above model metrics as discussed in Section \ref{part ii:sec:asymptotic-models}, 
except for non-flat Kasner metrics, every class in $H^1(\widehat{E})$ has a
bounded representative. It follows from the claim that these bounded representatives are all trivial. 
Therefore, the only possible model is the Kasner metric. 
\end{proof}

The above theorem has a corollary on the structure of the fundamental group of $M$.

\begin{corollary}
Let $(M,g)$ be a non-flat graviational instanton with infinite fundamental group. Then its 
fundamental group is virtually infinite cyclic.
\end{corollary}

\begin{proof}
The main part of the proof is to construct a covering space of $M$ whose fundamental group is infinite cyclic.

Let $E$ be the end of $(M, g)$. By Theorem \ref{thm:Kasner-end}, $E$ is diffeomorphic to $(R, \infty) \times N^3$, where $N^3$ is compact and diffeomorphic to a flat manifold. By Bieberbach's theorem, 
$\pi_1(N^3)$ contains a normal free abelian subgroup $L \cong \dZ^3$ of finite index. 
Let $\Gamma=\pi_1(M)$ and let $\iota: N^3 \hookrightarrow M$ be the natural embedding.    We consider the homomorphism 
$\iota_*: \pi_1(N^3)\longrightarrow\Gamma$ induced from $\iota$.

We first observe that $\iota_*$ is surjective.
Suppose not, we consider the covering space $\pi: M^* \equiv \widetilde{M}/\Ima(\iota_*) \to M$. 
Let $E_0, E_1\subset \pi^{-1}(E)$ be two distinct connected components, and each of them is diffeomorphic to its projection $E$. Then both $N_i=\partial E_i$, $i\in \{0, 1\}$, is compact.
It follows that the covering space
 $M^*$ has at least two ends.
By the Cheeger–Gromoll splitting theorem,
$\widehat M$ admits an isometric splitting $\dR \times Q^3$. 
Since $M^*$ is Ricci-flat, $Q^3$ is also Ricci-flat and thus it is flat. Therefore, both $M^*$ and $M$ are flat. The desired contradiction arises.

We are now ready to construct the desired covering space. 
For the normal free abelian subgroup $L \lhd \pi_1(N^3)$, we have that $ \Gamma' \equiv \iota_*(L)\triangleleft\Gamma$
has finite index in $\Gamma$. In particular, $\Gamma'$ is infinite and abelian. 
Let $M'$ be the finite cover of $M$ with $\pi_1 (M') = \Gamma'$.

We next claim that $b_1(M')\leq1$. 
Notice that in the Kasner model, there is a unique shrinking direction of the translation space $\dR^3$ along which the corresponding exponent $p_i$, as in \eqref{e:Kasner-model}, is negative. 
Let $v_-$ denote the spanning vector of this subspace. We now restrict a class $\sigma \in H^1(M';\mathbb R)$ to the end, and we pull it back to a further finite cover  $\widehat{M}$ where the end is diffeomorphci to $(R, \infty) \times T^3$.
Notice that the pull-back of $\sigma$ contains a unique representative $\omega_{\sigma}$ that is $T^3$-invariant.  We will prove that the map
\begin{align}
\mathcal E:H^1(M'; \mathbb R)\longrightarrow\mathbb R,
\qquad
\mathcal E(\sigma)=\omega_{\sigma}(v_-),
\end{align}
is injective. 
Let $\sigma$ satisfy $\mathcal E(\sigma)=0$. Then $\omega_{\sigma}$ is bounded in the Kasner metric. 
Let $\beta \in \sigma$ be a smooth closed one-form on $M'$. 
Averaging $\omega_{\sigma}$ over the finite deck transformation group of $\widehat{M} \to M'$ yields a bounded closed invariant one-form $\hat{\eta}$
on the end $\widehat{E} \subset \widehat{M}$ such that it descendant $\eta$ satisfies $[\eta]=\sigma|_{E'}$. Then
$
\beta|_{E'} - \eta = du$
for some smooth function $u$ on $E'$. One can choose a smooth function
$\chi\colon M'\to[0,1]$ that vanishes outside $E'$ and near its inner
boundary, and equals $1$ sufficiently far from the boundary of the end $E'$. Then we take
$\beta_* \equiv \beta-d(\chi u)$. One can  check that 
$\beta_*$ is bounded on $M'$.
 By the claim in the proof of Theorem \ref{thm:Kasner-end}, $\beta_*$  is exact and thus $\sigma = 0$. Therefore, $\mathcal E$ is injective and $b_1(M')\leq1$.

Since $\pi_1(M') = \Gamma'$ is abelian,
we have
$\rank (\Gamma') = b_1(M') \leq 1$.
Also notice that $\Gamma'$ is infinite, and thus
$\rank (\Gamma') = 1$. Therefore, $\Gamma$ is virtually infinite cyclic.
\end{proof}

As another application of Theorem \ref{thm:Kasner-end}, one can rule out  
the existence of complete Ricci-flat metrics on certain open K\"ahler manifolds as discussed in \cite[Section 7]{SunZhang}. 
We now consider the smooth quadric $Q = \{x^2 + y^2 = 1\}$ in $\mathbb{C}^2$ and let $X \equiv \dC^2  \setminus Q$.  Then one can immediately verify that $\pi_1(X)\cong\Z$ and  $H_2(X;\dZ)\cong\Z$. We also notice that $X$ admits a nowhere vanishing holomorphic two-form. 
However, it has been shown in \cite{SunZhang} that $X$ does not admit any complete Calabi-Yau metric that has finite energy. On the other hand, for any $\beta \in (0,1)$, $X$ admits a Ricci-flat K\"ahler metric $\omega_{\beta}$ with cone angle $2\pi \beta$ along the quadric $Q$. This is constructed via a generalized Gibbons-Hawking ansatz; see \cite{Donaldson-cone}.

In Corollary \ref{c:non-existence-Ricci-flat}, we will prove that 
there does not exist any complete Ricci flat metric on $\dC^2 \setminus Q$.

\begin{corollary}\label{c:non-existence-Ricci-flat} Let  $Q = \{x^2 + y^2 = 1\}$ be a smooth quadric in $\mathbb{C}^2$ and let $X \equiv \dC^2  \setminus Q$.
Then the smooth four-manifold $X=\mathbb{C}^2\setminus Q$ does not admit any complete Ricci-flat  metric.
\end{corollary}

\begin{proof} The corollary will be proved by contradiction. 
Suppose $X$ adtmis a complete non-flat Ricci-flat metric $g$.  Since $b_2(X)=1$, Theorem \ref{app:thm:energy} therefore implies  $|\operatorname{Rm}_g|(x)=O\bigl(d_g(p,x)^{-2}\bigr)$.  By Theorem \ref{thm:Kasner-end}, the end of $X$ is finitely covered by the topological product $\dT^3\times(R,\infty)$.  On the other hand, we have
\begin{align}
X= \mathbb{P}^2\setminus(\overline Q\cup L_\infty),
\end{align}
where $L_{\infty} = \mathbb{P}^2 \setminus \mathbb{C}^2$, and the smooth conic $\overline Q$ the line $L_{\infty}$ at infinity transversely at two points. The end is a product $ N^3 \times (R, \infty)$, where $N^3$ is a circle bundle over $\T^2$ with Euler number $\pm1$. Therefore, $N^3$ is a Heisenberg nilmanifold, and the desired contradiction arises. 
\end{proof}

\section{Complete Ricci flat metrics from closed four-manifolds}

\label{s:converse-Tian-Yau}

In \cite{TianYauI}, complete noncompact Calabi-Yau metrics were constructed on open manifolds, which are now called Tian-Yau metrics. These metrics are constructed on a Fano manifold minus an anti-canonical divisor. In complex two dimensions, Tian-Yau metrics have finite $L^2$-curvature energy and thus they admit asymptotic ends. In fact, their asymptotic model is ALH$^*$.

In the following theorem, we will prove a general rigidity theorem. We will prove that, for a compact K\"ahler surface minus a smooth elliptic curve, the only possible complete Ricci flat metrics on it must be hyperk\"ahler.

\begin{theorem} \label{t:converse-Tian-Yau} Let $X$ be a compact K\"ahler surface and let $D\subset X$ be a smooth elliptic curve with intersection number $d=D^2$. Then $X\setminus D$ admits a complete non-flat Ricci-flat metric 
 if and only if $X$ is rational, $D\in|-K_X|$ and $d\ge0$. Furthermore, every such metric is hyperk\"ahler: 
\begin{enumerate}
\item For $d>0$ it is an ALH$^*$ gravitational instanton.

\item For $d=0$ it is and ALH gravitational instanton. 
\end{enumerate}
\end{theorem}

The existence part follows from the Tian-Yau construction; see \cite{TianYauI}. So the main part is to prove the converse direction.  Let $g$ be a complete, non-flat and Ricci-flat metric on $M$. By Theorem \ref{app:thm:energy}, $\int_{M} |\Rm_g|^2$ is finite. Then it follows from Theorem \ref{part ii:thm:asymptotic-geometry} that $(M ,g)$ is asymptotic to a model geometry.

We first establish some preliminary properties that will be used in the proof.

Notice that the normal circle bundle of $D$ in $M$ is $T^3$ when $d=0$ and a Heisenberg nilmanifold when $d \neq 0$. Then the end $E$ is diffeomorphic to $(R_0, \infty) \times N^3$, where $N^3$ is diffeomorphic to $T^3$ or a Heisenberg nilmanifold. By Cheeger-Gromoll's splitting theorem, one can see that the homomorphism
\begin{align} \iota_*: \pi_1(N^3)\to\pi_1(M)\end{align} induced from $\iota: N^3 \hookrightarrow M$ is surjective. In fact, the metric $g$ would be flat otherwise.

Let $e$ be the Poincar\'e dual of $[D]$ and $H=K_X+D$. By the adjunction formula $H\cdot e=0$.  Let $\kappa = c_1 (K_X)$. Then  $\kappa^2=2\chi(X)+3\tau(X)$ and $\kappa \cdot e=-d$. Then applying a similar argument as in \cite[Corollary 7.5]{SunZhang}, one can prove that \begin{equation}\label{cw}
    \frac{1}{8\pi^2}\int_M|\Rm_g|^2\dd V_g=\chi(X)>0
    \quad\text{and}\quad
    \frac{1}{2\pi^2}\int_M|W_g^+|^2\dd V_g
    =2\chi(X)+3\tau(X)-d=H^2.
\end{equation}

Now let $(N^3, h_R)$ be a fixed slice of the end $(E_{\text{model}}, g_{\text{model}})$. When $d \neq 0$,  in terms of a fixed invariant coframe, we have
\begin{equation}\label{model}
 h_R=\sum_{i = 1}^3 f_i^2\sigma_i^2,\quad
 \dd\sigma_1=\dd\sigma_2=0,\quad\dd\sigma_3=m\,\sigma_1\wedge\sigma_2,\quad f_1,f_2\to\infty,\quad f_3=O(1),
\end{equation}
where $m\in \dZ \setminus \{0\}$ corresponds to the degree of the circle bundle over $D$.

We will now prove that $b_1(M) = 0$ if  $d\ne0$. In fact, \eqref{model} gives a decaying basis $\sigma_1,\sigma_2$ of $H^1(N^3;\R)$. On the end, any closed one-form $\sigma$ can be written as  $$\sigma = c_1\sigma_1+c_2\sigma_2+\dd f.$$
Subtracting $\dd(\rho f)$ with $\rho=1$ near infinity provides a representative $\beta=o(1)$. Let $c$ be a loop $c$ with $|c| = \ell$ and  $\int_c \beta = p$,  Since the pullback $\pi^*\beta$ by the universal covering map $\pi: \widetilde{M} \to M $ is exact, replacing the lifted $j$-fold iteration by a minimizing geodesic segment, we have
\begin{align}
j|p|\leq 2L_K\|\beta\|_{L^{\infty}} + j\ell\sup_{M \setminus K}|\beta|,
\end{align}
where $K \subset M$ is an arbitrary compact subset. Letting $j\to\infty$, $|p| \leq \ell \sup\limits_{M \setminus K} |\beta|$. Since $|\beta| = o(1)$, we have $p = 0$. Since the loop $c$ is arbitrary, $\beta = 0$ and thus $b_1(M)=0$.
Then every loop in $X$ is homologous to a loop away from $D$, so $2q(X)=b_1(X)=0$, where $q(X) = h^{0,1}(X)$.

To prove that $g$ is hyperk\"ahler, we need to prove $W_g^+ \equiv 0$.  By \eqref{cw}, the essential part of the proof is the following proposition. 

\begin{proposition}
In the above notations, $H^2 = 0$ and $W_g^+ \equiv 0$.

\end{proposition}

\begin{proof}
We prove it by contradiction and suppose $H^2>0$. Then it follows that $d = e^2 <0$. In fact, Hodge index theorem implies that $H^\perp\subset H^{1,1}(X; \dR)$ is negative definite. As $e\neq 0$, it follows that $d=e^2<0$.

Let $\beta$ be the harmonic two-form representing $H$ for a metric $\widehat g$ on $X$. Its self-dual and anti-self-dual parts $H^\pm=(\beta\pm *\beta)/2$ satisfy $H^2=\|H^+\|_2^2-\|H^-\|_2^2>0$. Let us take  $\eta=\frac{H^+}{\|H^+\|_2}$. Then   
\begin{align}\label{e:H-e-comparison}
\|\eta\|_2=1 \quad \text{and} \quad  H\cdot[\eta]=\|H^+\|_2\ge\sqrt{H^2}.
\end{align}
We fix a K\"ahler form $\omega$ with respect to the original complex structure of $X$. If $b^+ (X) =1$, we  will show that $[\eta]$ and $[\omega]$ lie in the same component of the positive cone.  Since $d < 0$, we have shown that $b_1(M) = 0$ and thus $b_1 (X) = 0$. By Serre duality,
$h^1(X,K_X)=\frac{1}{2} b_1(X)=0$. The residue sequence gives a surjection
\begin{align}
H^0(X,K_X(D))\xrightarrow{\ \mathrm{Res}\ } H^0(D,K_D)\cong\mathbb C .
\end{align}
Then $K_X+D$ is represented by an effective divisor, the zero divisor of a nonzero section. Since $H^2>0$, this divisor is nonzero, so $H\cdot[\omega]>0$. Together with $H\cdot[\eta]>0$, this proves the claim.

Let us fix the canonical $\Spin^c$ structure $\mathfrak{s}$ of $X$.  By Taubes' nonvanishing theorem, we have a nonzero Seiberg-Witten invariant for $\mathfrak{s}$, in the chamber determined by $[\omega]$ when $b^+ (X) =1$; see \cite{LeBrun-SW}.  Let $\kappa \equiv c_1 (K_X) \in H^2 (X; \dZ)$. Note that $c_1(\mathfrak s)=-\kappa$. Applying \cite{LeBrun-SW}, we have    
\begin{equation}\label{lb}
 4\pi\sqrt2 \kappa \cdot [\omega]\le-\int_X \Scal_{\hat{g}} \cdot |\omega| .
\end{equation}
Since $H= \kappa +e$, it suffices to make $\int_X |\Scal_{\hat{g}} |\cdot |\omega|$ and $|e\cdot[\omega]|$ simultaneously small.

We now fix a Heisenberg slice of the end of $M$, and let  $h_R$ be the metric such that the width is comparable to $R$. By the asymptotics, $|\Rm| = O(R^{-2})$ and $\Vol(B_R) = O(R^2)$. For the compact part $U_R \subset M$, we consdier the rescaled  metric $\mu^2 g$, where $\mu = |m|f_3/(f_1f_2)=O(R^{-1})$. Insert a product cylinder of length $T\in\mathbb N$ and complete the metric smoothly over a cap $\mathcal{C}_R$ containing $D$, fixed for each $R$. This gives a metric $\widehat g_{R,T}$ on
\begin{align}
 X=U_R\ \cup\ \bigl([0,T]\times Y,\,\dd t^2+h\bigr)\ \cup\ \mathcal{C}_R,
 \qquad h=\mu^2 h_R .
\end{align}
The rescaling normalizes the  bracket $[\sigma_1, \sigma_2]$ to $1$. Then we obtain
\begin{align}
 \| \Scal_{g_{R,T}} \|_{L^2(U_R)}+\| \Scal_{g_{R,T}} \|_{L^2([j,j+1]\times Y)}\le C/R\qquad(0\le j<T).
\end{align}
To sum over the strips, we need decay toward the cap. Let us take $V_t=([t,T]\times Y)\cup \mathcal{C}_R$, $Y_t=\partial V_t$ and $$ G(t)=\int_{V_t}|\eta|^2.$$ Take a Thom form $\Theta$ of $D$ supported inside $\mathcal{C}_R$. For $a=([\eta]\cdot e)/d$, the class $[\eta]-ae$ belongs to $e^\perp$. A fixed basis of $e^\perp$ has representatives supported in $U_R$ for large $R$, so $\eta=a\Theta+\dd\zeta$ on $V_0$, where $\zeta\in\Omega^1(V_0)$. Since $\omega$ is self-dual and $\int_X\Theta\wedge\Theta=d$, by Stokes' formula,
\begin{equation}\label{decay}
 G(t)=\int_{V_t}\eta\wedge\eta=a^2d+\int_{Y_t}\zeta\wedge\dd\zeta
 \leq \int_{Y_t} \zeta \wedge d \zeta  \leq  C\|\eta|_{Y_t}\|_{2,h}^2\le -C G'(t).
\end{equation} 
Since $G(0)\le1$, \eqref{decay} gives $G(t)\le e^{-ct}$. In particular,
$$|e\cdot[\eta]|= \left|\int_{\mathcal{C}_R}\Theta\wedge\eta\right|\le\|\Theta\|_2 e^{-cT/2}.$$

Notice that, by \eqref{e:H-e-comparison}, $ 
\sqrt{H^2} \leq H\cdot[\eta] = \kappa \cdot[\eta ]+ e\cdot[\eta]$.
Applying Cauchy-Schwarz inequality and the above decay estimate, we have
\begin{align}
 4\pi\sqrt{2H^2} \le\int_X |\Scal_{g_{R, T}}| \cdot |\eta+4\pi\sqrt2\,|e\cdot[\eta]|\le \frac C R\left(1+\sum_{j\ge0}e^{-cj/2}\right)+A_R e^{-cT/2}.
\end{align}
Note that the  constant $A_R$ is independent of $T$. Letting $T\to\infty$ and then $R\to\infty$ contradicts $H^2>0$. Then $H^2=0$, and thus $W^+_g=0$.
\end{proof}

We are now ready to complete the proof of Theorem \ref{t:converse-Tian-Yau}

\begin{proof}[Proof of Theorem \ref{t:converse-Tian-Yau}]

The property $D \in |- K_X|$ and the rationality of $X$ follows from the standard complex surface theory. We omit the proof.

Finally, we prove that $(M,g)$ is hyperk\"ahler.  Since $W^+=0$ and $g$ is Ricci-flat, $(M, g)$ is locally hyperk\"ahler. Notice that the induced connection $\nabla^+$ of the bundle $\Lambda^+(M)$ is flat. To show that $(M, g)$ is globally hyperk\"ahler, it suffices to show that the holonomy of $\nabla^+$ is trivial. If fact,
 $d>0$ and $R \gg 1$, let $\gamma_R\subset Y_R$ be the center of the circle bundle $Y_R$. Then there exists $C > 0$ such that $L_g(\gamma_R) \leq C$ for any $R > 0$. In terms of the invariant frame $\{\sigma_1,\sigma_2, \sigma_3\}$, the connection matrix satisfies $|A^+|=O(R^{-1})$. Then we have \begin{align}
	\|\Hol_{\nabla^+}(\gamma_R)-I \|
\leq \int_{\gamma_R}|A^+| \dd s = O(R^{-1}).
\end{align}
Since $\nabla^+$ is flat, the holonomy depends only on the homotopy class of $\pi_1(M)$, and thus the left-hand side is independent of $R$. Therefore, $\Hol_{\nabla^+} = \Id$. For $d = 0$, the same conclusion follows from $\pi_1(M) = 0$. This completes the proof of the theorem. 
\end{proof}

\appendix

\section{Topology and \texorpdfstring{$L^2$}{L2}-curvature energy}\label{app:energy}

We give a self-contained proof of the energy estimates used in Part III, which is proved in \cite{Ozuch-finite-energy}.   In the following, we take homology with real coefficients unless stated otherwise. Following Chen-Donaldson \cite{ChenDonaldsonVolume}, we say that a compact domain $Z$ with smooth boundary \emph{carries homology} if the map $H_2(\partial Z)\to H_2(Z)$ induced by inclusion is not surjective. To measure how much homology $Z$ carries, we put
\begin{align}
    h(Z)=\dim \left( \frac{H_2(Z)}{\Ima\big(H_2(\partial Z)\to H_2(Z)\big)} \right)
    = \rank\big(H_2(Z)\to H_2(Z,\partial Z)\big).
\end{align}
The equality above follows from the exact sequence of the pair. For an open set $U$ we define $h(U)=\sup_{Z\subset U} h(Z)$, where $Z$ ranges over all compact smooth subdomains of $U$. We say that the open set $U$ carries homology if $h(U)>0$. If $U$ embeds smoothly into a four-manifold $N$ without boundary, then we have
\begin{equation}\label{app:eq:embedding}
    h(U)\leq\rank\big(H_2(U)\to H_2(N)\big)\leq b_2(N).
\end{equation}
To see this, for $Z\subset U$, excision using a collar of $\partial Z$ identifies the map $H_2(Z)\to H_2(Z,\partial Z)$ with the composition
$$
    H_2(Z)\longrightarrow H_2(U)\longrightarrow H_2(N)
    \longrightarrow H_2(N,N\setminus\operatorname{int}Z),
$$
from which \eqref{app:eq:embedding} follows directly.

Now we let $(M,g)$ be a complete noncompact Ricci-flat four-manifold. We fix a base point $p\in M$, write $r(x)=d_g(p,x)$ and $B_R=B_R(p)$, and let
$$
    q(R)=\rank\big(H_2(B_R)\to H_2(M)\big),\qquad
    \cE(V)=\frac{1}{8\pi^2}\int_V|\Rm_g|^2\dd V_g.
$$

\begin{theorem}\label{app:thm:energy}
For every $R>0$ we have
\begin{equation}\label{app:eq:local-energy}
    \cE(B_{R/2})-C\leq h(B_R)\leq q(R)\leq\cE(B_{2R})+C,
\end{equation}
where $C$ is a universal constant. In particular, if $b_2(M)<\infty$, then
$$
    b_2(M)-C\leq\cE(M)\leq b_2(M)+C
$$
and $g$ has quadratic curvature decay.
\end{theorem}

For the proof, we apply the Chern--Gauss--Bonnet formula to a smooth domain $Z$ between two concentric balls centered at $p$. To compare $\chi(Z)$ with $h(Z)$ we need to bound $b_1(\partial Z)$. For this purpose,  we first estimate how many independent classes can be represented by short loops.

\begin{lemma}\label{app:lem:loops}
Let $(Y,g_Y)$ be a complete Riemannian $n$-manifold with $\Ric\geq -Kr^{-2}g_Y$ on $B_{10r}(y)$. The classes of loops of length at most $r$ based at $y$ span a subspace of $H_1(Y)$ of dimension at most $C(n,K)$.
\end{lemma}

\begin{proof}
Consider the cover $\widetilde Y$ of $Y$ corresponding to the kernel of $\pi_1(Y,y)\to H_1(Y)$, so that the fundamental group of $\widetilde Y$ is the kernel. We fix a lift $\tilde y$ of the base point $y$ and denote the deck transformation group by $\Gamma$, which can be identified as a subgroup of $H_1(Y)$ via the map above. The classes in question form the finite set
$$
    S=\{v\in\Gamma:d(\tilde y,v\tilde y)\leq r\}.
$$
Then we consider the span of the image of $S$ in $H_1$, which is a finite dimensional vector space. Among the bases of $\operatorname{span} S$ contained in $S$, choose $v_1,\ldots,v_k$ maximizing the absolute determinant in any fixed coordinates on this span. If $v=\sum_j a_jv_j\in S$, replacing $v_i$ by $v$ multiplies the determinant by $a_i$. Thus $|a_i|\leq1$ for every $i$. Hence $2v_i-2v_j\notin S$ for $i\ne j$. The points $(2v_i)\tilde y$ lie in $\overline{B_{2r}(\tilde y)}$ and are pairwise more than $r$ apart. Bishop--Gromov volume comparison on the cover then gives $k\leq C(n,K)$.
\end{proof}

We now choose a smooth domain $Z$ between $B_R$ and $B_{R+s}$. In the next lemma, we will have the freedom to choose $\eta$ small, which will then allow us to iterate the estimate obtained from the lemma.

\begin{lemma}\label{app:lem:cut}
For $0<s\leq R$ and $\eta>0$, there is a compact connected domain $B_R\subset Z\subset B_{R+s}$ with smooth boundary $\Sigma$ such that
\begin{equation}\label{app:eq:cut}
    |\cE(Z)-b_2(Z)|+b_1(\Sigma)
    \leq C_\eta (R/s)^4+\eta\cE(B_{R+s}\setminus B_R).
\end{equation}
\end{lemma}

\begin{proof}
Let $A=B_{R+s}\setminus B_R$. For a small $\delta>0$ to be chosen, we set $a=\delta s$ and let
$$
    \ell(x)=\min\{a,\sup\{u>0:\sup_{B_u(x)}|\Rm_g|\leq u^{-2}\}\}.
$$
It is straightforward to check that $|\ell(x)-\ell(y)|\leq d_g(x,y)$. By Cheeger--Tian's $\varepsilon$-regularity \cite{CheegerTianCurvature}, we know that there is a small $\epsilon_0>0$, such that
\begin{equation}\label{app:eq:regularity}
    \cE(B_u(x))<\varepsilon_0\quad\Longrightarrow\quad
    \sup_{B_{u/2}(x)}|\Rm_g|\leq C_0 u^{-2}.
\end{equation}
We choose $L>4$ with $C_0 L^{-2}<1/4$ and take $L\delta<1/10$, then we have
\begin{equation}\label{app:eq:energy-ball}
    \ell(x)<a\quad\Longrightarrow\quad\cE(B_{L\ell(x)}(x))\geq\varepsilon_0.
\end{equation}

On the closed annulus $R+s/4\leq r\leq R+3s/4$,  we choose a maximal disjoint family of balls $B_{\rho_i/4}(x_i)$ with $\rho_i=c\ell(x_i)$, where $0<c<1/20$ is a fixed constant to be adjusted later. Since $\ell$ is $1$-Lipschitz, the balls $U_i=B_{\rho_i}(x_i)$ cover the annulus, and $2U_i:=B_{2\rho_i}(x_i)$ meets $2U_j$ only if $\rho_i/2\leq\rho_j\leq2\rho_i$. By Bishop--Gromov volume comparison each $2U_i$ meets at most $C$ other such balls.

Among these balls, we then would like to count the number of them with radius around $t$.  For $R+2s/5\leq t\leq R+3s/5$, let $N(t)$ count the indices with $|r(x_i)-t|\leq5\rho_i$. By volume comparison, at most $C(R/a)^4$ centers of these balls $x_i$ have $\ell(x_i)=a$. For each $k\geq0$, the balls $B_{L\ell(x_i)}(x_i)$ with 
\begin{equation}\label{app:eq:dyadic scales}
    2^{-k-1}a\leq\ell(x_i)<2^{-k}a
\end{equation} 
lie in $A$, and each point of $A$ belongs to at most $C$ of these balls by volume comparison and the disjointness of the $B_{\rho_i/4}(x_i)$. Thus \eqref{app:eq:energy-ball} bounds the number of such balls by $C\cE(A)$ for each $k$. Each index contributes to $N(t)$ on an interval of $t$ with length at most $10\rho_i$. We write $I=[R+2s/5,R+3s/5]$ for simplicity, then since each index $i$ contributes to $N(t)$ only when $|r(x_i)-t|\leq 5\rho_i$, we have
$$
    \int_I N(t)\dd t\leq 10\sum_i\rho_i.
$$
By the bounds on the number of centers at each scale and summing over \eqref{app:eq:dyadic scales} for each $k$,
$$
    \sum_i\rho_i\leq Ca(R/a)^4+C\sum_{k\geq0}2^{-k}a\cE(A)
    \leq Ca(R/a)^4+Ca\cE(A).
$$
Since $|I|=s/5$ and $a=\delta s$, there exists $t\in I$ such that
\begin{equation}\label{app:eq:count}
    N(t)\leq\frac{1}{|I|}\int_I N(v)\dd v
    \leq C\delta^{-3}(R/s)^4+C\delta\cE(A).
\end{equation}

We now construct a compact connected domain $B_R\subset Z\subset B_{R+s}$ by applying the method of good chopping due to  Cheeger-Gromov \cite{CheegerGromovChopping} and Cheeger-Tian \cite{CheegerTianCurvature}. We want the boundary $\Sigma=\partial Z$ to meet only those $U_i$ counted by $N(t)$ and to satisfy $|\II|\leq C/\rho_i$ on $\Sigma\cap U_i$. For this purpose, we take cutoffs $\psi_i$ equal to one on $U_i$, supported in $2U_i$, with $0\leq\psi_i\leq1$ and $|\nabla^k\psi_i|\leq C_k\rho_i^{-k}$, whose existence follows from \cite{CheegerGromovChopping}. To obtain a hypersurface near $\{r=t\}$, we consider the zero set of
$$
    F=\sum_i(\sigma_i+b_i)\psi_i,\qquad
    \sigma_i=
    \begin{cases}
        -1,& r(x_i)\leq t,\\
        1,& r(x_i)>t,
    \end{cases}
$$
where we will choose the constants $b_i$ in the following claim. To control the second fundamental form of the zero set of $F$, we have 
\begin{claim}
There exist constants $|b_i|<1/4$ and a universal constant $\beta>0$ such that
\begin{equation}\label{app:eq:regular}
    |F|+\rho_i|\nabla F|\geq\beta\qquad\text{on }U_i.
\end{equation}
\end{claim}
\begin{proof}
To prove \eqref{app:eq:regular}, we first consider a single ball $U_i$ and fix all $b_j$ with $j\neq i$. Let
$$
    f_i=F-b_i\psi_i=\sigma_i\psi_i+\sum_{j\neq i}(\sigma_j+b_j)\psi_j,
$$
which is independent of $b_i$. Since $\psi_i=1$ on $U_i$, we have $F=f_i+b_i$ and $\nabla F=\nabla f_i$ there. For any $0<\tau<1/4$, Sard's theorem allows us to choose $|b_i|<\tau$ such that $-b_i$ is a regular value of $f_i$. Thus $f_i+b_i$ and $\nabla f_i$ cannot vanish simultaneously, therefore on this single $U_i$,
$$
    \min_{\overline{U_i}}\big(|f_i+b_i|+\rho_i|\nabla f_i|\big)>0.
$$

We now show that for each fixed $0<\tau<1/4$, we can choose $|b_i|<\tau$ so that \eqref{app:eq:regular} holds on $U_i$ with a constant $\beta(\tau)>0$ independent of $i$ and the choices of $b_j$ with $j\neq i$. Suppose otherwise. Then there is a sequence of balls $U_i$ and corresponding functions $f_i$ such that
$$
    \sup_{|b|<\tau}\min_{\overline{U_i}}\big(|f_i+b|+\rho_i|\nabla f_i|\big)\to0.
$$
Since each $2U_i$ meets at most $C$ other $2U_j$ and $\rho_i/2\leq\rho_j\leq2\rho_i$ whenever $2U_i$ meets $2U_j$, the cutoff estimates give $|\nabla^k f_i|\leq C_k\rho_i^{-k}$ on $2U_i$. After rescaling by $\rho_i^{-2}$ and lifting by $\exp_{x_i}$, we may pass to a subsequence such that the lifted metrics and functions $f_i$ converge in $C^4$ on the closed unit ball to $g_\infty$ and $f_\infty$, respectively. By Sard's theorem, we can choose $|b|<\tau$ such that $-b$ is a regular value of $f_\infty$. Then $|f_\infty+b|+|\nabla^{g_\infty}f_\infty|$ has a positive minimum on the closed unit ball. By convergence, the same choice of $b$ gives a uniform positive lower bound for $|f_i+b|+\rho_i|\nabla f_i|$ on $U_i$ for all sufficiently large $i$, a contradiction.

Finally, it remains to choose the $b_i$ so that \eqref{app:eq:regular} holds simultaneously on all $U_i$. Since each $2U_i$ meets at most $C$ other $2U_j$, we can divide the balls $U_i$ into a uniformly bounded number of families $\mathcal U_1,\ldots,\mathcal U_N$ such that within each family the $2U_i$ are pairwise disjoint. We choose the $b_i$ one family at a time, setting $b_j=0$ until we reach the family containing $U_j$. Since $\psi_i$ is supported in $2U_i$, we can choose the $b_i$ independently within each family. For $\mathcal U_1$, we take $\tau=1/8$ and obtain \eqref{app:eq:regular} with $\beta_1=\beta(1/8)$. We then do induction and suppose that \eqref{app:eq:regular} holds with $\beta_{m-1}>0$ on all balls in $\mathcal U_1,\ldots,\mathcal U_{m-1}$. Note that there is a uniform constant $C_0$  such that $|\psi_i|+\rho_j|\nabla\psi_i|\leq C_0$ whenever $2U_i$ meets $U_j$, since we have control on the cut off functions and when they intersect $\rho_i$ is uniformly comparable to $\rho_j$. For $\mathcal U_m$, we take
$$
    \tau_m=\min\left\{\frac18,\frac{\beta_{m-1}}{2C_0}\right\},\qquad
    \beta_m=\min\left\{\frac{\beta_{m-1}}2,\beta(\tau_m)\right\}.
$$
By the preceding paragraph, for each $U_i\in\mathcal U_m$ we can choose $|b_i|<\tau_m$ so that \eqref{app:eq:regular} holds on $U_i$ with $\beta(\tau_m)\geq\beta_m$. We then check \eqref{app:eq:regular} holds on the balls in $\mathcal U_1,\ldots,\mathcal U_{m-1}$ with $\beta_m$ instead $\beta_{m-1}$. Since the $2U_i$ with $U_i\in\mathcal U_m$ are pairwise disjoint, on each $U_j$ in $\mathcal U_1,\ldots,\mathcal U_{m-1}$ we still have
$$
    |F|+\rho_j|\nabla F|\geq\beta_{m-1}-C\tau_m\geq\frac{\beta_{m-1}}2\geq\beta_m.
$$
Thus \eqref{app:eq:regular} holds with $\beta_m$ on all balls in the first $m$ families.
Since the number $N$ of families is uniformly bounded by volume comparison, this proves \eqref{app:eq:regular} with a uniform constant $\beta>0$.
\end{proof}

With the claim being proved, we can now finish the construction of $Z$. By the choice of $\sigma_i$ and the bound $|b_i|<1/4$, $F$ is negative near $\{r=R+s/4\}$ and positive near $\{r=R+3s/4\}$. We let $Z$ be the connected component containing $p$ of
$$
    B_{R+s/4}\cup\{R+s/4\leq r\leq R+3s/4,\ F\leq0\}.
$$
By \eqref{app:eq:regular}, $\Sigma=\partial Z$ is smooth. If $U_i$ meets $\Sigma$, then some $2U_j$ with $\sigma_j=-\sigma_i$ meets $U_i$, so $|r(x_i)-t|\leq d_g(x_i,x_j)\leq\rho_i+2\rho_j\leq5\rho_i$. Thus $\Sigma$ is covered by at most $N(t)$ balls. On $\Sigma\cap U_i$, the estimates for cut off functions and \eqref{app:eq:regular} give
$$
    |\II|\leq\frac{|\nabla^2F|}{|\nabla F|}\leq\frac{C}{\rho_i}.
$$
By the Gauss equation, we have $|\sec_\Sigma|\leq C/\rho_i^2$ on $\Sigma\cap U_i$, as desired.

To compare $\cE(Z)$ with $\chi(Z)$, we apply the Chern--Gauss--Bonnet formula to $Z$. Since $g$ is Ricci-flat, $\chi(Z)-\cE(Z)$ is given by a boundary integral over $\Sigma=\partial Z$ with integrand bounded by $C(|\Rm_g||\mathrm{II}|+|\mathrm{II}|^3)$. Since we have covered $\Sigma$ by $N(t)$ number of balls and in each ball after scaling to unit size, we have controlled $\Rm$ and $\mathrm{II}$, it suffices to bound the area of $\Sigma\cap U_i$. After rescaling by $\rho_i^{-2}$ and lifting by $\exp_{x_i}$, the lift of $F$ has a uniform $C^2$ bound on the ball of radius two. By \eqref{app:eq:regular} and the implicit function theorem, near each lift of a point of $\Sigma\cap U_i$ in the unit ball, the zero set of $F$ is a graph on a ball of uniform radius. We take this radius sufficiently small that each piece of $\Sigma$ in the ball has diameter less than $1/1000$. Since the unit ball can be covered by a bounded number of balls of this radius, projecting these graphs back to $M$ gives a cover of $\Sigma\cap U_i$ by at most $C$ patches contained in $2U_i$, each of diameter less than $\rho_i/1000$ and area at most $C\rho_i^3$. Since $|\Rm_g|\leq C\rho_i^{-2}$ and $|\II|\leq C\rho_i^{-1}$ on $\Sigma\cap U_i$, each such ball contributes at most $C$ to the boundary integral. Thus
\begin{equation}\label{app:eq:boundary}
    |\cE(Z)-\chi(Z)|\leq C\int_\Sigma (|\Rm_g||\II|+|\II|^3)\dd A\leq CN(t).
\end{equation}

We next estimate $b_0(\Sigma)$ and $b_1(\Sigma)$. As we have seen, for each $U_i$ meeting $\Sigma$, we can cover $\Sigma\cap U_i$ by at most $C$ connected open subsets $P_{i,\alpha}$ of $\Sigma$ satisfying
$$
    P_{i,\alpha}\subset 2U_i,\qquad
    \operatorname{diam}_\Sigma P_{i,\alpha}<\rho_i/1000.
$$
Since there are at most $CN(t)$ such sets, we have $b_0(\Sigma)\leq CN(t)$. To estimate $b_1(\Sigma)$, we construct a finite graph $G$ as follows. For each $P_{i,\alpha}$, we introduce a vertex $v_{i,\alpha}$. We join two distinct vertices $v_{i,\alpha}$ and $v_{j,\alpha'}$ by an edge if and only if $P_{i,\alpha}\cap P_{j,\alpha'}\neq\emptyset$. Since each $2U_i$ meets at most $C$ other $2U_j$ and there are at most $C$ sets $P_{i,\alpha}$ for each $i$, the graph $G$ has at most $CN(t)$ vertices and edges. We define a continuous map $\iota:G\to\Sigma$ by choosing $\iota(v_{i,\alpha})=p_{i,\alpha}\in P_{i,\alpha}$ and mapping each edge to a minimizing geodesic in $\Sigma$ joining the images of its two endpoints. 

We show that $H_1(\Sigma)$ is generated by $\iota_*H_1(G)$ and the classes of loops of length at most $\rho_i/10$ based at the points $p_{i,\alpha}$. Let $\gamma$ be any smooth loop in $\Sigma$. We subdivide $\gamma$ into arcs $\gamma_k$ of length less than $\min_i\rho_i/1000$, with endpoints $x_k,x_{k+1}$ indexed cyclically. For each $\gamma_k$, choose a set $P_{i,\alpha}$ containing it and write $w_k=v_{i,\alpha}$ and $q_k=p_{i,\alpha}$. Since consecutive arcs for these $\gamma_k$ share an endpoint, the $P_{i,\alpha}$ sets chosen for the two arcs intersect. Thus the successive vertices $w_k$ determine a closed path $\gamma_G$ in $G$, where we take the constant path whenever $w_k=w_{k+1}$. We join each $q_k$ to $x_k$ by a minimizing geodesic in $\Sigma$ and form the loop
$$
    L_k:\quad q_k\longrightarrow x_k
    \xrightarrow{\gamma_k}x_{k+1}\longrightarrow q_{k+1}
    \longrightarrow q_k,
$$
where the last segment is the image under $\iota$ of the path from $w_{k+1}$ back to $w_k$ along $\gamma_G$. Summing over $k$, the geodesics joining $q_k$ to $x_k$ cancel in pairs, so
$$
    [\gamma]=\iota_*[\gamma_G]+\sum_k[L_k].
$$
If $q_k=p_{i,\alpha}$ and $q_{k+1}=p_{j,\alpha'}$, then $\rho_i/2\leq\rho_j\leq2\rho_i$. The diameter bounds on $P_{i,\alpha}$ and $P_{j,\alpha'}$ therefore give $\operatorname{Length}(L_k)\leq\rho_i/10$. On the  ball $B^\Sigma_{\rho_i}(p_{i,\alpha})$ of $\Sigma$, the Gauss equation and the Lipschitz bound on $\ell$ give $\Ric_\Sigma\geq-C\rho_i^{-2}$. By Lemma \ref{app:lem:loops}, the classes of loops of length at most $\rho_i/10$ based at each $p_{i,\alpha}$ span a subspace of dimension at most $C$. Since $b_1(G)\leq CN(t)$ and $G$ has at most $CN(t)$ vertices, we conclude that $b_1(\Sigma)\leq CN(t)$.

Finally, with the control on $b_0$ and $b_1$, we can compare $\chi(Z)$ with $b_2(Z)$. Since $Z$ is connected with nonempty boundary, we have $\chi(Z)-b_2(Z)=1-b_1(Z)-b_3(Z)$. Let $\pi:\widehat M\to M$ be the orientation double cover if $M$ is nonorientable and the identity otherwise. Since $g$ is Ricci-flat, we can apply Lemma A.2 with $K=0$ and let $r\to\infty$ to obtain $b_1(M)\leq C$. The same argument gives $b_1(\widehat M)\leq C$. The Mayer--Vietoris sequence for $M=Z\cup(M\setminus\operatorname{int}Z)$ gives
$$
    b_1(Z)\leq b_1(M)+b_1(\Sigma)\leq C(1+N(t)).
$$
To estimate $b_3(Z)$, let $\widehat Z=\pi^{-1}(Z)$ and $E=\widehat M\setminus\operatorname{int}\widehat Z$. By Poincar\'e--Lefschetz duality and excision,
$$
    b_3(Z)\leq b_3(\widehat Z)=b_1(\widehat Z,\partial\widehat Z)
    =b_1(\widehat M,E)\leq b_1(\widehat M)+b_0(E).
$$
Since every component of $E$ meets $\partial\widehat Z$, we have $b_0(E)\leq b_0(\partial\widehat Z)\leq2b_0(\Sigma)$. Thus $|\chi(Z)-b_2(Z)|\leq C(1+N(t))$. Together with \eqref{app:eq:boundary} and \eqref{app:eq:count}, this gives
$$
    |\cE(Z)-b_2(Z)|+b_1(\Sigma)
    \leq C\delta^{-3}(R/s)^4+C\delta\cE(A).
$$
Choosing $\delta$ sufficiently small depending on $\eta$ proves \eqref{app:eq:cut}.
\end{proof}

\begin{proof}[Proof of Theorem \ref{app:thm:energy}]
By \eqref{app:eq:embedding}, $h(B_R)\leq q(R)$. To prove the other two inequalities in \eqref{app:eq:local-energy}, for any fixed $R>0$ we define
$$
    D_+(t)=\cE(B_t)-h(B_{2R}),\qquad D_-(t)=q(R)-\cE(B_t),\qquad R\leq t\leq 2R.
$$
It suffices to show that $D_+(R)\leq C$ and $D_-(2R)\leq C$, since we can then replace $R$ by $R/2$ in the first inequality.

For $R\leq u<v\leq 2R$, we apply Lemma \ref{app:lem:cut} with $\eta=1/31$ to obtain a domain $B_u\subset Z\Subset B_v$ with boundary $\Sigma$. Since the map $H_2(B_R)\to H_2(M)$ factors through $H_2(Z)$, we have $q(R)\leq b_2(Z)$. Also, $b_2(\Sigma)\leq b_1(\Sigma)$ since $\chi(\Sigma)=0$ and $b_3(\Sigma)\leq b_0(\Sigma)$. Thus, by the definition of $h$,
$$
    q(R)\leq b_2(Z)\leq h(Z)+b_2(\Sigma)\leq h(B_{2R})+b_1(\Sigma).
$$
Since $\cE(B_u)\leq\cE(Z)\leq\cE(B_v)$, it follows from \eqref{app:eq:cut} that
$$
    \max\{D_+(u),D_-(v)\}\leq |\cE(Z)-b_2(Z)|+b_1(\Sigma)
    \leq C\Big(\frac{R}{v-u}\Big)^4+\frac{1}{31}\cE(B_v\setminus B_u).
$$
Writing $\cE(B_v\setminus B_u)=D_+(v)-D_+(u)=D_-(u)-D_-(v)$, we obtain
\begin{equation}\label{app:eq:iteration}
    D_+(u)\leq C\Big(\frac{R}{v-u}\Big)^4+\frac{D_+(v)}{32},\qquad
    D_-(v)\leq C\Big(\frac{R}{v-u}\Big)^4+\frac{D_-(u)}{32}.
\end{equation}

For $j\geq0$, let $s_j=(2-2^{-j})R$ and $t_j=(1+2^{-j})R$. We iterate the first inequality in \eqref{app:eq:iteration} with $(u,v)=(s_j,s_{j+1})$ and the second with $(u,v)=(t_{j+1},t_j)$. In both cases $v-u=2^{-j-1}R$, so after $m$ iterations we have
$$
    \max\{D_+(R),D_-(2R)\}
    \leq C\sum_{j=0}^{m-1}\frac{16^j}{32^j}
    +\frac{\cE(B_{2R})+q(R)}{32^m}.
$$
Since $B_{2R}$ is contained in a compact smooth domain, both $\cE(B_{2R})$ and $q(R)$ are finite. Letting $m\to\infty$ gives the desired bounds.

If $b_2(M)<\infty$, then $q(R)=b_2(M)$ for all sufficiently large $R$, since we can choose a finite collection of cycles representing a basis of $H_2(M)$ contained in some ball. Letting $R\to\infty$ in \eqref{app:eq:local-energy}, we obtain
$$
    b_2(M)-C\leq\cE(M)\leq b_2(M)+C.
$$
In particular, since $B_{r(x)/2}(x)\subset M\setminus B_{r(x)/2}$, we have $\cE(B_{r(x)/2}(x))\to0$ as $r(x)\to\infty$. By \eqref{app:eq:regularity}, $|\Rm_g|(x)\leq Cr(x)^{-2}$ outside a compact set.
\end{proof}

\bibliographystyle{amsplain}
\bibliography{reference_new}
\end{document}